\documentclass[reqno]{amsart}
\address{Yau Mathematical Sciences Center, Jingzhai, Tsinghua University,\\ Haidian District, Beijing, 100084, P.R.~China}
\email{fukayakenji@mail.tsinghua.edu.cn}
\usepackage{graphicx}
\usepackage{amsmath}
\usepackage{amscd}
\usepackage{amssymb}
\usepackage{amsbsy}
\usepackage{amstext}
\usepackage[all]{xy}
\usepackage{yhmath}
\usepackage{mathrsfs}
\usepackage{euscript}
\usepackage{color}
\usepackage{tikz}
\usetikzlibrary{calc}
\usepackage[original]{imakeidx}
\makeatletter
\def\l@section{\@tocline{1}{0pt}{3mm}{8mm}{}}
\def\l@subsection{\@tocline{2}{0pt}{6mm}{10mm}{}}
\def\l@subsubsection{\@tocline{3}{0pt}{9mm}{11mm}{}}
\makeatother

\newcommand{\mychapter}[2]{\clearpage
\addtocontents{toc}{\protect\vspace{8pt}\protect\noindent{\protect\bfseries Chapter #1. #2}\protect\par\protect\vspace{2pt}}
\begin{center}{\Large\bfseries Chapter #1}\\[6pt]{\Large\bfseries #2}\end{center}\vspace{1.5em}}

\def\E{\ifmmode{\mathbb E}\else{$\mathbb E$}\fi} %
\def\N{\ifmmode{\mathbb N}\else{$\mathbb N$}\fi} %
\def\R{\ifmmode{\mathbb R}\else{$\mathbb R$}\fi} %
\def\Q{\ifmmode{\mathbb Q}\else{$\mathbb Q$}\fi} %
\def\C{\ifmmode{\mathbb C}\else{$\mathbb C$}\fi} %
\def\F{\ifmmode{\mathbb F}\else{$\mathbb F$}\fi} %
\def\H{\ifmmode{\mathbb H}\else{$\mathbb H$}\fi} %
\def\Z{\ifmmode{\mathbb Z}\else{$\mathbb Z$}\fi} %
\def\P{\ifmmode{\mathbb P}\else{$\mathbb P$}\fi} %
\def\T{\ifmmode{\mathbb T}\else{$\mathbb T$}\fi} %
\def\SS{\ifmmode{\mathbb S}\else{$\mathbb S$}\fi} %
\def\DD{\ifmmode{\mathbb D}\else{$\mathbb D$}\fi} %
\def\K{\ifmmode{\mathbb K}\else{$\mathbb K$}\fi}

\newcommand{\Bat}{{\EuScript B}}
\newcommand{\Cat}{{\EuScript C}}
\DeclareRobustCommand{\dotcup}{\mathbin{\hbox{\ooalign{$\cup$\cr\hidewidth\raise0.12ex\hbox{$\cdot$}\hidewidth\cr}}}}

\theoremstyle{theorem}
\newtheorem{thm}{Theorem}[section]
\newtheorem{cor}[thm]{Corollary}
\newtheorem{lem}[thm]{Lemma}

\newtheorem{prop}[thm]{Proposition}

\newtheorem{conj}[thm]{Conjecture}

\newtheorem{lemdef}[thm]{Lemma-Definition}

\theoremstyle{definition}
\newtheorem{defn}[thm]{Definition}
\newtheorem{rem}[thm]{Remark}

\newtheorem{exm}[thm]{Example}
\newtheorem{conds}[thm]{Condition}

\newtheorem{assump}[thm]{Assumption}

\newtheorem{shitu}[thm]{Situation}

\numberwithin{equation}{section}
\makeindex
\usepackage{multicol}
\usepackage[nopostdot]{glossaries}
\makenoidxglossaries

\newglossaryentry{syG1gal}{name={$Gal(\F/\Q)$},description={\nopostdesc},sort={G1gal}}
\newglossaryentry{syL8lambda0}{name={$\Lambda^{\F}_0$, $\Lambda^{\F}_+$, $\Lambda^{\F}$},description={\nopostdesc},sort={L8lambda0}}
\newglossaryentry{syL1ltilde}{name={$\tilde L$, $i_L$},description={\nopostdesc},sort={L1ltilde}}
\newglossaryentry{syM7mk}{name={$\frak m_k$},description={\nopostdesc},sort={M7mk}}
\newglossaryentry{syB1b}{name={$b$},description={\nopostdesc},sort={B1b}}
\newglossaryentry{syP2po}{name={${\rm PO}(b)$, ${\rm PO}(L,b)$},description={\nopostdesc},sort={P2po}}
\newglossaryentry{syE3e}{name={${\bf e}$, ${\bf e}_c$, ${\bf e}_{(L,b)}$},description={\nopostdesc},sort={E3e}}
\newglossaryentry{syB1bsigma}{name={$b^{\sigma}$},description={\nopostdesc},sort={B1bsigma}}
\newglossaryentry{syL3l}{name={${\bf L}$},description={\nopostdesc},sort={L3l}}
\newglossaryentry{syL5l}{name={$\mathcal L$},description={\nopostdesc},sort={L5l}}
\newglossaryentry{syxlangle}{name={$\langle \cdot,\cdot \rangle$},description={\nopostdesc},sort={*langle}}
\newglossaryentry{syS8sigma}{name={$\sigma_*$},description={\nopostdesc},sort={S8sigma}}
\newglossaryentry{syC1ch1}{name={$CH_*(\mathcal L,\mathcal L)$, $CH_*(\mathcal L,\mathcal L;\Lambda^{\Q}_0)$},description={\nopostdesc},sort={C1ch1}}
\newglossaryentry{syD8delta}{name={$\delta_H$, $\delta^H$},description={\nopostdesc},sort={D8delta}}
\newglossaryentry{syC1ch2}{name={$CH^*(\mathcal L,\mathcal L)$, $CH^*(\mathcal L,\mathcal L;\Lambda^{\Q}_0)$},description={\nopostdesc},sort={C1ch2}}
\newglossaryentry{syQ7q}{name={$\frak q$},description={\nopostdesc},sort={Q7q}}
\newglossaryentry{syP7p}{name={$\frak p$},description={\nopostdesc},sort={P7p}}
\newglossaryentry{syH1hh}{name={$HH_*(\mathcal L,\mathcal L)$, $HH^*(\mathcal L,\mathcal L)$},description={\nopostdesc},sort={H1hh}}
\newglossaryentry{syZ4zm}{name={$\Z_m\rtimes Gal(\F/\Q)$},description={\nopostdesc},sort={Z4zm}}
\newglossaryentry{syB2bet}{name={${\rm bet}_k$},description={\nopostdesc},sort={B2bet}}
\newglossaryentry{syL5lb}{name={$\mathcal L_b$},description={\nopostdesc},sort={L5lb}}
\newglossaryentry{syR8rhob}{name={$\rho_b$},description={\nopostdesc},sort={R8rhob}}
\newglossaryentry{syB7b}{name={$\frak b$},description={\nopostdesc},sort={B7b}}
\newglossaryentry{syM7mb}{name={$\frak m^{\frak b}$},description={\nopostdesc},sort={M7mb}}
\newglossaryentry{syV7vt}{name={$\frak v_T$},description={\nopostdesc},sort={V7vt}}
\newglossaryentry{syP5p}{name={$(\mathcal P,\nabla)$},description={\nopostdesc},sort={P5p}}
\newglossaryentry{syR8rho}{name={$\rho$},description={\nopostdesc},sort={R8rho}}
\newglossaryentry{syP8phic}{name={$\Phi_c$},description={\nopostdesc},sort={P8phic}}
\newglossaryentry{syC1c1}{name={$C[1]$},description={\nopostdesc},sort={C1c1}}
\newglossaryentry{syD2deg}{name={$\deg$, $\deg'$},description={\nopostdesc},sort={D2deg}}
\newglossaryentry{syB1bkc}{name={$B_kC$, $BC$, $B_k\mathcal C(c,c')$},description={\nopostdesc},sort={B1bkc}}
\newglossaryentry{syE1elc}{name={$E_{\ell}C$, $EC$},description={\nopostdesc},sort={E1elc}}
\newglossaryentry{syX3x}{name={${\bf x}^{n;i}_c$},description={\nopostdesc},sort={X3x}}
\newglossaryentry{syX3xH}{name={${\bf x}^{(H;2;i)}_c$},description={\nopostdesc},sort={X3xH}}
\newglossaryentry{syL8lambda0nov}{name={$\Lambda_{0,{\rm nov}}$},description={\nopostdesc},sort={L8lambda0nov}}
\newglossaryentry{syP1pi}{name={$P_i$, $P_a$},description={\nopostdesc},sort={P1pi}}
\newglossaryentry{syG1gij}{name={$g_{ij}$},description={\nopostdesc},sort={G1gij}}
\newglossaryentry{syG8gamma2}{name={$\gamma^{ij}$},description={\nopostdesc},sort={G8gamma2}}
\newglossaryentry{syP1pj}{name={$P^j$, $P^a$},description={\nopostdesc},sort={P1pj}}
\newglossaryentry{syP8pi}{name={$\Pi$},description={\nopostdesc},sort={P8pi}}
\newglossaryentry{syD8Delta}{name={$\Delta$},description={\nopostdesc},sort={D8Delta}}
\newglossaryentry{syZ0floor}{name={$\lfloor x\rfloor$},description={\nopostdesc},sort={*floor}}
\newglossaryentry{syG1g}{name={$G$},description={\nopostdesc},sort={G1g}}
\newglossaryentry{syM5mk1}{name={$\mathcal M_{k+1}(L;\beta)$, $\mathcal M_{k+1}(\beta)$},description={\nopostdesc},sort={M5mk1}}
\newglossaryentry{syG8gamma1}{name={$\Gamma = (\mathcal T,\mathcal K(\cdot),p(\cdot),\beta(\cdot))$},description={\nopostdesc},sort={G8gamma1}}
\newglossaryentry{syT5t}{name={$\mathcal T$},description={\nopostdesc},sort={T5t}}
\newglossaryentry{syL1lkappa}{name={$\tilde L_{\kappa}$},description={\nopostdesc},sort={L1lkappa}}
\newglossaryentry{syK6k}{name={$\mathscr K$},description={\nopostdesc},sort={K6k}}
\newglossaryentry{syG1gkappa}{name={$G_{\kappa}$, $\Pi_{\kappa}$},description={\nopostdesc},sort={G1gkappa}}
\newglossaryentry{syM5mgamma}{name={$\mathcal M(\Gamma;\vec a)$},description={\nopostdesc},sort={M5mgamma}}
\newglossaryentry{syxpartial}{name={$\partial_hZ$, $\partial_vZ$},description={\nopostdesc},sort={*partial}}
\newglossaryentry{syF1f}{name={$F(\tau,\sigma)$},description={\nopostdesc},sort={F1f}}
\newglossaryentry{syxboxplus1}{name={$\sigma^{\boxplus 1}$, $\mathcal P^{\boxplus 1}$, $Z^{\boxplus 1}$},description={\nopostdesc},sort={*boxplus1}}
\newglossaryentry{syG5g}{name={$\mathcal G$},description={\nopostdesc},sort={G5g}}
\newglossaryentry{syL8lambdai}{name={$\lambda_i$},description={\nopostdesc},sort={L8lambdai}}
\newglossaryentry{syL8lambdastar}{name={$\lambda_*$},description={\nopostdesc},sort={L8lambdastar}}
\newglossaryentry{syI1ink}{name={$I_{n,K}$},description={\nopostdesc},sort={I1ink}}
\newglossaryentry{syL8lambda0t}{name={$\Lambda_0^{\F}\langle t\rangle$},description={\nopostdesc},sort={L8lambda0t}}
\newglossaryentry{syC6c}{name={$\Cat$, $\overline{\Cat}$},description={\nopostdesc},sort={C6c}}
\newglossaryentry{syP2poly}{name={${\rm Poly}(\Cat)$},description={\nopostdesc},sort={P2poly}}
\newglossaryentry{syO8omegapoly}{name={$\Omega_{\rm poly}([0,1])$},description={\nopostdesc},sort={O8omegapoly}}
\newglossaryentry{syM7mt}{name={$(\frak m^t,\frak c^t)$},description={\nopostdesc},sort={M7mt}}
\newglossaryentry{syP8phistar}{name={$\Phi^*\frak m$},description={\nopostdesc},sort={P8phistar}}
\newglossaryentry{syE3ekappa}{name={${\bf e}_{\kappa}$},description={\nopostdesc},sort={E3ekappa}}
\newglossaryentry{syM4m}{name={$\mathbb M_{k,i}$},description={\nopostdesc},sort={M4m}}
\newglossaryentry{syC1cclambda}{name={$\overline{CC}_{\lambda}(\Cat)$},description={\nopostdesc},sort={C1cclambda}}
\newglossaryentry{syO7o}{name={$\frak o_{k,i}$},description={\nopostdesc},sort={O7o}}
\newglossaryentry{syG8gammahat}{name={$\hat\Gamma$},description={\nopostdesc},sort={G8gammahat}}
\newglossaryentry{syG8gammahathat}{name={$\hat{\hat\Gamma}$},description={\nopostdesc},sort={G8gammahathat}}
\newglossaryentry{syM5mk1l}{name={$\mathcal M_{k+1,\ell}(\beta)$},description={\nopostdesc},sort={M5mk1l}}
\newglossaryentry{syG8gammaplus}{name={$\Gamma^+$},description={\nopostdesc},sort={G8gammaplus}}
\newglossaryentry{syI1inkl}{name={$I_{n,K,\ell_0}$},description={\nopostdesc},sort={I1inkl}}
\newglossaryentry{syC1chg}{name={$CH_{\mathcal G}(C,C)$},description={\nopostdesc},sort={C1chg}}
\newglossaryentry{syR2rsup}{name={$R^{\rm sup}$, $R^{\rm sup}_{\ell_0}$, $\widehat R^{\rm sup}$},description={\nopostdesc},sort={R2rsup}}
\newglossaryentry{syxcup}{name={$\cup^{\frak b}$},description={\nopostdesc},sort={*cup}}
\newglossaryentry{syxcupdot}{name={$\dotcup$},description={\nopostdesc},sort={*cupdot}}
\newglossaryentry{syM5m12}{name={$\mathcal M_{1;2}$},description={\nopostdesc},sort={M5m12}}
\newglossaryentry{syV1vstar}{name={$v_*$},description={\nopostdesc},sort={V1vstar}}
\newglossaryentry{syO7oalpha}{name={$\frak o_{k,i,\alpha}$},description={\nopostdesc},sort={O7oalpha}}
\newglossaryentry{syG8gammaout}{name={$\Gamma^{\rm out}$},description={\nopostdesc},sort={G8gammaout}}
\newglossaryentry{syV1vout}{name={$v_{\rm out}$},description={\nopostdesc},sort={V1vout}}
\newglossaryentry{syC1chnk}{name={$CH^{n,K}_*$},description={\nopostdesc},sort={C1chnk}}
\newglossaryentry{syZ1z}{name={$Z$, $Z^b$},description={\nopostdesc},sort={Z1z}}
\newglossaryentry{syM5mann}{name={$\mathcal M^{\rm ann}_{(1,1);0}$, $\mathcal M^{\rm ann}_{k^1+1,k^2+1;\ell}(\beta)$},description={\nopostdesc},sort={M5mann}}
\newglossaryentry{syD5d}{name={$\mathcal D$},description={\nopostdesc},sort={D5d}}
\newglossaryentry{syX8xi}{name={$\Xi$},description={\nopostdesc},sort={X8xi}}
\begin{document}

\title[Rationality and Galois symmetries in Floer theory]{Rationality and Galois symmetries in Open-closed Gromov-Witten-Floer theories}

\author{Kenji Fukaya}

\thanks{The author is supported by the National Recruitment Program for High-level Overseas Talents, the People's Republic of China.}

\begin{abstract}
In this paper we study the $\Q$-structure of the Fukaya category of a compact symplectic manifold constructed by Lagrangian Floer theory.
Roughly speaking, our main theorem asserts that the absolute Galois group of $\Q$ acts on the Fukaya category, preserving all the structures 
and symmetries (for example the cyclic symmetry), and that the open-closed and closed-open maps are invariant under this Galois action.
More precisely, we work with finitely many objects defined over a finite extension of $\Q$.
This is related to the $\Q$-structures in mirror symmetry: if homological mirror symmetry holds over $\Q$, then the mirror map sends 
the transcendental $\Q$-structure of the cohomology on one side to the algebraic $\Q$-structure of the Hodge cohomology on the mirror side.
The key notion is the field of definition of a bounding cochain, which is the mirror counterpart of the field of definition of an algebraic subvariety.
For toric manifolds the Galois action can be computed, and we obtain many nontrivial examples.
As an application we show, for example, that a Lagrangian torus in the complex projective space with nonvanishing Floer cohomology is automatically monotone.
For the proof of our main theorem we need to carry out the construction of our previous joint work with Abouzaid, Oh, Ohta and Ono using smooth simplicial cycles instead of 
de Rham cohomology, and for this purpose we have to overcome various technical difficulties.
The AI system Claude (Anthropic) was used in the completion of this paper.
\end{abstract}
\date{Dec 10, 2026}

\maketitle

\clearpage
\tableofcontents

\clearpage
\section{Introduction}
\label{sec;intro}

We begin with a motivation from algebraic geometry. 
Let $Y$ be a smooth projective variety defined over $\Q$, and ${\rm Perf}(Y)$ its derived category of coherent sheaves. 
Not all objects of ${\rm Perf}(Y)$ are defined over $\Q$. For example, if $Y = \P^1$, the skyscraper sheaf $\mathcal O_z$ at $z \in \P^1(\C)$ 
is defined over $\Q$ if and only if $z \in \P^1(\Q)$. 
If $\F$ is a finite Galois extension of $\Q$, the objects defined over $\F$ form a subcategory ${\rm Perf}(Y;\F)$ whose morphism spaces are 
$\F$ vector spaces, and the Galois group $Gal(\F/\Q)$\glsadd{syG1gal} acts on it: for $\sigma \in Gal(\F/\Q)$ and an object $c$ there is an object $c^{\sigma}$, 
and there are maps $\sigma_* : {\rm Hom}(c,c') \to {\rm Hom}(c^{\sigma},c^{\prime\sigma})$ which are semi-linear, 
$\sigma_*(ax) = a^{\sigma}\sigma_*(x)$ for $a \in \F$. 
Consequently the Hochschild homology $HH_*({\rm Perf}(Y;\F))$ is an $\F$ vector space with a semi-linear action of $Gal(\F/\Q)$, 
and its fixed point set defines a $\Q$ structure. Via the Hochschild-Kostant-Rosenberg isomorphism 
$HH_*({\rm Perf}(Y)) \cong \bigoplus_{p,q}H^q(Y;\Omega^p)$, which is defined over $\Q$ since the bundles $\Omega^p$ are defined over $\Q$, 
this $\Q$ structure is the {\it algebraic} $\Q$ structure of the Hodge cohomology. 
It is different from the {\it transcendental} $\Q$ structure $H^*(Y;\C) = H^*(Y;\Q)\otimes_{\Q}\C$, and the difference between them is 
described by the period integrals. 
\par
In this paper we study the mirror of this story for a symplectic manifold $X$. 
At first sight the Fukaya category ${\rm Fuk}(X)$ seems to be obviously defined over $\Q$: the Floer boundary operator 
counts holomorphic disks, and the counts are rational numbers (integers divided by the orders of automorphism groups). 
However, to define the Fukaya category in general we need bounding cochains $b \in H^{\rm odd}(L;\Lambda_0)$, that is, solutions of the 
(weak) Maurer-Cartan equation $\sum_k \frak m_k(b,\dots,b) = c\,{\bf e}$, and then the boundary operator deformed by $b$ is not 
$\Q$-linear in general. The role of $\Q$ and of $Gal(\F/\Q)$ in the algebro-geometric story above is played, on the symplectic side, by 
the field of definition of the bounding cochains (Definition \ref{defn21}) and the Galois action on them. 
If homological mirror symmetry holds over $\Q$, it identifies the transcendental $\Q$ structure $H^*(X;\Q)$ on the symplectic side with 
the algebraic $\Q$ structure on the mirror (see Section \ref{sec;appl}).
\par
In \cite{AFOOO}, with four collaborators, the author of this paper 
constructed a filtered $A_{\infty}$ category which is 
(strictly) unital, cyclic and weakly curvature free
over the Novikov ring $\Lambda^{\mathbb F}_0$\index{Novikov ring}\glsadd{syL8lambda0} over the 
ground ring $\mathbb F$ which is $\C$ or $\R$, together with open-closed and closed-open maps between ambient (co)homology and 
Hochschild (co)homology of this category.
The purpose of this paper is to generalize it to the case of $\mathbb F = \Q$.
\par
Let us start by describing the situation more precisely.
Let $(X,\omega)$  be a compact symplectic manifold and $L = (\tilde L,i_L)$
an immersed Lagrangian submanifold.
(This means that $\tilde L$\glsadd{syL1ltilde} is an $n$ ($= \dim_{\R}X/2$) dimensional compact manifold 
and $i_L$ is an immersion such that $i_L^*\omega = 0$.)
We assume $L$ is self-transversal, has no triple points, and is relatively spin.
Then on the cohomology group $H^*(\tilde L \times_X \tilde L;\Lambda^{\C}_0)$ there exists a
structure of a curved $A_{\infty}$ algebra $\{\frak m_k \mid k=0,1,2,\dots\}$\glsadd{syM7mk}.
\par
An element $b\in H^{\rm odd}(\tilde L \times_X \tilde L;\Lambda^{\C}_0)$ 
is said to be a weak bounding cochain\index{weak bounding cochain}\glsadd{syB1b} if 
\begin{equation}\label{eq1}
\sum_{k=0}^{\infty} \frak m_k(b,\dots,b) = {\rm PO}(b) {\bf e}
\end{equation}
for some ${\rm PO}(b) \in \Lambda^{\C}_+$.\glsadd{syP2po} Here ${\bf e} \in H^0(\tilde L;\Lambda^{\C}_0)$
is the canonical generator, the unit.\glsadd{syE3e}
(The left-hand side of (\ref{eq1}) converges in the $T$-adic topology if 
$b\equiv 0 \mod \Lambda_+$. We explain the general case in Section \ref{sec;defformain}.)
\par
Let $\F \subset \C$ be a finite Galois extension of $\Q$. 
In Section \ref{sec;defformain} we define what it means for a weak bounding cochain to be defined over $\F$.  If $b$ is a weak bounding cochain defined over $\F$ and 
$\sigma \in Gal(\F/\Q)$ is an element of the Galois group, 
we can define a weak bounding cochain $b^{\sigma}$\glsadd{syB1bsigma}, which is obtained from $b$ by applying $\sigma$. 
(See Definition \ref{defn22}.)
\par
We take a finite set $\bf L$\glsadd{syL3l} consisting of pairs $(L,b)$, where $L$ is a relatively spin 
immersed and self-transversal Lagrangian submanifold and $b$ is a weak 
bounding cochain of $L$ which is defined over $\F$. 
We assume that if $(L,b), (L',b') \in {\bf L}$ and $L \ne L'$, then $L$ and $L'$ intersect transversally, and 
their intersection points are not self-intersection points of $L$ or of $L'$. 
We also assume that no three of the Lagrangian submanifolds appearing in ${\bf L}$ have a common point. 
(Equivalently, the union of the Lagrangian submanifolds appearing in ${\bf L}$ is an immersed Lagrangian submanifold 
whose self-intersections are transversal double points. Different elements of ${\bf L}$ may have the same Lagrangian submanifold 
$L$ with different bounding cochains.)
We assume moreover that if $(L,b) 
\in {\bf L}$ and $\sigma \in Gal(\F/\Q)$ then $(L,b^{\sigma}) \in {\bf L}$.
The first main theorem of this paper says that in this situation 
we have a cyclic, strictly unital filtered $A_{\infty}$ category linear over $\Lambda_0^{\F}$
whose set of objects is $\bf L$, together with a semi-linear action of $Gal(\F/\Q)$ 
which is compatible with all the structures.

More precisely we have:

\begin{thm}\label{thm11}
There exists a filtered $A_{\infty}$ category $\mathcal L$ with additional properties\glsadd{syL5l} 
described below.
\begin{enumerate}
\item {\rm (Set of objects)} The set ${\rm Ob}(\mathcal L)$ of its objects is ${\bf L}$.
\item {\rm (Module of morphisms)} The module of morphisms $\mathcal L((L,b),(L',b'))$ 
is the cohomology group
$$
\mathcal L((L,b),(L',b')) = H^*(\tilde L\times_X \tilde L';\Lambda^\F_0).
$$
Here the right-hand side is the singular cohomology with $\Lambda^\F_0$ coefficients.
If the degree one part of $b - b'$ is not $0$ modulo $\Lambda_+$ 
we use appropriate local coefficients (Section \ref{subsec;12local}).
\item{\rm (Structure operations)}
We put
$$
B_k\mathcal L((L,b),(L',b'))
= \bigoplus \bigotimes_{i=1}^k   \mathcal L((L_{i-1},b_{i-1}),(L_{i},b_{i})) 
$$
Here the direct sum is taken over all $k+1$ tuples $((L_i,b_i)\mid {i=0,\dots,k})$ 
of elements of $\bf L$ such that $(L_0,b_0) = (L,b)$ and $(L_k,b_k) = (L',b')$.
Then, for $k=0,1,2,\dots$ there exists
$$
\frak m_k : B_k\mathcal L((L,b),(L',b')) \to \mathcal L((L,b),(L',b'))
$$
which is $\Lambda_0^{\F}$-linear, of shifted degree $1$, and filtration preserving.
\item {\rm ($A_{\infty}$ relation)}
$\{\frak m_k\}$ satisfies the $A_{\infty}$ relation: for ${\bf x} \in B_k\mathcal L((L,b),(L',b'))$,
$$
\sum_{k_1+k_2 = k+1}\sum_c 
(-1)^{\deg' {\bf x}_c^{3;1}}\frak m_{k_1}({\bf x}_c^{3;1}, \frak m_{k_2}({\bf x}_c^{3;2}),{\bf x}_c^{3;3})
= 0.
$$
Here $\deg' x = \deg x - 1$ is the shifted degree (Section \ref{subsec;notdeg}), and we use Sweedler's notation (Section \ref{subsec;notSweedler}).
\item {\rm (Unitality)}
The element ${\bf e}_{(L,b)} \in H^0(\tilde L;\Lambda^\F_0) \subset \mathcal L((L,b),(L,b))$
(the constant function $1$)
is the strict unit, that is, it has the following properties.
\begin{enumerate}
\item
$$
\frak m_2({\bf e},x) = (-1)^{\deg x} \frak m_2(x,{\bf e}) =  x.
$$
\item $\frak m_k(\dots,{\bf e},\dots) = 0$ except in the case of (a).
\end{enumerate}
\item{\rm (Weak unobstructedness)}
There exists ${\rm PO}(L,b) \in \Lambda^\F_+$ such that
$$
\frak m_0(1_{(L,b)}) = {\rm PO}(L,b) {\bf e}_{(L,b)}.
$$
Here 
$1_{(L,b)} = 1 \in B_0\mathcal L((L,b),(L,b)) \cong \Lambda^\F_0$.
\item {\rm (Cyclicity)}
We consider the inner product\glsadd{syxlangle}
$$
\langle \cdot,\cdot \rangle : \mathcal L((L,b),(L',b')) \otimes \mathcal L((L',b'),(L,b)) \to \Lambda^\F_0
$$
defined by 
$$
\langle \alpha,\beta \rangle = (-1)^{\deg\alpha} \int_{\tilde L} \alpha \cup \beta
$$
if $(L,b) = (L',b')$ and $\alpha,\beta\in H(\tilde L;\Lambda^\F_0)$
and is extended to the whole $\mathcal L((L,b),(L',b')) \otimes \mathcal L((L',b'),(L,b))$
(see \cite[Definition 9.33]{AFOOO}). Then we have
\begin{equation}
\langle \frak m_k(x_1,\dots,x_k),x_0 \rangle
= (-1)^* \langle \frak m_k(x_0,x_1,\dots,x_{k-1}),x_k \rangle
\end{equation}
where $* = (\deg x_0+1)(\deg x_1 + \dots + \deg x_k + k)$.
\item{\rm (Galois symmetry 1)}\index{Galois symmetry}\glsadd{syS8sigma}
For $\sigma \in Gal(\F/\Q)$ and $(L_1,b_1), (L_2,b_2)  \in {\bf L}$, 
there exists an isomorphism
$$
\sigma_* : \mathcal L((L_1,b_1), (L_2,b_2)) \to \mathcal L((L_1,b^{\sigma}_1), (L_2,b^{\sigma}_2))
$$
which is $\Lambda^{\Q}_0$-linear and 
$$
\sigma_*(ax) = a^{\sigma}\sigma_*(x)
$$
for $a \in \Lambda^{\F}_0$. Here $a^{\sigma}$ is obtained by applying $\sigma$ to the coefficients of $a$.
Moreover $(\sigma\circ\sigma')_* = \sigma_*\circ\sigma'_*$ for $\sigma,\sigma' \in Gal(\F/\Q)$.
\item{\rm (Galois symmetry 2)}
The following diagram commutes.
\begin{equation}
  \xymatrix{ 
  &B_k\mathcal L((L_1,b_1),(L_2,b_2)) \ar[d]^{\sigma_*^{\otimes {k}}} \ar[r]^{\frak m_k}  & \mathcal L((L_1,b_1),(L_2,b_2)) \ar[d]^{\sigma_*} \\
&B_k\mathcal L((L_1,b^{\sigma}_1),(L_2,b^{\sigma}_2)) \ar[r]^{\frak m_k} & \mathcal L((L_1,b^{\sigma}_1),(L_2,b^{\sigma}_2)). 
}
\end{equation}
Moreover $\sigma_*({\bf e}_{(L,b)}) = {\bf e}_{(L,b^{\sigma})}$ and 
$\langle \sigma_*(x),\sigma_*(y)\rangle = \sigma(\langle x,y\rangle)$.
\end{enumerate}
\end{thm}

We next discuss the open-closed and closed-open maps.
For this purpose we consider Hochschild homology and cohomology.
We consider the Hochschild chain complex\glsadd{syC1ch1}
$$
CH_*(\mathcal L,\mathcal L)
:=\bigoplus_{(L_0,b_0), (L_1,b_1) \in {\bf L}^{2}}\widehat{\bigoplus_{k}} \mathcal L((L_0,b_0),(L_1,b_1))  \otimes_{\Lambda_0^\F} 
B_k\mathcal L((L_1,b_1),(L_0,b_0)) 
$$ 
Here $\widehat{\bigoplus}$ denotes the completion with respect to the energy filtration\index{energy filtration}.
This is a graded $\Lambda_0^\F$-module. The Hochschild boundary defines an operator $\delta_H$\glsadd{syD8delta} of 
degree $1$ such that $\delta_H \circ \delta_H = 0$.
The Galois group $Gal(\F/\Q)$ acts on $CH_*(\mathcal L,\mathcal L)$ by 
$\sigma_*(x_0\otimes x_1\otimes \dots \otimes x_k) = \sigma_*(x_0)\otimes \sigma_*(x_1)\otimes \dots \otimes \sigma_*(x_k)$, 
using Theorem \ref{thm11} (8). We have
$
\sigma_*(ax) = a^{\sigma}\sigma_*(x)
$ and $\sigma_*$ commutes with $\delta_H$ by Theorem \ref{thm11} (9).
We put
$$
CH_*(\mathcal L,\mathcal L;\Lambda^{\Q}_0) := \{ x \in CH_*(\mathcal L,\mathcal L) \mid \forall \sigma \in Gal(\F/\Q) ,\,\,\,\sigma_*(x) = x\}.
$$
$\delta_H$ induces a boundary operator on it.
By Galois descent (Speiser's lemma, see \cite[Lemma 2.3.8]{GilleSzamuely}) we have an isomorphism
$$
CH_*(\mathcal L,\mathcal L;\Lambda^{\Q}_0) \otimes_{\Q} \F \cong CH_*(\mathcal L,\mathcal L)
$$
as $\Lambda^{\F}_0$-linear chain complexes.
\par
There is a similar story for Hochschild cohomology.
We consider the Hochschild cochain complex\glsadd{syC1ch2}
$$
\begin{aligned}
CH^*(\mathcal L,\mathcal L)
:={}&\bigoplus_{(L_0,b_0),(L_1,b_1) \in {\bf L}^{2}}\prod_{k} \\
&Hom_{\Lambda_0^\F}(B_k\mathcal L((L_0,b_0),(L_1,b_1)),\mathcal L((L_0,b_0),(L_1,b_1))) 
\end{aligned}
$$ 
It is a graded $\Lambda_0^\F$-module on which the Galois group $Gal(\F/\Q)$ acts by 
$\sigma_*(\varphi) = \sigma_* \circ \varphi \circ (\sigma_*^{-1})^{\otimes k}$.
The fixed point set $CH^*(\mathcal L,\mathcal L;\Lambda^{\Q}_0)$ is a $\Lambda^{\Q}_0$-module 
which is preserved by the Hochschild coboundary $\delta^H$, and 
$$
CH^*(\mathcal L,\mathcal L;\Lambda^{\Q}_0) \otimes_{\Q} \F \cong CH^*(\mathcal L,\mathcal L).
$$
The basic properties of the closed-open map $\frak q$ are as follows.
\begin{thm}\label{theorem12}
There exists a closed-open map:\glsadd{syQ7q}
$$
\frak q: E(H^*(X;\Lambda^{\Q}_{0})[2]) \to CH^*(\mathcal L,\mathcal L;\Lambda^{\Q}_0)$$
which is a chain map of degree $0$ where the boundary operator of $H^*(X;\Lambda^{\Q}_{0})$
is $0$ and the boundary operator of  $CH^*(\mathcal L,\mathcal L;\Lambda^{\Q}_0)$ is $\delta^H$.
Moreover it has the following properties.
\begin{enumerate}
\item{\rm ($L_{\infty}$ property)} For each $\text{\bf x} \in B_{k}\mathcal L$,
$\text{\bf y} \in E_{\ell}(H(X;\Lambda^{\Q}_0)[2])$,
\begin{equation}\label{qmaineq}
0 =
\sum_{c_1,c_2}
(-1)^*
\frak q(\text{\bf y}^{2;1}_{c_1};
\text{\bf x}^{3;1}_{c_2} \otimes
\frak q(\text{\bf y}^{2;2}_{c_1};\text{\bf x}^{3;2}_{c_2})
\otimes \text{\bf x}^{3;3}_{c_2}).
\end{equation}
Here we use Sweedler's notation (Section \ref{subsec;notSweedler}).
$B_{k}$ is the $k$-th tensor power and $E_{\ell}$ is the $\ell$-th symmetric tensor power (Section \ref{subsec;notBE}).
$
* = \deg'\text{\bf x}^{3;1}_{c_2} +
\deg'\text{\bf x}^{3;1}_{c_2} \deg \text{\bf y}^{2;2}_{c_1}
+\deg \text{\bf y}^{2;1}_{c_1}.
$
This relation means that $\frak q$ is an $L_{\infty}$
homomorphism. Here the $L_{\infty}$ structure of the domain is $0$ and the 
$L_{\infty}$ structure of the target is the Gerstenhaber bracket.
\item{\rm (Ring homomorphism)}  On cohomology $\frak q$ induces a unital ring homomorphism 
$$
HQ(X;\Lambda^{\Q}_0) \to HH^*(\mathcal L,\mathcal L;\Lambda^{\Q}_0),
$$
where the left-hand side has the quantum cup product and the right-hand side 
has the product of Hochschild cohomology. (See \cite[Subsection 4.7]{AFOOO}.)
\item{\rm (Relation between $\frak q$ and $\frak m$.)} If $1_X \in E_0(H(X;\Lambda^{\Q}_0)[2])$ and $\text{\bf x} \in B_k\mathcal L$ then
\begin{equation}\label{qism}
\frak q(1_X;\text{\bf x}) = \frak m(\text{\bf x}).
\end{equation}
Here the right-hand side is the structure operation of $\mathcal L$ in Theorem \ref{thm11}.
\item {\rm (Unitality)} Let $\text{\bf e}_{(L,b)}$ be the unit. 
Let $\text{\bf x} = \text{\bf x}_1 \otimes \text{\bf e}_{(L,b)} \otimes \text{\bf x}_2
\in B_k\mathcal L$. Then
\begin{equation}\label{unital}
\frak q(\text{\bf y};\text{\bf x}) = 0
\end{equation}
except in the following case:
\begin{equation}\label{unital2}
\frak q(1_X;\text{\bf e}_{(L,b)} \otimes x) =
(-1)^{\deg x}\frak q(1_X;x \otimes \text{\bf e}_{(L,b)}) = x,
\end{equation}
where $x \in B_1\mathcal L$.
Note that $1_X$ is in $E_0(H(X;\Lambda^{\Q}_0)[2])$.
We remark that $\text{\bf e}_{(L,b)}$ is not invariant under the $Gal(\F/\Q)$ action unless $b^{\sigma} = b$, 
since $b$ may not be defined over $\Q$. However $\frak q(\text{\bf y})$ is an element of 
$CH^*(\mathcal L,\mathcal L;\Lambda^{\Q}_0) \subset CH^*(\mathcal L,\mathcal L)$, so it can be evaluated on 
any element of $B_k\mathcal L$.
\end{enumerate}
\end{thm}
\begin{conj}\label{conj13}
The closed-open map $\frak q$ in Theorem \ref{theorem12} is a morphism of algebras over the framed little disk operad, 
defined over $\Q$.
\end{conj}
The basic properties of the open-closed map $\frak p$ are as follows.

\begin{thm}\label{themp}
There exists an open-closed map\index{open-closed map}\glsadd{syP7p} 
$$
{\frak p} :  CH_*(\mathcal L,\mathcal L;\Lambda^{\Q}_0) \to H_*(X;\Lambda^{\Q}_0)
$$
which is a chain map, where the boundary operator of the domain is $\delta_H$ and that of 
the codomain is $0$.
This map has the following properties.
Here and hereafter we extend $\frak p$ to $CH_*(\mathcal L,\mathcal L)$ by $\Lambda^{\F}_0$-linearity.
\begin{enumerate}
\item {\rm ($L_{\infty}$ property.)}
It is the linear part (the component with no input from $E(H(X;\Lambda_0)[2])$) of an $L_{\infty}$ module homomorphism over the $L_{\infty}$ 
homomorphism $\frak q$ of Theorem \ref{theorem12} (1).
\item {\rm (Module property.)}
On homology, it induces a module homomorphism over the ring homomorphism in Theorem \ref{theorem12} (2).
\item {\rm (Classical part)}
The restriction of $\frak p$
to $\mathcal L((L,b),(L,b))$
 satisfies
$$
[{\frak p}(x)] \equiv i_{L*}(x)  \mod \Lambda_+^\F.
$$
Here $x \in  H^*(\tilde L;\Lambda_0^\F) \subseteq  H^*(\tilde L\times_X \tilde L ;\Lambda_0^\F) = \mathcal L((L,b),(L,b))$,
which we identify with $H_*(\tilde L;\Lambda_0^\F)$ by Poincar\'e duality,
and $i_{L*}$ is the map induced by $i_L : \tilde L \to X$ on homology.
We assume here that the components of $b$ of degree at least $3$ have positive energy, that is, $b_+ \in H^{\rm odd}(\tilde L\times_X\tilde L;\Lambda^{\F}_+)$ in the notation of Section \ref{sec;defformain}. 
For general $b$ we have $[\frak p({\bf e}_{(L,b)})] \equiv i_{L*}[\tilde L] \mod \Lambda_+^\F$ (see Remark \ref{rem18classical}).
\item {\rm (Unitality)}
${\frak p}(x_0\otimes {\bf x}) = 0$
if ${\bf x} = {\bf x}_1 \otimes {\bf e} \otimes {\bf x}_2$.
\item{\rm (Cyclic symmetry)}
$$
{\frak p}(x_0\otimes x_1 \otimes \dots \otimes x_k) = (-1)^{\maltese} {\frak p}(x_k \otimes x_0\otimes \dots \otimes x_{k-1})
$$
with $\maltese = \deg'x_k (\deg'x_0 + \dots + \deg' x_{k-1})$.
\item{\rm (Boundary Shrinking Anomaly)}
We have an equality:
\begin{equation}\label{eq1533}
\frak p(\frak m_0(1_{(L,b)})) + GW_{1,X}(i_*([\tilde L])) = 0. 
\end{equation}
Here $GW_{1,X}: H_*(X;\Lambda_0^\Q) \to H_*(X;\Lambda_0^\Q)$ is defined by
$$
\langle GW_{1,X}(x),y\rangle_{\text{\rm PD}_X} = GW_X(x,y) \in \Lambda_0^\Q,
$$
where $GW_X$ on the right-hand side is the genus zero two point Gromov-Witten invariant 
$H_*(X;\Lambda_0^\Q)^{\otimes 2} \to \Lambda_0^\Q$ (the sum $\sum_{\alpha\ne 0}T^{\omega(\alpha)}GW_{2,\alpha}$ over the nonzero classes $\alpha \in H_2(X;\Z)$) and $\langle \cdot \rangle_{\text{\rm PD}_X}$
is the Poincar\'e duality pairing.
\item{\rm (Duality between $\frak p$ and $\frak q$)}
For $g \in H_*(X;\Lambda_0^\Q)$ and ${\bf h} \in HH_*(\mathcal L,\mathcal L;\Lambda^{\Q}_0)$\glsadd{syH1hh}
we have
\begin{equation}
\langle
\widehat{\frak q}(g),\text{\bf h}
\rangle
=
(-1)^{\deg g}\langle
g,{\frak p}(\text{\bf h})
\rangle_{\text{\rm PD}_X}.
\end{equation}
Here $\langle \cdot \rangle$ on the left-hand side is the pairing between 
Hochschild cohomology and Hochschild homology. 
\end{enumerate}
\end{thm}

In \cite{AFOOO} a bilinear form on Hochschild homology is defined. 
In our situation, where the ground ring is $\Q$, we have
\begin{equation}
Z : CH_*(\mathcal L,\mathcal L;\Lambda^{\Q}_0) \otimes 
CH_*(\mathcal L,\mathcal L;\Lambda^{\Q}_0) \to \Lambda^{\Q}_0
\end{equation}
Its properties generalize to our situation.
As in \cite[Definition 27.1]{AFOOO} we also consider Connes' operator 
$$
B : CH_*(\mathcal L,\mathcal L;\Lambda^{\Q}_0) \to CH_*(\mathcal L,\mathcal L;\Lambda^{\Q}_0).
$$

\begin{thm}\label{thm14}
$Z$ has the following properties.  Here ${\bf x},{\bf y} \in CH_*(\mathcal L,\mathcal L;\Lambda^{\Q}_0)$.
\begin{enumerate}
\item{\rm (Compatibility with boundary operators)} 
$$
\aligned
&Z(\delta_H({\bf x}),{\bf y}) + (-1)^{\deg'{\bf x}}Z({\bf x},\delta_H({\bf y})) = 0. \\
&Z(B({\bf x}),{\bf y}) + (-1)^{\deg'{\bf x}}Z({\bf x},B({\bf y})) = 0.
\endaligned
$$
\item{\rm (Cardy relation)}\index{Cardy relation} 
$$
\langle \frak p({\bf x}), \frak p({\bf y}) \rangle_{\text{\rm PD}_X}
= (-1)^{n(n-1)/2} Z({\bf x},{\bf y}).
$$
\item {\rm (Compatibility between $B$ and $\frak p$)} 
$$
\frak p \circ B = 0.
$$
\end{enumerate}
\end{thm}
In many cases the closed-open and open-closed maps are isomorphisms after inverting $T$, that is, over the Novikov field 
$\Lambda^{\Q}$. (See \cite{AFOOO}, \cite{Ganatra16}, and also Theorem \ref{thm6toric}.)
By Theorems \ref{theorem12} and \ref{themp}, such isomorphisms are then defined over $\Q$.
\par
The following is the $\F$ and $\Q$ version of \cite[Theorem 1.14]{AFOOO}.
\begin{thm}\label{thm1iso}
In the situation of Theorem \ref{thm11}, assume that $\frak p : HH_*(\mathcal L,\mathcal L;\Lambda^{\F}) \to H(X;\Lambda^{\F})$ hits the unit. 
Then $\frak p$ and $\frak q : H(X;\Lambda^{\F}) \to HH^*(\mathcal L,\mathcal L;\Lambda^{\F})$ are isomorphisms. 
Moreover their restrictions $HH_*(\mathcal L,\mathcal L;\Lambda^{\Q}) \to H(X;\Lambda^{\Q})$ and $H(X;\Lambda^{\Q}) \to HH^*(\mathcal L,\mathcal L;\Lambda^{\Q})$ to the $Gal(\F/\Q)$-invariant parts are isomorphisms.
\end{thm}
The proof is the same as that of \cite[Theorem 1.14]{AFOOO} (\cite[Section 25]{AFOOO}), using Theorems \ref{themp}, \ref{theorem12} and \ref{thm14} in place of the corresponding results of \cite{AFOOO}; 
the last statement follows since $\frak p$ and $\frak q$ commute with the action of $Gal(\F/\Q)$.
\par
We 
can also generalize the split generation criterion\index{split generation} of \cite{AFOOO} to the $\F$ coefficient version.
\begin{thm}\label{thm15}
In the situation of Theorem \ref{thm11} assume that $\frak p$ hits the unit (so that $\frak p$ and $\frak q$ are isomorphisms by Theorem \ref{thm1iso}).
Suppose that $(U,b_U)$ is a pair of a relatively spin self-transversal immersed Lagrangian submanifold and a weak bounding cochain of it 
such that its Floer cohomology over $\Lambda^{\C}$ is nonzero.  We also assume that $b_U$ is defined over $\F$.
We take ${\bf L}_+ = {\bf L} \cup \{(U,b_U^{\sigma}) \mid \sigma \in Gal(\F/\Q)\}$ and let $\mathcal L_+$ be the filtered $A_{\infty}$ 
category over $\Lambda^{\F}_0$ obtained by Theorem \ref{thm11}.
\par
Then the inclusion $\mathcal L \to \mathcal L_+$ becomes an equivalence over $\Lambda^{\F}$ after taking split closure.
\end{thm}

Theorems \ref{thm11}, \ref{theorem12}, \ref{themp}, \ref{thm14}, \ref{thm1iso} and \ref{thm15} also hold in the presence of a bulk deformation 
$\frak b \in H^{\rm even}(X;\Lambda_0^{\C})$, provided that $\frak b$ is defined over a field $\F_1$ containing $\Q$ 
(Definition \ref{defn24}) and the bounding cochains are defined over a finite Galois extension $\F_2$ of $\F_1$. 
In this case $\Q$ and $\F$ are replaced by $\F_1$ and $\F_2$, respectively. See Theorem \ref{thm25}, which is proved in Subsection \ref{subsec;20split}.
\par
The results of this paper were proved in \cite{AFOOO} in the case when the ground field is $\R$ or $\C$. 
The new point of this paper is that 
we can take the ground field to be $\Q$ (or any field of characteristic $0$).
The method of the proof is also mostly the same as in \cite{AFOOO}. However, we need 
various new arguments to work over $\Q$. In particular, the de Rham model 
which was used in \cite{AFOOO} is not used in this paper. 
The main technical point of this paper is how to achieve appropriate 
transversality (together with the symmetries) without using the de Rham model.
\par
In Section \ref{sec;appl} we discuss an application to mirror symmetry: 
homological mirror symmetry over $\Q$ identifies the rational structure $H^*(X;\Q)$ with the rational structure 
of $\bigoplus H^q(Y,\Omega^p)$ coming from the algebraic structure of the mirror $Y$ 
(Proposition \ref{prop61}), and we compare it with the $\widehat{\Gamma}$-conjecture.
\par
In Section \ref{sec;anogalois} we extend the Galois symmetry so that it includes the automorphism 
$T^{\lambda} \mapsto \exp(2\pi\sqrt{-1}\lambda)T^{\lambda}$ of the Novikov field, combined with the twist by the holonomy of the prequantum bundle. 
For $m$-rational Lagrangian submanifolds this gives the combined Galois symmetry $\Z_m\rtimes Gal(\F/\Q)$\index{combined Galois symmetry}\glsadd{syZ4zm}.
In Subsection \ref{subsec;5superheavy} we give an application of this construction: {\it any} Lagrangian submanifold of $\C\P^n$ with nontrivial Floer cohomology 
is superheavy, and the spectral quasi-states associated to the idempotents of $QH(\C\P^n)$ coincide (Theorem \ref{thm5superheavy}).
As a by-product we obtain the following result, which is proved in Subsection \ref{subsec;5superheavy} by combining the automorphism above 
(with a real parameter) with the grading.
\begin{thm}\label{thm;intromonotone}
Let $L \subset \C\P^n$ be a compact Lagrangian submanifold homotopy equivalent to $T^n$. Suppose that $L$ is nontrivial in Floer theory over $\Lambda^{\C}$, that is, 
there exists a weak bounding cochain $b \in H^{\rm odd}(L;\Lambda_0^{\C})$ of $L$ such that $HF((L,b),(L,b);\Lambda^{\C}) \ne 0$.
Then $L$ is monotone.
\end{thm}
The same conclusion (together with the superheaviness above) can be proved when $\C\P^n$ is replaced by the monotone one point blow up of $\C\P^2$ (with $T^n$ replaced by $T^2$), by the Grassmannian $Gr(2,p)$ for an odd prime $p$ (with $T^n$ replaced by $T^{2(p-2)}$), or by some of the three dimensional monotone toric manifolds, for example the blow up of $\C\P^3$ at a point and $\mathbb P_{\C\P^2}(\mathcal O\oplus\mathcal O(2))$ (Propositions \ref{prop6F1}, \ref{prop23super} and \ref{prop24super}). In these cases the proof of the monotonicity does not use the rational structure, while the proof of the coincidence of the quasi-states (and hence of the superheaviness with respect to all of them) uses the Galois symmetry over $\Q$ in an essential way.
\par
We remark on the history of cyclic symmetry. The filtered $A_{\infty}$ structures constructed in \cite{fooo09}, \cite{fooo092} 
are not cyclic. For a single embedded Lagrangian submanifold cyclic symmetry was proved in \cite{fukaya:cyc}, and in general 
(over $\R$) in \cite{AFOOO}. To realize strict unitality and cyclic symmetry (and, in this paper, the Galois symmetry) at the same time 
is one of the most delicate parts of the construction.

\subsection*{Acknowledgments}
The author would like to thank Hiroshi Ohta and Kaoru Ono for helpful discussions.
He is especially grateful to Kaoru Ono, who explained to him the argument which uses 
the Galois symmetry to show that the spectral quasi-states coincide 
(Theorem \ref{thm5superheavy} (2) and Remark \ref{rem5superheavy}).
\par
The author started the research related to this paper around 2024. 
The main theorems of this paper, their applications and the ideas of their proofs were presented by the author at conferences in Kyoto (June 2026), 
in Beijing (early August 2026) and in Augsburg (late August 2026, online). The author thanks the organizers of these conferences for giving him the opportunity to present them.

\subsection*{Disclosure of the use of AI}
In November 2026 the author began to use an AI system (Claude, developed by Anthropic) to complete this paper. 
Following the author's plan, the AI wrote many sections of the paper and produced the \TeX\ file. It also made nontrivial mathematical contributions. 
On the other hand, the main theorems of this paper are the same as those presented at the conferences above, and the outline of their proofs has not changed. 
The main mathematical contributions of the AI are the following.
\begin{enumerate}
\item 
The author's original idea for the proof of the unitality in Section \ref{sec;unit} was to follow the proof in \cite{AFOOO}. The AI found that there is a problem with this approach (Subsection \ref{subsec;unitoutline} (1)), 
and proposed an algebraic method based on obstruction theory. The AI also found that with this method a part of the original statement cannot be proved 
(Subsection \ref{subsec;unitoutline} (4)). This is a conceptually important observation: the existence of a structure which is cyclic and unital at the homology level 
does not imply, by general algebra alone, the existence of one which is cyclic and strictly unital at the chain level. 
To resolve this, the author proposed to use the existence of such a structure over $\R$ by \cite{AFOOO}, together with the fact that obstructions over $\Q$ vanish if they vanish over $\R$; 
the AI completed the proof along this line.
The analysis, by the virtual dimension, of the cases in which the constant $2k$-gons at the intersection points (or the self-intersection points) contribute (Lemma \ref{lem;unitclassical} (3)) is also due to the AI.
\item 
The AI wrote the proof of the unitality in Subsection \ref{subsec;17unit} in the same way. In the course of it, it found that this proof does not work in the presence of the inputs of odd degree cohomology classes of $X$, 
so that it is not known whether the closed-open map can be made cyclic and unital in general (Subsection \ref{subsec;17unitcyc}).
\item 
The homological algebra in Section \ref{sec;homologicalalgebra} was written by the AI, referring to similar expositions in \cite{fooo09} and elsewhere. 
The equivalence between unipotent homotopy equivalences and the existence of pseudo-isotopies (Proposition \ref{prop1320}) is due to the AI, 
and the AI gave a new proof of the transitivity of the existence of pseudo-isotopies (Theorem \ref{thm1321}), different from the original one in \cite{fooo09}.
\item 
The idea of using random perturbations (Section \ref{sec;selfglue}), so that the counts of the time-ordered products are given by the probabilities of the time orderings and hence are rational numbers, is the author's. 
The AI computed these probabilities by the hook length formula (Subsection \ref{subsec;16general}), and found that the change of the structure across a wall is given by $\exp(\widehat{\frak c})$, 
where $\frak c$ is the count of the moduli spaces which are exceptionally nonempty at the wall: the coefficient $e(T)/m!$ of a tree in $\exp(\widehat{\frak c})$ coincides with the probability of the corresponding time ordering (Proposition \ref{prop17wall}).
\item 
The examples in Sections \ref{sec;further} and \ref{sec;toric3} were computed by the AI, following the author's suggestion to compute such examples.
\item 
The first drafts of Sections \ref{sec;appl}, \ref{sec;rational} and \ref{sec;anogalois} were written by the AI, using the slides of the author's talks mentioned above, 
and were brought to the present form through discussions with the author. 
Theorem \ref{thm5superheavy}, Proposition \ref{prop5torus} and Proposition \ref{prop6F1}, among others, were formulated and proved by the AI, in response to the author's requests asking whether such results could be obtained.
\item 
In the final revision, the AI analyzed the obstruction to the relative strictification (Proposition \ref{prop22relabel}), whose possibility was pointed out by the author, 
and its relation to the ambiguity of the strictification for $n$ odd (Subsection \ref{subsec;22ambig}); it also simplified the Galois descent argument in the proof of Proposition \ref{prop64}.
\end{enumerate}
Besides these, there are numerous contributions of the AI to the details of the proofs throughout the paper, which we do not list individually.
\par
Almost all of the English text and the \TeX\ file of this paper were written by the AI. The author has read and checked all of it, proposed improvements and found some errors, and takes full responsibility for the correctness of the paper.

\section{Notations}
\label{sec;not}

We collect the notations and conventions used throughout the paper, following \cite[Subsections 2.6 and 2.7]{AFOOO}.

\subsection{Degrees and shifted degrees}
\label{subsec;notdeg}

For a graded module $C$ we denote by $C[1]$ the degree shift\glsadd{syC1c1}, $C[1]^d = C^{d+1}$. 
For a homogeneous element $x \in C$ we write $\deg x$ for its degree in $C$, and 
$$
\deg' x = \deg x - 1
$$
for its degree in $C[1]$, which we call\glsadd{syD2deg} the {\it shifted degree}\index{shifted degree}. 
All the signs in the $A_{\infty}$ relations and in the cyclic symmetry are written in terms of the shifted degrees, by the Koszul rule: 
moving $x$ across $y$ gives the sign $(-1)^{\deg' x\deg' y}$. 
The structure operations $\frak m_k$ have shifted degree $1$, the $A_{\infty}$ functors and the coderivations $\frak c$ of pseudo-isotopies have shifted degree $0$. 
For the cohomology of a manifold, $\deg$ is the cohomological degree; for the switching components (points) it is the degree defined by the Maslov index 
as in \cite{AkahoJoyce}. 
The inner product of Theorem \ref{thm11} (7) is $\langle\alpha,\beta\rangle = (-1)^{\deg\alpha}\int_{\tilde L}\alpha\cup\beta$ on the diagonal components, 
and it satisfies $\langle x,y\rangle = (-1)^{\deg'x\deg'y+1}\langle y,x\rangle$.

\subsection{Tensor and symmetric powers}
\label{subsec;notBE}

For a graded module $C$ we put\glsadd{syB1bkc} 
$$
B_kC = \underbrace{C[1]\otimes\dots\otimes C[1]}_{k}, \qquad BC = \widehat{\bigoplus_{k\ge 0}} B_kC,
$$
where $B_0C$ is the ground ring and $\widehat{\bigoplus}$ is the completion with respect to the energy filtration. 
For a filtered $A_{\infty}$ category $\mathcal C$ we put 
$B_k\mathcal C(c,c') = \bigoplus\mathcal C(c_0,c_1)[1]\otimes\dots\otimes\mathcal C(c_{k-1},c_k)[1]$, 
where the sum is over the sequences $c = c_0,c_1,\dots,c_k = c'$ of objects. 
$BC$ is a coalgebra with the deconcatenation coproduct 
$\Delta(x_1\otimes\dots\otimes x_k) = \sum_{i=0}^{k}(x_1\otimes\dots\otimes x_i)\otimes(x_{i+1}\otimes\dots\otimes x_k)$. 
\par
The symmetric group $\frak S_{\ell}$ acts on $B_{\ell}C$ by permuting the factors with the Koszul signs with respect to the shifted degrees. 
We denote by $E_{\ell}C$ the quotient\glsadd{syE1elc} of $B_{\ell}C$ by this action (the $\ell$-th symmetric tensor power of $C[1]$), and put $EC = \widehat{\bigoplus}_{\ell} E_{\ell}C$. 
$EC$ is a coalgebra with the coproduct $\Delta([x_1\otimes\dots\otimes x_\ell]) = \sum \pm [x_{i_1}\otimes\dots\otimes x_{i_a}]\otimes[x_{j_1}\otimes\dots\otimes x_{j_b}]$, 
where the sum is over the shuffles $\{i_1<\dots<i_a\}\sqcup\{j_1<\dots<j_b\} = \{1,\dots,\ell\}$ and $\pm$ is the Koszul sign. (In this paper the signs written as $\pm$, or not written, are determined by the Koszul rule; the way to determine them is explained at the beginning of Subsection \ref{subsec;21orient}.) 
We use $E(H^*(X;\Lambda_0)[2])$ in Theorem \ref{theorem12}, where the shift $[2]$ makes the even degree classes of shifted degree odd in $C[1]$, 
following \cite{AFOOO}.

\subsection{Sweedler's notation}
\label{subsec;notSweedler}

For ${\bf x} \in BC$ we write the iterated coproduct\glsadd{syX3x} $\Delta^{n-1} : BC \to (BC)^{\otimes n}$ as 
$$
\Delta^{n-1}({\bf x}) = \sum_c {\bf x}^{n;1}_c\otimes\dots\otimes{\bf x}^{n;n}_c,
$$
where $c$ runs over an index set (in the case of $BC$, over the ways of cutting ${\bf x}$ into $n$ consecutive pieces). 
For example the $A_{\infty}$ relation in Theorem \ref{thm11} (4) reads
$\sum_c(-1)^{\deg'{\bf x}^{3;1}_c}\frak m({\bf x}^{3;1}_c,\frak m({\bf x}^{3;2}_c),{\bf x}^{3;3}_c) = 0$. 
We use the same notation for $EC$, with the shuffle coproduct; for example ${\bf y}^{2;1}_{c}\otimes{\bf y}^{2;2}_c$ in (\ref{qmaineq}).
\par
For a Hochschild chain ${\bf x} = x_0\otimes x_1\otimes\dots\otimes x_k$ we also use the cyclic version of the coproduct (\cite[(20.2)]{AFOOO}),
which cuts the cyclic word ${\bf x}$ into two cyclically consecutive blocks:
\begin{align*}
\Delta_H({\bf x}) &= \sum_{0 \le i \le j \le k}(-1)^{*}(x_{j+1}\otimes\dots\otimes x_k\otimes x_0\otimes\dots\otimes x_i)\otimes(x_{i+1}\otimes\dots\otimes x_j) \\
&= \sum_c(-1)^{*}{\bf x}^{(H;2;1)}_c\otimes{\bf x}^{(H;2;2)}_c,
\end{align*}
where $* = (\deg'x_{j+1}+\dots+\deg'x_k)(\deg'x_0+\dots+\deg'x_j)$ is the Koszul sign of the cyclic rotation.\glsadd{syX3xH}
Thus ${\bf x}^{(H;2;1)}_c$ is the block containing $x_0$, and ${\bf x}^{(H;2;2)}_c$ is the complementary block, which may be empty ($i = j$).
This is used in the definition of the pairing $Z$, (\ref{form19Z}).

\mychapter{1}{Applications and perspectives}

\section{Field of definition of bounding cochain}
\label{sec;defformain}

In the previous section we stated our main theorems using some notions whose definitions were postponed. We define them in this section.
We first define the notion of a bounding cochain $b$ being defined over a field $\F \supseteq \Q$.
To avoid circular arguments, we first clarify the starting point.
In \cite{fooo09}, \cite{fooo092} we defined a structure of a filtered $A_{\infty}$ algebra over $\Q$ 
on $H^*(L;\Lambda_0^{\Q})$ for any relatively spin embedded Lagrangian 
submanifold.  By \cite{AkahoJoyce} it is generalized to the case when $L = (\tilde L,i_L)$
is immersed. 
(They use the singular chain complex. The method 
presented in later sections might simplify the proof.)
\par
Note that the constructions of \cite{fooo09}, \cite{fooo092} and \cite{AkahoJoyce} do not give 
{\it cyclic} $A_{\infty}$ algebras. However, the notion of bounding cochain 
does not use cyclic symmetry.
We now formulate what it means for a bounding cochain to be 
defined over $\F$.
\par
We first recall that the structure operations are decomposed according to the 
homology classes $\beta$ of the polygons:
\begin{equation}\label{form21}
\frak m_k = \sum_{\beta} T^{\omega(\beta)} \frak m_{k,\beta},
\end{equation}
where $\frak m_{k,\beta}$ is defined over $\Q$, that is, 
$\frak m_{k,\beta}$ maps $B_kH^*(\tilde L \times_X \tilde L;\Q)$ to $H^*(\tilde L \times_X \tilde L;\Q)$.
\par
Let 
$
b \in H^{\rm odd}(\tilde L \times_X \tilde L;\Lambda^{\C}_0)$.
Note that $H^*(\tilde L;\C)$ is a direct summand of $H^*(\tilde L \times_X \tilde L;\C)$ 
corresponding to the diagonal component\index{diagonal component} $\tilde L \subset \tilde L \times_X \tilde L$.
The other components of $\tilde L \times_X \tilde L$ (the switching components)\index{switching component} are points.
We decompose 
$$
b = b_{1,0} + b_+
$$
where $b_{1,0} \in H^{1}(\tilde L;\C)$
and 
$$
b_+ \in  H^{1}(\tilde L \times_X \tilde L;\Lambda_+^{\C})
\oplus \bigoplus_{k\in\Z_{+}} H^{2k+1}(\tilde L \times_X \tilde L;\Lambda^{\C}_0).
$$
Here we assume, as in Section \ref{sec;intro}, that the degree one part of $b$ supported on the switching components 
is zero modulo $\Lambda_+$. This is the standard assumption (compare \cite[Definition 7.14 (1)]{AFOOO}, where the degree one part without $T$ is a closed one form on $L$).
Here and hereafter ${\rm bet}_k$ denotes the $k$-th Betti number.\glsadd{syB2bet} 
We choose a basis $e_i$ ($i=1,\dots,{\rm bet}_1$) of $H^{1}(\tilde L;\Z)/{\rm Torsion}$
and write $b_{1,0} = \sum x_i e_i$. We put $y_i = e^{x_i} \in \C^*$.
\begin{defn}\label{defn21}\index{defined over $\F$!weak bounding cochain}
For a field $\F \subset \C$ containing $\Q$ we say that $b$ is defined over $\F$ if the following 
two conditions are satisfied.
\begin{enumerate}
\item $y_i = e^{x_i} \in \F^*$ for $i=1,\dots,{\rm bet}_1$.
\item 
$$
b_+ \in  H^{1}(\tilde L \times_X \tilde L;\Lambda_+^{\F})
\oplus \bigoplus_{k\in\Z_{+}} H^{2k+1}(\tilde L \times_X \tilde L;\Lambda^{\F}_0).
$$
\end{enumerate}
\end{defn}
\begin{rem}\label{rem22}
Condition (1) is independent of the choice of the basis $\{e_i\}$, since two such bases are related by 
a matrix in $GL({\rm bet}_1;\Z)$, so that the corresponding $y_i$'s are related by products of integral powers.
Condition (1) says that the holonomy of the flat $\C^*$ local system\index{local system} 
$$
\rho_{b} : H_1(\tilde L;\Z) \to \C^*, \qquad \rho_{b}(\gamma) = \exp(b_{1,0}\cap \gamma)
$$
takes values in $\F^*$.
Note that $b_{1,0}$ is determined by $\rho_b$ only up to $2\pi\sqrt{-1}H^1(\tilde L;\Z)$. This ambiguity 
does not affect the deformed operations (\ref{form2525}) below.
\end{rem}
For $\sigma \in Gal(\F/\Q)$ we define $b^{\sigma}$ as follows.
\begin{defn}\label{defn22}\index{Galois action!on weak bounding cochains}
Let $b$ be defined over $\F$ and $\sigma \in Gal(\F/\Q)$.
Let $b' = b'_{1,0} + b'_+$, $b'_{1,0} = \sum x'_i e_i$ and $y'_i = e^{x'_i}$.
We say $b' = b^{\sigma}$ if $y'_i = \sigma(y_i)$ and
$b'_+ = \sigma(b_+)$. Here $\sigma(b_+)$ is obtained by applying $\sigma$ to the coefficients 
with respect to a $\Q$ basis of $H^*(\tilde L \times_X \tilde L;\Q)$.
\end{defn}
By Remark \ref{rem22}, $b^{\sigma}$ is well-defined up to $2\pi\sqrt{-1}H^1(\tilde L;\Z)$, which does not 
affect the constructions below.
\par
We also need the notion of gauge equivalence.

\begin{defn}\label{defn2gauge}
\begin{enumerate}
\item 
Two weak bounding cochains $b, b'$ of $L$ (with coefficients in $\Lambda_0^{\C}$) are said to be {\it gauge equivalent}\index{gauge equivalence} if 
they are gauge equivalent in the sense of \cite{fooo09}, that is, if there exist families $b(t)$ and $c(t)$ such that 
$b(0) = b$, $b(1) = b'$, and $\frac{d}{dt}b(t) = \frak m_1^{b(t)}(c(t))$, where $c(t)$ is of even degree. 
(In \cite{fooo09} the Novikov ring contains the generators $e$, $e^{-1}$ of degree $2$, and $c(t)$ is required to be of degree $0$; 
since we do not use $e$, this corresponds to the condition that $c(t)$ is of even degree.) 
We use the polynomial version of the families (Section \ref{sec;homologicalalgebra}) so that the notion makes sense over any field 
$\F \supseteq \Q$. 
Moreover we regard $b$ and $b + 2\pi\sqrt{-1}\,c$ for $c \in H^1(\tilde L;\Z)$ as gauge equivalent (Remark \ref{rem22}).
\item 
We say that $b$ is {\it defined over $\F$ up to gauge equivalence}\index{defined over $\F$!up to gauge equivalence} if $b$ is gauge equivalent to a weak bounding cochain $b'$ 
which is defined over $\F$ in the sense of Definition \ref{defn21}.
\end{enumerate}
\end{defn}
Gauge equivalent weak bounding cochains have the same potential ${\rm PO}$ and give isomorphic objects of the Fukaya category.
The next lemma justifies these definitions.
\begin{lem}\label{lem23}
Let $b$ be a weak bounding cochain which is defined over $\F$.
Then the $b$ deformed operations $\frak m_k^b$ are defined over $\Lambda^{\F}_0$.
Moreover for $\sigma \in Gal(\F/\Q)$ the element $b^{\sigma}$ is a weak bounding cochain defined over $\F$, 
${\rm PO}(b^{\sigma}) = \sigma({\rm PO}(b))$, and 
$\sigma_* \circ \frak m^b_k = \frak m^{b^\sigma}_k \circ \sigma_*^{\otimes k}$.
\end{lem}
\begin{proof}
We first discuss the case when $L$ is a single embedded Lagrangian submanifold, and then explain the modification needed 
for immersed $L$ at the end of the proof.
We first consider the case $b_{1,0} = 0$, that is, $b = b_+$.
We then have
\begin{equation}
\frak m_k^b(h_1,\dots,h_k)
=
\sum_{\ell_0,\dots,\ell_k = 0}^{\infty}
\frak m_{k+\sum \ell_i}(b_+^{\ell_0},h_1,b_+^{\ell_1},\dots,b_+^{\ell_{k-1}},h_k,b_+^{\ell_{k}}).
\end{equation}
The key point here is that the right hand side converges in $T$ adic topology.
This is proved for example in \cite[Proposition 7.12]{AFOOO}.  Then the lemma follows from (\ref{form21}) and the fact that 
$\Lambda^{\F}_0$ is closed in $\Lambda^{\C}_0$ in $T$ adic topology.
\par
We next consider $b_{1,0}$.  In this case we cannot expect
the $T$-adic convergence of the series obtained by inserting $b_{1,0}$. 
For $\beta \in \pi_2(X,L)$ we put $\beta_i = e_i\cap \partial\beta \in \Z$ 
and 
$$
y^{\partial\beta} = y_1^{\beta_1}\cdots y_{{\rm bet}_1}^{\beta_{{\rm bet}_1}} = \exp(b_{1,0}\cap\partial\beta) = \rho_b(\partial\beta).
$$
We {\it define}
\begin{equation}\label{form2525}
\aligned
&\frak m^b_k(h_1,\dots,h_k) \\
&= \sum_{\beta}\sum_{\ell_0,\dots,\ell_k = 0}^{\infty} T^{\omega(\beta)}y^{\partial\beta}\,
\frak m_{k+\sum \ell_i,\beta}(b_+^{\ell_0},h_1,b_+^{\ell_1},\dots,b_+^{\ell_{k-1}},h_k,b_+^{\ell_{k}}).
\endaligned
\end{equation}
Since $\partial(\beta_1 + \beta_2) = \partial\beta_1 + \partial\beta_2$ and 
the $A_{\infty}$ relation of $\{\frak m_{k,\beta}\}$ holds for each $\beta$ separately 
(summing over the decompositions $\beta = \beta_1 + \beta_2$), 
$\{\frak m^b_k\}$ satisfies the $A_{\infty}$ relation. 
The right hand side of (\ref{form2525}) converges in $T$-adic topology and,
since $y_i \in \F^*$, the limit is $\Lambda^{\F}_0$ linear by (\ref{form21}).
\par
We remark that (\ref{form2525}) is consistent with the usual definition 
by inserting $b_{1,0}$. In fact, suppose the divisor axiom
\begin{equation}\label{form22}
\sum_{j=0}^{k} \frak m_{k+1,\beta}(h_1,\dots,h_j,b_{1,0},h_{j+1},\dots,h_k)
= (b_{1,0} \cap \partial\beta)\, \frak m_{k,\beta}(h_1,\dots,h_k)
\end{equation}
holds. (This is the case for the de Rham model of a single embedded Lagrangian submanifold, 
see \cite{fukaya:cyc}, \cite{toric3}.) Then
\begin{equation}\label{form23}
\sum_{\ell_0+\dots+\ell_k = \ell}
\frak m_{k+\ell,\beta}(b_{1,0}^{\ell_0},h_1,b_{1,0}^{\ell_1},\dots,h_k,b_{1,0}^{\ell_{k}}) 
=
\frac{1}{\ell !}  (b_{1,0} \cap \partial\beta)^{\ell}\, \frak m_{k,\beta}(h_1,\dots,h_k),
\end{equation}
and summing over $\ell$ (in the standard Archimedean topology of $\C$, {\it not} in the $T$-adic topology) we obtain
$
\exp(b_{1,0}\cap \partial\beta)\, \frak m_{k,\beta}(h_1,\dots,h_k)
= y^{\partial\beta}\frak m_{k,\beta}(h_1,\dots,h_k).
$
As in \cite{fooo:toric1}, we use (\ref{form2525}) as the definition, since the series obtained by inserting $b_{1,0}$ 
does not converge in $T$-adic topology. We do not claim the divisor axiom (\ref{form22}) in this paper.
\par
We consider the case $k=0$. Then we have
\begin{equation}\label{form26}
\frak m^b_0(1) = \sum_{\beta}\sum_{\ell=0}^{\infty} T^{\omega(\beta)}y^{\partial\beta}\,
\frak m_{\ell,\beta}(b_+^{\ell}).
\end{equation}
The condition that $b$ is a weak bounding cochain is that (\ref{form26}) is 
proportional to ${\bf e}_{L}$.
\par
We next discuss Galois symmetry. Let $\sigma \in Gal(\F/\Q)$.
We define $\sigma_*$ by the isomorphism
$$
H^*(\tilde L\times_X\tilde L ;\Lambda^\F_0) 
\cong H^*(\tilde L\times_X\tilde L ;\Lambda^\Q_0) \otimes_{\Q} \F
$$
and the $Gal(\F/\Q)$ action on $\F$.
Since $\frak m_{k,\beta}$ is defined over $\Q$ and $\sigma(y^{\partial\beta}) = (y')^{\partial\beta}$,
(\ref{form26}) implies 
$$
\frak m^{b^{\sigma}}_0(1) = \sigma_*(\frak m^{b}_0(1)) = \sigma({\rm PO}(b))\,{\bf e}_L.
$$
Thus $b^{\sigma}$ is a weak bounding cochain and is defined over $\F$.
In the same way (\ref{form2525}) implies that the diagram
\begin{equation}
  \xymatrix{ 
  B_k H^*(\tilde L\times_X\tilde L ;\Lambda^\F_0) \ar[d]_{\sigma_*^{\otimes {k}}} \ar[r]^{\frak m^b_k}  & H^*(\tilde L\times_X\tilde L ;\Lambda^\F_0)\ar[d]^{\sigma_*} \\
B_k H^*(\tilde L\times_X\tilde L ;\Lambda^\F_0) \ar[r]^{\frak m^{b^{\sigma}}_k} & H^*(\tilde L\times_X\tilde L ;\Lambda^\F_0)
}
\end{equation}
commutes.
\par
{\it The immersed case.} Let $L = (\tilde L,i_L)$ be immersed. The part $b_+$ may now have components on the switching components; its degree one part 
there is in $\Lambda_+$ by assumption, so the insertion of $b_+$ converges as before. 
The part $b_{1,0}$ lives on the diagonal component $\tilde L$. 
For $\beta$ with switching corners, $\partial\beta$ is not a closed loop but a collection of paths in $\tilde L$ whose end points are the preimages 
$p^1, p^2$ of the switching points, so $\exp(b_{1,0}\cap\partial\beta)$ is not defined as it stands. We proceed as follows. 
By Definition \ref{defn21} (1), the holonomy $\rho_b$ takes values in $\F^*$, so it defines a flat $\F$-line bundle $\mathcal L_b$\glsadd{syL5lb} on $\tilde L$ 
(a local system of one dimensional $\F$ vector spaces). 
We choose a basis $f_{q} \in (\mathcal L_b)_{q}$ at each preimage $q$ of a switching point. 
For $\beta$ we define $\rho_b(\partial\beta) \in \F^*$\glsadd{syR8rhob} as the product, over the boundary arcs of $\beta$, of the parallel transports of $\mathcal L_b$ along the arcs, 
expressed in the bases $f_q$ at their end points (for a closed boundary component, the holonomy). 
It depends only on $\beta$. It is multiplicative under the splitting $\beta = \beta_1 + \beta_2$ at a diagonal point (the parallel transport along a concatenation 
of paths is the composition) and at a switching point (the arcs do not change and the bases at the new corners cancel). 
We then define $\frak m^b_k$ by (\ref{form2525}) with $y^{\partial\beta}$ replaced by $\rho_b(\partial\beta)$. The $A_{\infty}$ relation and the $\Lambda^{\F}_0$-linearity 
follow as before. A different choice of the bases $f_q$ changes the structure by the rescaling of the switching generators by elements of $\F^*$, which is a 
strict isomorphism defined over $\F$. 
For $\sigma \in Gal(\F/\Q)$, the local system $\mathcal L_{b^{\sigma}}$ is $\sigma(\mathcal L_b)$ (apply $\sigma$ to the transition functions), and we choose the bases 
$\sigma(f_q)$ for it. Then $\rho_{b^{\sigma}}(\partial\beta) = \sigma(\rho_b(\partial\beta))$, and the rest of the proof is the same as in the embedded case. 
\par
The same applies to the operations $\frak m^{b_0,\dots,b_k}$ between different objects: 
for objects $(L_j,b_j)$, $j = 0,\dots,k$, the $j$-th boundary arc carries $\mathcal L_{b_j}$, 
provided that two consecutive arcs meeting at a diagonal corner carry the same local system. This is the case when the degree one parts of the bounding cochains 
of the two objects agree modulo $\Lambda_+$ (and $2\pi\sqrt{-1}H^1(\tilde L;\Z)$). The general case requires local coefficients; see Section \ref{subsec;12local}.
\end{proof}
We can include bulk deformation to the results stated in the last section.
For this purpose we define the notion of a bulk class $\frak b \in H^{\rm even}(X;\Lambda^{\C}_0)$\glsadd{syB7b}
being defined over $\F$.  The definition is similar to the case of bounding cochain 
and proceed as follows.
We ignore the part of $\frak b$ in $H^{0}(X;\Lambda^{\C}_0)$.
(In fact it only shifts $\frak m_0$ by a constant and does not have any other effect.)
We decompose
$$
\frak b = \frak b_{2,0} + \frak b_+
$$
where $\frak b_{2,0} \in H^{2}(X;\C)$
and 
$$
\frak b_+ \in  H^{2}(X;\Lambda_+^{\C})
\oplus \bigoplus_{k\in \Z_{+}} H^{2k+2}(X;\Lambda^{\C}_0).
$$
We choose a basis $e_i$ ($i=1,\dots,{\rm bet}_2(X)$) of $H^{2}(X;\Z)/{\rm Torsion}$
and write $\frak b_{2,0} = \sum x_i e_i$.
The part $\frak b_{2,0}$ is taken into account by a weight, as $b_{1,0}$ is in the proof of Lemma \ref{lem23}, instead of inserting $\frak b_{2,0}$ at interior marked points.
Since the classes $\beta$ of the disks are relative classes, we need a relative version of $\frak b_{2,0}$ (compare \cite[(7.12), (7.13)]{AFOOO}).
Let $L = (\tilde L,i_L)$. For the $\frak b_{2,0}$-deformed structure of $L$ to be defined we assume
\begin{equation}\label{form2b20}
i_L^*(\frak b_{2,0}) = 0 \quad \text{in $H^2(\tilde L;\C)$},
\end{equation}
where $i_L : \tilde L \to X$ is the immersion. (In \cite{AFOOO} this is the existence of a $1$-form $\theta_L$ on $\tilde L$ with $d\theta_L + i_L^*\frak b_2 = 0$, $\frak b_2$ being a closed $2$-form representing $\frak b_{2,0}$.)
By the exact sequence
$H^1(\tilde L;\C) \to H^2(X,\tilde L;\C) \overset{j^*}\to H^2(X;\C) \to H^2(\tilde L;\C)$,
the class $\frak b_{2,0}$ then has a lift $\tilde{\frak b}_{2,0} \in H^2(X,\tilde L;\C)$, $j^*\tilde{\frak b}_{2,0} = \frak b_{2,0}$.
We choose a $\Z$-basis $\tilde e_j$ of $H^2(X,\tilde L;\Z)/{\rm Torsion}$ and write $\tilde{\frak b}_{2,0} = \sum_j\tilde x_j\tilde e_j$.
The contribution of $\frak b_{2,0}$ to a disk (or polygon) of class $\beta$ is the weight
\begin{equation}\label{form2b20weight}
\exp(\tilde{\frak b}_{2,0}\cap\beta) = \prod_j(e^{\tilde x_j})^{\tilde e_j\cap\beta}.
\end{equation}
(For immersed $L$ the pairing of $\tilde e_j$ with a polygon is defined at the cochain level; see the proof of Theorem \ref{thm25} in Subsection \ref{subsec;20split}.)
For a sphere of class $\alpha \in H_2(X;\Z)$ the weight is $\prod_i(e^{x_i})^{e_i\cap\alpha}$; since $\tilde e_j\cap j_*\alpha = j^*\tilde e_j\cap\alpha$, this is (\ref{form2b20weight}) for $\beta = j_*\alpha$, so the weights are compatible with the gluing of spheres to disks.
\par
Two lifts differ by the image of an element $c \in H^1(\tilde L;\C)$, and changing the lift by $c$ multiplies (\ref{form2b20weight}) by $\exp(c\cap\partial\beta)$; this is the same as changing the degree one part $b_{1,0}$ of the bounding cochain by $c$.
We regard the lift $\tilde{\frak b}_{2,0}$ (more precisely the numbers $e^{\tilde x_j}$) as a part of the data of the object, and say that it is {\it defined over $\F$} if $e^{\tilde x_j} \in \F^*$ for all $j$. In what follows a bounding cochain $b$ of the $\frak b$-deformed structure includes this datum, and we say that $b$ is defined over $\F$ if, in addition, $b_{1,0}$ and $b_+$ are (Definition \ref{defn21}).
For $\sigma \in Gal(\F/\Q)$ we define $\sigma(\tilde{\frak b}_{2,0})$ by replacing $e^{\tilde x_j}$ by $\sigma(e^{\tilde x_j})$. If $e^{x_i}$ are fixed by $\sigma$ (that is, $\frak b$ is defined over the fixed field of $\sigma$, see Definition \ref{defn24} below), then $\sigma(\tilde{\frak b}_{2,0})$ is again a lift of $\frak b_{2,0}$ in the sense that the weights of the classes $j_*\alpha$ are $\prod_i(e^{x_i})^{e_i\cap\alpha}$; this is all we use. The bounding cochain $b^{\sigma}$ includes $\sigma(\tilde{\frak b}_{2,0})$.

\begin{defn}\label{defn24}\index{defined over $\F$!bulk class}
For a field $\F \subset \C$ containing $\Q$ we say $\frak b$ is defined over $\F$ if the following 
two  conditions are satisfied.
\begin{enumerate}
\item $e^{x_i} \in \F^*$ for $i=1,\dots,{\rm bet}_2(X)$.
\item 
$$
\frak b_+ \in  H^{2}(X;\Lambda_+^{\F})
\oplus \bigoplus_{k\in\Z_{+}} H^{2k+2}(X;\Lambda^{\F}_0).
$$
\end{enumerate}
\end{defn}

A bulk class $\frak b$ deforms operations $\frak m$ to $\frak m^{\frak b}$.\glsadd{syM7mb}
We say $b$ is a weak bounding cochain of $\frak b$ deformed $A_{\infty}$ structure 
of $L$ if
$$
\frak m_0^{\frak b,b}(1) = {\rm PO}(b;\frak b) {\bf e}_{L}.
$$
\begin{thm}\label{thm25}
Suppose $\frak b$ is defined over a field $\F_1 \subset \C$ containing $\Q$. Let $\F_2$ be a finite Galois extension of $\F_1$. 
Let ${\bf L}$ be a finite
set of pairs $(L,b)$ such that $L$ satisfies (\ref{form2b20}), $b$ is a weak bounding cochain of the $\frak b$ deformed $A_{\infty}$ structure 
of $L$ (including the lift $\tilde{\frak b}_{2,0}$) and $b$ is
defined over $\F_2$.
We assume that if $(L,b) \in {\bf L}$ and $\sigma \in Gal(\F_2/\F_1)$ then 
$(L,b^{\sigma}) \in {\bf L}$.
\par
Under these assumptions, Theorems \ref{thm11}, \ref{theorem12}, \ref{themp}, \ref{thm14}, \ref{thm1iso} and \ref{thm15} hold with $\Q$, $\F$ replaced by $\F_1$, $\F_2$.
\end{thm}
Note in the situation of Theorem \ref{thm25} the Hochschild homology 
of $\mathcal L$ is defined as $\Lambda^{\F_2}_0$ module and has $Gal(\F_2/\F_1)$ 
action. Its fix point set is  Hochschild homology with $\Lambda^{\F_1}_0$ 
coefficient such that
$$
HH_*(\mathcal L,\mathcal L;\Lambda^{\F_1}_0) \otimes_{\F_1} \F_2
= 
HH_*(\mathcal L,\mathcal L;\Lambda^{\F_2}_0).
$$
This and similar statement on cohomology is used to formulate 
generalization of Theorems \ref{theorem12} and \ref{themp}.
\begin{rem}\label{rem2b20}
(1) A lift $\tilde{\frak b}_{2,0}$ defined over $\F_1$ exists if $\frak b$ is defined over $\F_1$ and the image of $j^* : H^2(X,\tilde L;\Z) \to H^2(X;\Z)/{\rm Torsion}$ is a primitive sublattice (for example if $H^2(\tilde L;\Z)$ is torsion free). Indeed, we can then choose the bases so that $j^*\tilde e_j$ ($j \le r$) is a part of a basis of $H^2(X;\Z)/{\rm Torsion}$ and $j^*\tilde e_j = 0$ ($j > r$); the numbers $e^{\tilde x_j}$, $j\le r$, are monomials in the $e^{x_i}$, and we may take $\tilde x_j = 0$ for $j > r$.
In general we can choose the $\Z$-basis $\{\tilde e_j\}$ and a $\Z$-basis $\{f_j\}$ of $H^2(X;\Z)/{\rm Torsion}$ so that $j^*\tilde e_j = d_jf_j$ ($j \le r$, $d_j \in \Z_{>0}$) and $j^*\tilde e_j = 0$ ($j > r$). Writing $\frak b_{2,0} = \sum_jy_jf_j$, we have $e^{y_j} \in \F_1$ (monomials in the $e^{x_i}$) and $y_j = 0$ for $j > r$, and we may take $\tilde x_j = y_j/d_j$ ($j\le r$), $\tilde x_j = 0$ ($j > r$). Thus $e^{\tilde x_j}$ is a $d_j$-th root of $e^{y_j} \in \F_1$, determined up to $d_j$-th roots of unity, and it lies in a finite Galois extension of $\F_1$ (adjoin these roots and the roots of unity), which we may take as (a subfield of) $\F_2$ in Theorem \ref{thm25}.
\par
(2) As in \cite[Remark 7.11]{AFOOO}, the assumption (\ref{form2b20}) can be relaxed to $i_L^*(\frak b_{2,0}) \in 2\pi\sqrt{-1}\,{\rm Im}(H^2(\tilde L;\Z) \to H^2(\tilde L;\C))$. In \cite{AFOOO} one uses a line bundle on $L$ with a connection whose curvature is $i_L^*\frak b_2$. In our situation, where the chains are not differential forms, we cannot use the curvature. Instead we use a complex line bundle $\mathcal E \to \tilde L$ with $2\pi\sqrt{-1}\,c_1(\mathcal E) = i_L^*(\frak b_{2,0})$ and a section $s$ of $\mathcal E$ transversal to the zero section; $s$ trivializes $\mathcal E$ outside the codimension two integral cycle $s^{-1}(0)$. We represent $\frak b_{2,0}$ by a cycle $D = \sum_ix_iD_i$ ($D_i$ integral codimension two cycles transversal to $L$) and choose a codimension one chain $C$ on $\tilde L$ with complex coefficients such that $\partial C = D\cap\tilde L - 2\pi\sqrt{-1}\,s^{-1}(0)$.
The weight $\exp(u\cdot D - \partial u\cdot C)$ is then locally constant on the moduli spaces: when $\partial u$ crosses $\partial C$ the exponent jumps by an element of $2\pi\sqrt{-1}\Z$. If $i_L^*(\frak b_{2,0}) = 0$ we may take $s$ without zeros, and this is the cochain level version of (\ref{form2b20weight}). We do not use this generalization in this paper, and do not discuss it further.
\end{rem}

\section{Some examples}
\label{sec;examples}
\label{sec;exa}

In this section we describe some examples where the Galois group action 
appearing in Theorem \ref{thm11} plays a nontrivial role.
In this section we use the Novikov field $\Lambda^{\F}$\index{Novikov field} rather than the Novikov ring $\Lambda^{\F}_0$, 
since the isomorphisms between Hochschild (co)homology and quantum cohomology below 
hold only after inverting $T$.

\subsection{Projective space}
\label{subsec;CPn}
We first consider the case of projective space $\C{\P}^n$
with the standard toric structure, normalized so that its moment polytope is 
$\{(u_1,\dots,u_n) \mid u_i \ge 0,\ \sum u_i \le 1\}$.
Then the toric fiber which has nontrivial Floer homology (over the Novikov field) 
is only the Clifford torus $T^n(0) = \mu^{-1}(1/(n+1),\dots,1/(n+1))$.  $H^1(T^n(0);\Lambda_0^{\C})$
consists of weak bounding cochains.  We take the standard basis of $H^1(T^n(0);\Z)$, 
write its element as $b = (x_1,\dots,x_n)$ and put $y_i = e^{x_i}$.
Then we have
$$
\frak m^b_0(1) = {\rm PO}(b) {\bf e}
$$ 
with
$$
{\rm PO}(b) = T^{1/(n+1)} \left(y_1 + \dots + y_n + \frac{1}{y_1\cdots y_n} \right).
$$
(See \cite{fooo:toric1}.) The condition $HF((T^n(0),b),(T^n(0),b);\Lambda^{\C}) \ne 0$ is equivalent to 
$$
y_i\frac{\partial}{\partial y_i} {\rm PO}(b) = 0 \qquad (i=1,\dots,n),
$$
which is 
$
y_i = \frac{1}{y_1\cdots y_n}
$  ($i=1,\dots,n$).  This is equivalent to
$$
y_1 = \dots = y_n = \zeta^k, \qquad \zeta = \exp(2\pi \sqrt{-1}/(n+1)),
$$
for $k=0,\dots,n$.  We take $\F = \Q(\zeta)$, the cyclotomic field generated by 
the $(n+1)$-th roots of unity.
Then the $n+1$ bounding cochains $b(k)$ corresponding to $y_1 = \dots = y_n = \zeta^k$
are defined over $\F$.
We put ${\bf L} = \{(T^n(0), b(k)) \mid k=0,\dots,n\}$ 
and obtain a cyclic, unital and weakly curvature free filtered $A_{\infty}$
category $\mathcal L$ defined over $\Lambda^\F_0$.
The Galois group $Gal(\F/\Q) \cong (\Z/(n+1)\Z)^{\times}$ acts on ${\bf L}$ by 
permutation: if $\sigma(\zeta) = \zeta^a$ then $b(k)^{\sigma} = b(ak)$.
\par
Note that ${\rm PO}(b(k)) = (n+1)T^{1/(n+1)}\zeta^k$ are mutually distinct.
Therefore the Hochschild cohomology $HH^*(\mathcal L,\mathcal L;\Lambda^{\F})$ is isomorphic to
\begin{equation}\label{form31}
\bigoplus_{k=0}^{n}  HH^*((T^n(0), b(k));\Lambda^\F) \cong (\Lambda^\F)^{n+1}.
\end{equation}
Here $HH^*((T^n(0), b(k));\Lambda^\F)$ is the Hochschild cohomology
of the filtered $A_{\infty}$ algebra associated to $(T^n(0), b(k))$.  
This $A_{\infty}$ algebra is a Clifford algebra of a nondegenerate quadratic form (see \cite{toric3}) and its 
Hochschild cohomology is isomorphic to $\Lambda^\F$.
The $Gal(\F/\Q)$ action is 
$$
(\sigma_*(z_0,\dots,z_{n}))_{ak} = \sigma(z_{k}) \qquad (\sigma(\zeta) = \zeta^a),
$$
where the indices are taken modulo $n+1$.
The map
$$
\Phi : \frac{\Lambda^{\Q}[z]}{(z^{n+1} - 1)} \otimes_{\Q} \F \to (\Lambda^\F)^{n+1}, 
\qquad 
\Phi(p(z) \otimes c) = (c\,p(\zeta^k))_{k=0}^n
$$
is a ring isomorphism, and $\Phi(p \otimes \sigma(c)) = \sigma_*\Phi(p\otimes c)$ since $p$ has 
coefficients in $\Lambda^{\Q}$.
Therefore
$$
HH^*(\mathcal L,\mathcal L;\Lambda^{\Q}) \cong \frac{\Lambda^{\Q}[z]}{(z^{n+1} - 1)} 
\cong \bigoplus_{d \mid n+1} \Q(\zeta_d)\otimes_{\Q}\Lambda^{\Q},
$$
where $\zeta_d$ is a primitive $d$-th root of unity.
In particular, if $n+1$ is a prime then $HH^*(\mathcal L,\mathcal L;\Lambda^{\Q})$ is a
direct sum of $\Lambda^{\Q}$ and $\Q(\zeta)\otimes_{\Q}\Lambda^{\Q}$.
\par
The quantum cohomology of ${\C\P}^{n}$ is $QH(\C\P^n;\Lambda^{\Q}) = \Lambda^{\Q}[x]/(x^{n+1} - T)$, 
where $x$ is the hyperplane class.
The closed-open map gives a ring isomorphism
$$
\frak q: QH(\C {\P}^{n};\Lambda^{\Q}) \to HH^*(\mathcal L,\mathcal L;\Lambda^{\Q}),
$$
which sends $x$ to $T^{1/(n+1)}z$ (up to the sign convention). 
In fact the $k$-th component of $\frak q(x)$ is 
$T^{1/(n+1)}y_1 = T^{1/(n+1)}\zeta^k$ at $b(k)$.
Note that $x \mapsto T^{1/(n+1)}z$ defines an isomorphism 
$\Lambda^{\Q}[x]/(x^{n+1} - T) \cong \Lambda^{\Q}[z]/(z^{n+1} - 1)$ 
over $\Lambda^{\Q}$, but not over $\Lambda^{\Q}_0$.
Dually the open-closed map 
$\frak p: HH_*(\mathcal L,\mathcal L;\Lambda^{\Q}) \to H_*(\C{\P}^n;\Lambda^{\Q})$ is an isomorphism.
\par
We remark that $H^{*}({\C\P}^{n};\Lambda^{\Q})$ is decomposed into 
$n+1$ copies of $\Lambda^\Q$ in a canonical way, that is,
by degree.
This decomposition does {\it not} coincide with the decomposition (\ref{form31}).
Actually the isomorphism (\ref{form31}) is {\it not} defined over $\Lambda^\Q$. Over $\Lambda^{\Q}$ we have instead 
the coarser decomposition indexed by the divisors $d$ of $n+1$, which corresponds to the decomposition of 
${\bf L}$ into $Gal(\F/\Q)$ orbits.
The existence of two different decompositions is the major reason why the big quantum cohomology of ${\C\P}^n$ is 
highly nontrivial.
From the point of view of Lagrangian Floer theory,
the decomposition (\ref{form31}) is naturally understood as 
the decomposition of the category corresponding to its $n+1$ objects.
The $\Q$ structure on the $A_{\infty}$ category in our case is 
strong enough to detect the relation between this decomposition and 
the canonical decomposition of $H^{*}({\C\P}^{n};\Lambda^\Q)$ through $\frak p$.

\subsection{One point blow up of $\mathbb C\mathbb P^2$}
\label{subsec;blowup}
We next discuss the one point (toric) blow up of ${\C\P}^2$
and follow the method of \cite{fooo:toric1} to study it.
(Here we emphasize the $\Q$ structure.)
\par
We consider its one parameter family $X_{\rho}$ parametrized by $\rho \in (0,1)$, whose moment 
polytope is 
$$
P_{\rho} = \{(u_1,u_2) \mid u_1,u_2 \ge 0,\ u_1 + u_2 \le 1,\ u_2 \le \rho\}.
$$
(The symplectic area of the exceptional curve is $1-\rho$.)
Using the formulation of \cite{fooo:toric1} the potential function\index{potential function} 
(Landau-Ginzburg superpotential) is written as 
$$
{\rm PO}(y_1,y_2)  =  y_1 + y_2 + \frac{T}{y_1y_2} + \frac{T^{\rho}}{y_2}.
$$
Here $y_i = T^{u_i}e^{x_i}$ for the fiber $\mu^{-1}(u_1,u_2)$ and the bounding cochain $b=(x_1,x_2)$.
\par
The critical points of ${\rm PO}$ can be described uniformly as follows.
The equations $y_1\partial {\rm PO}/\partial y_1 = y_2\partial {\rm PO}/\partial y_2 = 0$ are
$$
y_1^2 y_2 = T, \qquad y_2^2 - y_1y_2 - T^{\rho} = 0.
$$
Eliminating $y_2 = T/y_1^2$ we find that $Y = y_1$ satisfies
\begin{equation}\label{form32}
P_{\rho}(Y) := T^{\rho}Y^4 + TY^3 - T^2 = 0.
\end{equation}
Since the constant term of $P_{\rho}$ is invertible in $\Lambda^{\Q}$, we obtain 
an isomorphism of the Jacobian ring\index{Jacobian ring}
\begin{equation}\label{form33}
{\rm Jac}({\rm PO};\Lambda^{\Q}) := \frac{\Lambda^{\Q}[y_1^{\pm},y_2^{\pm}]}{(y_1\partial_{y_1} {\rm PO}, y_2\partial_{y_2} {\rm PO})} 
\cong \frac{\Lambda^{\Q}[Y]}{(P_{\rho}(Y))},
\end{equation}
which is defined over $\Lambda^{\Q}$.
The valuations of the roots of $P_{\rho}$ (that is, the values of $u_1$ for the corresponding fibers) 
are determined by the Newton polygon of $P_\rho$, which is the lower convex hull 
of $(0,2)$, $(3,1)$ and $(4,\rho)$. The point $(3,1)$ lies below (resp. on, above) the segment joining $(0,2)$ and $(4,\rho)$ 
if and only if $\rho > 2/3$ (resp. $\rho = 2/3$, $\rho < 2/3$).
Thus we have three cases.
\par\medskip
\noindent{\bf Case 1: $\rho = 2/3$.}
In this case $X_{\rho}$ is monotone 
and the fiber $L_0 = \mu^{-1}(1/3,1/3)$ is a monotone Lagrangian submanifold.
For this Lagrangian submanifold we put 
$y_i = T^{1/3}y'_i$ and
$$
{\rm PO} = T^{1/3} \left( y'_1 + y'_2 + \frac{1}{y'_1y'_2} + \frac{1}{y'_2}\right).
$$ 
The equation $\frac{\partial {\rm PO}}{\partial y'_1} = \frac{\partial {\rm PO}}{\partial y'_2} = 0$
becomes
$$
1 - \frac{1}{y_1^{\prime 2}y'_2} = 0,  \qquad   1 - \frac{1}{y'_1y^{\prime 2}_2} - \frac{1}{y^{\prime 2}_2} = 0.
$$
Hence
$$
f(y'_1) := y^{\prime 4}_1 +  y^{\prime 3}_1 - 1 = 0,  \qquad   y'_2 = \frac{1}{y^{\prime 2}_1}.
$$
(This is (\ref{form32}) divided by $T^2$.)
The polynomial $f(X) = X^4+X^3-1$ is irreducible over $\Q$: it has no rational root and 
it is not a product of two quadratic polynomials over $\Z$.
Its discriminant is $-283$, which is not a square, and its cubic resolvent $r^3 + 4r + 1$ is irreducible over $\Q$.
Therefore the Galois group of $f$ is the symmetric group $S_4$.
Let $\F$ be the splitting field of $f$. We have $[\F:\Q] = 24$.
Then there are 4 bounding cochains $b(i)$ ($i=1,\dots,4$) of $L_0$ defined over $\F$, for which 
$HF((L_0,b(i)),(L_0,b(i));\Lambda^\F) \cong H(T^2;\Lambda^\F)$.
The Galois group $Gal(\F/\Q) \cong S_4$ permutes those 4 bounding cochains $b(i)$ transitively.
Let $\mathcal L$ be the category with these four objects. By (\ref{form33}),
$$
HH_*(\mathcal L,\mathcal L;\Lambda^{\Q}) \cong \frac{\Lambda^{\Q}[X]}{(f(X))} \cong \Q(\alpha)\otimes_{\Q}\Lambda^{\Q},
$$
where $\alpha$ is a root of $f$. This is a field extension of degree $4$ of $\Lambda^{\Q}$. 
(It is not the splitting field $\F$. Note that $f$ is irreducible also over $\Lambda^{\Q}$, since an element of 
$\Lambda^{\Q}$ which is algebraic over $\Q$ belongs to $\Q$.)
The open-closed map $\frak p : HH_*(\mathcal L,\mathcal L;\Lambda^{\Q}) \to H_*(X_{\rho};\Lambda^{\Q})$
is an isomorphism. 
\par
Note that $H_*(X_{\rho};\Lambda^{\F})$ and  $HH_*(\mathcal L,\mathcal L;\Lambda^{\F})$
have natural decompositions.  The former one is by the degree and the latter one is 
based on the fact that $\mathcal L$ has 4 objects.  The second decomposition 
coincides with the eigenspace decomposition of $x \mapsto c_1 \cup^Q x$. In fact the eigenvalues are the critical values 
${\rm PO}(b(i)) = T^{1/3}(2\alpha_i + \alpha_i^2 + \alpha_i^{-2})$, where $\alpha_i$ are the roots of $f$, 
and they are mutually distinct.

On the other hand, $QH(X_{\rho};\Lambda^\Q) \cong \Q(\alpha)\otimes_{\Q}\Lambda^{\Q}$ is a field and has no nontrivial 
decomposition over $\Lambda^{\Q}$ at all.
\par\medskip
\noindent{\bf Case 2: $\rho > 2/3$.}
There are two fibers with nontrivial Floer homology (over $\Lambda$).
One is $L_1 = \mu^{-1}(1-\rho,2\rho-1)$ and the other is $L_2 = \mu^{-1}(1/3,1/3)$.
(They correspond to the two edges of the Newton polygon of $P_{\rho}$.)
We study $L_1$ first.
We put $y_1 = T^{1-\rho}y'_1$, $y_2 = T^{2\rho-1}y'_2$ and obtain
$$
{\rm PO} =T^{1-\rho} \left(  y'_1  + \frac{1}{y'_1y'_2} + \frac{1}{y'_2}  + T^{3\rho-2}y'_2\right).
$$
Note $3\rho - 2 > 0$. We put ${\rm PO}_0 = y'_1  + \frac{1}{y'_1y'_2} + \frac{1}{y'_2}$.
We first determine the leading order term of the critical point of ${\rm PO}$. 
It is a solution of $\frac{\partial {\rm PO}_0}{\partial y'_1} = \frac{\partial {\rm PO}_0}{\partial y'_2} = 0$,
that is,
$$
1 - \frac{1}{y^{\prime 2}_1y'_2}  = 0, 
\qquad - \frac{1}{y'_1y^{\prime 2}_2} - \frac{1}{y^{\prime 2}_2} = 0.
$$
There is a unique solution $(y_1',y_2') = (-1,1)$, and the Hessian of ${\rm PO}_0$ there has determinant $-1 \ne 0$.
Therefore, by the $T$-adic Newton iteration, there is a unique critical point of ${\rm PO}$ 
such that
$$
y_1' \equiv -1 \mod \Lambda^{\Q}_+, \qquad y_2' \equiv 1 \mod \Lambda^{\Q}_+,
$$
and it is defined over $\Lambda^{\Q}$.
(The equation we need to solve to find the higher order terms is linear with coefficients in $\Q$
at each stage of the induction.)
Therefore there is a unique bounding cochain $b_1$ of $L_1$ which is defined over $\Q$
and for which the self-Floer homology over $\Lambda^\Q$ does not vanish.
\par
We next consider $L_2 = \mu^{-1}(1/3,1/3)$. We put $y_i = T^{1/3}y'_i$ and find
$$
{\rm PO} = T^{1/3} \left(y'_1 +  y'_2 + \frac{1}{y'_1 y'_2}  + T^{\rho-2/3}\frac{1}{y'_2}\right).
$$
The leading order term of the critical point is given by the 
critical point of ${\rm PO}_0 = y'_1 +  y'_2 + \frac{1}{y'_1 y'_2}$, which is the potential of $\C\P^2$ 
and has three nondegenerate critical points. Therefore 
we have three critical points $b(k) = (y'_1(k),y'_2(k))$ ($k=0,1,2$) of ${\rm PO}$, 
such that
$$
y'_1(0) \equiv 1, \quad y'_2(0) \equiv 1  \mod  \Lambda^\Q_+,
$$
and
$$
y'_1(k) \equiv \omega^k, \quad y'_2(k) \equiv \omega^k  \mod  \Lambda^{\Q(\omega)}_+, \qquad \omega = \exp(2\pi\sqrt{-1}/3),
$$
for $k=1,2$.
Thus $b(0)$ is defined over $\Q$ and $b(1),b(2)$ are defined over $\Q(\omega) = \Q(\sqrt{-3})$.
In the case $\rho > 2/3$ there is only one nontrivial Galois action, which 
exchanges $b(1)$ and  $b(2)$. Correspondingly 
$P_{\rho}(Y)$ factors over $\Lambda^{\Q}$ into two linear factors and an irreducible quadratic factor, and 
$$
HH_*(\mathcal L,\mathcal L;\Lambda^{\Q}) \cong \Lambda^{\Q} \oplus \Lambda^{\Q} \oplus \Q(\sqrt{-3})\otimes_{\Q}\Lambda^{\Q},
$$
where $\mathcal L$ is the category whose objects are $(L_1,b_1)$ and $(L_2,b(k))$ ($k=0,1,2$).
\par\medskip
\noindent{\bf Case 3: $\rho < 2/3$.}
In this case there is only one $T^2$ orbit with nontrivial Floer homology, namely $L_3 = \mu^{-1}(1/2-\rho/4, \rho/2)$.
(The Newton polygon of $P_{\rho}$ has only one edge.)
By putting $y_1 = T^{1/2-\rho/4}y'_1$, $y_2 = T^{\rho/2}y'_2$
we obtain
$$
{\rm PO} = T^{\rho/2}\left(y'_2 + \frac{1}{y'_2}\right) + T^{1/2-\rho/4}\left(y'_1 + \frac{1}{y'_1y'_2}\right).
$$
Note that $\lambda := (1/2-\rho/4) - \rho/2 = 1/2 - 3\rho/4 > 0$.
The leading term $T^{\rho/2}(y'_2 + 1/y'_2)$ does not depend on $y'_1$, so its critical points are degenerate 
and we need to argue a bit more carefully. 
The equations $y'_1\partial {\rm PO}/\partial y'_1 = y'_2\partial {\rm PO}/\partial y'_2 = 0$ are
$$
y_1^{\prime 2}y'_2 = 1, \qquad y_2^{\prime 2} - 1 = \frac{T^{\lambda}}{y'_1}.
$$
Eliminating $y'_2 = y_1^{\prime -2}$ we obtain
\begin{equation}\label{form34}
y_1^{\prime 4} + T^{\lambda} y_1^{\prime 3} - 1 = 0,
\end{equation}
which is (\ref{form32}) divided by $T^2$ after the rescaling. (Compare with the polynomial $f$ in Case 1, 
which is the case $\lambda = 0$.)
Modulo $\Lambda_+$, the equation (\ref{form34}) becomes $y_1^{\prime 4} = 1$, which has four simple roots $\pm 1, \pm\sqrt{-1}$.
Therefore, by the $T$-adic Newton iteration, (\ref{form34}) has four roots
$$
y'_1(1) \equiv 1,\quad y'_1(2) \equiv -1, \quad y'_1(3) \equiv \sqrt{-1},\quad y'_1(4) \equiv -\sqrt{-1} \mod \Lambda_+.
$$
The first two lie in $\Lambda^{\Q}_0$ and the last two lie in $\Lambda^{\Q(\sqrt{-1})}_0$. The corresponding values of 
$y'_2 = y_1^{\prime -2}$ are $\equiv 1,1,-1,-1$, respectively.
Thus we obtain four bounding cochains $b(1),\dots,b(4)$ of $L_3$: $b(1),b(2)$ are defined over $\Q$ and 
$b(3),b(4)$ are defined over $\F = \Q(\sqrt{-1})$ and are exchanged by the complex conjugation, which is the 
nontrivial element of $Gal(\F/\Q)$. We have
$$
HH_*(\mathcal L,\mathcal L;\Lambda^{\Q}) \cong \Lambda^{\Q} \oplus \Lambda^{\Q} \oplus \Q(\sqrt{-1})\otimes_{\Q}\Lambda^{\Q}.
$$
\par\medskip
Thus in all three cases 
$$
HH_*(\mathcal L,\mathcal L;\Lambda^{\Q}) \cong \frac{\Lambda^{\Q}[Y]}{(P_{\rho}(Y))} \cong QH(X_\rho;\Lambda^{\Q}),
$$ 
and the way $\Lambda^{\Q}[Y]/(P_{\rho}(Y))$ splits into a direct sum of fields reflects the $Gal(\F/\Q)$ orbits of the objects: 
it is a field of degree $4$ over $\Lambda^{\Q}$ for $\rho = 2/3$, and it splits into fields of degree $1$, $1$ and $2$ for $\rho \ne 2/3$.
The Galois group jumps from $\Z/2\Z$ to $S_4$ at the monotone point $\rho = 2/3$.
\par
Further examples, which also use the results of Sections \ref{sec;appl}--\ref{sec;anogalois}, are given in Section \ref{sec;further} (Grassmannians) and Section \ref{sec;toric3} (three dimensional monotone toric manifolds).

\section{Rational structure and Mirror symmetry}
\label{sec;appl}

In this section we discuss a consequence of our results for mirror symmetry and compare it with the 
$\widehat{\Gamma}$-conjecture.
The discussion in this section is partly conjectural.

\subsection{Four rational structures}
\label{subsec;fourQ}

Let $X$ be a compact symplectic manifold and $Y$ its mirror. Mirror symmetry exchanges the symplectic structure and the complex structure: 
the symplectic geometry of $X$ (the Fukaya category, the Gromov-Witten invariants) corresponds to the complex geometry of $Y$ (the coherent sheaves, the Hodge theory), and 
the complex geometry of $X$, when $X$ is a K\"ahler manifold, corresponds to the symplectic geometry of $Y$.
We consider the following two cases:
\begin{enumerate}
\item[(I)] $Y$ is a smooth projective variety defined over a field $K$ of characteristic $0$, such as $\Q$ or $\Q((q))$; for example $X$ is a Calabi-Yau manifold.
\item[(II)] $Y$ is a Landau-Ginzburg model $(Y,W)$, where $Y$ and the function $W$ are defined over a field $K$ of characteristic $0$; for example $X$ is a compact toric manifold, or more generally a Fano manifold.
\end{enumerate}
Each of $X$ and $Y$ carries two rational structures, a transcendental one and an algebraic one (see below for the terminology).
\begin{enumerate}
\item[(X-tr)] $H^*(X;\Q)$, regarded as the $\Q$ structure on $HH_*(\mathcal L,\mathcal L)$ induced by Galois descent 
from the $Gal(\F/\Q)$ action on the Fukaya category constructed in this paper, through the open-closed map $\frak p$ (Theorem \ref{themp}).
It comes from the symplectic structure of $X$.
\item[(X-alg)] When $X$ is (the symplectic manifold underlying) a smooth projective variety defined over a field $K'$ of characteristic $0$, the Hodge cohomology $\bigoplus_{p,q}H^q(X,\Omega^p_{X/K'})$ with its $K'$ structure;
equivalently, the $K'$ structure on $HH_*({\rm Perf}(X))$ given by the Hochschild-Kostant-Rosenberg isomorphism. It comes from the complex structure of $X$.
\item[(Y-alg)] In case (I), $\bigoplus_{p,q}H^q(Y,\Omega^p_{Y/K})$. Since $\Omega^p_{Y/K}$ is an algebraic vector bundle over $K$, 
this has a $K$ structure. Equivalently, it is the $K$ structure on $HH_*({\rm Perf}(Y))$ given by the 
Hochschild-Kostant-Rosenberg isomorphism, which is defined over $K$.
In case (II), the twisted de Rham cohomology of $(Y,W)$ (the Jacobian ring when $W$ has isolated critical points), which is the Hochschild homology of the category of matrix factorizations. It has a $K$ structure, since $Y$ and $W$ are defined over $K$.
It comes from the complex structure of $Y$.
\item[(Y-tr)] In case (I), $H^*(Y;\Q)$, the rational structure of $Y$ as a topological space. 
It is related to the topological $K$-theory of $Y$ by the Chern character, which is an isomorphism after tensoring with $\Q$.
In case (II), the relative homology $H_*(Y,\{{\rm Re}\,W \ll 0\};\Q)$. By Milnor's theorem it is concentrated in the middle dimension, and it is spanned by the Lefschetz thimbles, 
which generate the Fukaya-Seidel category of $(Y,W)$ (\cite{Seidel}). It comes from the symplectic structure of $Y$.
\end{enumerate}
We call a rational structure {\it transcendental}\index{transcendental rational structure} if it comes from the topology of the underlying space: the rational singular cohomology, 
or the classes of cycles such as Lagrangian submanifolds and Lefschetz thimbles. We call it {\it algebraic}\index{algebraic rational structure} if it comes from the structure of an algebraic variety over the base field $K$: 
the algebraic differential forms (the Hodge cohomology and the algebraic de Rham cohomology), or the algebraic vector bundles and coherent sheaves.
The structure (X-tr) is obtained in this paper by an algebraic construction, the Galois descent on the Hochschild homology of the Fukaya category over $\Q$; 
it is transcendental in the above sense, since it comes from the Lagrangian submanifolds and coincides with the rational cohomology of $X$ as a topological space.
After tensoring with $\C$ the two are identified by a comparison isomorphism, which is not defined over $\Q$; 
its matrix coefficients are called periods. 
For example, for a smooth projective variety $Y$ defined over $\Q$ the comparison between the algebraic de Rham cohomology 
$H^*_{\rm dR}(Y/\Q)$ and $H^*(Y(\C);\Q)$ is given by integrating algebraic differential forms over rational cycles. 
\par
Since mirror symmetry exchanges the symplectic and the complex structures, it is expected to identify (X-tr) with (Y-alg), and (X-alg) with (Y-tr): the transcendental structure of one side corresponds to the algebraic structure of the other.
The first identification follows from a homological mirror symmetry ${\rm Fuk}(X) \simeq {\rm Perf}(Y)$ which is compatible with the Galois actions, by the results of this paper (Proposition \ref{prop61} below).
The second one would follow in the same way from the other homological mirror symmetry ${\rm Perf}(X) \simeq {\rm Fuk}(Y)$ (in case (II), with the Fukaya-Seidel category of $(Y,W)$), 
by Proposition \ref{prop61} with the roles of $X$ and $Y$ exchanged.
In case (II) this should be easier than in the situation of this paper: the Fukaya-Seidel category is constructed in \cite{Seidel} in the exact setting, where the counts of the pseudo-holomorphic polygons 
are integers and no Novikov ring is needed, so that it carries a $\Z$ structure, and not only a $\Q$ structure.
Homological mirror symmetry of this type is studied, for example, in \cite{Ueda06}, \cite{AKO06}, \cite{AKO08}, \cite{Abouzaid09}, and in the works on the relative Fukaya category discussed in Section \ref{subsec;relative}.
On the other hand, the comparison of the two rational structures on the same space is given by periods. On $Y$ these are the periods of the mirror family, 
which are in general transcendental; in case (II) they are the oscillatory integrals of algebraic differential forms (twisted by $e^{W}$) over the Lefschetz thimbles. On $X$ they are the periods of $X$ as a variety over $K'$.
\par
{\it The $\widehat{\Gamma}$-rational structure.} The quantum connection of $X$ carries, besides the $\Q$ structure $H^*(X;\Q)$ on its fibers, a $\Q$ structure on the space of its flat sections,
the $\widehat{\Gamma}$-rational structure
$$
\{\widehat{\Gamma}_X \cup (2\pi\sqrt{-1})^{\deg/2}{\rm ch}(E) \mid E \in K(X)\otimes\Q\}
$$
(\cite{Iritani09}, and independently \cite{KKP} in the framework of nc-Hodge structures). Here $K(X)$ is the topological $K$-group, 
$\widehat{\Gamma}_X = \prod_{i=1}^{n}\Gamma(1+\delta_i)$, where $\delta_1,\dots,\delta_n$ are the Chern roots of $TX$, that is, the formal roots of the total Chern class, $c(TX) = \prod_i(1+\delta_i)$ (splitting principle) 
and $\Gamma$ is Euler's Gamma function; its coefficients are expressed by Euler's constant and the values $\zeta(k)$ ($k \ge 2$) of the Riemann zeta function.
Since ${\rm ch} : K(X)\otimes\Q \to H^{\rm even}(X;\Q)$ is an isomorphism, as a $\Q$ subspace this is $\widehat{\Gamma}_X\cup(2\pi\sqrt{-1})^{\deg/2}H^{\rm even}(X;\Q)$, 
the rational cohomology twisted by the transcendental class $\widehat{\Gamma}_X$; it is different from (X-alg). 
The $\widehat{\Gamma}$-conjecture in the form of \cite{Iritani09} says that, under the isomorphism between the quantum $D$-module of $X$ and the $D$-module of the mirror family (or of the Landau-Ginzburg model), 
the $\widehat{\Gamma}$-rational structure corresponds to (Y-tr), the lattice of the vanishing cycles (or of the Lefschetz thimbles). Thus the $\widehat{\Gamma}$-rational structure describes how (Y-tr) appears on the side of $X$.
The comparison between (X-tr) and the $\widehat{\Gamma}$-rational structure is given by a fundamental solution of the quantum differential equation 
composed with the map $E \mapsto \widehat{\Gamma}_X \cup (2\pi\sqrt{-1})^{\deg/2}{\rm ch}(E)$; under mirror symmetry it corresponds to the comparison between (Y-alg) and (Y-tr), that is, to the periods of $Y$.
Thus mirror symmetry exchanges this comparison, which uses the symplectic structure of $X$, with the periods of $Y$, which use the complex structure of $Y$.
The fundamental solution is determined by descendant Gromov-Witten invariants, which are rational numbers, 
and the transcendental numbers at the large radius limit come from the $\widehat{\Gamma}$-class and from $2\pi\sqrt{-1}$. 
If the quantum connection has an irregular singularity (for example if $X$ is Fano), the comparison also involves Stokes data.
The Gamma conjectures of \cite{GGI} (see also \cite{AGIS}) concern this comparison on $X$.
\par
The two cases (I) and (II) behave differently with respect to the open-closed map.
In case (II), the open-closed map on the Fukaya-Seidel category of $(Y,W)$ has no quantum corrections: it sends a Lefschetz thimble to its class in $H_*(Y,\{{\rm Re}\,W \ll 0\};\Q)$, 
and (Y-tr) is the rational structure spanned by these classes. The relation between (Y-alg) and (Y-tr) is given by the periods, the integrals of algebraic differential forms over the Lefschetz thimbles.
On the other hand, for a compact symplectic manifold $X$ the open-closed map $\frak p$ has quantum corrections. For example, if $X$ is a compact toric manifold and $L$ is a $T^n$-orbit, 
the classical map $H(L) \to H(X)$ induced by the inclusion is zero on the fundamental class, and $\frak p$ hits the unit (Theorem \ref{thm15}) only because of the quantum corrections.
Moreover, in this case all the cohomology classes of $X$ are Hodge classes (of type $(p,p)$, represented by algebraic cycles), so that the rational structure of $H^*(X;\Q)$ of $X$ as a topological space and that of the Hodge cohomology 
$\bigoplus_pH^p(X,\Omega^p_X)$ of $X$ as a variety over $\Q$ coincide, up to the powers of $2\pi\sqrt{-1}$. Therefore the discrepancy between the two rational structures (Y-alg) and (Y-tr) of the mirror Landau-Ginzburg model 
is expected to correspond to the quantum corrections of $\frak p$ (and of the quantum connection) on $X$.
\par
For a compact K\"ahler manifold $X$ in general, the two rational structures of $X$ as a complex variety, $H^*(X;\Q)$ and the Hodge cohomology, do not coincide. For example, if $X$ is a Calabi-Yau manifold such as a complex torus, 
they are related by the periods of $X$, whose study is one of the fundamental problems in algebraic geometry.

\subsection{Homological mirror symmetry over $\mathbb Q$}
\label{subsec;HMSQ}

We consider the following situation.
Let $\bf L$ and $\F$ be as in Theorem \ref{thm11}, and let $\mathcal L$ be the resulting filtered $A_{\infty}$ category. 
Let $Y$ be a smooth projective variety defined over $\Lambda^{\Q}$. 
(In practice $Y$ is a member of a family over a punctured disk, defined over $\Q((q))$, and is regarded as 
defined over $\Lambda^{\Q}$ via a mirror map $q = q(T)$.)
The Galois group $Gal(\F/\Q)$ acts on ${\rm Perf}(Y\otimes_{\Lambda^{\Q}}\Lambda^{\F})$ semi-linearly through the second factor.

\begin{prop}\label{prop61}
Suppose that $\frak p$ hits the unit (as in Theorem \ref{thm15}) and that there exists a 
$Gal(\F/\Q)$-equivariant $\Lambda^{\F}$-linear quasi-equivalence 
$$
{\rm Tw}^{\pi}(\mathcal L\otimes_{\Lambda_0^{\F}}\Lambda^{\F}) \simeq {\rm Perf}(Y\otimes_{\Lambda^{\Q}}\Lambda^{\F}).
$$
Here ${\rm Tw}$ denotes the category of twisted complexes (a model of the triangulated closure) and 
${\rm Tw}^{\pi}$ its split closure (idempotent completion); see \cite{Seidel}. 
Then there exists an isomorphism of $\Lambda^{\Q}$ vector spaces
$$
H_*(X;\Lambda^{\Q}) \cong \bigoplus_{p,q} H^q(Y,\Omega^p_{Y/\Lambda^{\Q}})
$$
which becomes, after tensoring with $\Lambda^{\F}$ (or $\Lambda^{\C}$), the isomorphism induced by homological mirror symmetry, 
the open-closed map and the Hochschild-Kostant-Rosenberg isomorphism.
\end{prop}
\begin{proof}
Hochschild homology is invariant under quasi-equivalence and split closure, and the quasi-equivalence is 
$Gal(\F/\Q)$-equivariant. Therefore it induces a $Gal(\F/\Q)$-equivariant isomorphism 
$HH_*(\mathcal L,\mathcal L;\Lambda^{\F}) \cong HH_*({\rm Perf}(Y\otimes\Lambda^{\F}))$.
Taking the fixed point sets (Galois descent, see Section \ref{sec;intro}), we obtain 
$HH_*(\mathcal L,\mathcal L;\Lambda^{\Q}) \cong HH_*({\rm Perf}(Y))$, where the right hand side is over $\Lambda^{\Q}$.
The left hand side is isomorphic to $H_*(X;\Lambda^{\Q})$ by Theorem \ref{thm1iso}.
The right hand side is isomorphic to $\bigoplus H^q(Y,\Omega^p)$ by the Hochschild-Kostant-Rosenberg isomorphism, 
which is defined over any field of characteristic $0$.
\end{proof}

\begin{rem}\label{rem62}
\begin{enumerate}
\item
To make the isomorphism compatible with the pairings (the Poincar\'e duality on $X$ and the Mukai pairing on $Y$)\index{Mukai pairing}, 
one needs to twist the Hochschild-Kostant-Rosenberg isomorphism by $\sqrt{{\rm td}_Y}$ (\cite{Caldararu}). 
Since ${\rm td}_Y$ has rational coefficients, this does not change the rational structure.
Compatibility with the pairing on the side of $X$ follows from Theorem \ref{thm14} (Cardy relation).
\item 
To regard the member $Y$ of the mirror family over $\Q((q))$ as defined over $\Lambda^{\Q}$ by substituting the mirror map $q = q(T)$, 
we need $q(T) \in \Lambda^{\Q}$, that is, the coefficients 
of the mirror map have to be rational numbers. This is consistent with the known integrality of the Taylor coefficients of mirror maps 
(see \cite{LianYau}, \cite{KrRi}). For Greene-Plesser mirror pairs the integrality of the mirror maps is proved 
in \cite{GHHPS25} as a consequence of homological mirror symmetry over a Novikov type ring with integer coefficients; 
see Section \ref{subsec;relative}. For Batyrev mirror pairs the rationality (which is all we need) is clear, since the periods are given by GKZ hypergeometric series with rational coefficients.
\item
As explained in Section \ref{subsec;fourQ}, the period matrix of the mirror family (the comparison between (Y-alg) and (Y-tr)) should be identified with 
the comparison between (X-tr) and the $\widehat{\Gamma}$-rational structure. 
The $\widehat{\Gamma}$-class alone describes only the leading behavior near the large radius limit; this is consistent with 
the appearance of $\zeta$-values in the asymptotics of the periods near the large complex structure limit (\cite{AGIS}). 
For the Stokes data, which appear when the quantum connection has an irregular singularity, see Remark \ref{rem6gamma} (2), (3).
\item Proposition \ref{prop61} holds in the same way when the mirror of $X$ is a Landau-Ginzburg model $(Y,W)$ defined over $\Q$ (case (II) of Section \ref{subsec;fourQ}). The examples in Section \ref{sec;exa} are of this type: there 
$HH_*(\mathcal L,\mathcal L;\Lambda^{\Q})$ is identified with $\Lambda^{\Q}[Y]/(P_{\rho}(Y))$, which is the Jacobian ring 
of the mirror potential over $\Lambda^{\Q}$.
\end{enumerate}
\end{rem}

\begin{conj}\label{conj6CY}
The mirror of a Calabi-Yau manifold $X$ is a maximally degenerating family of algebraic varieties 
defined over $\Lambda_0^{\Q}$, or over $\Q[T^{-1},T]]$ in case the K\"ahler form of $X$ is rational.
\end{conj}
The same is expected, more generally, for a compact symplectic manifold whose Fukaya category is controlled by the results of this paper.
The second case is related to the Galois symmetry discussed in Section \ref{sec;anogalois} (see Remark \ref{rem5mirror}).

\subsection{Splitting of rational structures and Galois orbits}
\label{subsec;splitting}

The examples in Section \ref{sec;exa} show that the decomposition of $QH(X;\Lambda^{\Q})$ into a direct sum of fields 
is governed by the $Gal(\F/\Q)$ orbits of the objects of $\mathcal L$ 
(more precisely, of the orthogonal summands of its split closure; see Proposition \ref{prop63} below). For example, for the one point blow up of 
$\C\P^2$ the field $QH(X_{\rho};\Lambda^{\Q})$ does not split at the monotone point $\rho = 2/3$, while it splits into 
fields of degree $1$, $1$ and $2$ for $\rho \ne 2/3$.
We expect that the following phenomena, studied in the literature on the side of the mirror, can be understood from this point of view 
(see also Proposition \ref{prop64} below).
\begin{enumerate}
\item 
For K3 surfaces, mirror symmetry exchanges the algebraic (N\'eron-Severi) lattice and the transcendental lattice 
up to a hyperbolic plane (\cite{Dolgachev}). For abelian varieties, mirror symmetry is formulated in 
\cite{GLO} as a correspondence between two $\Q$-algebraic groups: the special Mumford-Tate group, and the 
Zariski closure of the image of the group of autoequivalences of the derived category, acting on $H^*(A;\Q)$ through 
algebraic correspondences. 
On the part spanned by the algebraic cycles, the transcendental and the algebraic rational structures agree up to powers of $2\pi\sqrt{-1}$ 
(cycle class map), and the discrepancy between them is concentrated in its complement (the transcendental lattice). 
Thus these results may be regarded as statements on how the comparison between the two rational structures is 
exchanged by mirror symmetry.
\item 
For Calabi-Yau threefolds there are in general no algebraic classes in the middle cohomology, and the role of the 
algebraic lattice is played by the splitting of the rational Hodge structure at special points of the moduli space, 
such as points with complex multiplication (\cite{GukovVafa}) and rank two attractor points (\cite{CdOEvS}). 
It would be interesting to describe the mirror counterpart of such points in terms of the 
Galois action on the Fukaya category, that is, in terms of the field of definition of the bounding cochains 
and of the splitting of $\mathcal L$ into Galois orbits.
\end{enumerate}

\begin{prop}\label{prop63}
In the situation of Theorem \ref{thm11}, assume that $\frak p$ hits the unit, that $QH(X;\Lambda^{\F})$ is semisimple, and that $\F$ is large enough so that 
$QH(X;\Lambda^{\F}) = \bigoplus_{i\in I}\Lambda^{\F}e_i$, where $e_i$ ($i \in I$) are the primitive idempotents. 
Then for each $i \in I$ the orthogonal summand of ${\rm Tw}^{\pi}(\mathcal L\otimes_{\Lambda_0^{\F}}\Lambda^{\F})$ on which 
$\frak q(e_i)$ acts as the identity is nonzero, and for $\sigma \in Gal(\F/\Q)$ the Galois action $\sigma_*$ maps the summand 
corresponding to $e_i$ to the summand corresponding to $\sigma(e_i)$.
\end{prop}
\begin{proof}
By Theorem \ref{thm1iso}, $\frak q$ is an isomorphism, and by Theorem \ref{theorem12} (2) it is a ring homomorphism on the cohomology. 
Hence $\frak q(e_i)$ ($i \in I$) are nonzero mutually orthogonal idempotents of $HH^0(\mathcal L,\mathcal L;\Lambda^{\F})$ whose sum is the unit. 
A decomposition of the unit of $HH^0$ into orthogonal idempotents induces a decomposition of the split closure ${\rm Tw}^{\pi}(\mathcal L\otimes\Lambda^{\F})$ into orthogonal summands, 
and the Hochschild cohomology decomposes accordingly; since $\frak q(e_i) \ne 0$, the summand corresponding to $e_i$ is nonzero. 
We recall the argument. Let $\mathcal C = {\rm Tw}^{\pi}(\mathcal L\otimes\Lambda^{\F})$ (Hochschild cohomology is Morita invariant, so $HH^0(\mathcal L) = HH^0(\mathcal C)$). 
The length zero part of a Hochschild cocycle gives a ring homomorphism $r : HH^0(\mathcal C) \to \prod_E H^0{\rm End}(E)$ to the natural transformations of the identity functor of the cohomology category $H^0\mathcal C$. 
A class in the kernel of $r$ is represented by a cocycle with vanishing length zero part (subtract the coboundary of a length zero cochain), and the product of $N$ such cocycles has length $\ge N$; 
since the Hochschild cochains are complete with respect to the length, the kernel of $r$ is topologically nilpotent, and hence an idempotent $e$ with $r(e) = 0$ (resp. $r(e) = 1$) is $0$ (resp. $1$). 
For an idempotent $e \in HH^0(\mathcal C)$, $r(e)_E$ is an idempotent of $E$, which splits in the split closed category $\mathcal C$, $E = eE\oplus(1-e)E$, and by the naturality ${\rm Hom}(eE,(1-e)E') = 0 = {\rm Hom}((1-e)E,eE')$. 
Hence $\mathcal C = e\mathcal C\oplus(1-e)\mathcal C$ is an orthogonal decomposition, $HH^0(\mathcal C) = HH^0(e\mathcal C)\oplus HH^0((1-e)\mathcal C)$, and $e$ is the unit of the first summand, since its image under $r$ is $1$ there and $0$ on the other summand. 
In particular $e\mathcal C = 0$ implies $e = 0$. 
Since $\frak q$ is defined over $\Q$, we have $\sigma_*\circ\frak q(y) = \frak q(\sigma(y))\circ\sigma_*$ (Subsection \ref{subsec;17galois}), so that $\sigma_*$ maps the summand on which $\frak q(e_i)$ acts as the identity to the one on which $\frak q(\sigma(e_i))$ does.
\end{proof}
In the situation of Proposition \ref{prop61}, the assumption that $\frak p$ hits the unit follows from the split generation.
Since $QH(X;\Lambda^{\Q})\otimes_{\Lambda^{\Q}}\Lambda^{\F} = QH(X;\Lambda^{\F})$ and $Gal(\F/\Q)$ permutes the $e_i$, 
Galois descent and Lemma \ref{lem6toric0} below show that $QH(X;\Lambda^{\Q})$ is the product of fields $\Lambda^{\F_O}$ 
indexed by the $Gal(\F/\Q)$ orbits $O \subset I$, where $\F_O$ is the fixed field of the stabilizer of a member of $O$, 
so that $[\F_O:\Q] = \# O$. 
Proposition \ref{prop63} says that this decomposition is induced, through the closed-open map, by the decomposition of the 
split closure of $\mathcal L$ into $Gal(\F/\Q)$-invariant orthogonal summands. 
Note that it is the summands, not the objects of ${\bf L}$, that are indexed by $I$. 
${\bf L}$ may contain several objects which lie in the same summand, for example the Clifford torus and the Chekanov torus 
in $\C P^2$ with weak bounding cochains having the same value of ${\rm PO}$ (see \cite{Auroux07}). 
Only when each summand contains exactly one object of ${\bf L}$, as in Theorem \ref{thm6toric} (4) below, 
the decomposition of $QH(X;\Lambda^{\Q})$ is the same as the decomposition of ${\bf L}$ into $Gal(\F/\Q)$ orbits.
In the toric case, the assumption of Proposition \ref{prop63} holds, and the Landau-Ginzburg version of Proposition \ref{prop61} 
can be proved by combining the results of \cite{fooo:toric1}, \cite{toric3}, \cite{AFOOO} with those of this paper.
We first need an elementary lemma.

\begin{lem}\label{lem6toric0}
Every finite extension of $\Lambda^{\Q}$ (contained in a fixed algebraic closure) is of the form $\Lambda^{\F}$ for a 
finite extension $\F$ of $\Q$, and $[\Lambda^{\F}:\Lambda^{\Q}] = [\F:\Q]$. 
Moreover an element of $\Lambda^{\Q}$ which is algebraic over $\Q$ belongs to $\Q$.
\end{lem}
\begin{proof}
We denote by $\frak v_T$ the $T$-adic valuation.\glsadd{syV7vt}\index{T-adic valuation@$T$-adic valuation} Let $K/\Lambda^{\Q}$ be a finite extension. 
Since $\Lambda^{\Q}$ is complete with respect to $\frak v_T$, the valuation extends uniquely to $K$, and $K$ is complete. 
We use two invariants of the extension $K/\Lambda^{\Q}$: 
the {\it ramification index}\index{ramification index} $e = [\frak v_T(K\setminus\{0\}) : \frak v_T(\Lambda^{\Q}\setminus\{0\})]$, the index of the value groups, 
and the {\it residue degree}\index{residue degree} $f = [\F:\Q]$, where 
$\F = \{x\in K \mid \frak v_T(x)\ge 0\}/\{x\in K \mid \frak v_T(x)> 0\}$ is the residue field of $K$ 
(the residue field of $\Lambda^{\Q}$ is $\Q$). 
Since $\frak v_T(\Lambda^{\Q}\setminus\{0\}) = \R$, the value group of $K$ contains $\R$ with finite index. 
Since $\R$ is divisible, it is $\R$, that is, $e = 1$. 
For a finite extension of a complete valued field one always has $ef \le [K:\Lambda^{\Q}]$, and the equality holds if the 
residue field has characteristic $0$ (the lemma of Ostrowski, see for example \cite{EnglerPrestel}). 
Hence $[K:\Lambda^{\Q}] = [\F:\Q]$. 
On the other hand, a primitive element of $\F/\Q$ is a simple root of its minimal polynomial over $\Q$, 
so by Hensel's lemma this polynomial has a root in $K$. Therefore $\F$ embeds into $K$, and since $K$ is complete, 
$\Lambda^{\F} \subseteq K$. 
Since a $\Q$-basis of $\F$ is a $\Lambda^{\Q}$-basis of $\Lambda^{\F}$, we have $[\Lambda^{\F}:\Lambda^{\Q}] = [\F:\Q] = [K:\Lambda^{\Q}]$. 
Hence $K = \Lambda^{\F}$.
The second statement was proved in Section \ref{sec;exa}.
\end{proof}

We also use the following standard fact (\cite{fooo09}, \cite{fooo:toric1}).

\begin{lem}\label{lem6toriccoord}
Let $L = L(u)$ be a toric fiber, and let $\Phi$ be a unital unipotent filtered $A_{\infty}$ isomorphism, defined over $\Lambda_0^{\C}$, between two strictly unital $T^n$-gapped filtered $A_{\infty}$ structures $\frak m$, $\frak m'$ on $H(L;\Lambda_0^{\C})$ 
(possibly with bulk deformations). Then $b \mapsto \Phi_*(b) = \sum_k\Phi_k(b,\dots,b)$ induces a bijection between the weak bounding cochains of $\frak m$ and of $\frak m'$ with ${\rm PO}'(\Phi_*(b)) = {\rm PO}(b)$ and $\frak m^b \cong \frak m'^{\Phi_*(b)}$.
In the coordinates $y = (y_1,\dots,y_n)$ of Remark \ref{rem22}, it is a coordinate change $y' = y\,(1 + f(y))$ with $f$ of positive $T$-adic valuation, so that ${\rm PO}' $ and ${\rm PO}$ differ by this coordinate change. 
In particular it induces an isomorphism of the Jacobian rings and a bijection between the critical points, preserving the critical values and the nondegeneracy.
\end{lem}
Here a filtered $A_{\infty}$ isomorphism $\Phi$ is called {\it unipotent} if $\Phi_{1,0} = {\rm id}$ and $\Phi_{0,0} = 0$, that is, if its energy zero linear part is the identity (Definition \ref{defn133}).

\begin{proof}
Since $\Phi$ is unital, $\Phi_*$ maps the Maurer-Cartan equation $\frak m(e^b) = {\rm PO}(b){\bf e}$ to $\frak m'(e^{\Phi_*(b)}) = {\rm PO}(b){\bf e}$, and $\Phi$ induces an isomorphism $\frak m^b \cong \frak m'^{\Phi_*(b)}$ (\cite[Section 4.3]{fooo09}).
Write $b = b_{1,0} + b_+$, where $b_{1,0}$ is the degree one part with coefficients at $T^0$. As in (\ref{form2525}), $b_{1,0}$ is not inserted: it is fixed as the local system $y^{\partial\beta}$, 
and $\frak m$, $\frak m'$ and $\Phi$ are taken with this local system (Subsection \ref{subsec;12local}), that is, their contributions of class $\beta$ are multiplied by $y^{\partial\beta}$ (the comparison isomorphisms decompose according to the classes $\beta$, so that the multiplication by $y^{\partial\beta}$ is compatible with them). 
Then $\Phi_*(b) = b_{1,0} + \sum_k\Phi_k(b_+,\dots,b_+)$, where the sum converges in the $T$-adic topology (the components of $b_+$ of energy zero have degree at least $3$, and their insertions are bounded by the degree, as in Subsection \ref{subsec;17galois}), and $b_{1,0}$ is not changed by $\Phi$. 
Since $\Phi$ is unipotent and gapped, $\Phi_*(b) - b$ has positive energy; its degree one part changes the coordinates $y$ by a factor $1 + f(y)$ with $f$ of positive valuation, depending on $y$ through the local system. 
This gives the form of the coordinate change.
\end{proof}

\begin{thm}\label{thm6toric}
Let $X$ be a compact toric manifold with a $T^n$-invariant symplectic form, and let 
$\frak b \in H^{\rm even}(X;\Lambda^{\C}_0)$ be a $T^n$-invariant bulk class defined over $\Q$ 
(for example $\frak b = 0$). Let ${\rm PO}^{\frak b}$ be the potential function of the toric fibers 
deformed by $\frak b$, defined by the $\Q$-model of this paper.
\begin{enumerate}
\item ${\rm PO}^{\frak b}$ is a Laurent series in $y_1,\dots,y_n$ with coefficients in $\Lambda_0^{\Q}$. 
(Here we normalize the moment polytope $P$ so that it contains the origin in its interior.) 
If $X$ is Fano and $\frak b = 0$, it coincides with the Hori-Vafa potential 
$\sum_{j} T^{-\lambda_j}y^{v_j}$, where $P = \{u \mid \langle u,v_j\rangle - \lambda_j \ge 0\}$; 
that is, each basic disk is counted with coefficient $1$.
\item The Kodaira-Spencer map of \cite{toric3} is defined over $\Lambda^{\Q}$ and gives a ring isomorphism
$$
\frak{ks}^{\frak b} : QH_{\frak b}(X;\Lambda^{\Q}) \cong {\rm Jac}({\rm PO}^{\frak b};\Lambda^{\Q}).
$$
\item Each critical point of ${\rm PO}^{\frak b}$ (in the algebraic closure of $\Lambda^{\Q}$) corresponds to a pair 
$(L(u),b)$ of a toric fiber and a weak bounding cochain $b$ which is defined over a number field. 
Let $\F$ be the Galois closure of the compositum of these number fields and ${\bf L}$ the set of these pairs. 
Then ${\bf L}$ is $Gal(\F/\Q)$-invariant, and the category $\mathcal L$ of Theorem \ref{thm11} split generates.
\item Assume moreover that all the critical points of ${\rm PO}^{\frak b}$ are nondegenerate. Then the decomposition 
$$
QH_{\frak b}(X;\Lambda^{\Q}) \cong \prod_{O} \Lambda^{\F_O}
$$
into a product of fields is indexed by the $Gal(\F/\Q)$ orbits $O$ of ${\bf L}$. Here $\F_O$ is the field of definition 
of any member of $O$, and $[\F_O:\Q] = \# O$. In particular the conclusion of Proposition \ref{prop63} holds.
\end{enumerate}
\end{thm}
\begin{proof}
We use the results of \cite{fooo:toric1}, \cite{toric3} and \cite{AFOOO}, which are proved for the de Rham models over $\R$ (or $\C$), and transfer them to the $\Q$-model of this paper by the comparison theorems of Section \ref{sec;comparison}:
by Theorems \ref{thm;comparison}, \ref{thm;comparisonq} and Proposition \ref{prop21unital} (1), the $\Q$-model (in its strictly unital form) tensored with $\R$ (and hence with $\C$) is isomorphic, by a unital unipotent (bulk deformed) isomorphism $\Phi$, to the canonical model of \cite{AFOOO}, 
and by Theorem \ref{thm;comparisonp} the open-closed maps correspond under $\Phi$ up to homotopy. Since $\Lambda^{\Q} \to \Lambda^{\C}$ is faithfully flat, a statement on a $\Lambda^{\Q}$-linear map which holds after the base change to $\Lambda^{\C}$ holds over $\Lambda^{\Q}$. (We use $\Lambda^{\C}$ rather than $\Lambda^{\R}$, since the holonomies $y_i \in \F^*$ of the local systems are not real in general.)
For the toric fibers, the canonical model of \cite{AFOOO} may be constructed with $T^n$-equivariant choices, and then it is the model used in \cite{fooo:toric1}, \cite{toric3} (as in \cite[Subsection 28.1]{AFOOO}); 
different choices give canonical models related by unital unipotent isomorphisms, to which Lemma \ref{lem6toriccoord} applies.
The parts of $\frak b$ of degree $0$ and $2$ with coefficients not in $\Lambda_+$ are incorporated as in the proof of Theorem \ref{thm17evenunit}.
\par
(1) The operations $\frak m_{k,\beta}$ (and their bulk deformations) are defined 
over $\Q$ in our construction, see (\ref{form21}). The coefficient of $y^{\partial\beta}$ is therefore a rational multiple of 
$T^{\omega_0(\beta)}$, where $\omega_0(\beta)$ is the symplectic area of the class $\beta$ regarded as a class with boundary on $L(0)$. 
Since $0$ is an interior point of $P$, we have $\omega_0(\beta) > 0$ for the classes which contribute, hence the coefficients 
lie in $\Lambda_0^{\Q}$. 
If $X$ is Fano, only the disks of Maslov index $2$ contribute to ${\rm PO}$. Their moduli spaces with one boundary marked point are compact without boundary and Fredholm regular,
each basic disk being counted with multiplicity $1$ (\cite{ChoOh}, \cite{fooo:toric1}). Hence the count does not depend on the choice of the multivalued perturbation, and 
${\rm PO}$ coincides with the Hori-Vafa potential.
\par
(2) The map $\frak{ks}^{\frak b}$ is defined using the closed-open map $\frak q$, which is defined over $\Q$ by 
Theorem \ref{theorem12}. Hence it is defined over $\Lambda^{\Q}$. 
After the base change to $\Lambda^{\C}$, by Theorem \ref{thm;comparisonq} and Lemma \ref{lem6toriccoord}, ${\rm PO}^{\frak b}$ is identified with the potential of the de Rham model by a coordinate change, 
and $\frak{ks}^{\frak b}$ with the Kodaira-Spencer map of \cite{toric3}, which is a ring isomorphism (\cite{toric3}). 
Since $\Lambda^{\Q} \to \Lambda^{\C}$ is faithfully flat, $\frak{ks}^{\frak b}$ is an isomorphism over $\Lambda^{\Q}$.
\par
(3) Since ${\rm Jac}({\rm PO}^{\frak b};\Lambda^{\Q})$ is finite dimensional, the residue field of each of its closed points 
is a finite extension of $\Lambda^{\Q}$, hence of the form $\Lambda^{\F'}$ by Lemma \ref{lem6toric0}.
A critical point $y = (y_1,\dots,y_n)$ with coordinates in $\Lambda^{\F'}$ gives $u_i$, the $T$-adic valuation of $y_i$, and 
$y_i = T^{u_i}c_i(1 + z_i)$ with $c_i \in (\F')^*$ and $z_i \in \Lambda^{\F'}_+$. 
We put $x_i = \log c_i + \log(1+z_i)$. Then $e^{\log c_i} = c_i \in (\F')^*$ and $\log(1+z_i) \in \Lambda^{\F'}_+$, 
so the corresponding $b$ is defined over $\F'$ in the sense of Definition \ref{defn21}. 
The Galois conjugate critical points correspond to $(L(u),b^{\sigma})$ by Definition \ref{defn22} and Lemma \ref{lem23}, so ${\bf L}$ is 
$Gal(\F/\Q)$-invariant. By Lemma \ref{lem6toriccoord} the objects $(L(u),b)$ correspond, after the base change to $\Lambda^{\C}$, to those of \cite{AFOOO} given by the critical points of the potential of the de Rham model, 
and the open-closed maps correspond up to homotopy (Theorem \ref{thm;comparisonp}). Hence $\frak p$ hits the unit and $\mathcal L$ split generates by \cite[Theorem 1.8]{AFOOO} (see also \cite{Ab} for an earlier result of this type); this holds also when some critical points are degenerate.
\par
(4) Since the critical points are nondegenerate, ${\rm Jac}({\rm PO}^{\frak b};\Lambda^{\Q})$ is a finite \'etale 
$\Lambda^{\Q}$-algebra, hence the product of the residue fields of its closed points. The closed points correspond to 
$Gal(\overline{\Lambda^{\Q}}/\Lambda^{\Q})$ orbits of geometric critical points, and by Lemma \ref{lem6toric0} these are the same as 
$Gal(\F/\Q)$ orbits. Combining with (2) and (3) and with the decomposition of $\mathcal L$ according to the critical points 
(\cite{AFOOO}, transferred by Lemma \ref{lem6toriccoord}), we obtain (4).
\end{proof}

\begin{rem}\label{rem6toric}
\begin{enumerate}
\item The examples in Section \ref{sec;exa} are special cases of Theorem \ref{thm6toric}.
For the one point blow up of $\C\P^2$ with $\rho = 2/3$ there is only one orbit, and $QH(X;\Lambda^{\Q})$ is a field of degree $4$ 
over $\Lambda^{\Q}$; for $\rho \ne 2/3$ there are three orbits, of sizes $1$, $1$ and $2$.
\item In the toric case the other pair is also known to correspond: 
Iritani \cite{Iritani09} proved that for compact toric orbifolds the $\widehat{\Gamma}$-integral structure 
matches the natural integral structure (given by Lefschetz thimbles) of the mirror Landau-Ginzburg model (Y-tr). 
Thus, in the toric case, both (Y-alg) and (Y-tr) of the mirror Landau-Ginzburg model are identified with structures on the side of $X$ (Section \ref{subsec;fourQ}): (X-tr) with (Y-alg) by Theorem \ref{thm6toric} 
and the $\widehat{\Gamma}$-rational structure with (Y-tr) by \cite{Iritani09}. 
Note that \cite{Iritani09} is formulated at the level of the quantum $D$-module (that is, with the parameter $z$), 
while Theorem \ref{thm6toric} is formulated at the level of Hochschild homology, which corresponds to its $z \to 0$ limit: 
at $z = 0$ the mirror isomorphism of \cite{Iritani09} gives Batyrev's presentation of the quantum cohomology, and we expect that it corresponds to the Kodaira-Spencer map of \cite{toric3} used in Theorem \ref{thm6toric} 
(the mirror map being absorbed into the bulk deformation); \cite{toric3} does not discuss the quantum $D$-module, and we do not discuss this comparison further. 
The first identification concerns the rational structures on the fibers, and the second one the rational structures on the flat sections; 
they are related by the comparison between (X-tr) and the $\widehat{\Gamma}$-rational structure, which corresponds to the periods of the mirror (Section \ref{subsec;fourQ}).
\item If some critical points are degenerate, ${\rm Jac}({\rm PO}^{\frak b};\Lambda^{\Q})$ is not reduced. 
Items (1), (2) and (3) of Theorem \ref{thm6toric} still hold; in particular the split generation is proved in \cite{AFOOO} 
including the degenerate case. Only the decomposition into fields in (4) has to be 
replaced by the decomposition of ${\rm Jac}({\rm PO}^{\frak b};\Lambda^{\Q})$ into local Artinian $\Lambda^{\Q}$-algebras, 
which are again indexed by the $Gal(\F/\Q)$ orbits $O$ of the critical points, and whose residue fields are $\Lambda^{\F_O}$; 
here $\F_O$ is the field of definition of a member of $O$, as in Theorem \ref{thm6toric} (4).
\end{enumerate}
\end{rem}

\begin{rem}\label{rem6gamma}
The other direction of mirror symmetry for toric manifolds, in which $X$ is regarded as a complex manifold, 
gives a different relation between the Galois action and the $\widehat{\Gamma}$-conjecture.
\begin{enumerate}
\item 
As explained in Section \ref{subsec;fourQ}, in this direction ${\rm Perf}(X)$ is expected to be equivalent to the Fukaya-Seidel category of the mirror 
Landau-Ginzburg model $(((\Lambda^{\C})^{\times})^n,{\rm PO})$, and the Lefschetz thimbles of ${\rm PO}$ give a full exceptional collection on the 
Fukaya-Seidel side. On the other side, the derived category of a smooth projective toric variety has a full exceptional collection 
(\cite{Kawamata}, see also \cite{BFK}).
\item 
Gamma conjecture II (\cite{GGI}) states that, at a point where the quantum cohomology is semisimple, the asymptotic basis of 
the quantum connection is given by $\widehat{\Gamma}_X {\rm Ch}(E_i)$ for a full exceptional collection $(E_1,\dots,E_N)$, 
and that mutations of the asymptotic basis correspond to mutations of the exceptional collection. 
It is proved for toric Fano manifolds in \cite{FangZhou}, using oscillatory integrals over Lefschetz thimbles. 
Gamma conjecture I is proved for toric Fano manifolds satisfying a version of Conjecture $\mathcal O$ in \cite{GalkinIritani}, 
while counterexamples to the original form of Gamma conjecture I among toric Fano manifolds, together with modified forms, 
are given in \cite{GHIKLS}.
\item 
Each element of the asymptotic basis is associated with a critical point $p_i$ of ${\rm PO}$. 
Through $p_i$, the exceptional object $E_i$ (which is defined over $\Q$, indeed over $\Z$) corresponds to the object 
$(L(u_i),b_i)$ of Theorem \ref{thm6toric}. (These are related to $p_i$ through the two different homological mirror symmetries: 
$E_i$ to the Lefschetz thimble of $p_i$ under ${\rm Perf}(X) \simeq {\rm FS}$, and $(L(u_i),b_i)$ to the matrix factorization supported at $p_i$ under ${\rm Fuk}(X) \simeq {\rm MF}({\rm PO})$.) The field of definition $\F_i$ of $(L(u_i),b_i)$ is in general a nontrivial extension of $\Q$.
This correspondence cannot be $Gal(\F/\Q)$-equivariant in general. 
For example, for the one point blow up of $\C\P^2$ with $\rho = 2/3$, the four critical points are permuted transitively by 
$Gal(\F/\Q) \cong S_4$ and none of them is defined over $\Q$, while the derived category has a full exceptional collection 
of four line bundles, all defined over $\Q$.
The set $\{u_i\}$ of critical values is $Gal(\F/\Q)$-invariant, and $\sigma \in Gal(\F/\Q)$ permutes its elements. 
However the asymptotic basis and the Stokes matrix (that is, the Gram matrix of the Euler form of the exceptional collection) 
depend on the order of the critical values according to their arguments in $\C$. 
Therefore the permutation induced by $\sigma$ does not preserve the Euler form in general, and is not realized by 
mutations or autoequivalences.
\item 
In other words, Gamma conjecture II concerns the $\widehat{\Gamma}$-rational structure on the flat sections, and depends essentially on the choice of an embedding 
$\F \subset \C$ (an archimedean place), while the Galois symmetry of this paper concerns (X-tr) and does not 
depend on such a choice. The two are related through the $\widehat{\Gamma}$-class, that is, through periods, in accordance with 
the picture of Section \ref{subsec;fourQ}.
An exception is the complex conjugation, which reverses the arguments of the critical values; we expect that it corresponds to 
passing to the dual exceptional collection (with the reversed order). 
It would be interesting to find out what, if anything, realizes the permutations of critical points induced by other elements of 
$Gal(\F/\Q)$ on the side of the derived category of $X$.
\item 
We remark that the ``Galois action'' in \cite[Section 2.2]{Iritani09}, which is also used in the proof of Gamma conjecture II 
for del Pezzo surfaces in \cite{HKLS}, is the action of the deck transformations of the K\"ahler moduli space 
(the action of $H^2(X;\Z)$, corresponding to tensoring with line bundles). It is different from the action of $Gal(\F/\Q)$ 
in Theorem \ref{thm11}, but it corresponds to the Galois symmetry of Section \ref{sec;anogalois}.
In fact, as explained in \cite{fukaya:galois}, when $[\omega]$ is integral, the automorphism $T^{1/m} \mapsto e^{2\pi\sqrt{-1}/m}T^{1/m}$ of 
$\F[T^{-1},T^{1/m}]]$ over $\F[T^{-1},T]]$ is the monodromy around $T = 0$, that is, the deck transformation of the 
K\"ahler moduli space in the direction of $[\omega] \in H^2(X;\Z)$. 
Thus the group $\Z_m \rtimes Gal(\F/\Q)$ of Section \ref{sec;anogalois} contains both the (restriction to the direction $[\omega]$ of the) 
action used in \cite{Iritani09}, \cite{HKLS} and the arithmetic Galois action of this paper. 
We note that \cite{Iritani09} uses the action of the whole group $H^2(X;\Z)$, which is natural from the point of view of 
algebraic geometry. From the point of view of symplectic geometry, the direction of $[\omega]$ is distinguished: 
the Novikov ring has a single variable $T$ recording the symplectic area, and it is the deck transformation in this direction 
that appears as a Galois symmetry of Floer theory. 
It would be interesting to study Gamma conjecture II from the point of view of this combined action; 
note that the former is compatible with the exceptional collections (it corresponds to tensoring with a line bundle), while the 
latter is not, by item (3).
\end{enumerate}
\end{rem}

In the Calabi-Yau case, where ${\rm Perf}(Y)$ has no nontrivial orthogonal decomposition, the relevant statement 
concerns the Chern characters of objects defined over $\Q$, as follows.

\begin{defn}\label{defn6descent}
For $\sigma \in Gal(\F/\Q)$ and an object $\mathcal E$ of ${\rm Tw}^{\pi}(\mathcal L\otimes\Lambda^{\F})$ we denote by $\sigma_*\mathcal E$ the object obtained by applying $\sigma$ to the objects $(L,b)$ (that is, $(L,b) \mapsto (L,b^{\sigma})$) and to the coefficients;
this is a strict semi-linear action by Lemma \ref{lem23}. A {\it Galois descent datum}\index{Galois descent datum} on $\mathcal E$ is a family of isomorphisms $\varphi_{\sigma} : \sigma_*\mathcal E \to \mathcal E$ satisfying
$\varphi_{\sigma\tau} = \varphi_{\sigma}\circ\sigma_*(\varphi_{\tau})$ for all $\sigma,\tau$. The same definition applies to ${\rm Perf}(Y\otimes_{\Lambda^{\Q}}\Lambda^{\F})$. 
In Proposition \ref{prop61} and below, a $Gal(\F/\Q)$-equivariant quasi-equivalence means one which commutes with the actions up to natural isomorphisms satisfying the cocycle condition, so that it transports Galois descent data.
\end{defn}

In the situation of Proposition \ref{prop61}, let $V_{\rm alg} \subset \bigoplus_p H^p(Y,\Omega^p_{Y/\Lambda^{\Q}})$ be the 
$\Lambda^{\Q}$ subspace spanned by ${\rm ch}(E)\sqrt{{\rm td}_Y}$ for $E \in {\rm Perf}(Y)$ (over $\Lambda^{\Q}$).
Let $V_{\rm Lag} \subset H_*(X;\Lambda^{\Q})$ be the $\Lambda^{\Q}$ subspace spanned by $\frak p(1_{\mathcal E})$, where 
$\mathcal E$ runs over objects of ${\rm Tw}^{\pi}(\mathcal L\otimes\Lambda^{\F})$ equipped with a Galois descent datum (Definition \ref{defn6descent}), 
and $1_{\mathcal E} \in HH_0$ is the class of its identity morphism.
For example, for every $(L,b) \in {\bf L}$, $\bigoplus_{\sigma \in Gal(\F/\Q)}(L,b^{\sigma})$ carries the canonical descent datum permuting the summands (Lemma \ref{lem23}), 
and hence $\sum_{\sigma \in Gal(\F/\Q)}\frak p(1_{(L,b^{\sigma})}) = \frak p(1_{\oplus_\sigma(L,b^{\sigma})}) \in V_{\rm Lag}$.

\begin{prop}\label{prop64}
In the above situation, the isomorphism of Proposition \ref{prop61} (with the Hochschild-Kostant-Rosenberg isomorphism twisted by $\sqrt{{\rm td}_Y}$) 
maps $V_{\rm Lag}$ onto $V_{\rm alg}$.
\end{prop}
\begin{proof}
Put $G = Gal(\F/\Q)$, $Y_{\F} = Y\otimes_{\Lambda^{\Q}}\Lambda^{\F}$, and let $\pi : Y_{\F} \to Y$ be the projection, which is finite \'etale and Galois with group $G$, since $\Lambda^{\F} = \Lambda^{\Q}\otimes_{\Q}\F$.
We use the following form of Galois descent (compare \cite{stacks}, Chapter ``Descent'', and \cite[Appendix D]{LurieSAG}), in which the descent data are those of Definition \ref{defn6descent}, that is, isomorphisms in the homotopy category satisfying the cocycle condition there:
\begin{enumerate}
\item[(i)] For $E_0 \in {\rm Perf}(Y)$, $\pi^*E_0$ has the canonical descent datum.
\item[(ii)] Conversely, if $E \in {\rm Perf}(Y_{\F})$ has a descent datum $\{\varphi_{\sigma}\}$, then $E \cong \pi^*E_0$ for some $E_0 \in {\rm Perf}(Y)$.
\end{enumerate}
(i) is obvious. For (ii), since $\Lambda^{\F}\otimes_{\Lambda^{\Q}}\Lambda^{\F} \cong \prod_{\sigma\in G}\Lambda^{\F}$, we have $\pi^*\pi_*E \cong \bigoplus_{\sigma\in G}\sigma_*E$, and by the adjunction 
${\rm End}_{D(Y)}(\pi_*E) \cong {\rm Hom}_{D(Y_{\F})}(\pi^*\pi_*E,E) \cong \bigoplus_{\sigma}{\rm Hom}_{D(Y_{\F})}(\sigma_*E,E)$. Let $a_{\sigma} \in {\rm End}_{D(Y)}(\pi_*E)$ correspond to $\varphi_{\sigma}$. The cocycle condition 
$\varphi_{\sigma\tau} = \varphi_{\sigma}\circ\sigma_*(\varphi_{\tau})$ gives $a_{\sigma}a_{\tau} = a_{\sigma\tau}$, so that $e = |G|^{-1}\sum_{\sigma}a_{\sigma}$ is an idempotent of $\pi_*E$ in $D(Y)$ (here we use that the characteristic is $0$). 
Idempotents split in $D_{\rm qc}(Y)$, since it is a triangulated category with direct sums (\cite[Proposition 3.2]{BokstedtNeeman}), and a direct summand of a perfect complex is perfect, since the perfect complexes are the compact objects of $D_{\rm qc}(Y)$ ($Y$ is quasi-compact and quasi-separated; \cite[Theorem 3.1.1]{BondalVdB}); let $E_0 \in {\rm Perf}(Y)$ be the image of $e$. Then $\pi^*E_0$ is the image of $\pi^*e$ acting on $\bigoplus_{\sigma}\sigma_*E$, 
where $\pi^*a_{\tau}$ permutes the summands by the isomorphisms $\varphi$; the projection to the summand $\sigma = 1$ restricts to an isomorphism from the image of $\pi^*e$ onto $E$, with the inverse $x \mapsto \pi^*e(x)$ ($x$ in the summand $\sigma = 1$), up to the factor $|G|$. 
Hence $\pi^*E_0 \cong E$. (Thus no homotopy coherent descent data are needed: the averaging uses only the homotopy category, the splitting of idempotents and the invertibility of $|G|$.)
\par
The equivariant quasi-equivalence of Proposition \ref{prop61} transports the Galois descent data, and hence, by (i) and (ii), the objects of ${\rm Tw}^{\pi}(\mathcal L\otimes\Lambda^{\F})$ with descent data correspond, up to isomorphism, to the objects $\pi^*E_0$, $E_0 \in {\rm Perf}(Y)$.
\par
The class $1_{\mathcal E} \in HH_0$ of the identity morphism (the Dennis trace, or categorical Chern character) is preserved by 
quasi-equivalences, and, if $\mathcal E$ has a descent datum, it is fixed by $Gal(\F/\Q)$, hence lies in the $\Lambda^{\Q}$ structure of Proposition \ref{prop61}.
The Hochschild-Kostant-Rosenberg isomorphism twisted by $\sqrt{{\rm td}_Y}$ maps the class of $E \in {\rm Perf}(Y)$ to 
${\rm ch}(E)\sqrt{{\rm td}_Y}$ (\cite{Caldararu}). This is proved in \cite{Caldararu} over $\C$; since it is an identity between algebraically defined classes, it holds over any field of characteristic $0$, 
in particular over $\Lambda^{\Q}$ (by the Lefschetz principle, embedding the finitely generated field over which $Y$ and $E$ are defined into $\C$).
Hence the isomorphism of Proposition \ref{prop61} maps $V_{\rm Lag}$ onto $V_{\rm alg}$.
\end{proof}

Thus, through Proposition \ref{prop64}, the part of the (Y-alg) structure of $Y$ spanned by the algebraic cycles 
(which is where the (Y-alg) and (Y-tr) structures agree up to powers of $2\pi\sqrt{-1}$) corresponds to the part of 
$H_*(X;\Lambda^{\Q})$ spanned by Galois orbits of Lagrangian branes. This gives a precise meaning, on the side of $X$, 
to the algebraic lattice appearing in item (1) above.

\begin{rem}\label{rem65}
A typical source of objects with nontrivial Galois orbits in the Calabi-Yau case is the following.
Let $y \in Y(\F)$ be a point defined over a number field $\F$. The skyscraper sheaf $\mathcal O_y$ is defined over $\F$, 
and $\mathcal O_{y^{\sigma}} = (\mathcal O_y)^{\sigma}$. 
In the SYZ picture $\mathcal O_y$ corresponds to a Lagrangian torus fiber $L$ with a weak bounding cochain $b$ 
(including its degree one part, that is, a flat $\C^*$ local system). We expect that $b$ is defined over $\F$ in the 
sense of Definition \ref{defn21}, and that $(L,b^{\sigma})$ corresponds to $\mathcal O_{y^{\sigma}}$.
For example, torsion points of an abelian variety correspond to local systems with holonomy in roots of unity, 
and the corresponding $\F$ is a cyclotomic field. 
This is where the field of definition of bounding cochains, which is the main issue of this paper, enters the Calabi-Yau case.
\end{rem}

\subsection{Comparison with the relative Fukaya category}
\label{subsec;relative}

Homological mirror symmetry for Calabi-Yau hypersurfaces in projective space was proved in \cite{Sheridan15}, 
and for generalized Greene-Plesser mirrors in \cite{SheridanSmith}, using Seidel's relative Fukaya category 
$\mathcal F(X,D)$ of $X$ relative to a normal crossing divisor $D$ supporting an ample divisor.
The relative Fukaya category was constructed in \cite{PerutzSheridan} under a semipositivity assumption, 
and it is linear over a ring of power series with integer coefficients.
Its bulk deformed version and its open-closed maps are constructed in \cite{Sheridan25}.
Based on this, homological mirror symmetry over a Novikov type ring with integer coefficients 
(arithmetic homological mirror symmetry, proposed by Lekili-Perutz \cite{LekiliPerutz}) 
is proved for Greene-Plesser mirror pairs in all characteristics for which the mirror family has good reduction 
\cite{GHHPS25}, and for a large class of Batyrev mirror pairs in characteristic $0$ and in all but finitely many positive characteristics 
\cite{GHHPS24}. As a byproduct, the integrality of the Taylor coefficients of the mirror maps is proved for Greene-Plesser 
mirror pairs in \cite{GHHPS25}.
\par
We emphasize the difference between their approach and ours. 
The objects of $\mathcal F(X,D)$ are Lagrangian submanifolds which are exact in $X \setminus D$, and the deformation 
from the exact Fukaya category of $X\setminus D$ is controlled by the formal variables associated to the components 
of $D$, together with a versality argument. Bounding cochains do not appear, and in particular the question of their field of 
definition, which is the main issue of this paper, does not arise. 
On the other hand, the objects with nontrivial Galois orbits discussed in Section \ref{sec;exa} and in Remark \ref{rem65} 
(for example torus fibers with nonunitary local systems) are not objects of $\mathcal F(X,D)$.
Moreover the cyclic structure and the compatibility of the open-closed map with the pairing, which are 
needed to relate homological mirror symmetry to Hodge theoretic mirror symmetry (\cite{GPS}), 
are provided over $\Q$ by Theorems \ref{thm11}, \ref{themp} and \ref{thm14} of this paper.
\par
To combine the two approaches we need the following comparison.

\begin{conj}\label{conj66}
Let $\mathcal F(X,D)\otimes\Lambda^{\Q}$ be the base change of the relative Fukaya category to $\Lambda^{\Q}$, 
where the formal variable associated to a component $D_i$ of $D$ is specialized to $T^{\omega(\beta_i)}$ for the 
corresponding class $\beta_i$. 
Then there exist, for each object $L$ of $\mathcal F(X,D)$, a bounding cochain $b_L$ of $L$ defined over $\Q$, and a 
cyclic, unital filtered $A_{\infty}$ functor 
$$
\mathcal F(X,D)\otimes\Lambda^{\Q} \to \mathcal L, \qquad L \mapsto (L,b_L),
$$
which is a quasi-equivalence onto its image. Here $\mathcal L$ is the category of Theorem \ref{thm11}, with ${\bf L}$ containing $(L,b_L)$.
Moreover this functor is compatible with the open-closed maps: the composition of the induced map on the Hochschild homology with $\frak p$ is the open-closed map of $\mathcal F(X,D)$ (\cite{Sheridan25}) 
tensored with $\Lambda^{\Q}$, as maps to $QH(X;\Lambda^{\Q})$.
\end{conj}

\begin{rem}\label{rem6COrel}
Conjecture \ref{conj66} is closely related to the expectation that the quantum cohomology of $X$ is recovered from the Hochschild cohomology of the relative Fukaya category.
According to Seidel \cite{SeidelICM}, $\mathcal F(X,D)$ is a deformation of the exact Fukaya category of $X\setminus D$, whose deformation theory is controlled by the symplectic cohomology $SH(X\setminus D)$; 
see \cite{Sheridan20} for the versality of this deformation and the relation between the absolute and the relative Fukaya categories. The Hochschild cohomology of the wrapped Fukaya category of $X\setminus D$ is isomorphic to $SH(X\setminus D)$ (\cite{Ganatra13}), 
and under certain conditions on the Kodaira dimensions of $X$ and of $X\setminus D$ the quantum cohomology $QH(X)$ is the cohomology of a natural deformation of the symplectic cochain complex of $X\setminus D$ (\cite{BSV22}, see also \cite{BES24}).
The closed-open map $QH(X) \to HH^*(\mathcal F(X,D))$ for the (big) relative Fukaya category is constructed in \cite{Sheridan25}; the criteria for it to be an isomorphism are \cite[Theorem A]{GPS} and \cite[Theorem 9]{Ganatra16}, under assumptions on the relative Fukaya category.
\par
Since $\mathcal F(X,D)$ is defined over a ring of power series with integer coefficients, such an isomorphism gives a $\Q$ (indeed $\Z$) structure on $HH^*(\mathcal F(X,D)\otimes\Lambda^{\Q})$ which corresponds to $H^*(X;\Q)$. 
On the other hand, by Theorems \ref{themp} and \ref{thm14}, if $\frak p$ is an isomorphism, then $HH^*(\mathcal L,\mathcal L;\Lambda^{\Q}) \cong QH(X;\Lambda^{\Q})$ with the $\Q$ structure $H^*(X;\Q)$. 
Thus the consequence of Conjecture \ref{conj66} at the level of Hochschild (co)homology is consistent with these results: the two $\Q$ structures on $QH(X)$, the one from $\mathcal F(X,D)$ and the one from the Galois descent in this paper, should coincide.
The conjecture itself, which asks for a functor, does not follow from the isomorphisms of the Hochschild (co)homology; it requires a geometric comparison of the perturbation schemes of \cite{PerutzSheridan}, \cite{Sheridan25} (using the divisor $D$) and of this paper (using Kuranishi structures and multisections).
\end{rem}

\begin{cor}\label{cor67}
Let $(X,Y)$ be a Greene-Plesser mirror pair as in \cite{GHHPS25}, or a Batyrev mirror pair as in \cite{GHHPS24}, 
and assume Conjecture \ref{conj66}. 
Then the assumptions of Proposition \ref{prop61} are satisfied, after enlarging ${\bf L}$ by Galois orbits of objects as in 
Theorem \ref{thm15}. Therefore 
$$
H_*(X;\Lambda^{\Q}) \cong \bigoplus_{p,q} H^q(Y,\Omega^p_{Y/\Lambda^{\Q}}),
$$
compatibly with the pairings, and the conclusion of Proposition \ref{prop64} holds.
\end{cor}
\begin{proof}
Let $\mathcal G \subset \mathcal F(X,D)$ be the full subcategory of the split generators used in \cite{GHHPS25}, \cite{GHHPS24} (\cite{Sheridan15}, \cite{SheridanSmith}), and let $F : \mathcal F(X,D)\otimes\Lambda^{\Q} \to \mathcal L$ be the functor of Conjecture \ref{conj66}.
\par
{\it Step 1.} By \cite{GHHPS25}, \cite{GHHPS24}, the split closure of $\mathcal F(X,D)\otimes\Lambda^{\Q}$ is quasi-equivalent to ${\rm Perf}(Y)$ over $\Lambda^{\Q}$. 
Here we substitute the mirror map, whose coefficients are rational (Remark \ref{rem62} (2)), and the quasi-equivalence is $\Lambda^{\Q}$-linear since both sides are obtained by base change from structures over a ring with integer coefficients.
\par
{\it Step 2.} The split generators $\mathcal G$ in \cite{GHHPS25}, \cite{GHHPS24} are compact (immersed) Lagrangian submanifolds in $X\setminus D$, so that they give objects of $\mathcal L$ through $F$. 
The unit of $QH(X)$ is in the image of the open-closed map of $\mathcal F(X,D)$ restricted to $HH_*(\mathcal G)$: by \cite{PerutzSheridanAuto}, the equivalence of the split closure of $\mathcal G$ with ${\rm Perf}(Y)$ of a maximally degenerating mirror family implies that the generation criterion holds.
By the compatibility in Conjecture \ref{conj66}, the unit is in the image of $\frak p$ restricted to $HH_*(F(\mathcal G))$. By the generation criterion for $\mathcal L$ (\cite{Ab}, \cite{AFOOO}; see Theorem \ref{thm15}), $F(\mathcal G)$ split generates ${\rm Tw}^{\pi}(\mathcal L\otimes\Lambda^{\F})$.
Since $F$ is a quasi-equivalence onto its image, we obtain quasi-equivalences
$$
{\rm Tw}^{\pi}(\mathcal L\otimes\Lambda^{\F}) \simeq {\rm Tw}^{\pi}(\mathcal F(X,D)\otimes\Lambda^{\F}) \simeq {\rm Perf}(Y\otimes_{\Lambda^{\Q}}\Lambda^{\F}).
$$
\par
{\it Step 3.} The functor $F$ and the quasi-equivalence of Step 1 are defined over $\Lambda^{\Q}$, and the objects $(L,b_L)$ are defined over $\Q$; hence their base changes to $\Lambda^{\F}$ commute strictly with the actions of $Gal(\F/\Q)$.
The quasi-inverse of the split closure of $F\otimes\Lambda^{\F}$ commutes with the actions up to natural isomorphisms satisfying the cocycle condition. Therefore the composition is a $Gal(\F/\Q)$-equivariant quasi-equivalence in the sense of Definition \ref{defn6descent}, 
and the assumptions of Proposition \ref{prop61} are satisfied ($\frak p$ hits the unit by Step 2). The objects of ${\bf L}$ other than the images of $F$, for example the Galois orbits of objects as in Theorem \ref{thm15}, do not change the split closure by Theorem \ref{thm15}.
\par
{\it Step 4.} Propositions \ref{prop61} and \ref{prop64} give the isomorphism and the last statement. The compatibility with the pairings follows from Remark \ref{rem62} (1) and Theorem \ref{thm14}.
\end{proof}

In the situation of Corollary \ref{cor67}, all the objects coming from $\mathcal F(X,D)$ are defined over $\Q$, 
and the Galois action enters only through other objects, such as those in Remark \ref{rem65}. 
It would be interesting to describe, in the Greene-Plesser and Batyrev cases, the bounding cochains $(L,b)$ 
mirror to points $y \in Y(\overline{\Q})$ and their fields of definition.

\section{Rationality theorems}
\label{sec;rational}

In this section we state 
several theorems which state 
that if a Lagrangian submanifold and its bounding cochain have nontrivial 
Floer homology, then they become 
automatically rational in certain situations (Section \ref{subsec;rationality}). 
In the monotone case the bounding cochains are moreover defined over the ring of algebraic integers 
(Section \ref{subsec;integrality}), so that they can be reduced modulo primes (Section \ref{subsec;modp}).
\par
We first recall the notion of rationality of Lagrangian submanifolds, which is used in this section and in Section \ref{sec;anogalois}.
Let $(X,\omega)$ be a compact symplectic manifold
with $[\omega] \in H^2(X;\Z)$.
We take a complex line bundle $\mathcal P$ with a unitary connection
$\nabla$ whose curvature is $-2\pi\sqrt{-1}\,\omega$, so that the first Chern form of $(\mathcal P,\nabla)$ is $\omega$.
\begin{defn}\label{defn5prequantum}
Such $(\mathcal P,\nabla)$ is called a {\it prequantum bundle}\index{prequantum bundle}\glsadd{syP5p}.
\end{defn}
\begin{defn}\label{defn5rational}\index{rational Lagrangian submanifold}\index{m-rational@$m$-rational Lagrangian submanifold}
Let $((X,\omega),(\mathcal P,\nabla))$ be as above.
Since $\omega\vert_L = 0$, the restriction of $(\mathcal P,\nabla)$ to a Lagrangian submanifold $L$ is flat.
A Lagrangian submanifold $L$ of $X$ is said to be 
{\it rational} if the image of the holonomy representation
$$
hol_{\mathcal P} : \pi_1(L) \to U(1)
$$
is contained in $\exp(2\pi\sqrt{-1}\Q)$, that is, consists of roots of unity.
\par
We write $\mathcal P(L)$ for
the element 
$$
\frac{\log hol_{\mathcal P}}{2\pi\sqrt{-1}}  \in \frac{H^1(L;\R)}{H^1(L;\Z)}.
$$
$L$ is rational if and only if $\mathcal P(L) \in H^1(L;\Q)/H^1(L;\Z)$.
For $m\in \Z_+$, we say $L$ is {\it $m$-rational} if 
$m\mathcal P(L) = 0 \in H^1(L;\R)/H^1(L;\Z)$.
$L$ is said to be Bohr-Sommerfeld\index{Bohr-Sommerfeld Lagrangian submanifold} if it is $1$-rational.
\end{defn}

\subsection{Rationality}
\label{subsec;rationality}

\begin{thm}\label{them51}
Let $(X,\omega)$ be a 
compact toric manifold with $[\omega] \in H^2(X;\Z)$.
We fix a prequantum bundle $(\mathcal P,\nabla)$.
Let $L \subset X$ be a spin Lagrangian submanifold 
and $b$ its bounding cochain.
Assume that $HF((L,b),(L,b);\Lambda^{\C}) \ne 0$.
Then:
\begin{enumerate}
\item
If $L$ is a $T^n$-orbit and $b \in H^1(L;\Lambda_0^{\C})$, then $L$ is rational, and there exists a finite extension $\mathbb F$ of $\Q$ 
such that $b$ is defined over $\mathbb F$ up to gauge equivalence (Definition \ref{defn2gauge}).
\item 
Suppose that all the critical points of the potential function ${\rm PO}$ are nondegenerate.
Then there exist a finite extension $\mathbb F$ of $\Q$ and a bounding cochain $b'$ of $L$ which is defined over $\mathbb F$, 
such that $(L,b)$ and $(L,b')$ are isomorphic objects of the Fukaya category over $\Lambda^{\C}$.
\end{enumerate}
\end{thm}
See Proposition \ref{prop6higher} for $b$ with components of higher degree in (1).
In (2) we do not claim that $b$ is gauge equivalent to $b'$. To show this, one would need to know that $(L,b')$ is not isomorphic to $(L,b)$ unless $b'$ is gauge equivalent to $b$, for example that $HF((L,b),(L,b'))$ is different from $HF((L,b),(L,b))$ in that case. This is not known in general.
\begin{rem}
The proof works in more general situation than toric manifold.
Since it is not so clear what is the best condition to be assumed 
we state the toric case in Theorem \ref{them51}.
\par
On the other hand, the statement of Theorem \ref{them51} 
does not hold in certain cases especially the Calabi-Yau case.
In fact if $X$ admits an SYZ fibration, all the fibers are (likely to be)
unobstructed and have non trivial Floer homology.
However only countably many of them are rational.
\par
It seems that one can prove the conclusion in case $X$ is 
Fano in certain sense.
\end{rem}

The following conjecture generalizes Theorem \ref{thm6toric} to projective varieties.

\begin{conj}\label{conj6proj}
Let $(X,\omega)$ be a projective algebraic variety with a K\"ahler form $\omega$, $[\omega] \in H^2(X;\Z)$. 
Then there exist a finite Galois extension $\F$ of $\Q$ and a finite set ${\bf L} = \{(L,b)\}$ of pairs of rational relatively spin 
Lagrangian submanifolds and their bounding cochains, such that each $b$ is defined over $\F$, ${\bf L}$ is $Gal(\F/\Q)$-invariant, and 
the closed-open map 
$$
\frak q : QH(X;\Lambda^{\Q}) \to HH^*(\mathcal L,\mathcal L;\Lambda^{\Q})
$$
is an isomorphism.
\end{conj}

We first prove Theorem \ref{them51} (1), that is, the case when $L$ is a $T^n$-orbit $L(u) = \mu^{-1}(u)$, $u \in {\rm Int}\,P$, 
where $\mu : X \to P$ is the moment map. We use the following lemma.

\begin{lem}\label{lem62}
Let $K$ be a finite extension field of $\Lambda^{\Q}$ and $R \subset K$ a subring which is finite (or more generally integral) 
over $\Lambda_0^{\Q}$. Then there exists a finite extension $\F$ of $\Q$ such that $K = \Lambda^{\F}$ and $R \subseteq \Lambda_0^{\F}$.
\end{lem}
\begin{proof}
By Lemma \ref{lem6toric0}, $K = \Lambda^{\F}$ for a finite extension $\F$ of $\Q$.
The $T$-adic valuation $\frak v_T$ of $\Lambda^{\Q}$ extends uniquely to $K$, and it is the $T$-adic valuation of $\Lambda^{\F}$.
Let $x \in R$. Then $x$ satisfies an equation $x^d + a_{d-1}x^{d-1} + \dots + a_0 = 0$ with $a_i \in \Lambda_0^{\Q}$.
If $\frak v_T(x) < 0$, then $\frak v_T(x^d) < \frak v_T(a_ix^i)$ for $i < d$, which is a contradiction.
Hence $\frak v_T(x) \ge 0$, that is, $x \in \Lambda_0^{\F}$.
\end{proof}

\begin{proof}[Proof of Theorem \ref{them51} (1)]
We write $b = \sum x_i e_i$ in the standard basis and put $y_i = T^{u_i}e^{x_i}$. 
\par
{\it Step 1.} By \cite{fooo:toric1}, \cite{toric3}, $HF((L(u),b),(L(u),b);\Lambda^{\C}) \ne 0$ if and only if 
$y = (y_1,\dots,y_n)$ is a critical point of the potential function ${\rm PO}$, and $\frak v_T(y_i) = u_i$ with $u \in {\rm Int}\,P$, 
where $P$ is the moment polytope of $X$.
Here we use the potential function defined by the $\Q$-model of this paper. It is a series in $y_1^{\pm 1},\dots,y_n^{\pm 1}$ 
with coefficients in $\Lambda^{\Q}$, which converges on $\frak v_T^{-1}({\rm Int}\,P)$ (Theorem \ref{thm6toric} (1)).
Since $HF$ over $\Lambda^{\C}$ is invariant under the change of the model, the same conclusion holds for our ${\rm PO}$.
\par
{\it Step 2.} The set of critical points $y$ of ${\rm PO}$ with $\frak v_T(y) \in {\rm Int}\,P$ is finite, and 
each of them is algebraic over $\Lambda^{\Q}$.
In fact, by Theorem \ref{thm6toric} (2), the Jacobian ring ${\rm Jac}({\rm PO};\Lambda^{\Q})$ is isomorphic to 
$QH(X;\Lambda^{\Q})$, and so it is a finite dimensional $\Lambda^{\Q}$ vector space.
The critical points in question are the geometric points of ${\rm Spec}\,{\rm Jac}({\rm PO};\Lambda^{\Q})$, so 
there are finitely many of them, and the residue field $K$ of the corresponding closed point is a finite extension of $\Lambda^{\Q}$.
The coordinates $y_i$ of the critical point lie in $K$.
\par
{\it Step 3.} By Lemma \ref{lem62}, $K = \Lambda^{\F}$ for a finite extension $\F$ of $\Q$. 
We write $y_i = T^{u_i}y'_i$. Then $y'_i$ and $(y'_i)^{-1}$ lie in $K$ and have valuation $0$, so 
$y'_i \in \Lambda_0^{\F}$ is a unit, and $y'_i = c_i(1+z_i)$ with $c_i \in \F^*$ and $z_i \in \Lambda_+^{\F}$.
We put $x_i = \log c_i + \log(1+z_i)$. Then $e^{\log c_i} = c_i \in \F^*$ and $\log(1+z_i) \in \Lambda_+^{\F}$, 
since $z_i \in \Lambda_+^{\F}$ and the power series $\log(1+z) = \sum_{k \ge 1}(-1)^{k+1}z^k/k$ has rational coefficients. 
Therefore $b$ is defined over $\F$ in the sense of Definition \ref{defn21}. This proves the second half of (1). 
(Changing $\log c_i$ by $2\pi\sqrt{-1}\Z$ does not change $b$ up to gauge equivalence, by Definition \ref{defn2gauge} (1).)
\par
{\it Step 4.} We prove that $L(u)$ is rational. Since $[\omega]$ is integral, we may choose the moment map so that the vertices of $P$ lie in $\Z^n$:
$P = \{u \mid \ell_j(u) = \langle u,v_j\rangle - \lambda_j \ge 0\}$ with $v_j \in \Z^n$ and $\lambda_j \in \Z$, 
and then the holonomy $hol_{\mathcal P}$ of $\nabla$ along $\gamma \in H_1(L(u);\Z) = \Z^n$ is $\exp(2\pi\sqrt{-1}\langle u,\gamma\rangle)$.
Indeed, for a map $w : (D^2,\partial D^2) \to (X,L(u))$ of class $\beta$, the holonomy of $\nabla$ along $\partial\beta$ is $\exp(-\int_{D^2}w^*F) = \exp(2\pi\sqrt{-1}\omega(\beta))$, since the curvature is $F = -2\pi\sqrt{-1}\omega$ (see also (\ref{form5chiL})).
For the basic disk classes $\beta_j$ we have $\partial\beta_j = v_j$ and $\omega(\beta_j) = \ell_j(u) = \langle u,v_j\rangle - \lambda_j$ (\cite{ChoOh}, \cite{fooo:toric1}), so that the holonomy along $v_j$ is $\exp(2\pi\sqrt{-1}\langle u,v_j\rangle)$, since $\lambda_j \in \Z$.
Since $X$ is compact, the vectors $v_j$ generate $\Z^n$, and the claim follows. Note that the prequantum bundle is unique up to isomorphism, since $X$ is simply connected.
Thus it suffices to show $u \in \Q^n$.
\par
If $X$ is Fano, then ${\rm PO} = \sum_j T^{-\lambda_j}y^{v_j}$ is a Laurent polynomial with coefficients in $\Q[T^{\pm1}]$ 
(Theorem \ref{thm6toric} (1)). Hence each critical point is algebraic over $\Q(T)$, and so its coordinates lie in the 
algebraic closure of $\Q((T))$, which is the field of Puiseux series $\bigcup_m \overline{\Q}((T^{1/m}))$. 
Therefore $u_i = \frak v_T(y_i) \in \frac{1}{m}\Z$ for some $m$, and $L(u)$ is $m$-rational. 
Moreover, in this case the critical point lies in $\F((T^{1/m}))$, so that $b$ is $T$-$m$-rational in the sense of 
Section \ref{sec;anogalois}.
\par
In general, ${\rm PO} = \sum_{\beta} n_{\beta}T^{\lambda(\beta)}y^{\partial\beta}$ with $n_\beta \in \Q$, 
$\lambda(\beta) \in \Z$ (since $[\omega]$ is integral), and $\partial\beta \in \Z^n$.
We use the procedure of \cite{fooo:toric1} to find the critical points: we write the equations starting from the terms with the smallest exponents of $T$, 
ignoring the terms with larger exponents, so that at each step we obtain a polynomial equation, and we solve them successively. 
If the equation at some step consists of a single monomial, it has no solution. Hence at each step $u$ has to satisfy a nontrivial equation of the form 
$$
\lambda(\beta) + \langle u,\partial\beta\rangle = \lambda(\beta') + \langle u,\partial\beta'\rangle,
$$
whose coefficients are integers, and each such step decreases the dimension of the set of the solutions. If this continued infinitely many times, there would be infinitely many solutions. 
On the other hand, the critical points (whose valuations lie in the interior of the moment polytope) are finite in number (\cite{toric3}). 
Hence, after finitely many steps, $u$ is the unique solution of a finite system of the above linear equations with integer coefficients. Therefore $u \in \Q^n$.
\end{proof}

\begin{rem}\label{rem63}
Step 2 can also be seen as follows, without using the Jacobian ring. 
The group ${\rm Aut}(\C/\Q)$ acts on $\Lambda^{\C}$ coefficientwise, preserves $\frak v_T$ and fixes ${\rm PO}$. 
Hence it permutes the finitely many critical points with valuation in ${\rm Int}\,P$. 
Therefore the stabilizer of a critical point $y$ is a subgroup of finite index, and the coefficients of $y_1,\dots,y_n$ 
lie in its fixed field, which is a finite extension $\F$ of $\Q$. Thus $y_i \in \Lambda^{\F}$. 
This argument only uses the finiteness (discreteness) of the set of critical points.
\end{rem}

In Theorem \ref{them51} (1) we assumed $b \in H^1(L;\Lambda_0^{\C})$. We next discuss weak bounding cochains of $T^n$-orbits 
which have components of higher degree. 
Note that, since $L(u)$ is connected and $H^0(L(u)) = \Lambda\,{\bf e}$ in the canonical unital model, 
the gauge equivalence (Definition \ref{defn2gauge}) is trivial (up to $2\pi\sqrt{-1}H^1(L;\Z)$). 
Therefore $b$ with a nonzero component in $H^{\ge 3}$ is never gauge equivalent to an element of $H^1$, 
and the question is whether such $b$ can have nonzero Floer cohomology.

\begin{lem}\label{lem6noniso}
Let $L = L(u)$ be a $T^n$-orbit and $b' \in H^1(L;\Lambda_0^{\C})$ a weak bounding cochain with 
$HF((L,b'),(L,b');\Lambda^{\C}) \cong H(T^n;\Lambda^{\C})$. 
Let $b \in H^{\rm odd}(L;\Lambda_0^{\C})$ be a weak bounding cochain with ${\rm PO}(b) = {\rm PO}(b')$ and $b \ne b'$ 
(modulo $2\pi\sqrt{-1}H^1(L;\Z)$). Then 
$$
\dim_{\Lambda^{\C}} HF((L,b),(L,b');\Lambda^{\C}) \le 2^n - 2.
$$
In particular $(L,b)$ and $(L,b')$ are not isomorphic.
\end{lem}
\begin{proof}
We use the canonical model on $H(T^n)$. The part with $\beta = 0$ is the classical $A_{\infty}$ structure of $T^n$, which is formal. Hence there is a filtered $A_{\infty}$ isomorphism $\phi$ (whose components are of energy zero) to a model in which $\frak m_{2,0}$ is the wedge product (up to sign) and $\frak m_{k,0} = 0$ for $k \ge 3$. The induced map $\phi_* : b \mapsto \sum_k\phi_k(b,\dots,b)$ on the weak bounding cochains (\cite[Theorem 4.3.22]{fooo09}) preserves the shifted degree, since the components of $\phi$ have energy zero and shifted degree $0$; it maps $H^1$ to $H^1$ and $H^{\rm odd}$ to $H^{\rm odd}$, and it preserves the Floer cohomologies and ${\rm PO}$. So we may assume that the model has this form.
Since $\dim HF((L,b'),(L,b')) = 2^n = \dim H(T^n)$, we have $\frak m_1^{b',b'} = 0$.
\par
{\it The case when the degree one parts of $b$ and $b'$ at $T^0$ differ} (modulo $2\pi\sqrt{-1}H^1(L;\Z)$). Then the local systems $\mathcal L_b$, $\mathcal L_{b'}$ (Section \ref{sec;defformain}) are different, and $HF((L,b),(L,b'))$ is computed with the local coefficients ${\rm Hom}(\mathcal L_b,\mathcal L_{b'})$ (Subsection \ref{subsec;12local}). The energy zero part of the Floer complex is the cohomology of $T^n$ with coefficients in the nontrivial flat line bundle ${\rm Hom}(\mathcal L_b,\mathcal L_{b'})$, which vanishes. By the spectral sequence of the energy filtration, $HF((L,b),(L,b')) = 0$.
\par
{\it The other case.} Then $\mathcal L_b = \mathcal L_{b'}$, and we put $c = b - b'$ (the local systems taking care of the common degree one part at $T^0$); $c \ne 0$, and $c$ may have components of energy zero only in degree $\ge 3$.
Since the operations are multilinear, $\frak m_1^{b,b'}(x) - \frak m_1^{b',b'}(x)$ is the sum of the terms $\frak m_{k,\beta}(b,\dots,b,x,b',\dots,b')$ with $b = b' + c$ expanded, which contain at least one $c$. Since $\frak m_1^{b',b'} = 0$, $\delta = \frak m_1^{b,b'}$ consists of these terms.
Let $\epsilon \ge 0$ be the smallest energy of the terms of $c$, and $c^{\rm lead} \in H^{\rm odd}(T^n;\C)$ the coefficient of $T^{\epsilon}$. A term of $\delta$ with $\beta \ne 0$ has energy $\ge \omega(\beta) + \epsilon > \epsilon$. A term with $\beta = 0$ is $\frak m_{2,0}(c,x)$, since $\frak m_{1,0} = 0$ and $\frak m_{k,0} = 0$ for $k \ge 3$. Hence $\delta$ has no terms of energy $< \epsilon$, and its part of energy $\epsilon$ is
$$
d(x) = \pm\,c^{\rm lead}\wedge x.
$$
Here the sign $\pm$ is determined by the Koszul rule, as explained at the beginning of Subsection \ref{subsec;21orient}. We do not repeat this remark for the signs written as $\pm$ below.
(Note that for $HF((L,b),(L,b))$ the corresponding term would be the graded commutator with $b$, which vanishes since $H(T^n)$ is graded commutative. This is why we compare $b$ with $b' \in H^1$.)
In the spectral sequence of the energy filtration, whose $E_1$ term is $H(T^n;\C)\otimes\Lambda^{\C}$, the first possibly nontrivial differential is therefore $d$. Since $c^{\rm lead}$ is a nonzero sum of elements of odd degree of the exterior algebra, $d(1) = \pm c^{\rm lead} \ne 0$ and $d\circ d = \pm c^{\rm lead}\wedge c^{\rm lead}\wedge = 0$. The sign does not matter. Therefore $\dim E_2 \le 2^n - 2$, and the same holds for $HF((L,b),(L,b'))$.
\par
In both cases $\dim HF((L,b),(L,b')) \le 2^n - 2$. If $(L,b) \cong (L,b')$, then $HF((L,b),(L,b')) \cong HF((L,b'),(L,b')) \cong H(T^n)$, which is a contradiction.
\end{proof}

\begin{prop}\label{prop6higher}
Let $L = L(u)$ be a $T^n$-orbit and $b \in H^{\rm odd}(L;\Lambda_0^{\C})$ a weak bounding cochain.
\begin{enumerate}
\item If $(L,b)$ is isomorphic to $(L,b_i)$ for a nondegenerate critical point $b_i \in H^1$ of ${\rm PO}$, then $b = b_i$. 
In particular $b \in H^1$, and $b$ is defined over a finite extension of $\Q$ by Theorem \ref{them51} (1).
\item If $n \le 2$, then $H^{\ge 3}(T^n) = 0$, so the assumption $b \in H^1$ in Theorem \ref{them51} (1) is automatically satisfied.
\end{enumerate}
\end{prop}
\begin{proof}
(1) At a nondegenerate critical point, $HF((L,b_i),(L,b_i)) \cong H(T^n)$ (\cite{fooo:toric1}), and ${\rm PO}(b) = {\rm PO}(b_i)$ 
since isomorphic objects have the same value of ${\rm PO}$. Hence (1) follows from Lemma \ref{lem6noniso}. (2) is obvious.
\end{proof}

\begin{rem}\label{rem6higher}
Proposition \ref{prop6higher} does not exclude the following possibility. 
Suppose that the critical points of ${\rm PO}$ are nondegenerate. Then the block of the Fukaya category corresponding to 
$b_i$ is equivalent to ${\rm Perf}(A_i)$ for a Clifford algebra $A_i$ (see the proof of Theorem \ref{them51} (2)), 
so that $(L,b_i) \cong S_i^{\oplus k_i}$ for a simple object $S_i$. 
A weak bounding cochain $b$ with a nonzero component in $H^{\ge 3}$ could a priori give an object 
$(L,b) \cong S_i^{\oplus k}$ with $0 < k < k_i$, which is consistent with Lemma \ref{lem6noniso}.
To exclude this, one would need to show that $(L(u),b)$ always has the ``maximal rank'' in its block, 
or directly that $HF((L,b),(L,b)) \ne 0$ implies that the component of $b$ in $H^{\ge 3}$ vanishes.
\end{rem}

We next prove Theorem \ref{them51} (2). We use the following version of Hilbert's Nullstellensatz.

\begin{lem}\label{lem65}
Let $K$ be a complete non-Archimedean valued field (for example $K = \Lambda^{\F}$) and $A$ a nonzero affinoid algebra over $K$, 
that is, a quotient of a Tate algebra $K\langle z_1,\dots,z_N\rangle$ (or of its analogue on a polyannulus). 
Then every maximal ideal of $A$ has a residue field which is a finite extension of $K$. In particular, 
if a system of equations given by elements of $K\langle z_1,\dots,z_N\rangle$ has a solution with coordinates in a complete 
algebraically closed extension of $K$, then it has a solution with coordinates in a finite extension of $K$.
\end{lem}
This is a standard result in rigid analytic geometry (see e.g. \cite{BGR}). 
The assumption that the valuation is discrete is not needed.

\begin{proof}[Proof of Theorem \ref{them51} (2)]
{\it Step 1.} By Theorem \ref{thm6toric} (3), the $T^n$-orbits with the bounding cochains corresponding to the critical points, 
$G_i = (L(u_i),b_i)$, are defined over $\Lambda^{\F_0}$ for a finite extension $\F_0$ of $\Q$, and they split generate the 
Fukaya category by \cite[Theorem 1.8]{AFOOO}. Since the critical points are nondegenerate, the split closure decomposes as 
$$
{\rm Tw}^{\pi}{\rm Fuk}(X) \simeq \bigoplus_i {\rm Perf}(A_i), \qquad A_i = HF(G_i,G_i),
$$
and $A_i$ is a Clifford algebra of a nondegenerate quadratic form (the Hessian of ${\rm PO}$ at the $i$-th critical point), 
defined over $\Lambda^{\F_0}$. In particular $A_i$ is semisimple (as a $\Z_2$-graded algebra), and its simple modules are 
defined over a finite extension of $\Lambda^{\F_0}$, which is of the form $\Lambda^{\F_1}$ by Lemma \ref{lem6toric0}.
They correspond to summands $S_{i,k}$ of $G_i$ or $G_i \oplus G_i[1]$ cut out by idempotents defined over $\Lambda^{\F_1}$.
\par
{\it Step 2.} Since ${\rm Perf}(A_i)$ is semisimple, $(L,b)$ is isomorphic to a finite direct sum 
$E = \bigoplus S_{i,k}^{\oplus n_{i,k}}$ (with shifts). The object $E$ is defined over $\Lambda^{\F_1}$.
\par
{\it Step 3.} We consider the set
$$
S = \{ b' \mid b' \text{ is a weak bounding cochain of } L \text{ and } (L,b') \cong E \}.
$$
The condition $b' \in S$ is equivalent to the existence of $b'$, morphisms $f \in CF((L,b'),E)$, $g \in CF(E,(L,b'))$ of degree $0$,
and $h \in CF((L,b'),(L,b'))$, $h' \in CF(E,E)$ of degree $-1$, satisfying
the equation $\sum_k\frak m_k(b',\dots,b') = {\rm PO}(E)\,{\bf e}$, the cocycle conditions $\frak m_1(f) = \frak m_1(g) = 0$, and
$\frak m_2(f,g) - {\bf e} = \frak m_1(h)$, $\frak m_2(g,f) - {\bf e}_E = \frak m_1(h')$ (the operations deformed by $b'$ and by $E$).
Here we use the canonical models, so that all these unknowns lie in finite dimensional spaces: $H(L)\otimes\Lambda$ and the morphism spaces of $E$, which are finite dimensional since $E$ is a summand of a finite sum of the $G_i$.
We introduce coordinates as follows. For the degree one part of $b'$ at $T^0$ we use $y_i = e^{x_i}$ as in Section \ref{sec;defformain}, with $\frak v_T(y_i) = 0$.
The degree one part of positive energy is written as $T^{\delta}w$, the components of $b'$ of degree $\ge 3$ as $z'$, and the coefficients of $f,g,h,h'$ as $T^{-N}z$, with coordinates $w$, $z'$, $z$ in $\Lambda_0$, where $\delta > 0$ and $N \ge 0$ are fixed so that the given solution $(b,f,g,h,h')$ (which exists since $b \in S$) satisfies these bounds. (We may assume this, since $S$ is nonempty and we only need one point of it.)
Thus the unknowns range over the affinoid space $X_{\delta,N}$, the product of the polyannulus $|y_i| = 1$ and of closed polydisks $|w|,|z'|,|z| \le 1$.
\par
We claim that the equations are given by elements of the affinoid algebra of $X_{\delta,N}$ over $\Lambda^{\F_1}$. The structure operations are defined over $\Q$ and the operations involving $E$ over $\Lambda^{\F_1}$, and each equation is a sum of terms $T^{\omega(\beta)}y^{\partial\beta}\frak m_{k,\beta}(\dots)$, which are polynomial in $y^{\pm1}$, $w$, $z$ times powers of $T$. It suffices to show that, for each $\lambda$, only finitely many of these terms have energy $\le \lambda$.
The energy of a term is $\omega(\beta)$ plus $\delta$ times the number of $w$'s, minus $N$ times the number of $z$'s; the number of $z$'s is bounded, since $f,g,h,h'$ appear at most twice in each equation and the components of $b'$ of degree $\ge 3$ can appear only a bounded number of times by the degree reason below.
For fixed $\beta$ and a fixed number of inputs of degree $\ge 3$, the number of $w$'s is bounded in terms of $\lambda$. By Gromov compactness only finitely many $\beta$ with $\omega(\beta) \le \lambda + C$ contribute. Finally, the output of $\frak m_{k,\beta}$ has degree $\sum_i(\deg x_i - 1) + 2 - \mu(\beta)$, and $\mu(\beta) \ge 0$ is bounded for the finitely many $\beta$ in question; since each input of degree $\ge 3$ raises this by at least $2$ and $H(L)$ is concentrated in degrees $\le n$, the number of such inputs is bounded. This proves the claim.
Thus $S \cap X_{\delta,N}$ is the set of $\Lambda$-points (with coordinates in a complete algebraically closed extension) of an affinoid space over $\Lambda^{\F_1}$, and it is nonempty since it contains $b$.

\par
{\it Step 4.} By Lemma \ref{lem65}, $S \cap X_{\delta,N}$ contains a point $b'$ with coordinates in a finite extension of $\Lambda^{\F_1}$, 
which is of the form $\Lambda^{\F}$ by Lemma \ref{lem6toric0}. Thus $y_i \in \Lambda^{\F}$ have valuation $0$, and $w$, $z'$ lie in $\Lambda_0^{\F}$. 
As in Step 3 of the proof of (1), we write $y_i = c_i(1+z_i)$ with $c_i \in \F^*$ and $z_i \in \Lambda_+^{\F}$; then the degree one part of $b'$ at $T^0$ is given by $c_i$, 
and $\log(1+z_i) \in \Lambda_+^{\F}$ is absorbed in the degree one part of positive energy, which becomes $T^{\delta}w + \sum_i\log(1+z_i)e_i \in H^1(L;\Lambda_+^{\F})$. 
The components of degree $\ge 3$ are $z' \in \Lambda_0^{\F}$. Therefore $b'$ is defined over $\F$ in the sense of Definition \ref{defn21}. 
Since $(L,b') \cong E \cong (L,b)$, the proof is complete.
\end{proof}

\begin{rem}\label{rem66}
The proof above can be interpreted in terms of the Galois action as follows. 
The group ${\rm Aut}(\C/\Q)$ acts on the Fukaya category over $\Lambda^{\C}$ coefficientwise, by 
$(L,b) \mapsto (L,\sigma(b))$, since the structure operations are defined over $\Q$.
Since $(L,b)$ is isomorphic to the object $E$ defined over $\Lambda^{\F_1}$, we have $(L,\sigma(b)) \cong (L,b)$ for 
$\sigma \in {\rm Aut}(\C/\F_1)$. If one could show that this implies that $\sigma(b)$ is gauge equivalent to $b$, 
one would obtain that $b$ itself is defined over $\F_1$ up to gauge equivalence.
When $L$ is embedded and connected, the gauge equivalence in the canonical unital model is trivial 
(up to the ambiguity $2\pi\sqrt{-1}H^1(L;\Z)$ in $b_{1,0}$), since $H^0(L) = \Lambda\,{\bf e}$; 
so the remaining issue is whether $(L,\sigma(b)) \cong (L,b)$ implies $\sigma(b) = b$. 
This holds if the set $S$ in the proof is finite (modulo gauge equivalence). For $T^n$-orbits and $E = (L,b_i)$ the set $S$ consists of 
one point by Proposition \ref{prop6higher}. In general this is not clear, because the infinitesimal deformations of $b$ may become trivial in $HF$ 
when $HF((L,b),(L,b))$ is smaller than $H(L)$.
\end{rem}

\begin{rem}\label{rem6descent}
The problem of the field of definition of $b$ is related to the classical problem whether a rational point of a quotient 
lifts to a rational point upstairs. Equivalently, for an object $E$ defined over $\overline{\Q}$, let the {\it field of moduli}\index{field of moduli} of $E$ be the fixed field of 
the group of $\sigma \in Gal(\overline{\Q}/\Q)$ such that $E^{\sigma} \cong E$; the question is whether $E$ is isomorphic to an object defined over its field of moduli 
(\cite{Weil56}, \cite{Shimura72}, \cite{Mestre91}; see \cite{SerreGC} for the Galois cohomological formulation). 
In our situation the obstruction appears in two steps.
\begin{enumerate}
\item 
{\it From the isomorphism class to an object defined over $\F$.} 
Suppose that the isomorphism class of $(L,b)$ is fixed by $Gal(\overline{\F}/\F)$. 
The obstruction to finding an object $E$ defined over $\Lambda^{\F}$ in this isomorphism class lies in the 
(nonabelian) Galois cohomology $H^1(\F,{\rm Aut}(E))$. 
If $E$ is simple, ${\rm Aut}(E) = \mathbb G_m$ and the obstruction is a Brauer class.
This is exactly what happens in Step 1 of the proof of Theorem \ref{them51} (2): the endomorphism algebra of the block is the 
Clifford algebra $A_i$ of the Hessian of ${\rm PO}$ at the critical point, and the extension from $\F_0$ to $\F_1$ is needed to split it. 
The obstruction is related to the class of $A_i$ in the Brauer group (compare the Hasse-Witt invariant of the Hessian). 
It would be interesting to describe this class more explicitly, for example in terms of the leading term of the Hessian over $\F_0$.
\item 
{\it From an object defined over $\F$ to a bounding cochain defined over $\F$.} 
Given $E$ defined over $\Lambda^{\F}$, the set $S = \{b' \mid (L,b') \cong E\}$ in the proof of Theorem \ref{them51} (2) is defined over 
$\Lambda^{\F}$, but it need not have a $\Lambda^{\F}$-rational point. In the proof we used Lemma \ref{lem65}, which requires 
a finite extension of $\F$. If $S$ is smooth, Hensel's lemma reduces the existence of a $\Lambda^{\F}$-rational point to the existence of 
an $\F$-rational point of the leading order (energy zero) part of $S$, which is a variety over the number field $\F$. 
Thus this step is related to the arithmetic of rational points over number fields (the Hasse principle and its obstructions). 
For $T^n$-orbits and $E = (L,b_i)$, the set $S$ consists of one point by Proposition \ref{prop6higher}, and there is no obstruction.
\end{enumerate}
In Section \ref{sec;appl} (Proposition \ref{prop64}) we used only objects with descent data, such as the direct sums over 
Galois orbits, for which these obstructions vanish. 
For the examples in Section \ref{sec;exa} (where $n \le 2$) the Clifford algebras are small, and the obstructions in (1) can be 
computed explicitly. It would be interesting to determine the precise field of definition of $b$ in terms of these obstructions.
\end{rem}

\subsection{Integrality}
\label{subsec;integrality}

We next consider the integrality of $b$.

\begin{thm}\label{thm67}
In the situation of Theorem \ref{them51} (1), assume moreover that $X$ is monotone, that is, $[\omega]$ is a positive multiple of $c_1(X)$.
Then $L$ is the monotone $T^n$-orbit, $b = b_{1,0} = \sum x_ie_i$, and $e^{x_i} \in \mathcal O_{\F}^{\times}$, where 
$\mathcal O_{\F}$ is the ring of integers of $\F$. In other words, the holonomy of the flat $\C^*$ local system 
corresponding to $b$ (Remark \ref{rem22}) takes values in the units of the ring of algebraic integers.
\end{thm}
\begin{proof}
Since $X$ is monotone and Fano, the moduli spaces of holomorphic disks of Maslov index $2$ bounding a $T^n$-orbit 
are Fredholm regular, and the Floer theory of the $T^n$-orbits needed here can be defined over $\Z$ without using virtual techniques. 
(We do not use cyclic symmetry here.)
We normalize the moment polytope so that the monotone $T^n$-orbit is $L = \mu^{-1}(0)$. Then, by Theorem \ref{thm6toric} (1),
$$
{\rm PO} = T^{c}\,{\rm PO}_0(y), \qquad {\rm PO}_0 = \sum_j y^{v_j} \in \Z[y_1^{\pm1},\dots,y_n^{\pm1}],
$$
for a constant $c > 0$. Here $y_i = e^{x_i}$, since $u = 0$. 
The critical points of ${\rm PO}$ with valuation $0$ are exactly the critical points of ${\rm PO}_0$, which are points in $\overline{\Q}^n$; 
in particular there are no higher order corrections, and $b = b_{1,0}$.
\par
We show that ${\rm Jac}({\rm PO}_0;\Z) = \Z[y_1^{\pm1},\dots,y_n^{\pm1}]/(y_1\partial_{y_1}{\rm PO}_0,\dots,y_n\partial_{y_n}{\rm PO}_0)$ is a finitely generated $\Z$ module.
(Over $\Q$ this follows from the Kodaira-Spencer isomorphism ${\rm Jac}({\rm PO}_0;\Q) \cong QH(X;\Q)$ at $T = 1$; the following argument is its $\Z$ version, \cite{Batyrev}.)
Consider the ring homomorphism $\Z[x_1,\dots,x_N] \to {\rm Jac}({\rm PO}_0;\Z)$, $x_j \mapsto y^{v_j}$. It is surjective. Here $v_1,\dots,v_N \in \Z^n$ are the inward normal vectors of the facets of $P$ (as in the proof of Theorem \ref{them51} (1)). 
Let $a \in \Z^n$. The linear function $u \mapsto \langle u,a\rangle$ attains its minimum on $P$ at a vertex $p$, 
and then $a$ is a nonnegative real linear combination of the inward normal vectors $v_j$ of the facets containing $p$. 
Since $X$ is smooth, there are exactly $n$ such facets and the corresponding $v_j$ form a basis of $\Z^n$. 
Hence $a$ is a nonnegative integral combination of these $v_j$, and $y^a$ is a product of the $y^{v_j}$, which is in the image.
Its kernel contains the linear relations $\sum_jv_{j,i}x_j$ ($i = 1,\dots,n$), which are the images of $y_i\partial_{y_i}{\rm PO}_0$, and, for each primitive collection $\{j_1,\dots,j_k\}$ with the primitive relation $v_{j_1}+\dots+v_{j_k} = \sum_lc_lv_l$ ($c_l \in \Z_{>0}$, the $v_l$ spanning a cone), the quantum Stanley-Reisner relation $x_{j_1}\cdots x_{j_k} - \prod_lx_l^{c_l}$.
Since $X$ is Fano, $k - \sum_lc_l = \langle c_1(X),\cdot\rangle$ of the corresponding curve class is positive (\cite{Batyrev}). Hence, with respect to the filtration by the degree in $x$, the associated graded ring of $\Z[x]/(\text{these relations})$ is a quotient of
$\Z[x_1,\dots,x_N]/(\text{linear relations} + \text{Stanley-Reisner ideal}) \cong H^*(X;\Z)$ (Danilov-Jurkiewicz, see \cite[Section 5.2]{Fulton}), which is a finitely generated free $\Z$ module. Therefore ${\rm Jac}({\rm PO}_0;\Z)$ is a finitely generated $\Z$ module.
A critical point $y \in (\overline{\Q}^*)^n$ of ${\rm PO}_0$ defines a ring homomorphism ${\rm Jac}({\rm PO}_0;\Z) \to \overline{\Q}$, 
$y_i \mapsto y_i$. Since every element of a ring which is finitely generated as a $\Z$ module is integral over $\Z$, 
both $y_i$ and $y_i^{-1}$ are algebraic integers. Therefore $y_i = e^{x_i} \in \mathcal O_{\F}^{\times}$.
\end{proof}

\begin{rem}\label{rem68}
\begin{enumerate}
\item
For example, for $\C\P^n$ the $e^{x_i}$ are $(n+1)$-th roots of unity, and for the monotone one point blow up of $\C\P^2$ 
(Section \ref{subsec;blowup}, Case 1) they are roots of $X^4 + X^3 - 1$ and their inverses, which are units since the 
constant term is $-1$.
\item 
The monotonicity assumption cannot be replaced by the condition that $X$ is Fano as a complex manifold (with an arbitrary toric K\"ahler form). 
Consider the one point blow up of $\C\P^2$ with $\rho < 2/3$ (Section \ref{subsec;blowup}, Case 3), which is Fano as a complex manifold, but whose symplectic form is not monotone. 
The critical point $y'_1(1)$ is the root of $y_1^{\prime 4} + T^{\lambda}y_1^{\prime 3} - 1 = 0$ with $y'_1(1) \equiv 1 \mod \Lambda_+$. 
By the Newton iteration, 
$$
y'_1(1) = 1 - \frac{1}{4}T^{\lambda} + \cdots,
$$
since the derivative of the left hand side at $y'_1 = 1$ is $4$. Thus $e^{x_1} = y'_1(1)$ does not have coefficients in $\Z$.
The reason why the above proof does not apply is that, in the non-monotone case, ${\rm Jac}({\rm PO})$ is finitely generated 
only over $\Z[T^{\pm 1}]$ (or its completion), in which $T$ is invertible, so that integrality over it does not control the denominators 
of the coefficients.
\item
In the non-monotone Fano case, the following weaker statement holds.
Assume that $[\omega]$ is integral. Then ${\rm PO}$ is a Laurent polynomial with coefficients in $\Z[T^{\pm1}]$, 
so each critical point is algebraic over $\Q(T)$, and its coordinates are Puiseux series in $T^{1/m}$ 
(see the proof of Theorem \ref{them51} (1)). By Eisenstein's theorem on algebraic power series, there exists a positive integer 
$N$ such that, writing $y'_i = \sum_k a_{i,k}T^{k/m}$, we have $N^k a_{i,k} \in \mathcal O_{\F}$ for all $k$. 
In particular $b$ is defined over $\mathcal O_{\F}[1/N]$. Moreover the leading coefficients $a_{i,0}$ are algebraic numbers; 
whether they are always units in $\mathcal O_{\F}$ is not clear to the author.
\end{enumerate}
\end{rem}

\subsection{Reduction modulo $p$}
\label{subsec;modp}

Theorem \ref{thm67} allows us to reduce the bounding cochains of monotone $T^n$-orbits modulo primes.

\begin{cor}\label{cor6modp}
Let $X$ be a compact monotone toric manifold, $L$ the monotone $T^n$-orbit, and $b \in H^1(L;\C)$ such that 
$HF((L,b),(L,b);\C) \ne 0$. Let $\F$ and $\mathcal O_{\F}$ be as in Theorem \ref{thm67}, 
$\frak p \subset \mathcal O_{\F}$ a maximal ideal, and $\mathcal O_{\F}/\frak p \cong \F_{p^m}$.
Let $\bar b$ be the local system $\pi_1(L) \to \F_{p^m}^*$ obtained by reducing $\exp b : \pi_1(L) \to \mathcal O_{\F}^{\times}$ modulo $\frak p$.
Then $HF((L,\bar b),(L,\bar b);\F_{p^m})$ is defined and is isomorphic to the ordinary cohomology $H(T^n;\F_{p^m})$.
\end{cor}
\begin{proof}
As in the proof of Theorem \ref{thm67}, the Floer theory of the monotone $T^n$-orbit is defined over $\Z$, and the potential function 
is $T^cW_0$ with ${\rm PO}_0 \in \Z[y_1^{\pm1},\dots,y_n^{\pm1}]$. The Floer differential deformed by a local system $y$ vanishes if and only if 
$y$ is a critical point of ${\rm PO}_0$, and this criterion is given by polynomial equations with integer coefficients. 
Since $y = \exp b$ is a critical point of ${\rm PO}_0$ with coordinates in $\mathcal O_{\F}^{\times}$, its reduction $\bar y$ modulo $\frak p$ is a critical point 
of ${\rm PO}_0$ over $\F_{p^m}$. Hence the Floer differential vanishes over $\F_{p^m}$.
\end{proof}
The computation of the Floer cohomology of the monotone $T^n$-orbit used here (\cite{ChoOh}, \cite{fooo:toric1}) is valid over any field, and it is also used in arbitrary characteristic in \cite{EvansLekili19}.
The new point of Corollary \ref{cor6modp} is that the local systems in positive characteristic are obtained as the reductions of those in characteristic $0$, by Theorem \ref{thm67}.

Since every critical point of ${\rm PO}_0$ has coordinates in $\mathcal O_{\F}^{\times}$, for every prime $p$ there is a local system over a field of 
characteristic $p$ for which the Floer cohomology of the monotone $T^n$-orbit is nonzero.

The split generation in positive characteristic is proved by Evans and Lekili. 
By \cite[Corollary 1.3.1]{EvansLekili19}, for a compact monotone toric manifold $X$ and an algebraically closed field $k$ of 
arbitrary characteristic, every summand of the Fukaya category of $X$ over $k$ is split generated by the monotone $T^n$-orbit 
equipped with an appropriate flat $k$-line bundle; here the summands correspond to the decomposition of $QH(X;k)$ into local rings, and the flat line bundles are given by critical points of ${\rm PO}_0$ over $k$.
(The method of this paper does not give this directly: the proof of the split generation criterion in \cite{AFOOO} uses the cyclic symmetry, which we establish only in characteristic $0$.)
By Corollary \ref{cor6modp}, the reductions modulo $\frak p$ of the critical points of ${\rm PO}_0$ over $\overline{\Q}$ are among these critical points.
For $X = \C\P^n$ they give all the summands. Write $n+1 = p^sq$ with $p \nmid q$. Then the summands are indexed by the $q$-th roots of unity 
(\cite[Example 1.3.2]{EvansLekili19}), and they are the reductions modulo $\frak p$ of the $(n+1)$-th roots of unity, 
that is, of the critical points $y_1 = \dots = y_n = \zeta$ ($\zeta^{n+1} = 1$) of ${\rm PO}_0$.
In general, all the critical points of ${\rm PO}_0$ over $\overline{\F}_p$ are obtained in this way:

\begin{prop}\label{prop6Jacfree}
Let $X$ be a compact monotone toric manifold. Then ${\rm Jac}({\rm PO}_0;\Z) = \Z[y_1^{\pm1},\dots,y_n^{\pm1}]/(\partial_i{\rm PO}_0)$ is a free $\Z$-module of rank $\chi(X)$. 
Consequently, every critical point of ${\rm PO}_0$ over $\overline{\F}_p$ is the reduction modulo a prime of a critical point of ${\rm PO}_0$ over $\overline{\Q}$.
\end{prop}
\begin{proof}
Let $v_1,\dots,v_N$ be the primitive generators of the rays of the fan, so that ${\rm PO}_0 = \sum_j y^{v_j}$. 
Let $B_{\Z[q]}$ be the quotient of $\Z[x_1,\dots,x_N,q]$ by the linear relations $\sum_j\langle m,v_j\rangle x_j$ ($m \in \Z^n$) and the quantum Stanley-Reisner relations 
$\prod_{j\in P}x_j = q^{d_P}\prod_k x_k^{c_k}$, where $P$ runs over the primitive collections and $\sum_{j\in P}v_j = \sum_k c_kv_k$ is the primitive relation (\cite{Batyrev}). 
We put $\deg x_j = 2$; since $X$ is Fano, $d_P > 0$, and $B_{\Z[q]}$ is graded with $\deg q > 0$. 
By \cite{Danilov}, $B_{\Z[q]}/(q) \cong H^*(X;\Z)$, which is a free $\Z$-module of rank $\chi(X)$. By the graded Nakayama lemma, a lift of a basis gives a surjection $\Z[q]^{\chi(X)} \to B_{\Z[q]}$. 
It is an isomorphism after $\otimes\Q$, since $B_{\Q[q]}$ is a free $\Q[q]$-module of rank $\chi(X)$ (it is the small quantum cohomology: this presentation was proposed in \cite{Batyrev} and proved in \cite{Givental98}; see also \cite{fooo:toric1}). 
Since $\Z[q]^{\chi(X)}$ has no torsion, the kernel vanishes, and $B_{\Z[q]}$ is free. Hence $B_{\Z} = B_{\Z[q]}/(q-1)$ is a free $\Z$-module of rank $\chi(X)$.
\par
Define $\varphi : B_{\Z} \to {\rm Jac}({\rm PO}_0;\Z)$ by $x_j \mapsto y^{v_j}$. The linear relations are mapped to $y_i\partial_i{\rm PO}_0$, and the quantum Stanley-Reisner relations to identities of monomials, so $\varphi$ is well-defined. 
Since the fan is complete, every $m \in \Z^n$ is a nonnegative integral combination of the $v_j$, so that $y^{\pm e_i}$ are in the image, and $\varphi$ is surjective. 
After $\otimes\Q$, $\varphi$ is an isomorphism (\cite{Givental98}, \cite{fooo:toric1}). Since $B_{\Z}$ is free, $\ker\varphi$ is a torsion submodule of a free module, hence zero. Thus ${\rm Jac}({\rm PO}_0;\Z) \cong B_{\Z}$ is free.
\par
For the last statement, put $A = {\rm Jac}({\rm PO}_0;\Z)$. A critical point over $\overline{\F}_p$ corresponds to a maximal ideal $\frak m$ of $A$ containing $p$. 
Since $A$ is integral over $\Z$ and has no $p$-torsion, $\frak m$ contains a minimal prime ideal $P$ of $A$, which lies over $(0)$. 
The prime $P$ corresponds to a critical point over $\overline{\Q}$, and $\frak m$ to its reduction modulo a prime of the order $A/P$.
\end{proof}

\begin{exm}\label{exm6Chiang}
The following example is related to the split generation in positive characteristic. It shows that Floer cohomology in positive characteristic can detect 
Lagrangian submanifolds which are invisible in characteristic $0$, and that such Lagrangian submanifolds can be equivalent to the reductions 
modulo $p$ of the $T^n$-orbits with their bounding cochains, as expected if the latter split generate in characteristic $p$. 
\par
Chiang \cite{Chiang04} found a monotone Lagrangian submanifold $T \subset \C\P^3$ with $H_1(T;\Z) \cong \Z/4$. 
Evans-Lekili \cite{EvansLekili15} showed that its Floer cohomology (with appropriate local systems) is nonzero only in characteristic $5$. 
In fact ${\rm Hom}(\pi_1(T),\F_5^*)$ consists of $4$ elements, and 
$HF((T,\rho),(T,\rho);\F_5) \cong H(T;\F_5)$ for these $4$ choices of $\rho$ (\cite{EvansLekili15}). 
On the other hand, for the Clifford torus $T_0^3 \subset \C\P^3$, with 
${\rm PO} = y_1 + y_2 + y_3 + \frac{1}{y_1y_2y_3}$, the critical points are $y_1 = y_2 = y_3 = \exp(2\pi\sqrt{-1}k/4)$ ($k=0,1,2,3$). 
After reduction modulo $5$ they correspond to the $4$ elements of $\F_5^*$, and the objects $(T_0^3,b_k)$ are Floer theoretically equivalent 
to $(T,\rho)$ with these $4$ choices of $\rho$ (\cite{EvansLekili15}).
\end{exm}

\begin{rem}\label{rem6RPodd}
Let $n \ge 3$ be odd. Then $\R P^n \subset \C P^n$ is an orientable monotone Lagrangian submanifold with minimal Maslov number $n+1 \ge 4$, 
and $HF(\R P^n,\R P^n;\Z/2\Z) \cong H(\R P^n;\Z/2\Z)$ (\cite{Oh93II}). 
Since there are no holomorphic disks of Maslov index $2$, its potential is $0$, and it can be a nonzero object of the Fukaya category 
only in characteristic dividing $n+1$ (\cite[Example 1.3.3]{EvansLekili19}); this is the case in characteristic $2$. 
By \cite[Corollary 1.3.1]{EvansLekili19}, in characteristic $2$ it lies in the split closure of the Clifford torus equipped with flat 
line bundles, and conversely it split generates the Fukaya category of $\C P^n$ in characteristic $2$ 
(\cite[Proposition 1.3.5 (a)]{EvansLekili19}). 
Alston \cite{Alston} computed $HF(\R P^n,T^n;\Z/2\Z) \cong (\Z/2\Z)^{2^{(n+1)/2}}$ for the Clifford torus $T^n$ with the trivial local system. 
Thus $\R P^n$ has a nonzero component in the summand containing the Clifford torus with the trivial local system.
\end{rem}

\begin{rem}\label{rem6RP2}
A simpler example of a Lagrangian submanifold whose Floer cohomology is visible only in positive characteristic is 
$\R P^2 \subset \C P^2$. It is monotone with minimal Maslov number $3$. 
Since it is not orientable, its Floer cohomology is not defined over a field of characteristic $\ne 2$ 
(without additional data). Over $\Z/2\Z$ we have 
$HF(\R P^2,\R P^2;\Z/2\Z) \cong H(\R P^2;\Z/2\Z) \ne 0$ (\cite{Oh93II}).
\par
The relation $\frak q(c_1) = {\rm PO}(b)\cdot 1$ used above does not hold here: its proof uses the fundamental class of $L$ and does not apply to $\R P^2$. 
Indeed ${\rm PO} = 0$, since the minimal Maslov number is $3$, while $c_1 \equiv H$ modulo $2$ and $H^{\star 3} = T$ in $QH(\C P^2;\Lambda^{\F_2})$, so that $\frak q(c_1) = 0$ would contradict $HF \ne 0$, 
$\frak q$ being a unital ring homomorphism. 
For the same reason there is no contradiction with \cite[Example 1.3.3]{EvansLekili19}, used in Remark \ref{rem6RPodd}, which would imply that an object with potential $0$ in $\C P^2$ is zero 
in characteristic $2$ (since $2$ does not divide $3$): $\R P^2$ is not orientable and is outside the framework of \cite{EvansLekili19}.
\par
Moreover, unlike Example \ref{exm6Chiang}, $\R P^2$ is not Floer theoretically equivalent to an object supported on the Clifford torus $T_0^2$ in characteristic $2$. 
By \cite[Theorem 1.2]{AlstonAmorim}, the Floer cohomology of the real Lagrangian and a torus fiber with a local system $\rho$ (over the algebraic closure of $\Z/2\Z$) is defined if and only if 
the potential (the count of the Maslov index $2$ disks weighted by $\rho$, \cite[(39)]{AlstonAmorim}) vanishes at $\rho$, and it is then nonzero if and only if $\rho$ is a critical point. For $T_0^2$, with ${\rm PO}_0 = y_1 + y_2 + \frac{1}{y_1y_2}$, the critical points are $y_1 = y_2 = \zeta$ with $\zeta^3 = 1$, 
and the critical values $3\zeta \equiv \zeta$ do not vanish in characteristic $2$. Hence there is no $\rho$ for which $HF(\R P^2,(T_0^2,\rho))$ is defined and nonzero. 
($\R P^2$ and $T_0^2$ are nevertheless non-displaceable from each other, by the product argument of \cite[Theorem 1.3, Proposition 5.8 and Corollary 5.9]{AlstonAmorim}, which gives at least $2$ intersection points; see also \cite[Theorem 1.1]{AlstonAmorim}.)
\end{rem}

\begin{exm}\label{exm6blowup}
Let $X = \C\P^2\#\overline{\C\P^2}$ with the monotone toric structure (Section \ref{subsec;blowup}, Case 1). 
The pair $(L,b)$ with $\exp b = (y_1,y_2)$ has nonzero Floer cohomology if and only if $(y_1,y_2)$ is a critical point of 
${\rm PO} = y_1 + y_2 + \frac{1}{y_1y_2} + \frac{1}{y_2}$, that is, $y_1^4 + y_1^3 - 1 = 0$ and $y_2 = y_1^{-2}$. 
Thus $y_1, y_2 \in \mathcal O_{\F}^{\times}$, where $\F$ is the splitting field of $X^4+X^3-1$, and the reduction modulo $p$ exists for all primes $p$.
\end{exm}

The situation is different for monotone Lagrangian tori which are not $T^n$-orbits.

\begin{exm}\label{exm6Chekanov}
Let $T \subset \C\P^2$ be the Chekanov torus, which is not Hamiltonian isotopic to a $T^2$-orbit. 
Its potential function is (\cite{Vianna14})
$$
{\rm PO} = y_1 + \frac{(1+y_2)^2}{y_1^2y_2}.
$$
Its critical points are $y_1 = 2\exp(2\pi\sqrt{-1}k/3)$, $y_2 = 1$ ($k = 0,1,2$), with critical values $3\exp(2\pi\sqrt{-1}k/3)$. 
The reduction modulo $p$ exists for $p \ne 2$. 
On the other hand, modulo $2$ we have $\partial {\rm PO}/\partial y_1 = 1 - 2(1+y_2)^2/(y_1^3y_2) \equiv 1$, so ${\rm PO}$ has no critical point over a 
field of characteristic $2$, and the Chekanov torus is Floer theoretically trivial in characteristic $2$. 
This is different from the case of the Clifford torus, whose critical points $y_1 = y_2 = \exp(2\pi\sqrt{-1}k/3)$ reduce modulo every prime.
\end{exm}

\begin{exm}\label{exm6Vianna}
Let $T(1,4,25) \subset \C\P^2$ be the monotone torus constructed in \cite{Vianna16}. Its potential function is 
$$
{\rm PO} = y_1 + \frac{2}{y_1^2}(1+y_2)^2 + \frac{1}{y_1^5y_2}(1+y_2)^5,
$$
and its critical points are $y_1 = \frac{9}{4}\exp(2\pi\sqrt{-1}k/3)$, $y_2 = \frac{1}{8}$ ($k=0,1,2$). 
Therefore the Floer cohomology is nontrivial over fields of characteristic $p \ne 2,3$, and it is trivial for $p = 2,3$. 
The situation is similar to the Chekanov torus.
\end{exm}

\begin{exm}\label{exm6S2S2}
Let $T \subset S^2 \times S^2$ be the Chekanov torus. We identify $S^2\times S^2$ with a deformation of the singular toric surface obtained as a limit of 
the Hirzebruch surfaces $F_2$, whose moment polytope is the triangle with vertices $(0,0)$, $(2,0)$, $(0,1)$. 
The monotone fiber, over $(1/2,1/2)$, is Hamiltonian isotopic to the Chekanov torus (\cite[Theorem 1.2]{OakleyUsher}), and its potential function is (\cite[(7)]{fooo:S2S2}; see also \cite{Auroux07})
$$
{\rm PO} = y_1 + y_2 + y_1^{-1}y_2^{-2} + 2y_2^{-1}.
$$
Its critical points are $(y_1,y_2) = (\frac{1}{2},2)$, $(-\frac{1}{2},-2)$. 
Modulo $2$ we have $\partial {\rm PO}/\partial y_2 = 1 - 2y_1^{-1}y_2^{-3} - 2y_2^{-2} \equiv 1$, so ${\rm PO}$ has no critical point over a field of characteristic $2$.
\end{exm}

These examples suggest the following.

\begin{conj}\label{conj6char}
Let $T$ be a monotone Lagrangian torus in a compact monotone toric manifold $X$. 
Assume that for every prime $p$ there exist a field $\F$ of characteristic $p$ and a local system $\rho : \pi_1(T) \to \F^*$ such that 
$HF((T,\rho),(T,\rho);\F) \ne 0$. Then $T$ is Hamiltonian isotopic to the monotone $T^n$-orbit.
\end{conj}
The converse holds by Corollary \ref{cor6modp}.

\section{Another Galois Symmetry}
\label{sec;anogalois}

\subsection{The monodromy symmetry and the combined Galois symmetry}
\label{subsec;5combined}

In this section we review another Galois symmetry introduced in 
\cite{fukaya:galois} and combine it 
to our story of $\Q$ structure.
As explained in \cite{fukaya:galois}, this Galois symmetry is the monodromy around $T=0$, that is, 
the deck transformation of the K\"ahler moduli space; see also Remark \ref{rem6gamma} (5).
\par
Let $(X,\omega)$ be a compact symplectic manifold with $[\omega] \in H^2(X;\Z)$ and $(\mathcal P,\nabla)$ a prequantum bundle 
(Definition \ref{defn5prequantum}). We use the notions of rational and $m$-rational Lagrangian submanifolds in 
Definition \ref{defn5rational}.
\begin{defn}
Let $L$ be a Lagrangian submanifold and $b \in H^{\rm odd}(L;\Lambda^{\C}_0)$
a (weak)  bounding cochain.
We say $b$ is {\it $T$-$m$-rational}\index{T-m-rational@$T$-$m$-rational} if $b$ is gauge equivalent (Definition \ref{defn2gauge}) to $b'$ such that
$$
b' \in H^{\rm odd}(L;\C[[T^{1/m}]]).
$$
We say $b$ is $T$-rational\index{T-rational@$T$-rational} if it is $T$-$m$-rational for some $m \in \Z_+$.
Hereafter $\C[T^{-1},T^{1/m}]]$ denotes the field of formal Laurent series in $T^{1/m}$, 
that is, $\C[[T^{1/m}]][T^{-1}]$.
\end{defn}
\begin{rem}
$T$ rationality of bounding cochain  in the above sense is not related to the rationality of 
bounding cochain in Definition \ref{defn21}.
\end{rem}
Let $L,L'$ be $m$-rational Lagrangian submanifolds
and $b,b'$ bounding cochains of them, respectively, which are $T$-$m$-rational.
Let $\rho = 1 \in \Z/m\Z$ be the generator.
(For a disk $\beta$ with boundary on a single embedded $m$-rational Lagrangian submanifold we have $\omega(\beta) \in \frac{1}{m}\Z$ by (\ref{form5chiL}). 
For a strip, or more generally a polygon with corners at the intersection points of $L$ and $L'$ (or at the switching points of an immersed $L$), 
this is not the case. As in \cite[Definition 3.3]{fukaya:galois}, we fix base points of $L$ and $L'$ and paths from them to the corners, 
and correct the energy using the holonomy of $\mathcal P$ along these paths: the generator $[p]$ at a corner $p$ is replaced by 
$T^{c(p)}[p]$ with $c(p) \in [0,1/m)$ determined by this holonomy. 
Then the corrected energies lie in $\frac{1}{m}\Z$. See Lemma \ref{lem5Eprime} for the precise statement.)
\begin{defn}\label{defn5brho}
We define $b^{\rho}$ as follows.
Put
$$
b = \sum_{k=0}^{\infty} b_k T^{k/m}
$$
with $b_k \in H^{\rm odd}(L;\C)$. Then
$$
b^{\rho} = 2\pi\sqrt{-1}\,\widetilde{\mathcal P}(L) + \sum_{k=0}^{\infty}  \exp(2\pi \sqrt{-1}k/m)b_k T^{k/m},
$$
where $\widetilde{\mathcal P}(L) \in H^1(L;\R)$ is a lift of $\mathcal P(L)$. (The choice of the lift does not matter, since the degree one part of $b$ at $T^0$ enters only through its exponential, Section \ref{sec;defformain}.)
Thus the coefficients are rotated, and the local system $\exp(b_{1,0})$ is twisted by the holonomy $hol_{\mathcal P}$ of the prequantum bundle. This corresponds to $(L,\mathcal L,b) \mapsto (L,\mathcal L\otimes\xi\vert_L,b^{\rho})$ in \cite[(8) and Theorem 2.4]{fukaya:galois}, where the flat bundle $\mathcal L$ is kept separately from $b$ and $b^{\rho}$ is obtained by rotating the coefficients only (and $\xi$ is the prequantum bundle there, see Remark \ref{rem5sign}).
We define $b^{\prime \rho}$ in the same way.
\end{defn}
The following is proved in \cite{fukaya:galois}.
\begin{lem}\label{lem45}
In the above situation, the following holds.
\begin{enumerate}
\item $b^{\rho}$ and $b^{\prime \rho}$ are (weak) bounding cochain.
\item Floer homology $HF((L,b),(L',b');\C[T^{-1},T^{1/m}]])$
of $\C[T^{-1},T^{1/m}]]$ coefficient is defined.
(In case $b,b'$ are weak bounding cochain 
we assume ${\rm PO}(b) = {\rm PO}(b')$.)
\item
The isomorphism
$$
\rho_* : 
HF((L,b),(L',b');\C[T^{-1},T^{1/m}]])
\to HF((L,b^{\rho}),(L',b^{\prime \rho});\C[T^{-1},T^{1/m}]])
$$
is defined such that it is $\C[T^{-1},T]]$ linear and 
$$
\rho_*(ax) = a^{\rho} \rho_*(x).
$$
\end{enumerate}
\end{lem}
Now the main result of \cite{fukaya:galois}  is as follows.
\begin{shitu}\label{situ46}
We consider a finite set of 
$m$-rational Lagrangian submanifolds $L_i$
and finite sets of $T$-$m$-rational (weak) bounding cochains $b_{i,j}$
of $L_i$.
We assume $b_{i,j}^{\rho} = b_{i,j'}$ for some $j'$.
We put
$
\mathbb L = \{(L_i,b_{i,j}) \mid i, j\}.
$
\end{shitu}
\begin{thm}\label{thm5Zm}
In Situation \ref{situ46} there exists a filtered $A_{\infty}$ category ${\rm Fuk}(\mathbb L;\allowbreak\C[[T^{1/m}]])$
defined over the Novikov ring $\C[[T^{1/m}]]$ together with 
a $\Z_m$-action on it, such that on objects it is $(L,b) \to (L,b^{\rho})$ and 
on morphisms it is as in Lemma \ref{lem45} (3).
\end{thm}
In other words the isomorphism in Lemma \ref{lem45} (3) 
commutes all the structure operation of $A_{\infty}$ category.

Now we combine two Galois symmetries.

\begin{shitu}\label{situ47}
Let $m$ be a positive integer and
$\mathbb F$ a finite Galois extension of $\Q$ such that
$\exp(2\pi\sqrt{-1}/m) \in \mathbb F$.
In Situation \ref{situ46} we assume furthermore that:
\begin{enumerate}
\item
$b_{i,j}$ is defined over $\mathbb F$.
\item 
For any $\sigma \in Gal(\mathbb F/\Q)$ the bounding cochain 
$b^{\sigma}_{i,j}$ is $b_{i,j'}$ for some $j'$.
\end{enumerate}
\end{shitu}

We consider the Galois group ${\rm Gal}(\mathbb F[T^{-1},T^{1/m}]]/\Q[T^{-1},T]])$.
It is easy to see that there exists an exact sequence
$$
1 \to \Z_m \to {\rm Gal}(\mathbb F[T^{-1},T^{1/m}]]/\Q[T^{-1},T]]) \to {\rm Gal}(\mathbb F/\Q) \to 1.
$$
Here $a \in \Z_m$ acts by $T^{1/m} \mapsto \exp(2\pi\sqrt{-1}a/m)T^{1/m}$ and trivially on $\mathbb F$.
This sequence splits ($Gal(\mathbb F/\Q)$ acts on the coefficients and fixes $T^{1/m}$),
and the Galois group is the semi-direct product $\Z_m \rtimes {\rm Gal}(\mathbb F/\Q)$, where 
${\rm Gal}(\mathbb F/\Q)$ acts on $\Z_m \cong \mu_m$ by the cyclotomic character.

\begin{thm}\label{thm5combined}
In Situation \ref{situ47} there exists a filtered $A_{\infty}$ category ${\rm Fuk}(\mathbb L;\mathbb F[[T^{1/m}]])$
defined over the Novikov ring $\mathbb F[[T^{1/m}]]$ together with 
an action on it of the group
$$
{\rm Gal}(\mathbb F[T^{-1},T^{1/m}]]/\Q[T^{-1},T]]),
$$
such that on objects 
$\rho$ acts by $(L,b) \mapsto (L,b^{\rho})$ and $\sigma \in {\rm Gal}(\mathbb F/\Q)$ acts by $(L,b) \mapsto (L,b^{\sigma})$, and 
on morphisms it is semi-linear as in Lemma \ref{lem45} (3) and Theorem \ref{thm11} (8).
\end{thm}

The Hochschild homology and cohomology of ${\rm Fuk}(\mathbb L;\mathbb F[T^{-1},T^{1/m}]])$
whose coefficient fields are $\mathbb F[T^{-1},T^{1/m}]]$  have an 
action of $ {\rm Gal}(\mathbb F[T^{-1},T^{1/m}]]/\Q[T^{-1},T]])$ which is 
semi-linear in the same sense as Theorem \ref{thm11} (8),(9).
Therefore we can define a $\Q[T^{-1},T]]$ 
structure on them.

\begin{thm}\label{thm5OCQ}
Open-closed and closed-open maps are defined over $\Q[T^{-1},T]]$.
\end{thm}

These theorems are proved in Subsection \ref{subsec;5proofs}.

\begin{rem}\label{rem5mirror}
We discuss the mirror counterpart of the combined Galois symmetry in Situation \ref{situ47}.
\begin{enumerate}
\item 
Let $K = \Q((q))$. Since the characteristic is $0$, every finite extension of $K$ is of the form $\F((q^{1/m}))$ 
for a number field $\F$ and $m \in \Z_+$ (Puiseux). Therefore the absolute Galois group of $K$ is 
$$
Gal(\overline K/K) \cong \widehat{\Z}(1) \rtimes Gal(\overline{\Q}/\Q),
$$
where $\widehat{\Z}(1) = \varprojlim \mu_m$ is the inertia group, on which $Gal(\overline{\Q}/\Q)$ acts through the cyclotomic character.
The group $\Z_m \rtimes Gal(\F/\Q) = Gal(\F((q^{1/m}))/\Q((q)))$ appearing in Section \ref{sec;anogalois} 
(with $q$ in place of $T$) is a finite quotient of it, and the semi-direct product structure is the same.
\item 
Suppose that the mirror $Y$ of $X$ is defined over $K = \Q((q))$ and that the mirror map has the form 
$q = T\cdot\phi(T)$ with $\phi \in 1 + T\Q[[T]]$. 
(For Greene-Plesser mirror pairs this follows from the integrality of mirror maps proved in \cite{GHHPS25}.)
Then $q^{1/m} = T^{1/m}\phi(T)^{1/m}$ and $\phi(T)^{1/m} \in 1 + T\Q[[T]]$, so that $\Q((q^{1/m})) = \Q((T^{1/m}))$ and 
the identification of the coefficient fields is compatible with the actions of $\Z_m \rtimes Gal(\F/\Q)$ on both sides.
The assumption in Situation \ref{situ46} that the Lagrangian submanifolds are $m$-rational, so that the energies 
lie in $\frac{1}{m}\Z$, corresponds to the fact that $Y$ is defined over $\Q((q))$ rather than over the 
Novikov field with real exponents.
\item 
In this situation $Gal(\overline K/K)$ acts on ${\rm Perf}(Y\otimes_K\overline K)$ through the second factor. 
We expect that, under homological mirror symmetry, the action of $\Z_m \rtimes Gal(\F/\Q)$ on the Fukaya category 
${\rm Fuk}(\mathbb L;\F[T^{-1},T^{1/m}]])$ in Section \ref{sec;anogalois} corresponds to the action of its quotient of 
$Gal(\overline K/K)$ on ${\rm Perf}(Y\otimes_K\F((q^{1/m})))$.
The $\Z_m$ part corresponds to the inertia group, that is, to the monodromy around the large complex structure limit $q = 0$; 
on the A-side it is the deck transformation of the K\"ahler moduli space in the direction of $[\omega]$ (\cite{fukaya:galois}). 
This is a categorical and arithmetic form of the classical correspondence between the monodromy around the large 
complex structure limit and the deck transformation of the K\"ahler moduli space. 
The $Gal(\F/\Q)$ part is the arithmetic Galois action discussed in Section \ref{sec;appl}.
\item 
For example, in the situation of Remark \ref{rem65}, a point $y \in Y(\F((q^{1/m})))$ 
should correspond to a pair $(L,b)$ of a Lagrangian torus fiber and a bounding cochain $b$ which is defined over $\F$ 
and involves $T^{1/m}$, and the action of $\Z_m\rtimes Gal(\F/\Q)$ on such points should correspond to 
$(L,b) \mapsto (L,b^{\rho})$, $(L,b) \mapsto (L,b^{\sigma})$.
\end{enumerate}
The $\Z_m$ part of this picture is discussed in \cite{fukaya:galois}; the combination with $Gal(\F/\Q)$ is new.
\end{rem}

\subsection{Examples}
\label{subsec;5examples}

We compute the combined Galois symmetry in the examples of Section \ref{sec;examples}.
We first make explicit how $\rho = 1 \in \Z_m$ acts on the bounding cochains $b = b_{1,0} + b_+$ of a toric fiber.
The structure operations are $\frak m^b_k = \sum_{\beta}T^{\omega(\beta)}y^{\partial\beta}\frak m_{k,\beta}(\cdots)$ as in (\ref{form2525}), and $\rho$ maps
$T^{\omega(\beta)}$ to $e^{2\pi\sqrt{-1}\omega(\beta)}T^{\omega(\beta)}$. If $L$ is $m$-rational, $e^{2\pi\sqrt{-1}\omega(\beta)}$ depends only on $\partial\beta$ and is equal to
$\chi_L(\partial\beta)$, where $\chi_L = hol_{\mathcal P} : H_1(L;\Z) \to \mu_m$ is the holonomy of the prequantum bundle (see (\ref{form5chiL}) and Remark \ref{rem5sign}).
Therefore $\rho$ maps the object $(L,b)$ to $(L,b^{\rho})$, where, as in Lemma \ref{lem45}, $b^{\rho}_+$ is obtained by rotating the coefficients and $b^{\rho}_{1,0}$ is
twisted by $\chi_L$; in terms of the coordinates $y = (y_1,\dots,y_n)$ of the critical points of the potential function,
\begin{equation}\label{form5rho}
y_i \mapsto \chi_L(\gamma_i)\,\rho(y_i),
\end{equation}
where $\gamma_i$ is the basis of $H_1(L;\Z)$ and $\rho(y_i)$ is obtained by $T^{1/m} \mapsto e^{2\pi\sqrt{-1}/m}T^{1/m}$.
In particular ${\rm PO}(b^{\rho}) = \rho({\rm PO}(b))$.
For a toric fiber $L = \mu^{-1}(u)$ and the standard basis $\gamma_i$, we have $\chi_L(\gamma_i) = e^{2\pi\sqrt{-1}u_i}$, so $L$ is $m$-rational if and only if $u \in \frac1m\Z^n$.

\begin{exm}\label{exm5CPn}
Let $X = \C\P^n$ with the normalization of Section \ref{subsec;CPn}, so that $[\omega]$ is the generator of $H^2(X;\Z)$ and the prequantum bundle is $\mathcal O(1)$.
The Clifford torus $T^n(0) = \mu^{-1}(\frac{1}{n+1},\dots,\frac{1}{n+1})$ is $(n+1)$-rational, with $\chi(\gamma_i) = \zeta = e^{2\pi\sqrt{-1}/(n+1)}$.
Its bounding cochains $b(k)$, $y_1 = \dots = y_n = \zeta^k$ (Section \ref{subsec;CPn}), do not depend on $T$, so they are $T$-$(n+1)$-rational and $\rho(y_i) = y_i$.
By (\ref{form5rho}),
$$
b(k)^{\rho} = b(k+1),
$$
in accordance with ${\rm PO}(b(k)) = (n+1)\zeta^kT^{1/(n+1)}$ and $\rho(T^{1/(n+1)}) = \zeta T^{1/(n+1)}$.
On the other hand $\sigma \in Gal(\Q(\zeta)/\Q)$ with $\sigma(\zeta) = \zeta^a$ maps $b(k)$ to $b(ak)$.
Hence the group
$$
Gal(\Q(\zeta)((T^{1/(n+1)}))/\Q((T))) \cong \Z_{n+1}\rtimes(\Z/(n+1)\Z)^{\times}
$$
acts on the set $\{b(k) \mid k \in \Z/(n+1)\Z\}$ of the critical points by the affine transformations $k \mapsto ak + c$, and this action is transitive
(already the subgroup $\Z_{n+1}$ acts simply transitively). The stabilizer of $b(0)$ is the subgroup $(\Z/(n+1)\Z)^{\times}$, whose fixed field is $\Q((T^{1/(n+1)}))$.
\par
Correspondingly, over $\Q((T)) = \Q[T^{-1},T]]$ the quantum cohomology
$$
QH(\C\P^n;\Q((T))) = \frac{\Q((T))[x]}{(x^{n+1} - T)} \cong \Q((T^{1/(n+1)}))
$$
is a field (the polynomial $x^{n+1} - T$ is irreducible by Eisenstein's criterion), and the Hochschild cohomology with the $\Q((T))$-structure of
Section \ref{sec;anogalois} is isomorphic to it.
Compare this with Section \ref{subsec;CPn}: with respect to the $\Lambda^{\Q}$-structure, where only $Gal(\Q(\zeta)/\Q)$ acts, the orbits are indexed by the divisors $d$
of $n+1$ and $QH(\C\P^n;\Lambda^{\Q}) \cong \bigoplus_{d\mid n+1}\Q(\zeta_d)\otimes_{\Q}\Lambda^{\Q}$. The additional symmetry $\Z_{n+1}$ merges all the orbits into one.
\end{exm}

\begin{exm}\label{exm5blowup}
Let $X_{\rho}$ be the one point blow up of $\C\P^2$ in Section \ref{subsec;blowup}. To have a prequantum bundle we assume $\rho \in \Q$ and rescale the symplectic form
by a positive integer $A$ such that $A$ and $A(1-\rho)$ are integers; this replaces $T$ by $T^A$ in the formulas of Section \ref{subsec;blowup}, and the fiber
$\mu^{-1}(u)$ by $\mu^{-1}(Au)$.
\par
{\it The monotone case $\rho = 2/3$.} We take $A = 3$. The fiber $L_0$ becomes $\mu^{-1}(1,1)$, which is Bohr-Sommerfeld, and the potential is
$T(y'_1 + y'_2 + 1/(y'_1y'_2) + 1/y'_2)$ with integral exponents. Thus the $\Z_m$-part acts trivially on the objects, and the combined symmetry reduces to the
$S_4$-symmetry of Section \ref{subsec;blowup}; $QH(X_{2/3};\Q((T))) \cong \Q(\alpha)((T))$ is a field of degree $4$ over $\Q((T))$.
\par
{\it A non-monotone case.} Let $\rho = 3/4$ and $A = 4$. The potential becomes ${\rm PO} = y_1 + y_2 + T^4/(y_1y_2) + T^3/y_2$.
The fiber $L_1$ becomes $\mu^{-1}(1,2)$, which is Bohr-Sommerfeld, and its bounding cochain $b_1$ is defined over $\Q$ and does not involve fractional powers of $T$;
it is fixed by the whole group.
The fiber $L_2$ becomes $\mu^{-1}(4/3,4/3)$, which is $3$-rational with $\chi(\gamma_1) = \chi(\gamma_2) = \omega = e^{2\pi\sqrt{-1}/3}$.
Putting $y_i = T^{4/3}y'_i$ we have
$$
{\rm PO} = T^{4/3}\Big(y'_1 + y'_2 + \frac{1}{y'_1y'_2}\Big) + T^{5/3}\frac{1}{y'_2},
$$
and the three critical points $b(k)$, $y'(k) \equiv (\omega^k,\omega^k)$, have coordinates in $\Q(\omega)[[T^{1/3}]]$; they are $T$-$3$-rational.
(Note that the exponents $4/3, 4/3, 4/3, 5/3$ of the four terms are rotated by $\omega, \omega, \omega, \omega^2$, which agree with
$\chi(\gamma_1), \chi(\gamma_2), \chi(-\gamma_1-\gamma_2), \chi(-\gamma_2)$, as it should be.)
By (\ref{form5rho}) and the uniqueness of the critical point with a given leading term, $b(k)^{\rho} = b(k+1)$, while the complex conjugation exchanges $b(1)$ and $b(2)$.
Hence the group $Gal(\Q(\omega)((T^{1/3}))/\Q((T))) \cong \Z_3\rtimes\Z_2 \cong S_3$ acts transitively on $\{b(0),b(1),b(2)\}$, although $b(0)$ is defined over $\Q$.
Correspondingly, the equation (\ref{form32}) for the critical points becomes $Y^4 + TY^3 - T^5 = 0$ (with $Y = y_1$), whose Newton polygon over $\Q((T))$ has the edges
from $(0,5)$ to $(3,1)$ and from $(3,1)$ to $(4,0)$. The second edge gives a root in $\Q((T))$ (the fiber $L_1$), and the first one gives an irreducible factor of degree $3$
whose roots have valuation $4/3$ (the fiber $L_2$). Therefore
$$
QH(X_{3/4};\Q((T))) \cong \Q((T)) \oplus \Q((T^{1/3})),
$$
while $QH(X_{3/4};\Lambda^{\Q}) \cong \Lambda^{\Q}\oplus\Lambda^{\Q}\oplus\Q(\sqrt{-3})\otimes_{\Q}\Lambda^{\Q}$ (Section \ref{subsec;blowup}).
The same phenomenon occurs for any rational $\rho \ne 2/3$ such that the fiber corresponding to an edge of the Newton polygon is not Bohr-Sommerfeld
after the rescaling.
\end{exm}

\subsection{An application: superheaviness in $\mathbb C\mathbb P^n$}
\label{subsec;5superheavy}

As an application of Example \ref{exm5CPn} we show that {\it any} Lagrangian submanifold of $\C\P^n$ with nontrivial Floer cohomology is superheavy in the sense of \cite[Definition 1.1]{EntovPolterovich}\index{superheavy}.
Let $e_k \in QH(\C\P^n;\Lambda^{\C})$ ($k = 0,\dots,n$) be the idempotents of the decomposition $QH(\C\P^n;\Lambda^{\C}) \cong \bigoplus_k\Lambda^{\C}e_k$
into the eigenspaces of $c_1\cup^Q$, where $e_k$ corresponds to the eigenvalue $(n+1)\zeta^kT^{1/(n+1)}$, and let $\zeta_{e_k}$ be the
spectral quasi-state associated to $e_k$\index{spectral quasi-state} (see \cite{EntovPolterovich} and \cite{FOOOspec}).
Here we use the spectral invariants and the partial quasi-states over the universal Novikov field $\Lambda^{\C}$, as in \cite{FOOOspec}. In \cite{EntovPolterovich} the quantum homology is taken over the field $K_{\Gamma}$ of generalized Laurent series in $s$ (and the variable $q$ of degree $2$), where $\Gamma \subset \R$ is the group of periods; identifying $s^{-1}$ with $T$ and putting $q = 1$, $K_{\Gamma}$ is a subfield of $\Lambda^{\C}$ and $QH_{2n}(M;K_{\Gamma})\otimes_{K_{\Gamma}}\Lambda^{\C} = QH(M;\Lambda^{\C})$. For $M = \C\P^n$ the algebra $QH_{2n}(\C\P^n;K_{\Gamma})$ is a field (\cite[Section 1.6]{EntovPolterovich}), so that its only nonzero idempotent is the unit, while over $\Lambda^{\C}$, which contains $T^{1/(n+1)}$, it splits into the $n+1$ fields $\Lambda^{\C}e_k$. The definitions of \cite[Definition 1.1]{EntovPolterovich} and the argument of \cite[Remark 1.21]{EntovPolterovich} use only the properties of the spectral invariants, which hold over $\Lambda^{\C}$ (\cite{FOOOspec}), and we apply them to the idempotents $e_k$ over $\Lambda^{\C}$.
Let ${\rm Fuk}_k(\C\P^n)$ be the summand of the Fukaya category over $\Lambda^{\C}$ with $\frak m_0 = (n+1)\zeta^kT^{1/(n+1)}{\bf e}$.
Its objects are Lagrangian submanifolds equipped with flat $\C^*$ local systems (not necessarily unitary) and weak bounding cochains.
\par
We first observe that the twist by $\rho$ in Section \ref{subsec;5examples} does not require rationality, provided we allow local systems.
Let $(X,\omega)$ be a compact symplectic manifold with $[\omega] \in H^2(X;\Z)$ and a prequantum bundle $(\mathcal P,\nabla)$.
For a Lagrangian submanifold $L$ let $\chi_L = hol_{\mathcal P} : H_1(L;\Z) \to U(1)$ be the holonomy of the flat connection $\nabla\vert_L$. Then 
\begin{equation}\label{form5chiL}
e^{2\pi\sqrt{-1}\omega(\beta)} = \chi_L(\partial\beta) \qquad (\beta \in H_2(X,L;\Z)),
\end{equation}
since for $u : (D^2,\partial D^2) \to (X,L)$ the holonomy of $u^*\nabla$ along $\partial D^2$ is $\exp(-\int_{D^2}F)$, where $F = -2\pi\sqrt{-1}\,u^*\omega$ is its curvature.
\begin{rem}\label{rem5sign}
In \cite{fukaya:galois} the prequantum bundle $(\xi,\nabla^{\xi})$ has the curvature $2\pi\sqrt{-1}\,\omega$, and the holonomy is written as $\exp(\int F)$, so that $\exp(2\pi\sqrt{-1}\omega(\beta)) = hol_{\xi}(\partial\beta)$ \cite[(18)]{fukaya:galois}. Thus $hol_{\xi}$ there is our $\chi_L = hol_{\mathcal P}$, and (\ref{form5chiL}) is \cite[(18)]{fukaya:galois}.
\end{rem}
Let $\rho : \Lambda^{\C} \to \Lambda^{\C}$ be the valuation preserving\glsadd{syR8rho} field automorphism $\sum a_iT^{\lambda_i} \mapsto \sum a_ie^{2\pi\sqrt{-1}\lambda_i}T^{\lambda_i}$.
It is defined for all $\lambda_i \in \R$; it has infinite order in general.
\begin{lem}\label{lem5rhoext}
Let $L$ be a compact relatively spin Lagrangian submanifold of $X$, $\sigma \in {\rm Hom}(H_1(L;\Z),\C^*)$ a flat $\C^*$ local system on $L$, and $b$ a weak bounding cochain of $(L,\sigma)$.
Then $\rho(b)$ is a weak bounding cochain of $(L,\sigma\chi_L)$, 
$$
{\rm PO}(L,\sigma\chi_L,\rho(b)) = \rho({\rm PO}(L,\sigma,b)),
$$
and $\rho$ induces a $\rho$-semi-linear isomorphism 
$$
HF((L,\sigma,b),(L,\sigma,b);\Lambda^{\C}) \cong HF((L,\sigma\chi_L,\rho(b)),(L,\sigma\chi_L,\rho(b));\Lambda^{\C}).
$$
The same holds for the closed-open map: $\frak q_{(L,\sigma\chi_L,\rho(b))}(\rho(x)) = \rho(\frak q_{(L,\sigma,b)}(x))$, where $\rho$ acts on $H(X;\Lambda^{\C})$ through the coefficients.
\end{lem}
\begin{proof}
The structure operations of $(L,\sigma)$ are $\frak m^{\sigma}_k = \sum_{\beta}T^{\omega(\beta)}\sigma(\partial\beta)\frak m_{k,\beta}$, where $\frak m_{k,\beta}$ are defined over $\C$
(indeed over $\R$) and do not involve $T$. Applying $\rho$ to the coefficients we obtain, by (\ref{form5chiL}),
$$
\rho\circ\frak m^{\sigma}_k\circ(\rho^{-1})^{\otimes k} = \sum_{\beta}e^{2\pi\sqrt{-1}\omega(\beta)}T^{\omega(\beta)}\sigma(\partial\beta)\frak m_{k,\beta} = \frak m^{\sigma\chi_L}_k.
$$
Therefore $\rho$ is a $\rho$-semi-linear filtered $A_{\infty}$ isomorphism from $(H(L;\Lambda^{\C}_0),\frak m^{\sigma})$ to $(H(L;\Lambda^{\C}_0),\frak m^{\sigma\chi_L})$, 
which maps the unit to the unit. Hence it maps weak bounding cochains to weak bounding cochains, ${\rm PO}$ to $\rho({\rm PO})$, and induces the isomorphism of Floer cohomologies.
The closed-open map is defined in the same way by the moduli spaces of disks with interior marked points, and the same argument applies, since the classes $\beta$ there are again in 
$H_2(X,L;\Z)$ and the cycles of $X$ are not changed by $\rho$.
\end{proof}
If $L$ is $m$-rational and $b$ is $T$-$m$-rational, then $\chi_L$ takes values in $\mu_m$, and $(L,\chi_L,\rho(b))$ is the object $(L,b^{\rho})$ of (\ref{form5rho}), where the local system 
$\chi_L$ is absorbed in the degree one part $b_{1,0}$. In general the local system $\chi_L$ cannot be absorbed in this way, but objects with local systems are 
allowed in the Fukaya category (see also Section \ref{subsec;12local}).
\par
Lemma \ref{lem5rhoext} holds also for an immersed Lagrangian submanifold $i_L : \tilde L \to X$, if $\chi_L$ is replaced by the pull back $i_L^*\mathcal P$ regarded as a local system on the immersed Lagrangian 
(Subsection \ref{subsec;12local}): a flat line bundle on $\tilde L$ together with the identifications of the fibers at $p$ and $q$ for each switching pair $(p,q)$, $i_L(p) = i_L(q)$, 
given by the fiber $\mathcal P_{i_L(p)}$. Indeed, for a disk of class $\beta$ with switching corners, $e^{2\pi\sqrt{-1}\omega(\beta)}$ is the holonomy of $\mathcal P$ along its boundary, 
which is the product of the parallel transports of $i_L^*\mathcal P$ along the boundary arcs and of these identifications at the corners; the proof is then the same.

\begin{thm}\label{thm5superheavy}
Let $L \subset \C\P^n$ be a relatively spin Lagrangian submanifold and $b$ a weak bounding cochain of $L$ such that $HF((L,b),(L,b);\Lambda^{\C}) \ne 0$.
\begin{enumerate}
\item We have ${\rm PO}(b) = (n+1)\zeta^kT^{1/(n+1)}$ for some $k$. The object $(L,b)$ split-generates ${\rm Fuk}_k(\C\P^n)$,
which is also split-generated by $(T^n(0),b(k))$.
\item The quasi-states $\zeta_{e_0},\dots,\zeta_{e_n}$ coincide, and $L$ is superheavy with respect to them.
\item The $n+1$ objects $(L,\chi_L^{\,j},\rho^j(b))$, $j = 0,\dots,n$, split-generate the
Fukaya category of $\C\P^n$ over $\Lambda^{\C}$.
\end{enumerate}
\end{thm}
\begin{proof}
(1) The closed-open map $\frak q : QH(\C\P^n;\Lambda^{\C}) \to HF((L,b),(L,b);\Lambda^{\C})$ is a unital ring homomorphism, and $\frak q(c_1) = {\rm PO}(b)\cdot 1$
(\cite{Auroux07}, \cite{AFOOO}). Since $HF((L,b),(L,b)) \ne 0$, ${\rm PO}(b)$ is an eigenvalue of $c_1\cup^Q$ and $\frak q(e_k) = 1$ for the corresponding $k$.
Since $e_kQH(\C\P^n;\Lambda^{\C}) = \Lambda^{\C}e_k$ is one dimensional, the duality between $\frak p$ and $\frak q$ (Theorem \ref{thm14} (7)) implies that the open-closed map
of $(L,b)$ hits $e_k$, and the split generation criterion (\cite{AFOOO}, Theorem \ref{thm15}) shows that $(L,b)$ split-generates ${\rm Fuk}_k(\C\P^n)$. The same applies to
$(T^n(0),b(k))$.
\par
(2) The automorphism $\rho$ of Section \ref{sec;anogalois} extends to a valuation preserving automorphism of the field $\Lambda^{\C}$ by $T^{\lambda} \mapsto e^{2\pi\sqrt{-1}\lambda}T^{\lambda}$
($\lambda \in \R$). Since $[\omega]$ is integral, the Hamiltonian Floer complexes (with the capped periodic orbits as a basis), their differentials, the Piunikhin homomorphisms (\cite[(3.18)]{FOOOspec})\index{Piunikhin homomorphism} and the
quantum product are defined over $\C[T^{-1},T]]$ with integral exponents of $T$, on which $\rho$ acts trivially. Hence $\rho$ acts semi-linearly on them,
preserving the action filtrations, and the spectral invariants (\cite{Oh05Prog}, \cite{Oh05Duke}, \cite{Oh09}, \cite{FOOOspec}) satisfy $c(\rho(a),H) = c(a,H)$ for $a \in QH(\C\P^n;\Lambda^{\C})$.
By Example \ref{exm5CPn}, $\rho$ maps the eigenvalue $(n+1)\zeta^kT^{1/(n+1)}$ to $(n+1)\zeta^{k+1}T^{1/(n+1)}$, hence $\rho(e_k) = e_{k+1}$.
Therefore $\zeta_{e_k}$ does not depend on $k$.
By (1) and \cite[Theorem 1.6]{FOOOspec}, $L$ is $\zeta_{e_k}$-heavy for the $k$ in (1). Since $e_kQH(\C\P^n;\Lambda^{\C})$ is a field, heaviness with respect to $\zeta_{e_k}$ implies superheaviness
(\cite[Remark 1.21]{EntovPolterovich}: if $e$ is the unity of a field which is a direct summand of the quantum homology algebra, the partial quasi-state $\zeta_e$ is $\R$-homogeneous, and every $e$-heavy set is $e$-superheavy). Hence $L$ is superheavy with respect to $\zeta_{e_k}$, which is equal to all the $\zeta_{e_j}$.
\par
(3) By Lemma \ref{lem5rhoext} applied $j$ times, $(L,\chi_L^{\,j},\rho^j(b))$ is an object with nontrivial Floer cohomology and
$$
{\rm PO}(L,\chi_L^{\,j},\rho^j(b)) = \rho^j({\rm PO}(b)) = (n+1)\zeta^{k+j}T^{1/(n+1)},
$$
since $\rho(T^{1/(n+1)}) = \zeta T^{1/(n+1)}$. The proof of (1) applies to objects with local systems without change. Hence $(L,\chi_L^{\,j},\rho^j(b))$ split-generates 
${\rm Fuk}_{k+j}(\C\P^n)$. Since the Fukaya category is the direct sum of the summands ${\rm Fuk}_k(\C\P^n)$, $k = 0,\dots,n$, the assertion follows.
No rationality of $L$ is needed, since we use only $\rho^0,\dots,\rho^n$ and not the finiteness of the order of $\rho$.
\end{proof}

\begin{rem}\label{rem5superheavy}
The argument of Theorem \ref{thm5superheavy} (2), which uses the Galois symmetry to show that the quasi-states $\zeta_{e_k}$ coincide,
was explained to the author by K. Ono.
The equality of the quasi-states in Theorem \ref{thm5superheavy} (2) uses only the $\Z_{n+1}$-part of the combined Galois symmetry, which acts transitively on the idempotents
$e_k$ by Example \ref{exm5CPn}. The arithmetic part $Gal(\Q(\zeta)/\Q)$ alone is not enough, since its orbits on $\{e_k\}$ are indexed by the divisors of $n+1$.
In Theorem \ref{thm5superheavy} (3), the $n+1$ pairs $(\chi_L^{\,j},\rho^j(b))$ of local systems and bounding cochains on the single Lagrangian submanifold $L$ play the role of the $n+1$ bounding cochains $b(k)$ of the
Clifford torus. 
We do not assume that $L$ is rational. Rationality is used in Section \ref{subsec;5combined} to make $\rho$ of finite order, so that it is combined with $Gal(\F/\Q)$ and the structures 
descend to $\Q$; for Theorem \ref{thm5superheavy}, which is a statement over $\Lambda^{\C}$, only $\rho^0,\dots,\rho^n$ are used. 
Nevertheless, a Lagrangian submanifold homotopy equivalent to $T^n$ with nontrivial Floer cohomology turns out to be monotone, and hence rational (Proposition \ref{prop5torus}).
\end{rem}

We expect that, under mild assumptions, the Lagrangian submanifold $L$ in Theorem \ref{thm5superheavy} is rational and the bounding cochain $b$ is defined over 
the field generated by the $(n+1)$-th roots of unity; more precisely, that $(L,b)$ is defined over $\Q(\zeta)[T^{-1},T^{1/(n+1)}]]$. 
In the rest of this subsection we give a partial answer to this expectation (Proposition \ref{prop5torus}).

For a flat $\C^*$ local system $y \in {\rm Hom}(H_1(L;\Z),\C^*)$ and $b_+ \in H^{\rm odd}(L;\Lambda^{\C}_+)$ we write $(L,y,b_+)$ for the object of the Fukaya category with the 
structure operations $\frak m^{y,b_+}_k = \sum_{\beta}T^{\omega(\beta)}y^{\partial\beta}\frak m_{k,\beta}(\dots)$ with $b_+$ inserted as in (\ref{form2525}).
Here $y$ is the energy zero part of the bounding cochain: the degree one part of $b$ modulo $\Lambda_+$ is $b_{1,0}$ with $y = \exp(b_{1,0})$.
We use $y$ rather than $b_{1,0}$, since the field automorphisms below are not continuous and do not commute with $\exp$.
\par
We use the following elementary fact. Let $(L,y,b_+)$ and $(L,y',b'_+)$ be two objects with the same Lagrangian submanifold $L$ and the same ${\rm PO}$, and put
$\xi = y'y^{-1}$. The energy zero part of the Floer complex $CF((L,y,b_+),(L,y',b'_+))$ is the cochain complex of $L$ with coefficients in the local system $\xi$.
Therefore, by the spectral sequence associated to the energy filtration (\cite[Section 6.3 and Theorem 6.3.28]{fooo09}), which converges since the structure is $\mathcal G$-gapped,
\begin{equation}\label{form5jump}
H^*(L;\xi) = 0 \ \Longrightarrow \ HF((L,y,b_+),(L,y',b'_+);\Lambda^{\C}) = 0.
\end{equation}

\begin{conds}\label{cond5jumptriv}
$H^*(L;\xi) = 0$ for every nontrivial $\xi \in {\rm Hom}(H_1(L;\Z),\C^*)$.
\end{conds}

\begin{prop}\label{prop5torus}
Let $L \subset \C\P^n$ be a compact relatively spin Lagrangian submanifold satisfying Condition \ref{cond5jumptriv},
and let $(L,y,b_+)$ be an object such that $HF((L,y,b_+),(L,y,b_+);\Lambda^{\C}) \ne 0$. Then:
\begin{enumerate}
\item[(0)] $L$ is monotone: $\omega(\beta) = \mu(\beta)/2(n+1)$ for all $\beta \in H_2(\C\P^n,L;\Z)$, where $\mu$ is the Maslov index.
(This is Theorem \ref{thm;intromonotone}.)
\item $\chi_L^{\,n+1} = 1$, that is, $L$ is $(n+1)$-rational.
\item $y$ takes values in $\Q(\zeta)^*$, $\zeta = e^{2\pi\sqrt{-1}/(n+1)}$.
\item Assume moreover that $H^*(L;\C)$ is the exterior algebra $\Lambda^*H^1(L;\C)$ (for example, $L$ is homotopy equivalent to $T^n$), that 
$b_+ \in H^1(L;\Lambda^{\C}_+)$, and that $\frak m^{y,b_+}_1 = 0$ on the canonical model $H(L;\Lambda^{\C}_0)$, that is,
$$
{\rm rank}\,HF((L,y,b_+),(L,y,b_+);\Lambda^{\C}) = {\rm rank}\,H(L;\C).
$$
Then
$$
b_+ \in H^1(L;\Q(\zeta)[[T^{1/(n+1)}]]).
$$
In particular $b$ is $T$-$(n+1)$-rational, and the object $(L,y,b_+)$ is defined over the field $\Q(\zeta)[T^{-1},T^{1/(n+1)}]]$.
\end{enumerate}
\end{prop}
\begin{proof}
By Theorem \ref{thm5superheavy} (1), ${\rm PO}(L,y,b_+) = (n+1)\zeta^kT^{1/(n+1)}$ for some $k$ and $(L,y,b_+)$ split-generates ${\rm Fuk}_k(\C\P^n)$.
Hence, if $(L,y',b'_+)$ is any object of ${\rm Fuk}_k(\C\P^n)$ with $HF((L,y',b'_+),(L,y',b'_+)) \ne 0$, then 
\begin{equation}\label{form5nonorth}
HF((L,y,b_+),(L,y',b'_+);\Lambda^{\C}) \ne 0,
\end{equation}
since otherwise $(L,y',b'_+)$ would be orthogonal to a split-generator and hence a zero object.
\par
(0) Since $L$ is relatively spin, it is orientable and $\mu(\beta)$ is even. For a sphere class $\beta$ we have $\mu(\beta) = 2c_1(\beta) = 2(n+1)\omega(\beta)$. Hence 
$\beta \mapsto \omega(\beta) - \mu(\beta)/2(n+1)$ vanishes on the image of $H_2(\C\P^n;\Z)$, and since $\partial : H_2(\C\P^n,L;\Z) \to H_1(L;\Z)$ is surjective 
($H_1(\C\P^n;\Z) = 0$), there exists $\theta \in {\rm Hom}(H_1(L;\Z),\R)$ such that
$$
\omega(\beta) - \frac{\mu(\beta)}{2(n+1)} = \theta(\partial\beta) \qquad (\beta \in H_2(\C\P^n,L;\Z)).
$$
$L$ is monotone if and only if $\theta = 0$.
\par
For $c \in \R$ we define a $\C$-linear automorphism $\Phi_c$\glsadd{syP8phic} of $H(L;\Lambda^{\C})$ by
$$
\Phi_c(xT^{\lambda}) = \exp\Big(2\pi\sqrt{-1}\,c\,\Big(\lambda + \frac{\deg' x}{2(n+1)}\Big)\Big)\,xT^{\lambda}
$$
for $x \in H(L;\C)$ of pure degree. It preserves the energy filtration, since $c$ is real. The operation $\frak m_{k,\beta}$ has shifted degree $1-\mu(\beta)$: by the dimension formula of Section \ref{sec;Ank}, $\dim\mathcal M(\Gamma;\vec a) = n + \mu(\beta) + k - 2 - \sum_i\deg P_{a_i} - \deg P^{a_0}$, 
so that the count is nonzero only if $\deg P_{a_0} = \sum_i\deg P_{a_i} + 2 - k - \mu(\beta)$. (Here $\deg P$ is the degree of the Poincar\'e dual cohomology class, so that $\deg'{\bf e} = \deg[\tilde L] - 1 = -1$.)
Therefore, for $x_i \in H(L;\C)$ of pure degree,
$$
\aligned
&\Phi_c\big(T^{\omega(\beta)}y^{\partial\beta}\frak m_{k,\beta}(x_1T^{\lambda_1},\dots,x_kT^{\lambda_k})\big)\\
&= e^{2\pi\sqrt{-1}c(\omega(\beta) - \mu(\beta)/2(n+1) + 1/2(n+1))}\,T^{\omega(\beta)}y^{\partial\beta}\frak m_{k,\beta}(\Phi_c(x_1T^{\lambda_1}),\dots,\Phi_c(x_kT^{\lambda_k})),
\endaligned
$$
that is,
\begin{equation}\label{form5Phic}
\Phi_c\circ\frak m^{y}_k\circ(\Phi_c^{-1})^{\otimes k} = \kappa_c\,\frak m^{y\,e^{2\pi\sqrt{-1}c\theta}}_k, \qquad \kappa_c = e^{\pi\sqrt{-1}c/(n+1)},
\end{equation}
where $e^{2\pi\sqrt{-1}c\theta}$ is the local system with holonomy $\gamma \mapsto e^{2\pi\sqrt{-1}c\theta(\gamma)}$. 
Here we used $\omega(\beta) - \mu(\beta)/2(n+1) = \theta(\partial\beta)$. 
Note that the factor $e^{2\pi\sqrt{-1}c\,\omega(\beta)}$ alone is not a function of $\partial\beta$: it changes when a sphere class is added to $\beta$. 
Therefore it cannot be absorbed into a local system. 
The degree shift in the definition of $\Phi_c$ produces the additional factor $e^{-2\pi\sqrt{-1}c\,\mu(\beta)/2(n+1)}$, and the product of the two 
factors is $e^{2\pi\sqrt{-1}c\,\theta(\partial\beta)}$, which depends only on $\partial\beta$ and is multiplicative in it. 
Its effect is to replace the local system $y$ by $y\,e^{2\pi\sqrt{-1}c\theta}$. Since the $A_{\infty}$ relations are homogeneous of degree two in $\frak m$, the constant $\kappa_c$ does not matter:
$\Phi_c(b_+)$ is a weak bounding cochain of $\kappa_c\frak m^{y e^{2\pi\sqrt{-1}c\theta}}$ if and only if it is one of $\frak m^{y e^{2\pi\sqrt{-1}c\theta}}$, 
and the Floer cohomologies of the two are the same. We have $\deg'{\bf e} = -1$ and ${\rm PO}(L,y,b_+) = (n+1)\zeta^kT^{1/(n+1)}$, hence
$$
\Phi_c({\rm PO}\cdot{\bf e}) = e^{2\pi\sqrt{-1}c(1/(n+1) - 1/2(n+1))}\,{\rm PO}\cdot{\bf e} = \kappa_c\,{\rm PO}\cdot{\bf e}.
$$
Applying $\Phi_c$ to $\frak m^y(e^{b_+}) = {\rm PO}\cdot{\bf e}$ and using (\ref{form5Phic}), we find that $(L,y\,e^{2\pi\sqrt{-1}c\theta},\Phi_c(b_+))$ is an object with
${\rm PO} = (n+1)\zeta^kT^{1/(n+1)}$ and nontrivial Floer cohomology, that is, an object of ${\rm Fuk}_k(\C\P^n)$, for every $c \in \R$.
By (\ref{form5nonorth}), (\ref{form5jump}) with $\xi = e^{2\pi\sqrt{-1}c\theta}$ and Condition \ref{cond5jumptriv}, we obtain $e^{2\pi\sqrt{-1}c\theta} = 1$ for all $c \in \R$. Hence $\theta = 0$.
\par
(1) By (0), $(n+1)\omega(\beta) = \mu(\beta)/2 \in \Z$ for all $\beta \in H_2(\C\P^n,L;\Z)$. By (\ref{form5chiL}), $\chi_L^{\,n+1}(\partial\beta) = 1$, and since $\partial$ is surjective,
$\chi_L^{\,n+1} = 1$. (Alternatively, one can apply the argument of (0) to $\rho^{n+1}$ in place of $\Phi_c$.)
\par
(2) Let $\tau$ be an automorphism of the field $\C$ fixing $\Q(\zeta)$, and let it act on $\Lambda^{\C}$ through the coefficients. 
Since the operations $\frak m_{k,\beta}$ are defined over $\Q$ (Theorem \ref{thm11}), $\tau$ maps $\frak m^{y,b_+}_k$ to $\frak m^{\tau(y),\tau(b_+)}_k$. Hence
$(L,\tau(y),\tau(b_+))$ is an object with nontrivial Floer cohomology and ${\rm PO} = \tau((n+1)\zeta^kT^{1/(n+1)}) = (n+1)\zeta^kT^{1/(n+1)}$.
By (\ref{form5nonorth}), (\ref{form5jump}) with $\xi = \tau(y)y^{-1}$ and Condition \ref{cond5jumptriv}, we obtain $\tau(y) = y$. Since this holds for all automorphisms $\tau$ of $\C$ over $\Q(\zeta)$ and the fixed field of 
these automorphisms is $\Q(\zeta)$, the values of $y$ lie in $\Q(\zeta)$.
\par
(3) Let $b'_+ \in H^1(L;\Lambda^{\C}_+)$ be such that $(L,y,b'_+)$ is an object of ${\rm Fuk}_k(\C\P^n)$ with nontrivial Floer cohomology. We claim $b'_+ = b_+$.
Suppose not, and write $b'_+ - b_+ = cT^{\lambda} + (\text{terms of energy} > \lambda)$ with $\lambda > 0$ and $0 \ne c \in H^1(L;\C)$. The Floer complex
$CF((L,y,b_+),(L,y,b'_+))$ is $H(L;\Lambda^{\C}_0)$ with the differential 
$$
\frak m^{b,b'}_1(x) = \sum_{\beta}\sum_{k,l}T^{\omega(\beta)}y^{\partial\beta}\frak m_{k+l+1,\beta}(b_+^{k},x,b_+^{\prime l}).
$$
We expand it in $\delta = b'_+ - b_+$. The terms of order zero give $\frak m^{y,b_+}_1(x) = 0$. Among the terms containing $\delta$, the term of the lowest energy is 
$T^{\lambda}\frak m_{2,0}(x,c) = \pm T^{\lambda}\,x\cup c$, since every other term contains, in addition, $b_+$ (of positive energy), a second $\delta$, or a class $\beta$ with $\omega(\beta) > 0$.
Hence 
$$
\frak m^{b,b'}_1 = \pm T^{\lambda}(\,\cdot\cup c\,) + (\text{terms of energy} > \lambda).
$$
Since $H^*(L;\C) = \Lambda^*H^1(L;\C)$ and $c \ne 0$ is of degree one, the multiplication by $c$ is exact (the Koszul complex). Therefore the spectral sequence associated to the 
energy filtration vanishes from the next page on, and, since the structure is $\mathcal G$-gapped, $HF((L,y,b_+),(L,y,b'_+);\Lambda^{\C}) = 0$. This contradicts (\ref{form5nonorth}).
\par
We apply the claim to $b'_+ = \rho^{n+1}(b_+)$. By (1) we have $\chi_L^{\,n+1}y = y$. Hence, by Lemma \ref{lem5rhoext}, 
$(L,y,\rho^{n+1}(b_+))$ is an object of ${\rm Fuk}_k(\C\P^n)$ with nontrivial Floer cohomology, as in the proof of (1). Hence $\rho^{n+1}(b_+) = b_+$. An element $\sum_i a_iT^{\lambda_i}$ of $\Lambda^{\C}$ is fixed by 
$\rho^{n+1}$ if and only if $\lambda_i \in \frac{1}{n+1}\Z$ for all $i$ with $a_i \ne 0$. Thus $b_+ \in H^1(L;\C[[T^{1/(n+1)}]])$.
We next apply the claim to $b'_+ = \tau(b_+)$ for automorphisms $\tau$ of $\C$ over $\Q(\zeta)$: by (2), $(L,\tau(y),\tau(b_+)) = (L,y,\tau(b_+))$, and as in the proof of (2) it is
an object of ${\rm Fuk}_k(\C\P^n)$ with nontrivial Floer cohomology. Hence $\tau(b_+) = b_+$ for all such $\tau$, and the coefficients of $b_+$ lie in $\Q(\zeta)$.
\end{proof}

\begin{rem}\label{rem5torus}
(0) Condition \ref{cond5jumptriv} depends only on the homotopy type of $L$. It holds if $L$ is homotopy equivalent to $T^n$; in this case $L$ is automatically spin,
since the Stiefel-Whitney classes of a closed manifold are homotopy invariants (Wu's formula), so the assumption \lq relatively spin' can be dropped.
More generally, Condition \ref{cond5jumptriv} holds if $L$ is homotopy equivalent to $T^k\times M$ with $k \ge 1$ and $M$ simply connected, since then 
$H_1(L;\Z) \cong \Z^k$ and $H^*(T^k\times M;\xi) \cong H^*(T^k;\xi)\otimes H^*(M;\C) = 0$ by the K\"unneth formula.
In terms of (2) below, Condition \ref{cond5jumptriv} says $V(L) = \{1\}$.
\par
(1) Proposition \ref{prop5torus} (2) does not say that the values of $y$ are roots of unity, or even of absolute value one. For example, for the monotone Chekanov torus in $\C\P^2$,
the potential function is $W = u + e^{-\Lambda}(1+w)^2u^{-2}w^{-1}$ (\cite[Proposition 5.8]{Auroux07}, numbering of arXiv:0706.3207), where $\Lambda$ is the area of a line; 
in the monotone case, after normalizing $\Lambda = 1$ and rescaling $u$, this is $T^{1/3}(u + (1+w)^2u^{-2}w^{-1})$, and its critical points are $w = 1$, $u = 2\zeta^k$ ($\zeta = e^{2\pi\sqrt{-1}/3}$),
which lie in $\Q(\zeta)$ but are not of absolute value one.
\par
(2) For a general compact Lagrangian submanifold $L$, let 
$$
V(L) = \{\xi \in {\rm Hom}(H_1(L;\Z),\C^*) \mid H^*(L;\xi) \ne 0\}
$$
be the jump locus, which is an algebraic subset defined over $\Q$ and contains the trivial local system. Suppose that $HF((L,y,b_+),(L,y,b_+);\Lambda^{\C}) \ne 0$. Then the proof of Proposition \ref{prop5torus} shows that $e^{2\pi\sqrt{-1}c\theta} \in V(L)$ for all $c \in \R$, so that $L$ is monotone 
unless $V(L)$ contains the one parameter subgroup $\{e^{2\pi\sqrt{-1}c\theta}\}_{c\in\R}$, and that $\chi_L^{\,(n+1)m} \in V(L)$ for all $m \in \Z$ (apply $\rho^{(n+1)m}$), and $\tau(y)y^{-1} \in V(L)$ for all automorphisms 
$\tau$ of $\C$ over $\Q(\zeta)$. In particular, if $V(L)$ is finite, then $\chi_L$ has finite order, so that $L$ is rational, and the values of $y$ are algebraic over $\Q(\zeta)$.
If the Euler characteristic of $L$ is nonzero, then $V(L)$ is the whole ${\rm Hom}(H_1(L;\Z),\C^*)$ and we obtain no information in this way.
(The restriction of $\chi_L$ to the torsion part of $H_1(L;\Z)$ always has finite order.)
\par
(3) In Proposition \ref{prop5torus} (3), the assumption $b_+ \in H^1(L;\Lambda^{\C}_+)$ can be weakened: the argument shows that the degree one part of the lowest order term 
of $b'_+ - b_+$ vanishes, since the multiplication by an odd element $c$ of $\Lambda^*H^1(L;\C)$ with nonzero degree one part is still exact (filter by the degree).
The essential assumption is $\frak m^{y,b_+}_1 = 0$. Without it, the differentials of $\frak m^{y,b_+}_1$ of energy smaller than $\lambda$ interfere, and one has to compare the two 
spectral sequences. It holds for the toric fibers at the critical points of the potential function. 
\par
If $L$ is homotopy equivalent to $T^n$, this assumption is equivalent to
\begin{equation}\label{form5isoCl}
(L,y,b_+) \cong (T^n(0),b(k)) \quad \text{in ${\rm Fuk}_k(\C\P^n)$, up to shift}.
\end{equation}
Indeed, put $S = (T^n(0),b(k))$. Its endomorphism algebra is the Clifford algebra $Cl_n$ of a nondegenerate quadratic form over the algebraically closed field 
$\Lambda^{\C}$. It is semisimple as a $\Z_2$-graded algebra: it is a (graded) matrix algebra over $\Lambda^{\C}$ if $n$ is even, and over the graded division algebra $Cl_1$ if $n$ is odd. 
Hence its Hochschild cohomology vanishes in positive degrees, so that the $A_{\infty}$ structure on it is formal, and the category of perfect ($\Z_2$-graded) $Cl_n$ modules is a direct sum of copies of the category of 
graded vector spaces over $\Lambda^{\C}$, resp. of graded modules over $Cl_1$. Since the summand of $QH(\C\P^n)$ corresponding to $k$ is one dimensional, $S$ split generates ${\rm Fuk}_k(\C\P^n)$ (Theorem \ref{thm15}, \cite{AFOOO}), 
so the split closure of ${\rm Fuk}_k(\C\P^n)$ is equivalent to the category of perfect $Cl_n$ modules. 
If $n$ is even, $Cl_n$ is a matrix algebra and every object is $U^{p}\oplus\Pi U^{q}$, where $U$ is the indecomposable object with ${\rm End}(U) = \Lambda^{\C}$ and $\Pi$ is the parity shift;
its endomorphism algebra has rank $(p+q)^2$ and Euler characteristic $(p-q)^2$. On the other hand, the spectral sequence of the energy filtration starts from $H(L;\C)$, so 
the Euler characteristic of $HF((L,y,b_+),(L,y,b_+))$ is $\chi(L) = 0$ and its rank is at most $2^n$. Hence $(L,y,b_+) \cong U^{p}\oplus\Pi U^{p}$ with $1 \le p \le 2^{(n-2)/2}$, 
and $S$ corresponds to $p = 2^{(n-2)/2}$. Therefore the rank is $2^n$ if and only if (\ref{form5isoCl}) holds.
If $n$ is odd, every object is $U^{\prime p}$, where $U' \cong \Pi U'$ is the indecomposable object with ${\rm End}(U') = Cl_1$ of rank $2$; the rank of the endomorphism algebra is $2p^2$, 
$S$ corresponds to $p = 2^{(n-1)/2}$, and the same conclusion holds.
\par
We do not know whether an object with a smaller $p$ (for example $p = 1$ for $n \ge 4$ even) can be realized by a Lagrangian submanifold homotopy equivalent to $T^n$ 
with a bounding cochain. If not, the assumption $\frak m^{y,b_+}_1 = 0$ in Proposition \ref{prop5torus} (3) is automatically satisfied.
\end{rem}

\begin{rem}\label{rem5S1S2}
Combined with the twisting argument of Proposition \ref{prop5torus} (0), which does not use the rational structure, the structure of ${\rm Fuk}_k(\C\P^n)$ restricts the topology of Lagrangian submanifolds with nontrivial Floer cohomology. As an example we show the following; its proof does not use the rational structure (the Galois symmetry) either.
{\it Let $L \subset \C\P^3$ be a compact Lagrangian submanifold diffeomorphic to $S^1\times S^2$. Then $HF((L,b),(L,b);\Lambda^{\C}) = 0$ for every $b \in H^1(L;\Lambda^{\C}_0)$, that is, for every flat $\C^*$ local system on $L$ (together with a degree one deformation of positive energy).}
\par
Indeed, suppose $HF \ne 0$. Since $L$ satisfies Condition \ref{cond5jumptriv}, $L$ is monotone by Proposition \ref{prop5torus} (0), and since ${\rm PO}(b) \ne 0$ the minimal Maslov number is $2$. Let $\gamma$ be a generator of $H_1(L;\Z) = \Z$, and write $H(L) = \langle{\bf e},x,s,xs\rangle$ ($\deg = 0,1,2,3$), with $\langle x,\gamma\rangle = 1$ and $s$ the Poincar\'e dual of $\gamma$. 
Since the rank of $HF$ is invariant under the comparison isomorphisms of Section \ref{sec;comparison}, we may compute in the de Rham model over $\C$ (\cite{AFOOO}). There the divisor axiom for the classes of $H^1(L)$ holds (\cite{fooo:toric1}, \cite{fukaya:cyc}), so that the degree one part of $b$ of positive energy is absorbed into the local system, and, since the Maslov index two disks are regular (monotone case), $\frak m_{1,\beta}$ for these classes is given by the integration along the fibers (\cite{fooo:toric1}). 
The potential function is ${\rm PO} = T^{1/4}P(y)$ with $P(y) = \sum_kn_ky^k$, where $n_k \in \Z$ is the number of Maslov index two disks of boundary class $k\gamma$ through a generic point. For such a class $\beta$, the moduli space $\mathcal M_0(\beta)$ of disks without marked points is a closed oriented surface, $\pi : \mathcal M_1(\beta) \to \mathcal M_0(\beta)$ is a circle bundle, and $\mathcal M_2(\beta) = \mathcal M_1(\beta)\times_{\mathcal M_0(\beta)}\mathcal M_1(\beta)$. By the integration along the fibers, the differential $d_1$ of energy $1/4$ (of degree $-1$) in the spectral sequence of the energy filtration is
$$
d_1x = \pm(y\partial_yP)\,{\bf e}, \qquad d_1(xs) = \pm(y\partial_yP)\,s, \qquad d_1s = 0.
$$
For the last one, the coefficient of $x$ in $d_1s$ is, with $a = {\rm ev}^*s \in H^2(\mathcal M_1(\beta))$,
$$
\int_{\mathcal M_2(\beta)}p_1^*a\cup p_0^*a = \int_{\mathcal M_0(\beta)}\pi_!a\cup\pi_!a = 0,
$$
since $\pi_!a$ has degree one. Since $HF \ne 0$, ${\bf e}$ is not exact, so that $y\partial_yP = 0$, and $d_1 = 0$. The next differential $d_2$ (of energy $1/2$ and degree $-3$) can only map $xs$ to a multiple of ${\bf e}$, which must vanish for the same reason, and there are no further differentials for degree reasons. Hence ${\rm rank}\,HF((L,b),(L,b)) = 4$.
On the other hand, by Theorem \ref{thm5superheavy} (1), $(L,b)$ is a nonzero object of ${\rm Fuk}_k(\C\P^3)$, which is equivalent to the category of perfect modules over the Clifford algebra $Cl_3$ (Remark \ref{rem5torus} (3)). Its simple object $U'$ has ${\rm End}(U') = Cl_1$, every object is $U'^p$, and its endomorphism algebra has rank $2p^2 \ne 4$. This is a contradiction.
\par
The known example of a monotone Lagrangian $S^1\times S^2$ in $\C\P^3$, obtained by the circle bundle construction of Biran from the antidiagonal sphere in the quadric, has the potential function $\pm T^{1/4}y$ and vanishing Floer cohomology for all local systems (\cite[Corollary 8.3]{OakleyUsher}), in accordance with the above.
\par
If $b$ is allowed to have a component of degree $3$, the argument does not apply. For $b = y_0 + T^{\lambda}[{\rm pt}]$, the same computation gives $\frak m_{2,\beta}([{\rm pt}],x) = \pm k^2n_k y_0^k\,s$, so that at a nondegenerate critical point $y_0$ of $P$ the classes $x$ and $s$ cancel, and $HF$ has rank $2$, which is compatible with $Cl_1$. Then the remaining condition is that the square of the odd generator, which is $T^{3/4}K(y_0)$ with $K$ given by the numbers of Maslov index six disks through two boundary points, is nonzero; this is not determined by the Maslov index two disks. We do not know whether a Lagrangian $S^1\times S^2$ in $\C\P^3$ with nontrivial Floer cohomology (with such $b$) exists.
\end{rem}

\subsection{Superheaviness in the monotone one point blow up of $\mathbb C\mathbb P^2$}
\label{subsec;6F1}
In Theorem \ref{thm5superheavy} the transitivity on the idempotents is given by the monodromy symmetry $\rho$ alone. In the following example it is given by the Galois symmetry alone.
\par
Let $X = X_{2/3}$ be the monotone one point blow up of $\C\P^2$ (Section \ref{subsec;blowup}, Case 1), and let $e_1,\dots,e_4$ be the idempotents of $QH(X;\Lambda^{\C})$, corresponding to the four bounding cochains $b(i)$ of the monotone fiber $L_0$.

\begin{prop}\label{prop6F1}
\begin{enumerate}
\item The quasi-states $\zeta_{e_1},\dots,\zeta_{e_4}$ coincide.
\item Let $L \subset X$ be a compact relatively spin Lagrangian submanifold (not necessarily monotone) and $b$ a weak bounding cochain of $L$, possibly with a flat $\C^*$ local system, such that $HF((L,b),(L,b);\Lambda^{\C}) \ne 0$. Then $L$ is superheavy with respect to all the $\zeta_{e_i}$.
\item If, in addition, $L$ satisfies Condition \ref{cond5jumptriv} (for example, $L$ is homotopy equivalent to $T^2$), then $L$ is monotone. Moreover $L$ is Bohr-Sommerfeld with respect to a prequantum bundle of $3\omega$ (whose cohomology class $c_1(X)$ is integral); in particular $L$ is rational in the sense of Definition \ref{defn5rational} for the symplectic form $3\omega$.
\end{enumerate}
\end{prop}
\begin{proof}
By Section \ref{subsec;blowup}, Case 1, the eigenvalues ${\rm PO}(b(i))$ of $c_1\star$ are mutually distinct, so that each $e_iQH(X;\Lambda^{\C}) = \Lambda^{\C}e_i$ is a field, and the Galois group $Gal(\F/\Q) \cong S_4$ permutes the four critical points, hence the four idempotents (since $QH(X;\Lambda^{\Q}) \cong \Q(\alpha)\otimes\Lambda^{\Q}$ is defined over $\Lambda^{\Q}$ and $c_1$ is a rational class), transitively.
\par
(1) Since $X$ is monotone, the Hamiltonian Floer complexes, their differentials, the Piunikhin homomorphisms and the quantum product are defined over $\Lambda^{\Q}$ (see \cite{McDuffSalamon}), with the capped periodic orbits as a basis. Hence any $\sigma \in {\rm Aut}(\C/\Q)$, acting on the coefficients, preserves the action filtrations and acts semi-linearly, so that $c(\sigma(a),H) = c(a,H)$ for the spectral invariants. Since $\sigma$ permutes the $e_i$ transitively, the $\zeta_{e_i}$ coincide.
\par
(2) is proved in the same way as Theorem \ref{thm5superheavy} (2): ${\rm PO}(b)$ is one of the eigenvalues ${\rm PO}(b(i))$, $\frak q_{(L,b)}(e_i) = 1$ for this $i$, $L$ is $\zeta_{e_i}$-heavy by \cite[Theorem 1.6]{FOOOspec}, hence $\zeta_{e_i}$-superheavy by \cite[Remark 1.21]{EntovPolterovich}, and the $\zeta_{e_j}$ are all equal by (1).
\par
(3) The proof of Proposition \ref{prop5torus} (0) applies, with $n+1$ replaced by $3$: $X$ is simply connected, $\mu(\beta) = 2c_1(\beta) = 6\,\omega(\beta)$ for the sphere classes (since $[\omega] = c_1/3$ in the normalization of Section \ref{subsec;blowup}), ${\rm PO}(b)$ has valuation $1/3$, and $(L,b)$ split-generates the summand of the Fukaya category corresponding to the simple eigenvalue ${\rm PO}(b)$. Finally, $3\,\omega(\beta) = \mu(\beta)/2 \in \Z$ for all $\beta \in H_2(X,L;\Z)$, since $L$ is monotone and orientable. Applying (\ref{form5chiL}) to $3\omega$ and its prequantum bundle, the holonomy along $\partial\beta$ is $e^{2\pi\sqrt{-1}\cdot 3\omega(\beta)} = 1$, and since $\partial : H_2(X,L;\Z) \to H_1(L;\Z)$ is surjective, the holonomy is trivial.
\end{proof}

The same argument does not apply to the monotone two point blow up $X'$ of $\C\P^2$. Its potential function (with the rays $(1,0)$, $(1,1)$, $(0,1)$, $(-1,0)$, $(-1,-1)$) is proportional to ${\rm PO}_0 = y_1 + y_1y_2 + y_2 + y_1^{-1} + (y_1y_2)^{-1}$, whose five critical points are
$$
(y_1,y_2) = (\theta,\theta^{-2}) \ \ (\theta^3 = \theta + 1), \qquad (y_1,y_2) = (\eta,-1) \ \ (\eta^2 + \eta - 1 = 0).
$$
Hence
$$
QH(X';\Lambda^{\Q}) \cong \big(K_{-23}\oplus\Q(\sqrt5)\big)\otimes_{\Q}\Lambda^{\Q},
$$
where $K_{-23}$ is the cubic field of discriminant $-23$ (as in Section \ref{sec;toric3}, Example (d)). The critical values are the roots of $x^3 + x^2 - 18x - 43$ on the first orbit and $-1$ (twice) on the second. Since the Fano index of $X'$ is $1$, $\rho$ is trivial, and the combined symmetry has two orbits. Therefore the argument above shows only that the three quasi-states of the first orbit coincide, and that the two of the second orbit coincide (they are Galois conjugate). Whether the quasi-states of the two orbits coincide is not known. Moreover the eigenvalue $-1$ of $c_1\star$ is not simple, so that the argument of (3) does not apply to the objects in the second orbit.

\mychapter{2}{$A_{\infty}$ category over $\protect\Q$}

\section{The difficulty and an idea to resolve it}
\label{sec;idea}

In this section we explain the main technical difficulty of working over $\Q$ while keeping cyclic symmetry, and the idea to resolve it.
\par
All the constructions of the structures in Lagrangian Floer theory in \cite{fooo09}, \cite{fooo092}, \cite{fukaya:cyc}, \cite{AFOOO} 
are first carried out at the chain level, and then the structures are reduced to (co)homology by homological algebra 
(the canonical model, or homological perturbation).\index{canonical model} 
For the chain level construction, the main difficulty is the choice of a chain model of the (co)homology of the Lagrangian submanifolds.
\begin{enumerate}
\item 
In \cite{fooo09}, \cite{fooo092} we used the singular chain complex (with $\Q$ coefficients). 
Singular chains behave well under push-forward, but not under pull-back: the fiber products needed to define the operations are 
defined only for chains in general position, and one cannot take fiber products with all chains at once.
This was handled by a countably generated subcomplex, or input dependent multisections, and an inductive construction, which is possible over $\Q$. 
However cyclic symmetry requires that push-forward and pull-back are dual to each other, which is not the case in this model. 
So we can work over $\Q$ only if we give up cyclic symmetry.
\item 
In \cite{fukaya:cyc}, \cite{AFOOO} we used the de Rham complex. In the de Rham model pull-back and push-forward (integration along the fiber) 
are dual to each other, except that the push-forward of a smooth form along a map which is not a submersion is a distribution 
(current). Using continuous families of multisections (CF-perturbations)\index{CF-perturbation} we can make the evaluation maps submersions, and 
cyclic symmetry can be realized (\cite{AFOOO}). However integration along the fiber produces real numbers, and in this model 
we cannot work over $\Q$.
\end{enumerate}
In other chain models, such as the Morse model, it is even more difficult to keep the symmetry between the inputs and the output. 
For example, in the Morse model the Morse homology of $f$ and that of $-f$ are isomorphic, but the isomorphism is not canonical.
\par
The solution in this paper is to combine the geometric part and the homological algebra part into one geometric step, and to construct the 
structure directly on the (co)homology. 
Recall that the canonical model is obtained by summing over trees\index{canonical model}, where the interior edges are decorated by a homotopy 
$G$ between the identity and the harmonic projection $\Pi$, and the vertices by the chain level operations.
We realize this formula geometrically: we fix rational cycles $P_i$ representing a basis of the cohomology, and a rational 
simplicial chain $G$ on $\tilde L \times \tilde L$ with $\partial G = \Delta - \Pi$ and $\tau(G) = G$ (Section \ref{sec;moduli}). Here $\Delta$ is the diagonal. 
Then we consider the moduli spaces associated to decorated ribbon trees, which are fiber products of the moduli spaces 
$\mathcal M_{k+1}(\beta)$ of holomorphic disks with the chain $G$ along the interior (d-type) edges and with the cycles $P_i$ at the exterior vertices.
The structure operations on the cohomology are then obtained directly as the virtual counts (with rational coefficients, using multisections) 
of the zero dimensional moduli spaces of this kind. 
Cyclic symmetry follows from the symmetry $\tau(G) = G$ and the symmetry of $\Pi$, since we never need to dualize a push-forward.
\par
Since $G$ is a simplicial chain and not a manifold with corners, the moduli spaces above do not carry Kuranishi structures with corners in the usual sense. 
This is why we introduce Kuranishi structures parametrized by simplicial complexes in Section \ref{sec;multipara}. 
There are many technical points to be worked out, such as the compatibility of the perturbations at the boundaries and corners 
(Section \ref{sec;Ank}) and the Galois equivariance of the choices. We explain two of them here, which require new ideas.
\par
{\it The unit.} In the de Rham model the constant function $1$ is a strict unit at the chain level, and the canonical model 
taken with respect to the Green operator is strictly unital, since the Green operator satisfies the side conditions of the homological perturbation 
($G\circ i = 0$, $\pi\circ G = 0$, $G\circ G = 0$). 
For our chain $G$ these conditions hold only up to homology, and the structure obtained by the counts above is not strictly unital: the failure comes from 
the trees in which the unit is attached to a constant disk with three boundary marked points. 
Without cyclic symmetry, a strict unit can always be obtained by an algebraic argument (the canonical model version of the replacement of a homotopy unit by a 
strict unit, \cite{fooo09}; see also \cite{Has03} and \cite{Seidel} for the statement that an $A_{\infty}$ algebra with a unit 
on the cohomology level is homotopy equivalent to a strictly unital one). 
With cyclic symmetry there is an obstruction, which lies in the cyclic cohomology of the ground field. 
We show that it vanishes, by a parity argument and by showing that it is independent of the choices, so that it can be computed by the comparison 
with the strictly unital structure of \cite{AFOOO} over $\R$ (Sections \ref{sec;unit} and \ref{sec;comparison}). 
\par
The problem of constructing a cyclic structure at the chain level (or on the minimal model) from one at the homology level 
is also discussed by Kontsevich and Soibelman \cite{KoSo}, for $A_{\infty}$ algebras over a field. 
In our situation, when quantum corrections are included, the structure is a filtered $A_{\infty}$ structure over $\Lambda_0$, which is only $\Z/2$-graded. 
(If we use the Novikov ring $\Lambda_{0,{\rm nov}}$\glsadd{syL8lambda0nov} with the grading variable $e$ of degree $2$, the structure becomes $\Z$-graded, 
but the coefficient ring is not concentrated in degree $0$.) 
We use the argument of Sections \ref{sec;unit} and \ref{sec;comparison}.
\par
{\it Self gluing.} To show that the structure is independent of the choices up to pseudo-isotopy, we use the moduli spaces of time-ordered products 
(\cite[Section 4.6]{fooo09}), in which a one parameter family of perturbations is used at several vertices of a tree, ordered by the time parameters 
(Section \ref{sec;Ainfty}). The compatibility at the boundaries forces us to use the same perturbation at all the vertices with the same moduli space. 
Then the fiber product of a zero set with itself over the time parameter is not transversal, and this cannot be removed by changing the perturbation 
(Section \ref{subsec;16problem}; the same problem appears in \cite[Section 15.2.4]{springer}). 
In the de Rham model this problem does not occur, since the CF-perturbations make the fiber products transversal. 
We resolve it by using, at each vertex, an independent random perturbation, and by counting in the sense of CF-perturbations. 
The resulting counts are real numbers in general, but in our situation they are rational: the only contribution which is not locally constant comes from 
the coincidences of the times of the same zero at several vertices, and the probability of a given order of $m$ independent identically distributed times is 
the number of the linear extensions divided by $m!$ (Section \ref{sec;selfglue}).

\section{The moduli spaces}
\label{sec;moduli}

Let $\mathscr L$ be the finite set of immersed Lagrangian submanifolds appearing in ${\bf L}$, which satisfies the transversality assumption in Section \ref{sec;intro}.
We use the trick of \cite{fukaya:cyc} and consider a single immersed Lagrangian submanifold $L$ 
that is a disjoint union of elements of $\mathscr L$.
We put $L = (\tilde L,i_L)$ and 
$R = \tilde L \times_X \tilde L$.
We consider the cohomology 
$H(\tilde L) = H(\tilde L;\Z)/{\rm Torsion}$ and take a $\Z$ basis $P_i$\glsadd{syP1pi} 
($i=1,\dots,N$, $N = {\rm rank}\, H(\tilde L)$)
of pure degree.  We take a pair of simplicial complex and a piecewise smooth map to $\tilde L$, representing $P_i$ which we denote 
by the same symbol. 
(We call such a pair {\it smooth simplicial chain} hereafter.)\index{smooth simplicial chain}
We choose the representatives $P_i$ other than the fundamental classes $[\tilde L_{\kappa}]$ of the connected components of $\tilde L$ so that they do not contain 
the preimages $i_L^{-1}(x)$ of the self-intersection points $x$ of $L$ (see the proof of Lemma \ref{lem;unitclassical}).
Let $g_{ij} = \langle P_i,P_j\rangle\glsadd{syG1gij} = (-1)^{\deg P_i}P_i\cdot P_j \in \Z$, where $P_i\cdot P_j$ is the intersection number 
(a transversal intersection point $p$ is counted with $+1$ if $T_pP_i\oplus T_pP_j = T_p\tilde L$ as oriented vector spaces). We denote by $(g^{ij})$ the inverse matrix of $(g_{ij})$.
This sign agrees with the convention of \cite[Convention 8.6.1]{fooo092}, where $p$ is counted with $+1$ if $N_pP_i\oplus N_pP_j = T_p\tilde L$, the normal spaces being oriented by $T_p\tilde L = N_pP_i\oplus T_pP_i$.
(Indeed, let $T_pP_i\oplus T_pP_j = \epsilon\,T_p\tilde L$. Identifying $N_pP_i = T_pP_j$ and $N_pP_j = T_pP_i$ as vector spaces, the orientations differ by $\epsilon(-1)^{\dim P_i\dim P_j}$ and $\epsilon$ respectively, and hence
$N_pP_i\oplus N_pP_j = \epsilon\cdot\epsilon(-1)^{\dim P_i\dim P_j}\,T_pP_j\oplus T_pP_i = \epsilon\,T_p\tilde L$.)
Therefore $P_i\cdot P_j = \int_{\tilde L}T(P_i)\wedge T(P_j)$ for the currents of integration (\cite[Remark 8.4.7]{fooo092}), and $g_{ij}$ is the pairing $\langle T(P_i),T(P_j)\rangle_{\rm cyc}$ of \cite[(7.7)]{AFOOO}.
(The pairing of \cite[Definition 8.4.6]{fooo092} is $(-1)^{\deg P_i\deg P_j}P_i\cdot P_j$, which differs from $g_{ij}$ when $n$ is odd and $\deg P_i$ is odd; we follow \cite{AFOOO}.)
Since the intersection pairing on $H(\tilde L;\Z)/{\rm Torsion}$ is unimodular, $g^{ij} \in \Z$.
We remark
$$
g^{ij} = (-1)^{\deg' P_i \deg' P_j + 1} g^{ji},
$$
which follows from $\langle x,y\rangle = (-1)^{\deg'x\deg'y+1}\langle y,x\rangle$, since $g_{ij} \ne 0$ (and $g^{ij} \ne 0$) only if $\deg P_i + \deg P_j = n$.
We put $\gamma^{ij} = (-1)^{\deg P_j}g^{ij}$.\glsadd{syG8gamma2} This is the inverse matrix of the intersection matrix $(P_i\cdot P_j)$, and it satisfies
$\gamma^{ij} = (-1)^{\deg P_i\deg P_j}\gamma^{ji}$.
We put
$$
\Pi: = \sum_{i,j} \gamma^{ji} P_i \times P_j,
$$
where $\tilde L\times\tilde L$ and the products of chains are oriented by the product orientation, and the diagonal $\Delta$\glsadd{syD8Delta} is oriented by $\tilde L$.
Note the order of the indices: $P^j := \sum_i\gamma^{ji}P_i$\glsadd{syP1pj}\glsadd{syP8pi} is the {\it left} dual basis, $P^j\cdot P_k = \delta_{jk}$, and $\Pi = \sum_j P^j\times P_j$.
\begin{lem}\label{lem;PiDelta}
$\Pi$ is homologous to the diagonal $\Delta$ over $\Q$, and $\tau_*\Pi = \Pi$ as chains, where $\tau(x,y) = (y,x)$.
\end{lem}
\begin{proof}
For cycles $A,B,C,D$ of $\tilde L$ in general position with $\dim A + \dim B = \dim C + \dim D = n$, the intersection numbers in $\tilde L\times\tilde L$ are
\begin{equation}\label{form9prodint}
(A\times B)\cdot(C\times D) = (-1)^{\dim B\dim C}(A\cdot C)(B\cdot D), \qquad \Delta\cdot(C\times D) = (-1)^{\dim C}\,C\cdot D.
\end{equation}
The first formula follows by moving $TC$ across $TB$ in $TA\oplus TB\oplus TC\oplus TD$. For the second, at $(p,p)$ with $p \in C\cap D$, the sign is that of the map 
$T_p\tilde L\oplus T_pC\oplus T_pD \to T_p\tilde L\oplus T_p\tilde L$, $(v,c,d) \mapsto (v+c,v+d)$. Composing with $(x,y)\mapsto(x,y-x)$ and changing $v$ to $v - c$ 
(both of determinant $1$) we obtain $(v,c,d)\mapsto(v,d-c)$, whose sign is that of $(c,d)\mapsto -c+d$, that is, $(-1)^{\dim C}C\cdot D$.
\par
Put $I_{ij} = P_i\cdot P_j$, so that $(\gamma^{ij}) = (I_{ij})^{-1}$. By (\ref{form9prodint}),
$$
\Pi\cdot(P_k\times P_l) = \sum_{i,j}\gamma^{ji}(-1)^{\dim P_j\dim P_k}I_{ik}I_{jl}.
$$
A nonzero term has $\dim P_i + \dim P_k = n$ and $\dim P_i + \dim P_j = n$, hence $\dim P_j = \dim P_k$ and the sign is $(-1)^{\dim P_k}$. 
Since $\sum_i\gamma^{ji}I_{ik} = \delta_{jk}$, we obtain $\Pi\cdot(P_k\times P_l) = (-1)^{\dim P_k}I_{kl} = \Delta\cdot(P_k\times P_l)$.
By the K\"unneth formula, $\{P_k\times P_l\}$ is a basis of $H_n(\tilde L\times\tilde L;\Q)$, and the intersection pairing is nondegenerate. Hence $[\Pi] = [\Delta]$ in 
$H_n(\tilde L\times\tilde L;\Q)$.
\par
Since $\tau_*(A\times B) = (-1)^{\dim A\dim B}B\times A$ as chains, the coefficient of $P_i\times P_j$ in $\tau_*\Pi$ is $(-1)^{\dim P_i\dim P_j}\gamma^{ij} = \gamma^{ji}$.
Hence $\tau_*\Pi = \Pi$.
\end{proof}
\begin{rem}
If we used $\sum_{i,j}\gamma^{ij}P_i\times P_j = \sum_j P_j\times P^j$ instead, it would differ from $\Pi$ by the sign $(-1)^{\dim P_i\dim P_j} = (-1)^{(n-1)\dim P_i}$ 
on the $(i,j)$ term. Therefore the two coincide if $n$ is odd, but for $n$ even and $H_{\rm odd}(\tilde L;\Q) \ne 0$ the latter is not homologous to $\Delta$.
For example, for $\tilde L = T^2 = S^1\times S^1$ with $a = S^1\times{\rm pt}$, $b = {\rm pt}\times S^1$, we have $a\cdot b = 1$ and
$[\Delta] = [T^2\times{\rm pt}] + [{\rm pt}\times T^2] + [a\times b] - [b\times a]$, in accordance with $\Pi$.
\end{rem}

(Integrally $\Delta - \Pi$ may be a nonzero torsion class, because of the ${\rm Tor}$ terms in the K\"unneth formula.)
Let $\tau : \tilde L \times \tilde L \to \tilde L \times \tilde L$ be $\tau(x,y) = (y,x)$. 
We have $\tau_*\Delta = \Delta$ and, by Lemma \ref{lem;PiDelta}, $\tau_*\Pi = \Pi$ as chains.
We take a positive integer $N_0$ such that $N_0(\Delta - \Pi) = 0$ in $H(\tilde L \times \tilde L;\Z)$, and 
a smooth simplicial chain $G''$ of $\tilde L \times \tilde L$ with $\Z$ coefficient such that
$
\partial G'' = N_0(\Delta - \Pi).
$
We put $G' = G'' + \tau_*G''$. Then
$$
\partial G' = 2N_0(\Delta - \Pi),
$$
and for a simplex $\sigma_a$ of $G'$ which is not a simplex of $\Pi$, 
the subset $\tau(\sigma_a)$ 
is a simplex of $G'$ also. 
We write $G = \frac{1}{2N_0} G'$.\glsadd{syG1g}
It is a smooth simplicial chain with 
multiplicities $\in \Q$ of $\tilde L \times \tilde L$ 
and such that
$$
\partial G =  \Delta - \Pi,  \qquad \tau(G) = G.
$$
\par
Let $\beta$ be a homology class of $k+1$ gons in $X$ bounding $L$.
(See Definition \ref{defn81} below.)
\begin{defn}\label{defn9moduli}
We define the moduli space $\mathcal M_{k+1}(L;\beta)$\glsadd{syM5mk1}
which is a compactification of the set of isomorphism classes of 
$(\Sigma;u;\vec z;\gamma)$ with the following 
properties. See \cite[Definition 3.17]{fukaya:cyc}.
\begin{enumerate}
\item
The space $\Sigma$ is a union of a disk plus 
a finite number of trees of sphere components 
attached to the interior of the disk. 
$\Sigma$ is connected, simply connected and has 
at worst double points as singularities.
(In particular $\partial\Sigma = S^1$.)

\item
The map $u : \Sigma \to X$ is $J_X$-holomorphic.
\item
We put $\vec z = (z_0,\dots,z_k)$. 
The points $z_i \in \partial\Sigma = S^1$
are mutually distinct. 
The $(k+1)$-tuple of points $(z_0,\dots,z_k)$ respects the 
counter clockwise cyclic order of $S^1$.
\item
The map $\gamma : S^1 \setminus 
\{z_0,\dots,z_k\} \to \tilde L$ is smooth and 
satisfies
$$
i_L(\gamma(z)) = u(z)
$$
for $z \in  S^1 \setminus 
\{z_0,\dots,z_k\}$.
\item
For $i=0,\dots,k$ we have
$$
(\lim_{z \uparrow z_i}\gamma(z),\lim_{z \downarrow z_i}\gamma(z))
\in L(p_i).
$$
Here $L(p_i)$ is a connected component of $\tilde L \times_X \tilde L$ which is specified by $\beta$.
The limit in the left hand side is defined as follows.
Let $x_m = e^{t_m \sqrt{-1}} \in  S^1$, where
$t_m$ is an increasing sequence of real numbers converging to 
$t$ with $e^{t \sqrt{-1}} = z_i$. We say 
$\lim_{z \uparrow z_i}\gamma(z) = y$ if
$
\lim_{m\to\infty}\gamma(x_m) = y
$
for any such sequence $x_m$.
\par
The definition of $\lim_{z \downarrow z_i}\gamma(z)$ is similar.
\item
$u$ is in the homology class $\beta$ (Definition \ref{defn81}).
\item
(Stability)
The set of the maps $v : \Sigma \to \Sigma$ with the following 
properties is a finite set.
\begin{enumerate}
\item 
$u\circ v = u$.
\item
$v$ is biholomorphic.
\item
$v(z_i) = z_i$.
\item
$\gamma \circ v = \gamma$.\footnote{Actually 
this condition follows from (a).}
\end{enumerate}
\end{enumerate}
\end{defn}
Smooth correspondence by this moduli space 
gives an $A_{\infty}$ operation on the de-Rham complex.
(See \cite{fukaya:cyc},\cite{AFOOO}.)
As explained in Section \ref{sec;idea}, to work over $\Q$ we need to combine it 
to the process to go from chain level to canonical model.
Namely we need to do it in the `geometric stage' rather than 
doing it pure algebraically after obtaining algebraic structure.
\par
For this purpose we need to construct a moduli space which combines various 
$\mathcal M_{k+1}(L;\beta)$ with chain complex $G$ 
of $\tilde L \times \tilde L$.
For this purpose we first review the notion 
of decorated ribbon trees from \cite[Definition 12.1]{AFOOO} (with slight modification). 

\begin{defn}\label{defn81}
A homology class $\beta$ is an equivalence class of the data 
$(\vec p,(\vec z),u,\gamma)$ such that: 
\begin{enumerate}
\item 
$\vec p = (p_0,p_1,\dots,p_{k})$ where $p_i$ is one of the following.
\begin{enumerate}
\item
$p_i$ is a self intersection of $i_{L} : \tilde L \to X$. Namely 
it is a pair $(p_i^1,p_i^2)$ of points of  $\tilde L$ 
such that $i_{L}(p_i^1) = i_{L}(p_i^2)$ but $p_i^1 \ne p_i^2$.
\item $p_i$ is a connected component of $\tilde L$.
\end{enumerate}
\item 
$\vec p$ specifies the switching condition (5) above.
We require $(\vec z,u,\gamma)$ satisfies Definition \ref{defn9moduli} (1)(3)(4)(5).
\end{enumerate}
We define the notion that two of such elements are {\it homologous}\index{homologous} 
in the same way as  \cite{AFOOO} (See \cite[Section 9]{AFOOO}, (1)(2)(3)(4) around (9.3).)
\end{defn}

\begin{defn}\label{decribbon}
We define the following object $\Gamma = (\mathcal T,\mathcal K(\cdot),p(\cdot),\beta(\cdot))$ 
to be a {\it decorated 
ribbon tree}\index{decorated ribbon tree}\glsadd{syG8gamma1}\glsadd{syT5t}.
\begin{enumerate}
\item $\mathcal T$ is a ribbon tree. 
\item
Let $C_0(\mathcal T)$ be the set of its vertices. 
We assume that we are given its decomposition 
$C_0(\mathcal T) = C^{\text{\rm int}}_0(\mathcal T) \sqcup C^{\text{\rm ext}}_0(\mathcal T)$ 
into the sets of {\it interior vertices}\index{interior vertex} and of {\it exterior vertices}\index{exterior vertex}.
We enumerate exterior vertices as $v^{\text{\rm ext}}_0,v^{\text{\rm ext}}_1,\dots,v^{\text{\rm ext}}_N$, 
which respect the counter-clockwise cyclic order 
induced by the ribbon structure of $\mathcal T$.
Denote by $e^{\text{\rm ext}}_i$ the unique edge which contains $v_i^{\text{\rm ext}}$.
Those edges are called {\it exterior edges}\index{exterior edge}.
All other edges are called {\it interior}\index{interior edge}.
We call $v^{\text{\rm ext}}_0$ the {\it root}\index{root} of $\mathcal T$.
\item
Let $C_1(\mathcal T)$ be the set of all edges of $\mathcal T$.
We orient the edges so that 
for each vertex $v$ there exists a unique path 
from $v$ to $v^{\text{\rm ext}}_0$ respecting the 
orientation of the edges.
\item
We put $\tilde L = \bigcup_{\kappa\in \mathscr K}\tilde L_{\kappa}$\glsadd{syL1lkappa}\glsadd{syK6k} where the right hand side is the decomposition to the 
connected components.
We take a map
$\mathcal K = (\mathcal K_1,\mathcal K_2) : C_1(\mathcal T) \to \mathscr K^2$ that satisfies the property
\begin{equation}\label{compatibility}
\mathcal K_2(e_i(v)) = \mathcal K_1(e_{i+1}(v)), \qquad i = 0,1,\dots,m(v),
\end{equation}
at each vertex $v$ 
where $\{e_0(v),e_1(v),\dots,e_{m(v)}(v)\}$ is the set of all the edges 
containing $v$ which are enumerated with respect to the counter-clockwise cyclic order given by the ribbon structure,  so that 
$e_0(v)$ is the unique edge which starts at $v$ with respect to the 
given orientation of the edges. In addition, we set $e_{m(v)+1}(v) = e_0(v)$.
\item
We assume a decomposition of $C_1(\mathcal T) =  C^s_1(\mathcal T)
\sqcup C_1^d(\mathcal T)$ 
into the set of edges of {\it s-type}\index{s-type edge} and of  {\it d-type}\index{d-type edge}\footnote{s stands for 
switching and d stands for diagonal.} is given.
If $e$ is d-type we require $L_{\mathcal K_1(e)} = L_{\mathcal K_2(e)}$.
\item
For each $e \in C^s_1(\mathcal T)$ we are given $p(e)$
such that:
\begin{enumerate}
\item
If $L_{\mathcal K_1(e)} \ne L_{\mathcal K_2(e)}$ then $p(e) \in L_{\mathcal K_1(e)} \cap L_{\mathcal K_2(e)}$.
\item If
$L_{\mathcal K_1(e)} = L_{\mathcal K_2(e)}$ then $p(e) \in (\tilde L_{\mathcal K_1(e)} \times_X \tilde L_{\mathcal K_2(e)})
\setminus  \tilde L_{\mathcal K_1(e)}$.  Namely $p(e)$ is a self-intersection point.
\end{enumerate}
\item We define
\begin{equation}\label{veckapadef}
\vec{\kappa}(v) = (\mathcal K_1(e_{0}(v)),\dots,\mathcal K_{1}(e_{m(v)}(v))).
\end{equation}
We define $i_0,\dots,i_{K'(v)} \in \{0,\dots,m(v)\}$ 
as follows.  $K'(v)+1$ is the number of edges of $s$-type containing $v$.
We enumerate the edges containing $v$ as above.
Then $e_{i_j}(v)$ is an  edge of $s$-type for $j=0,\dots,K'(v)$.
\par
We define $\vec p(v)$ by $p_{i_j}(v): = p(e_{i_j}(v))$. 
In case all the edges containing $v$ is of $d$-type we put $\vec p(v)  = \emptyset$.  ($K'(v)=-1$.)
\item
We associate $\beta(v)$ a homology class as in Definition \ref{defn81}.
$(\vec{\kappa}(v),\vec p(v))$ determines the data $\vec p$ of Definition \ref{defn81} (1) for $\beta(v)$.
\item
We also require  the following condition: 
if $e$ is an interior edge and $\mathcal K(e) = (\kappa,\kappa')$ then 
$L_{\kappa} = L_{\kappa'}$.
\end{enumerate}
\end{defn}

For each decorated ribbon tree $\Gamma = (\mathcal T,\mathcal K(\cdot),p(\cdot),\beta(\cdot))$ 
as above, we will define a moduli space
$\mathcal M(\Gamma)$ below.
This space is a fiber product 
of  $\mathcal M_{k(v)+1}(\beta(v))$ for various vertices $v$.
($k(v)$ is determined by $\beta(v)$. Namely $k(v)+1$ is the number of 
edges containing $v$.)
We use evaluation maps to define fiber product.
So we first define evaluation maps.

Let $\beta = [\vec p,(\vec z),u,\gamma]$ be as in Definition  \ref{defn81}.
We define 

\begin{equation}
\vec{\rm ev} = ({\rm ev}_0,\dots,{\rm ev}_k) : \mathcal M_{k+1}(\beta) \to \prod_{i=0}^k L(p_i)
\end{equation}
as follows.
If $p_i$ is a connected component $\tilde L_{\kappa}$ of $\tilde L$ (that is, the $i$-th marked point is of diagonal type), then 
$L(p_i) = \tilde L_{\kappa}$ and we put
$$
{\rm ev}_i(\Sigma,u,\vec z,\gamma) = \lim_{z \uparrow z_i}\gamma(z) = \lim_{z \downarrow z_i}\gamma(z) \in \tilde L_{\kappa}.
$$
If $p_i = (p_i^1,p_i^2)$ is a self-intersection point (or an intersection point of two different elements of $\mathscr L$), then 
$L(p_i)$ is the point $\{p_i\}$ and ${\rm ev}_i$ is the constant map.
\par
We next restrict the class of decorated ribbon trees we use.
Recall that the canonical model is obtained by summing over trees whose interior edges are decorated by a homotopy between the 
identity and the projection to the harmonic part. 
On a switching component of $R = \tilde L \times_X \tilde L$, which is a point, this homotopy is zero. 
Therefore we only consider decorated ribbon trees $\Gamma$ such that every interior edge is of d-type. 
For an interior edge $e$ we put $\kappa(e) = \mathcal K_1(e) = \mathcal K_2(e)$. 
(This is consistent with Definition \ref{decribbon} (9).)
We also require that each interior vertex $v$ is {\it stable}, that is, $\beta(v) \ne 0$\index{stable vertex} or $k(v) + 1 \ge 3$.
\par
We note that $\Pi$ and $G$ can be (and are) taken so that they are contained in $\bigsqcup_{\kappa}\tilde L_{\kappa}\times\tilde L_{\kappa}$, 
since the intersection pairing between different components vanishes and so $(g^{ij})$ and $(\gamma^{ij})$ are block diagonal. 
We write $G_{\kappa}$ and $\Pi_{\kappa}$\glsadd{syG1gkappa} for their restrictions to $\tilde L_{\kappa}\times\tilde L_{\kappa}$.
Recall that $P^j = \sum_i \gamma^{ji}P_i$, so that $P^j\cdot P_k = \delta_{jk}$ and $\Pi = \sum_j P^j \times P_j$ (Lemma \ref{lem;PiDelta}).
\par
For an interior edge $e$, let $v_{\rm s}(e)$ and $v_{\rm t}(e)$ be its source and target with respect to the orientation in 
Definition \ref{decribbon} (3). Then $e = e_0(v_{\rm s}(e))$ corresponds to the $0$-th marked point of $v_{\rm s}(e)$, and 
$e = e_{j(e)}(v_{\rm t}(e))$ corresponds to the $j(e)$-th marked point of $v_{\rm t}(e)$ for some $j(e) \ge 1$.
We write ${\rm ev}_{e,{\rm s}} = {\rm ev}_0$ on $\mathcal M_{k(v_{\rm s}(e))+1}(\beta(v_{\rm s}(e)))$ and 
${\rm ev}_{e,{\rm t}} = {\rm ev}_{j(e)}$ on $\mathcal M_{k(v_{\rm t}(e))+1}(\beta(v_{\rm t}(e)))$. 
Similarly, for an exterior edge $e^{\rm ext}_i$ we write ${\rm ev}_{e^{\rm ext}_i}$ for the evaluation map at the corresponding marked point 
of the unique interior vertex contained in $e^{\rm ext}_i$.

\begin{defn}\label{defn9MGamma}
Let $\Gamma$ be a decorated ribbon tree as above with exterior vertices $v^{\rm ext}_0,\dots,v^{\rm ext}_k$.
For each exterior edge $e^{\rm ext}_i$ of d-type we choose a basis element: $P_{a_i}$ for $i = 1,\dots,k$ and $P^{a_0}$ for $i = 0$ 
(with $P_{a_i}$, $P^{a_0}$ contained in $\tilde L_{\mathcal K_1(e^{\rm ext}_i)}$). We write $\vec a$ for this choice.
We define $\mathcal M(\Gamma;\vec a)$ as the fiber product\glsadd{syM5mgamma}
$$
\begin{aligned}
\mathcal M(\Gamma;\vec a) = {}&
\left(\prod_{v \in C^{\rm int}_0(\mathcal T)} \mathcal M_{k(v)+1}(\beta(v))\right) \\
&\times_{\mathcal X}
\left(\prod_{e \in C^{\rm int}_1(\mathcal T)} G_{\kappa(e)} \times \prod_{i \ge 1,\, e^{\rm ext}_i \in C^d_1} P_{a_i} 
\times \prod_{e^{\rm ext}_0 \in C^d_1} P^{a_0}\right),
\end{aligned}
$$
where 
$$
\mathcal X = \prod_{e \in C^{\rm int}_1(\mathcal T)} \tilde L_{\kappa(e)} \times \tilde L_{\kappa(e)} \times 
\prod_{e^{\rm ext}_i \in C^d_1} \tilde L_{\mathcal K_1(e^{\rm ext}_i)},
$$
the map from the first factor to $\mathcal X$ is given by $({\rm ev}_{e,{\rm s}},{\rm ev}_{e,{\rm t}})$ for interior edges $e$ and by 
${\rm ev}_{e^{\rm ext}_i}$ for exterior edges of d-type, and the map from the second factor to $\mathcal X$ is the product of the maps 
defining the chains $G_{\kappa(e)}$, $P_{a_i}$, $P^{a_0}$.
(Exterior edges of s-type do not contribute to the fiber product, since the corresponding evaluation maps are constant.)
\end{defn}

The Kuranishi structures on $\mathcal M(\Gamma;\vec a)$, the structure operations defined by them, and the proof of the 
$A_{\infty}$ relation are discussed in Section \ref{sec;Ank}.

\section{Kuranishi structure parametrized by simplicial complex and 
its multisection}
\label{sec;multipara}

The moduli space we introduced in the last section 
does not carry a Kuranishi structure (with corners).
The reason is rather superficial, namely it is because of
the fact that the smooth simplicial chain $G$ may not be a manifold with corner.
We can still construct its virtual fundamental chain, 
which satisfies mostly the same properties 
as the case of Kuranishi structure (with corners).
(This is actually much straightforward process.  We include it 
in this paper for the sake of completeness.)

In this section we explain a generalization 
of Kuranishi structure which we use 
to the moduli space introduced in the last section.

Let $\mathcal P$ be a simplicial complex.
It is a union of the simplexes 
$\sigma^j_i$ of dimension $j = 0,1,\dots,\dim \mathcal P$.  
Namely 
$$
\bigcup_{i,j} \sigma^j_i = \mathcal P.
$$
We require
\begin{enumerate}
\item Faces of $\sigma^j_i$ of dimension $j' < j$ 
are $\sigma^{j'}_{i'}$ for various $i'$.
\item
Intersection of $\sigma^{j(1)}_{i(1)}$ and $ \sigma^{j(2)}_{i(2)}$
is either emptyset or one of $\sigma^j_i$ 
which is a face of both $\sigma^{j(1)}_{i(1)}$ and  of $ \sigma^{j(2)}_{i(2)}$.
\item 
The topology of $\mathcal P$ is the quotient topology 
by the map $\coprod_{i,j} \sigma^j_i \to \mathcal P$ where the domain is the 
disjoint union.
\end{enumerate}

\begin{defn}\label{defn91}\index{Kuranishi structure!parametrized by a simplicial complex}
Let $Z$ be a compact metrizable space 
and $\pi : Z \to \mathcal P$ a continuous map to a finite simplicial 
complex.
A Kuranishi structure $\{\widehat{\mathcal U}_{\sigma^j_i}\}$ on $Z$ parametrized by  $\mathcal P$ is the following objects.
\begin{enumerate}
\item For each simplex $\sigma^j_i$ the inverse image 
$\pi^{-1}(\sigma^j_i)$ is given a Kuranishi structure $\widehat{\mathcal U}_{\sigma^j_i}$ with corners.
\item
We regard $\sigma^j_i$ as a manifold with corners. 
Then the map $\pi : Z \to \mathcal P$  is an underlying map of the strongly continuous map such that on Kuranishi charts  it becomes corner stratified smooth map 
in the sense of \cite[Definition 26.1]{springer}.
\item Let $\sigma^{j(1)}_{i(1)}$ and $ \sigma^{j(2)}_{i(2)}$
be simplexes of $\mathcal P$. Suppose 
$\sigma^{j(1)}_{i(1)}\cap \sigma^{j(2)}_{i(2)} = \sigma^j_i$.
We remark that then $\sigma^j_i$ is a corner (of certain codimension) 
of $\sigma^{j(1)}_{i(1)}$ and of $\sigma^{j(2)}_{i(2)}$ as manifolds with 
corners.
We then require that the restriction of the 
Kuranishi structure $\widehat{\mathcal U}_{\sigma^{j(k)}_{i(k)}}$ of $\pi^{-1}(\sigma^{j(k)}_{i(k)})$  (given by (1),(2))
to $\pi^{-1}(\sigma^j_i)$ coincides with one $\widehat{\mathcal U}_{\sigma^{j}_{i}}$ given on  $\pi^{-1}(\sigma^j_i)$ by (1),(2).
\end{enumerate}
We can define the case of good coordinate system\index{good coordinate system} $\{\widetriangle{\mathcal U}_{\sigma^j_i}\}$ in the same way.
\end{defn}
\begin{rem}\label{rem;kuracoincide}
Actually in (3) we need to say two Kuranishi structures are isomorphic 
rather than coincide, in the general situation.
Moreover we need certain `corner compatibility condition' of such 
isomorphisms in the sense similar to one appearing in \cite[Definition 16.1 (XI),(XII)]{springer}.
One can certainly do it but it seems rather cumbersome and lengthy to write it up.
\par
In the situation we use, the Kuranishi charts and the obstruction bundles are subset of certain ambient set (see \cite[Definitions 4.1 and 4.2]{fooo:const1}). 
We can use this fact to make sense that two Kuranishi structures being coincides 
rather than just being isomorphic.  See  \cite[Remark 14.7]{AFOOO}.
\end{rem}

We next discuss virtual fundamental chain and cycle for Kuranishi structures parametrized by  a simplicial complex.

\begin{defn}\label{defn93}
\begin{enumerate}
\item We say a simplicial complex $\mathcal P$ of dimension $n$ is {\it oriented}\index{oriented simplicial complex} 
if each simplex of dimension $n$ is given an orientation.
\item 
An oriented simplicial complex $\mathcal P$ of dimension $n$ is said to be 
{\it cycle-like}\index{cycle-like} if the following holds.
\begin{enumerate}
\item  Let $\sigma^{n-1}_i$ be a simplex of dimension $n-1$.
Then, there exists exactly two simplexes of dimension $n$ such that
$\sigma^{n-1}_i$ is one of their faces.
\item
In the situation of (a),
the orientations on $\sigma^{n-1}_i$  induced from those two $n$ dimensional simplexes 
are opposite. 
\end{enumerate}
\item
We say a pair $(\mathcal P,\partial \mathcal P)$ of an oriented $n$ dimensional simplicial complex and an oriented 
$(n-1)$-dimensional subcomplex
is {\it cycle-like}\index{cycle-like} if the following holds.
\begin{enumerate}
\item Each $(n-2)$-dimensional simplex of $\partial\mathcal P$ is contained in exactly two $(n-1)$-dimensional simplices 
of $\partial\mathcal P$.
\item  Let $\sigma^{n-1}_i$ be a simplex of $\mathcal P$ of dimension $n-1$.
We assume that it is not contained in $\partial \mathcal P$.
Then there exists exactly two simplexes $\sigma^n_{j_1}$, $\sigma^n_{j_2}$ of dimension $n$ such that
$\sigma^{n-1}_i$ is their face.
\item
In the situation of (b), the orientations on $\sigma^{n-1}_i$  induced from those two $n$ dimensional simplexes 
are opposite. 
\item Let $\sigma^{n-1}_i$ be a simplex of $\partial\mathcal P$ of dimension $n-1$.
Then there exists exactly one simplex $\sigma^n_j$ of $\mathcal P$ of dimension $n$ 
such that
$\sigma^{n-1}_i$ is one of its faces.
\item 
In the situation of (d), the orientation of $\sigma^{n-1}_i$
coincides with the orientation as a boundary  of $\sigma^n_j$.
\end{enumerate}
\end{enumerate}
In this paper we assume that $\mathcal P$ is the union of $\dim\mathcal P$ dimensional
simplices and $\partial\mathcal P$ is the union of $(\dim\mathcal P-1)$ dimensional 
simplices in the situation of this definition.
\end{defn}

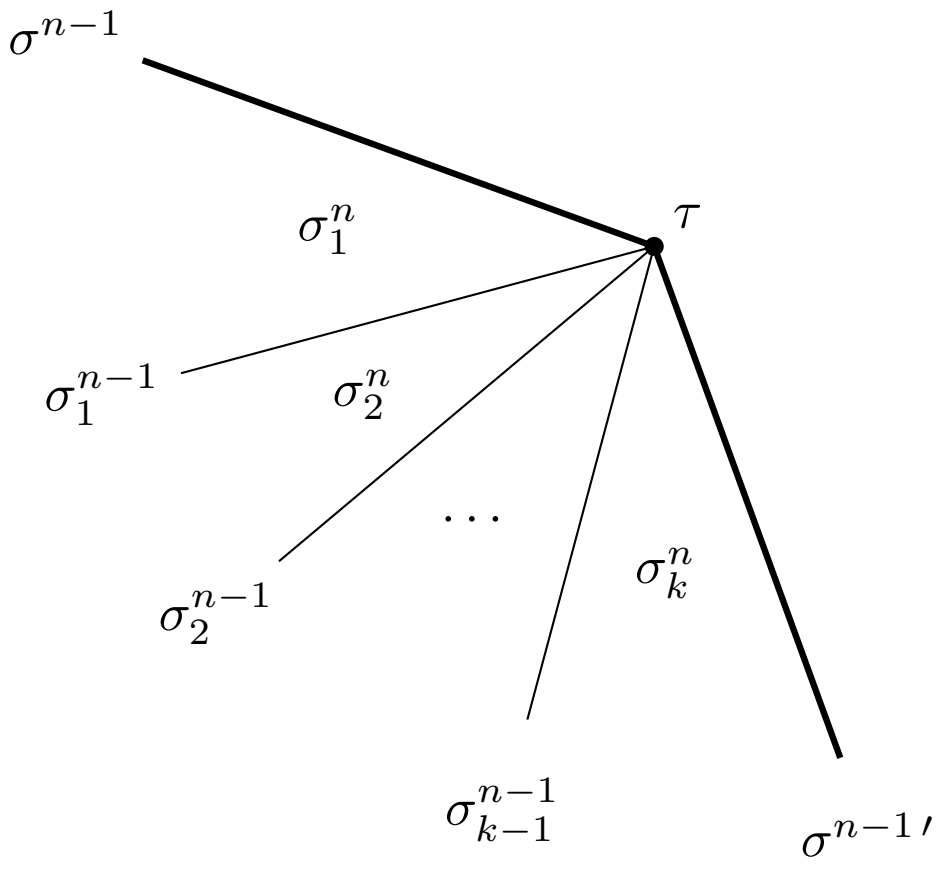
\begin{figure}[h]
\centering
\begin{tikzpicture}[scale=0.9]
\coordinate (O) at (0,0);
\draw[very thick] (O) -- (160:4);
\draw (O) -- (195:3.6);
\draw (O) -- (220:3.6);
\draw (O) -- (255:3.6);
\draw[very thick] (O) -- (290:4);
\fill (O) circle (2pt);
\node[above right] at (O) {$\tau$};
\node at (160:4.6) {$\sigma^{n-1}$};
\node at (195:4.2) {$\sigma^{n-1}_1$};
\node at (220:4.2) {$\sigma^{n-1}_2$};
\node at (255:4.3) {$\sigma^{n-1}_{k-1}$};
\node at (290:4.6) {$\sigma^{n-1\,\prime}$};
\node at (177:2.4) {$\sigma^n_1$};
\node at (207:2.4) {$\sigma^n_2$};
\node at (237:2.4) {$\cdots$};
\node at (272:2.4) {$\sigma^n_k$};
\end{tikzpicture}
\caption{The simplices around $\tau$ in the proof of Lemma \ref{lem10cyclelike}. The thick lines are simplices of $\partial\mathcal P$.}
\label{fig10cyclelike}
\end{figure}

\begin{lem}\label{lem10cyclelike}
Let $(\mathcal P,\partial \mathcal P)$ be a cycle-like pair of dimension $n$. 
Then $\partial\mathcal P$ is cycle-like. (Namely the orientation condition Definition \ref{defn93} (2)(b) for $\partial\mathcal P$ 
follows from the other conditions.)
\end{lem}
\begin{proof}
Let $\tau$ be an $(n-2)$-dimensional simplex of $\partial\mathcal P$, and $\sigma^{n-1}$ an $(n-1)$-dimensional simplex of $\partial\mathcal P$ 
containing $\tau$. 
We recall that an $n$-dimensional simplex containing $\tau$ has exactly two facets containing $\tau$.
By Definition \ref{defn93} (3)(d) there exists a unique $n$-dimensional simplex $\sigma^n_1$ of $\mathcal P$ which contains $\sigma^{n-1}$. 
Let $\sigma^{n-1}_1$ be the other facet of $\sigma^n_1$ containing $\tau$. 
If $\sigma^{n-1}_1 \not\subseteq \partial\mathcal P$, then by Definition \ref{defn93} (3)(b) there exists a unique $n$-dimensional simplex 
$\sigma^n_2 \ne \sigma^n_1$ containing $\sigma^{n-1}_1$, and we let $\sigma^{n-1}_2$ be the other facet of $\sigma^n_2$ containing $\tau$. 
We continue in this way and obtain a sequence
$$
\sigma^{n-1},\ \sigma^n_1,\ \sigma^{n-1}_1,\ \sigma^n_2,\ \sigma^{n-1}_2,\ \dots,\ \sigma^{n-1}_{k-1},\ \sigma^n_k,\ \sigma^{n-1\,\prime}
$$
(see Figure \ref{fig10cyclelike}). 
The simplices $\sigma^n_1,\dots,\sigma^n_k$ are mutually different, since each $(n-1)$-dimensional simplex is a facet of at most two 
$n$-dimensional simplices. 
Therefore the process stops after finitely many steps, and it stops only when we reach an $(n-1)$-dimensional simplex $\sigma^{n-1\,\prime}$ 
which is contained in $\partial\mathcal P$. We have $\sigma^{n-1\,\prime} \ne \sigma^{n-1}$, since $\sigma^{n-1}$ is a facet of only one 
$n$-dimensional simplex $\sigma^n_1$.
\par
We next consider the orientations. We regard $c = \sum_{j=1}^k \sigma^n_j$ as a simplicial chain, using the orientations of $\sigma^n_j$. 
By Definition \ref{defn93} (3)(c) the contributions of $\sigma^{n-1}_1,\dots,\sigma^{n-1}_{k-1}$ to $\partial c$ cancel. 
Therefore, among the $(n-1)$-dimensional simplices containing $\tau$, only $\sigma^{n-1}$ and $\sigma^{n-1\,\prime}$ appear in $\partial c$, 
and by Definition \ref{defn93} (3)(e) they appear with the orientations as simplices of $\partial\mathcal P$. 
The coefficient of $\tau$ in $\partial\partial c = 0$ is the sum of the coefficients of $\tau$ in $\partial\sigma^{n-1}$ and in 
$\partial\sigma^{n-1\,\prime}$. Hence the orientations of $\tau$ induced from $\sigma^{n-1}$ and from $\sigma^{n-1\,\prime}$ are opposite.
\par
By Definition \ref{defn93} (3)(a), $\sigma^{n-1}$ and $\sigma^{n-1\,\prime}$ are the only $(n-1)$-dimensional simplices of $\partial\mathcal P$ 
containing $\tau$. Therefore Definition \ref{defn93} (2) holds for $\partial\mathcal P$.
\end{proof}

If $\mathcal P$ is cycle-like and $f : \mathcal P \to Y$ be a continuous map 
to a topological space then we obtain a singular $n$ ($=\dim \mathcal P$) cycle 
$f_*[\mathcal P]$ by
$$
f_*[\mathcal P] = \left[ \sum_j (\sigma^{n}_j,f\vert_{\sigma^{n}_j}) \right].
$$
If $(\mathcal P,\partial P)$ is cycle-like and $f : \mathcal P \to Y$ be a continuous map 
then we obtain a singular $n$ chain $f_*[\mathcal P]$ such that 
$$
\partial f_*[\mathcal P] = f_*[\partial \mathcal P]
$$
in the same way.

\begin{defn}\label{defn94}
In the situation of Definition \ref{defn91}
we assume that the pair $(\mathcal P,\partial \mathcal P)$ is cycle-like and $\mathcal P$ is $m$-dimensional.
Then, we say the Kuranishi structure as in Definition \ref{defn91} 
is {\it oriented}\index{Kuranishi structure!oriented} if the following holds.
\begin{enumerate}
\item For each simplex $\sigma^m_j$ of dimension $m$ the Kuranishi structure 
on $\pi^{-1}(\sigma^m_j)$ is oriented.
\item 
We consider a simplex $\sigma^{m-1}_j$ of dimension $m-1$ of $\mathcal P \setminus \partial \mathcal P$.
Let $\sigma^{m}_{j_1}$, $\sigma^{m}_{j_2}$ be the two simplex of $\mathcal P$ of dimension $m$ 
which contains $\sigma^{m-1}_j$ in its boundary.
Note that $\pi^{-1}(\sigma^{m-1}_j)$  (together with its Kuranishi structure) 
is a connected component of the normalized boundary of the Kuranishi structure on $\pi^{-1}(\sigma^m_{j(h)})$ ($h=1,2$). 
So its orientation is induced from the orientation of $\pi^{-1}(\sigma^m_{j(h)})$.
We now require that the orientation induced from $\pi^{-1}(\sigma^m_{j(1)})$ is 
opposite to one induced from $\pi^{-1}(\sigma^m_{j(2)})$.
\end{enumerate}
\par
The dimension of the Kuranishi structure is by definition of the dimension
of the Kuranishi structure of $\pi^{-1}(\sigma^m_j)$ (the dimension of the inverse of 
the top dimensional simplex.)
We remark the dimension of the Kuranishi structure can be smaller than $m$ 
(the dimension of $\mathcal  P$).
\par
We can define orientation of a good coordinate system on $Z$
parametrized by $\mathcal P$ in the same way.
\end{defn}

\begin{lem}
In the situation of Definition \ref{defn94} the Kuranishi structure on $\pi^{-1}(\partial\mathcal P)$ induced by 
one on $Z$ is oriented.
Moreover the following holds.
\par
Let  $\sigma^{m-1}_i$ be a simplex of $\partial\mathcal P$ of dimension $m-1$.
We take the simplex $\sigma^m_j$ of $\mathcal P$ of dimension $m$ 
as in  Definition \ref{defn93} (3)(d).
Then the orientation of the Kuranishi structure on $\pi^{-1}(\sigma^{m-1}_i)$
coincides with the boundary orientation 
of the Kuranishi structure of $\pi^{-1}(\sigma^{m}_j)$.
\par
The same holds for good coordinate system.
\end{lem}

The proof is the same as that of Lemma \ref{lem10cyclelike}, using the orientations of the Kuranishi structures in place of those of the simplices.

We next discuss multisection of a Kuranishi structure on $Z$ parametrized by  a simplicial complex.

\begin{defn}
In the situation of Definition \ref{defn91} a multisection $\hat{\frak s}$
of $\mathcal P$ parameterized Kuranishi structure on $Z$\index{multisection!parametrized by a simplicial complex} 
is the following objects.
\begin{enumerate}
\item
For each simplex $\sigma^{j}_i$ of $\mathcal P$ 
a multisection ${\frak s}^{\sigma^{j}_i}$ of the Kuranishi structure on 
$\pi^{-1}(\sigma^{j}_i)$ is given.
\item
In the situation of Definition \ref{defn91} (3), 
the restriction of multisection $\hat{\frak s}^{\sigma^j_i}$
to $\pi^{-1}(\sigma^{j(h)}_{i(h)})$ is equivalent 
to $\hat{\frak s}^{{\sigma}^{j(h)}_{i(h)}}$.
\end{enumerate}
We say that  $\{\hat{\frak s}^{\sigma^{j}_i}\}$ is {\it transversal}\index{transversal!multisection} 
if each $\hat{\frak s}^{\sigma^{j}_i}$ are transversal.
\par
A multi-valued perturbation (resp. CF-perturbation) of  
$\mathcal P$ parameterized Kuranishi structure
are defined in the same way. Its transversality is also defined in the same way.
\par
The version $\widetriangle{\frak s}$ for good coordinate system is defined also in the same way.
\end{defn}

Now we discuss virtual fundamental cycle (or chain).
Suppose we are given  
$\mathcal P$ parametrized good coordinate system $\{\widetriangle{\mathcal U}_{\sigma^j_i}\}$ on $Z$ 
where $\mathcal P$ or $(\mathcal P,\partial \mathcal P)$ is 
cycle-like.
Let $\frak s$ is its multisection which is transversal.

\begin{lemdef}
Suppose the dimension of the Kuranishi structure is $0$.
Let $\{\sigma^m_j \mid j=1,\dots, N\}$
be the set of all dimension $m = \dim\mathcal P$ simplexes of $\mathcal P$.
\begin{enumerate}
\item The multisection $\widetriangle{\frak s}$ has only finitely many zeros 
for each $\pi^{-1}(\sigma^m_j)$.
\item Moreover the zero of $\widetriangle{\frak s}$ is not on the boundary of $\pi^{-1}(\sigma^m_j)$.
\item  For $\sigma^{m'}_j$, a simplex of $\mathcal P$ whose dimension $m'$ is strictly smaller 
than $m$,  The multisection $\widetriangle{\frak s}$ has no zero. 
\end{enumerate}
When  $\{\widetriangle{\mathcal U}_{\sigma^i_j}\}$ is oriented, we define 
$$
[Z,\mathcal P,\{\widetriangle{\mathcal U}_{\sigma^i_j}\},\frak s]
= 
\sum_{j } [\pi^{-1}(\sigma^m_j),\{\widetriangle{\mathcal U}_{\sigma^m_j}\},\frak s]
$$
where the right hand side is a rational number defined by \cite[(14.2)]{springer}.
\end{lemdef}
We next apply \cite[(14.2)]{springer} to a good coordinate system 
compatible with $\widehat{\mathcal U}_{\sigma^m_j}$.
We can do so in the case of multivalued perturbation as follows.
Note that a multivalued perturbation $\{\hat{\frak s}_n\}$ is a 
sequence of multisections which converges to the Kuranishi map $s$
in the $C^1$-sense.

We say a good coordinate system, $\{\widetriangle{\mathcal U}_{\sigma^i_j}\}$
is {\it compatible}\index{compatible!good coordinate system} with $\{\widehat{\mathcal U}_{\sigma^m_j}\}$
if there exists a system of KG-embeddings (See \cite[Theorem 3.35]{springer}) 
$\widehat{\mathcal U}_{\sigma^m_j} \to \widetriangle{\mathcal U}_{\sigma^i_j}$
which is compatible with the restriction to the faces in an obvious sense.

For 
 $\{\widetriangle{\mathcal U}_{\sigma^i_j}\}$ which is compatible with 
$\{\widehat{\mathcal U}_{\sigma^m_j}\}$.
A multisection $\widetriangle{\frak s}$ of the former is said to be {\it compatible}\index{compatible!multisection} with
a multisection  $\widehat{\frak s}$ of the latter 
if the multisections they induce on each $\pi^{-1}(\sigma^m_j)$
are compatible in the sense of \cite[Definition 6.31]{springer}.

Now we state two results which generalize  results proved in  \cite{springer} in the case of usual Kuranishi structure 
to the case of $\mathcal P$ parametrized  Kuranishi structure.

We will define the notion of outer collaring and collaredness of $\mathcal P$ parametrized Kuranishi structure, 
$\mathcal P$ good coordinate system and multisection thereon (also multivalued 
perturbation), in the next section.  

\begin{prop}\label{prop98}
For a $\mathcal P$ parametrized Kuranishi structure $\{\widehat{\mathcal U}_{\sigma^m_j}\}$
on $Z$ there exists a $\mathcal P$ parametrized  collared good coordinate system 
$\{\widetriangle{\mathcal U}_{\sigma^m_j}^{\boxplus 1}\}$ of $Z^{\boxplus 1}$
which is compatible with outer collaring $\{\widehat{\mathcal U}^{\boxplus 1}_{\sigma^m_j}\}$
of $\{\widehat{\mathcal U}_{\sigma^m_j}\}$.
\par
If $\{\widehat{\mathcal U}_{\sigma^m_j}\}$ is oriented then so is $\{\widetriangle{\mathcal U}_{\sigma^m_j}^{\boxplus 1}\}$.
\end{prop}

This is a $\mathcal P$-parametrized version of \cite[Theorem 3.35]{springer}
and is proved in the next section.

Let $\{\widehat{\mathcal U}_{\sigma^m_j}\} \to \{\widetriangle{\mathcal U}_{\sigma^i_j}\}$
be a KG embedding.
We say that a multisection $\widehat{\frak s}$ on $\{\widehat{\mathcal U}_{\sigma^m_j}\}$
is compatible with a multisection $\widetriangle{\frak s}$ on $\{\widetriangle{\mathcal U}_{\sigma^m_j}\}$
if it is so for each $\sigma^m_j$ in the sense of  \cite[Definition 9.4 (6)]{springer}.
We also prove the next proposition in the next section.

\begin{prop}\label{prop999}
In the situation of Proposition \ref{prop98}, we assume that $\mathcal P$ is cycle-like. Suppose we are given a collared
multisection $\widehat{\frak s}$ (resp. multivalued perturbation $\{\widehat{\frak s}_n\}$) on  $\{\widehat{\mathcal U}_{\sigma^m_j}^{\boxplus 1}\}$.
Then we may choose $\{\widetriangle{\mathcal U}_{\sigma^m_j}^{\boxplus 1}\}$
so that there is a collared multisection $\{\widetriangle{\frak s}\}$ (resp. multivalued perturbation $\{\widetriangle{\frak s}_n\}$) on it 
which is compatible with $\widehat{\frak s}$ (resp. $\{\widehat{\frak s}_n\}$).
\par
If $\widetriangle{\frak s}$ (resp $\{\widetriangle{\frak s}_n\}$) is transversal so is $\widehat{\frak s}$ (resp. $\{\widehat{\frak s}_n\}$).
\end{prop}

This is $\mathcal P$ parametrized version of \cite[Proposition 6.32 (1)]{springer}.
The next proposition is a generalization of \cite[Lemma 14.19]{springer}.

\begin{prop}
Let $\{\widehat{\frak s}_n\}$ be a multivalued perturbation of a $0$-dimensional oriented
$\mathcal P$ parametrized Kuranishi structure $\{\widehat{\mathcal U}_{\sigma^m_j}\}$, where $\mathcal P$ is cycle-like.

We take  $\{\widetriangle{\mathcal U}_{\sigma^m_j,(\ell)}^{\boxplus 1}\}$, $\{\widetriangle{\frak s}_{n,(\ell)}\}$ 
as in Proposition \ref{prop999} for $\ell =1,2$.  Then
$$
[Z^{\boxplus 1},\mathcal P^{\boxplus 1},\{\widetriangle{\mathcal U}^{\boxplus 1}_{\sigma^i_j,(1)}\},\widetriangle{\frak s}^{\boxplus 1}_{n,(1)}]
=
[Z^{\boxplus 1},\mathcal P^{\boxplus 1},\{\widetriangle{\mathcal U}^{\boxplus 1}_{\sigma^i_j,(2)}\},\widetriangle{\frak s}^{\boxplus 1}_{n,(2)}]
$$
for sufficiently large $n$.
\end{prop}
\begin{proof}
The proof is the same as that of \cite[Lemma 14.19]{springer}: two such choices are compatible with the Kuranishi structures on the faces $\pi^{-1}(\sigma^i_j)$, and we apply the argument of loc. cit.
simplex by simplex of $\mathcal P$, by induction on the dimension of the simplices, using the compatibility at the faces (Definition \ref{defn93}).
\end{proof}
We can use this proposition to define
$$
[Z,\mathcal P,\{\widehat{\mathcal U}_{\sigma^i_j}\},\hat{\frak s}_{n}] \in \Q.
$$
\begin{rem}
As in the case of usual multivalued perturbation, this well-definedness is a bit delicate.
Namely for each $n$ the number $[Z,\mathcal P,\{\widehat{\mathcal U}_{\sigma^m_j}\},\hat{\frak s}_{n}] $ 
may depend on the choices of compatible multivalued perturbation.
Two different choices of compatible multivalued perturbations gives the same number 
for sufficiently large $n$ (depending to the choice of compatible multivalued perturbations).
\end{rem}

We next discuss a generalization of Stokes type theorem (\cite[Proposition 6.32 (1)]{springer})
to the $\mathcal P$ parametrized version.
We first discuss decomposition of the boundary of our Kuranishi structure.
Let $\sigma^i_j$ be a simplex of $\mathcal P$.
We consider the Kuranishi structure $\widehat{\mathcal U}_{\sigma^i_j}$ 
on $\pi^{-1}(\sigma^i_j) \subseteq Z$.
We decompose its normalized boundary into two parts as 
$$
\partial \widehat{\mathcal U}_{\sigma^i_j} = \partial_{h} \widehat{\mathcal U}_{\sigma^i_j} \cup \partial_{v} \widehat{\mathcal U}_{\sigma^i_j}.
$$
Here $\partial_{v} \widehat{\mathcal U}_{\sigma^i_j}$ is the vertical boundary, that is, the inverse image of $\partial \sigma^i_j$
and $\partial_{h} \widehat{\mathcal U}_{\sigma^i_j}$ is the horizontal boundary, that is, the complement of the vertical boundary.
This notion is defined in \cite[Definition 26.10]{springer}.
(The notations $\partial_{\frak C^h}$, $\partial_{\frak C^v}$ were used there.)
Let $\partial_hZ$ be the union of the image of zero set of Kuranishi maps of $\partial_{h} \widehat{\mathcal U}_{\sigma^i_j}$.
It comes with $\pi : \partial_hZ \to \mathcal P$.  We call it the {\it horizontal boundary}\index{horizontal boundary} of the space $Z$.\glsadd{syxpartial}
We write $\partial_v Z = \pi^{-1}(\partial \mathcal P)$ (when $(\mathcal P,\partial P)$ is cycle-like) and call 
it the {\it vertical boundary}\index{vertical boundary} of $Z$.
The next lemma is obvious to prove:

\begin{lem}
\begin{enumerate}
\item $\{\partial_{h} \widehat{\mathcal U}_{\sigma^i_j}\}$ is a $\mathcal P$ parametrized Kuranishi structure of 
a space $\partial_hZ$ with dimension one less than 
$\{\widehat{\mathcal U}_{\sigma^m_j}\}$.  We call this Kuranishi structure the {\it horizontal boundary}\index{horizontal boundary} of $\{\widehat{\mathcal U}_{\sigma^m_j}\}$
and write $\partial_{h}\{\widehat{\mathcal U}_{\sigma^m_j}\}$.
\item
The totality of $\widehat{\mathcal U}_{\sigma^i_j}$ for all $\sigma^i_j \subset \partial \mathcal P$ is a 
$\partial\mathcal P$ parametrized Kuranishi structure of 
a space $\partial_vZ$.  We call this Kuranishi structure the {\it vertical boundary}\index{vertical boundary} of $\{\widehat{\mathcal U}_{\sigma^m_j}\}$
and write $\partial_{v}\{\widehat{\mathcal U}_{\sigma^m_j}\}$
\end{enumerate}
\end{lem}

Now we have the following.

\begin{prop}\label{prop913}
Let $\{\widehat{\frak s}_n\}$ be a transversal multivalued perturbation 
of a $1$ dimensional oriented $\mathcal P$ parametrized Kuranishi structure $\{\widehat{\mathcal U}_{\sigma^i_j}\}$ on $Z$, 
where $(\mathcal P,\partial\mathcal P)$ is cycle-like.
Then we have
$$
[\partial_{v}Z,\partial\mathcal P,\partial_{v}\{\widehat{\mathcal U}_{\sigma^i_j}\},\frak s_{n}\vert_{\partial_{v}}]
+
[\partial_{h}Z,\mathcal P,\partial_{h}\{\widehat{\mathcal U}_{\sigma^i_j}\},\frak s_{n}\vert_{\partial_{h}}] = 0.
$$
Here $\frak s_{n}\vert_{\partial_{v}}$ (resp. $\frak s_{n}\vert_{\partial_{h}}$) is the restriction of 
$\widehat{\frak s}_n$ to the vertical (resp. horizontal) boundary.
\end{prop}

\begin{proof}
Proposition \ref{prop913} is a generalization of \cite[Theorem 14.11]{springer} and the proof uses it.
\par
Let $m$ be the dimension of $\mathcal P$. 
We consider a simplex $\sigma^m_j$ of dimension $m$ of $\mathcal P$ and 
apply \cite[Theorem 14.11]{springer} to the Kuranishi structure 
$\widehat{\mathcal U}_{\sigma^m_j}$ and the restriction of $\frak s_n$ to it.
(note that this Kuranishi structure has dimension $1$.)
We then obtain 

$$
[\pi^{-1}(\sigma_j^m),\partial_{h}\widehat{\mathcal U}_{\sigma^m_j},\frak s_{n}\vert_{\partial_{h}}]
+
[\pi^{-1}(\partial\sigma_j^m),\partial_{v}\widehat{\mathcal U}_{\sigma^m_j},\frak s_{n}\vert_{\partial_{v}}]
= 0.
$$
We take the sum for all dimension $m$ simplex $\sigma^m_j$.
It is obvious that the sum of the first term becomes 
$
[\partial_{h}Z,\mathcal P,\partial_{h}\{\widehat{\mathcal U}_{\sigma^i_j}\},\frak s_{n}\vert_{\partial_{h}}].
$
Note that the union of $\partial\sigma_j^m$ is the union of all simplexes $\partial\sigma_{j'}^{m-1}$
of dimension $m-1$.
By Definition \ref{defn93} (3)(b) each $m-1$ dimensional simplex of $\mathcal P$ other than those 
of $\partial \mathcal P$ appears twice in this union.
Moreover the two contributions to the second term have opposite signs.  (This is a consequence of 
Definition \ref{defn94} (2).)  Thus the sum of the second term becomes 
$[\partial_{v}Z,\partial\mathcal P,\partial_{v}\{\widehat{\mathcal U}_{\sigma^i_j}\},\frak s_{n}\vert_{\partial_{v}}]
$.
The proof of Proposition \ref{prop913} is complete.
\end{proof}

We next state the existence of transversal multivalued perturbation in the relative version.
\begin{prop}\label{pro914}
Any collared  multisection $\frak s$ (resp. multivalued perturbation $\{\frak s_n\}$) of the boundary of an outer collared $\mathcal P$ parametrized 
Kuranishi structure $\partial\{\widetriangle{\mathcal U}_{\sigma^m_j}^{\boxplus 1}\}$ extends 
to a collared multisection (resp. multivalued perturbation) on  a thickening of $\{\widetriangle{\mathcal U}_{\sigma^m_j}^{\boxplus 1}\}$.
\par
Transversality is preserved by this extension.
\end{prop}

Here collared  multisection on the boundary is an object which gives a collared multisection 
to each of $\partial_{h} \widehat{\mathcal U}_{\sigma^i_j}$, $\partial_{v} \widehat{\mathcal U}_{\sigma^i_j}$
such that they concides on the intersections (that is codimenion $\ge 2$ corner).\footnote{Here we say coincides in place of 
requiring appropriate corner compatible connection.  See Remark \ref{rem;kuracoincide}.}
The  notion of collared  multivalued perturbation on the boundary is defined in the same way.
\par
Proof of Proposition \ref{pro914} is given in Section \ref{subsec;proof914}.

The next is a Corollary to Propositions  \ref{prop913} and \ref{pro914}.

\begin{cor}
Suppose $\partial \mathcal P = \emptyset$ and $\{\widehat{\mathcal U}_{\sigma^m_j}\}$ is an oriented $\mathcal P$ 
parametrized Kuranishi structure without boundary of dimension $0$.
Then we can define its virtual fundamental cycle\footnote{We may call it the order counted with sign.} $\in \Q$. 
\end{cor}
\begin{proof}
Applying Proposition \ref{pro914} in the case $\partial \mathcal P = \emptyset$ 
we obtain a transversal collared multivalued perturbation $\{\frak s_n\}$ on a thickening of $\{\widehat{\mathcal U}_{\sigma^m_j}^{\boxplus 1}\}$.
We thus obtain 
$
[Z,\mathcal P,\{\widehat{\mathcal U}_{\sigma^i_j}\}^{\boxplus 1},\frak s_{n}] \in \Q.
$
If $\frak s'_{n}$ is other such choice of transversal collared multivalued perturbation 
then we can use Propositions \ref{prop913},  \ref{pro914} to show that
$$
[Z,\mathcal P,\{\widehat{\mathcal U}_{\sigma^i_j}\}^{\boxplus 1},\frak s_{n}] = [Z,\mathcal P,\{\widehat{\mathcal U}_{\sigma^i_j}\}^{\boxplus 1},\frak s'_{n}]. 
$$
for $n,n' > N$.  Here $N$ depends on $\frak s_{n}$ and $\frak s'_{n}$.
(See the proof of \cite[Proposition 14.8]{springer}.)
\par
Applying it to the case $\frak s'_{n} = \frak s_{n+1}$ we find that 
$$
[Z,\mathcal P,\{\widehat{\mathcal U}_{\sigma^i_j}\}^{\boxplus 1},\frak s_{n}] = [Z,\mathcal P,\{\widehat{\mathcal U}_{\sigma^i_j}\}^{\boxplus 1},\frak s_{n+1}]
$$
for $n \ge N_0$.  We fix $\frak s_{n}$.  Then the above two equality implies that for any $\frak s'_n$ 
$$
[Z,\mathcal P,\{\widehat{\mathcal U}_{\sigma^i_j}\}^{\boxplus 1},\frak s_{N_0}] = [Z,\mathcal P,\{\widehat{\mathcal U}_{\sigma^i_j}\}^{\boxplus 1},\frak s'_{m}]
$$
for $m \ge N''$ which depends on $\frak s'_n$.  
The well-defined number $[Z,\mathcal P,\{\widehat{\mathcal U}_{\sigma^i_j}\}^{\boxplus 1},\frak s_{N_0}] $ is one we look for.
\end{proof}

\section{Outer collaring of a Kuranishi structure parametrized by a simplicial complex}
\label{sec;outer}

In this section we define the outer collaring of a simplicial complex $\mathcal P$ which is cycle-like 
(or of a cycle-like pair $(\mathcal P,\partial\mathcal P)$), and of a Kuranishi structure parametrized by $\mathcal P$.
Roughly speaking, $\mathcal P^{\boxplus 1}$ is obtained by taking the outer collaring of each top dimensional simplex and gluing them. 
If an $(m-1)$-simplex $\varphi$ is a common face of two $m$-simplices $\sigma$, $\sigma'$, the outer collars of $\sigma$ and of $\sigma'$ 
both contain $\varphi \times [-1,0]$; we glue these two copies at their outer ends $\varphi \times \{-1\}$, so that the region over 
$\varphi$ becomes $\varphi \times [-1,1]$. The faces of higher codimension are treated in the same way.
We use the outer collaring of manifolds with corners and of Kuranishi structures in \cite[Section 17]{springer}.

\subsection{Outer collaring of a simplex}
\label{subsec;outersimplex}

Let $\sigma$ be a simplex of dimension $m$. We regard it as a manifold with corners. 
For a face $\tau$ of $\sigma$ we denote by $F(\tau,\sigma)$\glsadd{syF1f} the set of the facets (faces of codimension one) of $\sigma$ which contain $\tau$. 
We have $\# F(\tau,\sigma) = \dim\sigma - \dim\tau$, and $F(\tau',\sigma) \subseteq F(\tau,\sigma)$ if $\tau \subseteq \tau'$.

\begin{defn}\label{defn111}
We define the {\it outer collaring} $\sigma^{\boxplus 1}$\index{outer collaring} of $\sigma$ by\glsadd{syxboxplus1}
$$
\sigma^{\boxplus 1} = \left(\bigsqcup_{\tau} \tau \times [-1,0]^{F(\tau,\sigma)}\right)\Big/\sim,
$$
where $\tau$ runs over all the faces of $\sigma$ (including $\sigma$ itself, for which $[-1,0]^{\emptyset}$ is a point), 
and the equivalence relation $\sim$ is defined as follows. 
Let $\tau \subseteq \tau'$ be faces of $\sigma$, $x \in \tau$ and $s' = (s'_{\varphi})_{\varphi \in F(\tau',\sigma)} \in [-1,0]^{F(\tau',\sigma)}$. 
Then $(x,s') \in \tau'\times[-1,0]^{F(\tau',\sigma)}$ is equivalent to $(x,s) \in \tau\times[-1,0]^{F(\tau,\sigma)}$, where 
$s_{\varphi} = s'_{\varphi}$ for $\varphi \in F(\tau',\sigma)$ and $s_{\varphi} = 0$ for $\varphi \in F(\tau,\sigma)\setminus F(\tau',\sigma)$.
\end{defn}
We call $s_{\varphi}$ the {\it collar coordinate}\index{collar coordinate} in the direction of the facet $\varphi$. 
Near a point in the interior of a face $\tau$ of codimension $k$, $\sigma^{\boxplus 1}$ is modeled on $[-1,\infty)^k \times \R^{m-k}$, and 
$\sigma^{\boxplus 1}$ coincides with the outer collaring of the manifold with corners $\sigma$ in the sense of \cite[Section 17]{springer}. 
The subset $\sigma \times [-1,0]^{\emptyset} = \sigma$ is the {\it core} of $\sigma^{\boxplus 1}$\index{core}.

\subsection{Outer collaring of a cycle-like simplicial complex}
\label{subsec;outercomplex}

\begin{figure}[h]
\centering
\begin{tikzpicture}[scale=0.9]
\coordinate (T) at (0,0);
\coordinate (A) at (-3.4,0.1);
\coordinate (B) at (-1.6,-3.2);
\coordinate (C) at (2.4,-2.8);
\fill[gray!10] (T) -- (A) -- (B) -- cycle;
\fill[gray!20] (T) -- (B) -- (C) -- cycle;
\draw (T) -- (A); \draw (T) -- (B); \draw (T) -- (C);
\draw[gray] (A) -- (B) -- (C);
\fill (T) circle (2pt);
\node[above] at (T) {$\tau$};
\node[above] at ($(T)!0.5!(A)$) {$\psi$};
\node[left] at ($(T)!0.6!(B)$) {$\varphi$};
\node[right] at ($(T)!0.55!(C)$) {$\iota_{\sigma\sigma'}(\psi)$};
\node at (-1.7,-1.0) {$\sigma$};
\node at (0.3,-2.0) {$\sigma'$};
\end{tikzpicture}
\caption{The bijection $\iota_{\sigma\sigma'}$ (the case $m=2$, $\dim\tau = 0$).}
\label{fig11iota}
\end{figure}
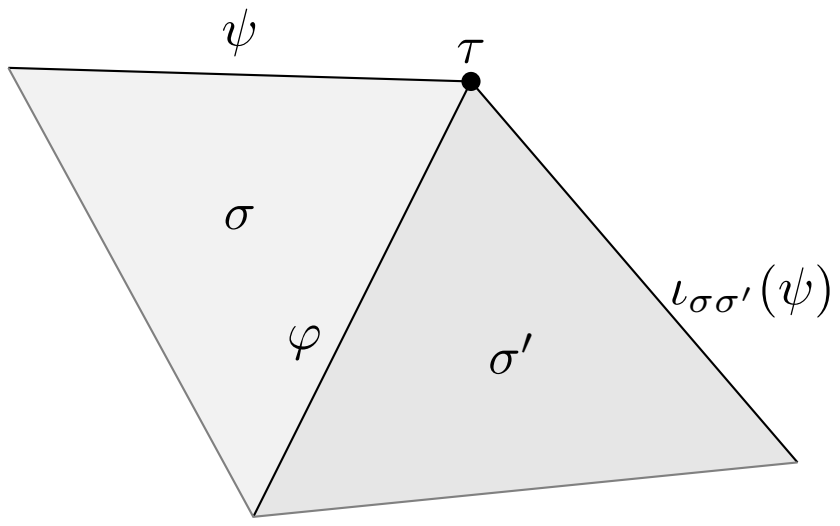

Let $(\mathcal P,\partial\mathcal P)$ be a cycle-like pair of dimension $m$ (Definition \ref{defn93}). 
(The case $\partial\mathcal P = \emptyset$ is included.) 
Let $\sigma$, $\sigma'$ be $m$-simplices of $\mathcal P$ such that $\varphi = \sigma \cap \sigma'$ is an $(m-1)$-simplex 
(which is not contained in $\partial\mathcal P$). 
Let $\tau$ be a face of $\varphi$. 
If $\psi \in F(\tau,\sigma)\setminus\{\varphi\}$, then $\psi\cap\varphi$ is a facet of $\varphi$ containing $\tau$. 
Since it is a face of $\sigma'$ of codimension $2$, it is contained in exactly two facets of $\sigma'$, namely $\varphi$ and one other facet, 
which we denote by $\iota_{\sigma\sigma'}(\psi)$. 
This defines a bijection
$$
\iota_{\sigma\sigma'} : F(\tau,\sigma)\setminus\{\varphi\} \to F(\tau,\sigma')\setminus\{\varphi\}, \qquad 
\iota_{\sigma\sigma'}(\psi)\cap\varphi = \psi\cap\varphi.
$$
See Figure \ref{fig11iota}.

\begin{figure}[h]
\centering
\begin{tikzpicture}[scale=0.85]
\fill[gray!15] (-0.5,0) -- (-4.5,0) -- (-2.5,-4) -- cycle;
\fill[gray!15] (0.5,0) -- (4.5,0) -- (-1.5,-4) -- cycle;
\draw (-0.5,0) -- (-4.5,0) -- (-2.5,-4) -- cycle;
\draw (0.5,0) -- (4.5,0) -- (-1.5,-4) -- cycle;
\draw (-4.5,0) -- (-4.5,0.8) -- (4.5,0.8) -- (4.5,0);
\draw (-0.5,0) -- (-0.1,0.8);
\draw (0.5,0) -- (0.9,0.8);
\draw[dashed] (0,0) -- (0.4,0.8);
\draw[dashed] (0,0) -- (-2,-4);
\node at (-2.6,-1.4) {$\sigma$};
\node at (1.4,-0.9) {$\sigma'$};
\node[above] at (-2.5,0) {\small $\psi$};
\node[above] at (2.7,0) {\small $\iota_{\sigma\sigma'}(\psi)$};
\draw[->] (2.6,1.6) node[above] {$s_{\psi} = -1$} -- (2.2,0.85);
\draw[->] (-3.2,-4.4) node[below] {$\varphi\times[-1,1]$} -- (-1.9,-3.4);
\end{tikzpicture}
\caption{The outer collaring $\mathcal P^{\boxplus 1}$ near $\tau$ (the case $m=2$, $\dim\tau = 0$). 
The shaded regions are the cores $\sigma$ and $\sigma'$. 
The dashed lines are the outer ends $\{s_{\varphi} = -1\}$ of the collars of $\sigma$ and $\sigma'$ in the direction of $\varphi$, 
along which they are glued.}
\label{fig11collar}
\end{figure}
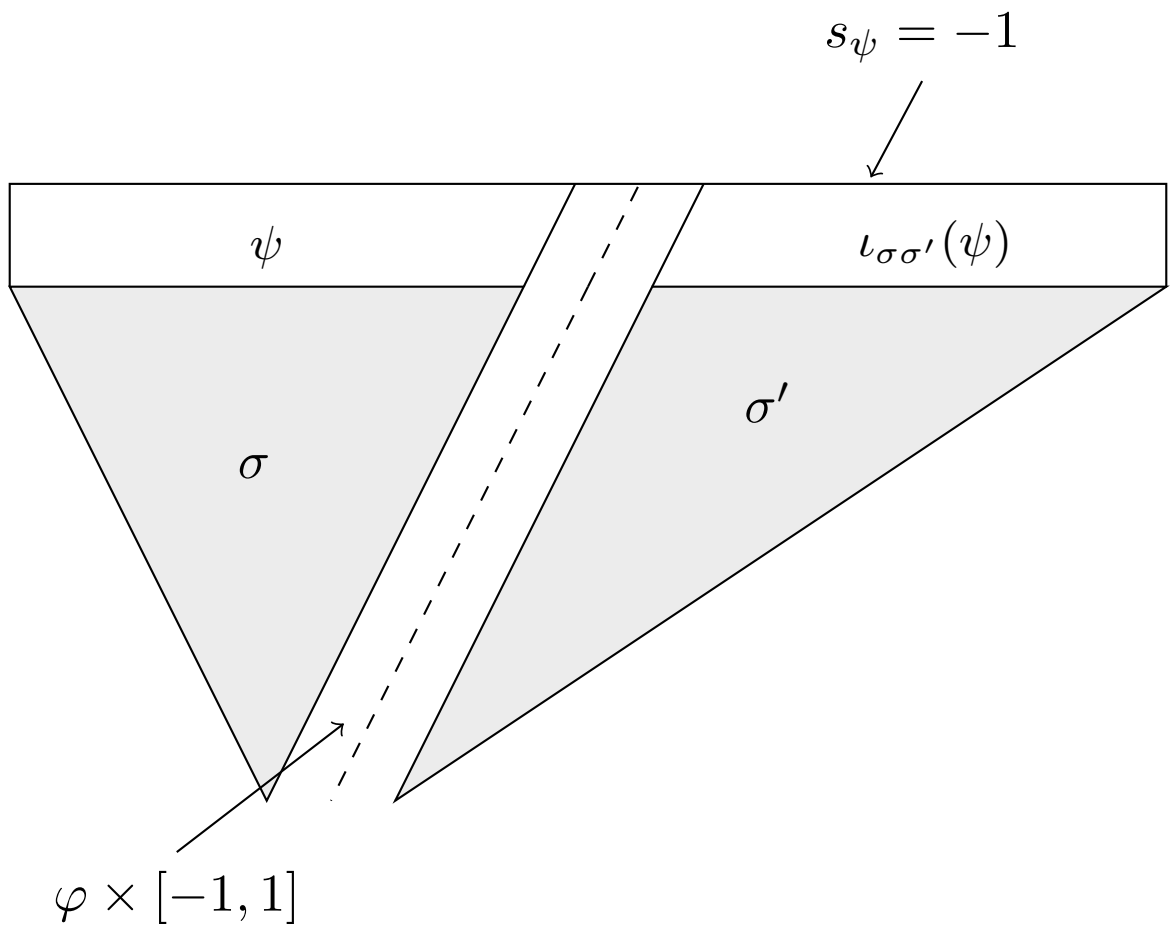

\begin{defn}\label{defn112}
We define the {\it outer collaring} $\mathcal P^{\boxplus 1}$ of $\mathcal P$ by
$$
\mathcal P^{\boxplus 1} = \left(\bigsqcup_{\sigma} \sigma^{\boxplus 1}\right)\Big/\approx,
$$
where $\sigma$ runs over all the $m$-simplices of $\mathcal P$, and $\approx$ is the equivalence relation generated by the following. 
Let $\sigma$, $\sigma'$, $\varphi = \sigma\cap\sigma'$ and $\tau \subseteq \varphi$ be as above. 
Then $(x,s) \in \tau\times[-1,0]^{F(\tau,\sigma)} \subset \sigma^{\boxplus 1}$ with $s_{\varphi} = -1$ is equivalent to 
$(x,s') \in \tau\times[-1,0]^{F(\tau,\sigma')} \subset \sigma^{\prime\boxplus 1}$ with $s'_{\varphi} = -1$ and 
$s'_{\iota_{\sigma\sigma'}(\psi)} = s_{\psi}$ for $\psi \in F(\tau,\sigma)\setminus\{\varphi\}$.
Since $\iota_{\sigma\sigma'}$ is characterized by $\iota_{\sigma\sigma'}(\psi)\cap\varphi = \psi\cap\varphi$, which does not depend on $\tau$, 
it is compatible with the inclusions $\tau \subseteq \tau'$ of faces of $\varphi$, so that $\approx$ is compatible with the equivalence relation $\sim$ of Definition \ref{defn111}.
\par
We put
$$
\aligned
\partial(\mathcal P^{\boxplus 1}) = \{[x,s] \mid\ & (x,s) \in \tau\times[-1,0]^{F(\tau,\sigma)} \text{ for some } \tau \subseteq \sigma, \\
& s_{\eta} = -1 \text{ for some } \eta \in F(\tau,\sigma) \text{ with } \eta \subseteq \partial\mathcal P\}.
\endaligned
$$
See Figure \ref{fig11collar}.
\end{defn}

\begin{lem}\label{lem113}
\begin{enumerate}
\item $\mathcal P^{\boxplus 1}$ is a compact Hausdorff space, and $\sigma^{\boxplus 1} \to \mathcal P^{\boxplus 1}$ is injective on the core $\sigma$. 
The cores of different $m$-simplices are disjoint, since the identifications in Definition \ref{defn112} are made only at the 
outer ends $\{s_{\varphi} = -1\}$ of the collars.
\item The map $c : \mathcal P^{\boxplus 1} \to \mathcal P$, $c([x,s]) = x$, is well-defined, continuous and surjective. 
For an $(m-1)$-simplex $\varphi \not\subseteq \partial\mathcal P$, $c^{-1}({\rm Int}\,\varphi)$ is identified with ${\rm Int}\,\varphi \times [-1,1]$, 
where $[-1,0]$ comes from $\sigma^{\boxplus 1}$ and $[0,1]$ from $\sigma^{\prime\boxplus 1}$ (with the coordinate reversed). 
More generally, for a simplex $\tau$ of codimension $k$ which is not contained in $\partial\mathcal P$, 
$c^{-1}({\rm Int}\,\tau) = {\rm Int}\,\tau \times C(\tau)$, where $C(\tau)$ is the $k$-dimensional cube complex obtained by gluing the cubes 
$[-1,0]^{F(\tau,\sigma)}$, $\sigma \supseteq \tau$, along the faces $\{s_{\varphi} = -1\}$ by the identifications above. 
\item If $\partial\mathcal P = \emptyset$, then $\partial(\mathcal P^{\boxplus 1}) = \emptyset$. 
In general, $\partial(\mathcal P^{\boxplus 1})$ is identified with the outer collaring $(\partial\mathcal P)^{\boxplus 1}$ of the cycle-like complex $\partial\mathcal P$, 
and a neighborhood of it in $\mathcal P^{\boxplus 1}$ is identified with $(\partial\mathcal P)^{\boxplus 1}\times[-1,-1+\epsilon)$.
\end{enumerate}
\end{lem}
\begin{proof}
(1) and (2) follow directly from the definition. For (2), note that each $\sigma \supseteq \tau$ contributes the cube $[-1,0]^{F(\tau,\sigma)}$, 
and each face $\{s_{\varphi} = -1\}$ of it with $\varphi \not\subseteq \partial\mathcal P$ is glued to the corresponding face of exactly one other cube, 
since $(\mathcal P,\partial\mathcal P)$ is cycle-like. 
(3) For an $(m-1)$-simplex $\varphi \subseteq \partial\mathcal P$, the collar coordinate $s_{\varphi}$ in the unique $m$-simplex containing $\varphi$ is not glued, 
and $\{s_{\varphi} = -1\}$ is a copy of $\varphi^{\boxplus 1}$, where the collar coordinate of $\varphi$ in the direction of its facet $\tau = \varphi\cap\psi$ 
is $s_{\psi}$. These copies are glued along their outer ends in the same way as in Definition \ref{defn112} applied to $\partial\mathcal P$.
\end{proof}

\begin{rem}\label{rem114}
$\mathcal P^{\boxplus 1}$ is not a simplicial complex, but a polyhedral complex whose cells are products of simplices and cubes, 
$\tau \times [-1,0]^{F(\tau,\sigma)}$. Each cell is a manifold with corners, and two cells intersect in a common face. 
Definitions \ref{defn91}, \ref{defn93}, \ref{defn94} and the results of Section \ref{sec;multipara} hold without change for such complexes, 
so we use them for $\mathcal P^{\boxplus 1}$. 
(Alternatively one may triangulate the cubes.) 
If $\mathcal P$ is oriented, $\mathcal P^{\boxplus 1}$ is oriented in the obvious way, and $(\mathcal P^{\boxplus 1},\partial(\mathcal P^{\boxplus 1}))$ is cycle-like 
in this generalized sense.
\end{rem}

\subsection{Outer collaring of a $\mathcal P$-parametrized Kuranishi structure}
\label{subsec;outerKura}

Let $\pi : Z \to \mathcal P$ and $\{\widehat{\mathcal U}_{\sigma}\}$ be a Kuranishi structure on $Z$ parametrized by $\mathcal P$ (Definition \ref{defn91}).
For each $m$-simplex $\sigma$, let $\widehat{\mathcal U}_{\sigma}^{\boxplus 1}$ be the outer collaring of the Kuranishi structure 
$\widehat{\mathcal U}_{\sigma}$ on $\pi^{-1}(\sigma)$ in the sense of \cite[Section 17]{springer}. 
It is a Kuranishi structure on $\pi^{-1}(\sigma)^{\boxplus 1}$, and $\pi$ extends to 
$\pi^{\boxplus 1} : \pi^{-1}(\sigma)^{\boxplus 1} \to \sigma^{\boxplus 1}$, which is the identity on the collar coordinates. 
Over $\tau \times [-1,0]^{F(\tau,\sigma)}$ it is the product of the restriction $\widehat{\mathcal U}_{\tau}$ of $\widehat{\mathcal U}_{\sigma}$ to 
$\pi^{-1}(\tau)$ with the trivial Kuranishi structure on $[-1,0]^{F(\tau,\sigma)}$.

\begin{defn}\label{defn115}
We define 
$$
Z^{\boxplus 1} = \left(\bigsqcup_{\sigma}\pi^{-1}(\sigma)^{\boxplus 1}\right)\Big/\approx, \qquad 
\pi^{\boxplus 1} : Z^{\boxplus 1} \to \mathcal P^{\boxplus 1},
$$
where the equivalence relation $\approx$ is defined by the same formula as in Definition \ref{defn112}, applied to the points of 
$\pi^{-1}(\tau)\times[-1,0]^{F(\tau,\sigma)}$. 
By Definition \ref{defn91} (3), the restrictions of $\widehat{\mathcal U}_{\sigma}$ and $\widehat{\mathcal U}_{\sigma'}$ to $\pi^{-1}(\tau)$ coincide 
(with $\widehat{\mathcal U}_{\tau}$; see Remark \ref{rem;kuracoincide}), so the Kuranishi structures $\widehat{\mathcal U}_{\sigma}^{\boxplus 1}$ are glued to a Kuranishi structure 
$\{\widehat{\mathcal U}^{\boxplus 1}\}$ on $Z^{\boxplus 1}$ parametrized by the polyhedral complex $\mathcal P^{\boxplus 1}$ (Remark \ref{rem114}). 
We call it the {\it outer collaring} of $\{\widehat{\mathcal U}_{\sigma}\}$.
Over $c^{-1}({\rm Int}\,\tau) = {\rm Int}\,\tau\times C(\tau)$ it is the product of $\widehat{\mathcal U}_{\tau}$ with the trivial Kuranishi structure on $C(\tau)$.
\par
The outer collaring of a good coordinate system, of a multisection, of a multivalued perturbation and of a CF-perturbation 
are defined in the same way. 
A $\mathcal P$-parametrized Kuranishi structure (resp. good coordinate system, multisection etc.) on $Z^{\boxplus 1}$ is said to be {\it collared}\index{collared} 
if, over each $\tau\times[-1,0]^{F(\tau,\sigma)}$, it is the product of its restriction to $\pi^{-1}(\tau)$ with the trivial structure on 
$[-1,0]^{F(\tau,\sigma)}$, in a neighborhood of the outer ends.
\end{defn}
\par
The boundary of $\{\widehat{\mathcal U}^{\boxplus 1}\}$ decomposes as in Section \ref{sec;multipara}: 
the vertical boundary is the part over $\partial(\mathcal P^{\boxplus 1}) \cong (\partial\mathcal P)^{\boxplus 1}$ (Lemma \ref{lem113} (3)), 
and the horizontal boundary is the outer collaring of the horizontal boundary of $\{\widehat{\mathcal U}_{\sigma}\}$. 
Note that the faces $\{s_{\varphi} = -1\}$ with $\varphi \not\subseteq \partial\mathcal P$ do not contribute to the boundary, since they are glued.
This is the reason why we can use Stokes' formula (Proposition \ref{prop913}) without cancellation arguments on the interior faces of $\mathcal P$ 
once the perturbations are collared.

\subsection{Proof of Proposition \ref{pro914}}
\label{subsec;proof914}

We prove Proposition \ref{pro914} by induction over the simplices of $\mathcal P$, using the corresponding result for 
Kuranishi structures with corners (the relative existence of collared transversal multisections and multivalued perturbations, 
\cite[Proposition 17.58]{springer}\footnote{In our situation, where the Kuranishi charts and the obstruction bundles are subsets of an ambient set 
(Remark \ref{rem;kuracoincide}), the proof is easier than that of \cite[Proposition 17.58]{springer}: the Kuranishi structures on the faces coincide 
rather than being only isomorphic, so we need not take care of the compatibility of the isomorphisms at the corners.}). 
We write $\{\widehat{\mathcal U}_{\sigma}\}$ for the given $\mathcal P$-parametrized Kuranishi structure on $Z$, and use the notation of 
Section \ref{subsec;outerKura}.
\par
{\it Step 1 (Reduction to the cores).} 
By Definition \ref{defn115}, over $c^{-1}({\rm Int}\,\tau) = {\rm Int}\,\tau\times C(\tau)$ the outer collaring $\{\widehat{\mathcal U}^{\boxplus 1}\}$ 
is the product of $\widehat{\mathcal U}_{\tau}$ with the trivial Kuranishi structure on the cube complex $C(\tau)$.
Therefore, to give a collared multisection on (a thickening of) $\{\widehat{\mathcal U}^{\boxplus 1}\}$ it suffices to give, for each simplex $\tau$ of $\mathcal P$, 
a multisection $\frak s_{\tau}$ on (a thickening of) the outer collaring $\widehat{\mathcal U}_{\tau}^{\boxplus 1}$ of the Kuranishi structure with corners 
$\widehat{\mathcal U}_{\tau}$ on $\pi^{-1}(\tau)$, which is collared, such that 
\begin{enumerate}
\item[(a)] for a face $\tau' \subset \tau$, the restriction of $\frak s_{\tau}$ to the part of the vertical boundary of $\widehat{\mathcal U}_{\tau}$ lying over $\tau'$ 
coincides with $\frak s_{\tau'}$, and 
\item[(b)] the restriction of $\frak s_{\tau}$ to the horizontal boundary $\partial_h\widehat{\mathcal U}_{\tau}$ coincides with the given multisection.
\end{enumerate}
In fact, we then define the multisection on $\tau\times[-1,0]^{F(\tau,\sigma)}$ as the pull-back of $\frak s_{\tau}$ by the projection to $\tau$. 
By (a), these are compatible with the identifications in Definitions \ref{defn111} and \ref{defn112}, 
since the identifications only change the collar coordinates, on which the multisection does not depend. 
The resulting multisection is collared by construction.
\par
{\it Step 2 (Induction).} 
We order the simplices of $\mathcal P$ so that the dimensions are non-decreasing, and construct $\frak s_{\tau}$ by induction. 
If $\tau \subseteq \partial\mathcal P$, then $\frak s_{\tau}$ is the restriction of the given multisection on the vertical boundary. 
Suppose $\tau \not\subseteq \partial\mathcal P$, and that $\frak s_{\tau'}$ are constructed for all proper faces $\tau'$ of $\tau$. 
The normalized boundary of $\widehat{\mathcal U}_{\tau}$ is the union of the vertical boundary 
(the part over $\partial\tau$, which is the union of the parts over the facets of $\tau$) and the horizontal boundary. 
On the vertical boundary we are given $\frak s_{\tau'}$ for the facets $\tau'$ of $\tau$, and on the horizontal boundary we are given the multisection 
by the assumption of Proposition \ref{pro914}. 
These coincide on the corners: on the intersection of the parts over two facets $\tau'_1,\tau'_2$ by (a) for $\tau'_1\cap\tau'_2$, 
and on the intersection with the horizontal boundary by (b) for $\tau'$ and the assumption that the given multisection on the boundary is consistent 
on the corners. Thus we obtain a collared multisection on the boundary of the outer collaring $\widehat{\mathcal U}_{\tau}^{\boxplus 1}$.
By the relative existence theorem for Kuranishi structures with corners (\cite[Section 17]{springer}), it extends to a collared multisection 
$\frak s_{\tau}$ on a thickening of $\widehat{\mathcal U}_{\tau}^{\boxplus 1}$, which is transversal if the given one on the boundary is transversal. 
The thickenings for different $\tau$ can be chosen compatibly, since the thickening is also constructed relative to the boundary.
This completes the induction.
\par
{\it Step 3 (Transversality).} 
If the given multisection on $\partial\{\widehat{\mathcal U}^{\boxplus 1}\}$ is transversal, then by Step 2 each $\frak s_{\tau}$ is transversal. 
The pull-back of a transversal multisection by the projection $\tau\times C(\tau) \to \tau$ is transversal (with respect to the product Kuranishi structure). 
Hence the multisection obtained in Step 1 is transversal. 
\par
The case of multivalued perturbations $\{\frak s_n\}$ is proved in the same way, by applying the above construction for each $n$; 
the convergence $\frak s_n \to s$ in the $C^1$ topology is preserved by the relative existence theorem and by the pull-back. 
The case of CF-perturbations is similar.
\qed

\begin{rem}\label{rem11pf}
Propositions \ref{prop98} and \ref{prop999} are proved by the same induction: 
one constructs a collared good coordinate system (resp. a compatible multisection) on the outer collaring of $\widehat{\mathcal U}_{\tau}$ 
for each simplex $\tau$, relative to those already constructed on the faces, using the corresponding results for Kuranishi structures 
with corners (\cite[Theorem 3.35, Proposition 6.32]{springer}), and then extends them to the collar regions $\tau\times C(\tau)$ as products.
\end{rem}

\section{Construction of Kuranishi structures, multisections and the $A_{n,K}$ structures}
\label{sec;Ank}

Let $\Gamma$ be a decorated ribbon tree and $\vec a$ a choice of basis elements as in Definition \ref{defn9MGamma}.
Since $G_{\kappa}$ and $P_a$ are smooth simplicial chains (with rational multiplicities), $\mathcal M(\Gamma;\vec a)$ is a union of fiber products 
indexed by the simplices of these chains. Thus it comes with a map 
$\pi : \mathcal M(\Gamma;\vec a) \to \mathcal P(\Gamma;\vec a)$ to the product $\mathcal P(\Gamma;\vec a)$ of the simplicial complexes underlying 
$G_{\kappa(e)}$, $P_{a_i}$, $P^{a_0}$. This is the situation of Section \ref{sec;multipara}. 
(A product of simplices is not a simplex, but it is a manifold with corners, and $\mathcal P(\Gamma;\vec a)$ is a polyhedral complex whose cells are products of simplices. 
As in Remark \ref{rem114}, the definitions and the results of Section \ref{sec;multipara} apply to such complexes without change; alternatively one may triangulate the products.)
Thus $\mathcal M(\Gamma;\vec a)$ carries a Kuranishi structure parametrized by $\mathcal P(\Gamma;\vec a)$ (Definition \ref{defn91}), 
rather than a Kuranishi structure with corners.
\par
Its (virtual) dimension is
$$
\begin{aligned}
\dim \mathcal M(\Gamma;\vec a) = {}& \sum_{v}\dim \mathcal M_{k(v)+1}(\beta(v)) + \sum_{e \in C^{\rm int}_1}(\dim G - 2n) \\
&+ \sum_{i}(\dim P_{a_i} - n) + (\dim P^{a_0} - n),
\end{aligned}
$$
where $\dim G = n + 1$ and the last two sums are over the exterior edges of d-type.
\par
We define the structure operations on $H(R;\Q)$, with respect to the basis $\{P_a\}$ on the diagonal components and the points on the 
switching components, by
\begin{equation}\label{form9mk}
\frak m_{k,\beta}(P_{a_1},\dots,P_{a_k}) = \sum_{a_0}\sum_{\Gamma} 
[\mathcal M(\Gamma;\vec a)]\, P_{a_0},
\end{equation}
where the sum is taken over the decorated ribbon trees $\Gamma$ with $\sum_v \beta(v) = \beta$, $k$ inputs, and 
$\dim\mathcal M(\Gamma;\vec a) = 0$, and $[\mathcal M(\Gamma;\vec a)] \in \Q$ is the virtual count defined in Section \ref{sec;multipara} 
using a transversal multivalued perturbation. (For the switching components the inputs and outputs are the corresponding points, in the same way, as in \cite[Section 2.2]{AFOOO}.)
We do not need the factor $1/\#{\rm Aut}(\Gamma)$ in (\ref{form9mk}): since the exterior vertices are enumerated and the ribbon structure is given, 
a decorated ribbon tree has no nontrivial automorphisms.
\par
We explain heuristically why (\ref{form9mk}) gives an $A_{\infty}$ structure. 
Consider the case $\dim\mathcal M(\Gamma;\vec a) = 1$. Its boundary consists of the following parts.
\begin{enumerate}
\item The boundary of the moduli spaces $\mathcal M_{k(v)+1}(\beta(v))$ by disk bubbling. Such a boundary component is identified with 
the fiber product of two moduli spaces along the diagonal $\Delta \subset \tilde L\times\tilde L$ (with respect to the evaluation maps at the two 
boundary marked points which are joined), that is, it is the part of $\mathcal M(\Gamma';\vec a)$ 
for a tree $\Gamma'$ obtained by splitting $v$ into two vertices joined by a new interior edge, in which $G$ is replaced by $\Delta$.
\item The boundary of the chain $G$, which is $\partial G = \Delta - \Pi$. The $\Delta$ part cancels with (1). 
The $\Pi = \sum_a P^a\times P_a$ part corresponds to cutting $\Gamma$ at the edge $e$ into two trees, and gives the terms 
$\frak m(\dots,\frak m(\dots),\dots)$ of the $A_{\infty}$ relation.
\item The boundaries of the cycles $P_a$, $P^a$, which are empty.
\end{enumerate}
Therefore Proposition \ref{prop913} (Stokes' formula for $\mathcal P$-parametrized Kuranishi structures) gives the $A_{\infty}$ relation, 
provided that the multivalued perturbations are chosen compatibly at the boundaries. 
The symmetry $\tau(G) = G$ and the symmetry of $\Pi$ are used to obtain cyclic symmetry.
The details, including the construction of compatible perturbations, are given in the rest of this section.

\subsection{Kuranishi structures on $\mathcal M(\Gamma;\vec a)$}
\label{subsec;12kura}

We start with Kuranishi structures on the moduli spaces $\mathcal M_{k+1}(\beta)$ of Section \ref{sec;moduli} with the following properties, 
which are constructed in \cite{fukaya:cyc}, \cite{AFOOO} (see also \cite{fooo09}, \cite{springer}).
\begin{enumerate}
\item They are compatible with the description of the boundary of $\mathcal M_{k+1}(\beta)$ as the union of fiber products 
$\mathcal M_{k_1+1}(\beta_1)\,{}_{{\rm ev}_0}\times_{{\rm ev}_i}\mathcal M_{k_2+1}(\beta_2)$ along the diagonal 
(or along the self-intersection points).
\item They are invariant under the cyclic permutation of the boundary marked points $(z_0,\dots,z_k)$.
\end{enumerate}
We do not need that the evaluation maps are weakly submersive. Instead we use the following construction of the fiber product with a 
smooth simplicial chain. Let $\mathcal U = (U,\mathcal E,\Gamma_{\mathcal U},s,\psi)$ be a Kuranishi chart of $\mathcal M_{k+1}(\beta)$, 
where $\Gamma_{\mathcal U}$ is the isotropy group, 
and ${\rm ev} = ({\rm ev}_{i_1},\dots,{\rm ev}_{i_\ell}) : U \to Y = \tilde L^{\ell}$ the evaluation map at some of the boundary marked points 
($\ell = 1$ for the fiber product with the cycles $P_a$, and $\ell = 2$ for the fiber product with the chain $G$ on $\tilde L\times\tilde L$). 
Let $f : \delta \to Y$ be one of the smooth simplices of which the chain $P_a$ or $G$ consists. 
We take a Riemannian metric on $Y$ and put
$$
\mathcal U\times_Y\delta = \big(U\times\delta',\ \mathcal E\oplus{\rm ev}^*TY,\ \Gamma_{\mathcal U},\ (s, \exp^{-1}_{{\rm ev}(x)}f(y))\big),
$$
where $(x,y) \in U\times\delta'$, that is, $x \in U$ and $y \in \delta'$, and $\delta' \subseteq \delta$ is the open subset where $d({\rm ev}(x),f(y))$ is smaller than the injectivity radius 
(more precisely, $U\times\delta'$ is the open subset of $U\times\delta$ of such pairs $(x,y)$). 
Its zero set is the fiber product of the zero set of $s$ with $\delta$, and it is a Kuranishi chart with corners (the corners of $\delta$ being 
part of the corners), without any transversality assumption on ${\rm ev}$ and $f$. 
The coordinate changes are induced in an obvious way.
\par
Applying this construction to the fiber product in Definition \ref{defn9MGamma}, simplex by simplex of the chains $G_{\kappa(e)}$, $P_{a_i}$, $P^{a_0}$, 
we obtain a Kuranishi structure on $\mathcal M(\Gamma;\vec a)$ parametrized by the polyhedral complex $\mathcal P(\Gamma;\vec a)$ 
(product of the simplicial complexes underlying the chains) in the sense of Definition \ref{defn91}. 
Condition (3) of Definition \ref{defn91} holds since the construction is local in $\mathcal P(\Gamma;\vec a)$. 
It is oriented when the chains are oriented (Definition \ref{defn94}). 
Its dimension is given by the formula above.
The orientations are fixed in Section \ref{subsec;21orient}, following \cite{AFOOO}.

\subsection{The diagonal faces and the boundary}
\label{subsec;12glue}

We fix $k$, $\beta$ and $\vec a = (a_0,\dots,a_k)$, and consider the formal sum 
$$
\mathcal M(k,\beta;\vec a) = \sum_{\Gamma}\mathcal M(\Gamma;\vec a)
$$
over the decorated ribbon trees $\Gamma$ with $k+1$ exterior vertices and $\sum_v\beta(v) = \beta$. 
\par
{\it The collared chain $G$.} 
The cycles $\Delta$ and $\Pi$ intersect as subsets of $\tilde L\times\tilde L$ (for example ${\rm pt}\times\tilde L$ meets $\Delta$), and in a simplicial chain $G$ with 
$\partial G = \Delta - \Pi$ the two faces $\Delta$ and $\Pi$ may share faces of codimension two. 
We replace $G$ by its outer collaring $G^{\boxplus 1}$ (Section \ref{sec;outer}), which is $G$ together with the collars $\Delta\times[0,1]$ and $\Pi\times[0,1]$ 
mapped to $\tilde L\times\tilde L$ by the projections. Then $\partial G^{\boxplus 1} = \Delta - \Pi$, $\tau_*G^{\boxplus 1} = G^{\boxplus 1}$, and the faces 
$\Delta$ and $\Pi$ of $G^{\boxplus 1}$ are disjoint. From now on we write $G$ for $G^{\boxplus 1}$. 
\par
{\it The faces of $\mathcal M(\Gamma;\vec a)$.} 
The codimension one boundary of $\mathcal M(\Gamma;\vec a)$ consists of the following parts.
\begin{enumerate}
\item[(D1)] The horizontal boundary where the disk at an interior vertex $v$ splits into two disks at a diagonal point (property (1) in Section \ref{subsec;12kura}). 
\item[(D2)] The vertical boundary over the face $\Delta$ of the chain $G$ at an interior edge $e$.
\item[(B1)] The vertical boundary over the face $\Pi$ of the chain $G$ at an interior edge $e$.
\item[(B2)] The horizontal boundary where a disk splits at a switching point.
\end{enumerate}
(The vertical boundaries over the interior faces of the triangulations of the chains cancel, since the parameter spaces are cycle-like; 
the cycles $P_a$, $P^a$ have no boundary.) 
\par
Let $\Gamma'$ be obtained from $\Gamma$ by splitting an interior vertex $v$ into two vertices $v_1, v_2$ joined by a new interior edge $e$, 
with $\beta(v) = \beta(v_1) + \beta(v_2)$. Then the part of (D1) for $\mathcal M(\Gamma;\vec a)$ corresponding to this splitting and the part of (D2) for 
$\mathcal M(\Gamma';\vec a)$ at $e$ are the same space
$$
F(\Gamma',e) = \mathcal M(\Gamma'_1)\times_{\Delta}\mathcal M(\Gamma'_2),
$$
the fiber product along the diagonal at $e$, where $\Gamma'_1$, $\Gamma'_2$ are the two pieces of $\Gamma'$ cut at $e$ (with the evaluation maps at $e$ instead of 
the chains). They carry two Kuranishi structures: 
the one as the boundary of $\mathcal M(\Gamma;\vec a)$, with the charts $\mathcal U_1\times\mathcal U_2$, obstruction bundle $\mathcal E_1\oplus\mathcal E_2\oplus{\rm ev}^*T\tilde L$ 
and the section $(s_1,s_2,\exp^{-1}_{{\rm ev}_{e,{\rm s}}(x_1)}{\rm ev}_{e,{\rm t}}(x_2))$; and the one as the vertical boundary of $\mathcal M(\Gamma';\vec a)$, given by the 
charts $\mathcal U\times_Y\delta$ of Section \ref{subsec;12kura}, where $\delta$ runs over the simplices of the face $\Delta$ of $G$; 
they have the additional coordinate $y \in \Delta \cong \tilde L$ and the additional 
obstruction bundle $T\tilde L$, with the section $\exp^{-1}_{{\rm ev}_{e,{\rm s}}(x_1)}y$. 
The latter is obtained from the former by adding the factor $(y,T\tilde L)$ with the section $\exp^{-1}_{{\rm ev}_{e,{\rm s}}(x_1)}y$.
Therefore a multisection of the former canonically induces a multisection of the latter: we use the given multisection on the factors of the former and 
the zero perturbation on the additional factor, that is, the section $\exp^{-1}_{{\rm ev}_{e,{\rm s}}(x_1)}y$ itself. 
The zero sets of the two multisections are identified, and the identification reverses the orientations.
This is the same as in \cite[Section 8.9, pp.~732--733]{fooo092}: there the stratum (8.9.3) appears both as a part of the boundary of the moduli space where the disk splits (by \cite[Proposition 8.5.1]{fooo092}) and as a part of the boundary of the moduli space in which the chain (8.9.2), obtained from the moduli space of the split-off disk, is inserted, and it is shown there that the two orientations are opposite.
\par
We do {\it not} glue $\mathcal M(\Gamma;\vec a)$ and $\mathcal M(\Gamma';\vec a)$ along $F(\Gamma',e)$: the former has no parameter corresponding to $y$, so the union 
is not a Kuranishi structure parametrized by a polyhedral complex in the sense of Definition \ref{defn91}. 
Instead, we choose the multisections so that the one on $F(\Gamma',e)$ as the vertical boundary of $\mathcal M(\Gamma';\vec a)$ is induced in the above way 
from the one on $F(\Gamma',e)$ as the boundary of $\mathcal M(\Gamma;\vec a)$ (Section \ref{sec;kuramulti}). 
Then the contributions of (D1) and (D2) to Stokes' formula (Proposition \ref{prop913}) cancel.
\par
{\it Corners.} The codimension two corners of the spaces $\mathcal M(\Gamma;\vec a)$ are of the following types.
\begin{enumerate}
\item[(a)] Two faces of type (D1) or (D2). A corner of this type is a space 
$\mathcal M(\Gamma''_1)\times_{\Delta}\mathcal M(\Gamma''_2)\times_{\Delta}\mathcal M(\Gamma''_3)$, where $\Gamma''$ has two interior edges $e, e'$ and $\Gamma''_i$ 
are the pieces cut at $e$ and $e'$. It appears in the four spaces obtained from $\Gamma''$ by contracting none, one or both of $e, e'$, as a corner of type 
(D2)(D2), (D1)(D2) (twice) and (D1)(D1), respectively. 
This includes the case when an interior vertex $w$ with $\beta(w) = 0$ is contracted, which corresponds to the collision of two boundary marked points 
(the bubbling of a constant disk with three special points).
\item[(b)] A face of type (B1) or (B2) and another face. Such a corner is a face of a direct product appearing in (B1) or (B2): 
the product of a face of one factor and the other factor, or a triple product. 
\end{enumerate}
There are no corners where the faces $\Delta$ and $\Pi$ of the same chain $G$ meet, since they are disjoint after the collaring. 
\par
Summing over $\Gamma$, the remaining boundary consists of (B1) and (B2):
\begin{enumerate}
\item[(B1)] Since $\Pi = \sum_a P^a\times P_a$, this part is the disjoint union of 
$$
\mathcal M(k_1,\beta_1;(a_0,\dots,a_{i},b,a_{i+k_2+1},\dots,a_k)) \times \mathcal M(k_2,\beta_2;(b',a_{i+1},\dots,a_{i+k_2}))
$$
with $b, b'$ running over the basis, weighted by the coefficients of $\Pi$. Note that this is a {\it direct product}, not a fiber product.
\item[(B2)] This is again a direct product, since the evaluation maps at switching points are constant.
\end{enumerate}

\subsection{Inductive construction of multisections}
\label{sec;kuramulti}

We construct transversal multivalued perturbations on the spaces $\mathcal M(\Gamma;\vec a)$ by induction on $(\beta,k)$, 
ordered by the energy $\omega(\beta)$ and then by $k$, and, for fixed $(\beta,k)$, by downward induction on the 
codimension of the strata.
\par
Suppose that the perturbations are constructed on all the spaces $\mathcal M(\Gamma';\vec a')$ with smaller $(\omega,k)$. 
\begin{enumerate}
\item On the faces (B1), (B2) of the spaces with $(\omega(\beta),k)$, which are direct products of spaces with smaller $(\omega,k)$, we take the product of the 
perturbations already constructed. Since the product of transversal multivalued perturbations is transversal, this is transversal, and it is consistent 
at the corners of type (b), since the corners are triple products and the product is associative.
\item On the spaces $F(\Gamma',e)$ and on the corners of type (a) we choose transversal multivalued perturbations by downward induction on the codimension: 
a corner of codimension $c$ is a fiber product along the diagonal at $c$ edges, and its boundary consists of corners of higher codimension and of faces of 
type (b), on which the perturbations are already chosen. We extend them by the relative version of the existence theorem (\cite{springer}). 
Here we do not require that the perturbation on $F(\Gamma',e)$ is a product of perturbations of the factors; this is why the fiber product along the diagonal 
causes no transversality problem. 
On $F(\Gamma',e)$ as a face of $\mathcal M(\Gamma';\vec a)$ we use the perturbation canonically induced from the one on $F(\Gamma',e)$ as a face of 
$\mathcal M(\Gamma;\vec a)$, by the zero perturbation on the additional factor $(y,T\tilde L)$ (Section \ref{subsec;12glue}). 
\item The perturbations in (1), (2) agree on the intersections of the faces. By Proposition \ref{pro914} (applied to the outer collaring), they extend to 
transversal collared multivalued perturbations on the spaces $\mathcal M(\Gamma;\vec a)$.
\end{enumerate}
This completes the induction.
\par
We emphasize the point which makes the construction work over $\Q$. In the de Rham approach (\cite{fukaya:cyc}, \cite{AFOOO}) the boundary of a 
moduli space is a fiber product, and one needs CF-perturbations and integration along the fiber to make the perturbations compatible with fiber products. 
In our construction the fiber products along the diagonal appear only as the faces $F(\Gamma',e)$, which are shared by two spaces whose contributions cancel, 
so that the perturbations on them can be chosen freely; the remaining boundaries are direct products because $\Pi$ is a sum of products of cycles. 
Thus multivalued perturbations (multisections), whose zero sets are counted with rational weights, suffice.
\par
We now define $\frak m_{k,\beta}$ by (\ref{form9mk}), where $[\mathcal M(k,\beta;\vec a)] = \sum_\Gamma[\mathcal M(\Gamma;\vec a)] \in \Q$ is the sum of the virtual counts 
of the zero dimensional spaces (Lemma-Definition in Section \ref{sec;multipara}). 
For the one dimensional spaces, Proposition \ref{prop913} applied to each $\mathcal M(\Gamma;\vec a)$ and summed over $\Gamma$ gives
$$
\sum[\text{(D1)}] + \sum[\text{(D2)}] + \sum[\text{(B1)}] + \sum[\text{(B2)}] = 0.
$$
The first two sums cancel by (2) and the orientations, and we obtain
$$
\sum[\text{(B1)}] + \sum[\text{(B2)}] = 0,
$$
which is the $A_{\infty}$ relation for the coefficient of $T^{\omega(\beta)}$ and $k$ inputs. 
Note that $\frak m_{1,0} = 0$, since there is no stable tree with $\beta = 0$ and $k = 1$; thus the structure is a canonical model.

\subsection{Cyclic symmetry}
\label{subsec;12cyclic}

By the definition of $P^{a_0}$, we have
$$
\langle\frak m_{k,\beta}(P_{a_1},\dots,P_{a_k}),P_{a_0}\rangle = [\mathcal M(k,\beta;\vec a)_{0}],
$$
where $\mathcal M(k,\beta;\vec a)_0$ is defined in the same way as $\mathcal M(k,\beta;\vec a)$ except that we use $P_{a_0}$ (instead of $P^{a_0}$) 
at the root. In this description all the exterior vertices play the same role. 
The cyclic group $\Z_{k+1}$ acts on the set of decorated ribbon trees by rotating the exterior vertices, and the corresponding moduli spaces are 
identified: the Kuranishi structures on $\mathcal M_{k(v)+1}(\beta(v))$ are invariant under the cyclic permutation of the marked points, 
and the change of the orientation of the edges (which changes the root) does not affect the fiber products since $\tau(G) = G$ and $\tau_*\Pi = \Pi$.
\par
We choose the multivalued perturbations in the induction above, including those on the faces $F(\Gamma',e)$ and their corners, to be $\Z_{k+1}$-invariant. This is possible since the space of 
multivalued perturbations is closed under averaging over a finite group, and the boundary data (B1), (B2) are invariant by the induction hypothesis. 
Then the virtual counts are invariant under the cyclic permutation, which gives the cyclic symmetry of Definition \ref{defn132} (2) 
(with the signs coming from the orientations).
(The signs follow from the de Rham case; see Section \ref{subsec;21orient}.)

\subsection{$A_{n,K}$ structures and the $A_{\infty}$ structure}
\label{subsec;12AnK}

The construction above involves infinitely many moduli spaces, and hence choices at infinitely many steps. 
As in \cite{fooo092} we therefore construct truncated structures first, and then take a limit. 
We summarize this algebraic part here; the precise definitions and the proofs are given in Section \ref{sec;homologicalalgebra}.
\par
Let $\mathcal G = \{\lambda_0 = 0 < \lambda_1 < \lambda_2 < \cdots\}$\glsadd{syG5g}\glsadd{syL8lambdai} be the discrete submonoid of $\R_{\ge 0}$ generated by the energies $\omega(\beta)$ 
of the moduli spaces which appear, and write $\frak m_{k,i}$ for the sum of $T^{\lambda_i}\frak m_{k,\beta}$ over $\beta$ with $\omega(\beta) = \lambda_i$. 
Let $\lambda_* = \lambda_1$ be the smallest positive energy.\glsadd{syL8lambdastar} For $n,K \in \Z_{\ge 0}$ we consider the finite set\glsadd{syI1ink}
$$
I_{n,K} = \left\{(i,k) \in \Z_{\ge 0}^2 \,\Big\vert\, i \le K,\ k \le n + \left\lfloor\frac{\lambda_K - \lambda_i}{\lambda_*}\right\rfloor\right\} \setminus \{(0,0),(0,1)\}.
$$
Here $\lfloor x\rfloor$\glsadd{syZ0floor} denotes the largest integer which is not greater than $x$.
Roughly speaking, $(i,k) \in I_{n,K}$ means that the energy is at most $\lambda_K$ and the number of inputs is at most $n$, where we allow more inputs 
for smaller energy. An {\it $A_{n,K}$ structure} is a family\index{A_{n,K}@$A_{n,K}$ structure} of operations $\frak m_{k,i}$, $(i,k) \in I_{n,K}$, which satisfies those $A_{\infty}$ relations 
that involve only these operations. 
The set $I_{n,K}$ is chosen so that the $A_{\infty}$ relation for $(i,k) \in I_{n,K}$ involves only operations with indices in $I_{n,K}$ 
(the extra inputs allowed for smaller energy are needed because of the operations $\frak m_{0,i}$ with no inputs). 
Correspondingly, the boundary of a moduli space $\mathcal M(k,\beta;\vec a)$ with $(i,k) \in I_{n,K}$ and $\omega(\beta) = \lambda_i$ involves only moduli 
spaces of the same kind. 
\par
Therefore, for each $(n,K)$, only finitely many moduli spaces are needed, the construction above involves only finitely many choices, 
and we obtain a cyclic $\mathcal G$-gapped $A_{n,K}$ structure $\frak m^{(n,K)}$ on $H(R;\Q)$, defined over $\Q$. 
(This structure is not strictly unital in general; it is made strictly unital in Section \ref{sec;unit}, by a unipotent cyclic isomorphism defined over $\Q$.)
\par
The structure $\frak m^{(n,K)}$ depends on the choices (Kuranishi structures, the chain $G$, the cycles $P_a$, and the multivalued perturbations). 
If we take two choices, or if we compare the restriction of $\frak m^{(n',K')}$ to $I_{n,K}$ with $\frak m^{(n,K)}$ for $n \le n'$, $K \le K'$, 
the parametrized version of the above construction over $[0,1]$ (Section \ref{sec;Ainfty}) gives a cyclic, unital, unipotent $A_{n,K}$ isomorphism between them. 
Equivalently, they are {\it pseudo-isotopic}, that is, they are connected by a cyclic family of $A_{n,K}$ structures depending on a parameter $t \in [0,1]$. 
Here we use families which are {\it polynomial} in $t$, rather than smooth families as in \cite{fooo092}, \cite{fukaya:cyc}; 
this is what makes it possible to work over $\Q$, since the integration of polynomials with rational coefficients gives polynomials with rational coefficients. 
Finally, from a sequence of $A_{n,K}$ structures with $n, K \to \infty$ and pseudo-isotopies between the consecutive ones, 
the homotopy inductive limit of \cite{fooo092}, whose\index{homotopy inductive limit} cyclic and rational version is proved in Section \ref{sec;homologicalalgebra}, 
produces a cyclic, unital, $\mathcal G$-gapped filtered $A_{\infty}$ structure on $H(R;\Q)$, well-defined up to pseudo-isotopy.
\par
Finally, the bounding cochains $b$ defined over $\F$ deform this structure to the structure operations of Theorem \ref{thm11} by Lemma \ref{lem23}, 
which also gives the Galois symmetry (Theorem \ref{thm11} (8)(9)). 
Note that the construction in this section does not involve the Galois group: all the moduli spaces and perturbations are defined over $\Q$, 
and the Galois action appears only through the bounding cochains.

\subsection{Local coefficients}
\label{subsec;12local}

So far the objects $(L,b)$ and $(L,b')$ with the same Lagrangian submanifold $L$ were assumed to have the same degree one part modulo $\Lambda_+$ 
(and $2\pi\sqrt{-1}H^1(\tilde L;\Z)$), so that the arcs of the boundary of a disk carry the same local system (Lemma \ref{lem23}). 
We now remove this assumption.
\par
{\it The morphism spaces.} 
For an object $c = (L,b)$ let $\mathcal L_c$ be the flat $\F$-line bundle on $\tilde L$ with holonomy $\rho_b$ (proof of Lemma \ref{lem23}). 
For two objects $c = (L,b)$, $c' = (L,b')$ with the same $L$, we put 
$\mathcal L_{cc'} = {\rm Hom}(\mathcal L_c,\mathcal L_{c'})$, a flat $\F$-line bundle on $\tilde L$, and define the diagonal part of the morphism space by 
the cohomology with local coefficients $H^*(\tilde L;\mathcal L_{cc'})\otimes_{\F}\Lambda^{\F}_0$. 
For a switching point $q$, with preimages $q^1 \ne q^2$ in $\tilde L$, the corresponding part of the morphism space is the one dimensional $\F$-vector space 
${\rm Hom}(\mathcal L_c\vert_{q^1},\mathcal L_{c'}\vert_{q^2})$ (tensored with $\Lambda^{\F}_0$). We fix its basis $f_q = f^{cc'}_q$, 
and identify it with $\F$ by $f_q$. 
This is the module of morphisms in Theorem \ref{thm11} (2). 
Since $\mathcal L_{cc}$ is trivial, $H^*(\tilde L;\mathcal L_{cc}) = H^*(\tilde L;\F)$ contains the unit ${\bf e}_c$. 
Poincar\'e duality gives a perfect pairing $H^*(\tilde L;\mathcal L_{cc'})\otimes H^*(\tilde L;\mathcal L_{c'c}) \to \F$, since $\mathcal L_{cc'}\otimes\mathcal L_{c'c} = \F$.
\par
{\it The construction.} 
We use the objects as the labels of the boundary regions of the decorated ribbon trees (in place of the components $\kappa$ in Definition \ref{decribbon}); 
an edge of d-type separates two regions labeled by objects $c, c'$ with the same $L$, and we put $\kappa(e) = (c,c')$. 
For each such pair we choose the following data over $\F$: smooth simplicial chains with coefficients in $\mathcal L_{cc'}$ representing a basis $P^{cc'}_a$ of 
$H(\tilde L;\mathcal L_{cc'})$, the dual basis $P_{c'c}^a$ with coefficients in $\mathcal L_{c'c}$, the element $\Pi_{cc'} = \sum_a P^a_{c'c}\times P^{cc'}_a$, 
and a chain $G_{cc'}$ on $\tilde L\times\tilde L$ with coefficients in $\mathcal L_{c'c}\boxtimes\mathcal L_{cc'}$ such that 
$\partial G_{cc'} = \Delta_{cc'} - \Pi_{cc'}$, where $\Delta_{cc'}$ is the diagonal with the canonical coefficient ${\rm id} \in \mathcal L_{c'c}\otimes\mathcal L_{cc'} = \F$, 
and $\tau_*G_{cc'} = G_{c'c}$. Such chains exist since we work over the field $\F$ (there is no torsion problem as in Section \ref{sec;moduli}). 
We take the outer collaring as in Section \ref{subsec;12glue}. 
\par
The moduli spaces $\mathcal M_{k+1}(\beta)$, their Kuranishi structures and the multivalued perturbations are the same as before: they do not depend on the labels. 
Only the counts change. For a zero point of the perturbation on $\mathcal M(\Gamma;\vec a)$, the boundary of each disk consists of arcs in the labeled regions and 
corners on the chains; we compose the coefficients of the chains at the corners with the parallel transports of $\mathcal L_c$ along the arcs in the region labeled $c$. 
Going around all the disks of the tree, this gives an element of $\F$, which we multiply to the weight of the zero point. 
Since the local systems are flat and the coefficients of the chains are locally constant, this factor is locally constant on the parameter spaces; 
hence the arguments of Sections \ref{sec;Ank}--\ref{sec;selfglue} apply without change, and give a cyclic $\mathcal G$-gapped filtered $A_{\infty}$ category over $\Lambda^{\F}_0$ 
whose objects are the labels and whose morphism spaces are as above. 
The counts of Section \ref{subsec;16general} are now finite sums of products of rational probabilities and elements of $\F$, hence they lie in $\F$. 
\par
{\it The Galois action.} 
For $\sigma \in Gal(\F/\Q)$ we have $\mathcal L_{c^{\sigma}} = \sigma(\mathcal L_c)$, where $c^{\sigma} = (L,b^{\sigma})$, and we choose the bases so that $f^{c^{\sigma}c'^{\sigma}}_q = \sigma(f^{cc'}_q)$. 
We choose the chains so that $P^{c^{\sigma}c'^{\sigma}}_a = \sigma(P^{cc'}_a)$ and $G_{c^{\sigma}c'^{\sigma}} = \sigma(G_{cc'})$: we choose them for a representative of each 
$Gal(\F/\Q)$-orbit of pairs and transport them by $\sigma$; if the stabilizer of a pair is nontrivial, we replace the chains by their average over the stabilizer, which preserves the conditions 
$\partial G_{cc'} = \Delta_{cc'} - \Pi_{cc'}$ and $\tau_*G_{cc'} = G_{c'c}$ since they are affine. 
Since the moduli spaces and the perturbations are defined over $\Q$, the resulting category is $Gal(\F/\Q)$-equivariant in the sense of Theorem \ref{thm11} (8)(9). 
Note that, unlike the rest of the construction, this category is defined over $\F$ and not over $\Q$; this is all that Theorem \ref{thm11} requires.
\par
{\it Unitality.} 
This paragraph uses the strictification of Section \ref{sec;unit} (Theorem \ref{thm;unitstrict} and Corollary \ref{cor;unit}), which is proved later; the reader may skip it at the first reading.
Consider the full subcategory with one object $c$. All the boundary arcs carry $\mathcal L_c$, the chains are the rational chains of Section \ref{sec;moduli}, and 
the factor above is the holonomy $\rho_b(\partial\beta)$. Hence ${\rm End}(c)$ is obtained from the structure $\frak m$ of Section \ref{sec;Ank} (on the diagonal component) 
by the substitution $T^{\omega(\beta)} \mapsto \rho_b(\partial\beta)T^{\omega(\beta)}$. 
The strictification of Section \ref{sec;unit} is compatible with the decomposition according to $\beta$ (Section \ref{subsec;unitvanish}), so it commutes with this substitution, 
and ${\rm End}(c)$ becomes strictly unital by the substituted isomorphism. 
For the whole category, the obstructions in the induction of Theorem \ref{thm;unitstrict} are the forms with all the inputs equal to ${\bf e}_c$ 
(Lemma \ref{lem;unitnormal}, applied to the augmentation over $\bigoplus_c\F{\bf e}_c$). In such a form all the boundary regions are labeled by $c$, so it involves only ${\rm End}(c)$, 
which is already strictly unital; we take the corrections $\mathbb H$ to vanish on ${\rm End}(c)$. 
Indeed, $\mathbb H$ is obtained by the contracting homotopy in the proof of Lemma \ref{lem;unitnormal}, which is defined by inserting ${\bf e}_c$ and by $\frak m_{2,0}$; 
since the restriction of the form to ${\rm End}(c)$ is already normalized, $\mathbb H$ vanishes on ${\rm End}(c)$. 
Therefore the induction is unobstructed, and the category can be made cyclic and strictly unital over $\F$, $Gal(\F/\Q)$-equivariantly. 
The same argument applies to the pseudo-isotopies (Corollary \ref{cor;unit} (2)).

\par
The structures constructed in this section are not strictly unital in general. 
To make them strictly unital without destroying the cyclic symmetry and the rationality, we need the homological algebra of cyclic $A_{\infty}$ categories, 
which we develop in the next section. The strictification is carried out in Section \ref{sec;unit}.

\section{Homological algebra of cyclic $A_{\infty}$ category}
\label{sec;homologicalalgebra}

In this section we develop the homotopy theory of cyclic, unital, gapped filtered $A_{\infty}$ categories 
over a ground field $\F$ of characteristic $0$, which we use in later sections.
The results are parallel to those of \cite{fooo092} and \cite{fukaya:cyc}, where the ground field is $\R$ or $\C$ 
and smooth families parametrized by $[0,1]$ are used. 
Here we use instead families which are {\it polynomial} in the parameter $t \in [0,1]$. 
This is the reason why everything can be done over $\F$, in particular over $\Q$.
Characteristic $0$ is used in two places: to integrate polynomials 
($\int_0^t s^m ds = t^{m+1}/(m+1)$), and to use the exponential and logarithm of unipotent maps.
We also discuss the version which is equivariant under a finite group acting semi-linearly, 
which we apply to $Gal(\F/\Q)$.

\subsection{Definitions}
\label{subsec;homologydefn}

\subsubsection{Gapped cyclic filtered $A_{\infty}$ categories}

Let $\mathcal G \subset \R_{\ge 0}$ be a discrete submonoid, that is, 
$\mathcal G$ is closed under addition, $0 \in \mathcal G$, and $\mathcal G \cap [0,E]$ is a finite set for each $E$.
We enumerate $\mathcal G = \{\lambda_0 = 0 < \lambda_1 < \lambda_2 < \cdots\}$.
We denote by $\Lambda_0^{\F}\langle t\rangle$ the ring of strictly convergent power series\glsadd{syL8lambda0t}\index{strictly convergent power series} in $t$ over $\Lambda_0^{\F}$ (\cite{BGR}), that is,
$$
\Lambda_0^{\F}\langle t\rangle = \left\{ \sum_{k=0}^{\infty} a_k t^k \,\Big\vert\, a_k \in \Lambda_0^{\F},\ \lim_{k\to\infty}\frak v_T(a_k) = +\infty \right\},
$$
where $\frak v_T$ is the $T$-adic valuation. It is the $T$-adic completion of $\Lambda_0^{\F}[t]$, and we have
$$
\Lambda_0^{\F}\langle t\rangle = \left\{ \sum_{j} T^{\mu_j} p_j(t) \,\Big\vert\, p_j(t) \in \F[t],\ \mu_j \in \R_{\ge 0},\ \lim_{j\to\infty}\mu_j = +\infty \right\}.
$$

\begin{shitu}\label{situ131}\index{cyclic!unital filtered $A_{\infty}$ category}
In this section we consider $\Cat$ with the following properties.
\begin{enumerate}
\item ${\rm Ob}(\Cat)$ is a finite set.\glsadd{syC6c}
\item For $c,c' \in {\rm Ob}(\Cat)$, $\overline{\Cat}(c,c')$ is a finite dimensional $\Z_2$- (or $\Z$-) graded $\F$ vector space 
and $\Cat(c,c') = \overline{\Cat}(c,c') \otimes_{\F} \Lambda_0^{\F}$.
\item We are given $\F$-bilinear pairings
$
\langle \cdot,\cdot\rangle : \overline{\Cat}(c,c') \otimes \overline{\Cat}(c',c) \to \F
$
which are nondegenerate and satisfy
$
\langle x,y \rangle = (-1)^{\deg' x\deg' y + 1}\langle y,x \rangle.
$
We extend them to $\Cat(c,c') \otimes \Cat(c',c)$ by $\Lambda_0^{\F}$-linearity.
\item An element ${\bf e}_c \in \overline{\Cat}(c,c)$ of degree $0$ is given for each $c$.
\end{enumerate}
\end{shitu}

\begin{defn}\label{defn132}
A {\it $\mathcal G$-gapped filtered $A_{\infty}$ structure}\index{G-gapped@$\mathcal G$-gapped filtered $A_{\infty}$ structure} on $\Cat$ is a family of $\Lambda_0^{\F}$-linear maps
$$
\frak m_k : B_k\Cat(c,c') \to \Cat(c,c'), \qquad k=0,1,2,\dots
$$
of shifted degree $1$ such that
$$
\frak m_k = \sum_{i=0}^{\infty} T^{\lambda_i} \frak m_{k,i}, \qquad 
\frak m_{k,i} : B_k\overline{\Cat}(c,c') \to \overline{\Cat}(c,c'),
$$
$\frak m_{0,0} = 0$, $\frak m_{1,0} = 0$, and the $A_{\infty}$ relation of Theorem \ref{thm11} (4) holds.
(The condition $\frak m_{1,0} = 0$ means that $\Cat$ is a canonical model.)
\begin{enumerate}
\item It is said to be {\it strictly unital}\index{strictly unital} if 
$\frak m_{2}({\bf e}_c,x) = (-1)^{\deg x}\frak m_{2}(x,{\bf e}_{c'}) = x$ 
and $\frak m_k(\dots,{\bf e},\dots) = 0$ for $k \ne 2$.
\item It is said to be {\it cyclic}\index{cyclic!$A_{\infty}$ structure} if 
$$
\langle \frak m_k(x_1,\dots,x_k),x_0 \rangle
= (-1)^* \langle \frak m_k(x_0,x_1,\dots,x_{k-1}),x_k \rangle
$$
with $* = \deg' x_0(\deg'x_1 + \dots + \deg' x_k)$.
\end{enumerate}
\end{defn}

We recall that a unital, filtered $A_{\infty}$ functor $\mathcal F :  \Cat \to \Bat$ defined over $\F$
assigns a set theoretical map
$$
\mathcal F_{\rm ob} : {\rm Ob}(\Cat) \to {\rm Ob}(\Bat)
$$
and 
$$
\mathcal F_{k} : B_k\Cat(c,c') \to \Bat(\mathcal F_{\rm ob}(c),\mathcal F_{\rm ob}(c')), \qquad k=0,1,2,\dots
$$
such that
\begin{enumerate}
\item $\mathcal F_{k}$ is of degree $0$, filtered and $\Lambda^\F_{0}$ linear.
$\mathcal F_0 \equiv 0 \mod \Lambda_+^{\F}$. 
\item
The co-homomorphism 
$\widehat{\mathcal F} : B\Cat \to  B\Bat$
induced by $\{\mathcal F_{k}\}$
is a chain map, that is, $\widehat{\frak m}\circ \widehat{\mathcal F} = \widehat{\mathcal F}\circ\widehat{\frak m}$.
\item $\mathcal F_{1}({\bf e}) = {\bf e}$.  $\mathcal F_{k}(\dots,{\bf e},\dots) = 0$ for $k \ge 2$.
\end{enumerate}
It is said to be {\it $\mathcal G$-gapped} if $\mathcal F_k\index{G-gapped@$\mathcal G$-gapped filtered $A_{\infty}$ functor} = \sum_i T^{\lambda_i}\mathcal F_{k,i}$ with 
$\mathcal F_{k,i}$ defined on $\overline{\Cat}$ and $\mathcal F_{0,0} = 0$.

\begin{defn}\label{defn133} 
$\mathcal F :  \Cat \to \Bat$ is said to be {\it cyclic}\index{cyclic!$A_{\infty}$ functor} if 
for any ${\bf x} = x_1\otimes \dots \otimes x_k \in B_k\Cat(c,c)$ with $k\ge 2$ we have
$$
\sum_{k_1+k_2 = k} \langle {\mathcal F}_{k_1}(x_1,\dots,x_{k_1}),{\mathcal F}_{k_2}(x_{k_1+1},\dots,x_k) \rangle =
\begin{cases} 0   &\text{if $k\ge 3$},\\
\langle x_1,x_2 \rangle
&\text{if $k=2$}.
\end{cases}
$$
Here $k_1, k_2 \ge 0$.
We say $\mathcal F$ is {\it strict}\index{strict $A_{\infty}$ functor} if $\mathcal F_k = 0$ for $k \ne 1$.
We say $\mathcal F$ is {\it unipotent}\index{unipotent} if ${\rm Ob}(\Cat) = {\rm Ob}(\Bat)$, 
$\mathcal F_{\rm ob} = {\rm id}$, $\overline{\Cat}(c,c') = \overline{\Bat}(c,c')$ and $\mathcal F_{1,0} = {\rm id}$.
\end{defn}

\begin{rem}\label{rem134}
Following \cite{Kajiura}, \cite{KoSo}, a cyclic $A_{\infty}$ structure may be regarded as a 
Hamiltonian vector field on a formal noncommutative symplectic manifold, 
and a cyclic $A_{\infty}$ functor as a map preserving the symplectic structure.
Accordingly, a coderivation $\widehat{\frak h}$ of $B\Cat$ induced by $\{\frak h_k\}$ is said to be {\it cyclic} if 
\begin{equation}\label{form;cycder}\index{cyclic!coderivation}
\langle \frak h_k(x_1,\dots,x_k),x_0 \rangle
= (-1)^{*} \langle \frak h_k(x_0,x_1,\dots,x_{k-1}),x_k \rangle
\end{equation}
for $k \ge 1$, where $* = \deg' x_0(\deg'x_1 + \dots + \deg' x_k)$. The sign is the same as in Definition \ref{defn132} (2), both for $\frak h$ of shifted degree $1$ and of shifted degree $0$. 
Indeed, the condition that $\frak h$ preserves the pairing is
$$
\langle \frak h_k(x_1,\dots,x_k),x_{k+1}\rangle + (-1)^{\deg'\frak h\,\deg' x_1}\langle x_1,\frak h_k(x_2,\dots,x_{k+1})\rangle = 0,
$$
and using $\langle x,y\rangle = (-1)^{\deg'x\deg'y+1}\langle y,x\rangle$ and $\deg'\frak h_k(x_2,\dots,x_{k+1}) = \deg'\frak h + \sum_{i\ge 2}\deg'x_i$, 
it is equivalent to 
$$
\langle \frak h_k(x_1,\dots,x_k),x_{k+1}\rangle = (-1)^{\deg'x_1(\deg'x_2+\dots+\deg'x_{k+1})}\langle \frak h_k(x_2,\dots,x_{k+1}),x_1\rangle
$$
in both cases, which is (\ref{form;cycder}). 
For $\frak h$ of shifted degree $1$ this is Definition \ref{defn132} (2). For $\frak h$ of shifted degree $0$ it is the first order part of the condition in 
Definition \ref{defn133} for $\mathcal F = \exp(\epsilon\frak h)$: the terms of order $\epsilon$ in the left hand side of Definition \ref{defn133} are 
$\langle\frak h_{k-1}(x_1,\dots,x_{k-1}),x_k\rangle + \langle x_1,\frak h_{k-1}(x_2,\dots,x_k)\rangle$. 
Consequently, Lemma \ref{lem1314} (2) and Definition \ref{defn1310} (3) use the sign (\ref{form;cycder}).
\par
In particular, if $x_0 = \dots = x_k = {\bf e}$, which is of odd shifted degree, then $* \equiv k$, so the form 
$\langle\frak h_k({\bf e},\dots,{\bf e}),{\bf e}\rangle$ vanishes unless $k$ is even, both for $\frak h = \frak m$ and for $\frak h = \frak c$.
\end{rem}

\subsubsection{Galois equivariance}

Let $\Gamma$ be a finite group acting on $\F$ by field automorphisms. 
(We have $\Gamma = Gal(\F/\Q)$ in mind.)
For $a = \sum T^{\lambda}a_{\lambda} \in \Lambda_0^{\F}$ and $\sigma \in \Gamma$ we put 
$a^{\sigma} = \sum T^{\lambda}\sigma(a_{\lambda})$.

\begin{defn}\label{defn135}
A {\it $\Gamma$-equivariant structure}\index{Gamma-equivariant@$\Gamma$-equivariant structure} on a cyclic, unital, $\mathcal G$-gapped filtered $A_{\infty}$ category $\Cat$ 
consists of an action of $\Gamma$ on ${\rm Ob}(\Cat)$, $c \mapsto \sigma c$, and maps
$$
\sigma_* : \overline{\Cat}(c,c') \to \overline{\Cat}(\sigma c,\sigma c')
$$
for $\sigma \in \Gamma$ with the following properties.
\begin{enumerate}
\item $\sigma_*$ is additive and $\sigma_*(ax) = \sigma(a)\sigma_*(x)$ for $a \in \F$.
$(\sigma\tau)_* = \sigma_*\tau_*$ and $1_* = {\rm id}$.
We extend $\sigma_*$ to $\Cat(c,c')$ by $\sigma_*(ax) = a^{\sigma}\sigma_*(x)$ for $a \in \Lambda_0^{\F}$.
\item $\sigma_* \circ \frak m_k = \frak m_k \circ \sigma_*^{\otimes k}$.
\item $\sigma_*({\bf e}_c) = {\bf e}_{\sigma c}$.
\item $\langle \sigma_* x,\sigma_* y\rangle = \sigma(\langle x,y\rangle)$.
\end{enumerate}
A functor $\mathcal F$ between categories with $\Gamma$-equivariant structures is said to be 
{\it $\Gamma$-equivariant} if $\mathcal F_{\rm ob}\index{Gamma-equivariant@$\Gamma$-equivariant functor}(\sigma c) = \sigma\mathcal F_{\rm ob}(c)$ and 
$\sigma_* \circ \mathcal F_k = \mathcal F_k \circ \sigma_*^{\otimes k}$.
The same definition applies to the other operations ($\frak c_k$, $\frak h_k$ etc.) appearing below.
\end{defn}
Theorem \ref{thm11} (8)(9) says that $\mathcal L$ has a $Gal(\F/\Q)$-equivariant structure.
\par
In general, let $V$ be a $\Lambda_0^{\F}$ module on which $\Gamma$ acts semi-linearly 
($\sigma(ax) = a^{\sigma}\sigma(x)$).
We put $V^{\Gamma} = \{x \in V \mid \sigma x = x \ \forall \sigma\}$ and 
$$
{\rm Av}(x) = \frac{1}{\# \Gamma}\sum_{\sigma \in \Gamma} \sigma(x).
$$
${\rm Av}$ is a $\Lambda_0^{\Q}$ linear projection $V \to V^{\Gamma}$.
(Here we use characteristic $0$.)

\subsubsection{Polynomial path object}

\begin{defn}\label{defn136}\index{Poly@${\rm Poly}(\Cat)$}\glsadd{syP2poly}
Let $\Cat$ be as in Situation \ref{situ131} with a cyclic, unital, $\mathcal G$-gapped filtered $A_{\infty}$ structure.
We define ${\rm Poly}(\Cat)$ as follows (see \cite[Definition 4.2.9]{fooo09}). ${\rm Ob}({\rm Poly}(\Cat)) = {\rm Ob}(\Cat)$.
For $c,c' \in {\rm Ob}(\Cat)$, ${\rm Poly}(\Cat)(c,c')$ is the $\Lambda^\F_0$ module consisting of formal sums
$$
f_0(t)  +  f_1(t)dt, \qquad 
f_i(t) =  \sum_{j} T^{\mu_j}  f_{i,j}(t),
$$
where $f_{i,j}(t)$ is a polynomial with coefficients in $\overline{\Cat}(c,c')$,
$\mu_j \in \R_{\ge 0}$ and $\lim_{j\to\infty} \mu_j = +\infty$.
Here $dt$ is a formal symbol of degree $1$. (We write $f_0 + f_1dt$ sometimes for simplicity.)
In other words ${\rm Poly}(\Cat)(c,c') = \Cat(c,c') \widehat\otimes_{\F} \Omega_{\rm poly}([0,1])$, where 
$\Omega_{\rm poly}([0,1]) = \F[t] \oplus \F[t]dt$ is the algebra of polynomial differential forms on $[0,1]$.\glsadd{syO8omegapoly}
\par
We define 
$$
\aligned
&\frak m_k(f^1_0  +  f^1_1dt,\dots,f^k_0  +  f^k_1dt) \\
&= 
\frak m_k(f^1_0,\dots,f^k_0) 
+
\sum_{n=1}^k (-1)^{\deg' f^{n+1}_0 + \dots + \deg' f^{k}_0}\frak m_k(f^1_0, \dots, f^n_1, \dots, f^k_{0}) dt
\endaligned
$$
for $k\ne 1$.  Here we define  $\frak m_k(f^1_0(t),\dots,f^k_0(t))$ etc.
by applying $\frak m_k$ to the coefficients (of $T^{\lambda}t^m$) in an obvious way.
For $k=1$ we define
$$
\frak m_1(f_0  +  f_1dt) = \frak m_1(f_0) + (-1)^{\deg' f_0}\frac{df_0}{dt} dt + \frak m_1(f_1) dt.
$$
The operations $\frak m_k$ satisfy the $A_{\infty}$ relation, and ${\bf e}_c$ (regarded as a constant) is a strict unit.
\par
We define the $\Omega_{\rm poly}([0,1])$-valued pairing
$$
\langle \cdot,\cdot \rangle_{\rm Poly}  : {\rm Poly}(\Cat)(c,c') \otimes {\rm Poly}(\Cat)(c',c) \to 
\Lambda^{\F}_0\langle t\rangle \oplus \Lambda^{\F}_0\langle t\rangle\,dt
$$
by
$$
\langle f_0 + f_1dt, g_0 + g_1 dt \rangle_{\rm Poly}
= \langle f_0,g_0\rangle + \left( (-1)^{\deg' g_0}\langle f_1,g_0\rangle + \langle f_0,g_1\rangle \right) dt,
$$
where the pairings in the right hand side are extended to polynomials in $t$ bilinearly.
(The sign is the Koszul sign obtained by moving $dt$ to the right end.)
For $j = 0,1$ we define 
$$
\langle \cdot,\cdot \rangle_j  : {\rm Poly}(\Cat)(c,c') \otimes {\rm Poly}(\Cat)(c',c) \to \Lambda^F_0
$$
by
$$
\langle f_0 + f_1dt, g_0 + g_1 dt \rangle_j = \langle f_0(j),g_0(j)\rangle.
$$
That is, $\langle \cdot,\cdot \rangle_j$ is the value at $t=j$ of the $0$-form part of $\langle \cdot,\cdot \rangle_{\rm Poly}$.
\end{defn}

We define 
$$
\begin{aligned}
&{\rm Eval}_{j} : {\rm Poly}(\Cat) \to \Cat, &\quad &{\rm Eval}_{j}(f_0 + f_1dt) = f_0(j) \quad (j=0,1), \\
&{\rm Incl} : \Cat \to {\rm Poly}(\Cat), &\quad &{\rm Incl}(x) = x.
\end{aligned}
$$
They are identity on objects.
If $\Cat$ has a $\Gamma$-equivariant structure, then so does ${\rm Poly}(\Cat)$, by applying $\sigma_*$ to the coefficients 
of the polynomials.

\begin{defn}\label{defn137}
Let $\mathcal F^{(0)},\mathcal F^{(1)} : \Cat \to \Bat$ be cyclic, unital, $\mathcal G$-gapped filtered $A_{\infty}$ functors 
with $\mathcal F^{(0)}_{\rm ob} = \mathcal F^{(1)}_{\rm ob}$.
A {\it cyclic homotopy}\index{cyclic homotopy} from $\mathcal F^{(0)}$ to $\mathcal F^{(1)}$ is a unital, $\mathcal G$-gapped filtered $A_{\infty}$ functor 
$\mathcal H : \Cat \to {\rm Poly}(\Bat)$ such that ${\rm Eval}_j \circ \mathcal H = \mathcal F^{(j)}$ ($j=0,1$) and that 
$$
\sum_{k_1+k_2 = k} \langle \mathcal H_{k_1}(x_1,\dots,x_{k_1}),\mathcal H_{k_2}(x_{k_1+1},\dots,x_k) \rangle_{\rm Poly} =
\begin{cases} 0   &\text{if $k\ge 3$},\\
\langle x_1,x_2 \rangle
&\text{if $k=2$}
\end{cases}
$$
holds as an identity in $\Lambda^{\F}_0\langle t\rangle \oplus \Lambda^{\F}_0\langle t\rangle\,dt$.
\end{defn}

\subsubsection{$A_{n,K}$ structures}

To construct the structure operations inductively we use $A_{n,K}$ structures.
We put $\lambda_* = \lambda_1$ if $\mathcal G \ne \{0\}$ and $\lambda_* = 1$ if $\mathcal G = \{0\}$.
For $n, K \in \Z_{\ge 0}$ we put
$$
I_{n,K} = \left\{(i,k) \in \Z_{\ge 0}^2 \,\Big\vert\, i \le K,\ k \le n + \left\lfloor\frac{\lambda_K - \lambda_i}{\lambda_*}\right\rfloor\right\} \setminus \{(0,0),(0,1)\}.
$$
$I_{n,K}$ is a finite set.
We write $(n,K) \le (n',K')$ if $n \le n'$ and $K \le K'$. Then $I_{n,K} \subseteq I_{n',K'}$, and
$\bigcup_{n,K} I_{n,K} = \Z_{\ge 0}^2 \setminus \{(0,0),(0,1)\}$.
\par
We consider expressions obtained by composing operations along a planar rooted tree, such as the terms 
of the $A_{\infty}$ relation, of the composition of functors $\mathcal F_l(\mathcal G_{k_1}(\cdots),\dots,\mathcal G_{k_l}(\cdots))$, 
or of the compositions of coderivations.
Each vertex $v$ of the tree is decorated by an operation with index $(i_v,k_v)$, where $k_v$ is the number of inputs 
(the number of incoming edges) and $T^{\lambda_{i_v}}$ is its energy. 
We call such an expression a {\it tree composition}\index{tree composition} with $k$ inputs and energy $\lambda_i$ 
if the tree has $k$ leaves and $\sum_v \lambda_{i_v} = \lambda_i$.

\begin{lem}\label{lem138}
Let $(i,k) \in I_{n,K}$ and consider a tree composition with $k$ inputs and energy $\lambda_i$ such that 
$(i_v,k_v) \ne (0,0)$ for all $v$.
Then $(i_v,k_v) \in I_{n,K}$ for all $v$ with $(i_v,k_v) \ne (0,1)$.
\end{lem}
\begin{proof}
Let $v$ be a vertex and $z_v$ the number of vertices $w$ above $v$ (that is, $v$ lies on the path from $w$ to the root) 
with $k_w = 0$.
Each incoming edge of $v$ either has a leaf of the tree above it or has a vertex $w$ with $k_w = 0$ above it.
Therefore $k_v \le k + z_v$. 
Since $(i_w,k_w) \ne (0,0)$, each $w$ with $k_w = 0$ has energy $\ge \lambda_*$. Hence 
$\lambda_{i_v} \le \lambda_i - z_v\lambda_*$, in particular $i_v \le i \le K$. Therefore
$$
k_v \le k + z_v \le n + \left\lfloor\frac{\lambda_K - \lambda_i}{\lambda_*}\right\rfloor + z_v 
\le n + \left\lfloor\frac{\lambda_K - \lambda_{i_v}}{\lambda_*}\right\rfloor.
$$
\end{proof}

\begin{defn}\label{defn139}
(See \cite[Subsection 7.2.6]{fooo092}.)
A {\it $\mathcal G$-gapped $A_{n,K}$ structure}\index{A_{n,K}@$A_{n,K}$ structure} on $\Cat$ is a family $\{\frak m_{k,i} \mid (i,k) \in I_{n,K}\}$ of 
$\F$-linear maps $\frak m_{k,i} : B_k\overline{\Cat}(c,c') \to \overline{\Cat}(c,c')$ of shifted degree $1$, such that 
for each $(i,k) \in I_{n,K}$ the coefficient of $T^{\lambda_i}$ 
in the $A_{\infty}$ relation for $k$ inputs holds. (By Lemma \ref{lem138}, only $\frak m_{k',i'}$ with $(i',k') \in I_{n,K}$ 
appear in this coefficient. Here we put $\frak m_{0,0} = \frak m_{1,0} = 0$.)
More generally, by Lemma \ref{lem138}, the $(i,k)$ components of compositions of functors, coderivations etc. 
for $(i,k) \in I_{n,K}$ are determined by the components in $I_{n,K}$ of the operations composed, provided 
the $(0,0)$ components of them vanish.
Strict unitality and cyclicity are defined in the same way as Definition \ref{defn132}, for $(i,k) \in I_{n,K}$.
\par
$A_{n,K}$ functors, cyclic coderivations, $\Gamma$-equivariant structures etc. are defined in the same way.
For $(n,K) \le (n',K')$, an $A_{n',K'}$ structure restricts to an $A_{n,K}$ structure.
\end{defn}

\subsubsection{Pseudo-isotopy}

\begin{defn}\label{defn1310}
Let $\Cat$ be as in Situation \ref{situ131}.
A {\it cyclic, unital, $\mathcal G$-gapped pseudo-isotopy}\index{pseudo-isotopy}\glsadd{syM7mt} on $\Cat$ is a pair of families of operations
$$
\frak m^t_k = \sum_i T^{\lambda_i}\frak m^t_{k,i}, 
\qquad 
\frak c^t_k = \sum_i T^{\lambda_i}\frak c^t_{k,i},
\qquad k = 0,1,2,\dots,
$$
where $\frak m^t_{k,i}, \frak c^t_{k,i} : B_k\overline{\Cat}(c,c') \to \overline{\Cat}(c,c')[t]$ are $\F$-linear, 
of shifted degree $1$ and $0$ respectively, and are polynomials in $t$, with the following properties.
\begin{enumerate}
\item For each $t_0 \in \F$, $\{\frak m^{t_0}_k\}$ is a cyclic, unital, $\mathcal G$-gapped filtered $A_{\infty}$ structure. 
In particular $\frak m^t_{0,0} = \frak m^t_{1,0} = 0$.
\item $\frak c^t_{0,0} = \frak c^t_{1,0} = 0$.
\item The coderivation $\widehat{\frak c}^{t}$ is cyclic in the sense of Remark \ref{rem134}.
\item $\frak c^t_k(\dots,{\bf e},\dots) = 0$.
\item 
$$
\frac{d}{dt}\widehat{\frak m}^t = \widehat{\frak c}^t \circ \widehat{\frak m}^t - \widehat{\frak m}^t \circ \widehat{\frak c}^t.
$$
\end{enumerate}
We say that $\{\frak m^t_k,\frak c^t_k\}$ is a {\it pseudo-isotopy from}\index{pseudo-isotopy} $\{\frak m^0_k\}$ to $\{\frak m^1_k\}$.
The $A_{n,K}$ version and the $\Gamma$-equivariant version are defined in the same way.
\end{defn}
Condition (2) is used to work over $\F$: if $\frak c^t_{1,0} \ne 0$, the solution $\Phi^t$ of the differential equation in Theorem \ref{thm1313} (2) 
involves the exponential of (the integral of) $\frak c^t_{1,0}$, and is neither polynomial in $t$ nor defined over $\F$ in general.

\begin{rem}\label{rem1311}
The pair $\{\frak m^t_k,\frak c^t_k\}$ defines operations 
$\frak M_k = \frak m^t_k + \frak c^t_k\,dt$ on ${\rm Poly}(\Cat)$, by the same formula as in Definition \ref{defn136} 
(with $\frak m_1$ including the term $d/dt$).
The conditions (1) and (5) above are equivalent to the $A_{\infty}$ relation of $\{\frak M_k\}$ 
(with an appropriate choice of signs in (5)). 
Thus a pseudo-isotopy is the same as a filtered $A_{\infty}$ structure on ${\rm Poly}(\Cat)$ which is linear over 
$\Omega_{\rm poly}([0,1])$ and has no $dt\otimes dt$ term, in the same way as in \cite{fooo092}, \cite{fukaya:cyc}.
\end{rem}

\subsection{Statements}
\label{subsec;homologystate}

\begin{prop}\label{prop1312}
Let $\Cat$ be as in Definition \ref{defn136}.
\begin{enumerate}
\item ${\rm Poly}(\Cat)$ is a strictly unital, $\mathcal G$-gapped filtered $A_{\infty}$ category.
(It is not a canonical model, since $\frak m_{1,0}$ contains $d/dt$.)
\item ${\rm Eval}_0$, ${\rm Eval}_1$ and ${\rm Incl}$ are strict and unital filtered $A_{\infty}$ functors, and 
${\rm Eval}_j \circ {\rm Incl} = {\rm id}$.
\item For $k \ne 1$ we have
$$
\langle \frak m_k(x_1,\dots,x_k),x_0 \rangle_{\rm Poly}
= (-1)^* \langle \frak m_k(x_0,x_1,\dots,x_{k-1}),x_k \rangle_{\rm Poly}
$$
with $*$ as in Definition \ref{defn132}. For $k=1$ the same formula holds up to the exact form $\pm d\langle x_1,x_0\rangle_{\rm Poly}$.
In particular ${\rm Eval}_j$ is cyclic with respect to $\langle\cdot,\cdot\rangle_j$ and ${\rm Incl}$ is cyclic with respect to 
$\langle\cdot,\cdot\rangle_{\rm Poly}$.
\item If $\Cat$ has a $\Gamma$-equivariant structure then the objects in (1)(2)(3) are $\Gamma$-equivariant.
\end{enumerate}
\end{prop}

\begin{rem}\label{rem1313h}
${\rm Incl}\circ\mathcal F$ is a cyclic homotopy from $\mathcal F$ to itself, 
and the change of variables $t \mapsto 1-t$ turns a cyclic homotopy from $\mathcal F^{(0)}$ to $\mathcal F^{(1)}$ 
into one from $\mathcal F^{(1)}$ to $\mathcal F^{(0)}$. 
Thus the relation of being cyclically homotopic between cyclic functors (Definition \ref{defn137}) is reflexive and symmetric.
Its transitivity is not obvious in this formulation, since the concatenation of two polynomial families 
is not polynomial (the same problem for pseudo-isotopies is discussed in Remark \ref{rem1322}). 
When we use homotopies between functors (Section \ref{sec;indep}), we use them in the formulation of Definition \ref{defn16homotopy}, 
where the families are smooth, or piecewise polynomial, in the parameter, so that they can be concatenated. 
In that formulation the relation is an equivalence relation compatible with the composition (\cite[Proposition 4.2.37 and Lemma 4.2.43]{fooo09}), 
and it does not depend on the choice of the model of $[0,1]\times\Cat$ (\cite[Lemma 4.2.36]{fooo09}). 
For the $A_{\infty}$ structures on $\Cat$ we use the relation of being pseudo-isotopic, 
which is an equivalence relation by Theorem \ref{thm1321}, together with the unipotent isomorphisms associated with pseudo-isotopies 
(Theorem \ref{thm1313} and Proposition \ref{prop1320}).
\end{rem}

\begin{thm}\label{thm1313}
Let $\{\frak m^t_k,\frak c^t_k\}$ be a cyclic, unital, $\mathcal G$-gapped pseudo-isotopy on $\Cat$ from $\{\frak m^0_k\}$ to $\{\frak m^1_k\}$.
Then there exists a unique family of unital, $\mathcal G$-gapped filtered $A_{\infty}$ functors 
$$
\Phi^t : (\Cat,\{\frak m^0_k\}) \to (\Cat,\{\frak m^t_k\})
$$
with the following properties.
\begin{enumerate}
\item $\Phi^t$ is unipotent (Definition \ref{defn133}) and its components $\Phi^t_{k,i}$ are polynomials in $t$ with coefficients in 
${\rm Hom}_{\F}(B_k\overline{\Cat},\overline{\Cat})$.
\item $\Phi^0 = {\rm id}$ and $\frac{d}{dt}\widehat{\Phi}^t = \widehat{\frak c}^t \circ \widehat{\Phi}^t$.
\item $\Phi^t$ is cyclic.
\item If the pseudo-isotopy is $\Gamma$-equivariant, then $\Phi^t$ is $\Gamma$-equivariant.
\end{enumerate}
In particular $\Phi^1$ is a cyclic, unital, unipotent isomorphism from $\{\frak m^0_k\}$ to $\{\frak m^1_k\}$, 
defined over $\F$. 
The same holds for $A_{n,K}$ pseudo-isotopies, in which case $\Phi^1$ is an $A_{n,K}$ functor.
\end{thm}

\begin{defn}\label{defn1319}
Let $\frak m^0$, $\frak m^1$ be cyclic, unital, $\mathcal G$-gapped filtered $A_{\infty}$ structures on $\Cat$ (Situation \ref{situ131}). 
We say that $\frak m^0$ and $\frak m^1$ are {\it pseudo-isotopic}\index{pseudo-isotopy} if there exists a cyclic, unital, $\mathcal G$-gapped pseudo-isotopy 
from $\frak m^0$ to $\frak m^1$ (Definition \ref{defn1310}).
The $A_{n,K}$ version and the $\Gamma$-equivariant version are defined in the same way.
\end{defn}

\begin{prop}\label{prop1320}
$\frak m^0$ and $\frak m^1$ are pseudo-isotopic if and only if there exists a unipotent, cyclic and unital filtered $A_{\infty}$ functor 
$\Phi : (\Cat,\frak m^0) \to (\Cat,\frak m^1)$.
The same holds for the $A_{n,K}$ versions, and for the $\Gamma$-equivariant versions (with $\Phi$ $\Gamma$-equivariant).
\end{prop}

\begin{thm}\label{thm1321}
Being pseudo-isotopic is an equivalence relation on the set of cyclic, unital, $\mathcal G$-gapped filtered $A_{\infty}$ structures on $\Cat$. 
The same holds for the $A_{n,K}$ versions and for the $\Gamma$-equivariant versions.
\end{thm}

\begin{rem}\label{rem1322}
If pseudo-isotopies are defined using $C^{\infty}$ families on $[0,1]$, Theorem \ref{thm1321} is obvious: 
we make two pseudo-isotopies independent of $t$ near the boundary and glue them. 
For families which are polynomial in $t$ this gluing is not possible, since the concatenation of two polynomial families is not polynomial. 
One way to overcome this is to follow the proof of \cite[Lemma 4.3.3]{fooo09}, which uses \cite[Theorem 4.2.34]{fooo09}: 
the glued family defines an $A_{\infty}$ structure on a piecewise polynomial model of $[0,1]\times\Cat$, and one compares it with the 
polynomial model ${\rm Poly}(\Cat)$. 
Here we give a more direct proof using Proposition \ref{prop1320}, which reduces the transitivity to the composition of unipotent isomorphisms.
\end{rem}

\begin{lem}\label{lem1314}
Let $\Phi = \{\Phi_k\}$, $\Phi_k : B_k\Cat(c,c') \to \Cat(c,c')$, be a family of $\mathcal G$-gapped maps of degree $0$ which is unipotent 
($\Phi_{1,0} = {\rm id}$, $\Phi_{0,0} = 0$), and let $\widehat{\Phi}$ be the coalgebra automorphism of $B\Cat$ induced by it.
(We do not assume that $\widehat\Phi$ is a chain map.)
\begin{enumerate}
\item The series $\log\widehat{\Phi} = \sum_{m\ge 1}(-1)^{m+1}(\widehat{\Phi}-{\rm id})^m/m$ converges in the $T$-adic topology 
and is a coderivation $\widehat{\frak h}$ of shifted degree $0$, induced by $\mathcal G$-gapped maps $\frak h_k$ with $\frak h_{0,0} = \frak h_{1,0} = 0$.
Conversely, for such $\frak h$, $\exp\widehat{\frak h}$ converges and is induced by a unipotent family $\Phi$. 
These two correspondences are inverse to each other.
\item $\Phi$ is cyclic if and only if $\widehat{\frak h}$ is cyclic.
\item $\Phi$ is unital ($\Phi_1({\bf e}) = {\bf e}$, $\Phi_k(\dots,{\bf e},\dots) = 0$ for $k\ne 1$) if and only if 
$\frak h_k(\dots,{\bf e},\dots) = 0$ for all $k$.
\item For $(i,k) \in I_{n,K}$, $\frak h_{k,i}$ depends only on $\{\Phi_{k',i'} \mid (i',k') \in I_{n,K}\}$, and vice versa.
\item $\Phi$ is $\Gamma$-equivariant if and only if $\frak h$ is.
\end{enumerate}
\end{lem}

\begin{lem}\label{lem1315}
Let $\{\frak m_k\}$ be a cyclic, unital, $\mathcal G$-gapped $A_{n,K}$ structure on $\Cat$ and 
$\Phi$ a unipotent, cyclic and unital family of $A_{n,K}$ maps as in Lemma \ref{lem1314}.
We define $\Phi^*\frak m$ by\glsadd{syP8phistar} 
$$
\widehat{\Phi^*\frak m} = \widehat{\Phi}^{-1}\circ\widehat{\frak m}\circ\widehat{\Phi}.
$$
Then $\Phi^*\frak m$ is a cyclic, unital, $\mathcal G$-gapped $A_{n,K}$ structure on $\Cat$ and 
$\Phi : (\Cat,\Phi^*\frak m) \to (\Cat,\frak m)$ is a cyclic, unital $A_{n,K}$ isomorphism.
If $\frak m$ and $\Phi$ are $\Gamma$-equivariant, so is $\Phi^*\frak m$.
\end{lem}

\begin{lem}\label{lem1316}
Let $\Phi$ be a unipotent, cyclic and unital family of $A_{n,K}$ maps and $(n,K) \le (n',K')$.
Then there exists a unipotent, cyclic and unital family $\Phi'$ of $A_{n',K'}$ maps whose restriction to $I_{n,K}$ is $\Phi$.
If $\Phi$ is $\Gamma$-equivariant, we can take $\Phi'$ to be $\Gamma$-equivariant.
\end{lem}

The next theorem is the cyclic and $\Q$-rational version of the homotopy inductive limit\index{homotopy inductive limit} of \cite{fooo092}.

\begin{thm}\label{thm1317}
Let $(n_1,K_1) \le (n_2,K_2) \le \cdots$ with $\lim n_a = \lim K_a = \infty$.
Suppose that for each $a$ we are given a cyclic, unital, $\mathcal G$-gapped $A_{n_a,K_a}$ structure $\frak m^{(a)}$ on $\Cat$ and 
a cyclic, unital, $\mathcal G$-gapped $A_{n_a,K_a}$ pseudo-isotopy from $\frak m^{(a)}$ to the restriction of $\frak m^{(a+1)}$ to $I_{n_a,K_a}$.
Then there exist a cyclic, unital, $\mathcal G$-gapped filtered $A_{\infty}$ structure $\frak m^{(\infty)}$ on $\Cat$ 
and cyclic, unital, unipotent $A_{n_a,K_a}$ isomorphisms
$$
\Psi^{(a)} : (\Cat,\frak m^{(\infty)}\vert_{I_{n_a,K_a}}) \to (\Cat,\frak m^{(a)})
$$
such that $\frak m^{(\infty)}\vert_{I_{n_1,K_1}} = \frak m^{(1)}$, $\Psi^{(1)} = {\rm id}$ and
$$
\Psi^{(a+1)}\vert_{I_{n_a,K_a}} = F^{(a)}\circ\Psi^{(a)},
$$
where $F^{(a)} : \frak m^{(a)} \to \frak m^{(a+1)}\vert_{I_{n_a,K_a}}$ is the isomorphism induced by the given pseudo-isotopy (Theorem \ref{thm1313}). If the pseudo-isotopy is obtained from a unipotent, cyclic and unital functor $\Phi^{(a)}$ by Proposition \ref{prop1320}, 
then $F^{(a)} = \Phi^{(a)}$.
\par
If all the data are $\Gamma$-equivariant, then we can take $\frak m^{(\infty)}$ and $\Psi^{(a)}$ to be $\Gamma$-equivariant.
\end{thm}

\begin{rem}
The same argument applies to cyclic filtered $A_{\infty}$ functors and to the closed-open and open-closed maps. 
We will discuss them in Sections \ref{sec;Ainfty}, \ref{sec;CO} and \ref{sec;OC}.
\end{rem}

We also use the following elementary fact repeatedly when we choose perturbations in a $Gal(\F/\Q)$-equivariant way.

\begin{lem}\label{lem1318}
Let $V,W$ be $\Lambda^{\F}_0$ modules with semi-linear $\Gamma$ actions and let $A : V \to W$ be a 
$\Gamma$-equivariant $\Lambda^{\Q}_0$-affine map. If $w \in W^{\Gamma}$ and $A(x) = w$ has a solution, then 
${\rm Av}(x)$ is a $\Gamma$-invariant solution.
\end{lem}

\subsection{Proofs}
\label{subsec;homologyproof}

\begin{proof}[Proof of Proposition \ref{prop1312}]
${\rm Poly}(\Cat)$ is the tensor product of the filtered $A_{\infty}$ category $\Cat$ with the 
graded commutative differential graded algebra $\Omega_{\rm poly}([0,1])$. 
Therefore (1) follows in the same way as for the de Rham version in \cite{fooo092}, \cite{fukaya:cyc}.
Note that $\frac{d}{dt}$ preserves $\F[t]$, so that everything is defined over $\F$.
(2) is obvious from the definition, since ${\rm Eval}_j$ kills $dt$ and commutes with $\frak m_k$ for $k\ne 1$, 
and ${\rm Eval}_j(\frac{df_0}{dt}dt) = 0$.
(3) for $k \ne 1$ follows from the cyclicity of $\Cat$ applied to the coefficients. 
For $k=1$ the term $(-1)^{\deg' f_0}\frac{df_0}{dt}dt$ in $\frak m_1$ produces 
$d\langle f_0,g_0\rangle$ by the Leibniz rule. (4) is obvious since $\sigma$ commutes with $d/dt$.
\end{proof}

\begin{proof}[Proof of Theorem \ref{thm1313}]
We first solve the equation 
\begin{equation}\label{form131}
\frac{d}{dt}\widehat{\Phi}^t = \widehat{\frak c}^t \circ \widehat{\Phi}^t, \qquad \widehat{\Phi}^0 = {\rm id}.
\end{equation}
Taking the component to $\Cat$, (\ref{form131}) becomes
\begin{equation}\label{form132}
\frac{d}{dt}\Phi^t_{k,i}(x_1,\dots,x_k) = 
\sum \frak c^t_{l,a}(\Phi^t_{k_1,b_1}(\dots),\dots,\Phi^t_{k_l,b_l}(\dots)),
\end{equation}
where the sum is taken over $l \ge 0$, $k_1+\dots+k_l = k$ and $\lambda_a + \lambda_{b_1} + \dots + \lambda_{b_l} = \lambda_i$.
We claim that the right hand side contains only $\Phi^t_{k',b}$ with $(b,k') < (i,k)$ in the lexicographic order 
(that is, $\lambda_b < \lambda_i$, or $b = i$ and $k' < k$). 
In fact $k_j \le k$ and $b_j \le i$. If $b_j = i$ then $a = 0$ and $b_{j'} = 0$ for $j' \ne j$.
Since $\frak c^t_{0,0} = \frak c^t_{1,0} = 0$, we have $l \ge 2$, and since $\Phi^t_{0,0} = 0$ we have $k_{j'} \ge 1$. 
Hence $k_j < k$.
Since the lexicographic order on $\{(b,k') \mid \lambda_b \le \lambda_i,\ k' \le k\}$ is a finite total order,
we can solve (\ref{form132}) by induction: we put $\Phi^t_{1,0} = {\rm id}$, $\Phi^t_{0,0} = 0$ and 
$$
\Phi^t_{k,i} = \int_0^t (\text{right hand side of (\ref{form132})})\, dt.
$$
By induction, the right hand side is a polynomial in $t$ with coefficients in ${\rm Hom}_{\F}(B_k\overline{\Cat},\overline{\Cat})$,
and so is $\Phi^t_{k,i}$. Here we use $\int_0^t s^m ds = t^{m+1}/(m+1)$, which requires characteristic $0$.
The same induction shows the uniqueness of the solution.
\par
Since $\widehat{\frak c}^t$ is a coderivation, $\Delta\circ\widehat{\Phi}^t$ and 
$(\widehat{\Phi}^t\otimes\widehat{\Phi}^t)\circ\Delta$ satisfy the same equation of the form (\ref{form131}) 
with the same initial value, so they coincide. Hence $\widehat{\Phi}^t$ is a coalgebra map, that is, it is induced by $\{\Phi^t_k\}$.
\par
We put $A(t) = \widehat{\frak m}^t\circ\widehat{\Phi}^t - \widehat{\Phi}^t\circ\widehat{\frak m}^0$.
By Definition \ref{defn1310} (5) and (\ref{form131}),
$$
\frac{d}{dt}A(t) = (\widehat{\frak c}^t\widehat{\frak m}^t - \widehat{\frak m}^t\widehat{\frak c}^t)\widehat{\Phi}^t 
+ \widehat{\frak m}^t\widehat{\frak c}^t\widehat{\Phi}^t - \widehat{\frak c}^t\widehat{\Phi}^t\widehat{\frak m}^0
= \widehat{\frak c}^t \circ A(t).
$$
Since $A(0) = 0$, the same induction as above shows $A(t) = 0$. Thus $\Phi^t$ is a filtered $A_{\infty}$ functor.
\par
Unitality: by Definition \ref{defn1310} (4) and induction using (\ref{form132}), 
$\Phi^t_k(\dots,{\bf e},\dots) = 0$ for $k \ge 2$, and $\frac{d}{dt}\Phi^t_1({\bf e}) = 0$, so $\Phi^t_1({\bf e}) = {\bf e}$.
\par
Cyclicity: For ${\bf x} \in B_k\Cat$, $k \ge 0$, we put
$$
S^t({\bf x}) = \sum_c \langle \Phi^t({\bf x}^{2;1}_c),\Phi^t({\bf x}^{2;2}_c) \rangle - \omega({\bf x}),
$$
where we use Sweedler's notation for the deconcatenation coproduct (Section \ref{subsec;notSweedler}), $\Phi^t$ denotes the sum of the components
$\Phi^t_{k'}$, and $\omega({\bf x}) = \langle x_1,x_2\rangle$ if ${\bf x} = x_1\otimes x_2 \in B_2\Cat$ and $\omega({\bf x}) = 0$ otherwise.
The condition of Definition \ref{defn133} is $S^t = 0$ (on $B_k\Cat$ with $k \ge 2$; the components on $B_0$, $B_1$ are treated in the same way).
Since $\Phi^0 = {\rm id}$, we have $S^0 = 0$.
\par
We compute $\frac{d}{dt}S^t$. Since $\widehat{\Phi}^t$ is the coalgebra map induced by $\Phi^t$, (\ref{form131}) gives
$$
\frac{d}{dt}\Phi^t({\bf y}) = \sum_{m\ge 0}\sum_c \frak c^t\big(\Phi^t({\bf y}^{m;1}_c),\dots,\Phi^t({\bf y}^{m;m}_c)\big),
$$
where the term $m = 0$ is $\frak c^t_0(1)$. Note that $\frak c^t$ and $\Phi^t$ are of shifted degree $0$, so no Koszul sign appears when they are moved
across the elements; neither does it appear in the deconcatenation coproduct. Therefore
$$
\aligned
\frac{d}{dt}S^t({\bf x})
= \sum_{m \ge 0}\sum_c
\Big(&\big\langle \frak c^t(z^c_1,\dots,z^c_m), z^c_{m+1}\big\rangle
+ \big\langle z^c_1, \frak c^t(z^c_2,\dots,z^c_{m+1})\big\rangle\Big),
\endaligned
$$
where $z^c_j = \Phi^t({\bf x}^{m+1;j}_c)$, and the sum is over the decompositions of ${\bf x}$ into $m+1$ consecutive (possibly empty) pieces.
Indeed, the first term comes from the derivative of the first factor $\Phi^t({\bf x}^{2;1}_c)$, whose argument is decomposed into the first $m$ pieces,
the last piece being ${\bf x}^{2;2}_c$; the second term comes from the derivative of the second factor in the same way.
Both sums run over the same set of decompositions.
By the cyclicity of $\frak c^t$ (Definition \ref{defn1310} (3)), in the form given in Remark \ref{rem134} for coderivations of shifted degree $0$,
$$
\big\langle \frak c^t(z_1,\dots,z_m), z_{m+1}\big\rangle + \big\langle z_1, \frak c^t(z_2,\dots,z_{m+1})\big\rangle = 0
$$
for $m \ge 1$. For $m = 0$ the same holds by the symmetry of the pairing in Situation \ref{situ131}, since $\deg'\frak c^t_0(1) = 0$.
Hence $\frac{d}{dt}S^t = 0$, and $S^t = S^0 = 0$.
(This is the infinitesimal version of the fact that the flow of a symplectic vector field preserves the symplectic form; cf. \cite{fukaya:cyc}.)
\par
$\Gamma$-equivariance: $\sigma_*$ commutes with $d/dt$ and with $\int_0^t$ 
(the latter since $\int_0^t s^m ds$ has rational coefficients). 
Therefore $\sigma_*\circ\widehat{\Phi}^t\circ\sigma_*^{-1}$ is also a solution of (\ref{form131}) if 
$\widehat{\frak c}^t$ is $\Gamma$-equivariant. By uniqueness it coincides with $\widehat{\Phi}^t$.
\par
The $A_{n,K}$ version is proved in the same way using Lemma \ref{lem138}.
\par
We remark that the construction of $\Phi^t$ and the proof that it is a filtered $A_{\infty}$ functor use neither the unitality nor the cyclic symmetry, which are used only in the 
corresponding paragraphs above. Hence the theorem holds for pseudo-isotopies which are not necessarily unital (resp. not necessarily cyclic), with $\Phi^t$ not necessarily unital (resp. not necessarily cyclic).
\end{proof}

\begin{proof}[Proof of Lemma \ref{lem1314}]
(1) We define a weight on $B_k\overline{\Cat}\otimes T^{\lambda}$ by $w = 2\lambda/\lambda_* - k$.
Then $\widehat{\Phi} - {\rm id}$ increases $w$ at least by $1$: 
$\Phi_{1} - {\rm id}$ has energy $\ge \lambda_*$, $\Phi_k$ for $k \ge 2$ decreases the length by $k-1 \ge 1$, 
and $\Phi_0$ increases the length by $1$ and the energy by at least $\lambda_*$.
Since $w \le 2\lambda/\lambda_*$, the energy of $(\widehat{\Phi}-{\rm id})^m(x)$ goes to infinity as $m \to \infty$.
Hence the series converges. The same applies to $\exp$.
That $\log$ of a coalgebra automorphism is a coderivation and $\exp$ of a coderivation is a coalgebra automorphism is standard
(it uses characteristic $0$).
\par
(2) A unipotent coalgebra automorphism is a ``unipotent formal diffeomorphism'' of the noncommutative formal manifold 
associated to $\Cat$, and cyclicity means that it preserves the constant symplectic form $\omega$ induced by 
$\langle\cdot,\cdot\rangle$ (\cite{Kajiura}, \cite{KoSo}).
The group of unipotent automorphisms (modulo $T^{E}$ and truncated by length) is a unipotent algebraic group over $\F$, 
and the subgroup preserving $\omega$ is an algebraic subgroup whose Lie algebra consists of the coderivations 
preserving $\omega$, namely the cyclic ones. Since $\exp$ is a bijection from the Lie algebra of a unipotent algebraic group 
over a field of characteristic $0$ to the group, and maps the Lie algebra of an algebraic subgroup onto the subgroup, (2) follows.
\par
(3) The unital unipotent families form an algebraic subgroup in the above sense, whose Lie algebra consists of 
$\frak h$ with $\frak h(\dots,{\bf e},\dots) = 0$ (differentiate $\exp(s\widehat{\frak h})$ at $s=0$). 
So (3) follows in the same way.
\par
(4) follows from Lemma \ref{lem138}, since the components of $(\widehat{\Phi}-{\rm id})^m$ and of $\widehat{\frak h}^m$ 
are tree compositions.
(5) is obvious since $\log$ and $\exp$ are given by series with rational coefficients.
\end{proof}

\begin{proof}[Proof of Lemma \ref{lem1315}]
$\widehat{\Phi}^{-1}\circ\widehat{\frak m}\circ\widehat{\Phi}$ is a coderivation, since $\widehat{\Phi}$ is a coalgebra automorphism, 
and its square is zero (in the $A_{n,K}$ sense, by Lemma \ref{lem138}). 
$(\Phi^*\frak m)_{1,0} = \frak m_{1,0} = 0$ and $(\Phi^*\frak m)_{0,0} = 0$ since $\Phi$ is unipotent.
Cyclicity follows from Remark \ref{rem134} and Lemma \ref{lem1314} (2): 
the pull back of a Hamiltonian vector field by a symplectic diffeomorphism is Hamiltonian.
Unitality follows from the unitality of $\Phi$ by a direct computation.
The other statements are obvious.
\end{proof}

\begin{proof}[Proof of Lemma \ref{lem1316}]
Let $\frak h = \log\Phi$, which is defined on $I_{n,K}$ by Lemma \ref{lem1314} (4).
We define $\frak h'_{k,i} = \frak h_{k,i}$ for $(i,k) \in I_{n,K}$ and $\frak h'_{k,i} = 0$ for 
$(i,k) \in I_{n',K'}\setminus I_{n,K}$, and put $\Phi' = \exp\frak h'$.
By Lemma \ref{lem1314} (2)(3), $\frak h'$ is cyclic and unital, and so is $\Phi'$. 
By Lemma \ref{lem1314} (4), the restriction of $\Phi'$ to $I_{n,K}$ is $\Phi$.
If $\Phi$ is $\Gamma$-equivariant, so are $\frak h$, $\frak h'$ and $\Phi'$ by Lemma \ref{lem1314} (5).
\end{proof}

We remark that in Lemma \ref{lem1316} no averaging is necessary for the $\Gamma$-equivariance, 
because the extension by zero is canonical.
\begin{proof}[Proof of Proposition \ref{prop1320}]
The `only if' part is Theorem \ref{thm1313}.
We prove the `if' part. Let $\Phi : (\Cat,\frak m^0) \to (\Cat,\frak m^1)$ be unipotent, cyclic and unital. 
By Lemma \ref{lem1314}, $\widehat{\frak h} = \log\widehat{\Phi}$ is a cyclic coderivation of shifted degree $0$ with 
$\frak h_{0,0} = \frak h_{1,0} = 0$ and $\frak h(\dots,{\bf e},\dots) = 0$. 
We put
$$
\widehat{\Phi}^t = \exp(t\,\widehat{\frak h}), \qquad 
\widehat{\frak m}^t = \widehat{\Phi}^t\circ\widehat{\frak m}^0\circ(\widehat{\Phi}^t)^{-1}, \qquad 
\frak c^t_k = \frak h_k.
$$
\par
{\it Polynomiality.} We use the weight $w$ in the proof of Lemma \ref{lem1314} (1). 
The coderivation $\widehat{\frak h}$ increases $w$ at least by $1$, since $\frak h_{1,0} = 0$, $\frak h_{0,0} = 0$. 
The $(i,k)$ component of $\widehat{\frak h}^m$ maps $B_k\overline{\Cat}$ (weight $-k$) to $T^{\lambda_i}\overline{\Cat}$ (weight $2\lambda_i/\lambda_* - 1$), 
so it vanishes for $m > 2\lambda_i/\lambda_* - 1 + k$. 
Therefore each component $\Phi^t_{k,i} = \sum_m \frac{t^m}{m!}(\widehat{\frak h}^m)_{k,i}$ is a polynomial in $t$ with coefficients in $\F$. 
The same argument applies to $(\widehat{\Phi}^t)^{-1} = \exp(-t\widehat{\frak h})$ and to $\frak m^t_{k,i}$, which are finite sums of compositions 
of the components of $\widehat{\Phi}^t$, $\widehat{\frak m}^0$ and $(\widehat{\Phi}^t)^{-1}$ (Lemma \ref{lem138}).
\par
{\it The conditions of Definition \ref{defn1310}.} 
For each $t_0$, $\widehat{\frak m}^{t_0}$ is the push-forward of $\frak m^0$ by the unipotent, cyclic and unital map $\Phi^{t_0}$ 
(which is cyclic and unital by Lemma \ref{lem1314} (2)(3), since $t_0\frak h$ is cyclic and unital), 
hence it is a cyclic, unital, $\mathcal G$-gapped filtered $A_{\infty}$ structure by Lemma \ref{lem1315} (applied to $(\Phi^{t_0})^{-1}$). 
This is (1). Conditions (2), (3), (4) hold since $\frak c^t = \frak h$. Finally
$$
\frac{d}{dt}\widehat{\frak m}^t = \widehat{\frak h}\,\widehat{\frak m}^t - \widehat{\frak m}^t\,\widehat{\frak h} 
= \widehat{\frak c}^t\circ\widehat{\frak m}^t - \widehat{\frak m}^t\circ\widehat{\frak c}^t,
$$
which is (5). 
\par
{\it End points.} $\frak m^t|_{t=0} = \frak m^0$, and $\widehat{\frak m}^1 = \widehat{\Phi}\circ\widehat{\frak m}^0\circ\widehat{\Phi}^{-1}$ is equal to 
the given $\widehat{\frak m}^1$, since $\Phi$ is a filtered $A_{\infty}$ functor from $(\Cat,\frak m^0)$ to $(\Cat,\frak m^1)$, that is, 
$\widehat{\frak m}^1\circ\widehat{\Phi} = \widehat{\Phi}\circ\widehat{\frak m}^0$. 
Thus $(\frak m^t,\frak c^t)$ is a pseudo-isotopy from $\frak m^0$ to $\frak m^1$. 
(Note that the functor associated with it by Theorem \ref{thm1313} is $\Phi^t$ itself, by the uniqueness in Theorem \ref{thm1313}.)
\par
The $A_{n,K}$ version is proved in the same way using Lemma \ref{lem138}, and the $\Gamma$-equivariant version follows from 
Lemma \ref{lem1314} (5), since $\exp$ and $\log$ are given by series with rational coefficients.
\end{proof}

\begin{proof}[Proof of Theorem \ref{thm1321}]
Reflexivity: $(\frak m^t,\frak c^t) = (\frak m^0,0)$ is a pseudo-isotopy from $\frak m^0$ to itself.
Symmetry: if $(\frak m^t,\frak c^t)$ is a pseudo-isotopy from $\frak m^0$ to $\frak m^1$, then 
$(\frak m^{1-t},-\frak c^{1-t})$ is a pseudo-isotopy from $\frak m^1$ to $\frak m^0$. 
Transitivity: by Proposition \ref{prop1320}, pseudo-isotopies from $\frak m^0$ to $\frak m^1$ and from $\frak m^1$ to $\frak m^2$ give 
unipotent, cyclic and unital functors $\Phi : (\Cat,\frak m^0) \to (\Cat,\frak m^1)$ and $\Psi : (\Cat,\frak m^1) \to (\Cat,\frak m^2)$. 
The composition $\Psi\circ\Phi$ is unipotent, cyclic and unital, so $\frak m^0$ and $\frak m^2$ are pseudo-isotopic by Proposition \ref{prop1320}.
The same argument applies to the $A_{n,K}$ versions and to the $\Gamma$-equivariant versions.
\par
Here we use that the composition of cyclic functors is cyclic. This is the fact that the composition of maps preserving a symplectic form preserves it
(\cite{Kajiura}); explicitly: let $\omega : B\Cat \to \Lambda_0^{\F}$ be $\omega(x_1\otimes x_2) = \langle x_1,x_2\rangle$ on $B_2\Cat$ and $0$ on the other $B_k\Cat$.
Then Definition \ref{defn133} says $\langle\cdot,\cdot\rangle\circ(\mathcal F\otimes\mathcal F)\circ\Delta = \omega$, where $\mathcal F : B\Cat \to \Cat$ is the sum of the components.
Since the component of $\widehat{\mathcal G\circ\mathcal F}$ is $\mathcal G\circ\widehat{\mathcal F}$ and $\widehat{\mathcal F}$ is a coalgebra map,
$$
\langle\cdot,\cdot\rangle\circ\big((\mathcal G\circ\widehat{\mathcal F})\otimes(\mathcal G\circ\widehat{\mathcal F})\big)\circ\Delta
= \langle\cdot,\cdot\rangle\circ(\mathcal G\otimes\mathcal G)\circ\Delta\circ\widehat{\mathcal F} = \omega\circ\widehat{\mathcal F} = \omega,
$$
where the last equality is the cyclicity of $\mathcal F$ again (the $B_2$ component of $\widehat{\mathcal F}({\bf x})$ is $\sum_c\mathcal F({\bf x}^{2;1}_c)\otimes\mathcal F({\bf x}^{2;2}_c)$).
No sign appears, since the functors are of shifted degree $0$.
\end{proof}

\begin{proof}[Proof of Theorem \ref{thm1317}]
By Theorem \ref{thm1313} (the $A_{n_a,K_a}$ version) the given pseudo-isotopy induces a cyclic, unital, unipotent 
$A_{n_a,K_a}$ isomorphism
$$
F^{(a)} : (\Cat,\frak m^{(a)}) \to (\Cat,\frak m^{(a+1)}\vert_{I_{n_a,K_a}}).
$$
Since $\widehat{F}^{(a)}$ is a chain map, we have $(F^{(a)})^*(\frak m^{(a+1)}\vert_{I_{n_a,K_a}}) = \frak m^{(a)}$.
\par
We construct, by induction on $a$, cyclic, unital, $\mathcal G$-gapped $A_{n_a,K_a}$ structures $\mu^{(a)}$ and 
cyclic, unital, unipotent $A_{n_a,K_a}$ isomorphisms $\Psi^{(a)} : (\Cat,\mu^{(a)}) \to (\Cat,\frak m^{(a)})$ such that 
$\mu^{(a+1)}\vert_{I_{n_a,K_a}} = \mu^{(a)}$.
We put $\mu^{(1)} = \frak m^{(1)}$ and $\Psi^{(1)} = {\rm id}$.
Suppose $\mu^{(a)}$, $\Psi^{(a)}$ are constructed.
By Lemma \ref{lem1316} we extend $F^{(a)}\circ\Psi^{(a)}$ to a cyclic, unital and unipotent family $\Psi^{(a+1)}$ of 
$A_{n_{a+1},K_{a+1}}$ maps, and put $\mu^{(a+1)} = (\Psi^{(a+1)})^*\frak m^{(a+1)}$.
By Lemma \ref{lem1315}, $\mu^{(a+1)}$ is a cyclic, unital $A_{n_{a+1},K_{a+1}}$ structure and 
$\Psi^{(a+1)} : (\Cat,\mu^{(a+1)}) \to (\Cat,\frak m^{(a+1)})$ is an isomorphism.
By Lemma \ref{lem138}, 
$$
\begin{aligned}
\mu^{(a+1)}\vert_{I_{n_a,K_a}} &= (F^{(a)}\circ\Psi^{(a)})^*(\frak m^{(a+1)}\vert_{I_{n_a,K_a}})
= (\Psi^{(a)})^*(F^{(a)})^*(\frak m^{(a+1)}\vert_{I_{n_a,K_a}}) \\
&= (\Psi^{(a)})^*\frak m^{(a)} = \mu^{(a)}.
\end{aligned}
$$
The relation $\Psi^{(a+1)}\vert_{I_{n_a,K_a}} = F^{(a)}\circ\Psi^{(a)}$ holds by construction. If the pseudo-isotopy is that of Proposition \ref{prop1320} for $\Phi^{(a)}$, then $\frak c^t = \log\Phi^{(a)}$ is independent of $t$, 
and the solution of (\ref{form131}) is $\widehat{F}^t = \exp(t\log\widehat{\Phi}^{(a)})$, so that $F^{(a)} = \Phi^{(a)}$.
\par
Now for $(i,k) \in \Z_{\ge 0}^2\setminus\{(0,0),(0,1)\}$ we define $\frak m^{(\infty)}_{k,i} = \mu^{(a)}_{k,i}$ 
for any $a$ with $(i,k) \in I_{n_a,K_a}$. This is independent of $a$, and $\frak m^{(\infty)}$ satisfies 
the $A_{\infty}$ relation, cyclicity and unitality, since they are conditions on each $(i,k)$ which involve only 
indices in $I_{n_a,K_a}$ (Lemma \ref{lem138}).
\par
If all the data are $\Gamma$-equivariant, then $F^{(a)}$ is $\Gamma$-equivariant by Theorem \ref{thm1313} (4), 
$\Psi^{(a+1)}$ is $\Gamma$-equivariant by Lemma \ref{lem1316}, and so is $\mu^{(a+1)}$ by Lemma \ref{lem1315}.
\end{proof}

\begin{proof}[Proof of Lemma \ref{lem1318}]
Since $A$ is $\Lambda^{\Q}_0$-affine and $\Gamma$-equivariant, 
$A({\rm Av}(x)) = \frac{1}{\#\Gamma}\sum_{\sigma}A(\sigma x) = \frac{1}{\#\Gamma}\sum_{\sigma}\sigma(w) = w$.
\end{proof}

\begin{rem}\label{rem13coeff}
The results of this section, except those concerning the unit, hold without change when $\F$ is replaced by a commutative (graded) $\Q$-algebra such as $R^{\rm sup}_{\ell_0}$ 
(Section \ref{sec;CO}), and for structures which are not necessarily unital.
\end{rem}

\section{Unitality}
\label{sec;unit}

The $A_{n,K}$ structures constructed in Section \ref{sec;Ank} are not strictly unital in general.
In this section we make them strictly unital without destroying the cyclic symmetry and the rationality, 
using the homological algebra of cyclic $A_{\infty}$ categories of Section \ref{sec;homologicalalgebra}.

\subsection{Outline}
\label{subsec;unitoutline}

We first explain the idea of the proof.
\par
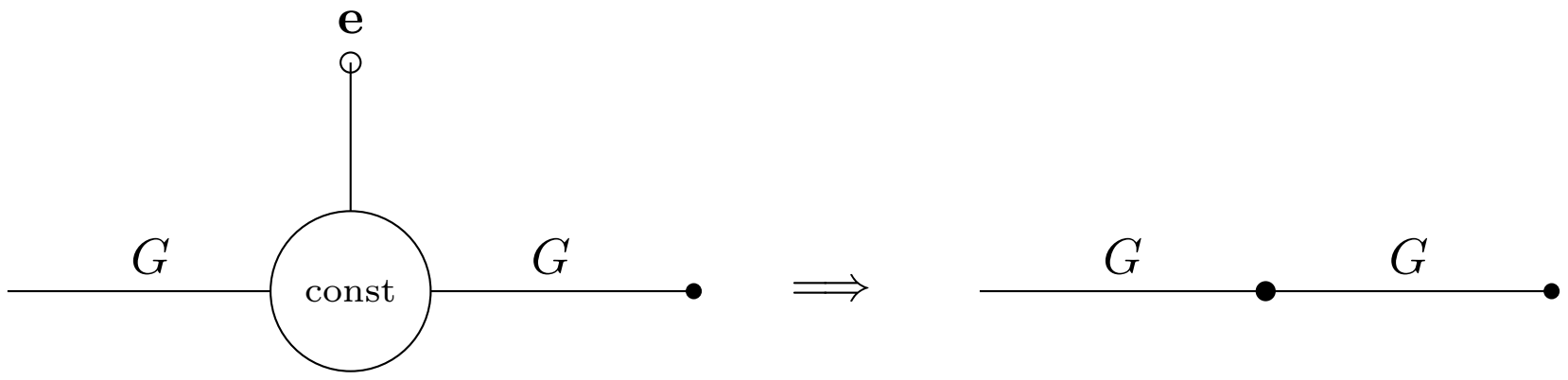
\begin{figure}[h]
\centering
\begin{tikzpicture}[scale=0.8]
\draw (-3,0) -- (-0.7,0); \draw (0.7,0) -- (3,0); \fill (3,0) circle (2pt);
\draw (0,0) circle (0.7); \node at (0,0) {\scriptsize const};
\draw (0,0.7) -- (0,2); \draw (0,2) circle (2.5pt); \node[above] at (0,2.1) {${\bf e}$};
\node[above] at (-1.75,0) {$G$}; \node[above] at (1.75,0) {$G$};
\node at (4.2,0) {$\Longrightarrow$};
\draw (5.5,0) -- (10.5,0); \fill (8,0) circle (2.5pt); \fill (10.5,0) circle (2pt);
\node[above] at (6.75,0) {$G$}; \node[above] at (9.25,0) {$G$};
\end{tikzpicture}
\caption{A trivalent vertex with $\beta(v) = 0$ (a constant disk) to which ${\bf e}$ is attached. Contracting it, the two adjacent edges carrying $G$ are joined, and we obtain an edge carrying the composition $G\circ G$.}
\label{fig14contract}
\end{figure}

{\it (1) The method of \cite{AFOOO} does not apply directly.} 
In \cite[Sections 8 and 12]{AFOOO}, a structure which is cyclic and homotopically unital is first constructed geometrically, and then one passes to the canonical model, 
which is cyclic and strictly unital. This does not work in our situation, for the following reason.
If we choose the Kuranishi structures on $\mathcal M_{k+1}(\beta)$ and the multivalued perturbations to be compatible with the forgetful maps of
the boundary marked points (\cite{fooo09}, \cite{AFOOO}), then the virtual count $[\mathcal M(\Gamma;\vec a)]$ vanishes when ${\bf e}$ is put at an exterior edge
attached to an interior vertex $v$ which remains stable after forgetting the corresponding marked point: the space is the pull-back of a space of
virtual dimension $-1$ by a map with one dimensional fibers.
Therefore the failure of the strict unitality comes only from the trees in which ${\bf e}$ is attached to a trivalent vertex $v$ with $\beta(v) = 0$.
Contracting such $v$, these contributions are identified with the trees in which an edge carries one of the compositions
$$
G\circ P_a, \qquad P^a \circ G, \qquad G\circ G
$$
of the correspondences. In the de Rham model of \cite{AFOOO}, $G$ is the Green operator and these compositions vanish
(the side conditions of the homological perturbation), so the canonical model is strictly unital.
For our simplicial chain $G$ they vanish only up to homology.
(We do not use the compatibility with the forgetful maps in the rest of this paper.) See Figure \ref{fig14contract}.

\par
{\it (2) Obstruction theory.} 
We therefore use a more algebraic method. We replace the structure, by a unipotent cyclic isomorphism defined over $\Q$, by a cyclic and strictly unital one, 
inductively on the components $(i,k)$ (first by the energy, then by the number of inputs), and we study the obstructions to this replacement 
(Theorem \ref{thm;unitstrict}). The only inputs from geometry are the classical part (Lemma \ref{lem;unitclassical}) and, for the vanishing of the obstructions 
of positive energy, the comparison with the cyclic and strictly unital structure of \cite{AFOOO} (Assumption \ref{assump;unitcomp}, which is proved in Section \ref{sec;comparison}).
\par
{\it (3) Without the cyclic symmetry.} 
If we forget the cyclic symmetry, the obstruction at each step lies in the cohomology of the quotient of the Hochschild complex by the reduced (normalized) Hochschild complex. 
Since the reduced Hochschild complex of a unital algebra is quasi-isomorphic to the full one (\cite[Section 1.5]{Loday}; for $A_{\infty}$ algebras see \cite[Section 5.4]{fooo09}, \cite[Lemma 2.1]{Seidel}), 
this quotient is acyclic and all the obstructions vanish. Together with the construction of the structures without unitality in Sections \ref{sec;Ank}--\ref{sec;selfglue}, 
this gives strictly unital, but not necessarily cyclic, structures over $\Q$ (Remark \ref{rem;unithu} (1)).
\par
{\it (4) With the cyclic symmetry.} 
In the cyclic situation the Hochschild complex is replaced by the Connes complex $CC_{\lambda} = CC_{\lambda}(\Cat)$ of the cyclic forms, and the reduced one by the subcomplex 
$\overline{CC}_{\lambda} = \overline{CC}_{\lambda}(\Cat)$ of the normalized forms (Subsection \ref{subsec;unitnormal}). 
The obstruction at each step lies in the cohomology of the quotient $\mathcal Q = \mathcal Q(\Cat) = CC_{\lambda}/\overline{CC}_{\lambda}$.
However, the inclusion $\overline{CC}_{\lambda} \to CC_{\lambda}$ is {\it not} a quasi-isomorphism: by Lemma \ref{lem;unitnormal} below we have an exact sequence
$$
0 \to \overline{CC}_{\lambda} \to CC_{\lambda} \to \mathcal Q \to 0, \qquad H(\mathcal Q) \cong \bigoplus_c HC^*(\F),
$$
where $HC^*(\F) = \F[u]$, $\deg u = 2$, is the cyclic cohomology of the ground field, and the class of $H(\mathcal Q)$ is detected by the values on $({\bf e}_c,\dots,{\bf e}_c)$. 
Thus the reduced cyclic cohomology differs from the cyclic cohomology by the long exact sequence
$$
\cdots \to \overline{HC}^{\,*}(\Cat) \to HC^*(\Cat) \to \bigoplus_c HC^*(\F) \to \overline{HC}^{\,*+1}(\Cat) \to \cdots
$$
(compare \cite[Section 2.2]{Loday}).
The obstructions are the numbers $\langle\frak m_{k,i}({\bf e}_c,\dots,{\bf e}_c),{\bf e}_c\rangle$ (Definition \ref{defn;unitobst}), and the ambiguity of the 
strictly unital structure comes from the periodic part (the cyclic Hamiltonians $u^N$; Remark \ref{rem;unithu} (2)).
\par
{\it (5) Energy zero.} 
The part of energy zero is $\Z$-graded. The obstruction of energy zero with $k$ inputs can be nonzero only if $2-k = n$, which is impossible. 
In other words, in the degrees relevant for the part of energy zero the cyclic cohomology and the reduced cyclic cohomology coincide, and no obstruction appears 
(Lemma \ref{lem;unitparity} (1)). As the first step, we thus make the part of energy zero cyclic and strictly unital (Lemma \ref{lem;unitzero}).
\par
{\it (6) Positive energy.} 
The remaining steps are an induction on the energy. Here the degrees are shifted by the Maslov indices, and the argument by the degrees breaks down. 
(Only a parity argument remains: the obstructions to the existence can be nonzero only when $n$ is even, and the obstructions to the cyclic pseudo-isotopy 
only when $n$ is odd; Lemma \ref{lem;unitparity}.) 
Instead we use that the obstructions vanish over $\R$: over $\R$ the structure is cyclically isomorphic to a cyclic and strictly unital one by the comparison with \cite{AFOOO} 
(Assumption \ref{assump;unitcomp}), and the obstruction is invariant under cyclic unipotent isomorphisms (Proposition \ref{prop;unitinv}).
The vanishing over $\R$ implies the vanishing over $\Q$, since the equation to be solved at each step is linear in the component of the energy under consideration: 
the obstruction is an element of $\Q$ determined by the components already constructed over $\Q$ (Lemma \ref{lem;unitobstvanish}).
Thus the structures can always be made strictly unital over $\Q$ (Corollary \ref{cor;unit}).

\subsection{The classical part}
\label{subsec;unitclassical}

We choose the basis $\{P_a\}$ of Section \ref{sec;moduli} so that, for each connected component $\tilde L_{\kappa}$,
the fundamental cycle $[\tilde L_{\kappa}]$ is one of the basis elements.
(This is possible since $[\tilde L_{\kappa}]$ is a primitive element of $H(\tilde L;\Z)/{\rm Torsion}$.)
We denote it by ${\bf e}_{\kappa}$.\glsadd{syE3ekappa} It represents the constant function $1$ on $\tilde L_{\kappa}$, which is of degree $0$, and its dual
$P^{{\bf e}_{\kappa}}$ is the class of a point of $\tilde L_{\kappa}$.

\begin{lem}\label{lem;unitclassical}
The $A_{n,K}$ structure $\frak m = \frak m^{(n,K)}$ of Section \ref{sec;Ank} has the following properties.
\begin{enumerate}
\item $\frak m_{1,0} = 0$.
\item $\frak m_{2,0}({\bf e},x) = (-1)^{\deg x}\frak m_{2,0}(x,{\bf e}) = x$.
\item $\frak m_{2,0}$ is the cup product (up to sign), and $\overline{\Cat}^{+} := \bigoplus_{\kappa}\Q\,{\bf e}_{\kappa}$ is a direct summand such
that its complement $\overline{\Cat}^{-}$, spanned by the other basis elements and the switching components, is an ideal with respect to $\frak m_{2,0}$.
\end{enumerate}
\end{lem}
\begin{proof}
(1) is proved in Section \ref{sec;kuramulti}.
The only decorated ribbon tree with $\beta = 0$ and $k = 2$ which has a stable interior vertex is the tree with one trivalent vertex $v$ with $\beta(v) = 0$.
Since $\mathcal M_3(0) = \tilde L$ (the constant maps) is transversal and has no obstruction, $[\mathcal M(\Gamma;\vec a)]$ is the intersection number
$P_{a_1}\cdot P_{a_2}\cdot P^{a_0}$, so that $\frak m_{2,0}$ is the intersection product of cycles, that is, the cup product of the Poincar\'e dual classes.
On the diagonal components, (2) and (3) follow, since the fundamental cycle is the unit of the cup product and the classes of positive degree form an ideal.
\par
{\it Constant polygons with switching corners.} We next consider the trees whose vertex is a constant polygon with switching corners. 
Let $x \in X$ be a self-intersection point of $L$ and $i_L^{-1}(x) = \{p,q\}$. A constant map to $x$ from a disk with boundary marked points, 
some of which are switching corners, has its corners alternately at $(p,q)$ and at $(q,p)$, so the number of the corners is even, say $2m$. 
Let $j$ be the number of the other boundary marked points (on the arcs; they are mapped to $p$ or $q$). 
Since $\deg(p,q) + \deg(q,p) = n$, the virtual dimension of the moduli space of such constant polygons is
\begin{equation}\label{form;constpoly}
2m + j - 3 - (m-1)n = (m-1)(2-n) + j - 1,
\end{equation}
while for $m \ge 1$ its actual dimension is $2m + j - 3$ (the positions of the marked points); so the obstruction bundle has rank $(m-1)n$. 
(For $m = 0$, (\ref{form;constpoly}) gives $n + j - 3$, the dimension of the space of constant disks $\mathcal M_j(0)$, which is transversal.)
\par
For $\frak m_{2,0}$ we have $2m + j = 3$, so $m \le 1$, and the case $m = 0$ is treated above. 
If $m = 1$, then $j = 1$, the moduli space is one point and is transversal (the obstruction bundle has rank $0$). 
The arc point is mapped to $p$ (say), and the fiber product with the cycle $P_a$ (if the arc point is an input) or $P^{a_0}$ (if it is the output) is nonempty 
only if the cycle contains $p$. We choose the cycles $P_a$, $P^a$ other than the fundamental cycles $[\tilde L_{\kappa}]$ so that they do not contain the 
preimages of the self-intersection points. Hence the only contributions of the switching components to $\frak m_{2,0}$ are 
$$
\frak m_{2,0}({\bf e},y) = y,\qquad \frak m_{2,0}(y,{\bf e}) = (-1)^{\deg y}y,\qquad \frak m_{2,0}(y,y') = \pm\,[{\rm pt}],
$$
where $y = (p,q)$ or $(q,p)$ is a switching component, $y'$ is the one with the reversed order, and $[{\rm pt}]$ is the class of a point of the 
component of $\tilde L$ containing the arc. (The signs in the first two are those of the unit in \cite[(3.2.19.2)]{fooo09}, as for the diagonal components.) Therefore (2) holds also for the switching components, 
and (3) holds, since the class of a point has degree $n \ge 1$.
\end{proof}

\begin{rem}\label{rem;constpoly}
Constant polygons with $m \ge 2$ may contribute to $\frak m_{k,0}$ with $k = 2m + j - 1 \ge 3$. 
For the operations all of whose arc inputs are ${\bf e}$ (the other cycles do not meet $p$, $q$), the contribution requires that (\ref{form;constpoly}) be $0$, that is,
$$
j = 1 + (m-1)(n-2).
$$
For $n = 1$ this happens only for $m = 2$, $j = 0$ (a constant quadrilateral, contributing to $\frak m_{3,0}$ on the switching components). 
For $n = 2$ it happens for every $m \ge 2$ with $j = 1$, and for $n \ge 3$ with $j = 1 + (m-1)(n-2) \ge 2$. 
If $j \ge 1$, forgetting an arc point labeled by ${\bf e}$ leaves a stable constant polygon, so these contributions would vanish for perturbations compatible with the 
forgetful maps (Subsection \ref{subsec;unitoutline} (1)); we do not use such perturbations, and these contributions are part of the failure of the strict unitality 
which is removed in Theorem \ref{thm;unitstrict}. They do not appear in the obstructions ${\frak o}_{k,i}$, whose inputs are all ${\bf e}$ and whose interior edges are of d-type (Subsection \ref{subsec;unitvanish}).
\end{rem}

\subsection{Cyclic forms and normalized forms}
\label{subsec;unitnormal}

Let $\Cat$ be as in Situation \ref{situ131} with ${\bf e}_c \in \overline{\Cat}(c,c)$.
For a cyclic $\mathcal G$-gapped $A_{n,K}$ structure $\frak m$ we put\glsadd{syM4m}
$$
\mathbb M_{k,i}(x_0,x_1,\dots,x_k) = \langle \frak m_{k,i}(x_1,\dots,x_k),x_0\rangle.
$$
By cyclicity, the form $\mathbb M_{k,i}$ is invariant (with signs) under the cyclic permutations 
of its inputs $(x_0,\dots,x_k)$.
In general, a {\it cyclic form}\index{cyclic form} with $k+1$ inputs is an $\F$-multilinear form $\mathbb F(x_0,x_1,\dots,x_k)$ on the 
cyclically composable sequences of morphisms of $\overline{\Cat}$ such that
$$
\mathbb F(x_0,x_1,\dots,x_k) = (-1)^{*}\,\mathbb F(x_k,x_0,\dots,x_{k-1}),
$$
where $* = \deg' x_0(\deg'x_1 + \dots + \deg' x_k)$.
By the nondegeneracy of the pairing, cyclic forms with $k+1$ inputs correspond bijectively to the maps $\frak f_k$ with $\mathbb F(x_0,\dots,x_k) = \langle\frak f_k(x_1,\dots,x_k),x_0\rangle$ 
which satisfy (\ref{form;cycder}). In particular $\mathbb M_{k,i}$ is a cyclic form, and in the same way a cyclic coderivation $\frak h$ (Remark \ref{rem134}) corresponds to cyclic forms $\mathbb H_{k,i}$.
\par
The point of the following lemma is that, for cyclic structures, inserting ${\bf e}$ as an input is the same as taking the ${\bf e}$-component of the output.

\begin{lem}\label{lem;unitcyclic}
Let $\frak m$ be cyclic and assume Lemma \ref{lem;unitclassical} (2). Then $\frak m$ is strictly unital if and only if
$$
\mathbb M_{k,i}({\bf e},x_1,\dots,x_k) = 0
$$
for all $x_1,\dots,x_k$ and all $(i,k)$ with $k \ge 1$ and $(i,k) \ne (0,2)$.
\end{lem}
\begin{proof}
By the cyclic symmetry, $\langle \frak m_{k,i}(x_1,\dots,x_{j-1},{\bf e},x_{j+1},\dots,x_k),x_0\rangle$ is, up to sign,
$\mathbb M_{k,i}({\bf e},x_{j+1},\dots,x_k,x_0,x_1,\dots,x_{j-1})$. Since the pairing is nondegenerate, the lemma follows.
\end{proof}

A cyclic form $\mathbb F$ with at least two inputs is called {\it normalized}\index{normalized cyclic form} if we have 
$\mathbb F({\bf e},x_1,\dots,x_k) = 0$
(and hence, by cyclicity, it vanishes whenever one of the inputs is ${\bf e}$).
Let $CC_{\lambda}(\Cat)$ be the space of cyclic forms (Connes' complex), with the Hochschild differential $\delta_0$ defined by $\frak m_{2,0}$,
and $\overline{CC}_{\lambda}(\Cat)$ the subspace of normalized forms\glsadd{syC1cclambda} (where we impose no condition on the forms with one input).
By Lemma \ref{lem;unitclassical} (2), $\overline{CC}_{\lambda}(\Cat)$ is a subcomplex. We put
$$
\mathcal Q(\Cat) = CC_{\lambda}(\Cat)/\overline{CC}_{\lambda}(\Cat).
$$

\begin{lem}\label{lem;unitnormal}
Assume Lemma \ref{lem;unitclassical} (2)(3). Then the cohomology of $\mathcal Q(\Cat)$ is isomorphic to
$\bigoplus_{c} HC^*(\F)$, the direct sum of the cyclic cohomology of the ground field, one copy for each object.
More precisely, a cocycle $\mathbb F$ of $\mathcal Q(\Cat)$ with $k+1$ inputs is a coboundary if and only if
$$
\mathbb F({\bf e}_c,{\bf e}_c,\dots,{\bf e}_c) = 0
$$
for all $c$. This number can be nonzero only if $k$ is even, since ${\bf e}_c$ is of odd shifted degree.
\end{lem}
\begin{proof}
The lemma is a version of the standard comparison between the cyclic complex, the normalized cyclic complex and the cyclic homology of the
ground field, which we explained in Subsection \ref{subsec;unitoutline} (4) (see \cite[Sections 2.1 and 2.2]{Loday}). Since we use it for $\Z_2$-graded categories with several objects and for the Connes complex
(rather than the $(b,B)$ bicomplex), we give a proof for safety and completeness.
\par
{\it Reduction to chains.} We first consider one object; the general case is the same, with the letters below labeled by morphisms between objects.
Let $C_*(\overline{\Cat}) = \bigoplus_N\overline{\Cat}^{\otimes(N+1)}$ be the Hochschild chain complex of the graded algebra $(\overline{\Cat},\frak m_{2,0})$,
with the boundary $\delta_H$, and $C^{\lambda}_*(\overline{\Cat})$ its quotient by the cyclic permutations (with the Koszul signs), on which $\delta_H$ induces the boundary.
The space $CC_{\lambda}(\Cat)$ of cyclic forms is the dual of $C^{\lambda}_*(\overline{\Cat})$, and $\delta_0$ is the dual of $\delta_H$.
Let $D \subset C_*(\overline{\Cat})$ be the span of the tensors at least one of whose factors is ${\bf e}$, and $D^{\lambda}$ its image in $C^{\lambda}_*(\overline{\Cat})$.
By Lemma \ref{lem;unitclassical} (2), $D$ and $D^{\lambda}$ are subcomplexes.
The normalized forms are exactly the forms vanishing on $D^{\lambda}$, hence $\mathcal Q(\Cat) = (D^{\lambda})^*$ as complexes.
Since each $\overline{\Cat}^{\otimes(N+1)}$ is finite dimensional and $\F$ is a field, $H(\mathcal Q(\Cat)) = H(D^{\lambda})^*$.
Let $D_0 \subset D$ be the span of the tensors ${\bf e}^{\otimes(N+1)}$, and $D_0^{\lambda}$ its image. Then $D_0$ is the Hochschild complex of the subalgebra $\F{\bf e}$,
and $D_0^{\lambda}$ is its Connes complex, whose homology is $HC_*(\F)$. It suffices to show that $D^{\lambda}/D_0^{\lambda}$ is acyclic.
\par
{\it The filtration.} Write $\overline{\Cat} = \F{\bf e}\oplus\overline{\Cat}^-$ (Lemma \ref{lem;unitclassical} (3)).
The quotient $D/D_0$ is spanned by the tensors whose factors are ${\bf e}$ or elements of $\overline{\Cat}^-$, with at least one factor ${\bf e}$ and at least one factor
in $\overline{\Cat}^-$. Let $r \ge 1$ be the number of the factors in $\overline{\Cat}^-$. Since $\overline{\Cat}^-$ is an ideal, the boundary $\delta_H$ does not increase $r$:
the faces multiplying two factors in $\overline{\Cat}^-$ decrease $r$ by one, and the other faces, in which one of the two factors is ${\bf e}$, preserve $r$.
Hence $r$ defines a finite filtration in each tensor length, compatible with the cyclic permutations, and it suffices to show that the associated graded complexes
are acyclic.
\par
{\it The associated graded complex.} In the associated graded complex the boundary $\delta_{H,{\bf e}}$ consists of the faces in which one of the two factors is ${\bf e}$.
Such a face removes one ${\bf e}$ and does not change the sequence $(\bar a_1,\dots,\bar a_r)$ of the factors in $\overline{\Cat}^-$ (in the cyclic order).
Thus the complex splits according to this sequence, and for a fixed sequence a basis is given by the lengths $(n_1,\dots,n_r)$, $n_j \ge 0$, of the blocks of ${\bf e}$'s
between $\bar a_j$ and $\bar a_{j+1}$ (cyclically), together with the position of the first factor in the Hochschild complex.
We use the usual (unshifted) sign convention for the Hochschild boundary, $\delta_H = \sum_{i=0}^N(-1)^id_i$ on $\overline{\Cat}^{\otimes(N+1)}$, where 
$d_i(a_0\otimes\cdots\otimes a_N) = a_0\otimes\cdots\otimes a_{i-1}\otimes a_ia_{i+1}\otimes a_{i+2}\otimes\cdots\otimes a_N$ for $0 \le i < N$ and 
$d_N(a_0\otimes\cdots\otimes a_N) = \pm\, a_Na_0\otimes a_1\otimes\cdots\otimes a_{N-1}$ (with the Koszul sign), the product $aa'$ being $\frak m_{2,0}(a,a')$ up to sign. 
This gives a complex isomorphic to the one in the 
shifted convention; since ${\bf e}$ is of degree $0$, no Koszul sign appears when a face involves ${\bf e}$ (we may take the representatives in the cyclic quotient 
whose first factor is $\bar a_1$). 
In a block of length $n \ge 1$ there are $n+1$ consecutive faces involving ${\bf e}$ ($\bar a_j\cdot{\bf e}$, the products ${\bf e}\cdot{\bf e}$, and ${\bf e}\cdot\bar a_{j+1}$), 
all of which give the same tensor with a block of length $n-1$, with alternating signs. 
Hence the complex for a fixed cyclic sequence is the quotient, by the finite cyclic group of the rotations preserving the sequence, of the tensor product 
$\bigotimes_{j=1}^r K_{(j)}$, where each $K_{(j)}$ is the complex $\F \leftarrow \F \leftarrow \F \leftarrow \cdots$ (in degrees $n = 0,1,2,\dots$) whose differential 
from degree $n$ to degree $n-1$ is $0$ for $n$ odd and $\pm{\rm id}$ for $n$ even. The homology of $K_{(j)}$ is one dimensional and concentrated in degree $n = 0$. 
By the K\"unneth formula the homology of $\bigotimes_j K_{(j)}$ is concentrated in $(n_1,\dots,n_r) = (0,\dots,0)$, which is the tensor without ${\bf e}$,
and the differential into this term from the terms with $\sum n_j = 1$ is zero.
Hence the subcomplex of $\bigotimes_j K_{(j)}$ spanned by the terms with $\sum n_j \ge 1$, which is the part lying in $D/D_0$, is acyclic.
Since $\F$ is of characteristic $0$, the quotient by a finite group of an acyclic complex on which it acts is acyclic (the quotient is identified with the invariant
part by averaging). Therefore the associated graded complexes of $D^{\lambda}/D_0^{\lambda}$ are acyclic, and so is $D^{\lambda}/D_0^{\lambda}$.
\par
{\it Conclusion.} We have shown $H(D^{\lambda}) \cong H(D_0^{\lambda}) = HC_*(\F)$, the isomorphism being induced by the inclusion $D_0^{\lambda} \subset D^{\lambda}$.
Dually, $H(\mathcal Q(\Cat)) \cong HC^*(\F)$, the isomorphism being induced by the restriction of the forms to the tensors ${\bf e}^{\otimes(k+1)}$, that is, by
$\mathbb F \mapsto \mathbb F({\bf e},\dots,{\bf e})$. With several objects we obtain one copy for each object $c$, detected by $\mathbb F({\bf e}_c,\dots,{\bf e}_c)$, since a
tensor all of whose factors are units involves only one object.
Finally, a cyclic permutation of $k+1$ elements of odd shifted degree has the sign $(-1)^k$, so $\mathbb F({\bf e}_c,\dots,{\bf e}_c) = 0$ unless $k$ is even
(Remark \ref{rem134}).
\end{proof}

\begin{defn}\label{defn;unitobst}
Let $\frak m$ be a cyclic $\mathcal G$-gapped $A_{n,K}$ structure satisfying Lemma \ref{lem;unitclassical} (2), and assume that
$\frak m$ is strictly unital for all the components $(i',k')$ smaller than $(i,k)$ in the order of Lemma \ref{lem138}.
We call
$$
{\frak o}_{k,i}(\frak m;c) = \mathbb M_{k,i}({\bf e}_c,\dots,{\bf e}_c) = \langle \frak m_{k,i}({\bf e}_c,\dots,{\bf e}_c),{\bf e}_c\rangle \in \F
$$
the {\it obstruction to the cyclic strict unitality}\index{obstruction!to the cyclic strict unitality}\glsadd{syO7o} at $(i,k)$.
For a cyclic $\mathcal G$-gapped pseudo-isotopy $(\frak m^t,\frak c^t)$ such that $\frak m^0$, $\frak m^1$ are strictly unital, we define in the same way
\begin{equation}\label{form;unitpiobst}
{\frak o}_{k,i}(\frak m^t,\frak c^t;c) = \int_0^1\langle \frak c^t_{k,i}({\bf e}_c,\dots,{\bf e}_c),{\bf e}_c\rangle\,dt \in \F,
\end{equation}
which we call the {\it obstruction to the cyclic pseudo-isotopy}\index{obstruction!to the cyclic pseudo-isotopy} at $(i,k)$.
\end{defn}
The obstructions are cohomology classes, not cochains.
Under the assumption of Definition \ref{defn;unitobst}, the cyclic form $\mathbb M_{k,i}$ defines a cocycle of $\mathcal Q(\Cat)$ (see the proof of Theorem \ref{thm;unitstrict}), 
and by Lemma \ref{lem;unitnormal} the numbers ${\frak o}_{k,i}(\frak m;c)$, $c \in {\rm Ob}(\Cat)$, are the coordinates of its class in 
$H(\mathcal Q(\Cat)) \cong \bigoplus_c HC^*(\F)$. So ${\frak o}_{k,i}(\frak m;c) = 0$ for all $c$ means that the class of $\mathbb M_{k,i}$ vanishes, 
that is, $\mathbb M_{k,i}$ is normalized modulo the image of $\delta_0$; it does not mean that $\mathbb M_{k,i}$ is normalized.
For a pseudo-isotopy, the cyclic form $\mathbb C_{k,i}$ of $\frak c^t_{k,i}$ defines a cocycle of the complex $\mathcal Q(\Cat)\otimes\Omega_{\rm poly}([0,1])$ (with the differential 
$\delta_0 + d/dt$) with the boundary condition that the $\Omega^0$ component vanishes at $t = 0,1$, since $\frak m^0$, $\frak m^1$ are strictly unital. 
The cohomology of this relative complex is $\bigoplus_c HC^*(\F)\otimes H^1([0,1],\{0,1\};\F) \cong \bigoplus_cHC^*(\F)$, the isomorphism being given by the 
integration over $[0,1]$ and the values on $({\bf e}_c,\dots,{\bf e}_c)$. Thus (\ref{form;unitpiobst}) are the coordinates of the class of this cocycle in the 
relative cohomology.

\subsection{Strictification}
\label{subsec;unitstrict}

\begin{thm}\label{thm;unitstrict}
Let $\Cat$ be as in Situation \ref{situ131} and $\frak m$ a cyclic $\mathcal G$-gapped filtered $A_{n,K}$ (or $A_{\infty}$) structure on $\Cat$ satisfying
Lemma \ref{lem;unitclassical} (2)(3).
\begin{enumerate}
\item Suppose that, in the inductive construction below, all the obstructions ${\frak o}_{k,i}$ vanish, that is, the classes of $\mathbb M_{k,i}$ in $H(\mathcal Q(\Cat)) \cong \bigoplus_cHC^*(\F)$ vanish.
Then there exists a unipotent cyclic $A_{n,K}$ isomorphism $\Phi$ such that $\Phi^*\frak m$ is strictly unital.
\item Let $(\frak m^t,\frak c^t)$ be a cyclic (not necessarily unital) $\mathcal G$-gapped pseudo-isotopy such that $\frak m^0$ and $\frak m^1$ are strictly unital.
Suppose that all the obstructions to the cyclic pseudo-isotopy (\ref{form;unitpiobst}) vanish (in the inductive construction), that is, the classes in the relative cohomology 
$H(\mathcal Q(\Cat)\otimes\Omega_{\rm poly}([0,1]),\,\text{boundary condition at } t = 0,1) \cong \bigoplus_cHC^*(\F)$ vanish.
Then there exists a cyclic and unital pseudo-isotopy from $\frak m^0$ to $\frak m^1$.
\item If the data are $\Gamma$-equivariant, then $\Phi$ in (1) and the pseudo-isotopy in (2) can be taken $\Gamma$-equivariant.
\end{enumerate}
All the maps are defined over the ground field $\F$ of the given data. In particular they are defined over $\Q$ if the data are.
\end{thm}
\begin{proof}
(1) We construct $\Phi$ as a composition of the maps $\exp(\frak h)$, where $\frak h$ is a cyclic coderivation with only one nonzero component,
by induction on $(i,k)$ in the order of Lemma \ref{lem138} (first by the energy $\lambda_i$, then by $k$).
Suppose that $\frak m$ is strictly unital for all $(i',k') < (i,k)$, $k' \ge 1$.
\par
We consider the $A_{\infty}$ relation at $(i,k+1)$. Since $\frak m_{0,0} = \frak m_{1,0} = 0$, it is written as
$$
\delta_0\,\mathbb M_{k,i} + \sum \mathbb M_{k_1,i_1}\circ \mathbb M_{k_2,i_2} = 0,
$$
where the second term is the sum over $(i_1,k_1)$, $(i_2,k_2)$ which are both smaller than $(i,k)$ and different from $(0,2)$.
(The terms involving $\frak m_{2,0}$ and $\frak m_{k,i}$ are $\delta_0\mathbb M_{k,i}$. A term containing $\frak m_{0,i'}$ with $i' > 0$ has the other factor of
smaller energy.)
By the induction hypothesis each factor in the sum is normalized, hence so is the sum, and so is $\delta_0\,\mathbb M_{k,i}$, since putting ${\bf e}$ to any argument of
the composition puts it to an argument of one of the factors.
Therefore the class $[\mathbb M_{k,i}]$ of $\mathbb M_{k,i}$ in $\mathcal Q(\Cat)$ is a cocycle.
By Lemma \ref{lem;unitnormal} and the vanishing of ${\frak o}_{k,i}$, it is a coboundary: there exists a cyclic form $\mathbb H$ with $k$ inputs
such that $\mathbb M_{k,i} - \delta_0\mathbb H$ is normalized.
Let $\frak h$ be the cyclic coderivation of shifted degree $0$ whose only nonzero component is $T^{\lambda_i}\frak h_{k-1,i}$ corresponding to $\mathbb H$.
Note that $(i,k-1) \ne (0,0),(0,1)$, since $k \ge 3$ if $i = 0$.
We replace $\frak m$ by $\exp(\frak h)^*\frak m$ (Lemma \ref{lem1315}, which does not use unitality for this statement).
The components $(i',k')$ of the new structure with $(i',k') < (i,k)$ do not change, and the $(i,k)$ component becomes $\mathbb M_{k,i} \pm \delta_0\mathbb H$;
indeed the other compositions of $\frak h$ with $\frak m$ have either energy larger than $\lambda_i$, or energy $\lambda_i$ and more than $k$ inputs,
since $\frak m_{0,0} = \frak m_{1,0} = 0$. Choosing the sign of $\mathbb H$, the new structure is strictly unital up to $(i,k)$.
\par
For the $A_{n,K}$ version only finitely many steps are needed. For the $A_{\infty}$ version, the infinite composition converges in the
$T$-adic topology (as in the proof of Lemma \ref{lem1314}), since only finitely many steps are performed for each energy.
\par
(2) We regard the pseudo-isotopy as a cyclic $A_{\infty}$ structure on ${\rm Poly}(\Cat)$ (Remark \ref{rem1311} and Proposition \ref{prop1312}),
whose $\frak m_{1,0}$ is the de Rham differential $d/dt$. We apply the same induction, using the complex $\mathcal Q(\Cat)\otimes\Omega_{\rm poly}([0,1])$ with
the differential $\delta_0 + d/dt$, and the subcomplex of the forms whose $\Omega^0$ component vanishes at $t = 0,1$.
Its cohomology is $\bigoplus_c HC^*(\F)\otimes H^*([0,1],\{0,1\};\F)$, and the class is detected by the integral in Definition \ref{defn;unitobst}.
Since $\frak m^0$ and $\frak m^1$ are already strictly unital, the defects vanish at $t = 0,1$, and we can take $\mathbb H$ in this subcomplex.
Then the corresponding automorphism of ${\rm Poly}(\Cat)$ is the identity at $t = 0,1$, and we obtain a cyclic unital pseudo-isotopy with the same end points. 
(The polynomiality in $t$ is preserved, since all the operations are $\Omega_{\rm poly}([0,1])$-linear.)
Here we use that the contracting homotopy of the acyclic part of $\mathcal Q(\Cat)$ in the proof of Lemma \ref{lem;unitnormal} is defined by inserting
${\bf e}$ and by $\frak m_{2,0}$, and hence is $\Omega_{\rm poly}([0,1])$-linear and anticommutes with $d/dt$.
\par
(3) We average $\mathbb H$ over $\Gamma$ (Lemma \ref{lem1318}). Since $\delta_0$, the normalization condition and the obstruction are $\Gamma$-equivariant, the averaged
form has the same property.
\end{proof}

\subsection{Vanishing and invariance of the obstructions}
\label{subsec;unitvanish}

\subsubsection{Degree and parity}

All the constructions in Sections \ref{sec;Ank}, \ref{sec;Ainfty} and in Theorem \ref{thm;unitstrict} are compatible with the decomposition of the
operations according to the classes $\beta$ (at least according to the pairs $(\omega(\beta),\mu(\beta))$).
The operations $\frak m_{k,\beta}$ and the operations $\frak c_{k,\beta}$ of pseudo-isotopies (and the coderivations $\frak h_{k,\beta}$) change the cohomological
degree by $2-k-\mu(\beta)$ and $1-k-\mu(\beta)$, respectively.
Since $\tilde L$ is relatively spin, it is orientable, so the Maslov index of a disk without switching corners is even, and the whole construction is
$\Z_2$-graded with coefficients of even degree.
We remark that only disks without switching corners appear in the obstructions, since all the exterior edges carry ${\bf e}$ and all the interior edges are of
d-type.

\begin{lem}\label{lem;unitparity}
\begin{enumerate}
\item {\rm (Energy zero)} The obstructions ${\frak o}_{k,0}$ and the obstructions to the cyclic pseudo-isotopy ${\frak o}_{k,0}(\frak m^t,\frak c^t)$ in (\ref{form;unitpiobst}) vanish.
\item {\rm (Absolute obstruction)} ${\frak o}_{k,\beta}$ can be nonzero only if $k$ is even, $\mu(\beta) = 2-n-k \le -n$ and $n$ is even.
\item {\rm (Pseudo-isotopy obstruction)} The obstruction to the cyclic pseudo-isotopy (\ref{form;unitpiobst}) at $(\beta,k)$ can be nonzero only if $k$ is even,
$\mu(\beta) = 1-n-k \le -n$ and $n$ is odd.
\end{enumerate}
\end{lem}
\begin{proof}
Since ${\bf e}$ is of degree $0$ and $\langle\cdot,{\bf e}\rangle$ is nonzero only on the classes of degree $n$, the absolute obstruction at $(\beta,k)$
can be nonzero only if $2-k-\mu(\beta) = n$, and the obstruction to the cyclic pseudo-isotopy only if $1-k-\mu(\beta) = n$.
A cyclic form whose inputs are all equal to ${\bf e}$, which is of odd shifted degree, vanishes unless the number of inputs is odd,
that is, unless $k$ is even (Lemma \ref{lem;unitnormal}). This holds both for $\frak m$ and for $\frak c$, since the sign of the cyclic symmetry is the same for both 
(Remark \ref{rem134}).
(1) For $\beta = 0$ we have $\mu = 0$, and $2-k = n$, $1-k = n$ are impossible for $k \ge 1$, $n \ge 1$.
(2)(3) Since $k$ and $\mu(\beta)$ are even, the equalities imply $n \equiv 0$ and $n \equiv 1$ modulo $2$, respectively.
The inequalities follow from $k \ge 2$ (for (2), with $\beta \ne 0$ if $k = 2$) and $k \ge 1$ (for (3)).
\end{proof}

In particular, for each $n$ only one of the two kinds of obstructions can be nonzero.
We also note the following consequence of (1).

\begin{lem}\label{lem;unitzero}
The energy zero part $\{\frak m_{k,0}\}$ of $\frak m^{(n,K)}$ is isomorphic, by a cyclic unipotent isomorphism of energy zero defined over $\Q$, to a cyclic and
strictly unital one. The latter is unique up to cyclic and unital pseudo-isotopy over $\Q$, and is independent of the choices of $G$ and $P_a$ in the same sense.
\end{lem}
\begin{proof}
The existence follows from Theorem \ref{thm;unitstrict} (1) applied for $i = 0$, and the uniqueness from Theorem \ref{thm;unitstrict} (2) applied to the pseudo-isotopy
obtained from the isomorphism by the construction of Proposition \ref{prop1320}, since all the obstructions vanish by Lemma \ref{lem;unitparity} (1).
(Here the steps of the construction preserve the $\Z$-grading, which exists for $\beta = 0$.)
For the independence of the choices we use the functor constructed in Section \ref{sec;Ainfty}, restricted to $\beta = 0$.
\end{proof}

\subsubsection{Invariance of the absolute obstruction}

\begin{prop}\label{prop;unitinv}
Assume that $n$ is even. Let $\frak m_A$, $\frak m_B$ be cyclic $\mathcal G$-gapped $A_{n,K}$ structures on $\Cat$ over a field $\F' \supseteq \Q$, which satisfy
Lemma \ref{lem;unitclassical} (2)(3) and are strictly unital for all the components smaller than $(i,k)$.
Suppose that there exists a cyclic unipotent $A_{n,K}$ isomorphism from $\frak m_A$ to $\frak m_B$.
Then ${\frak o}_{k,i}(\frak m_A) = {\frak o}_{k,i}(\frak m_B)$.
\end{prop}
\begin{proof}
By the construction of Proposition \ref{prop1320} (which does not use unitality) we obtain a cyclic pseudo-isotopy $(\frak m^t,\frak c^t)$ from $\frak m_A$ to $\frak m_B$.
We apply the induction in the proof of Theorem \ref{thm;unitstrict} (2) to the components smaller than $(i,k)$ only.
The obstructions are the obstructions to the cyclic pseudo-isotopy (\ref{form;unitpiobst}), which vanish by Lemma \ref{lem;unitparity} (3) since $n$ is even.
We thus obtain a cyclic pseudo-isotopy $(\widetilde{\frak m}^t,\widetilde{\frak c}^t)$ from $\frak m_A$ to $\frak m_B$ such that $\widetilde{\frak m}^t$ and $\widetilde{\frak c}^t$
are strictly unital (that is, $\widetilde{\frak c}^t(\dots,{\bf e},\dots) = 0$) for all the components smaller than $(i,k)$.
\par
We show that $\frac{d}{dt}\langle\widetilde{\frak m}^t_{k,i}({\bf e},\dots,{\bf e}),{\bf e}\rangle = 0$.
By Definition \ref{defn1310} (5), the left hand side is the sum of the terms $\langle \widetilde{\frak c}(\dots\widetilde{\frak m}(\dots)\dots),{\bf e}\rangle$ and
$\langle \widetilde{\frak m}(\dots\widetilde{\frak c}(\dots)\dots),{\bf e}\rangle$ with all the inputs equal to ${\bf e}$, whose components add up to $(i,k)$.
Since $\widetilde{\frak c}_{0,0} = \widetilde{\frak c}_{1,0} = \widetilde{\frak m}_{0,0} = \widetilde{\frak m}_{1,0} = 0$, both components are smaller than $(i,k)$.
\begin{enumerate}
\item If the inner operation receives an input ${\bf e}$, it vanishes, unless it is $\widetilde{\frak m}_{2,0}({\bf e},{\bf e}) = {\bf e}$.
\item Otherwise the inner operation has no input. If it is $\widetilde{\frak m}_{0,j}$ or $\widetilde{\frak c}_{0,j}$ ($j > 0$), the outer operation has $k+1 \ge 3$ inputs,
$k$ of which are ${\bf e}$, and it has smaller energy; hence it vanishes.
\item In the remaining terms the outer operation receives the output of the inner one and some ${\bf e}$'s. If it receives an ${\bf e}$, it vanishes unless it is
$\widetilde{\frak m}_{2,0}$. If it receives no ${\bf e}$, it is $\widetilde{\frak m}_{1,j}$ or $\widetilde{\frak c}_{1,j}$, and by the cyclic symmetry
$\langle\widetilde{\frak m}_{1,j}(w),{\bf e}\rangle = \pm\langle\widetilde{\frak m}_{1,j}({\bf e}),w\rangle = 0$, and similarly for $\widetilde{\frak c}$.
\end{enumerate}
Therefore only the terms in which one of the two operations is $\widetilde{\frak m}_{2,0}$ remain, and their sum is $(\delta_0\mathbb C)({\bf e},\dots,{\bf e})$,
where $\mathbb C$ is the cyclic form of $\widetilde{\frak c}^t_{k-1,i}$. It vanishes, since $\mathbb C({\bf e},\dots,{\bf e})$ has $k$ (even) inputs
(Lemma \ref{lem;unitnormal}). Hence ${\frak o}_{k,i}(\widetilde{\frak m}^t)$ is independent of $t$, which implies the proposition.
\end{proof}

\subsubsection{Comparison with the de Rham model}

\begin{assump}\label{assump;unitcomp}
For each $(n,K)$, the structure $\frak m^{(n,K)}\otimes_{\Q}\R$ on $H(R;\R)$ is isomorphic, by a cyclic unipotent $A_{n,K}$ isomorphism defined over $\R$,
to a cyclic and strictly unital $\mathcal G$-gapped $A_{n,K}$ structure.
\end{assump}

\begin{rem}\label{rem;unitcomp}
Assumption \ref{assump;unitcomp} holds by Theorem \ref{thm;comparison}, which is proved in Section \ref{sec;comparison} by comparing $\frak m^{(n,K)}\otimes\R$ with
the cyclic and strictly unital structure of \cite{AFOOO}. We keep it as an assumption in this section, since its proof uses the de Rham model and
CF-perturbations, which are not used elsewhere.
\end{rem}

\begin{lem}\label{lem;unitobstvanish}
\begin{enumerate}
\item If $n$ is odd, then all the absolute obstructions vanish in the induction of
Theorem \ref{thm;unitstrict} (1) applied to $\frak m^{(n,K)}$, for any choices.
\item If $n$ is even and Assumption \ref{assump;unitcomp} holds, then the absolute obstructions vanish in the induction of
Theorem \ref{thm;unitstrict} (1) applied to $\frak m^{(n,K)}$ over $\Q$, for any choices.
\item If $n$ is even, then all the obstructions to the cyclic pseudo-isotopy vanish in Theorem \ref{thm;unitstrict} (2).
\end{enumerate}
\end{lem}
\begin{proof}
(1) and (3) follow from Lemma \ref{lem;unitparity}.
(2) Suppose that the induction (over $\Q$) has been performed for the components smaller than $(i,k)$, and let $\frak m_A$ be the resulting structure.
By Assumption \ref{assump;unitcomp} there is a cyclic unipotent isomorphism over $\R$ from $\frak m_A\otimes\R$ to a strictly unital structure $\frak m_B$.
By Proposition \ref{prop;unitinv} (applied over $\F' = \R$), ${\frak o}_{k,i}(\frak m_A) = {\frak o}_{k,i}(\frak m_B) = 0$.
Since ${\frak o}_{k,i}(\frak m_A)$ is computed over $\Q$, the induction can be continued over $\Q$.
\end{proof}

\begin{rem}\label{rem;unithu}
(1) Without cyclicity there is no obstruction: the normalized Hochschild complex is quasi-isomorphic to the full Hochschild complex
for any unital algebra, and the same induction gives a strictly unital structure. This is the canonical model version of the statement that
a homotopy unit can be replaced by a strict unit (\cite[Section 5.4]{fooo09}; see also \cite[Lemma 2.1]{Seidel}).
The obstructions appear only because the periodic part $HC^*(\F)$ of the cyclic cohomology is not represented by normalized cyclic forms.
\par
(2) When $n$ is odd, the obstructions to the cyclic pseudo-isotopy may be nonzero. They describe the ambiguity of the strictly unital structure: two strictly unital structures
which are cyclically isomorphic need not be pseudo-isotopic as unital structures.
These obstructions (\ref{form;unitpiobst}) correspond to the cyclic Hamiltonians
$g = \gamma T^{\lambda}u^N$ ($N$ odd) depending only on the coordinate $u$ of ${\bf e}$, that is, to the cyclic coderivations $g$ of shifted degree $0$ whose only nonzero 
cyclic form is $\gamma T^{\lambda}\,\mathbb U_N$, the form which is nonzero only on $({\bf e},\dots,{\bf e})$ (see the proof of Corollary \ref{cor;unit} (2)).
Put $\Phi = \exp(\widehat g)$. It is a cyclic unipotent isomorphism, and it changes a structure $\frak m$ to $\widehat{\Phi}^{-1}\circ\widehat{\frak m}\circ\widehat{\Phi}$.
In the coordinates, $\Phi$ is the substitution $v \mapsto v + N\gamma T^{\lambda}u^{N-1}$ of the coordinate $v$ of the point class, and it does not change the part of
the cyclic potential depending only on $u$.
Thus this change does not change the isomorphism class of $\frak m$ as a cyclic filtered $A_{\infty}$ structure. 
However, $\Phi$ is not unital if $\gamma \ne 0$, since it does not preserve ${\bf e}$, and the two structures need not be pseudo-isotopic 
as unital structures (compare Proposition \ref{prop1320}, where the functor is required to be unital).
Since the absolute obstructions vanish for $n$ odd, the ambiguity can be absorbed by changing the strictification of one of the structures
(Corollary \ref{cor;unit} (2)).
\par
(3) An alternative to the use of Assumption \ref{assump;unitcomp} would be a geometric construction of a {\it cyclic} homotopy unit over $\Q$
(\cite[Definition 3.3.2 and Section 7.3]{fooo09}), compatible with the trivalent vertices with $\beta = 0$ in Subsection \ref{subsec;unitoutline} (1).
\end{rem}

\subsection{Consequences}
\label{subsec;unitcons}

We say that {\it the unit obstructions vanish}\index{unit obstructions vanish} if either $n$ is odd, or
$n$ is even and Assumption \ref{assump;unitcomp} holds. By Theorem \ref{thm;comparison}, the unit obstructions always vanish.

\begin{cor}\label{cor;unit}
Assume that the unit obstructions vanish.
\begin{enumerate}
\item The cyclic $\mathcal G$-gapped $A_{n,K}$ structure $\frak m^{(n,K)}$ of Section \ref{sec;Ank} is isomorphic, by a unipotent cyclic $A_{n,K}$ isomorphism defined over $\Q$,
to a cyclic, strictly unital, $\mathcal G$-gapped $A_{n,K}$ structure defined over $\Q$.
\item Let $\frak m^0$, $\frak m^1$ be cyclic, strictly unital, $\mathcal G$-gapped $A_{n,K}$ structures on $\Cat$ obtained as in (1), and suppose that there exists a
unipotent and cyclic (not necessarily unital) $A_{n,K}$ functor $\Phi : (\Cat,\frak m^0) \to (\Cat,\frak m^1)$ defined over $\Q$.
Then, after replacing $\frak m^1$ by another strictly unital structure obtained as in (1) from the same $\frak m^{(n,K)}$ if $n$ is odd,
$\frak m^0$ and $\frak m^1$ are pseudo-isotopic as cyclic, unital, $\mathcal G$-gapped $A_{n,K}$ structures over $\Q$.
In particular there exists a unipotent, cyclic and unital $A_{n,K}$ functor from $\frak m^0$ to $\frak m^1$.
If $n$ is even, no replacement is necessary.
The same holds when $\frak m^1$ is an $A_{n',K'}$ structure with $(n,K) \le (n',K')$ and $\Phi$ is an $A_{n,K}$ functor to its restriction to $I_{n,K}$; 
then $\frak m^1$ is replaced as an $A_{n',K'}$ structure.
\end{enumerate}
\end{cor}
\begin{proof}
(1) follows from Lemma \ref{lem;unitclassical}, Theorem \ref{thm;unitstrict} (1) and Lemma \ref{lem;unitobstvanish} (1)(2).
\par
(2) The construction in the proof of Proposition \ref{prop1320} (the `if' part) applies to $\Phi$ without assuming unitality, and gives a cyclic pseudo-isotopy
$\frak m^t = \exp(t\log\Phi)_*\frak m^0$, $\frak c^t = \log\Phi$ from $\frak m^0$ to $\frak m^1$, which is not necessarily unital.
If $n$ is even, Theorem \ref{thm;unitstrict} (2) and Lemma \ref{lem;unitobstvanish} (3) give a cyclic unital pseudo-isotopy
with the same end points.
\par
Suppose that $n$ is odd. We work with the functor $\Phi$ itself rather than with the pseudo-isotopy, which avoids the concatenation of pseudo-isotopies
(Remark \ref{rem1322}). By Lemma \ref{lem1314} we write $\widehat{\Phi} = \exp\widehat{\frak h}$, where $\frak h$ is a cyclic coderivation of shifted degree $0$ with
$\frak h_{0,0} = \frak h_{1,0} = 0$, and we denote by $\mathbb H$ its cyclic forms. By Lemma \ref{lem1314} (3), applied componentwise, $\Phi$ is unital for the
components smaller than a given one if and only if $\mathbb H$ is normalized for those components.
We modify $\Phi$, and $\frak m^1$, by induction on the components (in the order of Lemma \ref{lem138}) so that $\mathbb H$ becomes normalized.
\par
Suppose that $\mathbb H$ is normalized for the components smaller than $(i,N)$ (forms with $N$ inputs), and consider $\mathbb H_{N,i}$.
The equation $\widehat{\frak m}^1 = \exp(\widehat{\frak h})\,\widehat{\frak m}^0\exp(-\widehat{\frak h})$ at the component with $N+1$ inputs and energy $\lambda_i$ reads
$$
\delta_0\mathbb H_{N,i} = \mathbb M^1 - \mathbb M^0 - R,
$$
up to sign, where $R$ consists of the terms involving only the components of $\frak h$ smaller than $(i,N)$. 
The right hand side is normalized, since $\frak m^0$, $\frak m^1$ are strictly unital and the smaller components of $\mathbb H$ are normalized.
Hence the class of $\mathbb H_{N,i}$ in $\mathcal Q(\Cat)$ is a cocycle, and by Lemma \ref{lem;unitnormal}
$$
\mathbb H_{N,i} \equiv \delta_0\mathbb K + \rho\,\mathbb U_N \mod \overline{CC}_{\lambda}(\Cat),
$$
where $\mathbb K$ is a cyclic form with $N-1$ inputs, $\rho \in \F$, and $\mathbb U_N$ is the form which is nonzero only on $({\bf e},\dots,{\bf e})$, with value $1$
(with several objects, a sum over the objects). By Lemma \ref{lem;unitparity}, $\rho$ can be nonzero only if $N$ is odd and $n$ is odd.
\begin{enumerate}
\item {\it The exact part.} Let $\frak k$ be the cyclic coderivation with the only component $T^{\lambda_i}\frak k_{N-2,i}$ corresponding to $\mathbb K$, and put
$\frak X = [\frak m^0,\frak k]$. Since $[\frak m^0,\frak m^0] = 0$, we have $[\frak X,\frak m^0] = 0$, so $\exp(\widehat{\frak X})$ is a cyclic unipotent automorphism of
$(\Cat,\frak m^0)$. We replace $\Phi$ by $\Phi\circ\exp(-\widehat{\frak X})$, which is again a cyclic unipotent functor from $\frak m^0$ to $\frak m^1$.
By the Baker--Campbell--Hausdorff formula, its logarithm is $\frak h - \frak X$ plus brackets, which are of components larger than $(i,N)$;
the component $(i,N)$ of $\frak X$ is $\delta_0\mathbb K$, and the smaller components of $\frak X$ vanish.
Hence the new $\mathbb H_{N,i}$ is congruent to $\rho\,\mathbb U_N$ modulo normalized forms, and the smaller components are unchanged.
\item {\it The periodic part.} Let $g$ be the cyclic Hamiltonian $\rho\,T^{\lambda_i}u^N$, that is, the cyclic coderivation of shifted degree $0$ whose only nonzero
cyclic form is $\rho\,T^{\lambda_i}\mathbb U_N$ (Remark \ref{rem;unithu} (2)). We replace $\Phi$ by $\exp(-\widehat g)\circ\Phi$ and $\frak m^1$ by
$\exp(-\widehat g)_*\frak m^1 = \exp(-\widehat g)\,\widehat{\frak m}^1\exp(\widehat g)$.
By the Baker--Campbell--Hausdorff formula the logarithm of the new $\Phi$ is $\frak h - g$ plus brackets of $g$ with the components of $\frak h$, which are of components
larger than $(i,N)$ (they have either larger energy, or energy $\lambda_i$ and more inputs, since $\frak h_{0,0} = \frak h_{1,0} = 0$).
Hence the new $\mathbb H$ is normalized up to $(i,N)$.
The new $\frak m^1$ coincides with the old one for the components up to the one with $N+1$ inputs and energy $\lambda_i$: the first order change is
$[\frak m^1, g]$, whose component with $N+1$ inputs and energy $\lambda_i$ is $\rho\,\delta_0\mathbb U_N = 0$ (an all-${\bf e}$ form with an even number of inputs),
and the other components of the change are larger.
\item {\it Restoring the strict unitality of $\frak m^1$.} The new $\frak m^1$ may fail to be strictly unital at the larger components.
Since $n$ is odd, all the absolute obstructions vanish (Lemma \ref{lem;unitparity} (2)), so Theorem \ref{thm;unitstrict} (1) gives a cyclic unipotent isomorphism $\Theta$,
whose logarithm has only components larger than $(i,N)$, such that $\Theta^*\frak m^1$ is strictly unital.
We replace $\frak m^1$ by $\Theta^*\frak m^1$ and $\Phi$ by $\Theta^{-1}\circ\Phi$. This changes the logarithm of $\Phi$ only at the components larger than $(i,N)$.
\end{enumerate}
We then continue the induction. For the $A_{n,K}$ version only finitely many steps are needed. All the steps are defined over $\Q$ (and are
$\Gamma$-equivariant if the data are, by averaging as in Theorem \ref{thm;unitstrict} (3)).
At the end, $\Phi$ is a unipotent, cyclic and unital functor from $\frak m^0$ to a strictly unital structure $\frak m^1$ obtained from the original one as in (1),
and Proposition \ref{prop1320} gives a cyclic unital pseudo-isotopy.
The statement on the unital functor follows from Theorem \ref{thm1313}.
When $\frak m^1$ is an $A_{n',K'}$ structure as in the last statement, the same argument applies: the replacements in (2) and (3) above are performed on $\frak m^1$ 
as an $A_{n',K'}$ structure, and in (3) Theorem \ref{thm;unitstrict} (1) is applied to the $A_{n',K'}$ structure, whose obstructions vanish since $n$ is odd.
\end{proof}

\begin{rem}\label{rem;unitreplace}
In the homotopy inductive limit (Theorem \ref{thm1317}) with $n$ odd, we apply Corollary \ref{cor;unit} (2) to $\frak m^{(a)}$ and $\frak m^{(a+1)}$, 
and $\frak m^{(a+1)}$ is replaced at the $a$-th step. We define the sequence inductively in this way; each structure is replaced only once, 
and Theorem \ref{thm1317} applies to the resulting sequence.
\end{rem}

\section{Construction of cyclic $A_{n,K}$ functors}
\label{sec;Ainfty}

In this section we prove that the $A_{n,K}$ structures constructed in Section \ref{sec;Ank} are independent of the choices of 
Kuranishi structures and multivalued perturbations, up to pseudo-isotopy. 
By Proposition \ref{prop1320}, it suffices to construct a unipotent, cyclic and unital $A_{n,K}$ functor between them. 
We construct it using the moduli spaces of time-ordered products, following \cite[Section 4.6]{fooo09}.

\begin{thm}\label{thm15main}
Let $\frak m^{(n,K)}_0$ and $\frak m^{(n,K)}_1$ be the cyclic $\mathcal G$-gapped $A_{n,K}$ structures on $H(R;\Q)$ obtained in Section \ref{sec;Ank} 
from two choices of Kuranishi structures on $\mathcal M_{k+1}(\beta)$ and of multivalued perturbations 
(with the same cycles $P_a$ and the same chain $G$). 
Then there exists a unipotent, cyclic and unital $A_{n,K}$ functor 
$$
\Phi : (H(R;\Q),\frak m^{(n,K)}_0) \to (H(R;\Q),\frak m^{(n,K)}_1).
$$

In particular $\frak m^{(n,K)}_0$ and $\frak m^{(n,K)}_1$ are pseudo-isotopic.
\par
The same holds when we compare, for $(n,K) \le (n',K')$, the restriction of $\frak m^{(n',K')}$ to $I_{n,K}$ with $\frak m^{(n,K)}$.
\end{thm}
The second statement is a special case of the first, since the restriction of the construction for $(n',K')$ to the moduli spaces 
indexed by $I_{n,K}$ is a construction for $(n,K)$ with another choice.
(The functor constructed below is unipotent and cyclic, but not necessarily unital. By Corollary \ref{cor;unit} (2), this suffices to obtain a unital pseudo-isotopy 
(after changing the strictification of $\frak m^{(n,K)}_1$ if $n$ is odd), and then a unital functor by Theorem \ref{thm1313}.)
The dependence on the choice of the cycles $P_a$ and of the chain $G$ is discussed in Subsection \ref{subsec;22PG}.

\subsection{Families of Kuranishi structures}
\label{subsec;15family}

We take a family of Kuranishi structures on the spaces $\mathcal M_{k+1}(\beta)$ parametrized by $[0,1]$, that is, 
a Kuranishi structure on $\mathcal M_{k+1}(\beta)\times[0,1]$ parametrized by the simplicial complex $[0,1]$ (Definition \ref{defn91}), which satisfies the properties 
(1), (2) in Section \ref{subsec;12kura} for each $t$, and whose restrictions to $t = 0$ and $t = 1$ are the two given Kuranishi structures. 
Such a family exists by the relative version of the construction of the Kuranishi structures (\cite{springer}, \cite{AFOOO}).
For each decorated ribbon tree $\Gamma$ and $\vec a$, applying the construction of Section \ref{subsec;12kura} and Section \ref{subsec;12glue} 
for each $t$, we obtain spaces $\mathcal M(\Gamma;\vec a)^{[0,1]}$ with the maps ${\rm t} : \mathcal M(\Gamma;\vec a)^{[0,1]} \to [0,1]$,
and Kuranishi structures on them parametrized by the products of $[0,1]$ and the polyhedral complexes $\mathcal P(\Gamma;\vec a)$. 
We write $\mathcal M(k,\beta;\vec a)^{[0,1]}$ for their formal sum. 
Its dimension is $\dim\mathcal M(k,\beta;\vec a) + 1$, and its fibers over $t = 0$, $t = 1$ are the spaces $\mathcal M(k,\beta;\vec a)$ used to define 
$\frak m^{(n,K)}_0$, $\frak m^{(n,K)}_1$.

\subsection{Time-ordered trees}
\label{subsec;15trees}

\begin{defn}\label{defn15hat}
A {\it time-ordered decorated ribbon tree}\index{time-ordered decorated ribbon tree}\glsadd{syG8gammahat} $\hat\Gamma = (\Gamma,{\rm t})$ consists of a decorated ribbon tree $\Gamma$ (Definition \ref{decribbon}) and a map 
${\rm t} : C^{\rm int}_0(\mathcal T) \to [0,1]$ with the following property: if $v, w$ are interior vertices and the shortest path from $v$ to the root 
contains $w$, then ${\rm t}(v) \le {\rm t}(w)$.
Here, unlike Definition \ref{decribbon}, we allow $\Gamma$ to have interior edges of s-type, and for them we do not require the last condition of 
Definition \ref{decribbon} (that is, $L_{\mathcal K_1(e)} \ne L_{\mathcal K_2(e)}$ is allowed). 
Such an edge corresponds to an output of a polygon at a switching point which is an input of another polygon at a later time.
\end{defn}
The set of maps ${\rm t}$ satisfying this condition is a convex polytope 
$$
\Delta(\Gamma) = \{{\rm t} \in [0,1]^{C^{\rm int}_0(\mathcal T)} \mid {\rm t}(v) \le {\rm t}(w) \text{ if } w \text{ lies on the path from } v \text{ to the root}\},
$$
which we regard as a simplicial complex by a triangulation. $(\Delta(\Gamma),\partial\Delta(\Gamma))$ is cycle-like.

\begin{defn}\label{defn15hathat}
A {\it refined time-ordered tree}\index{refined time-ordered tree}\glsadd{syG8gammahathat} $\hat{\hat\Gamma}$ consists of a time-ordered decorated ribbon tree $\hat\Gamma = (\Gamma,{\rm t})$ and, 
for each interior vertex $v$ of $\Gamma$, a decorated ribbon tree $\Gamma(v)$ (Definition \ref{decribbon}) such that 
the number of exterior vertices of $\Gamma(v)$ is equal to the number $k(v)+1$ of edges of $\Gamma$ containing $v$ 
(with the compatible enumeration and the compatible decorations $\mathcal K$, $p$), and that $\sum_{w}\beta(w) = \beta(v)$, where 
the sum is over the interior vertices $w$ of $\Gamma(v)$. 
We call $\Gamma$ the {\it outer tree}\index{outer tree} and $\Gamma(v)$ the {\it inner trees}\index{inner tree}. 
We call the interior vertices of the outer tree the {\it outer vertices}\index{outer vertex}; they are not to be confused with the exterior vertices of the trees.
At an outer vertex $v$ we use the family $\mathcal M(\Gamma(v);\vec a)^{[0,1]}$ of Subsection \ref{subsec;15family} (at the time ${\rm t}(v)$), which we call the {\it inner family}\index{inner family} at $v$.
\end{defn}

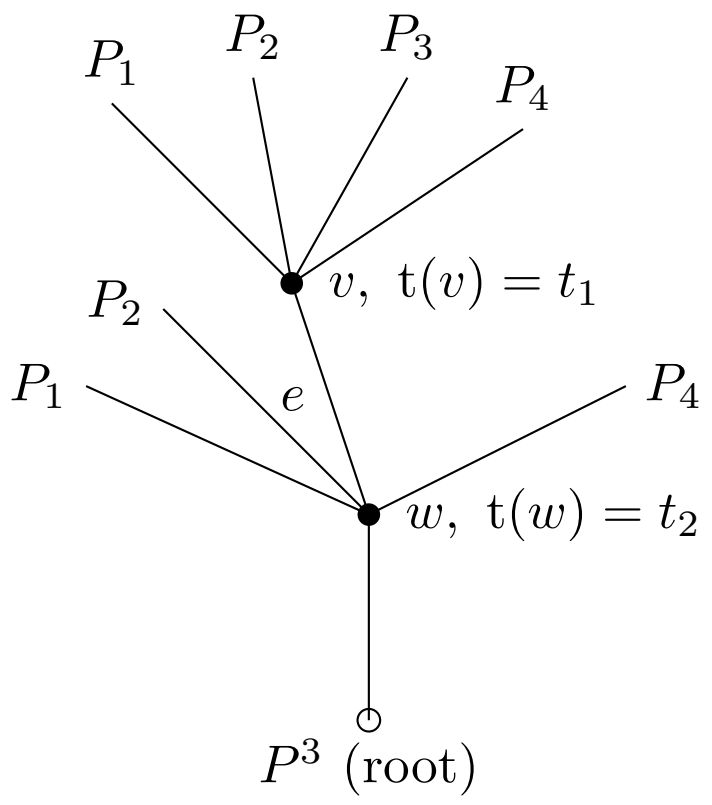
\begin{figure}[h]
\centering
\begin{tikzpicture}[scale=0.85]
\coordinate (R) at (0,0); \coordinate (W) at (0,1.6); \coordinate (V) at (-0.6,3.4);
\draw (R) -- (W) -- (V);
\draw (W) -- (-2.2,2.6); \draw (W) -- (-1.6,3.2); \draw (W) -- (2.0,2.6);
\draw (V) -- (-2.0,4.8); \draw (V) -- (-0.9,5.0); \draw (V) -- (0.3,5.0); \draw (V) -- (1.2,4.6);
\draw (R) circle (2.5pt); \fill (W) circle (2.5pt); \fill (V) circle (2.5pt);
\node[below] at (R) {$P^{3}$ (root)};
\node[right] at (W) {$\ w,\ {\rm t}(w) = t_2$};
\node[right] at (V) {$\ v,\ {\rm t}(v) = t_1$};
\node[left] at (-2.2,2.6) {$P_1$}; \node[left] at (-1.6,3.25) {$P_2$}; \node[right] at (2.0,2.6) {$P_4$};
\node[above] at (-2.0,4.8) {$P_1$}; \node[above] at (-0.9,5.0) {$P_2$}; \node[above] at (0.3,5.0) {$P_3$}; \node[above] at (1.2,4.6) {$P_4$};
\node[left] at (-0.35,2.5) {$e$};
\end{tikzpicture}
\caption{A time-ordered decorated ribbon tree $\hat\Gamma = (\Gamma,{\rm t})$ with $t_1 < t_2$. The interior edge $e$ may be of s-type.}
\label{fig15outer}
\end{figure}

Figures \ref{fig15outer}, \ref{fig15inner} and \ref{fig15refined} show an example.

\begin{figure}[h]
\centering
\begin{tikzpicture}[scale=0.85]
\coordinate (R) at (0,0); \coordinate (C) at (0,1.2); \coordinate (B) at (-0.5,2.6); \coordinate (A) at (-1.0,4.0);
\draw (R) -- (C) -- (B) -- (A);
\draw (A) -- (-2.0,5.0); \draw (A) -- (-0.4,5.1);
\draw (B) -- (1.0,3.6); \draw (C) -- (1.6,2.0);
\draw (R) circle (2.5pt); \fill (A) circle (2pt); \fill (B) circle (2pt); \fill (C) circle (2pt);
\node[below] at (R) {$P^{b_e}$};
\node[above] at (-2.0,5.0) {$P_1$}; \node[above] at (-0.4,5.1) {$P_2$}; \node[right] at (1.0,3.6) {$P_3$}; \node[right] at (1.6,2.0) {$P_4$};
\node[left] at (-0.75,3.3) {$G$}; \node[left] at (-0.25,1.9) {$G$};
\end{tikzpicture}
\caption{The inner tree $\Gamma(v)$ at the vertex $v$ of Figure \ref{fig15outer}. Its interior edges carry the chain $G$.}
\label{fig15inner}
\end{figure}
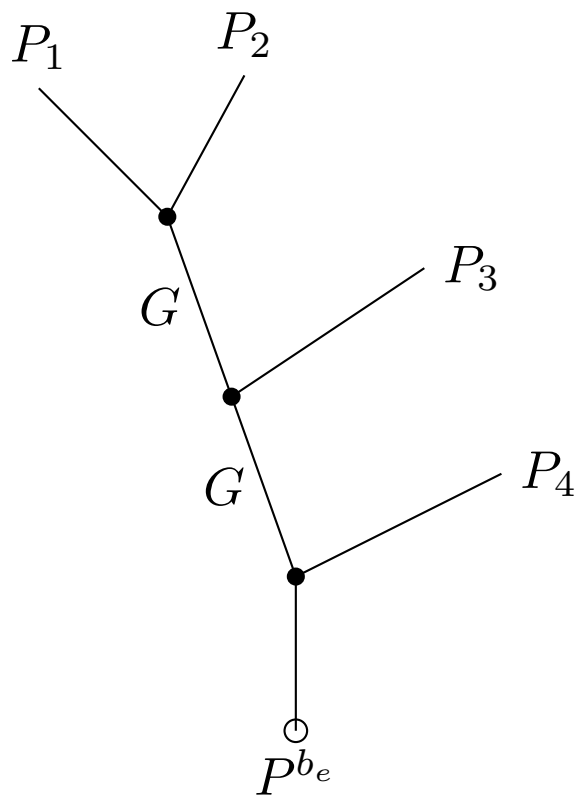

\begin{figure}[h]
\centering
\begin{tikzpicture}[scale=0.8]
\coordinate (R) at (0,0); \coordinate (C2) at (0,1.2); \coordinate (B2) at (-0.2,2.8); \coordinate (A2) at (-1.8,3.6);
\coordinate (C1) at (-0.4,4.8); \coordinate (B1) at (-0.6,6.2); \coordinate (A1) at (-1.0,7.6);
\draw (R) -- (C2) -- (B2) -- (C1) -- (B1) -- (A1);
\draw (B2) -- (A2); \draw (A2) -- (-3.0,3.6); \draw (A2) -- (-2.4,4.6);
\draw (C2) -- (2.0,2.2);
\draw (C1) -- (1.6,5.8); \draw (B1) -- (1.2,7.4);
\draw (A1) -- (-2.0,8.6); \draw (A1) -- (-0.4,8.8);
\draw (R) circle (2.5pt);
\foreach \p in {C2,B2,A2,C1,B1,A1} \fill (\p) circle (2pt);
\node[below] at (R) {$P^{3}$};
\node[right] at (2.0,2.2) {$P_4$}; \node[left] at (-3.0,3.6) {$P_1$}; \node[above] at (-2.4,4.6) {$P_2$};
\node[right] at (1.6,5.8) {$P_4$}; \node[right] at (1.2,7.4) {$P_3$};
\node[above] at (-2.0,8.6) {$P_1$}; \node[above] at (-0.4,8.8) {$P_2$};
\node[left] at (-0.05,2.0) {$G$}; \node[below] at (-1.1,3.15) {$G$}; \node[left] at (-0.35,3.9) {$\Pi$};
\node[left] at (-0.5,5.5) {$G$}; \node[left] at (-0.8,6.9) {$G$};
\node[right] at (C2) {$\ t_2$}; \node[right] at (B2) {$\ t_2$}; \node[below] at (A2) {$t_2\ $};
\node[right] at (C1) {$\ t_1$}; \node[right] at (B1) {$\ t_1$}; \node[right] at (A1) {$\ t_1$};
\end{tikzpicture}
\caption{A refined time-ordered tree $\hat{\hat\Gamma}$ with the outer tree of Figure \ref{fig15outer} ($t_1 < t_2$). 
The inner trees $\Gamma(v)$ (at time $t_1$) and $\Gamma(w)$ (at time $t_2$) are connected through $\Pi$ (the case where $e$ is of d-type).}
\label{fig15refined}
\end{figure}
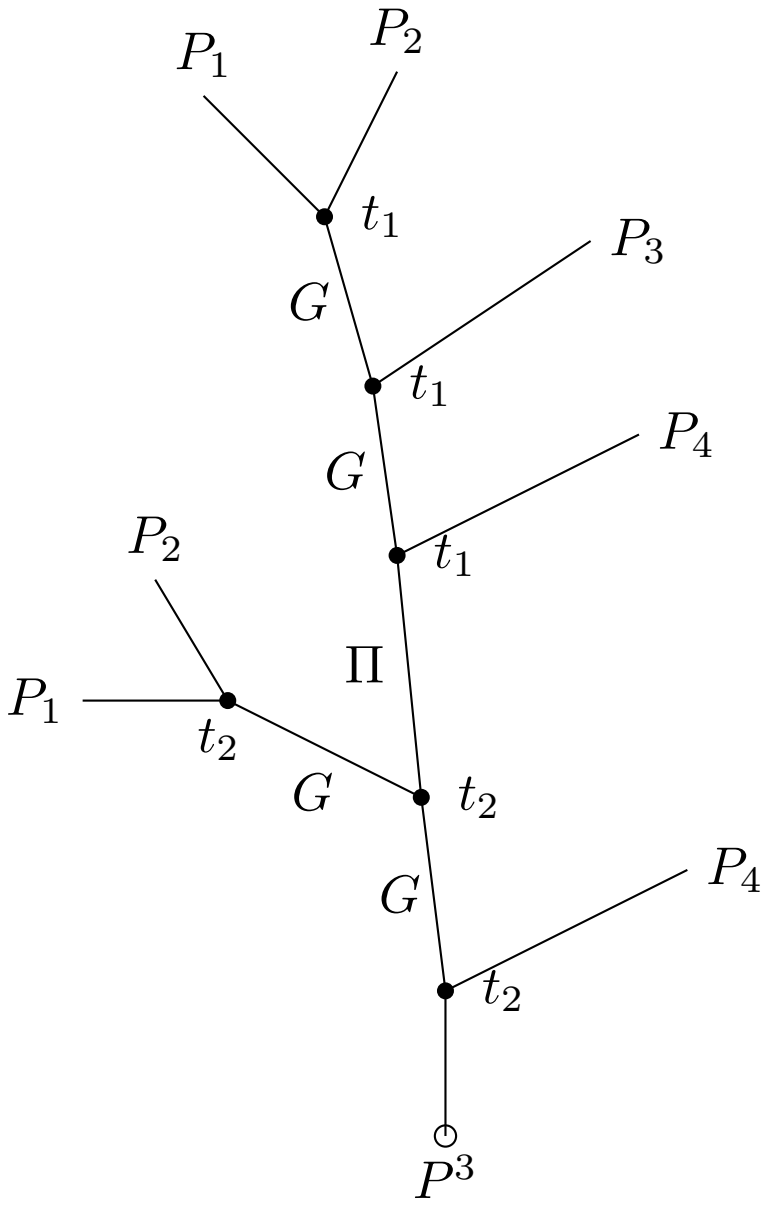

\subsection{The moduli spaces of time-ordered products}
\label{subsec;15moduli}

Let $\hat{\hat\Gamma}$ be a refined time-ordered tree with $k+1$ exterior vertices, and $\vec a = (a_0,\dots,a_k)$ a choice of basis elements 
at the exterior edges of d-type as in Definition \ref{defn9MGamma}. 
For each interior edge $e$ of the outer tree $\Gamma$ of d-type we also choose a basis element $b_e$. 
For an interior edge $e$ of s-type no choice is needed: the corresponding exterior vertices of the two inner trees are switching corners at $p(e)$.
For each interior vertex $v$ of $\Gamma$ this determines a choice $\vec a(v)$ of basis elements at the exterior vertices of $\Gamma(v)$: 
we use $P_{b_e}$ at the exterior vertex corresponding to an incoming edge $e$ of $v$, and $P^{b_e}$ at the exterior vertex corresponding 
to the outgoing edge of $v$; at the exterior edges of $\Gamma$ we use $\vec a$ as before.
\par
We define
$$
\mathcal M(\hat{\hat\Gamma};\vec a,\vec b) = 
\left(\prod_{v \in C^{\rm int}_0(\mathcal T)} \mathcal M(\Gamma(v);\vec a(v))^{[0,1]}\right) \times_{[0,1]^{C^{\rm int}_0(\mathcal T)}} \Delta(\Gamma),
$$
where $\mathcal M(\Gamma(v);\vec a(v))^{[0,1]}$ is the family version (over $[0,1]$) of the space in Definition \ref{defn9MGamma}, 
and the fiber product is taken over the maps ${\rm t}$. In other words, an element of $\mathcal M(\hat{\hat\Gamma};\vec a,\vec b)$ is a time-ordered 
map ${\rm t}$ together with an element of $\mathcal M(\Gamma(v);\vec a(v))$ defined by the Kuranishi structure at time ${\rm t}(v)$, for each $v$.
Note that the inner trees are connected along the outer edges through the basis elements $P_{b_e}$, $P^{b_e}$, that is, through $\Pi$; 
thus $\mathcal M(\hat{\hat\Gamma};\vec a,\vec b)$ is a fiber product only over the time parameters. 
As in Section \ref{subsec;12glue}, we do not glue these spaces along the faces of type (D1), (D2) in the inner trees; instead we use the same 
perturbations on the two copies of each such face, so that their contributions to Stokes' formula cancel. We write 
$\mathcal M(\hat{\hat\Gamma};\vec a)$ for the formal sum over $\vec b$ (with the coefficients of $\Pi$).
\par
By the construction of Section \ref{subsec;12kura} and Section \ref{subsec;12glue}, $\mathcal M(\hat{\hat\Gamma};\vec a)$ carries a Kuranishi structure 
parametrized by the product of $\Delta(\Gamma)$ and the polyhedral complexes associated to the inner trees. 
Its dimension is
$$
\dim\mathcal M(\hat{\hat\Gamma};\vec a) = \sum_{v}\dim\mathcal M(\Gamma(v);\vec a(v)) + \#C^{\rm int}_0(\mathcal T),
$$
where $\dim\mathcal M(\Gamma(v);\vec a(v))$ is the dimension of the moduli space at a fixed time.
\par
The boundary of $\mathcal M(\hat{\hat\Gamma};\vec a)$, apart from the faces of type (D1), (D2) of the inner trees (whose contributions cancel), consists of the following parts.
\begin{enumerate}
\item[(C1)] The part over the faces $\Pi$ of the chains $G$ at the interior edges of an inner tree $\Gamma(v)$. 
Such a configuration splits $\Gamma(v)$ into two inner trees at the same time ${\rm t}(v)$, connected through $\Pi$. 
It is identified with the part of $\mathcal M(\hat{\hat\Gamma}';\vec a)$, where $\hat{\hat\Gamma}'$ is obtained by splitting the outer vertex $v$ into two 
outer vertices $v_1,v_2$ joined by an outer edge, over the face ${\rm t}(v_1) = {\rm t}(v_2)$ of $\Delta(\Gamma')$. 
These two parts have opposite orientations. We use the same perturbation on them (on both sides it is the product of the perturbations of the two 
inner trees at the same time), so that their contributions cancel.
\item[(C2)] The face ${\rm t}(v) = 0$, where $v$ is an outer vertex none of whose incoming edges is an interior edge of $\Gamma$. 
At ${\rm t} = 0$ the moduli space at $v$ is the one used to define $\frak m^{(n,K)}_0$, and this part gives the terms 
$\Phi(\dots,\frak m^{(n,K)}_0(\dots),\dots)$.
\item[(C3)] The face ${\rm t}(v_{\rm root}) = 1$, where $v_{\rm root}$ is the interior vertex of $\Gamma$ adjacent to the root. 
At ${\rm t} = 1$ the moduli space at $v_{\rm root}$ is the one used to define $\frak m^{(n,K)}_1$, and the subtrees attached to it give the components of $\Phi$; 
this part gives the terms $\frak m^{(n,K)}_1(\Phi(\dots),\dots,\Phi(\dots))$.
\item[(C4)] The parts corresponding to (B2) (splitting at switching points) in the inner trees, which are treated in the same way as (C1).
\end{enumerate}
The other faces of $\Delta(\Gamma)$ (for example ${\rm t}(v) = 0$ for a vertex $v$ with an incoming interior edge) are of codimension $\ge 2$ 
in the sense that they force several time parameters to coincide, and they appear as corners.
This is parallel to \cite[(4.6.9)]{fooo09}, where the faces (4.6.9.1) and (4.6.9.2) cancel, and (4.6.9.3), (4.6.9.4) correspond to (C2), (C3).

\subsection{Construction of the functor}
\label{subsec;15functor}

We construct transversal multivalued perturbations on the spaces $\mathcal M(\hat{\hat\Gamma};\vec a)$ by induction on $(\omega(\beta),k)$, 
in the same way as in Section \ref{sec;kuramulti}. 
On (C2) and (C3) we use the perturbations used to define $\frak m^{(n,K)}_0$ and $\frak m^{(n,K)}_1$ (at $t = 0$, $t = 1$) together with 
those already constructed for the time-ordered spaces of smaller $(\omega,k)$; these boundary parts are direct products (since the outer edges carry $\Pi$), 
so the product perturbation is transversal. We extend it to the interior by Proposition \ref{pro914}. 
We also take them invariant under the cyclic permutation of the exterior vertices, as in Section \ref{subsec;12cyclic}.
\par
We define $\Phi_{1,0} = {\rm id}$, $\Phi_{0,0} = 0$, and for the other $(i,k) \in I_{n,K}$
$$
\Phi_{k,i}(P_{a_1},\dots,P_{a_k}) = \sum_{a_0}\sum_{\hat{\hat\Gamma}} [\mathcal M(\hat{\hat\Gamma};\vec a)]\,P_{a_0},
$$
where the sum is over the refined time-ordered trees with $\omega(\beta) = \lambda_i$, $k$ inputs and $\dim\mathcal M(\hat{\hat\Gamma};\vec a) = 0$, 
and $[\cdot] \in \Q$ is the virtual count.
Since each outer vertex is stable and the inner trees have no stable configuration with $\beta = 0$ and $k = 1$, $\Phi$ is unipotent. 
Applying Proposition \ref{prop913} to the one dimensional spaces $\mathcal M(\hat{\hat\Gamma};\vec a)$, the contributions of (C1) and (C4), and of the faces of type (D1), (D2) of the inner trees, cancel, since the same perturbations are used on the two copies, 
and (C2), (C3) give
$$
\widehat{\frak m}^{(n,K)}_1\circ\widehat{\Phi} = \widehat{\Phi}\circ\widehat{\frak m}^{(n,K)}_0
$$
for the components in $I_{n,K}$. Thus $\Phi$ is an $A_{n,K}$ functor.
\par
Cyclicity: as in Section \ref{subsec;12cyclic}, the moduli spaces of time-ordered products with $P_{a_0}$ at the root are symmetric under 
the cyclic permutation of the exterior vertices, so the operations $\frak c$ defined by the spaces with one outer vertex are cyclic in the sense 
of Remark \ref{rem134}. The functor $\Phi$ is the time-ordered exponential of these operations, and it is cyclic for the same reason as in 
Theorem \ref{thm1313} (3): the time-ordered exponential of cyclic coderivations is cyclic.
The identification of $\Phi$ with the time-ordered exponential is made precise in Section \ref{subsec;16general}, after the random perturbation.
\par
This completes the proof of Theorem \ref{thm15main}, except for one point: the transversality of the multivalued perturbations on 
$\mathcal M(\hat{\hat\Gamma};\vec a)$ near the faces of $\Delta(\Gamma)$ where the times of two outer vertices with the same inner tree coincide. 
This is not automatic and requires a modification of the construction (the problem of self gluing), which is discussed in Section \ref{sec;selfglue}.

\section{Self gluing and random perturbation}
\label{sec;selfglue}

The argument of Section \ref{sec;Ainfty} has a gap concerning transversality, which we explain and resolve in this section.

\subsection{The problem}
\label{subsec;16problem}

Let $\hat\Gamma = (\Gamma,{\rm t})$ be a time-ordered decorated ribbon tree whose outer tree $\Gamma$ has exactly two interior vertices $v$ and $w$, 
where $w$ lies on the path from $v$ to the root. We assume that $v$ and $w$ have the same number of edges and the same decorations, 
and we take the refined time-ordered tree $\hat{\hat\Gamma}$ with
$$
\Gamma(v) = \Gamma(w).
$$
(We also take the same basis elements at the corresponding exterior vertices of $\Gamma(v)$ and $\Gamma(w)$.)
\par
In the construction of Section \ref{subsec;15functor}, the multivalued perturbation on the family $\mathcal M(\Gamma(v))^{[0,1]}$ is chosen once and for all, 
and it is used at every outer vertex whose inner tree is $\Gamma(v)$. This is necessary for the compatibility at the boundaries (C1), (C2), (C3), 
where the moduli spaces of time-ordered products are identified with, or compared with, the moduli spaces with fewer outer vertices.
Therefore the perturbations at $v$ and at $w$ are the {\it same}.
\par
Now consider the case when $\dim\mathcal M(\hat{\hat\Gamma}) = 0$, which is the case contributing to $\Phi$. 
By the dimension formula in Section \ref{subsec;15moduli}, 
$$
0 = \dim\mathcal M(\Gamma(v)) + \dim\mathcal M(\Gamma(w)) + 2,
$$
so that $\dim\mathcal M(\Gamma(v)) = \dim\mathcal M(\Gamma(w)) = -1$ (at a fixed time). 
Hence the zero set $Z$ of the perturbation on the family $\mathcal M(\Gamma(v))^{[0,1]}$ (which is of dimension $0$) is a finite set of points $z$, 
each with its time ${\rm t}(z) \in [0,1]$. Since the inner trees are connected through $\Pi$, we have
$$
\mathcal M(\hat{\hat\Gamma}) = \{(z,z') \in Z \times Z \mid {\rm t}(z) \le {\rm t}(z')\}
$$
(with multiplicities). The diagonal points $(z,z)$ always belong to this set, and they lie on the face ${\rm t}(v) = {\rm t}(w)$ of $\Delta(\Gamma)$. 
Thus the zero set of the perturbation on the zero dimensional space $\mathcal M(\hat{\hat\Gamma})$ meets its boundary, 
which violates the transversality condition (Lemma-Definition in Section \ref{sec;multipara}, condition (2)).
Since the perturbations at $v$ and $w$ coincide, this cannot be removed by changing the perturbation.
\par
The same problem appears in higher dimensions. Over the face ${\rm t}(v) = {\rm t}(w)$ we have the self fiber product 
$Z \times_{[0,1]} Z$ of the zero set $Z$ of the perturbation on $\mathcal M(\Gamma(v))^{[0,1]}$ over the time parameter. 
It is not transversal at the points $(z,z)$ where $z$ is a critical point of ${\rm t}|_{Z}$, and such critical points exist in general 
(they correspond to births and deaths of solutions in the family). 
Again the two factors carry the same perturbation, so the non-transversality cannot be removed. 
We call this the problem of {\it self gluing}\index{self gluing}.
This problem is essentially the same as the one discussed in \cite[Section 15.2.4]{springer}.
\par
We remark that this problem does not occur in the construction of the $A_{n,K}$ structures in Section \ref{sec;Ank}, where there is no common 
time parameter, nor in the de Rham approach (\cite{fooo09}, \cite{AFOOO}), where one uses CF-perturbations and integration along the fiber, 
so that the transversality of fiber products over the time parameter is automatic. 
It is a consequence of our use of multisections (counted with rational weights), which is needed to work over $\Q$.

\subsection{Random perturbation: the basic example}
\label{subsec;16example}

We resolve the problem by using, at each outer vertex, an independent random choice of perturbations, and by counting in the sense of 
CF-perturbations (\cite{springer}). We first explain it in the example of Section \ref{subsec;16problem}.
\par
Let $\frak s$ be the transversal multisection on $\mathcal M(\Gamma(v))^{[0,1]}$ chosen in Section \ref{subsec;15functor}, 
and $Z$ its zero set, which is a finite set of points $z$ with rational weights ${\rm w}(z)$ and times ${\rm t}(z)$. 
We may assume that ${\rm t}(z) \ne {\rm t}(z')$ for $z \ne z'$, and ${\rm t}(z) \ne 0,1$.
Let $(\frak X,\mu)$ be a probability space, which is a smooth manifold (for example a ball in a finite dimensional vector space) with a smooth 
probability measure $\mu$, and let $\{\frak s_{\xi}\}_{\xi\in\frak X}$ be a family of multisections on $\mathcal M(\Gamma(v))^{[0,1]}$ parametrized 
smoothly by $\frak X$, contained in a sufficiently small neighborhood of $\frak s$. 
We assume that the family is transversal as a family, that is, the map $(\xi,x) \mapsto \frak s_{\xi}(x)$ is transversal to $0$ on 
$\frak X\times\mathcal M(\Gamma(v))^{[0,1]}$, and that for each $z \in Z$ the time ${\rm t}(z_{\xi})$ of the corresponding zero $z_{\xi}$ of $\frak s_{\xi}$ 
is a nonconstant function of $\xi$ (so that its distribution has no atoms).
\par
We use $\frak s_{\xi_v}$ at the vertex $v$ and $\frak s_{\xi_w}$ at the vertex $w$, with $(\xi_v,\xi_w) \in \frak X\times\frak X$. 
This gives a family of multisections on $\mathcal M(\hat{\hat\Gamma})$ parametrized by $\frak X\times\frak X$, which is transversal as a family 
(including the parameter space $\frak X\times\frak X$), since the perturbations at $v$ and $w$ are now independent. 
Its zero set at $(\xi_v,\xi_w)$ is
$$
\{(z_{\xi_v},z'_{\xi_w}) \mid z, z' \in Z,\ {\rm t}(z_{\xi_v}) \le {\rm t}(z'_{\xi_w})\},
$$
and we define the count by the integration over $\frak X\times\frak X$ (that is, in the sense of CF-perturbations):
$$
[\mathcal M(\hat{\hat\Gamma})] = \int_{\frak X\times\frak X} \sum_{z,z'} {\rm w}(z){\rm w}(z')\,
\chi\big({\rm t}(z_{\xi_v}) \le {\rm t}(z'_{\xi_w})\big)\, d\mu(\xi_v)\,d\mu(\xi_w),
$$
where $\chi$ is the characteristic function. 
For $z \ne z'$, the inequality ${\rm t}(z_{\xi_v}) \le {\rm t}(z'_{\xi_w})$ holds for all $(\xi_v,\xi_w)$ if ${\rm t}(z) < {\rm t}(z')$ and fails for all if 
${\rm t}(z) > {\rm t}(z')$, since the family is close to $\frak s$. 
For $z = z'$, the random variables ${\rm t}(z_{\xi_v})$ and ${\rm t}(z_{\xi_w})$ are independent and identically distributed without atoms, 
so the probability that ${\rm t}(z_{\xi_v}) \le {\rm t}(z_{\xi_w})$ is exactly $1/2$, by the symmetry exchanging $\xi_v$ and $\xi_w$. Therefore
$$
[\mathcal M(\hat{\hat\Gamma})] = \sum_{{\rm t}(z) < {\rm t}(z')} {\rm w}(z){\rm w}(z') + \frac{1}{2}\sum_{z}{\rm w}(z)^2.
$$
In general the counts in the sense of CF-perturbations are real numbers; in the present situation the result is rational.
\par
This is consistent with the time-ordered exponential. If the operation $\frak c^t$ defined by $\mathcal M(\Gamma(v))^{[0,1]}$ is the sum of the delta functions 
$\sum_z{\rm w}(z)\delta_{{\rm t}(z)}$ (times a fixed operator), then the second order term of the time-ordered exponential is 
$\int_{t_1 \le t_2}\frak c^{t_2}\frak c^{t_1}$, and the diagonal contributes with the factor $1/2$, in accordance with $\exp(\frak c) = \sum\frak c^m/m!$.

\subsection{The general case}
\label{subsec;16general}

{\it The families.} 
For each of the inner families $\mathcal M(\Gamma;\vec a)^{[0,1]}$ (Definition \ref{defn15hathat} and Section \ref{subsec;15family}), 
we take a transversal multivalued perturbation $\frak s$ as in Section \ref{subsec;15functor}, and a smooth family $\{\frak s_{\xi}\}_{\xi\in\frak X_{\Gamma}}$ 
of perturbations in a sufficiently small neighborhood of $\frak s$, parametrized by a probability space $(\frak X_{\Gamma},\mu_{\Gamma})$ as in Section \ref{subsec;16example}. 
That is, we take a CF-perturbation (\cite{springer}) close to $\frak s$. We construct them by induction on $(\omega(\beta),k)$ and on the codimension of the strata, 
in the same way as in Section \ref{sec;kuramulti}, with the following compatibility conditions.
\begin{enumerate}
\item On a face of type (B1) or (B2), the family is the product of the families of the two factors, with the product of the parameter spaces and the product measure.
\item On a face $F$ of type (D1) or (D2), the family is chosen on $F$ and shared by the two copies of $F$ (Section \ref{sec;kuramulti} (2)).
\item The family is invariant under the cyclic permutations, and it is constant (equal to $\frak s$) near $t = 0, 1$.
\item For each zero $z$ of $\frak s$ on a family of dimension $0$, the time ${\rm t}(z_{\xi})$ of the corresponding zero $z_{\xi}$ of $\frak s_{\xi}$ is a 
submersion $\frak X_{\Gamma} \to (0,1)$ (for example, the family contains the translations in the time direction), so that its distribution has no atoms.
\end{enumerate}
CF-perturbations with parameter spaces depending on the strata are allowed in \cite{springer}, so (1) and (2) can be satisfied.
\par
For a refined time-ordered tree $\hat{\hat\Gamma}$, we use independent parameters $\xi_v \in \frak X_{\Gamma(v)}$ for the outer vertices $v$: 
$\mathcal M(\hat{\hat\Gamma};\vec a)$ carries the CF-perturbation parametrized by $\prod_v\frak X_{\Gamma(v)}$ with the product measure. 
It is transversal, since the perturbations at different outer vertices are independent. 
We define the counts $[\mathcal M(\hat{\hat\Gamma};\vec a)]$ by integration over the parameter space, and define $\Phi$ by the same formula as in 
Section \ref{subsec;15functor}. 
\par
{\it The walls.} 
We next show that the integrand is locally constant outside the coincidences of the times of the same zero. 
Let $\dim\mathcal M(\hat{\hat\Gamma};\vec a) = 0$. By the dimension formula in Section \ref{subsec;15moduli}, 
$\sum_v(\dim\mathcal M(\Gamma(v);\vec a(v)) + 1) = 0$, and each summand is $\ge 0$ when the family is nonempty and transversal. 
Hence all the families $\mathcal M(\Gamma(v);\vec a(v))^{[0,1]}$ are of dimension $0$, and their zero sets $Z_{\Gamma(v)}$ (for $\frak s$) are finite sets 
of points with rational weights ${\rm w}(z)$ and times ${\rm t}(z)$.

\begin{lem}\label{lem;16walls}
Fix $(n,K)$. We choose $\frak s$ so that the times ${\rm t}(z)$ of the zeros $z$ in the finitely many zero dimensional families relevant to $I_{n,K}$ are 
mutually distinct and different from $0, 1$. Then, if the families $\{\frak s_{\xi}\}$ are sufficiently close to $\frak s$, the following holds.
For $\xi = (\xi_v)_v$, the zero set of the perturbation of $\mathcal M(\hat{\hat\Gamma};\vec a)$ at $\xi$ is
$$
\{(z_v(\xi_v))_v \mid z_v \in Z_{\Gamma(v)},\ ({\rm t}(z_v(\xi_v)))_v \in \Delta(\Gamma)\},
$$
and the integrand 
$$
N(\xi) = \sum_{(z_v)}\prod_v{\rm w}(z_v)\,\chi\big(({\rm t}(z_v(\xi_v)))_v \in \Delta(\Gamma)\big)
$$
is locally constant outside the walls 
$\{{\rm t}(z(\xi_v)) = {\rm t}(z(\xi_w))\}$, where $v, w$ are outer vertices one of which lies on the path from the other to the root, 
$\Gamma(v) = \Gamma(w)$, and $z \in Z_{\Gamma(v)}$.
\end{lem}
\begin{proof}
Connect two parameters $\xi$, $\xi'$ by a path. The count changes along the path only when a zero crosses a codimension one stratum of the space, 
that is, only when the perturbation on a face of virtual dimension $-1$ has a zero at some point of the path. 
The faces are of the following kinds: the boundaries of the inner families (of type (B1), (B2), (D1), (D2), and $t = 0, 1$), and the faces of $\Delta(\Gamma)$ 
where the times of two comparable outer vertices coincide. 
The faces of the first kind have virtual dimension $-1$, so $\frak s$ has no zeros on them; since they are compact, $\frak s_{\xi}$ has no zeros on them for 
$\xi$ in a sufficiently small family. Thus each zero $z \in Z_{\Gamma}$ moves smoothly as $z(\xi)$ and stays in the interior. 
On a face of the second kind, a zero is a pair $(z(\xi_v), z'(\xi_w))$ with ${\rm t}(z(\xi_v)) = {\rm t}(z'(\xi_w))$. If $z \ne z'$, this does not happen for 
a sufficiently small family, since ${\rm t}(z) \ne {\rm t}(z')$. Hence the only walls are those in the statement.
\end{proof}

{\it Rationality.} 
Fix the zeros $(z_v)_v$. By Lemma \ref{lem;16walls}, the order of the times of two vertices with different zeros is the order of the unperturbed times, 
and the indicator function depends only on the relative order of the times within each group of vertices with the same zero. 
In each group of $m$ vertices, the times ${\rm t}(z(\xi_v))$ are independent and identically distributed random variables without atoms, 
by the independence of the parameters, (4), and the fact that the same family is used at all the outer vertices with the same inner tree. 
Hence the probability that they satisfy the partial order required by $\hat{\hat\Gamma}$ is
$$
\frac{\#\{\text{linear orders extending the partial order}\}}{m!} \in \Q,
$$
and the groups are independent. Therefore $[\mathcal M(\hat{\hat\Gamma};\vec a)] = \int N\,d\mu$ is a finite sum of products of the rational weights and 
these probabilities; it is rational, and $\Phi$ is defined over $\Q$.
\par
\begin{figure}[h]
\centering
\begin{tikzpicture}[scale=0.8]
\coordinate (R) at (0,0); \coordinate (V1) at (0,1.2); \coordinate (V2) at (-0.2,2.6); \coordinate (V3) at (-1.2,3.8); \coordinate (V4) at (0.8,4.0);
\coordinate (O) at (-0.9,5.2);
\draw (R) -- (V1) -- (V2) -- (V3) -- (O); \draw (V2) -- (V4);
\draw (V1) -- (3.4,4.4); \draw (V3) -- (-2.4,4.6); \draw (O) -- (-0.4,6.2);
\draw (V4) -- (0.6,5.6); \draw (V4) -- (1.6,5.4);
\foreach \p in {V1,V2,V3,V4} \fill (\p) circle (2.5pt);
\draw[fill=white] (O) circle (3pt);
\node[left] at (V1) {$v_1\ $}; \node[left] at (V2) {$v_2\ $}; \node[left] at (V3) {$v_3\ $}; \node[right] at (V4) {$\ v_4$};
\end{tikzpicture}
\caption{The outer vertices $v_1,\dots,v_4$ have the same zero, so that ${\rm t}(v_1) = \dots = {\rm t}(v_4)$ before the perturbation. 
The open circle is an outer vertex with another zero. The probability of the order required by $\hat{\hat\Gamma}$ is $\frac14\cdot\frac13 = \frac1{12}$.}
\label{fig16prob1}
\end{figure}
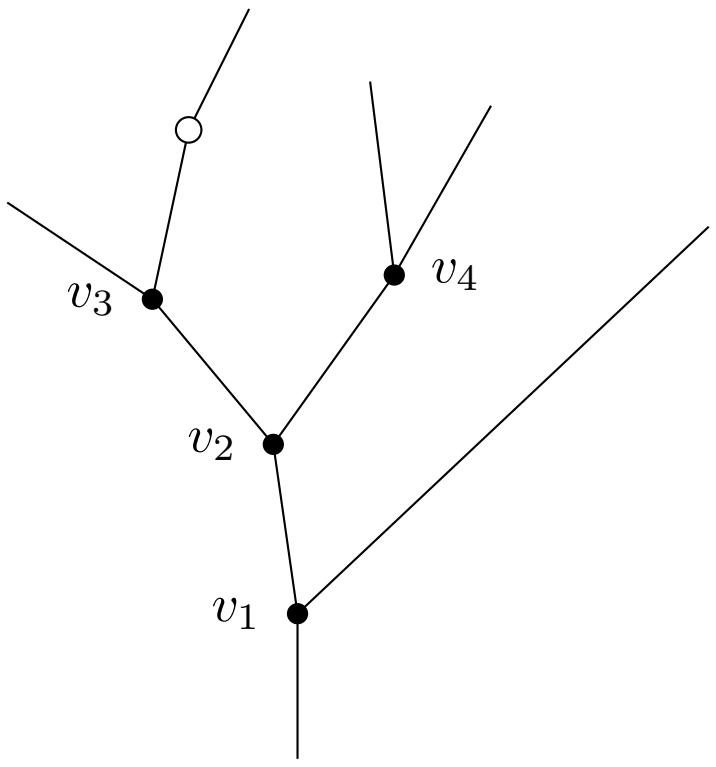
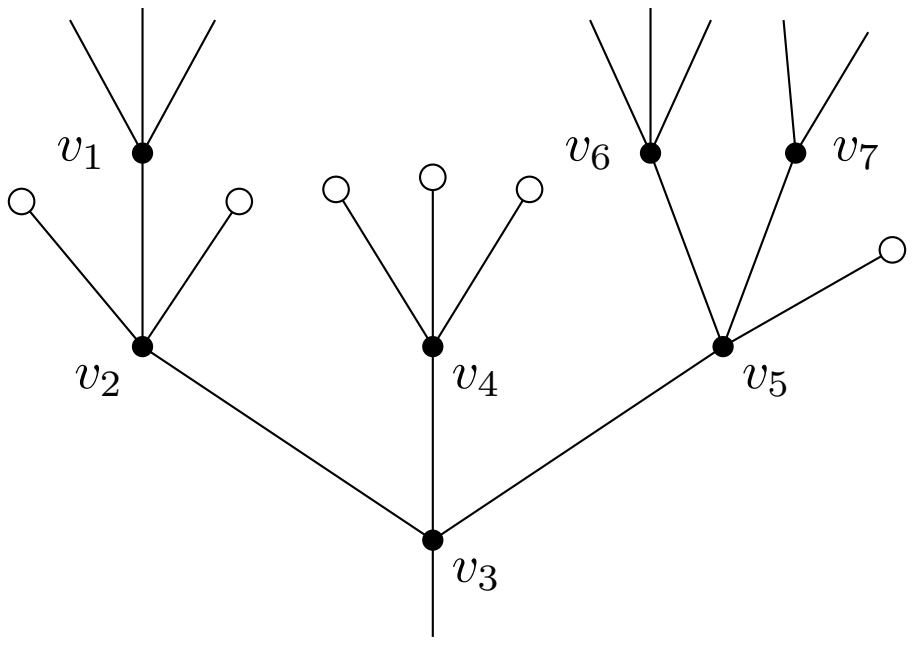
\begin{figure}[h]
\centering
\begin{tikzpicture}[scale=0.8]
\coordinate (R) at (0,-0.8); \coordinate (V3) at (0,0); \coordinate (V2) at (-2.4,1.6); \coordinate (V4) at (0,1.6); \coordinate (V5) at (2.4,1.6);
\coordinate (V1) at (-2.4,3.2); \coordinate (V6) at (1.8,3.2); \coordinate (V7) at (3.0,3.2);
\draw (R) -- (V3); \draw (V3) -- (V2); \draw (V3) -- (V4); \draw (V3) -- (V5);
\draw (V2) -- (V1); \draw (V5) -- (V6); \draw (V5) -- (V7);
\foreach \q in {(-3.4,2.8),(-1.6,2.8)} {\draw (V2) -- \q; \draw[fill=white] \q circle (3pt);}
\foreach \q in {(-0.8,2.9),(0,3.0),(0.8,2.9)} {\draw (V4) -- \q; \draw[fill=white] \q circle (3pt);}
\draw (V5) -- (3.8,2.4); \draw[fill=white] (3.8,2.4) circle (3pt);
\draw (V1) -- (-3.0,4.3); \draw (V1) -- (-2.4,4.4); \draw (V1) -- (-1.8,4.3);
\draw (V6) -- (1.3,4.3); \draw (V6) -- (1.8,4.4); \draw (V6) -- (2.3,4.3);
\draw (V7) -- (2.9,4.3); \draw (V7) -- (3.6,4.2);
\foreach \p in {V1,V2,V3,V4,V5,V6,V7} \fill (\p) circle (2.5pt);
\node[below right] at (V3) {$v_3$}; \node[below left] at (V2) {$v_2$}; \node[below right] at (V4) {$v_4$}; \node[below right] at (V5) {$v_5$};
\node[left] at (V1) {$v_1\ $}; \node[left] at (V6) {$v_6\ $}; \node[right] at (V7) {$\ v_7$};
\end{tikzpicture}
\caption{Another example, in which $v_1,\dots,v_7$ have the same zero. The probability is $\frac17\cdot\frac12\cdot\frac13 = \frac1{42}$.}
\label{fig16prob2}
\end{figure}

Since the partial order on a group of vertices is induced from the tree, the number of its linear extensions divided by $m!$ is 
$\prod_v 1/h(v)$, where $h(v)$ is the number of the vertices of the group lying on the subtree above $v$ (including $v$) 
(the hook length formula for forests). Figures \ref{fig16prob1} and \ref{fig16prob2} show examples.

\par
{\it The $A_{n,K}$ relation.} Stokes' formula holds for CF-perturbations (\cite{springer}). 
We apply it to the one dimensional spaces $\mathcal M(\hat{\hat\Gamma};\vec a)$. 
The contributions of the faces of type (D1), (D2) of the inner trees cancel by (2). 
The contributions of (C1) cancel, since both copies carry the product of the independent families at the two outer vertices at the same time: 
on the side of the split outer tree this is the definition, and on the side of the face (B1) of the inner tree this is (1). The same holds for (C4). 
At (C2), (C3), the families are constant by (3), so the counts coincide with the counts by the multisections used to define $\frak m^{(n,K)}_0$, $\frak m^{(n,K)}_1$. 
Thus $\widehat{\frak m}^{(n,K)}_1\circ\widehat{\Phi} = \widehat{\Phi}\circ\widehat{\frak m}^{(n,K)}_0$ holds. 
(The conditions (1), (2) concern the faces, which do not contain zeros of the zero dimensional families by the proof of Lemma \ref{lem;16walls}; 
they do not affect the computation of the counts above.)
\par
{\it Cyclicity.} The counts above identify $\Phi$ with a time-ordered exponential, as follows. 
By (3) the zeros of $\frak s$ on the zero dimensional inner families form orbits under the cyclic permutations, and the zeros in one orbit have the same time. 
Let $Z_1,\dots,Z_N$ be these orbits, ordered so that ${\rm t}(Z_1) < \dots < {\rm t}(Z_N)$ 
(we may assume that the times of different orbits are distinct, by a small change of $\frak s$ in the time direction), 
and let $\frak c_{Z_j}$ be the coderivation defined by the zeros in $Z_j$ (with their weights and the coefficients $T^{\omega(\beta)}$). 
It is cyclic in the sense of Remark \ref{rem134}, since $Z_j$ is invariant under the cyclic permutations. We have
$$
\widehat{\Phi} = \exp(\widehat{\frak c}_{Z_N})\circ\cdots\circ\exp(\widehat{\frak c}_{Z_1}).
$$
Indeed, for zeros in different orbits the order of the times is the order of the composition. 
If $m$ outer vertices of $\hat{\hat\Gamma}$ use zeros in the same orbit, the integral over the parameter space gives the probability that 
$m$ independent and identically distributed times are compatible with the partial order of these vertices, that is, the number of the compatible total orders divided by $m!$ 
(compare Figures \ref{fig16prob1} and \ref{fig16prob2}); this is the coefficient of the corresponding term of $\exp(\widehat{\frak c}_{Z_j}) = \sum_m\widehat{\frak c}_{Z_j}^{\,m}/m!$.
Since the exponential of a cyclic coderivation is cyclic (Lemma \ref{lem1314} (2)) and the composition of cyclic functors is cyclic, $\Phi$ is cyclic. Unitality of $\Phi$ is not needed, by Corollary \ref{cor;unit} (2).
\par
This fills the gap in the proof of Theorem \ref{thm15main}.

\subsection{Completion of the proof of Theorem \ref{thm11}}
\label{subsec;16completion}

We now put together the results of Sections \ref{sec;Ank}--\ref{sec;selfglue} and complete the proof of Theorem \ref{thm11}.

\begin{proof}[Proof of Theorem \ref{thm11}]
We take a sequence $(n_1,K_1) \le (n_2,K_2) \le \cdots$ with $\lim n_a = \lim K_a = \infty$.
\par
{\it Step 1 ($A_{n,K}$ structures over $\Q$).}
By Section \ref{sec;Ank}, for each $a$ we obtain a cyclic $\mathcal G$-gapped $A_{n_a,K_a}$ structure $\frak m^{(a)} = \frak m^{(n_a,K_a)}$ on $H(R;\Q)$. 
All the moduli spaces, Kuranishi structures and multivalued perturbations used there are defined without reference to $\F$, 
and the virtual counts are rational numbers. Hence $\frak m^{(a)}$ is defined over $\Q$. 
By Corollary \ref{cor;unit} (1), we may replace it by a cyclic, strictly unital one, by a unipotent cyclic isomorphism $S^{(a)}$ defined over $\Q$ (the strictification). 
We use the same notation $\frak m^{(a)}$ for the strictly unital one.
\par
{\it Step 2 (pseudo-isotopies over $\Q$).}
By Theorem \ref{thm15main}, whose proof is completed in Sections \ref{subsec;16example} and \ref{subsec;16general}, there exists a unipotent and cyclic 
$A_{n_a,K_a}$ functor from $\frak m^{(a)}$ to the restriction of $\frak m^{(a+1)}$ to $I_{n_a,K_a}$ (composed with the isomorphisms of Step 1). 
The counts defining it are rational by the rationality argument of Section \ref{subsec;16general}, so this functor, which we denote by $\Phi_{\gamma}$ ($\gamma$ is the path of the choices), is defined over $\Q$. 
By Lemma \ref{lem16unital} (and the last statement of Corollary \ref{cor;unit} (2)) we obtain a unipotent, cyclic and unital functor $\Phi^{(a)} : \frak m^{(a)} \to \frak m^{(a+1)}\vert_{I_{n_a,K_a}}$ over $\Q$ with
$$
\Phi^{(a)} \sim S^{(a+1)}\vert_{I_{n_a,K_a}}\circ\Phi_{\gamma}\circ(S^{(a)})^{-1}.
$$
When $n$ is odd, this requires the replacement of the strictification of $\frak m^{(a+1)}$ (as an $A_{n_{a+1},K_{a+1}}$ structure): we replace $S^{(a+1)}$ by $\Theta\circ S^{(a+1)}$, by induction on $a$, 
which does not affect the previous steps (Remark \ref{rem;unitreplace}). We use the cyclic unital pseudo-isotopy obtained from $\Phi^{(a)}$ by Proposition \ref{prop1320}, so that the isomorphism $F^{(a)}$ of Theorem \ref{thm1317} is $\Phi^{(a)}$.
\par
{\it Step 3 (homotopy inductive limit).}
By Theorem \ref{thm1317}, we obtain a cyclic, unital, $\mathcal G$-gapped filtered $A_{\infty}$ structure $\frak m^{(\infty)}$ on $H(R;\Q)$, defined over $\Q$. 
By Theorem \ref{thm16unique}, it is independent of the choices up to pseudo-isotopy over $\Q$.
\par
{\it Step 4 (deformation by bounding cochains over $\F$).}
We extend the coefficients to $\Lambda^{\F}_0$ and, for $(L,b), (L',b') \in {\bf L}$, deform $\frak m^{(\infty)}$ by $b$ and $b'$. 
This defines the filtered $A_{\infty}$ category $\mathcal L$ with ${\rm Ob}(\mathcal L) = {\bf L}$ and with the module of morphisms 
$H(R;\Q)\otimes_{\Q}\Lambda^{\F}_0$ restricted to the corresponding components of $R$, that is, $H^*(\tilde L\times_X\tilde L';\Lambda^{\F}_0)$. 
By Lemma \ref{lem23}, the deformed operations are defined over $\Lambda^{\F}_0$. 
This proves (1), (2), (3) and (4).
\par
{\it Step 5 (unit, potential and cyclicity).}
Since $\frak m^{(\infty)}$ is strictly unital with unit ${\bf e}$ (the fundamental class), the deformed operations are strictly unital with the same unit, 
which proves (5). Since $b$ is a weak bounding cochain, $\frak m_0^b(1) = {\rm PO}(L,b){\bf e}_{(L,b)}$ with ${\rm PO}(L,b) \in \Lambda^{\F}_+$, which is (6). 
The inner product is given by the Poincar\'e duality on $H(R;\Q)$, and it is preserved by the deformation by bounding cochains, since the operations $\frak m^b_k$ are 
obtained from the cyclic operations $\frak m^{(\infty)}_{k+\ell}$ by inserting $b$ (see \cite{fooo09}). This proves (7).
\par
{\it Step 6 (Galois symmetry).}
We define $\sigma_*$ for $\sigma \in Gal(\F/\Q)$ as the action on the coefficients of $H(R;\Q)\otimes_{\Q}\Lambda^{\F}_0$. 
It is $\Lambda^{\Q}_0$ linear and $\sigma$-semi-linear over $\Lambda^{\F}_0$, which is (8). 
Since $\frak m^{(\infty)}$ is defined over $\Q$, Lemma \ref{lem23} gives $\sigma_*\circ\frak m^b_k = \frak m^{b^{\sigma}}_k\circ\sigma_*^{\otimes k}$, 
and $(L,b^{\sigma}) \in {\bf L}$ by the assumption on ${\bf L}$. 
The unit ${\bf e}$ and the inner product are defined over $\Q$, so they are preserved by $\sigma_*$. This proves (9).
\par
Finally, if we change the choices, $\frak m^{(\infty)}$ changes by a pseudo-isotopy over $\Q$ (when $n$ is odd, after changing the strictification 
as in Corollary \ref{cor;unit} (2)), which induces a unipotent filtered $A_{\infty}$ isomorphism defined over $\Q$ 
(Proposition \ref{prop1320}). It induces a bijection between the gauge equivalence classes of weak bounding cochains (\cite[Theorem 4.3.22 and Lemma 4.3.23]{fooo09}); 
since the isomorphism is defined over $\Q$, it maps weak bounding cochains defined over $\F$ to those defined over $\F$, 
and the bijection commutes with the $Gal(\F/\Q)$ action and preserves ${\rm PO}$, and hence an isomorphism between the resulting categories $\mathcal L$, compatible with all the structures in (1)--(9). 
\par
We remark on the case when the degree one parts of $b$ and $b'$ differ modulo $\Lambda_+$ (and $2\pi\sqrt{-1}H^1(\tilde L;\Z)$). 
In this case we use the flat bundles $\mathcal L_c$ on $\tilde L$ (Subsection \ref{subsec;12local}), and the construction is carried out over $\F$ and not over $\Q$. 
The Galois symmetry (9) still holds, provided we note the following point. 
When we prove the unitality by the obstruction theory (Section \ref{sec;unit}), the obstructions lie in $\bigoplus_c HC^*(\F)$, one summand for each object $c$, 
and they are obtained by inserting ${\bf e}_c$ into the operations (Definition \ref{defn;unitobst}). 
Such a form involves only ${\rm End}(c)$, which is obtained from the structure over $\Q$ by the substitution $T^{\omega(\beta)} \mapsto \rho_b(\partial\beta)T^{\omega(\beta)}$ 
(Subsection \ref{subsec;12local}). Hence, for each $\beta$, the obstruction is an element of $\Q$ (a priori it is an element of $\F$), 
and the correction to kill it can be chosen over $\Q$. 
The proof of Theorem \ref{thm11} is now complete.
\end{proof}

\mychapter{3}{Open-closed Gromov-Witten-Floer theory over $\protect\Q$}

\section{Closed-open map}
\label{sec;CO}

In this section we construct the closed-open map $\frak q$ of Theorem \ref{theorem12} over $\Q$, as an $L_{\infty}$ homomorphism
from $H(X;\Q)$ (with the trivial $L_{\infty}$ structure) to the Hochschild complex of the filtered $A_{\infty}$ structure constructed in Sections \ref{sec;Ank}--\ref{sec;selfglue}.
We first construct its $A_{n,K}$ version (Subsections \ref{subsec;17cycles}--\ref{subsec;17Linfty}) by the method of Section \ref{sec;Ank}.
To go to the $A_{\infty}$ version we use the homotopy inductive limit. For this purpose we show that the $A_{n,K}$ versions are independent of the choices
up to homotopy (Subsection \ref{subsec;17bifurcation}). Unlike the case of $\frak m$ (Sections \ref{sec;Ainfty} and \ref{sec;selfglue}) we use the
{\it bifurcation argument}\index{bifurcation argument} (\cite[Subsection 7.2.14]{fooo092}) for this purpose. The homotopy inductive limit is then taken in Subsection \ref{subsec;17limit},
in the same way as \cite[Section 15]{AFOOO}.
The properties (2), (3) and (4) of Theorem \ref{theorem12} are proved in Subsections \ref{subsec;17ring}, \ref{subsec;17qm} and \ref{subsec;17unit}, respectively,
and the deformation by the bounding cochains and the Galois symmetry are discussed in Subsection \ref{subsec;17galois}.

\subsection{The cycles of $X$ and the moduli spaces}
\label{subsec;17cycles}

Let $2n = \dim X$. We take a $\Z$ basis $\{Q_b \mid b = 1,\dots,N_X\}$ of $H(X;\Z)/{\rm Torsion}$ consisting of classes of pure degree,
and represent each $Q_b$ by a smooth simplicial cycle of $X$ (a pair of a simplicial complex and a piecewise smooth map to $X$, as in Section \ref{sec;moduli}),
which we denote by the same symbol. We use the cycles $P_a$ of $\tilde L$ and the chain $G$ of $\tilde L\times\tilde L$ of Section \ref{sec;moduli} (with the
outer collaring of Section \ref{subsec;12glue}) without change.
\par
Let $\beta$ be as in Definition \ref{defn81} and $\ell \ge 0$. We define the moduli space $\mathcal M_{k+1,\ell}(\beta)$\glsadd{syM5mk1l} in the same way as
$\mathcal M_{k+1}(\beta)$ (Section \ref{sec;moduli}), except that we add $\ell$ interior marked points: its element is $(\Sigma;u;\vec z;\vec z^{\,+};\gamma)$
where $(\Sigma;u;\vec z;\gamma)$ satisfies (1)--(6) of the definition of $\mathcal M_{k+1}(\beta)$, $\vec z^{\,+} = (z^+_1,\dots,z^+_{\ell})$ are mutually distinct
points of $\Sigma\setminus\partial\Sigma$ which are not singular points, and the stability condition (7) is imposed on the maps $v$ fixing also $z^+_j$.
We have evaluation maps
$$
\aligned
&{\rm ev}_i : \mathcal M_{k+1,\ell}(\beta) \to L(p_i) \quad (i = 0,\dots,k), \\
&{\rm ev}^+_j : \mathcal M_{k+1,\ell}(\beta) \to X, \quad {\rm ev}^+_j(\Sigma;u;\vec z;\vec z^{\,+};\gamma) = u(z^+_j) \quad (j = 1,\dots,\ell).
\endaligned
$$
Its (virtual) dimension is $n + \mu(\beta) + k - 2 + 2\ell$, where $\mu(\beta)$ is the Maslov index.
We have $\mathcal M_{k+1,0}(\beta) = \mathcal M_{k+1}(\beta)$.
\par
We take Kuranishi structures on $\mathcal M_{k+1,\ell}(\beta)$ with the following properties (see \cite{fooo09}, \cite{fooo092} and \cite{AFOOO}).
\begin{enumerate}
\item For $\ell = 0$ they are the Kuranishi structures used in Section \ref{sec;Ank}.
\item They are compatible with the description of the codimension one boundary of $\mathcal M_{k+1,\ell}(\beta)$ as the union of the fiber products
$$
\mathcal M_{k_1+1,\ell_1}(\beta_1)\,{}_{{\rm ev}_0}\times_{{\rm ev}_i}\mathcal M_{k_2+1,\ell_2}(\beta_2)
$$
along the diagonal (or along the self-intersection points), where $\beta_1 + \beta_2 = \beta$, $k_1 + k_2 = k + 1$, and the set of interior marked points is
divided into two sets of $\ell_1$ and $\ell_2$ elements.
(The sphere bubbling, including the collision of interior marked points, occurs in codimension two.)
\item They are invariant under the cyclic permutation of the boundary marked points and under the permutations of the interior marked points.
\end{enumerate}

\subsection{Decorated ribbon trees with bulk data}
\label{subsec;17trees}

\begin{defn}\label{defn17tree}
A {\it decorated ribbon tree with bulk data}\index{decorated ribbon tree!with bulk data}\glsadd{syG8gammaplus} is a pair $\Gamma^+ = (\Gamma,\iota)$ of a decorated ribbon tree $\Gamma$ (Definition \ref{decribbon}, with the
restriction in Section \ref{sec;moduli} that all the interior edges are of d-type) and a map
$$
\iota : \{1,\dots,\ell\} \to C^{\rm int}_0(\mathcal T).
$$
We put $\ell(v) = \#\iota^{-1}(v)$ and regard the elements of $\iota^{-1}(v)$ as the interior marked points of the disk at $v$, enumerated in the increasing order.
We require that each interior vertex $v$ is {\it stable}, that is, $\beta(v) \ne 0$ or $k(v) + 1 + 2\ell(v) \ge 3$.
A {\it bulk input}\index{bulk input} for $\Gamma^+$ is a map $\vec b : \{1,\dots,\ell\} \to \{1,\dots,N_X\}$, which assigns the cycle $Q_{b_j}$ to the $j$-th interior marked point.
\end{defn}

\begin{defn}\label{defn17MGamma}
Let $\Gamma^+ = (\Gamma,\iota)$ be a decorated ribbon tree with bulk data with exterior vertices $v^{\rm ext}_0,\dots,v^{\rm ext}_k$, $\vec a$ a choice of
basis elements at the exterior edges of d-type as in Definition \ref{defn9MGamma}, and $\vec b$ a bulk input. We define
$$
\aligned
\mathcal M(\Gamma^+;\vec a;\vec b) =
&\left(\prod_{v \in C^{\rm int}_0(\mathcal T)} \mathcal M_{k(v)+1,\ell(v)}(\beta(v))\right)
\times_{\mathcal X\times X^{\ell}} \\
&\left(\prod_{e \in C^{\rm int}_1(\mathcal T)} G_{\kappa(e)} \times \prod_{i \ge 1,\, e^{\rm ext}_i \in C^d_1} P_{a_i}
\times \prod_{e^{\rm ext}_0 \in C^d_1} P^{a_0} \times \prod_{j=1}^{\ell} Q_{b_j}\right),
\endaligned
$$
where $\mathcal X$ and the maps to $\mathcal X$ are as in Definition \ref{defn9MGamma}, and the map from the first factor to $X^{\ell}$ is
$({\rm ev}^+_1,\dots,{\rm ev}^+_{\ell})$, the $j$-th component being the evaluation map at the $j$-th interior marked point of the disk at $\iota(j)$.
\end{defn}

Its (virtual) dimension is
$$
\dim\mathcal M(\Gamma^+;\vec a;\vec b) = \dim\mathcal M(\Gamma;\vec a) + \sum_{v}2\ell(v) + \sum_{j=1}^{\ell}(\dim Q_{b_j} - 2n),
$$
where $\dim\mathcal M(\Gamma;\vec a)$ is given by the formula in Section \ref{sec;Ank}.
For fixed $k$, $\beta$, $\ell$, $\vec a$, $\vec b$ we write $\mathcal M(k,\ell,\beta;\vec a;\vec b)$ for the formal sum of $\mathcal M(\Gamma^+;\vec a;\vec b)$
over the decorated ribbon trees with bulk data with $k+1$ exterior vertices, $\ell$ interior marked points and $\sum_v\beta(v) = \beta$.
Note that a decorated ribbon tree with bulk data has no nontrivial automorphisms, since the exterior vertices and the interior marked points are enumerated.

\subsection{Kuranishi structures, multisections and the operations $\frak q_{\ell,k,\beta}$}
\label{subsec;17q}

\subsubsection{The index set}
For the closed-open map we need operations $\frak q_{\ell,k,i}$ with three indices, where $\ell$ is the number of interior inputs, $k$ the number of
boundary inputs and $\lambda_i$ the energy. Unlike the case $\ell = 0$, there are operations of energy zero without boundary inputs:
the space $\mathcal M_{1,\ell}(0)$ ($\ell \ge 1$) of constant disks is stable.
For example $\frak q_{1,0,0}(Q_b)$ ($\ell = 1$, $k = 0$, $i = 0$; the space $\mathcal M_{1,1}(0)$ has one boundary marked point, which is the output) is the restriction of the Poincar\'e dual of $Q_b$ to $\tilde L$. We take this into account in the definition of the index set.
For $n, K, \ell_0 \in \Z_{\ge 0}$ we put\glsadd{syI1inkl}
$$
\aligned
I_{n,K,\ell_0} = \Big\{(i,k,\ell) \in \Z_{\ge 0}^3 \,\Big\vert\, &i \le K,\ \ell \le \ell_0,\ k \le n + \ell_0 - \ell + \left\lfloor\frac{\lambda_K - \lambda_i}{\lambda_*}\right\rfloor\Big\}\\
&\setminus \{(0,0,0),(0,1,0)\}.
\endaligned
$$
It is a finite set, and its intersection with $\{\ell = 0\}$ contains $I_{n,K}$ of Section \ref{subsec;homologydefn}.
We consider tree compositions as in Section \ref{subsec;homologydefn}, in which each vertex $v$ is decorated by an operation with index $(i_v,k_v,\ell_v)$,
and the interior inputs are distributed to the vertices; the tree composition has $k$ inputs, $\ell = \sum_v\ell_v$ interior inputs and energy $\lambda_i = \sum_v\lambda_{i_v}$.

\begin{lem}\label{lem17tree}
Let $(i,k,\ell) \in I_{n,K,\ell_0}$ and consider a tree composition with $k$ inputs, $\ell$ interior inputs and energy $\lambda_i$, such that
$(i_v,k_v,\ell_v) \ne (0,0,0)$ for all $v$. Then $(i_v,k_v,\ell_v) \in I_{n,K,\ell_0}$ for all $v$ with $(i_v,k_v,\ell_v) \ne (0,1,0)$.
\end{lem}
\begin{proof}
Let $z_v$ be the number of vertices $w$ above $v$ with $k_w = 0$. As in the proof of Lemma \ref{lem138}, $k_v \le k + z_v$.
We write $z_v = z^0_v + z^+_v$, where $z^+_v$ is the number of such $w$ with $\lambda_{i_w} = 0$. Since $(i_w,k_w,\ell_w) \ne (0,0,0)$, such $w$ has $\ell_w \ge 1$,
and the interior inputs at these vertices are different from those at $v$; hence $z^+_v \le \ell - \ell_v$. The other $w$ have energy $\ge \lambda_*$,
hence $z^0_v \le \lfloor(\lambda_i - \lambda_{i_v})/\lambda_*\rfloor$. Therefore
$$
k_v \le n + \ell_0 - \ell + \left\lfloor\frac{\lambda_K - \lambda_i}{\lambda_*}\right\rfloor + (\ell - \ell_v) + \left\lfloor\frac{\lambda_i - \lambda_{i_v}}{\lambda_*}\right\rfloor
\le n + \ell_0 - \ell_v + \left\lfloor\frac{\lambda_K - \lambda_{i_v}}{\lambda_*}\right\rfloor.
$$
Also $i_v \le i \le K$ and $\ell_v \le \ell \le \ell_0$.
\end{proof}

\subsubsection{Kuranishi structures and multisections}
The fiber product in Definition \ref{defn17MGamma} is taken simplex by simplex of the chains $G_{\kappa(e)}$, $P_{a_i}$, $P^{a_0}$, $Q_{b_j}$, by the construction
$\mathcal U\times_Y\Delta$ of Section \ref{subsec;12kura} (now with $Y$ containing the factors $X$ for the interior marked points). We obtain a Kuranishi structure on
$\mathcal M(\Gamma^+;\vec a;\vec b)$ parametrized by the product $\mathcal P(\Gamma^+;\vec a;\vec b)$ of the simplicial complexes underlying these chains
(Definition \ref{defn91}). Since the $Q_{b_j}$ are cycles, the parameter space is cycle-like in the directions of $Q_{b_j}$.
\par
The codimension one boundary of $\mathcal M(\Gamma^+;\vec a;\vec b)$ is described in the same way as in Section \ref{subsec;12glue}: the faces (D1), (D2), (B1), (B2),
where in (D1) the interior marked points of the disk at $v$ are distributed to the two disks $v_1$, $v_2$ (by property (2) above), and in (B1), (B2) the interior marked points
are distributed to the two trees. There are no new faces: the boundaries of the cycles $Q_{b_j}$ are empty, and the degenerations involving interior marked points only
(sphere bubbles, collisions of interior marked points) are of codimension two.
As in Section \ref{subsec;12glue}, the faces (D1) of $\mathcal M(\Gamma^+;\vec a;\vec b)$ and (D2) of $\mathcal M(\Gamma'^+;\vec a;\vec b)$ are the same space $F(\Gamma'^+,e)$,
and we do not glue them. The faces (B1) and (B2) are direct products:
$$
\aligned
\text{(B1)} \quad &\mathcal M(k_1,\ell_1,\beta_1;(a_0,\dots,a_{i},c,a_{i+k_2+1},\dots,a_k);\vec b_1) \\
&\times \mathcal M(k_2,\ell_2,\beta_2;(c',a_{i+1},\dots,a_{i+k_2});\vec b_2),
\endaligned
$$
weighted by the coefficients of $\Pi$, where $(\vec b_1,\vec b_2)$ runs over the decompositions of $\vec b$ according to the shuffles of $\{1,\dots,\ell\}$; and similarly for (B2).
\par
We construct transversal multivalued perturbations on $\mathcal M(\Gamma^+;\vec a;\vec b)$ by induction on $(\omega(\beta),k,\ell)$, for $(i,k,\ell) \in I_{n,K,\ell_0}$
($\omega(\beta) = \lambda_i$), and for fixed $(\omega(\beta),k,\ell)$ by downward induction on the codimension of the strata, in the same way as in Section \ref{sec;kuramulti}:
\begin{enumerate}
\item On the faces (B1), (B2) we take the products of the perturbations already constructed.
\item On the spaces $F(\Gamma'^+,e)$ and on the corners of type (a) we choose transversal perturbations by downward induction on the codimension, and use on $F(\Gamma'^+,e)$
as a face of $\mathcal M(\Gamma'^+;\vec a;\vec b)$ the perturbation canonically induced from the one on $F(\Gamma'^+,e)$ as a face of $\mathcal M(\Gamma^+;\vec a;\vec b)$
(Section \ref{subsec;12glue}).
\item We extend them to the interior by Proposition \ref{pro914}.
\item For $\ell = 0$ we use the perturbations of Section \ref{sec;kuramulti}.
\item The perturbations are invariant under the cyclic permutation of the exterior vertices (Section \ref{subsec;12cyclic}) and under the permutations of the interior
marked points (together with the corresponding permutation of $\vec b$). This is possible by averaging over the finite group $\Z_{k+1}\times\frak S_{\ell}$,
since the space of multivalued perturbations is closed under averaging and the boundary data are invariant by the induction hypothesis.
\end{enumerate}
By Lemma \ref{lem17tree}, the boundaries of the spaces with $(i,k,\ell) \in I_{n,K,\ell_0}$ involve only spaces with indices in $I_{n,K,\ell_0}$,
so the induction involves only finitely many spaces.

\subsubsection{The operations}
We define, for $(i,k,\ell) \in I_{n,K,\ell_0}$ and $\omega(\beta) = \lambda_i$,
\begin{equation}\label{form17qdef}
\frak q_{\ell,k,\beta}(Q_{b_1},\dots,Q_{b_{\ell}};P_{a_1},\dots,P_{a_k}) = \sum_{a_0}[\mathcal M(k,\ell,\beta;\vec a;\vec b)]\,P_{a_0} \in H(R;\Q),
\end{equation}
where $[\mathcal M(k,\ell,\beta;\vec a;\vec b)] \in \Q$ is the sum of the virtual counts of the zero dimensional spaces $\mathcal M(\Gamma^+;\vec a;\vec b)$.
(For the switching components the inputs and outputs are the corresponding points, as in Section \ref{sec;Ank}.) We put
$\frak q_{\ell,k,i} = \sum_{\omega(\beta) = \lambda_i}\frak q_{\ell,k,\beta}$.
By (4), $\frak q_{0,k,i} = \frak m_{k,i}$ is the $A_{n,K}$ structure $\frak m^{(n,K)}$ of Section \ref{subsec;12AnK}.
By (5), $\frak q_{\ell,k,i}$ is invariant under the permutations of the interior inputs, with the Koszul signs with respect to the degrees in $H(X;\Q)[2]$,
so it induces a map
$$
\frak q_{\ell,k,i} : E_{\ell}(H(X;\Q)[2]) \otimes B_kH(R;\Q) \to H(R;\Q),
$$
and it is cyclic in the boundary inputs:
$$
\langle\frak q_{\ell,k,i}({\bf y};x_1,\dots,x_k),x_0\rangle = (-1)^{*}\langle\frak q_{\ell,k,i}({\bf y};x_0,x_1,\dots,x_{k-1}),x_k\rangle,
$$
with $* = \deg'x_0(\deg'x_1 + \dots + \deg'x_k)$, for ${\bf y} \in E_{\ell}(H(X;\Q)[2])$ of even degree, with the appropriate Koszul sign in general.
Since all the moduli spaces and perturbations are defined over $\Q$, the counts are rational.

\subsection{The $L_{\infty}$ relation}
\label{subsec;17Linfty}

\begin{prop}\label{prop17Linfty}
The operations $\{\frak q_{\ell,k,i} \mid (i,k,\ell) \in I_{n,K,\ell_0}\}$ satisfy the relation (\ref{qmaineq}) of Theorem \ref{theorem12} (1), for the coefficient of $T^{\lambda_i}$
with $k$ boundary inputs and $\ell$ interior inputs, for each $(i,k,\ell) \in I_{n,K,\ell_0}$. (By Lemma \ref{lem17tree}, only $\frak q_{\ell',k',i'}$ with
$(i',k',\ell') \in I_{n,K,\ell_0}$ appear in it.)
\end{prop}
\begin{proof}
We apply Proposition \ref{prop913} to the one dimensional spaces $\mathcal M(\Gamma^+;\vec a;\vec b)$ and sum over $\Gamma^+$.
As in Section \ref{sec;kuramulti}, the contributions of the faces (D1) and (D2) cancel, since the perturbations on the two copies of $F(\Gamma'^+,e)$ are related by the
canonical induction and the identification reverses the orientations. The remaining faces (B1), (B2) are the direct products described in Subsection \ref{subsec;17q},
and the sum of their counts is the left hand side of (\ref{qmaineq}): the decomposition of $\vec b$ into $(\vec b_1,\vec b_2)$ according to the shuffles gives the coproduct
${\bf y}\mapsto\sum{\bf y}^{2;1}_{c_1}\otimes{\bf y}^{2;2}_{c_1}$ of $E(H(X;\Q)[2])$, and the cutting of the tree at the edge $e$ gives the deconcatenation of ${\bf x}$.
There is no term containing the coboundary of $H(X)$, since the $Q_b$ are cycles. The signs follow from Section \ref{subsec;21orient} (the de Rham version is
\cite[Proposition 9.39]{AFOOO}).
\end{proof}

\subsubsection{Translation into an $L_{\infty}$ homomorphism}
We next translate Proposition \ref{prop17Linfty} into the language of $L_{\infty}$ homomorphisms, following \cite[Subsection 7.4.3]{fooo092}.
Let $\frak m$ be a $\mathcal G$-gapped $A_{n,K}$ structure on $C = H(R;\Q)$. We denote by $CH_{\mathcal G}(C,C)$ the set of $\mathcal G$-gapped Hochschild cochains\index{Hochschild cochain}\glsadd{syC1chg}
$\varphi = (\varphi_{k,i})$, $\varphi_k = \sum_i T^{\lambda_i}\varphi_{k,i}$, $\varphi_{k,i} \in {\rm Hom}_{\Q}(B_kC,C)$, regarded as coderivations of $BC$,
and by $I_{n,K} \subset CH_{\mathcal G}(C,C)$ the subset of those with $\varphi_{k,i} = 0$ for $(i,k) \in I_{n,K}$.
As in \cite[Definition 7.4.109]{fooo092} (see also \cite[Definition 15.3]{AFOOO}), the quotient
$$
CH_{n,K}(C,C) = CH_{\mathcal G}(C,C)/I_{n,K}
$$
is a differential graded Lie algebra, with the Hochschild differential $\delta(\varphi) = \widehat{\frak m}\circ\widehat\varphi - (-1)^{\deg\varphi}\widehat\varphi\circ\widehat{\frak m}$
and the bracket $[\varphi,\varphi'] = -\frac12(\widehat\varphi\circ\widehat\varphi' - (-1)^{\deg\varphi\deg\varphi'}\widehat\varphi'\circ\widehat\varphi)$ of \cite[Definition 7.4.26]{fooo092}.
(The $A_{n,K}$ relation implies that $\delta\circ\delta \equiv 0$ modulo $I_{n,K}$, by Lemma \ref{lem138}.)
We regard $H(X;\Q)[1]$ as an $L_{\infty}$ algebra with the trivial structure ($\frak l_k = 0$ for all $k$, since the coboundary operator on $H(X;\Q)$ is zero).
\par
For ${\bf y} = y_1\otimes\dots\otimes y_{\ell}$ we put ${\bf y}^{\rm op} = (-1)^{\sum_{i<j}\deg'y_i\deg'y_j}\,y_{\ell}\otimes\dots\otimes y_1$ and
$$
\frak q^{o}_{\ell}({\bf y}) = \big(\frak q_{\ell,k,i}({\bf y}^{\rm op};\cdot)\big)_{(i,k)} \in CH_{n,K}(C,C),
$$
as in \cite[(7.4.39.1)]{fooo092} and \cite[(15.15)]{AFOOO}.

\begin{cor}\label{cor17Linfty}
The maps $\{\frak q^o_{\ell}\}_{1 \le \ell \le \ell_0}$ define a strict and $\mathcal G$-gapped filtered $L_{\ell_0}$ homomorphism
$$
\widehat{\frak q}^o : H(X;\Q)[1] \to CH_{n,K}(H(R;\Q),H(R;\Q)),
$$
that is, the $L_{\infty}$ relations hold for the components with at most $\ell_0$ inputs. Here the right hand side is defined by $\frak m = \frak m^{(n,K)}$.
\end{cor}
\begin{proof}
This follows from Proposition \ref{prop17Linfty} by \cite[Proposition 7.4.34 and Corollary 7.4.40]{fooo092}, which show that the relation (\ref{qmaineq}) for $\frak q$
is equivalent to the $L_{\infty}$ relation for $\widehat{\frak q}^o$; the sign $(-1)^{\deg y}$ in \cite[(7.4.20)]{fooo092} plays no role since the coboundary of $H(X;\Q)$ vanishes.
The components with $\ell = 0$ give the Hochschild differential, which is the case $\frak q_{0,k} = \frak m_k$ (\cite[(7.4.33)]{fooo092}).
The $A_{n,K}$ version is \cite[Lemma 7.4.113]{fooo092}.
\end{proof}

\subsubsection{The bulk deformation form}
It is convenient to rewrite $\frak q$ as a deformation of $\frak m$ over a ring of formal variables, following \cite[Lemma 7.4.116]{fooo092}.
Let $\{r_b\}$ be formal variables corresponding to the basis $\{Q_b\}$, of degree $2 - \deg Q_b$ (so that $r_bQ_b$ has degree $2$). Let
$R^{\rm sup}$ be the free graded commutative\glsadd{syR2rsup} $\Q$-algebra generated by them (polynomial in the even variables and exterior in the odd ones), and
$R^{\rm sup}_{\ell_0} = R^{\rm sup}/(\text{elements of degree} > \ell_0 \text{ in } r)$, where the degree in $r$ is the polynomial degree.
$R^{\rm sup}_{\ell_0}$ is a finite dimensional graded commutative $\Q$-algebra, and its maximal ideal $R^{\rm sup}_{\ell_0,+}$ (generated by $r_b$) is nilpotent.
We put $\frak b = \sum_b r_bQ_b$ and
\begin{equation}\label{form17bulk}
\frak m^{\frak b}_{k,i}(x_1,\dots,x_k) = \sum_{\ell=0}^{\ell_0}\frac{1}{\ell!}\frak q_{\ell,k,i}(\frak b^{\otimes\ell};x_1,\dots,x_k) \in H(R;\Q)\otimes R^{\rm sup}_{\ell_0}.
\end{equation}
Since the interior marked points are ordered in the definition of $\frak q$ (Subsection \ref{subsec;17q}), we put the factor $1/\ell!$, as in \cite[(9.37)]{AFOOO}.

\begin{lem}\label{lem17bulk}
\begin{enumerate}
\item The relations of Proposition \ref{prop17Linfty} for $(i,k,\ell) \in I_{n,K,\ell_0}$ are equivalent to the $A_{\infty}$ relations of $\frak m^{\frak b}$ for the coefficients
of $T^{\lambda_i}r^{\alpha}$ with $(i,k,|\alpha|) \in I_{n,K,\ell_0}$, where $|\alpha|$ is the degree of the monomial $r^{\alpha}$.
Conversely, an $R^{\rm sup}_{\ell_0}$-linear structure of this kind which reduces to $\frak m$ modulo $R^{\rm sup}_{\ell_0,+}$ is of the form (\ref{form17bulk}) for unique $\frak q$.
\item $\frak m^{\frak b}$ is cyclic with respect to the $R^{\rm sup}_{\ell_0}$-bilinear extension of the pairing.
\end{enumerate}
\end{lem}
\begin{proof}
(1) is \cite[Lemma 7.4.116]{fooo092}: the coefficient of $r^{\alpha}$ in the $A_{\infty}$ relation of $\frak m^{\frak b}$ is, up to the factor $\alpha!/|\alpha|!$, the relation
(\ref{qmaineq}) with ${\bf y} = Q^{\alpha}$, since the coproduct of $E(H(X)[2])$ corresponds to the product of the monomials. The converse is proved by reading off
$\frak q$ from the coefficients, as in loc. cit. (2) follows from the cyclic symmetry of $\frak q$ in Subsection \ref{subsec;17q}, since $\frak b$ has even total degree.
\end{proof}

We call $\frak m^{\frak b}$ the {\it bulk-deformed $A_{n,K,\ell_0}$ structure}\index{bulk-deformed $A_{n,K,\ell_0}$ structure}.
By Lemma \ref{lem17bulk} and Remark \ref{rem13coeff}, the notions of Section \ref{sec;homologicalalgebra} apply to it, with the ground field $\Q$ replaced by the coefficient ring $R^{\rm sup}_{\ell_0}$
and the index set $I_{n,K}$ replaced by the set of $(i,k,\alpha)$ with $(i,k,|\alpha|) \in I_{n,K,\ell_0}$; all the constructions of Section \ref{sec;homologicalalgebra}
are $R^{\rm sup}_{\ell_0}$-linear and use only the facts that $\Q$ is contained in the coefficient ring (to integrate polynomials and to take exponentials and logarithms of
unipotent maps) and Lemma \ref{lem138}, whose analogue is Lemma \ref{lem17tree}.
In particular a {\it unipotent} $R^{\rm sup}_{\ell_0}$-linear $A_{n,K,\ell_0}$ functor $\Phi^{\frak b} : \frak m^{\frak b}_0 \to \frak m^{\frak b}_1$ is one with
$\Phi^{\frak b}_{1,0} \equiv {\rm id}$ modulo $R^{\rm sup}_{\ell_0,+}$, and its reduction modulo $R^{\rm sup}_{\ell_0,+}$ is a unipotent $A_{n,K}$ functor $\Phi : \frak m_0 \to \frak m_1$.
In terms of $\frak q$, the existence of such $\Phi^{\frak b}$ reducing to $\Phi$ means that $\widehat{\frak q}^o_1$ is homotopic, as an $L_{\ell_0}$ homomorphism, to the composition of
$\widehat{\frak q}^o_0$ with the isomorphism $\Phi_* : CH_{n,K}(C,C)_{\frak m_0} \to CH_{n,K}(C,C)_{\frak m_1}$, $\widehat\varphi \mapsto \widehat\Phi\circ\widehat\varphi\circ\widehat\Phi^{-1}$,
of differential graded Lie algebras (\cite[Section 7.4.6]{fooo092}).

\subsection{Independence of the choices: the bifurcation argument}
\label{subsec;17bifurcation}

\begin{thm}\label{thm17indep}
Let $\frak m^{\frak b}_0$ and $\frak m^{\frak b}_1$ be the bulk-deformed $A_{n,K,\ell_0}$ structures obtained in Subsections \ref{subsec;17q}, \ref{subsec;17Linfty}
from two choices of Kuranishi structures on $\mathcal M_{k+1,\ell}(\beta)$ and of multivalued perturbations, with the same cycles $P_a$, $Q_b$ and the same chain $G$.
Then there exists a unipotent and cyclic $R^{\rm sup}_{\ell_0}$-linear $A_{n,K,\ell_0}$ functor $\Phi^{\frak b} : \frak m^{\frak b}_0 \to \frak m^{\frak b}_1$, defined over $\Q$.
Its reduction $\Phi$ modulo $R^{\rm sup}_{\ell_0,+}$ is a unipotent cyclic $A_{n,K}$ functor $\frak m_0 \to \frak m_1$ as in Theorem \ref{thm15main}.
\par
The same holds when we compare, for $(n,K,\ell_0) \le (n',K',\ell'_0)$, the restriction of $\frak m^{\frak b}$ for $(n',K',\ell'_0)$ (reduced to $R^{\rm sup}_{\ell_0}$) with that for $(n,K,\ell_0)$.
\end{thm}

The second statement is a special case of the first, as in Theorem \ref{thm15main}. We prove the first in several steps.

\subsubsection{Step 1: the one parameter family}
As in Section \ref{subsec;15family}, we take a Kuranishi structure on $\mathcal M_{k+1,\ell}(\beta)\times[0,1]_t$ parametrized by the simplicial complex $[0,1]$,
satisfying (2), (3) of Subsection \ref{subsec;17cycles} for each $t$, and whose restrictions to $t = 0, 1$ are the two given ones.
For $\ell = 0$ we take the family used in Section \ref{subsec;15family}. Applying the construction of Subsection \ref{subsec;17q} for each $t$, we obtain the spaces
$\mathcal M(\Gamma^+;\vec a;\vec b)^{[0,1]}$ with the maps ${\rm t}$ to $[0,1]$. We choose multivalued perturbations on them by the same induction as in Subsection \ref{subsec;17q},
which restrict to the given ones at $t = 0, 1$ and are constant near $t = 0, 1$. In addition we require that they are transversal as families, that is, the multivalued
perturbation on $\mathcal M(\Gamma^+;\vec a;\vec b)^{[0,1]}$, which has dimension $\dim\mathcal M(\Gamma^+;\vec a;\vec b) + 1$, is transversal.
\par
For each $t$, the restriction to the fiber over $t$ defines operations $\frak q^t_{\ell,k,i}$ by (\ref{form17qdef}), whenever the perturbations on the fibers over $t$ of the relevant
families are transversal. This is the case except for finitely many values of $t$: the walls defined below, and the critical values of ${\rm t}$ on the one dimensional zero sets
of the families of dimension $1$ (the births and deaths of solutions).

\subsubsection{Step 2: the walls}
If the count by the fiber over $t$ does not depend on $t$, then $\frak m^{\frak b}_0 = \frak m^{\frak b}_1$ and there is nothing to prove.
In general, the count jumps at the following values of $t$. Let $\mathcal M(\Gamma^+;\vec a;\vec b)^{[0,1]}$ be a family of dimension $0$, that is,
$\dim\mathcal M(\Gamma^+;\vec a;\vec b) = -1$ at each fixed $t$. The zero set of the perturbation on it is a finite set $Z(\Gamma^+;\vec a;\vec b)$ of points $z$ with rational weights ${\rm w}(z)$
and times ${\rm t}(z) \in (0,1)$. For a generic choice of the perturbations, the times ${\rm t}(z)$ of the zeros in the finitely many families of dimension $0$ relevant to
$I_{n,K,\ell_0}$ are mutually distinct. We call these times $t_1 < t_2 < \dots < t_N$ the {\it walls}\index{wall}.
Since $(n,K,\ell_0)$ is fixed, there are finitely many walls.

\begin{lem}\label{lem17walls}
The operations $\frak q^t_{\ell,k,i}$ ($(i,k,\ell) \in I_{n,K,\ell_0}$) are independent of $t$ on each interval $(t_{j-1},t_j)$ ($t_0 = 0$, $t_{N+1} = 1$).
\end{lem}
\begin{proof}
Let $t, t' \in (t_{j-1},t_j)$, $t < t'$, be values at which the operations are defined. Consider a family $\mathcal M(\Gamma^+;\vec a;\vec b)^{[t,t']}$ of dimension $1$ (that is, of dimension $0$ at fixed time) over $[t,t']$, and apply
Proposition \ref{prop913} to it. Its boundary consists of the fibers over $t$ and $t'$, the faces (D1), (D2), whose contributions cancel, and the faces (B1), (B2) over $[t,t']$.
The latter are direct products of two families over $[t,t']$ at the same time, of dimensions $d_1 + 1$ and $d_2 + 1$ with $d_1 + d_2 = -1$ (at fixed time).
Hence one of them has dimension $\le 0$ as a family, and its zero set over $[t,t']$ is empty since $[t,t']$ contains no wall (and families of negative dimension have no zeros).
Therefore the counts over $t$ and $t'$ coincide.
\end{proof}

\subsubsection{Step 3: the wall crossing}
Let $t_j$ be a wall and $z$ the unique zero at time $t_j$, in the family $\mathcal M(\Gamma_z^+;\vec a_z;\vec b_z)^{[0,1]}$ of dimension $0$, with $k_z + 1$ exterior vertices,
$\ell_z$ interior marked points and energy $\omega(\beta_z) = \lambda_{i_z}$. (The pair $(\Gamma_z^+,\vec a_z,\vec b_z)$ and its images under the cyclic permutations and the permutations of the
interior marked points have zeros at $t_j$ simultaneously, by the invariance (5) of the multivalued perturbations in Subsection \ref{subsec;17q}; we include all of them in $z$.) We define an $R^{\rm sup}_{\ell_0}$-linear operation of shifted degree $0$
$$
\begin{gathered}
\frak c^{(j)}_{k,i}(x_1,\dots,x_k) = \sum_{\ell}\frac{1}{\ell!}\frak c^{(j)}_{\ell,k,i}(\frak b^{\otimes\ell};x_1,\dots,x_k), \\
\frak c^{(j)}_{\ell,k,i}(Q_{\vec b};P_{\vec a}) = \sum_{a_0}{\rm w}(z)\,\epsilon(z)\,P_{a_0},
\end{gathered}
$$
where the sum is over the zeros at $t_j$ with $(i,k,\ell) = (i_z,k_z,\ell_z)$, and $\epsilon(z) = \pm 1$ is the sign determined by the orientation of the family at $z$.
In other words $\frak c^{(j)}$ is the count of the moduli spaces of virtual dimension $-1$ which are exceptionally nonempty at the time $t_j$.
We denote by $\widehat{\frak c}^{(j)}$ the coderivation of $B(H(R;\Q))\otimes R^{\rm sup}_{\ell_0}$ induced by $\frak c^{(j)}$ (Remark \ref{rem134}), 
that is, $\widehat{\frak c}^{(j)}(x_1\otimes\dots\otimes x_k) = \sum\pm\, x_1\otimes\dots\otimes\frak c^{(j)}(x_{a+1},\dots,x_b)\otimes\dots\otimes x_k$.
Note that $\frak c^{(j)}$ has no components with $(i,k,\ell) = (0,0,0), (0,1,0)$, since there is no stable decorated ribbon tree with bulk data with these indices.
Hence each application of $\widehat{\frak c}^{(j)}$ either increases the energy by at least $\lambda_*$, or consumes an interior input, or decreases the number of boundary inputs.
Therefore, on each component in $I_{n,K,\ell_0}$, only finitely many terms of $\exp(\widehat{\frak c}^{(j)}) = \sum_m(\widehat{\frak c}^{(j)})^m/m!$ are nonzero. 
By the cyclic invariance of the perturbations, $\widehat{\frak c}^{(j)}$ is cyclic in the sense of Remark \ref{rem134}.

\begin{prop}\label{prop17wall}
Let $\frak m^{\frak b,\pm}$ be the bulk-deformed $A_{n,K,\ell_0}$ structures at $t_j \pm \epsilon$. Then
$$
\exp(\widehat{\frak c}^{(j)}) : \frak m^{\frak b,-} \to \frak m^{\frak b,+}
$$
is a unipotent cyclic $R^{\rm sup}_{\ell_0}$-linear $A_{n,K,\ell_0}$ isomorphism, up to the sign convention of $\frak c^{(j)}$.
Equivalently, $\{\frak m^{\frak b,t},\frak c^{\frak b,t}\}$ with
$$
\widehat{\frak m}^{\frak b,t} = \exp(t\widehat{\frak c}^{(j)})\circ\widehat{\frak m}^{\frak b,-}\circ\exp(-t\widehat{\frak c}^{(j)}), \qquad \frak c^{\frak b,t} = \frak c^{(j)}
$$
is a cyclic $R^{\rm sup}_{\ell_0}$-linear $A_{n,K,\ell_0}$ pseudo-isotopy (Definition \ref{defn1310}) from $\frak m^{\frak b,-}$ to $\frak m^{\frak b,+}$, which is polynomial in $t$ and
whose $dt$ component is the constant $\frak c^{(j)}$.
\end{prop}
\begin{proof}
We apply the construction of Sections \ref{sec;Ainfty} and \ref{sec;selfglue}, with interior marked points added, to the family over $[t_j - \epsilon,t_j+\epsilon]$.
The refined time-ordered trees (Definition \ref{defn15hathat}) are defined in the same way, with bulk data distributed to the inner trees, and the moduli spaces of time-ordered products
are fiber products over the time parameters only (Section \ref{subsec;15moduli}). In a zero dimensional moduli space of time-ordered products, all the inner families are of dimension $0$
(Section \ref{subsec;16general}), hence each outer vertex carries a zero of a family of dimension $0$ in $[t_j-\epsilon,t_j+\epsilon]$, which is the zero $z$ (or one of its images) at $t_j$.
Thus all the outer vertices carry the same zero at the same time, which is the situation of self gluing (Section \ref{subsec;16problem}). We use the random perturbation of
Section \ref{subsec;16general}: for $m$ outer vertices (the interior vertices of the outer tree, Definition \ref{defn15hathat}), the times are independent and identically distributed, 
and the probability of a given linear order is $1/m!$.
Summing over the outer trees, the count of the time-ordered products with $m$ outer vertices is the $m$-th term $(\widehat{\frak c}^{(j)})^m/m!$ of the exponential, applied
in the coalgebra $B(H(R;\Q))\otimes R^{\rm sup}_{\ell_0}$. 
\par
This identification is not obvious, and we explain it in an example (Figure \ref{fig17third}). Consider the outer tree $T$ with three outer vertices $v$, $w_1$, $w_2$, 
all carrying $\frak c^{(j)}$, where $w_1$, $w_2$ are attached to $v$. The time-ordered product requires ${\rm t}(w_1), {\rm t}(w_2) < {\rm t}(v)$. Of the $3! = 6$ orders of the 
three independent and identically distributed times, exactly two satisfy this, so the contribution of $T$ is $\frac{2}{6} = \frac13$ times the product of the counts at the vertices. 
On the other hand, the term $(\widehat{\frak c}^{(j)})^3/3!$ contains the composition corresponding to $T$ twice: in $\widehat{\frak c}^{(j)}\circ\widehat{\frak c}^{(j)}\circ\widehat{\frak c}^{(j)}$ 
the first two factors (from the right) may produce the outputs of $w_1$ and $w_2$ in either order, and the last one is $v$. Each has the coefficient $\frac16$, which gives $\frac13$ again. 
In general, an outer tree $T$ with $m$ outer vertices appears in $(\widehat{\frak c}^{(j)})^m$ once for each linear order of its vertices compatible with the tree 
(the order in which the vertices are applied, from the leaves to the root), so its coefficient in $\exp(\widehat{\frak c}^{(j)})$ is $e(T)/m!$, where $e(T)$ is the number of such 
orders; this is exactly the probability that the $m$ times satisfy the order required by $T$ (see Lemma \ref{lem17TOident} for the details).

\begin{figure}[h]
\centering
\begin{tikzpicture}[scale=0.8]
\coordinate (R) at (0,-1.0); \coordinate (V) at (0,0); \coordinate (W1) at (-1.3,1.4); \coordinate (W2) at (0.6,1.4);
\draw (R) -- (V) -- (W1); \draw (V) -- (W2); \draw (V) -- (3.2,2.6);
\draw (W1) -- (-2.1,2.5); \draw (W1) -- (-1.3,2.6); \draw (W1) -- (-0.5,2.5);
\draw (W2) -- (0.1,2.6); \draw (W2) -- (0.8,2.7); \draw (W2) -- (1.5,2.5);
\foreach \p in {V,W1,W2} \fill (\p) circle (2.5pt);
\node[below right] at (V) {$v$}; \node[left] at (W1) {$w_1\ $}; \node[right] at (W2) {$\ w_2$};
\end{tikzpicture}
\caption{An outer tree with three outer vertices carrying $\frak c^{(j)}$. The probability of the required order is $\frac13$, and in $(\widehat{\frak c}^{(j)})^3/3!$ this tree appears 
twice with the coefficient $\frac16$.}
\label{fig17third}
\end{figure}
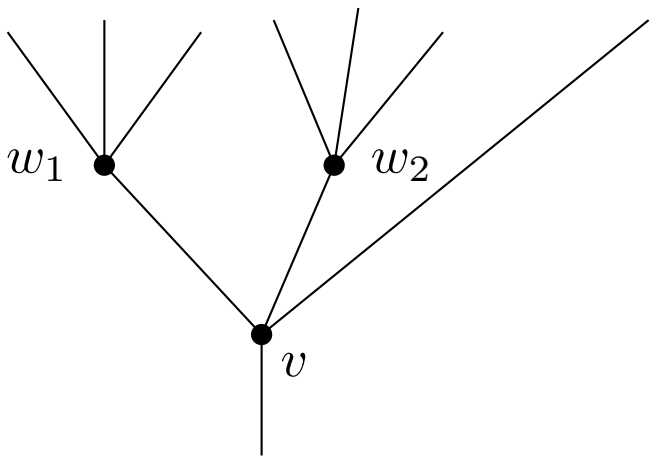

\par The boundary analysis of Section \ref{subsec;15moduli}, (C1)--(C4), with the
random perturbation of Section \ref{subsec;16general}, shows that this is an $A_{n,K,\ell_0}$ functor from $\frak m^{\frak b,-}$ to $\frak m^{\frak b,+}$.
It is unipotent and cyclic, since $\frak c^{(j)}$ has no component with $(i,k,\ell) = (0,1,0)$ and is cyclic.
\par
For the second statement, $\frac{d}{dt}\widehat{\frak m}^{\frak b,t} = [\widehat{\frak c}^{(j)},\widehat{\frak m}^{\frak b,t}]$, and the other conditions of Definition \ref{defn1310}
(except unitality) hold since $\widehat{\frak c}^{(j)}$ is cyclic and $\exp(t\widehat{\frak c}^{(j)})$ is a cyclic isomorphism for each $t$ (Lemma \ref{lem1314}).
Since only finitely many powers of $\widehat{\frak c}^{(j)}$ contribute to each relevant component, $\widehat{\frak m}^{\frak b,t}$ is polynomial in $t$.
\end{proof}

Note that the $dt$ component of the pseudo-isotopy, that is, the homotopy between the closed-open maps, is given by the moduli spaces of virtual dimension $-1$
which are exceptionally nonempty. In terms of $\frak q$, Proposition \ref{prop17wall} says that $\widehat{\frak q}^{o,+}$ and $\exp(\widehat{\frak c}^{(j)}_{\ell = 0})_*\circ\widehat{\frak q}^{o,-}$
are homotopic as $L_{\ell_0}$ homomorphisms, where the homotopy is given by the components $\frak c^{(j)}_{\ell,k,i}$ with $\ell \ge 1$.

\subsubsection{Step 4: composition over the walls}
\begin{proof}[Proof of Theorem \ref{thm17indep}]
By Lemma \ref{lem17walls} and Proposition \ref{prop17wall},
$$
\Phi^{\frak b} = \exp(\widehat{\frak c}^{(N)})\circ\dots\circ\exp(\widehat{\frak c}^{(1)}) : \frak m^{\frak b}_0 \to \frak m^{\frak b}_1
$$
is a unipotent, cyclic, $R^{\rm sup}_{\ell_0}$-linear $A_{n,K,\ell_0}$ functor. All the counts are rational by Section \ref{subsec;16general}, so $\Phi^{\frak b}$ is defined over $\Q$.
Its reduction modulo $R^{\rm sup}_{\ell_0,+}$ is $\Phi = \exp(\widehat{\frak c}^{(N)}_{\ell=0})\circ\dots\circ\exp(\widehat{\frak c}^{(1)}_{\ell=0})$, which is the functor of
Theorem \ref{thm15main} constructed from the same family: by Lemma \ref{lem;16walls}, the count of a moduli space of time-ordered products is the sum over the assignments of zeros to the
outer vertices, and the order of the times of different zeros is the order of the walls.
\end{proof}

By Proposition \ref{prop1320} (in the $R^{\rm sup}_{\ell_0}$-linear version), $\frak m^{\frak b}_0$ and $\frak m^{\frak b}_1$ are pseudo-isotopic by a polynomial
pseudo-isotopy. Note that we cannot simply concatenate the pseudo-isotopies of Proposition \ref{prop17wall} over the walls, since the concatenation of polynomial families is not polynomial
(Remark \ref{rem1322}); this is why we compose the isomorphisms and then use Proposition \ref{prop1320}.
\par
{\it Self gluing.}
In the above argument the self gluing appears in two places. 
The first is the time-ordered products over a single wall (Proposition \ref{prop17wall}): all the outer vertices carry the same zero $z$ (or its images), at the same time $t_j$ before the perturbation. 
This is the problem of self gluing of Section \ref{subsec;16problem}: without the random perturbation the time-ordered products would not be transversal, and the counts would not be well-defined. 
With the random perturbation of Section \ref{subsec;16general}, the times become independent and identically distributed, and the contribution of an outer tree $T$ with $m$ outer vertices is $e(T)/m!$, 
which is its coefficient in $\exp(\widehat{\frak c}^{(j)})$, as explained in the proof of Proposition \ref{prop17wall} (Figure \ref{fig17third}). 
This is the reason why the wall crossing is given by the exponential of $\widehat{\frak c}^{(j)}$, and the rationality of the coefficients $e(T)/m!$ is the reason why it is defined over $\Q$. 
The second place is in the moduli spaces of the family itself, where a zero dimensional family may be glued with itself along the time parameter; it is treated by the same random perturbation, 
in the same way as in Section \ref{sec;selfglue}. The interior marked points do not cause any new problem, since they do not change the structure of the time parameters.

\subsubsection{Comparison with the time-ordered products}
The family of Step 1 also determines an $R^{\rm sup}_{\ell_0}$-linear functor $\Phi^{\frak b,{\rm TO}}_{\gamma}$ by the time-ordered products of Sections \ref{sec;Ainfty} and \ref{sec;selfglue}, with the bulk inputs distributed among the outer vertices as in the proof of Proposition \ref{prop17wall} (here $\gamma$ denotes the path $t \mapsto$ (the choices at $t$)). We show that it coincides with the functor obtained by the bifurcation argument. This is used in Subsection \ref{subsec;16pp}.

\begin{lem}\label{lem17TOident}
$\Phi^{\frak b,{\rm TO}}_{\gamma} = \exp(\widehat{\frak c}^{(N)})\circ\dots\circ\exp(\widehat{\frak c}^{(1)})$.
\end{lem}
\begin{proof}
{\it Reduction to a single wall.} Both sides are compatible with the composition of paths: the right hand side by definition, and the left hand side by Proposition \ref{prop16compose}, whose proof applies without change with the bulk inputs. We choose $0 = s_0 < s_1 < \dots < s_N = 1$ with $t_j \in (s_{j-1},s_j)$, and reparametrize $\gamma$ so that it is constant near each $s_j$. This does not change the counts of the time-ordered products: the times of zeros at different walls keep their order (the random perturbations are small), and for outer vertices carrying zeros at the same wall only the fact that their times are independent and identically distributed is used below, which is preserved. Let $\gamma_j$ be the restriction of $\gamma$ to $[s_{j-1},s_j]$, reparametrized to $[0,1]$. Then $\gamma = \gamma_N * \dots * \gamma_1$ and $\Phi^{\frak b,{\rm TO}}_{\gamma} = \Phi^{\frak b,{\rm TO}}_{\gamma_N}\circ\dots\circ\Phi^{\frak b,{\rm TO}}_{\gamma_1}$. It suffices to show $\Phi^{\frak b,{\rm TO}}_{\gamma_j} = \exp(\widehat{\frak c}^{(j)})$.
\par
{\it A single wall.} The path $\gamma_j$ has the single wall $t_j$. In a zero dimensional moduli space of time-ordered products all the inner families are of dimension $0$, and the only zeros of the zero dimensional families over $\gamma_j$ are $z$ and its images $gz$ under the cyclic permutations and the permutations of the interior marked points, all at the time $t_j$. Hence every outer vertex carries one of them, and we are in the situation of self gluing (Section \ref{subsec;16problem}), possibly with different images at different vertices.
\par
Fix an outer tree $T$ with $m$ outer vertices $v$, a labeling $v \mapsto z_v \in \{gz\}$ and a distribution of the bulk inputs. Under the random perturbation of Section \ref{subsec;16general} the parameters $\xi_v$ of the outer vertices are independent (condition (1) there), and by the cyclic invariance (3) the distribution of the time ${\rm t}((z_v)_{\xi_v})$ is the same for all images; by (4) it has no atoms. Thus the $m$ times are independent and identically distributed with a continuous distribution, and each of the $m!$ linear orders of them has probability $1/m!$, whether or not the labels coincide. The configuration contributes if and only if the times lie in $\Delta(\Gamma)$, that is, the order is a linear extension of the partial order of $T$ ($t_v > t_w$ if $v$ lies on the path from $w$ to the root; Lemma \ref{lem;16walls}). Therefore the count of $(T,(z_v))$ is
$$
\frac{e(T)}{m!}\prod_v{\rm w}(z_v)\,\epsilon(z_v),
$$
where $e(T)$ is the number of linear extensions.
On the other hand, $(\widehat{\frak c}^{(j)})^m$ is the sum, over the outer trees $T$ with $m$ vertices, the labelings $(z_v)$ (independently at each vertex, since $\frak c^{(j)}$ is the sum over all the images), the distributions of the bulk inputs, and the linear extensions of $T$ (the $k$-th factor from the right inserts the $k$-th vertex), of $\prod_v{\rm w}(z_v)\epsilon(z_v)$. The factors $1/\ell!$ of the bulk inputs are the same on both sides, by the coproduct formula of $E(H(X)[2])$ (Lemma \ref{lem17bulk}). Summing over $(T,(z_v))$ and $m$, we obtain $\Phi^{\frak b,{\rm TO}}_{\gamma_j} = \sum_m(\widehat{\frak c}^{(j)})^m/m! = \exp(\widehat{\frak c}^{(j)})$, the sum being finite on each component (Step 3).
\end{proof}

\subsection{The homotopy inductive limit}
\label{subsec;17limit}

We now construct the $A_{\infty}$ version, in the same way as \cite[Section 15]{AFOOO}.
We take a sequence $(n_1,K_1,\ell_1) \le (n_2,K_2,\ell_2) \le \cdots$ with $\lim n_a = \lim K_a = \lim\ell_a = \infty$, and we use the same sequence $(n_a,K_a)$ and the same choices for
$\ell = 0$ as in the proof of Theorem \ref{thm11} (Section \ref{subsec;16completion}).
\par
{\it Step 1.} For each $a$, Subsections \ref{subsec;17q}, \ref{subsec;17Linfty} give an $R^{\rm sup}_{\ell_a}$-linear bulk-deformed $A_{n_a,K_a,\ell_a}$ structure $\frak m^{\frak b,(a)}$
whose reduction modulo $R^{\rm sup}_{\ell_a,+}$ is $\frak m^{(a)}$. In Step 1 of the proof of Theorem \ref{thm11} we replaced $\frak m^{(a)}$ by a strictly unital one,
$\Psi^{(a)*}\frak m^{(a)}$, using a unipotent cyclic isomorphism $\Psi^{(a)}$ over $\Q$. We replace $\frak m^{\frak b,(a)}$ by $\Psi^{(a)*}\frak m^{\frak b,(a)}$ (Lemma \ref{lem1315}),
where $\Psi^{(a)}$ is extended $R^{\rm sup}_{\ell_a}$-linearly (independently of $\frak b$). Its reduction is then the strictly unital structure $\frak m^{(a)}$ used in Section \ref{subsec;16completion}.
\par
{\it Step 2.} By Theorem \ref{thm17indep}, there exists a unipotent cyclic $R^{\rm sup}_{\ell_a}$-linear $A_{n_a,K_a,\ell_a}$ isomorphism $\Phi^{\frak b,(a)}$ from $\frak m^{\frak b,(a)}$ to the
restriction of $\frak m^{\frak b,(a+1)}$ (composed with the isomorphisms of Step 1), defined over $\Q$, whose reduction $\Phi^{(a)}$ is the isomorphism used in Step 2 of
Section \ref{subsec;16completion}.
\par
{\it Step 3.} We apply the proof of Theorem \ref{thm1317} to $\{\frak m^{\frak b,(a)},\Phi^{\frak b,(a)}\}$ over the coefficient rings $R^{\rm sup}_{\ell_a}$.
The proof of Theorem \ref{thm1317} constructs $\frak m^{(\infty)}$ and $\Psi^{(a)}$ by induction on $a$, using Lemma \ref{lem1316} to extend the isomorphisms and Lemma \ref{lem1315}
to transport the structures. We perform the same induction for the bulk-deformed structures, and at each step we choose the extension of Lemma \ref{lem1316} so that its reduction
modulo $R^{\rm sup}_{+}$ is the extension chosen for $\frak m$. This is possible since the extension is constructed component by component, and the components with $\ell = 0$
can be prescribed. We obtain an $R^{\rm sup}$-linear (that is, compatible with $R^{\rm sup}_{\ell_{a+1}} \to R^{\rm sup}_{\ell_a}$) filtered $A_{\infty}$ structure
$\frak m^{\frak b,(\infty)}$ over $\widehat R^{\rm sup} = \varprojlim R^{\rm sup}_{\ell}$, which is the completion $\Q[[r_b]]$ (with the odd variables being exterior), such that its
reduction modulo $R^{\rm sup}_+$ is $\frak m^{(\infty)}$ of Section \ref{subsec;16completion}, together with unipotent cyclic $A_{n_a,K_a,\ell_a}$ isomorphisms
$\Psi^{\frak b,(a)} : \frak m^{\frak b,(\infty)} \to \frak m^{\frak b,(a)}$ reducing to $\Psi^{(a)}$.
\par
{\it Step 4.} By Lemma \ref{lem17bulk} (1) (with $\ell_0 = \infty$), $\frak m^{\frak b,(\infty)}$ is of the form (\ref{form17bulk}) for unique operations
$$
\frak q_{\ell,k} : E_{\ell}(H(X;\Q)[2])\otimes B_kH(R;\Lambda^{\Q}_0) \to H(R;\Lambda^{\Q}_0), \qquad \frak q_{0,k} = \frak m^{(\infty)}_k,
$$
which satisfy (\ref{qmaineq}) for all $(k,\ell)$. By Corollary \ref{cor17Linfty} (with $(n,K,\ell_0) = (\infty,\infty,\infty)$), they define a strict, $\mathcal G$-gapped filtered $L_{\infty}$ homomorphism
$$
\widehat{\frak q}^o : H(X;\Q)[1] \to CH(H(R;\Lambda^{\Q}_0),H(R;\Lambda^{\Q}_0)),
$$
where $H(X;\Q)$ has the trivial $L_{\infty}$ structure and the right hand side is the Hochschild complex of $\frak m^{(\infty)}$ with the Hochschild differential and the
Gerstenhaber bracket. All the operations are defined over $\Q$.
\par
It remains to show that $\widehat{\frak q}^o$ is independent of the choices, and that it is related to the $L_{\ell_a}$ homomorphisms $\widehat{\frak q}^{o,(a)}$ of each $(n_a,K_a,\ell_a)$. 
The results so far (Theorem \ref{thm17indep}) give isomorphisms of the bulk-deformed structures $\frak m^{\frak b}$. Since the Hochschild complex is neither covariant nor contravariant, 
to translate them into statements on $\widehat{\frak q}^o$ we need the following notion (compare \cite[Section A3]{fooo092} and \cite[Definitions 15.10, 15.11]{AFOOO}).

\begin{defn}\label{defn17Lpi}
Let $(\frak m^t,\frak c^t)$ be a cyclic $\mathcal G$-gapped $A_{n,K}$ pseudo-isotopy (Definition \ref{defn1310}) from $\frak m_0$ to $\frak m_1$, and let 
$\widehat{\frak q}^o_s : H(X;\Q)[1] \to CH_{n,K}(C,C)_{\frak m_s}$ ($s = 0,1$) be strict $\mathcal G$-gapped $L_{\ell_0}$ homomorphisms, whose bulk deformation forms (Lemma \ref{lem17bulk}) we denote by $\frak m^{\frak b}_s$.
A {\it pseudo-isotopy of $L_{\ell_0}$ homomorphisms}\index{pseudo-isotopy!of $L_{\ell_0}$ homomorphisms} from $\widehat{\frak q}^o_0$ to $\widehat{\frak q}^o_1$ over $(\frak m^t,\frak c^t)$ is a cyclic $R^{\rm sup}_{\ell_0}$-linear 
$A_{n,K,\ell_0}$ pseudo-isotopy $(\frak m^{\frak b,t},\frak c^{\frak b,t})$ from $\frak m^{\frak b}_0$ to $\frak m^{\frak b}_1$ (polynomial in $t$) whose reduction modulo $R^{\rm sup}_{\ell_0,+}$ is $(\frak m^t,\frak c^t)$. 
We say that $\widehat{\frak q}^o_0$ and $\widehat{\frak q}^o_1$ are {\it pseudo-isotopic} if such a pseudo-isotopy exists.
\end{defn}
By Lemma \ref{lem17bulk} applied to ${\rm Poly}$ (Definition \ref{defn136}), a pseudo-isotopy of $L_{\ell_0}$ homomorphisms is the same as a strict $L_{\ell_0}$ homomorphism from $H(X;\Q)[1]$ to the 
Hochschild complex of the pseudo-isotopy $(\frak m^t,\frak c^t)$ (regarded as a structure on ${\rm Poly}(\Cat)$), whose evaluations at $t = 0$, $t = 1$ are $\widehat{\frak q}^o_0$, $\widehat{\frak q}^o_1$. 
This is the formulation of \cite[Section 15]{AFOOO}; see Remark \ref{rem17AFOOO}.

\begin{thm}\label{thm17Lpi}
\begin{enumerate}
\item Let $\widehat{\frak q}^o_0$ and $\widehat{\frak q}^o_1$ be the $L_{\ell_0}$ homomorphisms obtained in Subsection \ref{subsec;17Linfty} from two choices as in Theorem \ref{thm17indep}. 
Then they are pseudo-isotopic over a cyclic pseudo-isotopy from $\frak m_0$ to $\frak m_1$ defined over $\Q$, whose associated functor is the functor of Theorem \ref{thm15main}.
\item The $L_{\infty}$ homomorphism $\widehat{\frak q}^o$ of Step 4, transported by $\Psi^{\frak b,(a)}$ and restricted to $(n_a,K_a,\ell_a)$, is pseudo-isotopic to $\widehat{\frak q}^{o,(a)}$.
\item Different choices in the construction of Steps 1--4 give pseudo-isotopic $L_{\infty}$ homomorphisms $\widehat{\frak q}^o$, over a cyclic pseudo-isotopy between the corresponding $\frak m^{(\infty)}$ defined over $\Q$.
\end{enumerate}
\end{thm}
\begin{proof}
(1) This is the bifurcation argument of Subsection \ref{subsec;17bifurcation}. By Proposition \ref{prop17wall}, at each wall $t_j$ the exponential $\exp(t\widehat{\frak c}^{(j)})$ gives a cyclic $R^{\rm sup}_{\ell_0}$-linear 
pseudo-isotopy, polynomial in $t$, which is a pseudo-isotopy of $L_{\ell_0}$ homomorphisms over its reduction; between the walls nothing changes (Lemma \ref{lem17walls}). Since the concatenation 
of polynomial families is not polynomial (Remark \ref{rem1322}), we compose instead the isomorphisms $\exp(\widehat{\frak c}^{(j)})$ (Theorem \ref{thm17indep}, Step 4) and apply Proposition \ref{prop1320} 
$R^{\rm sup}_{\ell_0}$-linearly: this gives a polynomial cyclic $R^{\rm sup}_{\ell_0}$-linear pseudo-isotopy from $\frak m^{\frak b}_0$ to $\frak m^{\frak b}_1$, whose reduction is the pseudo-isotopy given by Proposition \ref{prop1320} 
from the reduction $\Phi$ of $\Phi^{\frak b}$. All the counts are rational, so everything is defined over $\Q$.
\par
(2) follows from the construction of Step 3, since $\Psi^{\frak b,(a)}$ is a unipotent cyclic $R^{\rm sup}_{\ell_a}$-linear isomorphism, to which we apply Proposition \ref{prop1320} as in (1).
\par
(3) Two choices give, by (1) and (2), $L_{\ell_a}$ homomorphisms which are pseudo-isotopic for each $a$, compatibly with the restrictions up to pseudo-isotopies of pseudo-isotopies. 
The argument of Subsection \ref{subsec;16pp} (Theorem \ref{thm22qp}), performed $R^{\rm sup}$-linearly, gives the pseudo-isotopy between the limits.
\end{proof}

\begin{rem}\label{rem17AFOOO}
In \cite[Section 15]{AFOOO} the same inductive limit is described in terms of the Hochschild complexes. Since the Hochschild complex is neither covariant nor contravariant,
one uses there the Hochschild complex $CH(\mathcal L_{[0,1]})$ of the pseudo-isotopy, with the evaluation maps ${\rm Ev}_{t=0}$, ${\rm Ev}_{t=1}$
(\cite[Definitions 15.10, 15.11 and Lemma 15.12]{AFOOO}), and the lift of the $L_{\ell_0}$ homomorphisms from $(n,K)$ to $(n',K')$ is obtained by solving the ordinary
differential equation \cite[(15.18)]{AFOOO} in $t$, with the $dt$ component of the new terms set to $0$ (\cite[Lemma 15.17]{AFOOO}).
In our setting the Hochschild complex of the pseudo-isotopy is ${\rm Poly}$ (Definition \ref{defn136}) applied to the Hochschild cochains, and the solution of the
differential equation is a polynomial in $t$ with rational coefficients, since it is obtained by integrating polynomials (characteristic zero).
Under the correspondence of Lemma \ref{lem17bulk}, an $L_{\ell_0}$ homomorphism to $CH(\mathcal L_{[0,1]})$ is a pseudo-isotopy of $L_{\ell_0}$ homomorphisms in the sense of 
Definition \ref{defn17Lpi}, and \cite[(15.18)]{AFOOO} is the equation $\frac{d}{dt}\widehat{\frak m}^t = [\widehat{\frak c}^t,\widehat{\frak m}^t]$ of Definition \ref{defn1310} (5) for the components with $\ell \ge 1$. 
Thus Theorem \ref{thm17Lpi} and the proof of Theorem \ref{thm1317} over $R^{\rm sup}$ used in Step 3 correspond to \cite[Lemmas 15.12 and 15.17]{AFOOO}.
\end{rem}

This completes the construction of the closed-open map as an $L_{\infty}$ homomorphism over $\Q$.
Its independence of the choices (up to homotopy), its properties (2)--(4) in Theorem \ref{theorem12}, the deformation by the bounding cochains $b$ defined over $\F$
(which gives $\frak q$ with values in $CH^*(\mathcal L,\mathcal L)$ and its Galois invariance) are discussed in the following subsections.

\subsection{The ring homomorphism property}
\label{subsec;17ring}

In this subsection we prove Theorem \ref{theorem12} (2). The proof is almost the same as that of \cite[Theorem 19.1]{AFOOO} (see \cite[Section 19]{AFOOO}),
and we use the same notation as far as possible. The difference is that \cite{AFOOO} works with the de Rham model and then goes to the canonical model by the
algebraic map $\frak J$ (\cite[Lemma 15.23 and Lemma 19.17]{AFOOO}), while in our construction the canonical model is obtained geometrically through the chain $G$.
Therefore the argument of the proof of \cite[Lemma 19.17]{AFOOO} has to be rephrased geometrically (Subsection \ref{subsec;17Sigmaprime} below).
\par
We work with the bulk deformation form of Subsection \ref{subsec;17Linfty}. For $g \in H(X;\Q)$ we put
$$
\frak q^{\frak b}(g)(x_1,\dots,x_k) = \sum_{\ell = 0}^{\infty}\frac{1}{\ell!}\frak q_{\ell+1,k}(g,\frak b^{\otimes\ell};x_1,\dots,x_k),
$$
so that $\frak q^{\frak b}(g)$ is a Hochschild cocycle of $\frak m^{\frak b}$ by Proposition \ref{prop17Linfty}.
(We use the notation $\frak b$ for the bulk deformation as in \cite{fooo09}, \cite{AFOOO}, where the map is denoted by $\widehat{\frak q}^{\frak b}$; our $\frak b = \sum_b r_bQ_b$ is the universal bulk deformation.
Specializing $r_b$ to elements of $\Lambda^{\Q}_0$, or to $0$, we obtain the statements for a given bulk deformation, or without bulk deformation.)
We denote by $\cup^{\frak b}$\glsadd{syxcup} the $\frak b$-deformed quantum cup product on $H(X;\Q)\otimes\widehat R^{\rm sup}\widehat\otimes\Lambda^{\Q}_0$ (\cite[(19.4)]{AFOOO}),
and by $\cup$\glsadd{syxcupdot} the cup product of the Hochschild cohomology (\cite[(4.55), (4.60)]{AFOOO}): for Hochschild cochains $\frak T$, $\frak S$,
\begin{equation}\label{form17cup}
\aligned
(\frak T\dotcup \frak S)(x) &= \sum_c(-1)^{*_1}\,
\frak m^{\frak b}(x^{5;1}_c,\frak T(x^{5;2}_c),x^{5;3}_c,\frak S(x^{5;4}_c),x^{5;5}_c),\\
*_1 &= \deg \frak T\deg'x^{5;1}_c + \deg \frak S\,(\deg'x^{5;1}_c + \deg'x^{5;2}_c + \deg'x^{5;3}_c),\\
\frak T\cup \frak S &= (-1)^{\deg \frak S}\frak T\dotcup\frak S,
\endaligned
\end{equation}
where $\deg$ is the degree of the Hochschild cochain as in \cite[(4.60)]{AFOOO}.

\begin{thm}\label{thm17ring}
For $g_1, g_2 \in H(X;\Q)$ we have, with the bulk deformed quantum cup product $\cup^{\frak b}$ (\cite[(19.4)]{AFOOO}),
$$
[\frak q^{\frak b}(g_1\cup^{\frak b}g_2)] = [\frak q^{\frak b}(g_1)]\cup[\frak q^{\frak b}(g_2)]
$$
in the Hochschild cohomology of $(H(R;\Lambda^{\Q}_0)\widehat\otimes\widehat R^{\rm sup},\frak m^{\frak b,(\infty)})$. In particular, setting $\frak b = 0$,
$\frak q$ induces a unital ring homomorphism
$$
QH(X;\Lambda^{\Q}_0) \to HH^*(H(R;\Lambda^{\Q}_0),H(R;\Lambda^{\Q}_0)).
$$
\end{thm}

\subsubsection{Reduction to the $A_{n,K,\ell_0}$ versions}
\label{subsec;17ringred}

Both sides of Theorem \ref{thm17ring} are well-defined: they do not depend on the choices (once the structures are fixed), and the cup product on the Hochschild cohomology is
invariant under unipotent isomorphisms (\cite[Lemma 4.22]{AFOOO}, \cite{fooo092}). Therefore it suffices to prove the equality for the $A_{n,K,\ell_0}$ versions,
for each $(n,K,\ell_0)$, and we do not need the homotopy inductive limit (compare \cite[Remark 19.4]{AFOOO}). More precisely:

\begin{lem}\label{lem17ML}
Let $D$ be a Hochschild cocycle of $\frak m^{\frak b,(\infty)}$. Suppose that, for each $a$, the image of $D$ under the isomorphism $\Psi^{\frak b,(a)}$ of Subsection \ref{subsec;17limit},
reduced to the components in $I_{n_a,K_a,\ell_a}$, is a coboundary in the $A_{n_a,K_a,\ell_a}$ version of the Hochschild complex of $\frak m^{\frak b,(a)}$. Then $D$ is a coboundary.
\end{lem}
\begin{proof}
Since $\Psi^{\frak b,(a)}$ is compatible with the restriction to $I_{n_{a-1},K_{a-1},\ell_{a-1}}$ (up to the isomorphisms in Subsection \ref{subsec;17limit}), the assumption says that the image
$D_a$ of $D$ in the truncated Hochschild complex $CH_a$ of $\frak m^{\frak b,(\infty)}$ (the quotient by the components outside $I_{n_a,K_a,\ell_a}$) is a coboundary.
Let $A_a$ be the set of $K \in CH_a$ with $\delta K = D_a$. It is a nonempty affine space over the space $Z_a$ of cocycles of $CH_a$, and the restriction maps $A_{a+1} \to A_a$ are
affine. Since $CH_a$ is a finite dimensional $\Q$ vector space (each component is finite dimensional, and there are finitely many components), the images of $A_{a'} \to A_a$
($a' \ge a$) form a decreasing sequence of nonempty affine subspaces of a finite dimensional space, which stabilizes. Hence the inverse system $\{A_a\}$ satisfies the Mittag-Leffler
condition and $\varprojlim A_a \ne \emptyset$. An element of $\varprojlim A_a$ is a primitive of $D$.
\end{proof}

So we fix $(n,K,\ell_0)$ and prove that $\frak q^{\frak b}(g_1\cup^{\frak b}g_2) - \frak q^{\frak b}(g_1)\cup\frak q^{\frak b}(g_2)$ is a coboundary in the $A_{n,K,\ell_0}$ version of the
Hochschild complex of the structure $\frak m^{\frak b}$ constructed in Subsection \ref{subsec;17q}. We may assume that $g_1 = Q_{b_{\rm I}}$, $g_2 = Q_{b_{\rm II}}$ are basis elements.

\subsubsection{Two distinguished interior marked points}
\label{subsec;17M12}

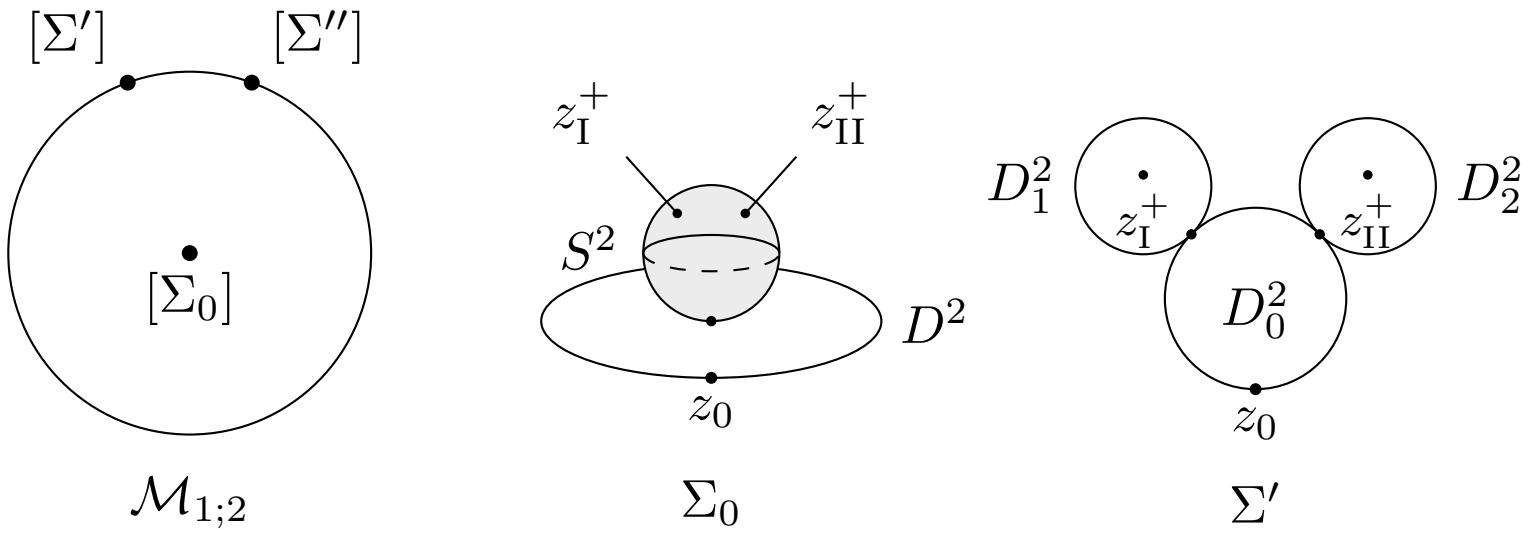
\begin{figure}[h]
\centering
\begin{tikzpicture}[scale=0.75]
\draw (0,0) circle (1.6); \fill (0,0) circle (2pt); \node[below] at (0,0) {$[\Sigma_0]$};
\fill (110:1.6) circle (2pt); \node[above left] at (110:1.6) {$[\Sigma']$};
\fill (70:1.6) circle (2pt); \node[above right] at (70:1.6) {$[\Sigma'']$};
\node at (0,-2.2) {$\mathcal M_{1;2}$};
\begin{scope}[shift={(4.6,0)}]
\draw (0,-0.6) ellipse (1.5 and 0.5);
\draw[fill=gray!15] (0,0) circle (0.6);
\draw[dashed] (-0.6,0) arc (180:360:0.6 and 0.16);
\draw (-0.6,0) arc (180:0:0.6 and 0.16);
\fill (0,-0.6) circle (1.3pt);
\fill (0,-1.1) circle (1.5pt); \node[below] at (0,-1.1) {$z_0$};
\fill (-0.3,0.35) circle (1.2pt); \draw[thin] (-0.3,0.35) -- (-0.75,0.85); \node[above left] at (-0.7,0.8) {$z^+_{\rm I}$};
\fill (0.3,0.35) circle (1.2pt); \draw[thin] (0.3,0.35) -- (0.75,0.85); \node[above right] at (0.7,0.8) {$z^+_{\rm II}$};
\node[left] at (-0.65,0.05) {$S^2$}; \node[right] at (1.5,-0.6) {$D^2$};
\node at (0,-2.2) {$\Sigma_0$};
\end{scope}
\begin{scope}[shift={(9.4,0)}]
\draw (0,-0.4) circle (0.8);
\draw ({-0.98995},{0.58995}) circle (0.6); \draw ({0.98995},{0.58995}) circle (0.6);
\fill ({-0.56569},{0.16569}) circle (1.3pt); \fill ({0.56569},{0.16569}) circle (1.3pt);
\fill (0,-1.2) circle (1.5pt); \node[below] at (0,-1.2) {$z_0$};
\fill ({-0.98995},{0.68995}) circle (1.2pt); \node[below] at ({-0.98995},{0.68995}) {\small $z^+_{\rm I}$};
\fill ({0.98995},{0.68995}) circle (1.2pt); \node[below] at ({0.98995},{0.68995}) {\small $z^+_{\rm II}$};
\node at (0,-0.5) {$D^2_0$}; \node[left] at (-1.6,0.6) {$D^2_1$}; \node[right] at (1.6,0.6) {$D^2_2$};
\node at (0,-2.2) {$\Sigma'$};
\end{scope}
\end{tikzpicture}
\caption{The moduli space $\mathcal M_{1;2}$ and the curves $\Sigma_0$ and $\Sigma'$ (compare \cite[Figure 34]{AFOOO}). In $\Sigma''$ the marked points $z^+_{\rm I}$ and $z^+_{\rm II}$ are exchanged. 
In $\Sigma_0$ the sphere $S^2$ is attached to an interior point of $D^2$; in $\Sigma'$ the disks $D^2_1$, $D^2_2$ are attached to $D^2_0$ at boundary points. The positions of $[\Sigma']$, $[\Sigma'']$ on $\partial\mathcal M_{1;2}$ are schematic.}
\label{fig17Sigma}
\end{figure}

We consider the moduli space $\mathcal M_{k+1,\ell+2}(\beta)$.
Among its $\ell+2$ interior marked points we handle two of them in a different way from the others.
We denote them by $z^+_{\rm I}$ and $z^+_{\rm II}$, and the others by $z^+_1,\dots,z^+_{\ell}$ (\cite[Section 19.1]{AFOOO}).
Let $\mathcal M_{1;2}$ be the compactified\glsadd{syM5m12} moduli space of genus zero bordered Riemann surfaces with connected boundary, one boundary marked point and two interior marked points.
It is identified with the disk $D^2$. We use its three special points $[\Sigma_0]$, $[\Sigma']$, $[\Sigma'']$ as in \cite[Figure 34]{AFOOO}:
$\Sigma_0$ is the union of $D^2$ and a sphere attached at the origin, with $z^+_{\rm I}, z^+_{\rm II}$ on the sphere; it corresponds to the center of $D^2$.
$\Sigma'$ and $\Sigma''$ lie on the boundary and have three disk components $D^2_0, D^2_1, D^2_2$, where $z_0 \in D^2_0$, $D^2_1$ and $D^2_2$ are attached to $D^2_0$, and
$z_0$, $D^2_0\cap D^2_1$, $D^2_0\cap D^2_2$ respect the counter-clockwise cyclic order of $\partial D^2_0$. For $\Sigma'$ we have $z^+_{\rm I} \in D^2_1$, $z^+_{\rm II} \in D^2_2$, and for
$\Sigma''$ the opposite (Figure \ref{fig17Sigma}).

\par
We have the forgetful map
\begin{equation}\label{form17forget}
\frak{forget} : \mathcal M_{k+1,\ell+2}(\beta) \to \mathcal M_{1;2},
\end{equation}
which forgets the map, the interior marked points other than $z^+_{\rm I}, z^+_{\rm II}$, and the boundary marked points other than $z_0$, and shrinks the unstable components
(\cite[(19.1)]{AFOOO}). As in \cite[Proposition 19.10]{AFOOO}, we take the Kuranishi structures on $\mathcal M_{k+1,\ell+2}(\beta)$ such that, in addition to the properties in
Subsection \ref{subsec;17cycles} (where now the permutation invariance is required only for $z^+_1,\dots,z^+_{\ell}$), the following hold.
\begin{enumerate}
\item The map $\frak{forget}$ is weakly submersive (\cite[Definition 3.40]{springer}) on the complement of the fibers over $[\Sigma_0]$, $[\Sigma']$, $[\Sigma'']$,
so that for $x \in {\rm Int}\,\mathcal M_{1;2}\setminus\{[\Sigma_0]\}$ the fiber $\mathcal M_{k+1,\ell+2}(\beta;x) = \frak{forget}^{-1}(x)$ has an induced Kuranishi structure,
whose boundary is described as in Subsection \ref{subsec;17cycles} (2), with $z^+_{\rm I}, z^+_{\rm II}$ in the same factor (\cite[(19.6) and Figure 35]{AFOOO}).
\item The fiber over $[\Sigma_0]$ is the union of the fiber products (\cite[(19.7) and Figure 36]{AFOOO})
\begin{equation}\label{form17Sigma0}
\mathcal M^{\rm cl}_{\ell''+3}(\alpha)\,{}_{{\rm ev}^+_0}\times_{{\rm ev}^+_{\ell'+1}}\mathcal M_{k+1,\ell'+1}(\beta'),
\end{equation}
where $\mathcal M^{\rm cl}_{\ell''+3}(\alpha)$ is the moduli space of genus zero stable maps from (nodal) Riemann surfaces without boundary, of class $\alpha \in H_2(X;\Z)$, with marked points $z^+_{\rm I}, z^+_{\rm II}, z^+_0$ and $\ell''$ others,
$\alpha + \beta' = \beta$, and the union is over the shuffles of $\{1,\dots,\ell\}$ with $\ell' + \ell'' = \ell$.
\item The fiber over $[\Sigma']$ is the union of the fiber products along the diagonal at two boundary nodes (\cite[(19.8) and Figure 37]{AFOOO})
\begin{equation}\label{form17Sigmaprime}
\big(\mathcal M_{k^{(1)}+1,\ell^{(1)}+{\rm I}}(\beta_1)\times\mathcal M_{k^{(2)}+1,\ell^{(2)}+{\rm II}}(\beta_2)\big)
\,{}_{({\rm ev}_0,{\rm ev}_0)}\times_{({\rm ev}_{i(1)},{\rm ev}_{i(2)})}\mathcal M_{k'+1,\ell'}(\beta'),
\end{equation}
where the first (resp. second) factor contains $z^+_{\rm I}$ (resp. $z^+_{\rm II}$), $i(1) < i(2)$, $\beta_1 + \beta_2 + \beta' = \beta$, and the union is over the triple shuffles of $\{1,\dots,\ell\}$.
The fiber over $[\Sigma'']$ is the same with ${\rm I}$ and ${\rm II}$ exchanged.
\item The Kuranishi structures are compatible with the fattening of $[\Sigma_0]$ (\cite[Proposition 10.9, Definition 10.11 and Figure 10]{linear}) and are collared near the fibers over $[\Sigma']$, $[\Sigma'']$: 
there are neighborhoods $U_0$, $U'$, $U''$ of $[\Sigma_0]$, $[\Sigma']$, $[\Sigma'']$ in $\mathcal M_{1;2}$
such that for $x$ in these neighborhoods the fiber over $x$ is identified with the fiber over the corresponding special point, compatibly with the Kuranishi structures
(the gluing parameters being the coordinates of $\mathcal M_{1;2}$ near the special point). Since $[\Sigma_0]$ is of codimension two, the neighborhood $U_0$ is not a collar; 
we fill a small disk around the origin of the complex gluing parameter, as in \cite[proof of Proposition 10.9]{linear}.
In both cases the Kuranishi structure is made constant in the normal direction of the stratum: the fattening is used for the stratum $[\Sigma_0]$ of real codimension two, 
and the collaring for the strata $[\Sigma']$, $[\Sigma'']$ of real codimension one.
\end{enumerate}
The existence of such Kuranishi structures is proved in the same way as \cite[Proposition 19.10]{AFOOO}. Condition (4) is achieved by the fattening of \cite[Section 10]{linear} near $[\Sigma_0]$ and by the outer collaring of
Section \ref{sec;outer} near $[\Sigma']$, $[\Sigma'']$; in \cite{AFOOO} the corresponding statement is the convergence
\cite[Proposition 19.15]{AFOOO}, which is proved by the exponential decay estimate.

\subsubsection{The operations $\frak Q^{x}$}
\label{subsec;17Qx}

We consider decorated ribbon trees with bulk data $\Gamma^+ = (\Gamma,\iota)$ with $\ell + 2$ interior marked points such that $\iota(z^+_{\rm I}) = \iota(z^+_{\rm II})$. We call this vertex the
{\it special vertex}\index{special vertex}\glsadd{syV1vstar} $v_*$. For $x \in {\rm Int}\,\mathcal M_{1;2}\setminus\{[\Sigma_0]\}$ we define $\mathcal M(\Gamma^+;\vec a;b_{\rm I},b_{\rm II},\vec b;x)$ by Definition \ref{defn17MGamma},
replacing the factor $\mathcal M_{k(v_*)+1,\ell(v_*)}(\beta(v_*))$ at $v_*$ by its fiber over $x$, where $\frak{forget}$ uses the $0$-th marked point of $v_*$ (the one on the outgoing edge of $v_*$).
Its dimension is $\dim\mathcal M(\Gamma^+;\vec a;b_{\rm I},b_{\rm II},\vec b) - 2$.
\par
The codimension one boundary of these spaces is described in the same way as in Subsection \ref{subsec;17q}: since $x$ is in the interior, $z^+_{\rm I}$ and $z^+_{\rm II}$ remain on the same disk
in the faces (D1), (B1), (B2) (by (1) above; if they are on the disk not containing the $0$-th point of $v_*$, the component containing it becomes unstable after forgetting and the image is still $x$).
Hence the faces (D1) and (D2) are again identified in pairs, and we choose the multivalued perturbations by the same induction as in Subsection \ref{subsec;17q}.
We define
$$
\frak Q^{x}_{\ell,k,\beta}(Q_{b_{\rm I}},Q_{b_{\rm II}};Q_{b_1},\dots,Q_{b_\ell};P_{a_1},\dots,P_{a_k}) = \sum_{a_0}[\mathcal M(k,\ell+2,\beta;\vec a;b_{\rm I},b_{\rm II},\vec b;x)]\,P_{a_0},
$$
where $\mathcal M(k,\ell+2,\beta;\vec a;b_{\rm I},b_{\rm II},\vec b;x)$ is the sum over the trees with a special vertex, and put
$\frak Q^{\frak b,x}(g_1,g_2) = \sum_{\ell}\frac{1}{\ell!}\frak Q^{x}_{\ell,\cdot}(g_1,g_2;\frak b^{\otimes\ell};\cdot)$ (\cite[Definition 19.12]{AFOOO}).
By Proposition \ref{prop913}, applied as in the proof of Proposition \ref{prop17Linfty}, $\frak Q^{\frak b,x}(g_1,g_2)$ is a Hochschild cocycle of $\frak m^{\frak b}$ (in the $A_{n,K,\ell_0}$ version):
the faces (B1), (B2) give $\delta^H\frak Q^{\frak b,x}(g_1,g_2)$, and the terms in which $g_1$ or $g_2$ is acted on by the coboundary of $H(X)$ vanish since $Q_b$ are cycles.
\par
{\it The cobordism argument} (\cite[Proposition 19.16]{AFOOO}). Let $x_1, x_2 \in {\rm Int}\,\mathcal M_{1;2}\setminus\{[\Sigma_0]\}$, and $\gamma : [0,1] \to {\rm Int}\,\mathcal M_{1;2}\setminus\{[\Sigma_0]\}$
a path from $x_1$ to $x_2$. We define $\mathcal M(\Gamma^+;\vec a;b_{\rm I},b_{\rm II},\vec b;\gamma) = \bigcup_t\{t\}\times\mathcal M(\Gamma^+;\vec a;b_{\rm I},b_{\rm II},\vec b;\gamma(t))$, and choose
multivalued perturbations on them by the same induction, extending those over $x_1$, $x_2$. Let $\frak H^{\frak b,\gamma}(g_1,g_2)$ be the count of the zero dimensional ones
(defined as above, \cite[(19.10)]{AFOOO}). Applying Proposition \ref{prop913} to the one dimensional ones, we obtain
\begin{equation}\label{form17homotopy}
\frak Q^{\frak b,x_2}(g_1,g_2) - \frak Q^{\frak b,x_1}(g_1,g_2) = \pm\,\delta^H\frak H^{\frak b,\gamma}(g_1,g_2),
\end{equation}
since the faces (D1), (D2) cancel, the faces (B1), (B2) give $\delta^H\frak H^{\frak b,\gamma}$, and the faces over $t = 0, 1$ give the left hand side.
Thus the cohomology class of $\frak Q^{\frak b,x}(g_1,g_2)$ is independent of $x$.
\par
By the fattening and the collaring (4), for $x \in U_0\setminus\{[\Sigma_0]\}$ (resp. $x \in U'$) the space at $v_*$ is identified with the fiber over $[\Sigma_0]$ (resp. $[\Sigma']$), and we choose the multivalued
perturbations compatibly with these identifications. We write $\frak Q^{\frak b,\Sigma_0}$ and $\frak Q^{\frak b,\Sigma'}$ for the corresponding operations. Therefore
\begin{equation}\label{form17QQ}
[\frak Q^{\frak b,\Sigma_0}(g_1,g_2)] = [\frak Q^{\frak b,\Sigma'}(g_1,g_2)].
\end{equation}
Theorem \ref{thm17ring} follows from (\ref{form17QQ}), Proposition \ref{prop17Sigma0} and Proposition \ref{prop17Sigmaprime} below, which correspond to the two equalities of \cite[Lemma 19.13]{AFOOO}.

\subsubsection{The fiber over $[\Sigma_0]$}
\label{subsec;17Sigma0}

At the special vertex, the space $\frak Q^{\frak b,\Sigma_0}$ uses the fiber products (\ref{form17Sigma0}) along the diagonal $\Delta_X$ of $X\times X$, at the node between the sphere and the disk.
We replace the diagonal by a sum of products of cycles, in the same way as in Section \ref{sec;moduli}. Let $I^X_{cd} = Q_c\cdot Q_d$ be the intersection matrix, $(\gamma_X^{cd})$ its inverse,
$Q^c = \sum_d\gamma_X^{cd}Q_d$ the left dual basis, and
$$
\Pi_X = \sum_c Q^c\times Q_c.
$$
By Lemma \ref{lem;PiDelta} (applied to $X$), $\Pi_X$ is homologous to $\Delta_X$ over $\Q$, and we take a smooth simplicial chain $G_X$ of $X\times X$ with rational coefficients such that
$\partial G_X = \Delta_X - \Pi_X$. (We do not need $\tau$-invariance here.)
\par
For each tree $\Gamma^+$ with special vertex $v_*$ and each decomposition as in (\ref{form17Sigma0}) we consider three spaces, obtained by replacing in (\ref{form17Sigma0}) the fiber product over $\Delta_X$ by
the fiber product with $\Delta_X$, $G_X$ and $\Pi_X$, respectively. (The fiber product with $\Delta_X$ is (\ref{form17Sigma0}) itself; that with $\Pi_X$ is the disjoint union over $c$ of the
direct products of $\mathcal M^{\rm cl}_{\ell''+3}(\alpha)\times_X Q^c$ (at $z^+_0$) and the space of $\frak q$ with $Q_c$ inserted at the interior marked point $z^+_{\ell'+1}$.)
We define the counts $\frak Q^{\frak b,\Sigma_0}_{\Delta}$, $\frak Q^{\frak b,\Sigma_0}_{G}$, $\frak Q^{\frak b,\Sigma_0}_{\Pi}$ accordingly; $\frak Q^{\frak b,\Sigma_0}_{\Delta} = \frak Q^{\frak b,\Sigma_0}$.
The multivalued perturbations on the spaces with $G_X$ are chosen by the same induction, so that they restrict to the given ones on the faces $\Delta_X$ and $\Pi_X$ of $G_X$; on the $\Pi_X$-face
we use the product of a perturbation on the sphere part and the perturbations of Subsection \ref{subsec;17q} on the disk part.

\begin{lem}\label{lem17GW}
For the sphere part, the count
$$
\sum_{\alpha}T^{\omega(\alpha)}\sum_{\ell''}\frac{1}{\ell''!}\sum_c\big[\mathcal M^{\rm cl}_{\ell''+3}(\alpha)\times_{X^{\ell''+3}}(Q_{b_{\rm I}}\times Q_{b_{\rm II}}\times\frak b^{\ell''}\times Q^c)\big]\,Q_c
$$
is $g_1\cup^{\frak b}g_2$.
\end{lem}
\begin{proof}
The zero dimensional moduli spaces $\mathcal M^{\rm cl}_{\ell''+3}(\alpha)\times_{X^{\ell''+3}}(\cdots)$ have no boundary of codimension one, and their counts are the Gromov-Witten invariants
$$
GW_{\ell''+3,\alpha}(Q_{b_{\rm I}},Q_{b_{\rm II}},Q_{b_1},\dots,Q_{b_{\ell''}},Q^c),
$$
which are rational numbers independent of the choices (\cite{FO}).
Since $\{Q_c\}$ and $\{Q^c\}$ are dual bases, the sum is the $\frak b$-deformed quantum product (\cite[(19.4)]{AFOOO}). For $\alpha = 0$ the count is the classical intersection,
which gives the cup product.
\end{proof}

\begin{prop}\label{prop17Sigma0}
$\frak Q^{\frak b,\Sigma_0}(g_1,g_2) - \frak q^{\frak b}(g_1\cup^{\frak b}g_2) = \pm\delta^H\frak Q^{\frak b,\Sigma_0}_{G}(g_1,g_2)$.
\end{prop}
\begin{proof}
By Lemma \ref{lem17GW} and the definition, $\frak Q^{\frak b,\Sigma_0}_{\Pi}(g_1,g_2) = \frak q^{\frak b}(g_1\cup^{\frak b}g_2)$: on the $\Pi_X$-face the space is the direct product of the sphere part,
whose count gives the coefficients of $g_1\cup^{\frak b}g_2$ in the basis $Q_c$, and the space defining $\frak q$ with $Q_c$ at the interior marked point.
We apply Proposition \ref{prop913} to the one dimensional spaces with $G_X$. The boundary consists of: the faces over $\Delta_X$ and $\Pi_X$ of $G_X$, which give
$\frak Q^{\frak b,\Sigma_0}_{\Delta} - \frak Q^{\frak b,\Sigma_0}_{\Pi}$; the faces (D1), (D2) of the disk parts, which cancel as before; and the faces (B1), (B2) of the disk parts, which give
$\delta^H\frak Q^{\frak b,\Sigma_0}_{G}$. The sphere parts have no boundary of codimension one (the sphere bubbling is of codimension two), and the parts of codimension two do not meet the zero sets
of the perturbations of the spaces of dimension $\le 1$.
\end{proof}

\subsubsection{The fiber over $[\Sigma']$}
\label{subsec;17Sigmaprime}

At the special vertex, the space defining $\frak Q^{\frak b,\Sigma'}$ uses the fiber products (\ref{form17Sigmaprime}) along the diagonal $\Delta$ of $\tilde L\times\tilde L$ at the two boundary nodes
$e_{\rm I}$ (between the disk containing $z^+_{\rm I}$ and $D^2_0$) and $e_{\rm II}$ (between the disk containing $z^+_{\rm II}$ and $D^2_0$).
In the language of decorated ribbon trees, the special vertex $v_*$ is split into three vertices $v_{\rm I}$, $v_{\rm II}$, $v_0$ with $z^+_{\rm I} \in v_{\rm I}$, $z^+_{\rm II} \in v_{\rm II}$, joined by the edges $e_{\rm I}$, $e_{\rm II}$
(both incoming edges of $v_0$), and these two edges carry the diagonal $\Delta$ instead of the chain $G$. The other interior edges carry $G$; in particular the subtrees which were attached to $v_*$ are now attached
to $v_{\rm I}$, $v_{\rm II}$ or $v_0$, with $G$ at their outgoing edges.
\par
We emphasize that the forgetful map (\ref{form17forget}) only sees the vertex $v_*$ which contains both $z^+_{\rm I}$ and $z^+_{\rm II}$. Therefore in the trees defining $\frak Q^{\frak b,\Sigma'}$ the two disks $v_{\rm I}$, $v_{\rm II}$ are
attached {\it directly} to the same vertex $v_0$. The count is the geometric counterpart of the element $\frak J(U)$ of \cite[proof of Lemma 19.17]{AFOOO}, where $U$ is the cup product of the two Hochschild cocycles in the de Rham model
(see \cite[Figure 38]{AFOOO}): there the two cocycles $\frak T$, $\frak S$ are inserted directly into the same vertex $\frak m^{\rm f.u.b}$, and the rest of the tree is that of the canonical model.
On the other hand, the cup product $\frak q^{\frak b}(g_1)\cup\frak q^{\frak b}(g_2)$ is defined by (\ref{form17cup}) from $\frak m^{\frak b}$, $\frak q^{\frak b}(g_1)$ and $\frak q^{\frak b}(g_2)$, each of which is a sum over trees:
in the corresponding trees $z^+_{\rm I}$ and $z^+_{\rm II}$ may be at any vertices of the trees defining $\frak q^{\frak b}(g_1)$ and $\frak q^{\frak b}(g_2)$, and the outputs of these trees, projected by $\Pi$, enter the tree of $\frak m^{\frak b}$
at any of its exterior vertices. Thus $\frak Q^{\frak b,\Sigma'}(g_1,g_2)$ is {\it not} equal to $\frak q^{\frak b}(g_1)\cup\frak q^{\frak b}(g_2)$ on the chain level, and we need the geometric version of
\cite[Lemma 19.17]{AFOOO}, which says that they are cohomologous. (Recall that our $\frak q^{\frak b}(g)$ corresponds to $\frak J(\widehat{\frak q}^{\rm f.u.b}(g))$ of \cite[Lemma 15.23]{AFOOO}, where the cocycle in the de Rham model
is put at an arbitrary vertex $v$ of the tree $(\Gamma,v)$.)

\par
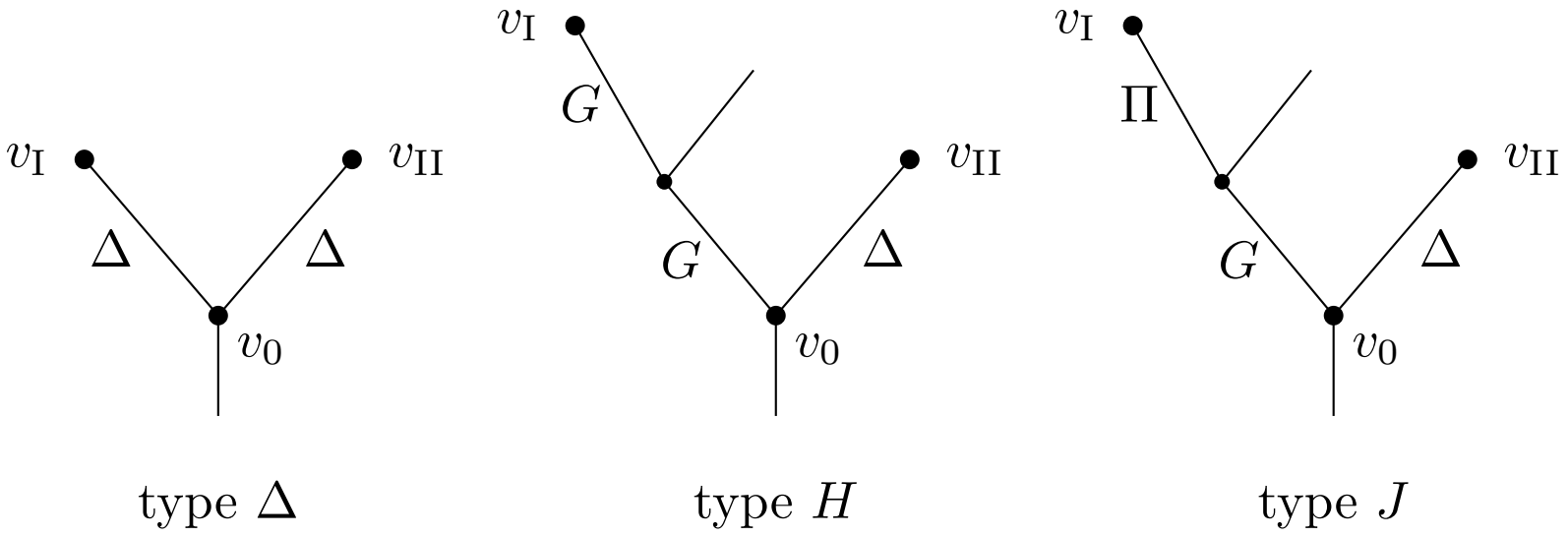
\begin{figure}[h]
\centering
\begin{tikzpicture}[scale=0.75]
\foreach \x/\t in {0/{\Delta},5/{H},10/{J}} {
\begin{scope}[shift={(\x,0)}]
\coordinate (R) at (0,-0.9); \coordinate (V0) at (0,0); \coordinate (VII) at (1.2,1.4);
\draw (R) -- (V0); \draw (V0) -- (VII); \node[right] at (0.6,0.6) {$\Delta$};
\fill (V0) circle (2.5pt); \fill (VII) circle (2.5pt);
\node[below right] at (V0) {$v_0$}; \node[right] at (VII) {$\ v_{\rm II}$};
\end{scope}}
\begin{scope}[shift={(0,0)}]
\coordinate (VI) at (-1.2,1.4); \draw (0,0) -- (VI); \fill (VI) circle (2.5pt); \node[left] at (VI) {$v_{\rm I}\ $}; \node[left] at (-0.6,0.6) {$\Delta$};
\node at (0,-1.7) {type $\Delta$};
\end{scope}
\begin{scope}[shift={(5,0)}]
\coordinate (A) at (-1.0,1.2); \coordinate (VI) at (-1.8,2.6); \draw (0,0) -- (A) -- (VI); \draw (A) -- (-0.2,2.2);
\fill (A) circle (2pt); \fill (VI) circle (2.5pt); \node[left] at (VI) {$v_{\rm I}\ $}; \node[left] at (-0.5,0.5) {$G$}; \node[left] at (-1.4,1.9) {$G$};
\node at (0,-1.7) {type $H$};
\end{scope}
\begin{scope}[shift={(10,0)}]
\coordinate (A) at (-1.0,1.2); \coordinate (VI) at (-1.8,2.6); \draw (0,0) -- (A) -- (VI); \draw (A) -- (-0.2,2.2);
\fill (A) circle (2pt); \fill (VI) circle (2.5pt); \node[left] at (VI) {$v_{\rm I}\ $}; \node[left] at (-0.5,0.5) {$G$}; \node[left] at (-1.4,1.9) {$\Pi$};
\node at (0,-1.7) {type $J$};
\end{scope}
\end{tikzpicture}
\caption{The side ${\rm I}$ of type $\Delta$, $H$ and $J$ (the side ${\rm II}$ is of type $\Delta$). Compare \cite[Figures 38--40]{AFOOO}.}
\label{fig17types}
\end{figure}

\medskip\noindent{\it Three types of attachment.}
We consider decorated ribbon trees with bulk data together with three distinct vertices $v_{\rm I} \ni z^+_{\rm I}$, $v_{\rm II} \ni z^+_{\rm II}$ and $v_0$ satisfying the following two conditions.
\begin{enumerate}
\item[(i)] The shortest paths from $v_{\rm I}$ and from $v_{\rm II}$ to the root contain $v_0$, and they arrive at $v_0$ through two distinct incoming edges $e_1$, $e_2$ of $v_0$.
\item[(ii)] $v_{\rm I}$, $v_0$, $v_{\rm II}$ are in the counter-clockwise order, that is, the $0$-th boundary marked point of $v_0$ and the attaching points of $e_1$, $e_2$ respect the counter-clockwise cyclic order of $\partial D^2_0$ (as for $\Sigma'$).
\end{enumerate}
For $\star \in \{\Delta,H,J\}$ we say that the side ${\rm I}$ is {\it of type $\star$}\index{of type $\star$} if (see Figure \ref{fig17types}):
\begin{enumerate}
\item[($\Delta$)] $v_{\rm I}$ and $v_0$ are joined directly by an edge (that is, $e_1 = e_{\rm I}$), and this edge carries $\Delta$;
\item[($H$)] all the edges of the path from $v_{\rm I}$ to $v_0$ (including $e_1$) carry $G$;
\item[($J$)] exactly one edge of the path from $v_{\rm I}$ to $v_0$ carries $\Pi$, and the others carry $G$.
\end{enumerate}
The type of the side ${\rm II}$ is defined in the same way, using $v_{\rm II}$ and $e_2$. All the other interior edges carry $G$.
 For $\star_{\rm I}, \star_{\rm II} \in \{\Delta,H,J\}$ we denote by
$\frak Q^{\frak b,\Sigma'}_{\star_{\rm I}\star_{\rm II}}(g_1,g_2)$ the count of the zero dimensional spaces defined by such trees, with $Q_{b_{\rm I}}$, $Q_{b_{\rm II}}$ at $z^+_{\rm I}$, $z^+_{\rm II}$, in the same way as $\frak Q^{\frak b,x}$
(with the bulk deformation form, the trees being summed over).
\par
The type $H$ corresponds to the operator $\frak H(\frak T)$ of \cite[Figure 28 and Lemma 15.24]{AFOOO} (the homotopy for $\frak J$): the cocycle is at an arbitrary vertex $v_{\rm I}$, and the output of the subtree containing it is not projected.
In the type $J$, cutting the tree at the edge carrying $\Pi = \sum_aP^a\times P_a$, the piece above it is a tree defining $\frak q^{\frak b}(g_1)$ (with $z^+_{\rm I}$ at an arbitrary vertex), whose output is put, through $P_a$,
at an exterior vertex of the piece below it. The piece below it is a tree whose exterior vertex enters $v_0$ either directly or through a subtree, which corresponds to the terms $\frak J(\frak T)$ and $\widehat{\frak f}(\dots,\frak J(\frak T),\dots)$ of
\cite[Lemma 15.24]{AFOOO}.

\begin{lem}\label{lem17QDJ}
\begin{enumerate}
\item $\frak Q^{\frak b,\Sigma'}(g_1,g_2) = \frak Q^{\frak b,\Sigma'}_{\Delta\Delta}(g_1,g_2)$.
\item $\frak Q^{\frak b,\Sigma'}_{JJ}(g_1,g_2) = \pm\,\frak q^{\frak b}(g_1)\cup\frak q^{\frak b}(g_2)$.
\end{enumerate}
\end{lem}
\begin{proof}
(1) is the description of the fiber over $[\Sigma']$ above, together with the collaring in (4) of Subsection \ref{subsec;17M12}.
(2) In the type $(J,J)$ the tree is cut at the two edges carrying $\Pi$ into three pieces: the two pieces above them, which define $\frak q^{\frak b}(g_1)({\bf x}^{5;2})$ and $\frak q^{\frak b}(g_2)({\bf x}^{5;4})$, and the piece below,
which is a decorated ribbon tree with bulk data (Definition \ref{defn17tree}) with the exterior inputs ${\bf x}^{5;1}$, $\frak q^{\frak b}(g_1)({\bf x}^{5;2})$, ${\bf x}^{5;3}$, $\frak q^{\frak b}(g_2)({\bf x}^{5;4})$, ${\bf x}^{5;5}$, in this order.
In the piece below, $v_0$ is the vertex at which the paths from the two exterior vertices carrying the outputs of $\frak q^{\frak b}(g_1)$ and $\frak q^{\frak b}(g_2)$ to the root meet. Conversely, every tree defining $\frak m^{\frak b}$ with
such inputs has a unique such {\it meeting vertex}\index{meeting vertex}, which we put $v_0$. (If one of these exterior vertices is attached to the meeting vertex directly, the $\Pi$ is at $e_1$ or $e_2$.) Therefore, by the product structure of the
multisections on the faces with $\Pi$, the count is
$$
\sum_c\pm\,\frak m^{\frak b}\big({\bf x}^{5;1}_c,\frak q^{\frak b}(g_1)({\bf x}^{5;2}_c),{\bf x}^{5;3}_c,\frak q^{\frak b}(g_2)({\bf x}^{5;4}_c),{\bf x}^{5;5}_c\big),
$$
which is $\pm\,\frak q^{\frak b}(g_1)\cup\frak q^{\frak b}(g_2)$ by (\ref{form17cup}). The sign is determined as in \cite[Lemma 19.13 and Remark 19.14]{AFOOO} (it comes from the identification of the two gluing parameters at
$e_{\rm I}$, $e_{\rm II}$ with the coordinates of $\mathcal M_{1;2}$ near $[\Sigma']$, which is complex and hence canonically oriented).
\end{proof}

The multivalued perturbations on the spaces of the types $(H,\Delta)$ and $(J,H)$ (and of the types appearing as their faces) are chosen by the same induction as in Subsection \ref{subsec;17q}, with the following conditions.
On the spaces of type $(\Delta,\Delta)$ we use the perturbations defining $\frak Q^{\frak b,\Sigma'}$ (Lemma \ref{lem17QDJ} (1)), regarded as faces in the sense of Section \ref{subsec;12glue} (the spaces with $\Delta$ at an edge are the spaces
$F(\Gamma',e)$ there). On the faces with $\Pi$ at an edge we use the product of the perturbations of the pieces; in particular on the spaces of type $J$ for the side ${\rm I}$ we use the product of the perturbations defining
$\frak q^{\frak b}(g_1)$ and those on the piece below.

\begin{figure}[h]
\centering
\begin{tikzpicture}[scale=0.66]
\begin{scope}[shift={(-0.6,0)}]
\coordinate (R) at (0,-1); \coordinate (B) at (0,0); \coordinate (A) at (-1.2,1.5); \coordinate (VI) at (-2.4,3.0); \coordinate (VII) at (1.6,1.6);
\draw (R) -- (B); \draw (B) -- (A); \draw (A) -- (VI); \draw (B) -- (VII);
\draw (R) circle (2.5pt); \foreach \p in {B,A,VI,VII} \fill (\p) circle (2.5pt);
\node[right] at (B) {$\ v''_0$}; \node[left] at (A) {$v'_0\ $}; \node[left] at (VI) {$v_{\rm I}\ $}; \node[right] at (VII) {$\ v_{\rm II}$};
\node[below left] at (-0.6,0.75) {$f$}; \node[above right] at (-0.6,0.75) {\scriptsize $\Delta$};
\node[above right] at (-1.8,2.25) {\scriptsize $G$}; \node[below left] at (-1.8,2.25) {$e_1$};
\node[below right] at (0.8,0.8) {\scriptsize $\Delta$}; \node[above left] at (0.8,0.8) {$e_{\rm II}$};
\node at (-0.2,-1.8) {(1)};
\end{scope}
\begin{scope}[shift={(5.2,0)}]
\coordinate (R) at (0,-1); \coordinate (B) at (0,0); \coordinate (VI) at (-1.2,1.4); \coordinate (A) at (1.0,1.1); \coordinate (VII) at (2.0,2.4);
\draw (R) -- (B); \draw (B) -- (VI); \draw (B) -- (A); \draw (A) -- (VII);
\draw (R) circle (2.5pt); \foreach \p in {B,VI,A,VII} \fill (\p) circle (2.5pt);
\node[left] at (B) {$v''_0\ $}; \node[right] at (A) {$\ v'_0$}; \node[left] at (VI) {$v_{\rm I}\ $}; \node[right] at (VII) {$\ v_{\rm II}$};
\node[left] at (-0.6,0.6) {\scriptsize $G$}; \node[above left] at (0.55,0.5) {\scriptsize $\Delta$}; \node[below right] at (0.45,0.5) {$f$};
\node[left] at (1.5,1.85) {\scriptsize $\Delta$};
\node at (3.3,0.6) {$\longleftrightarrow$};
\coordinate (R2) at (5.6,-1); \coordinate (B2) at (5.6,0); \coordinate (VI2) at (4.4,1.4); \coordinate (W) at (6.7,1.3);
\draw (R2) -- (B2); \draw (B2) -- (VI2); \draw (B2) -- (W);
\draw (R2) circle (2.5pt); \foreach \p in {B2,VI2,W} \fill (\p) circle (2.5pt);
\draw[dashed] (W) ellipse (0.55 and 0.35);
\node[right] at (7.2,1.3) {$w \ni z^+_{\rm II}$};
\node[left] at (B2) {$v''_0\ $}; \node[left] at (VI2) {$v_{\rm I}\ $};
\node[left] at (5.0,0.6) {\scriptsize $G$}; \node[right] at (6.1,0.45) {\scriptsize $\Delta$};
\node at (3.3,-1.8) {(2)};
\end{scope}
\begin{scope}[shift={(0,-5.2)}]
\coordinate (R) at (0,-1); \coordinate (B) at (0,0); \coordinate (VI) at (-1.2,1.4); \coordinate (U) at (1.0,1.1); \coordinate (U2) at (2.0,2.4);
\draw (R) -- (B); \draw (B) -- (VI); \draw (B) -- (U); \draw (U) -- (U2);
\draw (R) circle (2.5pt); \foreach \p in {B,VI,U,U2} \fill (\p) circle (2.5pt);
\node[left] at (B) {$v_0\ $}; \node[left] at (VI) {$v_{\rm I}\ $}; \node[right] at (U) {$\ u \ni z^+_{\rm II}$}; \node[right] at (U2) {$\ u'$};
\node[right] at (0.5,0.4) {\scriptsize $\Delta$}; \node[left] at (1.5,1.85) {\scriptsize $\Delta$}; \node[right] at (1.5,1.6) {$g$};
\node at (1.0,-1.8) {(3)\ \ $z^+_{\rm II}$ on the lower part};
\end{scope}
\begin{scope}[shift={(7.2,-5.2)}]
\coordinate (R) at (0,-1); \coordinate (B) at (0,0); \coordinate (VI) at (-1.2,1.4); \coordinate (U) at (1.0,1.1); \coordinate (U2) at (2.0,2.4);
\draw (R) -- (B); \draw (B) -- (VI); \draw (B) -- (U); \draw (U) -- (U2);
\draw (R) circle (2.5pt); \foreach \p in {B,VI,U,U2} \fill (\p) circle (2.5pt);
\draw[dashed] ($(B)!0.5!(U)$) ellipse (0.95 and 0.5);
\node[left] at (B) {$v_0\ $}; \node[left] at (VI) {$v_{\rm I}\ $}; \node[right] at (U) {$\ u$}; \node[right] at (U2) {$\ u' \ni z^+_{\rm II}$};
\node[right] at (0.55,0.35) {\scriptsize $\Delta$}; \node[left] at (1.5,1.85) {\scriptsize $\Delta$};
\node at (0.8,-1.8) {(4)\ \ $z^+_{\rm II}$ on the upper part};
\end{scope}
\end{tikzpicture}
\caption{The faces in (c) of the proof of Proposition \ref{prop17Sigmaprime} (only the vertices $v_{\rm I}$, $v_{\rm II}$, $v_0$ and the relevant edges are drawn; the path from $v_{\rm I}$ is drawn as one edge). 
(1) The splitting of $v_0$ with the attaching point of $e_1$ on the upper part $v'_0$: the path from $v_{\rm I}$ is extended by $f$, and the face cancels with the face $\Delta$ of $G$ at $f$.
(2) The splitting of $v_0$ with the attaching point of $e_{\rm II}$ on the upper part $v'_0$: the configuration $v_{\rm II} \to v'_0 \to v''_0$ cancels with the splitting of the vertex $w$ obtained by merging $v_{\rm II}$ and $v'_0$.
(3) The splitting of $v_{\rm II}$ into $u$ and $u'$ with $z^+_{\rm II} \in u$: it cancels with the face $\Delta$ of $G$ at the new edge $g$.
(4) The splitting of $v_{\rm II}$ with $z^+_{\rm II} \in u'$: it cancels with the splitting of the vertex obtained by merging $u$ and $v_0$ (dashed).}
\label{fig17split}
\end{figure}
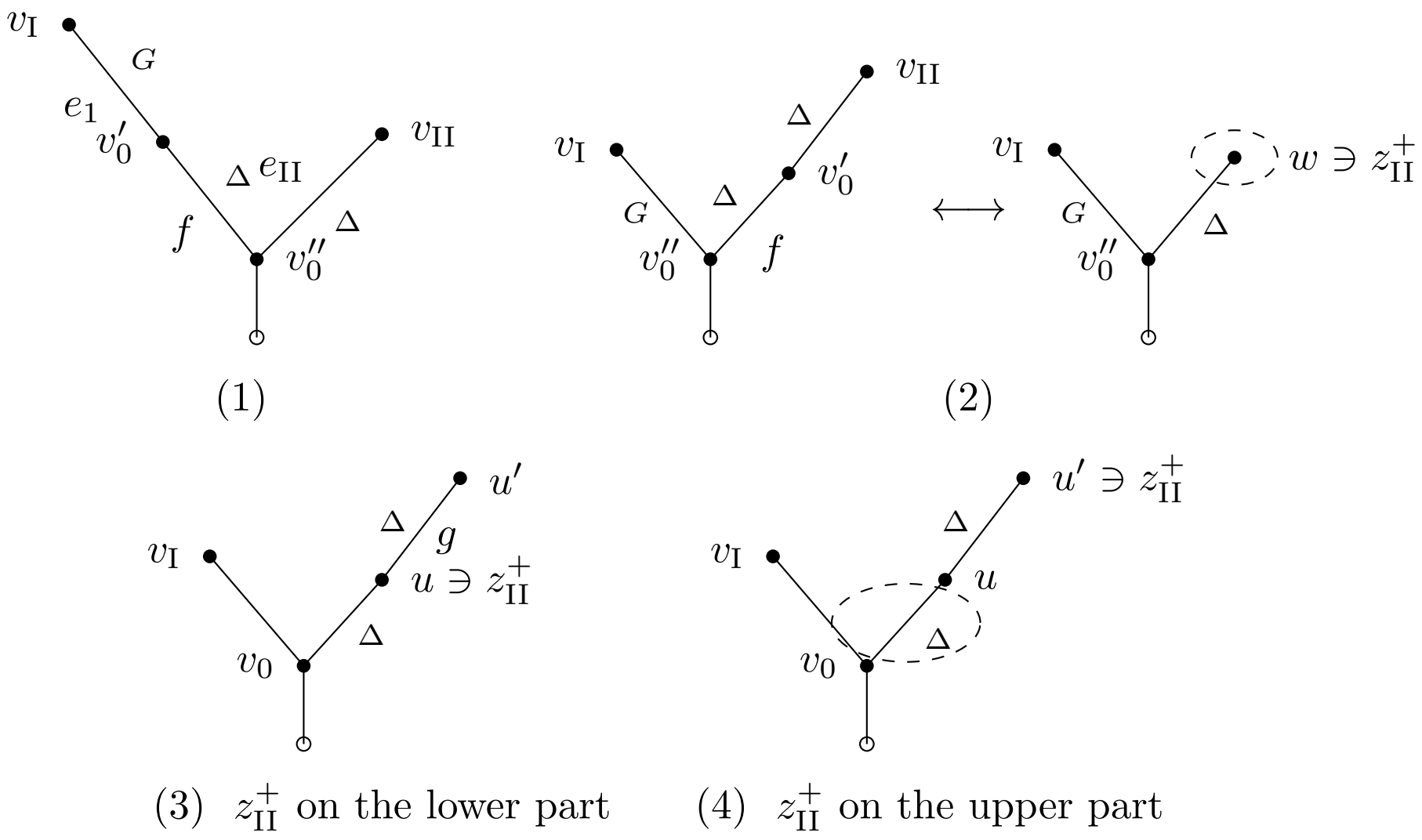

\begin{prop}\label{prop17Sigmaprime}
\begin{enumerate}
\item $\frak Q^{\frak b,\Sigma'}_{\Delta\Delta}(g_1,g_2) - \frak Q^{\frak b,\Sigma'}_{J\Delta}(g_1,g_2) = \pm\delta^H\mathscr K_1(g_1,g_2)$, where $\mathscr K_1 = \frak Q^{\frak b,\Sigma'}_{H\Delta}$.
\item $\frak Q^{\frak b,\Sigma'}_{J\Delta}(g_1,g_2) - \frak Q^{\frak b,\Sigma'}_{JJ}(g_1,g_2) = \pm\delta^H\mathscr K_2(g_1,g_2)$, where $\mathscr K_2 = \frak Q^{\frak b,\Sigma'}_{JH}$.
\end{enumerate}
Therefore $[\frak Q^{\frak b,\Sigma'}(g_1,g_2)] = [\frak q^{\frak b}(g_1)]\cup[\frak q^{\frak b}(g_2)]$.
\end{prop}
\begin{proof}
(1) We apply Proposition \ref{prop913} to the one dimensional spaces of type $(H,\Delta)$ and sum over the trees. The boundary consists of the following parts.
\begin{enumerate}
\item[(a)] The face $\Delta$ of $G$ at an edge $e$ of the path from $v_{\rm I}$ to $v_0$. If $e = e_1$ and its upper end is $v_{\rm I}$, this is a space of type $(\Delta,\Delta)$, which is not cancelled by any other face, since the tree
obtained by merging $v_{\rm I}$ and $v_0$ (which contains $z^+_{\rm I}$ at the vertex of $e_{\rm II}$) is not of type $(H,\Delta)$. This gives $\frak Q^{\frak b,\Sigma'}_{\Delta\Delta}$.
Otherwise the face cancels with the face (D1) or (D2) of the space of type $(H,\Delta)$ obtained by merging the two ends of $e$ (the merged vertex is on the path, or it is $v_0$).
\item[(b)] The face $\Pi$ of $G$ at an edge of the path from $v_{\rm I}$ to $v_0$. These give the spaces of type $(J,\Delta)$, that is, $\frak Q^{\frak b,\Sigma'}_{J\Delta}$.
\item[(c)] The faces (D1), (D2) at the vertices, which are not cancelled in (a) (see Figure \ref{fig17split}). The splitting of a vertex other than $v_0$, $v_{\rm II}$ cancels with the face $\Delta$ of $G$ at an edge in the usual way (Section \ref{subsec;12glue}).
Consider the splitting of $v_0$ into two disks joined by an edge $f$ (carrying $\Delta$) which separates the attaching points of $e_1$ and $e_{\rm II}$. If the part containing the attaching point of $e_1$ is the upper one (Figure \ref{fig17split} (1)), then the
path from $v_{\rm I}$ is extended by $f$, and the face cancels with the face $\Delta$ at $f$ of the space of type $(H,\Delta)$ with $G$ at $f$, as in (a). If the part containing the attaching point of $e_{\rm II}$ is the upper one (Figure \ref{fig17split} (2)), the
configuration $v_{\rm II} \to v'_0 \to v''_0$ (with $\Delta$ at both edges) is also the face of the space of type $(H,\Delta)$ in which $v_{\rm II}$ and $v'_0$ are merged into a vertex containing $z^+_{\rm II}$, obtained by splitting that
vertex; the two faces cancel, as the corners of type (a) in Section \ref{subsec;12glue} (the perturbations on them are chosen in the induction of Section \ref{sec;kuramulti} (2)). The splitting of $v_{\rm II}$ is treated in
the same way: if $z^+_{\rm II}$ is on the lower part (Figure \ref{fig17split} (3)), it cancels with the face $\Delta$ of $G$ at the new edge; if it is on the upper part (Figure \ref{fig17split} (4)), it cancels with the face of the space in which the lower part is merged with $v_0$.
(The cancellations with the face $\Delta$ of $G$, in Figure \ref{fig17split} (1) and (3), are as in the usual case. The signs of the other two cancellations, in Figure \ref{fig17split} (2) and (4): in each pair, the two faces are the same configuration with two edges carrying $\Delta$, that is, with two nodes, and the two smoothing parameters of these nodes appear in the opposite orders 
in the two descriptions as faces, one of them being the parameter of the face and the other a parameter of the space whose face is taken. Hence the two faces are identified with opposite orientations, and they cancel.)
The splitting of $v_0$ which separates its $0$-th boundary marked point from both $e_1$ and $e_{\rm II}$ cancels with the face $\Delta$ of $G$ at the outgoing edge of the upper part.
\item[(d)] The faces (B1), (B2) at the interior edges which are not on the path from $v_{\rm I}$ to $v_0$, and at the switching points. Such a face is a direct product of two pieces, one of which contains $v_{\rm I}$, $v_{\rm II}$, $v_0$, and the
other one is a moduli space defining $\frak m^{\frak b}$. These give $\delta^H\mathscr K_1$.
\end{enumerate}
This is the geometric counterpart of the proof of the formula for $\delta^H(\mathscr K_1)$ in \cite[proof of Lemma 19.17]{AFOOO} (see \cite[Figure 39]{AFOOO}), which is based on \cite[Lemma 15.24]{AFOOO}:
the commutator of the de Rham differential with the operator $G$ (the Green operator) at an edge is ${\rm id} - \Pi$, which corresponds to the faces $\Delta$ and $\Pi$ of our chain $G$ in (a) and (b), and the commutators with
the operators at the vertices correspond to (c).
\par
(2) is proved in the same way, using the one dimensional spaces of type $(J,H)$, with the roles of the sides exchanged (\cite[Figure 40]{AFOOO}). The face $\Delta$ at $e_2$ with the upper end $v_{\rm II}$ gives
$\frak Q^{\frak b,\Sigma'}_{J\Delta}$, and the faces $\Pi$ on the path from $v_{\rm II}$ to $v_0$ give $\frak Q^{\frak b,\Sigma'}_{JJ}$. The spaces of type $(J,H)$ are the direct products of the piece above the edge carrying $\Pi$ on the side ${\rm I}$, which
defines $\frak q^{\frak b}(g_1)$, and the rest. The boundary of the first factor gives the terms containing $\delta^H\frak q^{\frak b}(g_1)$, which vanish since $\frak q^{\frak b}(g_1)$ is a cocycle (Proposition \ref{prop17Linfty} and $\partial Q_{b_{\rm I}} = 0$).
The boundary of the second factor is analyzed as in (1); its faces (B1), (B2) which are not on the path from $v_{\rm II}$ to $v_0$, together with the previous terms, give $\delta^H\mathscr K_2$.
\par
The last statement follows from (1), (2) and Lemma \ref{lem17QDJ}.
\end{proof}

\begin{proof}[Proof of Theorem \ref{thm17ring}]
By Lemma \ref{lem17ML} it suffices to prove the statement for each $(n,K,\ell_0)$. By Proposition \ref{prop17Sigma0}, (\ref{form17QQ}) and Proposition \ref{prop17Sigmaprime},
$$
[\frak q^{\frak b}(g_1\cup^{\frak b}g_2)] = [\frak Q^{\frak b,\Sigma_0}(g_1,g_2)] = [\frak Q^{\frak b,\Sigma'}(g_1,g_2)] = [\frak q^{\frak b}(g_1)]\cup[\frak q^{\frak b}(g_2)]
$$
in the Hochschild cohomology of the $A_{n,K,\ell_0}$ version, up to the signs which are fixed as in \cite[Lemma 19.13 and Remark 19.14]{AFOOO}.
The statement for $\frak m^{\frak b,(\infty)}$ follows by transporting by the isomorphisms $\Psi^{\frak b,(a)}$ (which preserve the cup product on the Hochschild cohomology, since the cup product on the cohomology is, as is well known, invariant under $A_{\infty}$ isomorphisms) and Lemma \ref{lem17ML}.
\par
The unitality, that is, $[\frak q(1)]$ is the unit of the Hochschild cohomology, where $1 = PD[X]$, follows from the comparison with \cite{AFOOO}: 
after the base change to $\Lambda^{\R}$, $\frak q$ is identified with the closed-open map of \cite{AFOOO} by Theorem \ref{thm;comparisonq} (up to homotopy, by a unital isomorphism), 
which is a unital ring homomorphism by \cite[Theorem 19.1]{AFOOO}. Since $\Lambda^{\Q} \to \Lambda^{\R}$ is faithfully flat, the equality $[\frak q(1)] = 1$ holds over $\Lambda^{\Q}$.
\end{proof}

\subsection{The relation with $\frak m$}
\label{subsec;17qm}

Theorem \ref{theorem12} (3) holds by definition: $E_0(H(X;\Lambda^{\Q}_0)[2])$ is spanned by $1_X$, and $\frak q_{0,k} = \frak m_k$ (Subsection \ref{subsec;17q}, property (4) of the
perturbations, and Step 4 of Subsection \ref{subsec;17limit}, where the reduction of $\frak m^{\frak b,(\infty)}$ modulo $R^{\rm sup}_+$ is $\frak m^{(\infty)}$).

\subsection{Unitality}
\label{subsec;17unit}

We next prove Theorem \ref{theorem12} (4). In terms of the bulk deformation form (Lemma \ref{lem17bulk}), it says that the $R^{\rm sup}$-linear structure $\frak m^{\frak b}$ is strictly unital
with the unit ${\bf e}$ (the same unit as $\frak m$):
\begin{equation}\label{form17unital}
\frak m^{\frak b}_2({\bf e},x) = (-1)^{\deg x}\frak m^{\frak b}_2(x,{\bf e}) = x, \qquad \frak m^{\frak b}_k(\dots,{\bf e},\dots) = 0 \quad (k \ne 2).
\end{equation}
Indeed the coefficient of $r^{\alpha}$ with $|\alpha| \ge 1$ in (\ref{form17unital}) is the statement $\frak q({\bf y};{\bf x}_1\otimes{\bf e}\otimes{\bf x}_2) = 0$ for ${\bf y} = Q^{\alpha}$ (Lemma \ref{lem17bulk}),
and the coefficient of $r^0$ is the strict unitality of $\frak m$.
\par
Equivalently, the strict $L_{\infty}$ homomorphism $\widehat{\frak q}^o$ of Corollary \ref{cor17Linfty} takes values in the {\it reduced} Hochschild complex $CH_{\rm red}$, 
consisting of the Hochschild cochains which vanish when ${\bf e}$ is inserted (\cite[Definition 6.25]{AFOOO}). In \cite{AFOOO} this is a consequence of the compatibility of the perturbations with the 
forgetful maps of the boundary marked points in the de Rham model (\cite[Proposition 15.18]{AFOOO}). In our construction strict unitality is not automatic, and we use the homological algebra 
explained in Subsection \ref{subsec;unitoutline}: without the cyclic symmetry there is no obstruction (Subsection \ref{subsec;unitoutline} (3)), and this proves Theorem \ref{theorem12} (4) (Subsection \ref{subsec;17unitnoncyc}); 
with the cyclic symmetry the obstructions of Section \ref{sec;unit} appear (Subsection \ref{subsec;unitoutline} (4)), and we treat them for the bulk deformations by the classes of even degree (Subsection \ref{subsec;17unitcyc}), 
which is needed for Theorem \ref{thm25}. 
We remark that the cyclic symmetry of the closed-open map itself is not used in this paper; the cyclic symmetry which is really needed is that of the open-closed map $\frak p$ 
(for example for the degeneration of the Hodge-to-de Rham spectral sequence) and that of $\frak m$ (and of its bulk deformations).

\subsubsection{The non-cyclic argument}
\label{subsec;17unitnoncyc}

Let $\frak m$ be a strictly unital $\mathcal G$-gapped filtered $A_{\infty}$ structure, and let $CH = CH(C,C)$ be its Hochschild complex with the Hochschild differential $\delta = [\frak m,\cdot]$ and the 
Gerstenhaber bracket (Subsection \ref{subsec;17Linfty}). Let $CH_{\rm red} \subset CH$ be the subspace of the cochains $\varphi$ with $\varphi_k(\dots,{\bf e},\dots) = 0$ for all $k$.

\begin{lem}\label{lem17red}
\begin{enumerate}
\item $CH_{\rm red}$ is a differential graded Lie subalgebra of $CH$.
\item The inclusion $\iota : CH_{\rm red} \to CH$ is a filtered quasi-isomorphism.
\end{enumerate}
The same holds for the $A_{n,K}$ versions.
\end{lem}
\begin{proof}
(1) If ${\bf e}$ is inserted into $\widehat\varphi\circ\widehat\psi$, it is an input either of $\varphi$ or of $\psi$, so the bracket of two reduced cochains is reduced. 
For the differential, in $[\frak m,\varphi]$ with ${\bf e}$ inserted, the terms in which ${\bf e}$ is an input of $\varphi$ vanish; the terms in which ${\bf e}$ is an input of $\frak m$ vanish unless 
this $\frak m$ is $\frak m_2({\bf e},\cdot)$ or $\frak m_2(\cdot,{\bf e})$, by the strict unitality, and these terms cancel in pairs (the term $\frak m_2({\bf e},\varphi(\dots))$ against the term 
$\varphi(\frak m_2({\bf e},\cdot),\dots)$, and so on), as in the classical case.
(2) This is the filtered version of the fact recalled in Subsection \ref{subsec;unitoutline} (3). Since $\frak m$ is strictly unital, the quotient $CH/CH_{\rm red}$ is acyclic for the 
differential defined by $\frak m_{2,0}$ (the classical normalized Hochschild complex), and hence, by the spectral sequence of the filtration by the energy and the number of inputs, which converges 
since the structure is gapped, it is acyclic. 
\end{proof}

\begin{proof}[Proof of Theorem \ref{theorem12} (4)]
Let $\frak m = \frak m^{(\infty)}$, which is strictly unital (Section \ref{subsec;16completion}), and $\widehat{\frak q}^o : H(X;\Q)[1] \to CH$ the $L_{\infty}$ homomorphism of Subsection \ref{subsec;17limit}. 
By Lemma \ref{lem17red}, $\iota$ is a filtered $L_{\infty}$ quasi-isomorphism between gapped filtered differential graded Lie algebras, hence it has a homotopy inverse $\pi : CH \to CH_{\rm red}$ 
such that $\iota\circ\pi$ and $\pi\circ\iota$ are homotopic to the identity (\cite[Theorem A3.16]{fooo092}). The constructions are algebraic and defined over $\Q$. 
Since $CH$ and $CH_{\rm red}$ are differential graded Lie algebras without curvature and $\pi$ is obtained by the homological perturbation from a filtered contraction, $\pi$ has no component of 
order zero, that is, $\pi$ is strict in the sense of \cite[Section 7.4.3]{fooo092} (it has, in general, components of higher order, so it is an $L_{\infty}$ homomorphism and not a homomorphism of 
differential graded Lie algebras). 
We replace $\widehat{\frak q}^o$ by $\iota\circ\pi\circ\widehat{\frak q}^o$, which is homotopic to $\widehat{\frak q}^o$ and takes values in $CH_{\rm red}$. 
Then the corresponding $\frak q$ satisfies Theorem \ref{theorem12} (4); its component with $\ell = 0$ is still $\frak m$, since the components of $\widehat{\frak q}^o$ start from $\ell = 1$. 
The properties (1)--(3) are preserved: (1) since we have an $L_{\infty}$ homomorphism, (2) since it is a statement on the cohomology and $\iota$ is compatible with the cup products (the cup product (\ref{form17cup}) of two reduced cochains is reduced and is given by the same formula), 
and (3) since the component with $\ell = 0$ is unchanged.
\end{proof}

\subsubsection{The cyclic version}
\label{subsec;17unitcyc}

We next keep the cyclic symmetry. As explained in Subsection \ref{subsec;unitoutline} (4), the reduced cyclic complex $\overline{CC}_{\lambda}$ is not quasi-isomorphic to $CC_{\lambda}$ 
(the difference is $\bigoplus_cHC^*(\F)$), so that, to lift $\widehat{\frak q}^o$ to the reduced cyclic complex keeping the cyclic symmetry, we need the obstruction theory of Section \ref{sec;unit}, 
extended to the bulk deformation form. Its obstructions are the values $\langle\frak q({\bf y};{\bf e},\dots,{\bf e}),{\bf e}\rangle$, and the ambiguity comes from the cyclic Hamiltonians $u^N$. 
($\overline{CC}_{\lambda}$ is a differential graded Lie subalgebra of $CC_{\lambda}$ with the necklace bracket (\cite{Kajiura}, \cite{KoSo}; Remark \ref{rem134}), since the bracket contracts an input of one form with an input of the other; 
but it is not an ideal, so $\mathcal Q$ is not a Lie algebra.) We carry out the obstruction theory for the bulk deformations by the classes of even degree.
\par
{\it Even and odd variables.} The variables $r_b$ corresponding to the classes $Q_b$ of odd degree are odd. Let $J \subset R^{\rm sup}_{\ell_0}$ be the ideal generated by them, 
and $R^{\rm ev}_{\ell_0} = R^{\rm sup}_{\ell_0}/J$, the truncated polynomial ring in the even variables. The reduction of $\frak m^{\frak b}$ modulo $J$ is the bulk deformation by the classes of even degree, 
which is the bulk deformation in the usual sense (\cite{fooo09}, \cite{AFOOO}). Modulo $J$ the parity is the same as in Section \ref{sec;unit} (Lemma \ref{lem17parity}). 
(With odd variables the parity of the obstructions depends on the number of odd variables in a monomial, and components of both parities would occur in the same structure; since the cyclic 
symmetry in these directions is not needed, we do not consider it.)
Since the reduction modulo $R^{\rm sup}_+$ is $\frak m$, which is already cyclic and strictly unital, we only have to deal with the components of positive degree in $r$.

\subsubsection{The order of the components}
We fix $(n,K,\ell_0)$. We decompose the operations of $\frak m^{\frak b}$ (and the coderivations below) into the components $(i,\alpha,k)$, where $\lambda_i$ is the energy,
$r^{\alpha}$ is a monomial of $R^{\rm sup}_{\ell_0}$ and $k$ is the number of inputs; we write $|\alpha|$ for the degree of $r^{\alpha}$ in $r$.
We order the components by the energy first, then by $|\alpha|$, then by $k$. The analogue of Lemma \ref{lem138} holds by Lemma \ref{lem17tree}.
The new feature is that there are components of energy zero and without inputs, namely $\frak m^{\frak b}_{0,0,\alpha}$ with $|\alpha| \ge 1$; however they have positive degree in $r$.
Hence, in a composition of two components, each factor is smaller than the composition, except when the other factor is $\frak m_{2,0,0}$ (since $\frak m_{0,0,0} = \frak m_{1,0,0} = 0$).

\subsubsection{The classical part}

\begin{lem}\label{lem17classical}
\begin{enumerate}
\item $\frak m^{\frak b}_{0,0} = \sum_br_b\,\frak q_{1,0,0}(Q_b)$, and $\frak q_{1,0,0}(Q_b) = \sum_a\big((Q_b\cap\tilde L)\cdot P^a\big)P_a$ is the class of $Q_b\cap\tilde L$, that is, the pull back $i_L^*Q_b$
(in terms of the Poincar\'e duals). In particular its ${\bf e}$-component is $r_{X}{\bf e}$, where $Q_X = [X]$ is the fundamental class (which we take as one of the basis elements).
\item The components $\frak m^{\frak b}_{2,0,\alpha}$ with $|\alpha| = 0$ satisfy Lemma \ref{lem;unitclassical}.
\end{enumerate}
\end{lem}
\begin{proof}
(1) The only decorated ribbon trees with bulk data with $k = 0$, $\ell = 1$ and $\beta = 0$ have one interior vertex $v$ with $\beta(v) = 0$, $k(v) = 0$, $\ell(v) = 1$ (a vertex with an outgoing
interior edge would need a vertex with $k + 1 + 2\ell \ge 3$ and $\beta = 0$ above it with no input, which does not exist). The space $\mathcal M_{1,1}(0)$ consists of the constant disks and is
identified with $\tilde L$ (the interior marked point being the center), with ${\rm ev}_0 = {\rm id}$ and ${\rm ev}^+_1 = i_L$. It has no obstruction. Hence the fiber product with $Q_b$ and $P^{a_0}$ is
the intersection $(Q_b\cap\tilde L)\cdot P^{a_0}$, and (\ref{form17qdef}) is the expansion of the class of $Q_b\cap\tilde L$ in the basis $P_a$ (dual to $P^a$).
(This is the composition of $Q_b \mapsto Q_b\cap\tilde L$ with $\Pi = \sum_aP^a\times P_a$.) The ${\bf e}$-component is the coefficient of the fundamental class, which is nonzero only for $Q_b = [X]$.
(2) is Lemma \ref{lem;unitclassical}.
\end{proof}

Note that the term $r_X{\bf e}$ in $\frak m^{\frak b}_{0,0}$ is compatible with strict unitality: it is the curvature of a weakly unobstructed structure, and it contributes to
the potential function (\cite[Section 3.8]{fooo09}).

\subsubsection{Normalized forms over $R^{\rm sup}$}
The constructions of Subsection \ref{subsec;unitnormal} apply $R^{\rm sup}_{\ell_0}$-linearly. We denote by $\mathbb M_{k,i,\alpha}$ the cyclic form of the component $(i,\alpha,k)$ of $\frak m^{\frak b}$
(Lemma \ref{lem17bulk} (2)). By Lemma \ref{lem;unitcyclic}, (\ref{form17unital}) is equivalent to the normalization of these forms, for $k \ge 1$ and $(i,\alpha,k) \ne (0,0,2)$.
The differential $\delta_0$ of Subsection \ref{subsec;unitnormal} is defined by $\frak m_{2,0,0}$, which is independent of $r$. Since $R^{\rm sup}_{\ell_0}$ is a free $\Q$-module,
Lemma \ref{lem;unitnormal} gives
$$
H\big(\mathcal Q(\Cat)\otimes R^{\rm sup}_{\ell_0}\big) \cong \bigoplus_c HC^*(\Q)\otimes R^{\rm sup}_{\ell_0},
$$
and the class of a cocycle is detected by its values on $({\bf e}_c,\dots,{\bf e}_c)$, coefficientwise in $r^{\alpha}$.

\begin{defn}\label{defn17obst}
Suppose that $\frak m^{\frak b}$ is strictly unital for all the components smaller than $(i,\alpha,k)$. We call
$$
\frak o_{k,i,\alpha}(\frak m^{\frak b};c) = \text{the coefficient of } r^{\alpha} \text{ in } \langle\frak m^{\frak b}_{k,i}({\bf e}_c,\dots,{\bf e}_c),{\bf e}_c\rangle \in \Q
$$
the obstruction at $(i,\alpha,k)$.\glsadd{syO7oalpha}\index{obstruction!to the cyclic strict unitality (bulk-deformed)} The obstruction to the cyclic pseudo-isotopy of a cyclic $R^{\rm sup}_{\ell_0}$-linear pseudo-isotopy is defined in the same way as in (\ref{form;unitpiobst}).
\end{defn}

\begin{thm}\label{thm17unitstrict}
Theorem \ref{thm;unitstrict} holds for $R^{\rm sup}_{\ell_0}$-linear cyclic $A_{n,K,\ell_0}$ structures $\frak m^{\frak b}$ whose reduction modulo $R^{\rm sup}_{\ell_0,+}$ is strictly unital, with the
obstructions of Definition \ref{defn17obst}. The isomorphism $\Phi^{\frak b}$ can be taken $\equiv {\rm id}$ modulo $R^{\rm sup}_{\ell_0,+}$, so that the reduction is unchanged.
\end{thm}
\begin{proof}
We perform the induction in the proof of Theorem \ref{thm;unitstrict} (1) for the components $(i,\alpha,k)$ with $|\alpha| \ge 1$, in the order above.
The $A_{\infty}$ relation at $(i,\alpha,k+1)$ is written as $\delta_0\mathbb M_{k,i,\alpha} = \sum\mathbb M\circ\mathbb M$, where the right hand side involves only components smaller than $(i,\alpha,k)$
and different from $(0,0,2)$, by the remark on the order of the components. In particular the terms containing $\frak m^{\frak b}_{0,0,\alpha'}$ ($|\alpha'| \ge 1$) are of this form, since the
other factor has degree $|\alpha| - |\alpha'| < |\alpha|$ in $r$. Hence the class of $\mathbb M_{k,i,\alpha}$ in $\mathcal Q(\Cat)\otimes R^{\rm sup}_{\ell_0}$ is a cocycle, and if $\frak o_{k,i,\alpha} = 0$ we
find $\mathbb H$ such that $\mathbb M_{k,i,\alpha} - \delta_0\mathbb H$ is normalized. Let $\frak h$ be the cyclic coderivation whose only component is $T^{\lambda_i}r^{\alpha}\frak h_{k-1,i,\alpha}$ corresponding to $\mathbb H$.
Since $|\alpha| \ge 1$, $\exp(\frak h)$ is unipotent (even if $(i,k-1) = (0,0), (0,1)$), and $\exp(\frak h) \equiv {\rm id}$ modulo $R^{\rm sup}_+$.
The other compositions of $\frak h$ with $\frak m^{\frak b}$ are of components larger than $(i,\alpha,k)$: those with $\frak m^{\frak b}_{0,0,\alpha'}$ or $\frak m^{\frak b}_{1,0,\alpha'}$ ($|\alpha'| \ge 1$) have larger degree in $r$,
those with $\frak m_{k',0,0}$, $k' \ge 3$, have more inputs, and the others have larger energy. Therefore we can proceed as in the proof of Theorem \ref{thm;unitstrict}.
The relative version and the $\Gamma$-equivariant version are proved in the same way.
\end{proof}

\subsubsection{Parity}
The operations $\frak q_{\ell,k,\beta}$ preserve the degree in the following sense: with $\deg r_b = 2 - \deg Q_b$, the component of $\frak m^{\frak b}$ of type $(\beta,\alpha,k)$ changes the
cohomological degree by $2 - k - \mu(\beta) - \deg r^{\alpha}$. Repeating the proof of Lemma \ref{lem;unitparity}, we obtain:

\begin{lem}\label{lem17parity}
Put $n_{\alpha} = n + \deg r^{\alpha}$, where $n = \dim L$. The obstruction $\frak o_{k,\beta,\alpha}$ can be nonzero only if $k$ is even, $\mu(\beta) = 2 - k - n_{\alpha}$ and $n_{\alpha}$ is even.
The obstruction to the cyclic pseudo-isotopy at $(\beta,\alpha,k)$ can be nonzero only if $k$ is even, $\mu(\beta) = 1 - k - n_{\alpha}$ and $n_{\alpha}$ is odd.
\end{lem}

For the monomials $r^{\alpha}$ in the even variables, $\deg r^{\alpha}$ is even and $n_{\alpha} \equiv n$; thus modulo $J$ the situation is exactly the same as in Section \ref{sec;unit}. 
If $n$ is odd, all the obstructions to the existence vanish by Lemma \ref{lem17parity}. If $n$ is even, all the obstructions to the cyclic pseudo-isotopy vanish, so that the obstruction to the existence 
does not depend on the choices made in the previous steps (Proposition \ref{prop17unitinv} below). Since the equation to be solved at each step is linear, its vanishing over $\R$ 
(which follows from the comparison with \cite{AFOOO}) implies its vanishing over $\Q$ (Subsection \ref{subsec;unitoutline} (6)).
\par
For the monomials containing odd variables the parity of $n_{\alpha}$ depends on the number of odd variables in $r^{\alpha}$, so that components with $n_{\alpha}$ even and odd occur 
in the same structure. At a component where the obstruction to the cyclic pseudo-isotopy does not vanish, the strictification is not unique: we may change it by a cyclic Hamiltonian 
(Corollary \ref{cor;unit} (2)), whose coefficient is a new parameter. The later obstructions to the existence depend on these parameters, and since the components are composed with each other, 
the dependence is in general polynomial and not linear. Then the comparison with \cite{AFOOO} shows only that the obstructions vanish for some choice of the parameters over $\R$, 
and a system of polynomial equations which has a real solution need not have a rational solution. So the argument of Section \ref{sec;unit} does not show that the obstructions can be killed over $\Q$ 
(we do not know whether this is possible). This is why we restrict the cyclic version to $R^{\rm ev}$. 
(Under Condition \ref{cond;unitmaslov} and for the bulk classes of degree $\le 2$ this restriction is unnecessary; see Proposition \ref{prop17maslov}.)

\subsubsection{Energy zero}
\label{subsec;17unitzero}

For $\alpha = 0$ the obstructions of energy zero vanish by Lemma \ref{lem;unitparity} (1). For $|\alpha| \ge 1$ the degree argument does not apply in general, since $\deg r^{\alpha}$ may be negative, 
and we treat the components of energy zero in the same way as those of positive energy (Theorem \ref{thm17evenunit}). 
(One might try to show the vanishing of these obstructions geometrically, by choosing the perturbations of the spaces of constant disks compatible with the forgetful maps of the boundary marked points. 
However, the trees in which ${\bf e}$ is attached to a trivalent constant disk adjacent to two edges carrying $G$ contribute $G\circ G$, which vanishes only up to homology (Subsection \ref{subsec;unitoutline} (1)), 
so we do not use this approach.)

\subsubsection{A condition on the Maslov indices}
\label{subsec;17maslov}

\begin{conds}\label{cond;unitmaslov}\index{Maslov index condition}
For each $\beta$ which is a sum $\beta = \beta_1 + \dots + \beta_m$ of classes such that the moduli spaces $\mathcal M_{k_i+1}(\beta_i)$ of disks without switching corners are nonempty, we have
$\mu(\beta) \ge 1 - n$.
\end{conds}
For example, Condition \ref{cond;unitmaslov} holds if $L$ is monotone, or if all the Maslov indices of nonconstant holomorphic disks are nonnegative. 
In particular it holds when $X$ is Calabi-Yau and the Lagrangian submanifolds are graded (their Maslov classes vanish), since then $\mu(\beta) = 0$ for all $\beta$; 
this is the case we have mainly in mind.
(We need the condition for the sums, since the component of $\frak m^{\frak b}$ of class $\beta$ is a sum over trees whose vertices have classes $\beta_v$ with $\sum_v\beta_v = \beta$.)

\begin{prop}\label{prop17maslov}
Assume Condition \ref{cond;unitmaslov}, and that all the classes $Q_b$ used for the bulk deformation have degree $\le 2$, so that $\deg r_b = 2 - \deg Q_b \ge 0$. 
Odd variables are allowed: they correspond to the classes $Q_b$ of degree $1$.
Then all the obstructions $\frak o_{k,\beta,\alpha}$ and all the obstructions to the cyclic pseudo-isotopy at $(\beta,\alpha,k)$ vanish. 
Hence $\frak m^{\frak b}$ can be replaced, by a unipotent cyclic $R^{\rm sup}_{\ell_0}$-linear isomorphism defined over $\Q$, by a cyclic and strictly unital structure, 
and such a structure is unique up to cyclic unital pseudo-isotopy defined over $\Q$ (Theorem \ref{thm17unitstrict}).
\end{prop}
\begin{proof}
The obstructions are defined only for $k \ge 1$, and by Lemma \ref{lem17parity} they can be nonzero only if $k$ is even, so $k \ge 2$. 
An obstruction to the existence can be nonzero only if $\mu(\beta) = 2 - k - n - \deg r^{\alpha} \le -n$, and an obstruction to the cyclic pseudo-isotopy only if 
$\mu(\beta) = 1 - k - n - \deg r^{\alpha} \le -1-n$. Both contradict Condition \ref{cond;unitmaslov} (for $\beta = 0$ we have $\mu(\beta) = 0 \ge 1-n$). Hence all the obstructions vanish, and Theorem \ref{thm17unitstrict} gives the conclusion.
\end{proof}
Under the assumptions of Proposition \ref{prop17maslov} we do not need the comparison with \cite{AFOOO}, and the difficulty with the odd variables explained in Subsection \ref{subsec;17unitcyc} 
does not arise, since there are no obstructions at all; in particular there are no parameters to be chosen.

\subsubsection{Positive energy: comparison and invariance}

For the components of positive energy we use the same strategy as in Section \ref{sec;unit}: the obstruction does not depend on the choices, and it vanishes over $\R$
by the comparison with \cite{AFOOO}, where the corresponding structure is strictly unital (\cite[Proposition 15.18]{AFOOO}).

\begin{prop}\label{prop17unitinv}
Assume that the dimension $n = \dim L$ of the Lagrangian submanifolds is even. Let $\frak m^{\frak b}_A$, $\frak m^{\frak b}_B$ be cyclic $R^{\rm ev}_{\ell_0}$-linear $A_{n,K,\ell_0}$ structures over a field $\F' \supseteq \Q$, strictly unital for all the components smaller than
$(i,\alpha,k)$. Suppose that there exists a cyclic unipotent $R^{\rm ev}_{\ell_0}$-linear $A_{n,K,\ell_0}$ isomorphism $\Phi^{\frak b}$ from $\frak m^{\frak b}_A$ to $\frak m^{\frak b}_B$.
Then $\frak o_{k,i,\alpha}(\frak m^{\frak b}_A) = \frak o_{k,i,\alpha}(\frak m^{\frak b}_B)$.
\end{prop}
\begin{proof}
The obstructions to the cyclic pseudo-isotopy of the components smaller than $(i,\alpha,k)$ vanish by Lemma \ref{lem17parity}, since $n_{\alpha'} \equiv n$ is even. 
Hence the proof of Proposition \ref{prop;unitinv} applies without change, $R^{\rm ev}_{\ell_0}$-linearly. The only new terms in the computation of
$\frac{d}{dt}\langle\widetilde{\frak m}^t_{k,i}({\bf e},\dots,{\bf e}),{\bf e}\rangle$ are those containing $\widetilde{\frak m}^t_{0,0,\alpha'}$ or $\widetilde{\frak c}^t_{0,0,\alpha'}$ with $|\alpha'| \ge 1$ as the inner operation.
For them the outer operation has $k+1$ inputs, $k$ of which are ${\bf e}$, and is of a smaller component (smaller degree in $r$); hence it vanishes by the strict unitality of the smaller components,
in the same way as the case (2) in the proof of Proposition \ref{prop;unitinv}. The remaining terms give $(\delta_0\mathbb C)({\bf e},\dots,{\bf e}) = 0$, since $\mathbb C({\bf e},\dots,{\bf e})$ has an even number of inputs.
\end{proof}

\begin{assump}\label{assump17comp}
For each $(n,K,\ell_0)$, the reduction of $\frak m^{\frak b}\otimes_{\Q}\R$ modulo $J$ is isomorphic, by a cyclic unipotent $R^{\rm ev}_{\ell_0}\otimes\R$-linear $A_{n,K,\ell_0}$ isomorphism which reduces to the 
isomorphism of Theorem \ref{thm;comparison} modulo $R^{\rm ev}_+$, to a cyclic and strictly unital structure.
\end{assump}

\begin{rem}\label{rem17comp}
Assumption \ref{assump17comp} is proved in Theorem \ref{thm;comparisonq} (Subsection \ref{subsec;21bulk}), in the same way as Theorem \ref{thm;comparison}: we add the interior marked points to the decorated ribbon trees with
currents (Subsection \ref{subsec;21currents}), with the closed forms representing $Q_b$ at the interior marked points, and compare with the bulk deformed structure
of \cite{AFOOO} (\cite[(15.3)]{AFOOO}) with the same universal bulk deformation $\frak b$, restricted to the classes of even degree. The latter is strictly unital by \cite[Proposition 15.18]{AFOOO}
(via \cite[Lemma 7.4.116]{fooo092}).
\end{rem}

\begin{thm}\label{thm17evenunit}
For each $(n,K,\ell_0)$, the reduction of $\frak m^{\frak b}$ modulo $J$ (the bulk deformation by the classes of even degree) is isomorphic, by a cyclic unipotent $R^{\rm ev}_{\ell_0}$-linear 
$A_{n,K,\ell_0}$ isomorphism over $\Q$ which is $\equiv {\rm id}$ modulo $R^{\rm ev}_+$, to a cyclic and strictly unital structure. The same holds for the $A_{\infty}$ version, 
and the result is unique up to cyclic unital pseudo-isotopy (after changing the strictification as in Corollary \ref{cor;unit} (2) if $n$ is odd).
Consequently, for a bulk deformation $\frak b \in H^{\rm even}(X;\Lambda_0^{\F_1})$, the $\frak b$-deformed structure is cyclic and strictly unital, as required in Theorem \ref{thm25}.
\end{thm}
\begin{proof}
We perform the induction of Theorem \ref{thm17unitstrict} over $\Q$, $R^{\rm ev}_{\ell_0}$-linearly. The reduction modulo $R^{\rm ev}_+$ is strictly unital (Section \ref{sec;unit}).
Suppose that the induction has been performed for the components smaller than $(i,\alpha,k)$, $|\alpha| \ge 1$ (including the components of energy zero, $\lambda_i = 0$; see Subsection \ref{subsec;17unitzero}), and let $\frak m^{\frak b}_A$ be the resulting structure.
If $n$ is odd, $\frak o_{k,i,\alpha} = 0$ by Lemma \ref{lem17parity}, since $n_{\alpha} \equiv n$. If $n$ is even, let $\frak m^{\frak b}_B$ be a strictly unital structure over $\R$ isomorphic to $\frak m^{\frak b}_A\otimes\R$, 
which exists by Assumption \ref{assump17comp} (composed with the isomorphisms of the previous steps). By Proposition \ref{prop17unitinv}, $\frak o_{k,i,\alpha}(\frak m^{\frak b}_A) = \frak o_{k,i,\alpha}(\frak m^{\frak b}_B) = 0$.
Since $\frak o_{k,i,\alpha}(\frak m^{\frak b}_A)$ is computed over $\Q$, its vanishing over $\R$ implies its vanishing over $\Q$, and the induction continues over $\Q$.
\par
For the $A_{\infty}$ version, the relative version of Theorem \ref{thm17unitstrict} and the argument of Corollary \ref{cor;unit} (2), applied to the isomorphisms $\Phi^{\frak b,(a)}$ of Subsection \ref{subsec;17limit} 
(reduced modulo $J$), give cyclic unital $R^{\rm ev}$-linear pseudo-isotopies between the strictly unital structures for consecutive $a$ (after changing the strictifications by the Hamiltonians 
$\rho T^{\lambda}r^{\alpha}u^N$ when $n$ is odd and the obstructions to the cyclic pseudo-isotopy do not vanish), which reduce to those used for $\frak m$. Then the homotopy inductive limit of Subsection \ref{subsec;17limit}, 
performed in the cyclic unital category (Theorem \ref{thm1317}), gives the result. Substituting $r_b$ by the coefficients of $\frak b$ gives the last statement. This is possible by the convergence in the $T$-adic topology, 
except for the parts of degree $0$ and $2$ with coefficients not in $\Lambda_+$, which are incorporated by hand. 
The degree $0$ part $\frak b_0 = c\cdot 1$ replaces $\frak m_0$ by $\frak m_0 + c\,{\bf e}$; since ${\bf e}$ is a strict unit, this preserves the $A_{\infty}$ relations, the cyclicity and the strict unitality, 
and it does not change the deformed quantum product. 
The degree $2$ part $\frak b_{2,0}$ is incorporated through its lift $\tilde{\frak b}_{2,0}$ to the relative cohomology (Section \ref{sec;defformain}): 
the contribution of $\beta$ is multiplied by the weight (\ref{form2b20weight}), which is given in the exponentiated form, as for $b_{1,0}$ in (\ref{form2525}), 
and lies in $\F_1^*$ (Definition \ref{defn24}) (compare \cite[(19.4)]{AFOOO}). 
We do not claim in general that the derivative of the resulting structure with respect to this part is given by $\frak q$ (this would follow from the divisor axiom (\ref{form22}), which we do not claim); 
when it is needed, it has to be checked in each situation.
\end{proof}

\begin{rem}\label{rem17cyclic}
The two constructions are compatible in the following sense. The $\frak q$ of Subsection \ref{subsec;17unitnoncyc} is strictly unital but not necessarily cyclic. The structure of 
Theorem \ref{thm17evenunit} is cyclic and strictly unital modulo $J$. If $H^{\rm odd}(X;\Q) = 0$, then $J = 0$, and Theorem \ref{thm17evenunit} gives a closed-open map which is both cyclic and strictly unital; 
by the uniqueness up to homotopy of the lift in Subsection \ref{subsec;17unitnoncyc}, it is homotopic to the $\frak q$ obtained there. 
In general, combining Theorem \ref{thm17evenunit} with the non-cyclic argument applied relative to the reduction modulo $J$, we obtain $\frak q$ which is strictly unital and is cyclic for the interior 
inputs of {\it even degree}.
\end{rem}

\subsection{Deformation by bounding cochains and the Galois symmetry}
\label{subsec;17galois}

Finally we pass from $H(R;\Q)$ to the category $\mathcal L$ of Theorem \ref{thm11} and complete the proof of Theorem \ref{theorem12}.
For objects $(L_i,b_i) \in {\bf L}$ we define, as in \cite[(15.21)]{AFOOO},
$$
\frak q^{b}_{\ell,k}({\bf y};x_1,\dots,x_k) = \sum_{m_0,\dots,m_k \ge 0}\frak q_{\ell,k+\sum m_j}({\bf y};b_0^{m_0},x_1,b_1^{m_1},\dots,x_k,b_k^{m_k}),
$$
where only the components of $b_i$ other than its degree one part $b_{i,1,0}$ with coefficients at $T^0$ are inserted. 
These components have either positive energy, or energy zero and degree different from one (hence positive shifted degree). The latter change the degree, so that, for given 
inputs and output, the number of their insertions into an operation of class $\beta$ is bounded in terms of $\mu(\beta)$; by Gromov compactness only finitely many 
classes $\beta$ contribute below each energy. Hence the sum converges in the $T$-adic topology. The degree one part $b_{i,1,0}$ is not inserted but 
incorporated by the factor $y^{\partial\beta}$ as in (\ref{form2525}) (Lemma \ref{lem23}, Subsection \ref{subsec;12local}). 
As for the degree two part of the bulk deformation (proof of Theorem \ref{thm17evenunit}), we do not claim in general that the derivative with respect to $b_{1,0}$ is given by inserting it into the operations; 
this would follow from the divisor axiom (\ref{form22}), which we do not claim.
By the $L_{\infty}$ relation (\ref{qmaineq}) for $\frak q$ and the weak Maurer-Cartan equation of the $b_i$, $\frak q^b$ satisfies (\ref{qmaineq}) for $\mathcal L$; for ${\bf y} = 1_X$ it is $\frak m^b$
(Theorem \ref{theorem12} (3)). The insertion of $b$ commutes with the cup products (the Hochschild cup product of $\mathcal L$ is obtained from that of $\frak m^{(\infty)}$ by inserting $b$),
which gives (2) for $\mathcal L$, and the strict unitality (\ref{form17unital}) implies (4) for $\mathcal L$ since the unit ${\bf e}_{(L,b)}$ is the same element ${\bf e}$
(the terms with ${\bf e}$ and $b$'s inserted vanish except $\frak m_2({\bf e},x)$, as for $\frak m^b$ in Step 5 of Subsection \ref{subsec;16completion}).
\par
Since $\frak q$ is defined over $\Q$, the argument of Step 6 of Subsection \ref{subsec;16completion} shows that $\sigma_*\circ\frak q^b({\bf y};\cdot) = \frak q^{b^{\sigma}}({\bf y};\cdot)\circ\sigma_*^{\otimes k}$
for $\sigma \in Gal(\F/\Q)$ and ${\bf y} \in E(H(X;\Lambda^{\Q}_0)[2])$. Hence $\frak q({\bf y}) = (\frak q^b({\bf y}))_{b}$ is a $Gal(\F/\Q)$-invariant element of $CH^*(\mathcal L,\mathcal L)$, that is,
an element of $CH^*(\mathcal L,\mathcal L;\Lambda^{\Q}_0)$, as stated in Theorem \ref{theorem12}. When the degree one parts of $b - b'$ are nonzero modulo $\Lambda_+$, we use the local coefficients
of Subsection \ref{subsec;12local}: the counts are multiplied by the holonomies along the boundary arcs, which do not involve the interior marked points, so the arguments above apply without change.
\par
The independence of the choices up to homotopy follows from Theorem \ref{thm17indep}, the construction of Subsection \ref{subsec;17limit} and the argument of Subsection \ref{subsec;16pp} (the pseudo-isotopy of pseudo-isotopies, Theorem \ref{thm22qp}): different choices give $\frak m^{\frak b,(\infty)}$ related by a
unipotent cyclic unital $R^{\rm sup}$-linear isomorphism over $\Q$, which reduces to the isomorphism between the $\frak m^{(\infty)}$; in terms of $\frak q$ this is a pseudo-isotopy of $L_{\infty}$ homomorphisms (Definition \ref{defn17Lpi}, Theorem \ref{thm17Lpi} (3)).
Inserting the bounding cochains, we obtain the following: if $\mathcal L'$ is obtained by other choices and $\Phi : \mathcal L \to \mathcal L'$ is the isomorphism in the last paragraph of the proof of Theorem \ref{thm11} 
(so that $b' = \Phi_*(b)$), then $\frak q'$ and $\Phi_*\circ\frak q$ are homotopic as $L_{\infty}$ homomorphisms $E(H(X;\Lambda^{\Q}_0)[2]) \to CH^*(\mathcal L',\mathcal L')$. 
The degree one part $b_{1,0}$ (that is, the factors $y^{\partial\beta}$) is fixed and is not changed by $\Phi$, so the argument is the same as for the part of $b$ of positive energy.
This completes the proof of Theorem \ref{theorem12}.

\section{Open-closed map}
\label{sec;OC}

In this section we construct the open-closed map $\frak p$ of Theorem \ref{themp} over $\Q$, as an $L_{\infty}$ module homomorphism over the closed-open map $\frak q$ of Section \ref{sec;CO}.
Unlike \cite[Section 16]{AFOOO}, we do not use separate Kuranishi structures and perturbations for $\frak p$: we define $\frak p$ from the cyclic forms of $\frak q$ with one distinguished interior input, combined with the inverse of the intersection matrix of $X$
(Subsections \ref{subsec;18moduli}--\ref{subsec;18p}). In Subsection \ref{subsec;18moduli} we explain why this is possible here, in contrast to \cite{AFOOO}.
Then the $L_{\infty}$ module property follows from the $L_{\infty}$ relation of $\frak q$ (Subsection \ref{subsec;18module}), the independence of the choices and the homotopy inductive limit follow from those of $\frak q$
(Subsections \ref{subsec;18indep}, \ref{subsec;18limit}), and the duality between $\frak p$ and $\frak q$ holds by definition (Subsection \ref{subsec;18duality}). The module property follows from the duality and the ring homomorphism property of $\frak q$,
as in \cite[Section 25]{AFOOO} (Subsection \ref{subsec;18modprop}). The unitality (4) and the boundary shrinking anomaly (6) of Theorem \ref{themp} are discussed in Subsections \ref{subsec;18unit} and \ref{subsec;18anomaly}, 
and the deformation by the bounding cochains and the Galois symmetry in Subsection \ref{subsec;18galois}.

In the $A_{n,K,\ell_0}$ versions all the constructions of this section are performed on the truncated complexes. They are compatible with the truncations and with the restriction maps between them, 
since all the operations involved preserve or raise the filtration by the energy, the number of the inputs and the degree in $r$ (Lemmas \ref{lem138} and \ref{lem17tree}).

\subsection{The perturbations of $\frak q$ are used for $\frak p$}
\label{subsec;18moduli}

We use the cycles $P_a$ of $\tilde L$, the chain $G$ of $\tilde L\times\tilde L$ and the cycles $Q_b$ of $X$ of Sections \ref{sec;moduli} and \ref{subsec;17cycles}. Let $\{Q^c\}$ be the left dual basis of $\{Q_c\}$ in $H(X;\Q)$
with respect to the intersection pairing of $X$ (as in Subsection \ref{subsec;17Sigma0}). We do {\it not} represent $Q^c$ by new cycles: we write $Q^c = \sum_d g^{cd}Q_d$ in $H(X;\Q)$, where $(g^{cd})$ is a matrix with rational entries 
determined by the intersection matrix of the basis, and we put only the basis cycles $Q_d$ at the interior marked points. 
(If we put a cycle representing $Q^c$ at a marked point, we would have to take the fiber product with it and then perturb, and the result would differ from $\sum_d g^{cd}$ times the counts with $Q_d$ at the chain level.)
(For the $A_{n,K,\ell_0}$ version of $\frak p$ we use the $A_{n,K,\ell_0+1}$ version of $\frak q$.)
\par
We consider the moduli space $\mathcal M_{k+1,1+\ell}(\beta)$ with $k+1$ boundary marked points $z_0,\dots,z_k$ and $1+\ell$ interior marked points $z^+_0, z^+_1,\dots,z^+_{\ell}$, and we put a basis cycle $Q_d$ at $z^+_0$.
This is exactly a space used to define $\frak q_{1+\ell,k}$ with the bulk inputs $Q_d, Q_{b_1},\dots,Q_{b_{\ell}}$. For $\frak p$ we regard $z^+_0$ as the {\it output} and all the boundary marked points, including $z_0$, as inputs,
and we use the same Kuranishi structures and the same multivalued perturbations as for $\frak q$ (unlike \cite[Proposition 16.3]{AFOOO}, see below). (The moduli spaces without boundary marked points are used only in Subsection \ref{subsec;18anomaly}, where they are treated separately.)
\par
{\it Why we may use the same perturbations, unlike \cite{AFOOO}.} In \cite{AFOOO} the output of $\frak p$ is a differential form on $X$, obtained by the integration along the fibers of the evaluation map ${\rm ev}^+_0$ at $z^+_0$.
For this, ${\rm ev}^+_0$ has to be (strongly) submersive with respect to the CF-perturbations (\cite[Proposition 16.3 (7)]{AFOOO}), and such perturbations are different from those used for $\frak q$, where no submersivity at the
interior marked points is required. Therefore in \cite{AFOOO} two systems of perturbations are used, and they are compared by an interpolation in the proof of the duality (\cite[Section 17]{AFOOO}).
In our construction the output is read off by the fiber product with the basis cycles $Q_d$ at $z^+_0$, by the construction $\mathcal U\times_Y\Delta$ of Subsection \ref{subsec;12kura}, in exactly the same way as the bulk inputs, 
and then by the rational matrix $(g^{cd})$; no submersivity is needed. Moreover the perturbations of Subsection \ref{subsec;17q} already have the properties needed for $\frak p$:
\begin{enumerate}
\item[(a)] they are invariant under the cyclic permutations of all the $k+1$ boundary marked points, including $z_0$ (property (5) in Subsection \ref{subsec;17q}); this is needed since the Hochschild boundary rotates $x_0$;
\item[(b)] they are invariant under the permutations of all the interior marked points, including $z^+_0$;
\item[(c)] the codimension one boundary of $\mathcal M_{k+1,1+\ell}(\beta)$ consists of the fiber products of two moduli spaces of disks, one containing $z^+_0$ and the other not, and both factors are spaces of the type used for $\frak q$,
with the product perturbations; the sphere bubbling, including the bubbling of a sphere containing $z^+_0$, is of codimension two.
\end{enumerate}
Thus the separate Kuranishi structures and perturbations for $\frak p$ of \cite[Proposition 16.3]{AFOOO} are not needed in our setting.

\subsection{Decorated ribbon trees with bulk data and output}
\label{subsec;18trees}

\begin{defn}\label{defn18tree}
A {\it decorated ribbon tree with bulk data and output}\index{decorated ribbon tree!with bulk data and output}\glsadd{syG8gammaout} is a triple $\Gamma^{\rm out} = (\Gamma,\iota,v_{\rm out})$ where $(\Gamma,\iota)$ is as in Definition \ref{defn17tree} except that
$\iota$ is defined on $\{0,1,\dots,\ell\}$, and $v_{\rm out} = \iota(0)$ is called the {\it output vertex}\index{output vertex}\glsadd{syV1vout}. We do not specify a root: all the exterior vertices $v^{\rm ext}_0,\dots,v^{\rm ext}_k$
(enumerated in the counter-clockwise cyclic order) are inputs. We orient the edges toward $v_{\rm out}$.
The stability condition is that $\beta(v) \ne 0$ or $k(v) + 1 + 2\ell(v) \ge 3$, where $\ell(v) = \#\iota^{-1}(v)$ counts also $z^+_0$ for $v = v_{\rm out}$.
\end{defn}

\begin{defn}\label{defn18MGamma}
Let $\Gamma^{\rm out}$ be as above, $\vec a = (a_0,\dots,a_k)$ a choice of basis elements $P_{a_i}$ at the exterior edges of d-type, $\vec b = (b_1,\dots,b_{\ell})$ a bulk input, and $c$ an index of the basis of $H(X)$.
We define $\mathcal M(\Gamma^{\rm out};\vec a;\vec b;c)$ as the fiber product of Definition \ref{defn17MGamma}, where all the exterior edges of d-type carry the input cycles $P_{a_i}$, the interior marked points $z^+_1,\dots,z^+_{\ell}$ carry $Q_{b_j}$,
and $z^+_0$ carries the basis cycle $Q_c$. All the vertices carry the Kuranishi structures and the multisections of Subsection \ref{subsec;17q} (Subsection \ref{subsec;18moduli}).
\end{defn}

Since $\tau_*G = G$ and $\tau_*\Pi = \Pi$ (Subsection \ref{subsec;12cyclic}), the orientation of the edges does not affect the fiber products, and by (a) above the Kuranishi structures and the perturbations at each vertex do not depend
on which of its boundary marked points is regarded as the $0$-th one. Hence $\mathcal M(\Gamma^{\rm out};\vec a;\vec b;c)$ is the space of Definition \ref{defn17MGamma} for the decorated ribbon tree with bulk data with the root at
$v^{\rm ext}_0$, the cycle $P_{a_0}$ (instead of $P^{a_0}$) at the root, and the bulk inputs $Q_c,Q_{b_1},\dots,Q_{b_{\ell}}$; that is, it is a space used for the cyclic form of $\frak q$ (Subsection \ref{subsec;12cyclic}).
We write $\mathcal M^{\frak p}(k,\ell,\beta;\vec a;\vec b;c)$ for the formal sum over $\Gamma^{\rm out}$ with $k+1$ exterior vertices, $1+\ell$ interior marked points and $\sum_v\beta(v) = \beta$.
\par
The faces (B1), (B2) of these spaces are described as in Subsection \ref{subsec;17q}: cutting $\Gamma^{\rm out}$ at an interior edge carrying $\Pi$, we obtain the tree containing $v_{\rm out}$ and a decorated ribbon tree with bulk data, so that (B1) is
\begin{equation}\label{form18B1}
\mathcal M^{\frak p}(k_1,\ell_1,\beta_1;\vec a_1;\vec b_1;c) \times \mathcal M(k_2,\ell_2,\beta_2;\vec a_2;\vec b_2),
\end{equation}
where $\vec a_2$ is a cyclically consecutive part of $\vec a$ (which may contain $a_0$), $\vec a_1$ is obtained from $\vec a$ by replacing it by the basis element at the cut edge, and $(\vec b_1,\vec b_2)$ is a shuffle decomposition of $\vec b$; (B2) is similar.

\subsection{The definition of $\frak p$}
\label{subsec;18p}

For $g \in H(X;\Q)$ let $\widehat{\frak q}^{\frak b}(g)$ be the Hochschild cochain
$$
\widehat{\frak q}^{\frak b}(g)(x_1,\dots,x_k) = \sum_{\ell}\frac{1}{\ell!}\,\frak q_{1+\ell,k}(g,\frak b,\dots,\frak b;x_1,\dots,x_k)
$$
of $\frak m^{\frak b}$ (Subsection \ref{subsec;17Linfty}). For $g = Q_d$ it is the derivative $\partial\frak m^{\frak b}/\partial r_d$ of the bulk deformation form $\frak m^{\frak b}$ with $\frak b = \sum_d r_dQ_d$.
\par
For $(i,k,\ell)$ with $(i,k,1+\ell) \in I_{n,K,\ell_0+1}$ and $\omega(\beta) = \lambda_i$ we define
\begin{equation}\label{form18pdef}
\aligned
&\frak p_{\ell,k,\beta}(Q_{b_1},\dots,Q_{b_{\ell}};P_{a_0}\otimes P_{a_1}\otimes\dots\otimes P_{a_k}) \\
&= \sum_c(-1)^{\deg Q^c}\langle\frak q_{1+\ell,k,\beta}(Q^c,Q_{b_1},\dots,Q_{b_{\ell}};P_{a_1},\dots,P_{a_k}),P_{a_0}\rangle\, Q_c \\
&= \pm\sum_{c,d}g^{cd}\,[\mathcal M^{\frak p}(k,\ell,\beta;\vec a;\vec b;d)]\,Q_c \in H(X;\Q),
\endaligned
\end{equation}
where $\frak q$ is extended linearly to $Q^c = \sum_dg^{cd}Q_d$, and the second equality is the description of the cyclic form of $\frak q$ in Subsection \ref{subsec;18trees}. (For the switching components the inputs are the corresponding points.)
In the bulk deformation form,
\begin{equation}\label{form18bulk}
\aligned
&\frak p^{\frak b}(x_0\otimes x_1\otimes\dots\otimes x_k) \\
&= \sum_c(-1)^{\deg Q^c}\langle\widehat{\frak q}^{\frak b}(Q^c)(x_1,\dots,x_k),x_0\rangle\, Q_c \in H(X;\Q)\otimes R^{\rm sup}_{\ell_0}\widehat\otimes\Lambda^{\Q}_0.
\endaligned
\end{equation}
By (a), $\frak p_{\ell,k}$ is invariant under the cyclic permutations of the boundary inputs (with the Koszul signs), and it is symmetric in the bulk inputs. All the counts are rational.
The classical part $\frak p_{0,0,0}$ is given by $\frak q_{1,0,0}$ (Subsection \ref{subsec;18classical}).

\subsection{The $L_{\infty}$ module property}
\label{subsec;18module}

For a Hochschild cochain $\varphi$ of $C = H(R;\Q)$, let $\delta_{H,\varphi}$ be its action on the Hochschild chains (the Lie derivative):
$$
\aligned
\delta_{H,\varphi}(x_0\otimes\dots\otimes x_k) = &\sum(-1)^{*_1}\, x_0\otimes\dots\otimes\varphi(x_{i+1},\dots,x_j)\otimes\dots\otimes x_k \\
&+ \sum(-1)^{*_2}\,\varphi(x_{j+1},\dots,x_k,x_0,x_1,\dots,x_i)\otimes x_{i+1}\otimes\dots\otimes x_j,\\
*_1 = &\,(\deg' x_0 + \dots + \deg' x_i)\deg\varphi,\\
*_2 = &\,(\deg' x_0 + \dots + \deg' x_j)(\deg' x_{j+1} + \dots + \deg' x_k),
\endaligned
$$
where the first sum is over the blocks not containing $x_0$ and the second over the cyclically consecutive blocks containing $x_0$. For $\varphi = \frak m^{\frak b}$ this is the Hochschild boundary $\delta^{\frak b}_H = \delta_{H,\frak m^{\frak b}}$ of the bulk deformed structure.

\begin{prop}\label{prop18module}
For $(i,k,\ell)$ with $(i,k,1+\ell) \in I_{n,K,\ell_0+1}$ we have, for the coefficient of $T^{\lambda_i}$ with $k+1$ boundary inputs and $\ell$ interior inputs,
\begin{equation}\label{form18module}
\sum_{c_1}(-1)^{\deg'{\bf y}^{2;1}_{c_1}}\,\frak p\big({\bf y}^{2;1}_{c_1};\, \delta_{H,\frak q({\bf y}^{2;2}_{c_1})}({\bf x})\big) = 0,
\end{equation}
where ${\bf x} \in CH_k(H(R;\Q))$, ${\bf y} \in E_{\ell}(H(X;\Q)[2])$, and $\frak q({\bf y}^{2;2}_{c_1})$ is the Hochschild cochain ${\bf x}' \mapsto \frak q({\bf y}^{2;2}_{c_1};{\bf x}')$ (including the case ${\bf y}^{2;2}_{c_1} = 1$,
for which it is $\frak m$). Equivalently, $\frak p^{\frak b}\circ\delta^{\frak b}_H = 0$.
\end{prop}
\begin{proof}
The equivalence of (\ref{form18module}) and $\frak p^{\frak b}\circ\delta^{\frak b}_H = 0$ is the same computation as Lemma \ref{lem17bulk}. We prove $\frak p^{\frak b}\circ\delta^{\frak b}_H = 0$ from the relations of $\frak q$.
For a Hochschild cochain $\varphi$ put $Z_{\varphi}(x_0\otimes\dots\otimes x_k) = \langle\varphi(x_1,\dots,x_k),x_0\rangle$. If $\frak m^{\frak b}$ is cyclic and $\varphi$ is cyclic (that is, $Z_{\varphi}$ is invariant under the cyclic permutations), then
\begin{equation}\label{form18Zphi}
Z_{\varphi}\circ\delta^{\frak b}_H = \pm Z_{[\frak m^{\frak b},\varphi]},
\end{equation}
where $[\cdot,\cdot]$ is the Gerstenhaber bracket (compare \cite[Lemma 4.20]{AFOOO}): the terms of $\delta^{\frak b}_H$ in which $\frak m^{\frak b}$ is applied to a block not containing $x_0$ give the terms $\varphi\circ\frak m^{\frak b}$, and those in which it is applied 
to a block containing $x_0$ become, by the cyclic symmetry of $\frak m^{\frak b}$ and of $\varphi$, the terms $\frak m^{\frak b}\circ\varphi$.
This computation uses only the cyclic symmetry, and applies also to the terms involving the curvature $\frak m^{\frak b}_0$ and the component $\varphi_0$, which are the operations with no input. 
(In \cite[Section 4]{AFOOO} all the objects are assumed to be weakly unobstructed; this is not needed for (\ref{form18Zphi}).)
\par
Now $\frak m^{\frak b}$ is cyclic, and $\widehat{\frak q}^{\frak b}(g)$ is cyclic by (a) of Subsection \ref{subsec;18moduli}. Moreover $[\frak m^{\frak b},\widehat{\frak q}^{\frak b}(g)] = 0$: this is the derivative of the $A_{\infty}$ relation 
$[\frak m^{\frak b},\frak m^{\frak b}] = 0$ of the bulk deformation form in the direction of $g$, that is, the relation (\ref{qmaineq}) of $\frak q$ with one distinguished interior input $g$ (Lemma \ref{lem17bulk}).
Hence, by (\ref{form18bulk}) and (\ref{form18Zphi}), $\frak p^{\frak b}\circ\delta^{\frak b}_H = \sum_c(-1)^{\deg Q^c}Z_{\widehat{\frak q}^{\frak b}(Q^c)}\circ\delta^{\frak b}_H\, Q_c = 0$.
For the $A_{n,K,\ell_0}$ versions the same argument applies to the truncated complexes, by Lemma \ref{lem138}.
\end{proof}

By \cite[Section 7.4.3]{fooo092} and \cite[Proposition 16.23]{AFOOO}, (\ref{form18module}) says that $\frak p$ is an $L_{\infty}$ module homomorphism over the $L_{\infty}$ homomorphism $\frak q$
(Theorem \ref{themp} (1)): the Hochschild chain complex is an $L_{\infty}$ module over the Hochschild cochain complex by the Lie derivative $\varphi \mapsto \delta_{H,\varphi}$, hence, via $\widehat{\frak q}^o$,
an $L_{\infty}$ module over $H(X;\Q)[1]$, and $H(X;\Q)$ is the trivial module. In the $A_{n,K,\ell_0}$ version the relation holds for the components in the range above, where the Hochschild chain complex is
replaced by its truncation $CH^{n,K}_*$\glsadd{syC1chnk} (\cite[(16.16), (16.17)]{AFOOO}), consisting of the chains whose components $(\lambda_i,k)$ satisfy $(i,k+1) \in I_{n,K}$, with the boundary operator $\delta^{n,K}_H$
obtained by discarding the components outside this range; $\delta^{n,K}_H\circ\delta^{n,K}_H = 0$ by Lemma \ref{lem138}.

\subsection{Independence of the choices}
\label{subsec;18indep}

Since $\frak p$ is an $L_{\infty}$ module homomorphism, its independence of the choices has to be stated as a homotopy of $L_{\infty}$ module homomorphisms. We use the bulk deformation form.

\begin{defn}\label{defn18Linftyhomotopy}
Let $\frak q$ be the $A_{n,K,\ell_0}$ version of the closed-open map and $\frak m^{\frak b}$ the corresponding bulk-deformed $A_{n,K,\ell_0}$ structure.
\begin{enumerate}
\item By an {\it $L_{\infty}$ module homomorphism over $\frak q$}\index{L_infty module@$L_{\infty}$ module homomorphism} (in the $A_{n,K,\ell_0}$ version) we mean a family of operations $\frak p_{\ell,k} : E_{\ell}(H(X;\Q)[2])\otimes CH_k \to H(X;\Q)$ 
satisfying (\ref{form18module}). Equivalently (by the same computation as Lemma \ref{lem17bulk}), $\frak p^{\frak b} = \sum_{\ell}\frac{1}{\ell!}\frak p_{\ell,\cdot}(\frak b^{\otimes\ell};\cdot)$ is an $R^{\rm sup}_{\ell_0}$-linear chain map
$(CH^{n,K}_*(\frak m^{\frak b}),\delta^{\frak b}_H) \to H(X;\Q)\otimes R^{\rm sup}_{\ell_0}$. Conversely every $R^{\rm sup}_{\ell_0}$-linear map $CH^{n,K}_*\otimes R^{\rm sup}_{\ell_0} \to H(X;\Q)\otimes R^{\rm sup}_{\ell_0}$ is of this form for unique
operations $\frak p_{\ell,k}$ (symmetric in the bulk inputs), since $\frak b = \sum_br_bQ_b$ is universal.
\item Two $L_{\infty}$ module homomorphisms $\frak p$, $\frak p'$ over $\frak q$ are {\it homotopic}\index{homotopy!between $L_{\infty}$ module homomorphisms} if there exist operations $\frak h_{\ell,k} : E_{\ell}(H(X;\Q)[2])\otimes CH_k \to H(X;\Q)$ such that
\begin{equation}\label{form18Linftyhomotopy}
\frak p'({\bf y};{\bf x}) - \frak p({\bf y};{\bf x}) = \sum_{c_1}\pm\,\frak h\big({\bf y}^{2;1}_{c_1};\,\delta_{H,\frak q({\bf y}^{2;2}_{c_1})}({\bf x})\big)
\end{equation}
(with the same conventions as in (\ref{form18module})). Equivalently, $\frak p'^{\frak b} - \frak p^{\frak b} = \frak h^{\frak b}\circ\delta^{\frak b}_H$ for the $R^{\rm sup}_{\ell_0}$-linear map $\frak h^{\frak b} = \sum_{\ell}\frac{1}{\ell!}\frak h_{\ell,\cdot}(\frak b^{\otimes\ell};\cdot)$.
\item If $\Phi^{\frak b} : \frak m^{\frak b}_0 \to \frak m^{\frak b}_1$ is a unipotent $R^{\rm sup}_{\ell_0}$-linear $A_{n,K,\ell_0}$ isomorphism and $\frak p_1$ is an $L_{\infty}$ module homomorphism over $\frak q_1$, then $\frak p^{\frak b}_1\circ\Phi^{\frak b}_*$ is an
$R^{\rm sup}_{\ell_0}$-linear chain map from $CH^{n,K}_*(\frak m^{\frak b}_0)$, hence, by (1), an $L_{\infty}$ module homomorphism over $\frak q_0$, which we denote by $\Phi^*\frak p_1$.
\end{enumerate}
\end{defn}

\begin{thm}\label{thm18indep}
Let $\frak p_0$, $\frak p_1$ be the $A_{n,K,\ell_0}$ versions of $\frak p$ obtained from two choices of the Kuranishi structures and the multisections of Subsection \ref{subsec;17q}, with the same $P_a$, $Q_b$ and $G$, 
and let $\Phi^{\frak b} : \frak m^{\frak b}_0 \to \frak m^{\frak b}_1$ be the unipotent $R^{\rm sup}_{\ell_0}$-linear isomorphism of Theorem \ref{thm17indep}. Then $\Phi^*\frak p_1$ and $\frak p_0$ are homotopic as $L_{\infty}$ module homomorphisms over $\frak q_0$, 
by a homotopy defined over $\Q$.
The same holds when we compare, for $(n,K,\ell_0) \le (n',K',\ell'_0)$, the restriction of the version for $(n',K',\ell'_0)$ with that for $(n,K,\ell_0)$.
\end{thm}
\begin{proof}
By Theorem \ref{thm17Lpi} (1), there is a cyclic $R^{\rm sup}_{\ell_0+1}$-linear pseudo-isotopy $(\frak m^{\frak b,t},\frak c^{\frak b,t})$ from $\frak m^{\frak b}_0$ to $\frak m^{\frak b}_1$, polynomial in $t$ and defined over $\Q$, whose associated isomorphism is $\Phi^{\frak b}$. 
Let $\frak p^{\frak b,t}$ be defined by (\ref{form18bulk}) from $\frak m^{\frak b,t}$, and let $\frak H^t$ be defined by the same formula with $\widehat{\frak q}^{\frak b}(Q^c)$ replaced by the derivative $\widehat{\frak c}^{\frak b,t}(Q^c)$ of $\frak c^{\frak b,t}$ 
in the direction $Q^c$ (which is cyclic, since the pseudo-isotopy is cyclic). Differentiating the equation $\frac{d}{dt}\frak m^{\frak b,t} = [\frak c^{\frak b,t},\frak m^{\frak b,t}]$ of Definition \ref{defn1310} (5) in the direction $Q^c$ and using (\ref{form18Zphi}), we obtain
$$
\frac{d}{dt}\frak p^{\frak b,t} = \pm\,\frak H^t\circ\delta^{\frak b,t}_H \pm \frak p^{\frak b,t}\circ \delta_{H,\frak c^{\frak b,t}}.
$$
Let $\Phi^t_*$ be the chain maps of the Hochschild chains induced by the functors $\Phi^t$ of Theorem \ref{thm1313} associated with the pseudo-isotopy. They satisfy $\frac{d}{dt}\Phi^t_* = \pm \delta_{H,\frak c^{\frak b,t}}\circ\Phi^t_*$ and $\Phi^1_* = \Phi^{\frak b}_*$. 
Indeed, the map $\Phi \mapsto \Phi_*$ is compatible with the compositions (the Hochschild chain complex is covariant; compare \cite[Section 16.2]{AFOOO}), and for a coderivation $\frak c$ the derivative of $\exp(\epsilon\widehat{\frak c})_*$ at $\epsilon = 0$ is $\delta_{H,\frak c}$; 
hence the formula follows from $\frac{d}{dt}\widehat{\Phi}^t = \widehat{\frak c}^t\circ\widehat{\Phi}^t$ (Theorem \ref{thm1313} (2)). Then 
$\frac{d}{dt}(\frak p^{\frak b,t}\circ\Phi^t_*) = \pm\,\frak H^t\circ\Phi^t_*\circ\delta^{\frak b}_H$, and integrating over $[0,1]$ we obtain $\frak p^{\frak b}_1\circ\Phi^{\frak b}_* - \frak p^{\frak b}_0 = \frak h^{\frak b}\circ\delta^{\frak b}_H$ with 
$\frak h^{\frak b} = \pm\int_0^1\frak H^t\circ\Phi^t_*\,dt$, which is $R^{\rm sup}_{\ell_0}$-linear and defined over $\Q$ (the integrals of polynomials in $t$). By Definition \ref{defn18Linftyhomotopy} (1), (2), this is a homotopy of $L_{\infty}$ module homomorphisms.
The second statement follows in the same way from Theorem \ref{thm17Lpi} (2).
\end{proof}

\subsection{The homotopy inductive limit}
\label{subsec;18limit}

Let $\frak m^{\frak b,(\infty)}$ and the $L_{\infty}$ homomorphism $\widehat{\frak q}^o$ be as in Subsection \ref{subsec;17limit}. We define
$$
\frak p^{\frak b,(\infty)}(x_0\otimes\dots\otimes x_k) = \sum_c(-1)^{\deg Q^c}\langle\widehat{\frak q}^{\frak b,(\infty)}(Q^c)(x_1,\dots,x_k),x_0\rangle\, Q_c,
$$
that is, by (\ref{form18bulk}) with $\frak m^{\frak b,(\infty)}$ in place of $\frak m^{\frak b}$. By the proof of Proposition \ref{prop18module}, which uses only the cyclic symmetry of $\frak m^{\frak b,(\infty)}$ and the relations of $\widehat{\frak q}^o$, 
$\frak p^{\frak b,(\infty)}$ is an $\widehat R^{\rm sup}$-linear chain map $CH_*(\frak m^{\frak b,(\infty)}) \to H(X;\Q)\otimes\widehat R^{\rm sup}\widehat\otimes\Lambda^{\Q}_0$ defined over $\Q$ (this is the first statement of Theorem \ref{themp}).
Thus no separate homotopy inductive limit is needed for $\frak p$. By Definition \ref{defn18Linftyhomotopy} (1), $\frak p^{\frak b,(\infty)}$ corresponds to operations
$$
\frak p_{\ell,k} : E_{\ell}(H(X;\Q)[2])\otimes CH_k(H(R;\Lambda^{\Q}_0)) \to H(X;\Lambda^{\Q}_0)
$$
which satisfy (\ref{form18module}) for all $(k,\ell)$, that is, the $L_{\infty}$ module homomorphism property over $\frak q$ (Theorem \ref{themp} (1)).
By Theorem \ref{thm17Lpi} (2) and the proof of Theorem \ref{thm18indep}, its truncation is homotopic, as an $L_{\infty}$ module homomorphism, to the $A_{n_a,K_a,\ell_a}$ version $\frak p^{\frak b,(a)}\circ(\Psi^{\frak b,(a)})_*$ for each $a$.
By Theorem \ref{thm17Lpi} (3), different choices give homotopic $\frak p^{\frak b,(\infty)}$.
\par
When $\frak p$ is modified (Subsection \ref{subsec;18unit}) we shall use the following algebraic lemma. Let $C_a = CH^{n_a,K_a}_*(\frak m^{\frak b,(\infty)})$ be the truncated Hochschild chain complex of $\frak m^{\frak b,(\infty)}$ with coefficients in $R^{\rm sup}_{\ell_a}$, 
and $\pi_a : C_{a+1} \to C_a$ the projection, which is a surjective chain map. Let $V_a = H(X;\Q)\otimes R^{\rm sup}_{\ell_a}\otimes\Lambda^{\Q}_0/T^{\lambda_{K_a}+}$ with the zero differential, and $r_a : V_{a+1} \to V_a$ the projection.
Let $\frak p_a : C_a \to V_a$ be $R^{\rm sup}_{\ell_a}$-linear chain maps such that $\frak p_a\circ\pi_a$ and $r_a\circ\frak p_{a+1}$ are homotopic as $L_{\infty}$ module homomorphisms, that is, by an $R^{\rm sup}_{\ell_{a+1}}$-linear homotopy.

\begin{lem}\label{lem18limit}
In this situation there exist $R^{\rm sup}_{\ell_a}$-linear chain maps $\frak p'_a : C_a \to V_a$, defined over $\Q$ if the $\frak p_a$ and the homotopies are, such that $\frak p'_a$ is homotopic to $\frak p_a$ as an $L_{\infty}$ module homomorphism 
(by an $R^{\rm sup}_{\ell_a}$-linear homotopy) and $\frak p'_a\circ\pi_a = r_a\circ\frak p'_{a+1}$ for all $a$.
\end{lem}
\begin{proof}
We put $\frak p'_1 = \frak p_1$ and construct $\frak p'_{a+1}$ inductively. Suppose $\frak p'_a$ is constructed and homotopic to $\frak p_a$. Then $\frak p'_a\circ\pi_a$ is homotopic to
$\frak p_a\circ\pi_a$, hence to $r_a\circ\frak p_{a+1}$: there exists an $R^{\rm sup}_{\ell_{a+1}}$-linear map $L : C_{a+1} \to V_a$ with $\frak p'_a\circ\pi_a - r_a\circ\frak p_{a+1} = L\circ\delta_H$ (the differential of $V_a$ is zero).
The module $C_{a+1}$ is free over $R^{\rm sup}_{\ell_{a+1}}\otimes\Lambda^{\Q}_0/T^{\lambda_{K_{a+1}}+}$, with the basis given by the Hochschild chains of the basis elements of $H(R;\Q)$ (in the relevant range of lengths), and $r_a$ is a
surjective $R^{\rm sup}_{\ell_{a+1}}\otimes\Lambda^{\Q}_0$-linear map. We choose, for each basis element $w$, a lift $\widetilde L(w) \in V_{a+1}$ of $L(w)$ with the same energy and degree, and extend $\widetilde L$ linearly. Then
$\widetilde L : C_{a+1} \to V_{a+1}$ is $R^{\rm sup}_{\ell_{a+1}}$-linear and $r_a\circ\widetilde L = L$. We put $\frak p'_{a+1} = \frak p_{a+1} + \widetilde L\circ\delta_H$. It is an $R^{\rm sup}_{\ell_{a+1}}$-linear chain map homotopic to $\frak p_{a+1}$ as an $L_{\infty}$ module homomorphism,
and $r_a\circ\frak p'_{a+1} = r_a\circ\frak p_{a+1} + L\circ\delta_H = \frak p'_a\circ\pi_a$.
\end{proof}

\subsection{The classical part}
\label{subsec;18classical}

Theorem \ref{themp} (3) follows from the classical part of $\frak q$. By (\ref{form18pdef}), the component of $\frak p$ of energy zero with $\ell = 0$ and one boundary input is
$$
\frak p_{0,0,0}(P_a) = \sum_c(-1)^{\deg Q^c}\langle\frak q_{1,0,0}(Q^c),P_a\rangle\, Q_c.
$$
By Subsection \ref{subsec;17q}, $\frak q_{1,0,0}(Q^c)$ is the restriction to $\tilde L$ of the Poincar\'e dual of $Q^c$ (the space $\mathcal M_{1,1}(0)$ of constant disks is identified with $\tilde L$ and has no obstruction). 
Hence $\langle\frak q_{1,0,0}(Q^c),P_a\rangle = \pm\,(i_{L*}(P_a)\cdot Q^c)$, and $\frak p_{0,0,0}(P_a) = \pm\sum_c(i_{L*}(P_a)\cdot Q^c)\,Q_c = \pm\,i_{L*}(P_a)$, since $\{Q^c\}$ is the left dual basis of $\{Q_c\}$. 
The other contributions have positive energy. After the deformation by the bounding cochains, the degree one parts of $b$ modulo $\Lambda_+$
enter only through the holonomies $y^{\partial\beta}$, which are trivial for $\beta = 0$. Under the assumption of Theorem \ref{themp} (3), the other parts of $b$ have positive energy. This proves (3).
\par
For general $b$ and $x = {\bf e}_{(L,b)}$, the terms $\frak p({\bf e}\otimes b^{\otimes m})$ with $m \ge 1$ in (\ref{form18pb}) vanish: by the cyclic symmetry (Theorem \ref{themp} (5)) we may move ${\bf e}$ to a position 
different from $0$, and then the term vanishes by the unitality (Theorem \ref{themp} (4)). Hence $\frak p^b({\bf e}_{(L,b)}) = \frak p({\bf e}) \equiv i_{L*}[\tilde L] \mod \Lambda_+$ for any $b$. 
This is the case used in Remark \ref{rem18weakbc}.

\begin{rem}\label{rem18classical}
We explain why we assume in Theorem \ref{themp} (3) that the components of $b$ of degree at least $3$ have positive energy, while in the definition of the objects (Section \ref{sec;defformain}) and in \cite[Definition 7.14]{AFOOO} 
they may have energy zero. Let $c$ be the part of $b$ of energy zero and degree at least $3$. Then $\frak p^b(x)$ contains the terms $\frak p_{\beta = 0}(x\otimes c^{\otimes m})$, $m \ge 1$, of energy zero. 
In the de Rham model of \cite{AFOOO} these terms vanish (\cite[Theorem 16.1 (1)]{AFOOO}): the moduli space of constant disks with an interior marked point and $m+1 \ge 2$ boundary marked points has positive dimensional fibers over $\tilde L$, 
and the perturbations are compatible with the forgetful maps. In our construction the operations are sums over trees with the chains $G$ at the interior edges. The trees in which the interior marked point lies on a vertex 
$\mathcal M_{1,1}(0)$ without boundary inputs, joined by an edge carrying $G$ to a tree of constant disks without interior marked points, are not removed by this argument, and their contributions are of the type of 
Massey products of $\tilde L$. If the perturbations of the spaces of constant disks are chosen compatible with the forgetful maps and invariant under the reflection of the disks (so that the trivalent vertices of energy zero are 
graded commutative at the chain level), the sum over the positions of $c$ is a sum over shuffles, and one expects these terms to vanish, as for the $C_{\infty}$ structures obtained by homological perturbation. 
In the immersed case, however, $c$ may have components on the switching components, to which the constant polygons at the self-intersection points contribute, and these are not graded commutative. 
We do not pursue this. For $x = {\bf e}_{(L,b)}$, the only case used in this paper, the statement holds for general $b$, as shown above.
\end{rem}

\subsection{The module property}
\label{subsec;18modprop}

We prove Theorem \ref{themp} (2): for a Hochschild cycle ${\bf x}$ and $z \in H(X;\Q)$,
\begin{equation}\label{form18modprop}
[\frak p(\frak q(z)\cap{\bf x})] = \pm\, z\cup^{\frak b}[\frak p({\bf x})],
\end{equation}
where $\cap$ is the cap product of the Hochschild cohomology on the Hochschild homology (\cite[(4.61), (4.62)]{AFOOO}) and $\cup^{\frak b}$ is the deformed quantum product. 
The proof is the same as that of \cite[Theorem 25.1]{AFOOO}: it follows from the duality (Subsection \ref{subsec;18duality}) and the ring homomorphism property of $\frak q$ (Theorem \ref{theorem12} (2), Subsection \ref{subsec;17ring}).
Indeed, for $w \in H(X;\Q)$ we have, on the (co)homology,
$$
\aligned
\langle w,\frak p(\frak q(z)\cap{\bf x})\rangle_{{\rm PD}_X} &= \pm\langle\widehat{\frak q}^{\frak b}(w),\frak q(z)\cap{\bf x}\rangle = \pm\langle\widehat{\frak q}^{\frak b}(w)\cup\widehat{\frak q}^{\frak b}(z),{\bf x}\rangle \\
&= \pm\langle\widehat{\frak q}^{\frak b}(w\cup^{\frak b}z),{\bf x}\rangle = \pm\langle w\cup^{\frak b}z,\frak p({\bf x})\rangle_{{\rm PD}_X} \\
&= \pm\langle w,z\cup^{\frak b}\frak p({\bf x})\rangle_{{\rm PD}_X},
\endaligned
$$
where we use the duality (\ref{form18duality}) in the first and the fourth equalities, the compatibility of the cap product with the cup product with respect to the pairing $\langle\cdot,\cdot\rangle$ of \cite[Lemma 4.20]{AFOOO} 
(which holds at the chain level by the cyclic symmetry of $\frak m^{\frak b}$, as in the second equality of \cite[(25.3)]{AFOOO}) in the second, the ring homomorphism property in the third, and the Frobenius property of the deformed quantum product in the last.
Since the Poincar\'e duality pairing is nondegenerate, (\ref{form18modprop}) follows (with the sign determined as in \cite[Theorem 25.1]{AFOOO}).

\subsection{Duality between $\frak p$ and $\frak q$}
\label{subsec;18duality}

We prove Theorem \ref{themp} (7), the duality
\begin{equation}\label{form18duality}
\langle\widehat{\frak q}^{\frak b}(g),{\bf h}\rangle = (-1)^{\deg g}\langle g,\frak p^{\frak b}({\bf h})\rangle_{{\rm PD}_X}.
\end{equation}
Here the left hand side is the pairing $\langle T,h_0\otimes h\rangle = (-1)^{\deg'h_0\deg'h}\langle T(h),h_0\rangle$ of \cite[(4.47)]{AFOOO}, which descends to the (co)homology since $\frak m^{\frak b}$ is cyclic.
By (\ref{form18bulk}), $\langle Q^e,\frak p^{\frak b}({\bf h})\rangle_{{\rm PD}_X} = \sum_c(-1)^{\deg Q^c}\langle\widehat{\frak q}^{\frak b}(Q^c),{\bf h}\rangle\langle Q^e,Q_c\rangle_{{\rm PD}_X} = \pm\langle\widehat{\frak q}^{\frak b}(Q^e),{\bf h}\rangle$, 
since $\{Q^c\}$ is the left dual basis of $\{Q_c\}$. Since $\{Q^e\}$ is a basis, (\ref{form18duality}) holds for all $g$, already at the chain level (the sign in (\ref{form18pdef}) is chosen so that the signs agree).
\par
In \cite{AFOOO} the two sides of (\ref{form18duality}) are computed with different Kuranishi structures and perturbations, and one needs the interpolation of \cite[Lemmas 17.4 and 17.5]{AFOOO} and \cite[Lemma 17.6]{AFOOO} 
(the passage from the de Rham model to the canonical model). In our construction both sides are given by the counts of the same spaces with the same perturbations (Subsection \ref{subsec;18trees}), combined by the same rational matrix, and (\ref{form18duality}) is a tautology.

\subsection{Cyclic symmetry}
\label{subsec;18cyclic}

We prove Theorem \ref{themp} (5). Let $t$ be the cyclic permutation of the Hochschild chains, $t(x_0\otimes\dots\otimes x_k) = \pm\,x_k\otimes x_0\otimes\dots\otimes x_{k-1}$, with the sign of Theorem \ref{themp} (5),
and let $C^{\lambda}_* = CH_*/(1-t)$ be the Connes complex (\cite[Section 2.1]{Loday}). 
(The identity $\delta_H(1-t) = (1-t)\delta'_H$ of \cite[Section 2.1]{Loday}, which shows that $\delta_H$ descends to $C^{\lambda}_*$, holds also for curved filtered $A_{\infty}$ structures, 
the curvature $\frak m_0$ being treated as the operation with no input.) Theorem \ref{themp} (5) says that $\frak p$ factors through $C^{\lambda}_*$.
By (\ref{form18bulk}), $\frak p^{\frak b}({\bf x}) = \sum_c(-1)^{\deg Q^c}Z_{\widehat{\frak q}^{\frak b}(Q^c)}({\bf x})\,Q_c$, and $Z_{\varphi}$ is invariant under $t$ when $\varphi$ is cyclic. 
The cochains $\widehat{\frak q}^{\frak b}(Q^c)$ are cyclic: for the $A_{n,K,\ell_0}$ versions by (a) of Subsection \ref{subsec;18moduli}, and for $\frak p^{\frak b,(\infty)}$ since $\frak m^{\frak b,(\infty)}$ is cyclic (Subsection \ref{subsec;17limit}), 
$\widehat{\frak q}^{\frak b,(\infty)}(Q^c)$ being its derivative in the direction $Q^c$. Hence $\frak p^{\frak b}$ factors through $C^{\lambda}_*$, which proves Theorem \ref{themp} (5) (before the modification of Subsection \ref{subsec;18unit}).

\subsection{Unitality}
\label{subsec;18unit}

We next prove Theorem \ref{themp} (4), keeping the cyclic symmetry. Since $\frak p$ is defined from the cyclic forms of $\frak q$ (Subsection \ref{subsec;18p}), its unitality is reduced to that of $\frak q$, 
in the same way as the other properties.

\subsubsection{When $\frak q$ can be made cyclic and strictly unital}
We say that a Hochschild cochain $\varphi$ is {\it normalized} if $\varphi(x_1,\dots,x_k) = 0$ whenever $k \ge 1$ and some $x_i = {\bf e}$. If $\varphi$ is cyclic and normalized, then 
$Z_{\varphi}(x_0\otimes\dots\otimes x_k) = \langle\varphi(x_1,\dots,x_k),x_0\rangle$ vanishes whenever $k \ge 1$ and some $x_i = {\bf e}$ ($0 \le i \le k$): for $i \ge 1$ by the normalization, and for $i = 0$ by the cyclic symmetry.

\begin{prop}\label{prop18unitcyc}
Suppose that the bulk deformation form $\frak m^{\frak b}$ (with all the bulk variables, or at least modulo the square of the ideal $J$ generated by the odd variables) is isomorphic, by a cyclic unipotent $R^{\rm sup}$-linear isomorphism over $\Q$, 
to a cyclic and strictly unital structure. Then the open-closed map $\frak p^{\frak b}$ defined by (\ref{form18bulk}) from the latter structure satisfies Theorem \ref{themp} (4), together with (1), (3), (5) and (7) (the last one at the chain level).
This is the case, for example, if $H^{\rm odd}(X;\Q) = 0$ (Theorem \ref{thm17evenunit}, where $J = 0$), or under the assumptions of Proposition \ref{prop17maslov}.
\end{prop}
\begin{proof}
If $\frak m^{\frak b}$ is cyclic and strictly unital, its derivative $\widehat{\frak q}^{\frak b}(Q^c)$ in the direction $Q^c$ is cyclic and normalized. (For the odd $Q^c$ the derivative involves only the part of $\frak m^{\frak b}$ which is linear in the odd variables, 
that is, $\frak m^{\frak b}$ modulo $J^2$.) Hence, by (\ref{form18bulk}) and the remark above, $\frak p^{\frak b}(x_0\otimes\dots\otimes x_k) = 0$ whenever $k \ge 1$ and some $x_i = {\bf e}$. 
The other properties are proved in Subsections \ref{subsec;18module}--\ref{subsec;18cyclic} for any cyclic structure.
\end{proof}

\subsubsection{The general case}
In general (for example, for the bulk deformations by the classes of odd degree, Subsection \ref{subsec;17unitcyc}) we do not know whether $\frak q$ can be made cyclic and strictly unital over $\Q$. Nevertheless, $\frak p$ can be modified to be 
unital, keeping the cyclic symmetry, as follows. By the cyclic symmetry, Theorem \ref{themp} (5) (Subsection \ref{subsec;18cyclic}), it suffices to show that $\frak p$ can be taken to vanish on the image $D^{\lambda}$ in $C^{\lambda}_*$ of the Hochschild chains
$x_0\otimes\dots\otimes x_k$ with $k \ge 1$ and some $x_i = {\bf e}$. We use $\frak m = \frak m^{\frak b,(\infty)}$ in the strictly unital form (Subsections \ref{subsec;16completion}, \ref{subsec;17unitnoncyc}), and $\frak p$ composed with the 
induced map of the Connes complexes.
\par
If we did not require the cyclic symmetry, this would be immediate: the subcomplex $D \subset CH_*$ of the chains containing ${\bf e}$ in the positions $1,\dots,k$ is acyclic (Subsection \ref{subsec;unitoutline} (3)), 
so $\frak p\vert_D$ is null-homotopic and we can subtract the homotopy, as below. In the cyclic case the subcomplex $D^{\lambda}$ is not acyclic (compare Subsection \ref{subsec;unitoutline} (4)):

\begin{lem}\label{lem18Dlambda}
$D^{\lambda}$ is a subcomplex of $C^{\lambda}_*$, and its homology is spanned by the classes of the cyclic words ${\bf e}_c^{\otimes(2j+1)}$, $j \ge 1$, one for each object $c$.
More precisely, the inclusion of the span of these words induces an isomorphism on the homology.
\end{lem}
\begin{proof}
Since $\frak m$ is strictly unital, the terms of the Hochschild boundary which remove an ${\bf e}$ cancel in pairs, and $D^{\lambda}$ is a subcomplex. The computation of its homology is the dual of the proof of
Lemma \ref{lem;unitnormal} (which was carried out on the chain level): the filtration by the number of the factors different from ${\bf e}$ reduces it to the Connes complex of the subalgebra $\F{\bf e}$,
whose homology is $HC_*(\F)$, spanned by the classes of ${\bf e}^{\otimes(2j+1)}$, $j \ge 0$. (The cyclic words ${\bf e}^{\otimes 2j}$ vanish in $C^{\lambda}_*$, since ${\bf e}$ has odd shifted degree.)
The class with $j = 0$ is the word ${\bf e}$ of length one, which is not in $D^{\lambda}$. The curvature term $\frak m_0 = c\,{\bf e}$ ($c \in \Lambda_+\oplus R^{\rm sup}_+$) maps ${\bf e}^{\otimes(2j+1)}$ to a multiple of
${\bf e}^{\otimes(2j+2)} = 0$ in $C^{\lambda}_*$, so it does not change the conclusion.
\end{proof}

We call
$$
\frak o_j(\frak p;c) = \frak p({\bf e}_c^{\otimes(2j+1)}) \in H(X;\Q)\otimes\widehat R^{\rm sup}\widehat\otimes\Lambda^{\Q}_0, \qquad j \ge 1,
$$
the {\it obstruction to the cyclic unitality}\index{obstruction!to the cyclic unitality of $\frak p$} of $\frak p$.
By (\ref{form18bulk}), before the modification of the strictly unital form, $\frak o_j(\frak p;c)$ is $\sum_d\pm\langle\widehat{\frak q}^{\frak b}(Q^d)({\bf e}_c,\dots,{\bf e}_c),{\bf e}_c\rangle Q_d$, that is, it is given by the obstructions 
$\langle\frak q({\bf y};{\bf e},\dots,{\bf e}),{\bf e}\rangle$ of the cyclic unitality of $\frak q$ (Subsection \ref{subsec;17unitcyc}) with one interior input $Q^d$.

\begin{lem}\label{lem18unitobst}
\begin{enumerate}
\item If $\frak o_j(\frak p;c) = 0$ for all $j \ge 1$ and all $c$, then there exists an $L_{\infty}$ module homomorphism $\frak p'$ over $\frak q$ (that is, an $R^{\rm sup}$-linear chain map, Definition \ref{defn18Linftyhomotopy} (1)), 
which factors through $C^{\lambda}_*$, vanishes on $D^{\lambda}$, and is homotopic to $\frak p$ as an $L_{\infty}$ module homomorphism by a homotopy which factors through $C^{\lambda}_*$ and is defined over $\Q$.
\item $\frak o_j(\frak p;c)$ depends only on the homotopy class of $\frak p$ as an $L_{\infty}$ module homomorphism (by homotopies factoring through $C^{\lambda}_*$).
\item Let $\Psi$ be a unital unipotent filtered $A_{\infty}$ isomorphism between strictly unital structures (it may have a nonzero $0$-th component $\Psi_0$ of positive energy). 
Then the condition that $\frak o_j(\frak p;c) = 0$ for all $j$ is invariant under $\Psi$, that is, it holds for $\frak p$ if and only if it holds for $\frak p\circ\Psi_*$.
\end{enumerate}
\end{lem}
\begin{proof}
(1) The restriction $\frak p\vert_{D^{\lambda}}$ is a chain map to a complex with the zero differential which vanishes on the homology by Lemma \ref{lem18Dlambda}. Hence it vanishes on the cycles of $D^{\lambda}$,
and there is a linear map $h : D^{\lambda} \to H(X)$ with $\frak p\vert_{D^{\lambda}} = h\circ\delta$ (define $h$ on the boundaries by $h(\delta y) = \frak p(y)$, which is well-defined since $\frak p$ vanishes on the cycles, and extend linearly). 
We extend $h$ linearly to $C^{\lambda}_*$ and put $\frak p' = \frak p - h\circ\delta$. Since $\delta(D^{\lambda}) \subseteq D^{\lambda}$, $\frak p'$ vanishes on $D^{\lambda}$. All the steps are linear algebra over $\Q$. 
To obtain an $L_{\infty}$ module homomorphism we need $h$ to be $R^{\rm sup}$-linear: for this we apply the homological perturbation lemma to the filtration by the degree in $r$ and the energy
(the perturbation $\delta^{\frak b}_H - \delta_H$ raises the filtration, and the filtration is finite on each truncation), which gives an $R^{\rm sup}$-linear contraction of $D^{\lambda}$ onto the $R^{\rm sup}$-span of the cycles ${\bf e}_c^{\otimes(2j+1)}$;
since $\frak p$ vanishes on them, $\frak p\vert_{D^{\lambda}} = (\frak p\circ h_0)\circ\delta$ for this contraction $h_0$, and we put $h = \frak p\circ h_0$. Then $\frak p'$ is $R^{\rm sup}$-linear, and by Definition \ref{defn18Linftyhomotopy} (1), (2) it is an 
$L_{\infty}$ module homomorphism homotopic to $\frak p$.
\par
(2) ${\bf e}^{\otimes(2j+1)}$ is a cycle of $C^{\lambda}_*$ (Lemma \ref{lem18Dlambda}), and a homotopy changes $\frak p$ by $h\circ\delta$, which vanishes on the cycles, since the target has the zero differential.
\par
(3) Since $\Psi$ is unital, $\Psi_1({\bf e}) = {\bf e}$ and $\Psi_k(\dots,{\bf e},\dots) = 0$ for $k \ge 2$. Hence $\Psi_*({\bf e}^{\otimes(2j+1)})$ is ${\bf e}^{\otimes(2j+1)}$ plus the terms in which $\Psi_0$ is inserted in some of the gaps 
of the cyclic word. These terms are not tensor products of ${\bf e}$ only, but they have length at least two and contain ${\bf e}$, so that they lie in $D^{\lambda}$, and they have positive energy. 
Since $\Psi_*$ is a chain map and ${\bf e}^{\otimes(2j+1)}$ is a cycle, their sum $\Psi_*({\bf e}^{\otimes(2j+1)}) - {\bf e}^{\otimes(2j+1)}$ is a cycle of $D^{\lambda}$ of positive energy. 
The isomorphism of Lemma \ref{lem18Dlambda} is obtained from the filtration by the energy (and by the number of the factors different from ${\bf e}$), hence respects the energy filtration. 
Therefore this cycle is homologous in $D^{\lambda}$ to a combination of the cycles ${\bf e}^{\otimes(2j'+1)}$ with coefficients of positive energy, that is,
$$
\Psi_*({\bf e}_c^{\otimes(2j+1)}) \equiv {\bf e}_c^{\otimes(2j+1)} + \sum_{j'}a_{jj'}\,{\bf e}_c^{\otimes(2j'+1)}
$$
in the homology of $D^{\lambda}$, where $a_{jj'}$ have positive energy. Since $\frak p$ is a chain map to a complex with the zero differential, it vanishes on the boundaries of $D^{\lambda}$, so only these homology classes matter. (If $\Psi_0 = 0$, then $\Psi_*$ does not increase the length, and only the term ${\bf e}^{\otimes(2j+1)}$ survives, so that all $a_{jj'} = 0$.) 
By (2), $\frak o_j(\frak p\circ\Psi_*;c) = \frak o_j(\frak p;c) + \sum_{j'}a_{jj'}\frak o_{j'}(\frak p;c)$. 
Since the matrix $(\delta_{jj'} + a_{jj'})$ is the identity plus a matrix whose entries have positive energy, it is invertible (by the geometric series, which converges in the $T$-adic topology), $\frak o_j(\frak p\circ\Psi_*;c) = 0$ for all $j$ if and only if $\frak o_j(\frak p;c) = 0$ for all $j$.
\end{proof}

We compare this with the case of $\frak m$ and $\frak q$ (Sections \ref{sec;unit} and \ref{subsec;17unitcyc}). There the strictification is performed inductively, component by component, and at each step the correction 
(an element of the source complex) changes the later components and hence the later obstructions; moreover, when the obstructions to the cyclic pseudo-isotopy do not vanish, the correction at a step is not unique, 
and the later obstructions depend on this choice (nonlinearly, if odd variables are present). For $\frak p$ the target has the zero differential, so that the whole restriction $\frak p\vert_{D^{\lambda}}$ is corrected in one step 
(Lemma \ref{lem18unitobst} (1)), and no choice made at an earlier step enters the obstructions. The source does have a differential, and this is reflected in two facts: the obstructions are the values on the cycles 
${\bf e}^{\otimes(2j+1)}$ which span the homology of $D^{\lambda}$ (Lemma \ref{lem18Dlambda}), and a change of the strictly unital model changes them by a unipotent transformation (Lemma \ref{lem18unitobst} (3)). 
Thus the condition that all the $\frak o_j(\frak p;c)$ vanish is invariant, and the difficulty with the odd variables explained in Subsection \ref{subsec;17unitcyc} does not arise for $\frak p$. 
It remains to show the vanishing of $\frak o_j$, which we do by the comparison with \cite{AFOOO}.

\begin{assump}\label{assump18comp}
For each $(n,K,\ell_0)$, the $A_{n,K,\ell_0}$ version of $\frak p^{\frak b}\otimes\R$, composed with the map induced by the comparison isomorphism of Assumption \ref{assump17comp} (or of
Theorem \ref{thm;comparison} if $\frak b = 0$), is chain homotopic, as a chain map from the truncated Connes complex, to the open-closed map of \cite[Theorem 16.1]{AFOOO} (with the corresponding bulk deformation).
\end{assump}

\begin{rem}\label{rem18comp}
Assumption \ref{assump18comp} is proved in Theorem \ref{thm;comparisonp} (Subsection \ref{subsec;21out}), in the same way as Theorem \ref{thm;comparison}, by adding the output $z^+_0$ to the decorated ribbon trees with currents of Section \ref{sec;comparison}
(with the dual basis of closed forms at the output) and interpolating the multisections of Subsection \ref{subsec;17q} (with the basis cycles $Q_d$ at $z^+_0$) with the CF-perturbations of \cite[Proposition 16.14]{AFOOO}, as in Subsection \ref{subsec;21interp}.
Since $\frak p$ is defined from $\frak q$, Assumption \ref{assump18comp} should also follow from Assumption \ref{assump17comp} and the duality (\ref{form18duality}) for both constructions (\cite[Section 17]{AFOOO}).
\end{rem}

\begin{proof}[Proof of Theorem \ref{themp} (4)]
The open-closed map of \cite{AFOOO} is cyclic and vanishes when ${\bf e}$ is inserted (\cite[Theorem 16.1 (2), (3)]{AFOOO}), hence its obstructions $\frak o_j$ vanish.
By Assumption \ref{assump18comp} and Lemma \ref{lem18unitobst} (2), (3), $\frak o_j(\frak p;c)\otimes\R = 0$, for each $(n,K,\ell_0)$. (The comparison isomorphisms reduce to the identity on ${\bf e}$; if they are not
unital, we first make them unital by the relative strictification of Sections \ref{sec;unit} and \ref{subsec;17unitcyc}, see Proposition \ref{prop21unital}, and then apply Lemma \ref{lem18unitobst} (3).)
Since $\frak o_j(\frak p;c)$ is defined over $\Q$, it vanishes.
Applying Lemma \ref{lem18unitobst} (1) for each $(n,K,\ell_0)$ compatibly with the truncations (by the same inductive argument as in Lemma \ref{lem18limit}, using the linear sections), we obtain $\frak p'$
which is cyclic and vanishes on $D^{\lambda}$, that is, satisfies Theorem \ref{themp} (4) and (5). The modification is a chain homotopy, so the properties (1)--(3) and (7) proved above are preserved on the homology 
(the duality (7) now holds on the (co)homology, not at the chain level).
\end{proof}

\begin{rem}\label{rem18geomunit}
One could also try to prove $\frak o_j = 0$ geometrically, by choosing the perturbations of Subsection \ref{subsec;17q} compatible with the forgetful maps of the boundary marked points 
(compare \cite[Remark 16.4]{AFOOO}). Then the geometric counts with all the boundary inputs ${\bf e}$ vanish, except for the trivalent vertices with $\beta = 0$ and two inputs ${\bf e}$, which contribute the push forward of $G$ 
by a projection, a degenerate chain. However, $\frak o_j$ is the value on the strictly unital model, and the isomorphism to the strictly unital model is not unital, since the geometric structure is 
not strictly unital because of the compositions $G\circ P_a$, $P^a\circ G$, $G\circ G$ (Subsection \ref{subsec;unitoutline} (1)). This is why we use the comparison.
\end{rem}

\subsection{Boundary shrinking anomaly}
\label{subsec;18anomaly}

We finally prove Theorem \ref{themp} (6). This is the only place where we need the moduli spaces of disks without boundary marked points. 
They are not used for $\frak q$, so we have to construct Kuranishi structures and perturbations on them. However, their codimension one boundary consists of the spaces with boundary marked points, 
on which the Kuranishi structures and the perturbations of Subsection \ref{subsec;17q} are already fixed, and of one new face, where the boundary of the disk shrinks to a point (the face $\partial_{S^1}$ below). 
Hence it suffices to extend the Kuranishi structures and the perturbations from the boundary to the interior; the only point which needs care is the face $\partial_{S^1}$ (Lemma \ref{lem18S1kura}).
The phenomenon is the following (\cite[Subsection 3.8.3, Proposition 3.8.27 and Subsection 7.4.1]{fooo092}). Let $\beta$ be a class with $\partial\beta = 0$, so that $\beta$ is the image of a class $\alpha \in H_2(X;\Z)$.
A disk with one interior marked point and no boundary marked point has the automorphism group $S^1$, the rotations. Hence the configuration consisting of a constant disk, with a tree of
spheres attached at its center, is a limit of disks without boundary marked points, and the set of such configurations is of codimension {\it one} (not two), since the automorphism group
of the limit is one dimensional. This gives a new boundary component, which is the fiber product of $\tilde L$ and the moduli space of spheres. It is responsible for the term
$GW_{1,X}(i_*[\tilde L])$ in (\ref{eq1533}).

\subsubsection{The moduli spaces without boundary marked points}

We consider bordered stable maps $(\Sigma,(z^+_0,z^+_1,\dots,z^+_{\ell});u)$, where $\Sigma$ is a genus zero bordered curve with one boundary component and without boundary marked points,
$z^+_0,\dots,z^+_{\ell}$ are mutually distinct interior marked points, and $u : (\Sigma,\partial\Sigma) \to (X,L)$ is pseudo-holomorphic such that $u\vert_{\partial\Sigma}$ lifts to $\tilde L$.
(Since there are no boundary marked points, there is no switching, so the lift is a loop in $\tilde L$.)
Following \cite[Definition 16.6]{AFOOO}, we call it {\it weakly stable}\index{weakly stable} if either its automorphism group is finite, or the identity component of its automorphism group is $S^1$, acting
nontrivially on $\partial\Sigma$. The latter happens if and only if:
\begin{enumerate}
\item[(a)] $\Sigma$ has a unique disk component $D$, and $u\vert_D$ is constant;
\item[(b)] $D$ has exactly one special point, which is either a node at which a tree of spheres $\Sigma_s$ is attached, or the marked point $z^+_0$ (in which case $\ell = 0$ and $u$ is constant).
\end{enumerate}
We call such an object {\it $S^1$-symmetric}\index{S1-symmetric@$S^1$-symmetric} (\cite[Figure 32]{AFOOO}).
Let $\mathcal M_{0,1+\ell}(\beta)$ be the set of isomorphism classes of weakly stable objects of class $\beta$ (\cite[Definition 16.8]{AFOOO}), and let
$\mathcal M_{0,1+\ell}(\beta)^{\circ}$ be its subset of the objects with finite automorphism groups. We exclude the case $(\beta,\ell) = (0,0)$: the space $\mathcal M_{0,1}(0)$ consists of the constant disks with
one interior marked point, all of which are $S^1$-symmetric of the second kind in (b), and we do not use it.
\par
If $(\beta,\ell) \ne (0,0)$, the $S^1$-symmetric objects in $\mathcal M_{0,1+\ell}(\beta)$ are those of the first kind in (b). Their domain is $D\cup_0\Sigma_s$, the marked points $z^+_0,\dots,z^+_{\ell}$ are on $\Sigma_s$,
and $(\Sigma_s,(z^+_0,\dots,z^+_{\ell},z_{\rm nd});u\vert_{\Sigma_s})$ is a stable map of genus zero with the node $z_{\rm nd}$ as an extra marked point, mapped to a point of $L$. Hence (\cite[Lemma 16.7]{AFOOO}, \cite[Proposition 3.8.27]{fooo092})
the set of the $S^1$-symmetric objects is identified with
\begin{equation}\label{form18S1face}
\partial_{S^1}\mathcal M_{0,1+\ell}(\beta) = \coprod_{\alpha \mapsto \beta}\tilde L\,{}_{i_L}\times_{{\rm ev}_{\rm nd}}\mathcal M^{\rm cl}_{\ell+2}(\alpha),
\end{equation}
where the union is over the classes $\alpha \in H_2(X;\Z)$ whose image in $H_2(X,L)$ is $\beta$, and $\mathcal M^{\rm cl}_{\ell+2}(\alpha)$ is the moduli space of genus zero stable maps with the marked points
$z^+_0,z^+_1,\dots,z^+_{\ell},z_{\rm nd}$. (It is stable since $\alpha \ne 0$ or $\ell \ge 1$.)

\begin{lem}\label{lem18S1kura}
The space $\mathcal M_{0,1+\ell}(\beta)$, $(\beta,\ell) \ne (0,0)$, is compact and Hausdorff, and has a Kuranishi structure with boundary with the following properties.
\begin{enumerate}
\item Its codimension one boundary is the union of $\partial_{S^1}\mathcal M_{0,1+\ell}(\beta)$ and of the fiber products along the diagonal (or along the self-intersection points) of $\tilde L$
$$
\mathcal M_{1,1+\ell'}(\beta')\,{}_{{\rm ev}_0}\times_{{\rm ev}_0}\mathcal M_{1,\ell''}(\beta''), \qquad \beta'+\beta'' = \beta,\ \ell'+\ell'' = \ell,
$$
(and their versions with the other components of $\tilde L\times_X\tilde L$), where both factors carry the Kuranishi structures of Subsection \ref{subsec;17cycles} (the first factor, containing $z^+_0$, with $z^+_0$ regarded as an interior marked point as in Subsection \ref{subsec;18moduli}). 
Thus on these faces the Kuranishi structure is the one already fixed, and we extend it to the interior.
\item On $\partial_{S^1}\mathcal M_{0,1+\ell}(\beta)$ the Kuranishi structure is the fiber product (\ref{form18S1face}) of $\tilde L$ and a Kuranishi structure of $\mathcal M^{\rm cl}_{\ell+2}(\alpha)$, which we fix once and for all
(independently of the Lagrangian data), invariant under the permutations of $z^+_1,\dots,z^+_{\ell}$. The fiber product is taken by the construction $\mathcal U\times_Y\Delta$ of Subsection \ref{subsec;12kura},
so that no submersivity of ${\rm ev}_{\rm nd}$ is needed.
\item $\partial_{S^1}\mathcal M_{0,1+\ell}(\beta)$ is disjoint from the other boundary components and has no corners.
\item It is invariant under the permutations of $z^+_0,z^+_1,\dots,z^+_{\ell}$.
\end{enumerate}
\end{lem}
\begin{proof}
Compactness and the Hausdorff property are proved as in \cite[Proposition 3.8.27]{fooo092} (see also \cite[Subsection 7.4.1]{fooo092}). At the points of $\mathcal M_{0,1+\ell}(\beta)^{\circ}$ the Kuranishi charts are constructed in the
same way as in Subsection \ref{subsec;17cycles}. We discuss the Kuranishi charts at an $S^1$-symmetric point ${\bf p} = ((D\cup_0\Sigma_s;\vec z^{\,+});u_{\bf p})$, following \cite[Subsection 7.4.1]{fooo092} and the second half of the proof of
\cite[Lemma 16.11]{AFOOO}.
\par
We take the obstruction space $E_{\bf p}$ to be the obstruction space at $(\Sigma_s,\vec z^{\,+},z_{\rm nd};\allowbreak u_{\bf p}\vert_{\Sigma_s})$ of the fixed Kuranishi structure of $\mathcal M^{\rm cl}_{\ell+2}(\alpha)$, extended by zero on $D$, and transported to the
nearby objects in the same way as before (it is supported away from the nodes). Since the rotations of $D$ act trivially on $\Sigma_s$, the group $S^1$ acts trivially on $E_{\bf p}$.
(This is the analogue of \cite[Lemma 16.9 (5)$'$, (6)$'$]{AFOOO}; we do not need the condition \cite[Lemma 16.9 (3)$'$]{AFOOO}, since we require no submersivity at the output.)
Let $V_{\bf p}$ be the Kuranishi neighborhood of the sphere part in $\mathcal M^{\rm cl}_{\ell+2}(\alpha)$, and $V_{\bf p}\times_X\tilde L$ its fiber product with $\tilde L$ at $z_{\rm nd}$.
For $(v,x) \in V_{\bf p}\times_X\tilde L$ we glue the constant disk at $x$ to the sphere $\Sigma_{s,v}$ at $0 \in D$ and $z_{\rm nd}$, with the gluing parameter $\sigma \in T_0D\otimes T_{z_{\rm nd}}\Sigma_s \cong \C$, $\vert\sigma\vert < \epsilon$,
and solve the equation $\overline\partial u \in E_{\bf p}$ by the implicit function theorem (\cite[(7.4.3), (7.4.4)]{fooo092}). We obtain
$$
I^+ : (V_{\bf p}\times_X\tilde L)\times D^2(\epsilon) \to \{\text{the solutions of } \overline\partial u \in E_{\bf p}\},
$$
which is an open embedding onto a neighborhood of ${\bf p}$ in the space of solutions with one auxiliary boundary marked point (\cite[Lemma 7.4.5]{fooo092}). The construction is $S^1$-equivariant, where
$S^1$ acts on $D^2(\epsilon)$ by the rotation of $D$, and forgetting the auxiliary point corresponds to the quotient by this action (\cite[Lemma 7.4.6]{fooo092}). The action is free outside $\sigma = 0$, hence
$$
U_{\bf p} = (V_{\bf p}\times_X\tilde L)\times D^2(\epsilon)/S^1 \cong (V_{\bf p}\times_X\tilde L)\times[0,\epsilon),
$$
by $\sigma \mapsto \vert\sigma\vert$, divided by the (finite) automorphism group of the sphere part. Since $S^1$ acts trivially on $E_{\bf p}$, the obstruction bundle descends to $U_{\bf p}$ and we obtain a Kuranishi chart in the
usual sense, whose boundary $\{\vert\sigma\vert = 0\}$ is the chart $V_{\bf p}\times_X\tilde L$ of (\ref{form18S1face}). This proves (2). The coordinate changes are constructed as in \cite[Lemma 16.11]{AFOOO}, using that the
obstruction spaces at the $S^1$-symmetric points are taken from the fixed Kuranishi structure of the spheres.
\par
(1) and (4) are proved by extending the Kuranishi structures already fixed on the boundary (Subsection \ref{subsec;17cycles}) to the interior, in the same way as there. For (3), a point of $\partial_{S^1}\mathcal M_{0,1+\ell}(\beta)$ has a disk component without boundary special points, which cannot split further, while the
codimension one strata of $\mathcal M^{\rm cl}_{\ell+2}(\alpha)$ are empty; hence an $S^1$-symmetric point is not in the other boundary components and is not a corner.
\end{proof}

\begin{rem}\label{rem18S1compare}
In \cite{AFOOO} the evaluation map at the output is required to be weakly submersive. This forces one to put a nontrivial obstruction bundle on $\mathcal M_{0,1}(0)$ (the case $p \in \mathcal M_{1;\emptyset}(\kappa;0)$ in the proof of
\cite[Lemma 16.11]{AFOOO} and \cite[Remark 16.13]{AFOOO}), where the chart is not a Kuranishi chart in the usual sense, and $\mathcal M_{0,1}(0)$ is needed for the compatibility with the forgetful map
of the boundary marked points (\cite[Remark 16.12]{AFOOO}). In our situation the output is cut down by the basis cycles $Q_d$ and the unitality is proved algebraically (Subsection \ref{subsec;18unit}), so we need
neither.
\end{rem}

\subsubsection{The trees without exterior vertices and the anomaly at the $A_{n,K}$ level}

We consider decorated ribbon trees with bulk data and output (Definition \ref{defn18tree}) without exterior vertices, that is, $k+1 = 0$. For such a tree we use the space $\mathcal M_{0,1+\ell(v_{\rm out})}(\beta(v_{\rm out}))$
of Lemma \ref{lem18S1kura} at $v_{\rm out}$ if $v_{\rm out}$ has no boundary nodes (then the tree has the single vertex $v_{\rm out}$), and the spaces of Subsection \ref{subsec;17q} (with $z^+_0$ as in Subsection \ref{subsec;18moduli}) otherwise. The stability condition at $v_{\rm out}$ is
$\beta(v_{\rm out}) \ne 0$ or $\#\{\text{boundary nodes of }v_{\rm out}\} + 2\ell(v_{\rm out}) \ge 3$ (where $\ell(v_{\rm out})$ counts $z^+_0$); for the single vertex tree this is $(\beta,\ell) \ne (0,0)$.
We define $\mathcal M(\Gamma^{\rm out};\emptyset;\vec b;d)$ as in Definition \ref{defn18MGamma} with no input cycles $P_{a_i}$ (and the basis cycle $Q_d$ at $z^+_0$), and write $\mathcal M^{\frak p}(\emptyset,\ell,\beta;\vec b;d)$ for the formal sum over such trees.
The other vertices are of the type used for $\frak q$; in particular the vertices without inputs are spaces $\mathcal M_{1,\ell(v)}(\beta(v))$, which define $\frak m_0$.
We use the index set
$$
I^{\frak p,\emptyset}_{n,K,\ell_0} = \{(i,\ell) \mid (i,0,\ell) \in I_{n,K,\ell_0},\ (i,\ell) \ne (0,0)\}.
$$
By the proof of Lemma \ref{lem17tree}, the vertices other than $v_{\rm out}$ of such a tree with index in $I^{\frak p,\emptyset}_{n,K,\ell_0}$ have indices in $I_{n,K,\ell_0}$.
We take the monoid $\mathcal G$ (Subsection \ref{subsec;homologydefn}) so that it contains the energies of all the classes $\beta$ for which the spaces $\mathcal M_{0,1+\ell}(\beta)$ are nonempty; by Gromov compactness the monoid generated by them
and by the energies used before is still discrete, and we assume this from the beginning.
\par
The only new spaces are the single vertex trees $\mathcal M_{0,1+\ell}(\beta)$ (with the cycles $Q_{b_j}$ and $Q_d$). The trees with more than one vertex are fiber products of spaces with boundary marked points, 
on which the multisections of Subsection \ref{subsec;17q} are already fixed, and we use the product multisections. 
On $\mathcal M_{0,1+\ell}(\beta)$ we construct multisections by induction on $(\omega(\beta),\ell)$, as follows. On the faces (B1), (B2) (Lemma \ref{lem18S1kura} (1)) we take the product of the multisections already fixed;
on the face $\partial_{S^1}$ we take the fiber product of $\tilde L$ (and of the cycles $Q_{b_j}$, $Q_d$) with a transversal multisection of $\mathcal M^{\rm cl}_{\ell+2}(\alpha)$, which we fix once and for all
(invariant under the permutations of the marked points). By Lemma \ref{lem18S1kura} (3), this face does not meet the other faces, so there is no compatibility condition to check there, and we extend the multisection
to the interior by Proposition \ref{pro914}. (Compare \cite[Lemma 7.4.12]{fooo092}: there is nothing to show for the face (7.4.11.4) there.) Thus the multisections are obtained by extending those on the boundary to the interior. 
The counts of the zero dimensional spaces are combined with the matrix $(g^{cd})$ as in (\ref{form18pdef}).
\par
Let $GW^{\frak b}_{1,X} : H(X;\Q) \to H(X;\Q)\otimes R^{\rm sup}_{\ell_0}\widehat\otimes\Lambda^{\Q}_0$ be the bulk deformed version of $GW_{1,X}$,
\begin{equation}\label{form18GW1}
GW^{\frak b}_{1,X}(x) = \sum_c\sum_{(\alpha,\ell) \ne (0,0)}\frac{T^{\omega(\alpha)}}{\ell!}\,GW_{\ell+2,\alpha}(\frak b^{\ell},x,Q^c)\,Q_c,
\end{equation}
where $GW_{\ell+2,\alpha}(\frak b^{\ell},x,Q^c)$ is the genus zero Gromov-Witten invariant with $\frak b$ at $z^+_1,\dots,z^+_{\ell}$, $x$ at $z_{\rm nd}$ and $Q^c$ at $z^+_0$, extended $R^{\rm sup}$-linearly
(Subsection \ref{subsec;17Linfty}). For $\frak b = 0$ it is $GW_{1,X}$ of Theorem \ref{themp} (6), where the sum is over $\alpha \ne 0$, since $\mathcal M^{\rm cl}_2(0)$ is not stable.
These are rational numbers independent of the choices (\cite{FO}).

\begin{prop}\label{prop18anomaly}
For each object $c$ of $\mathcal L$, with the zero bounding cochain and the immersion $i_{L_c} : \tilde L_c \to X$, the $A_{n,K,\ell_0}$ version satisfies
\begin{equation}\label{form18anomaly}
\frak p^{\frak b}\big(\frak m^{\frak b}_0(1_c)\big) + GW^{\frak b}_{1,X}\big(i_*[\tilde L_c]\big) \equiv 0
\end{equation}
on the components in $I^{\frak p,\emptyset}_{n,K,\ell_0}$ (that is, modulo the terms of energy larger than $\lambda_K$ and modulo the terms of degree larger than $\ell_0$ in the bulk parameters). Here $\frak m^{\frak b}_0(1_c)$
is regarded as a Hochschild chain of length one.
\end{prop}
This corresponds to \cite[(16.39)]{AFOOO}, and the signs are as there (Subsection \ref{subsec;21orient}).
\begin{proof}
We apply Proposition \ref{prop913} to the one dimensional spaces $\mathcal M(\Gamma^{\rm out};\emptyset;\vec b;c)$ and sum over $\Gamma^{\rm out}$. The codimension one boundary consists of the following.
\begin{enumerate}
\item The faces (D1), (D2), which cancel as in Subsection \ref{subsec;12glue}. This includes the splitting of $v_{\rm out}$ in the single vertex tree, by Lemma \ref{lem18S1kura} (1).
\item The faces (B1), (B2). Cutting $\Gamma^{\rm out}$ at an interior edge $e$ we obtain a tree with output and with one exterior vertex, and a tree without exterior vertices whose root is the end of $e$. By (\ref{form18B1})
the counts give the coefficient of $T^{\lambda_i}$ of
$$
\sum\pm\,\frak p\big({\bf y}^{2;1};\,\frak q({\bf y}^{2;2};1)\big) ,
$$
where $\frak q({\bf y};1)$ denotes the component of $\frak q$ with no boundary inputs, and the sum is over the shuffle decompositions of the bulk inputs. In the bulk deformation form this is $\frak p^{\frak b}(\frak m^{\frak b}_0(1_c))$,
by the same computation as Lemma \ref{lem17bulk}.
\item The face $\partial_{S^1}$ of the single vertex tree. By Lemma \ref{lem18S1kura} (2) and the choice of the multisections, its count is
$$
\aligned
&\sum_d g^{cd}\sum_{\alpha\mapsto\beta}\big[\tilde L_c\times_X\mathcal M^{\rm cl}_{\ell+2}(\alpha)\times_{X^{\ell+1}}(Q_{b_1}\times\dots\times Q_{b_{\ell}}\times Q_d)\big]
\\ &= \pm\,GW_{\ell+2,\alpha}(Q_{b_1},\dots,Q_{b_{\ell}},i_*[\tilde L_c],Q^c),
\endaligned
$$
Summing over $\beta$ with $\omega(\beta) = \lambda_i$ and over $c$, and dividing by $\ell!$, we obtain the coefficient of $T^{\lambda_i}$ of $GW^{\frak b}_{1,X}(i_*[\tilde L_c])$.
Each $\alpha$ appears exactly once, for its image $\beta$.
\end{enumerate}
Since $\tilde L_c$, $Q_b$ and $Q_d$ are cycles, there are no other faces. The sphere bubbles at the other points are of codimension two. This proves (\ref{form18anomaly}) up to the signs; the sign of the face $\partial_{S^1}$ is
determined by \cite[Proposition 8.10.6]{fooo092}.
\end{proof}

\begin{rem}\label{rem18classicaltest}
For $\alpha = 0$, $\ell = 1$, both terms of (\ref{form18anomaly}) are $\pm\,Q_b\cap i_*[\tilde L_c]$: the first one is $i_{L*}$ of the restriction $\frak q_{1,0,0}(Q_b)$ of $Q_b$ to $\tilde L_c$ (by the projection formula), 
and the second one is the classical triple intersection. The space $\mathcal M_{0,2}(0)$ is $\tilde L_c\times[0,1]$, and the two terms are the counts at its two ends. 
Hence (\ref{form18anomaly}) in this case is equivalent to the statement that the signs of the classical parts of $\frak q$ and $\frak p$ and the sign of the face $\partial_{S^1}$ are related as the two ends of an interval. 
This serves as a test of the sign conventions.
\end{rem}

We remark that in the singular homology model of \cite[Theorem 3.8.9 (3.8.10.3)]{fooo092} the relation contains the term $\delta_M(\frak p_0(1))$; here the corresponding term
$\frak p_{\emptyset} = \sum g^{cd}[\mathcal M^{\frak p}(\emptyset,\ell,\beta;\vec b;d)]\,Q_c$ (the count of the zero dimensional spaces) does not appear in (\ref{form18anomaly}), since the codomain $H(X;\Q)$ has the zero differential.

\subsubsection{The cyclic words of a bounding cochain}

To pass to the limit and to include the bounding cochains we use the following algebraic lemma. Let $(C,\{\frak m_k\})$ be a gapped filtered $A_{\infty}$ category (not necessarily cyclic), and
$C^{\lambda}_* = CH_*/(1-t)$ its Connes complex (Subsection \ref{subsec;18cyclic}). For an element $y$ of $C(c,c)$ of shifted degree $0$ and of positive energy (or, more generally, such that the sums below converge),
we put $\frak m^y_k(x_1,\dots,x_k) = \sum\frak m(y,\dots,y,x_1,y,\dots,y,x_k,y,\dots,y)$, and
$$
(e^y)_*(x_0\otimes\dots\otimes x_k) = \sum_{r_0,\dots,r_k\ge 0} x_0\otimes y^{\otimes r_0}\otimes x_1\otimes y^{\otimes r_1}\otimes\dots\otimes x_k\otimes y^{\otimes r_k},
$$
which is the chain map $CH_*(\frak m^y) \to CH_*(\frak m)$ of Hochschild chains induced by the filtered $A_{\infty}$ functor $\frak m^y \to \frak m$ with the $0$-th component $y$ and the identity as the first component.
We put
$$
E(y) = \sum_{k\ge 1}\frac{1}{k}\,[y^{\otimes k}] \in C^{\lambda}_*,
$$
where $[y^{\otimes k}]$ is the class of the Hochschild chain $y\otimes y^{\otimes(k-1)}$ (with $x_0 = y$).

\begin{lem}\label{lem18Ey}
\begin{enumerate}
\item In $C^{\lambda}_*$ we have
$$
(e^y)_*\big(\frak m^y_0(1)\big) = \frak m_0(1) + \delta_H\big(E(y)\big).
$$
\item Let $\Psi : \frak m \to \frak m'$ be a gapped filtered $A_{\infty}$ functor which is the identity on the objects, with $\Psi_0 \in C'$ of positive energy, and $\Psi_* : C^{\lambda}_*(\frak m) \to C^{\lambda}_*(\frak m')$ the induced chain map.
Then
$$
\Psi_*\big(\frak m_0(1_c)\big) = \frak m'_0(1_c) + \delta'_H\big(E(\Psi_0)\big).
$$
In particular, for a chain map $\frak p' : C^{\lambda}_*(\frak m') \to H(X)$ (to the zero differential), $\frak p'(\Psi_*(\frak m_0(1_c))) = \frak p'(\frak m'_0(1_c))$.
\end{enumerate}
\end{lem}
\begin{proof}
(1) Since $y$ has shifted degree $0$, the cyclic permutations of $y^{\otimes k}$ have no signs. The Hochschild boundary of $y\otimes y^{\otimes(k-1)}$ is the sum of the following terms: $\frak m_j$ applied to a cyclically consecutive block
of length $j$, $1 \le j \le k$, and the insertion of $\frak m_0(1)$ into one of the $k$ cyclic gaps. For each $j$ with $1 \le j \le k$ there are exactly $k$ such blocks (for $j = k$, the $k$ positions of $x_0$ in $\frak m_k$), and in $C^{\lambda}_*$
each of them gives the class of $\frak m_j(y^{\otimes j})\otimes y^{\otimes(k-j)}$. Hence
$$
\delta_H\Big(\frac{1}{k}[y^{\otimes k}]\Big) = \sum_{j=0}^k\big[\frak m_j(y^{\otimes j})\otimes y^{\otimes(k-j)}\big],
$$
and summing over $k \ge 1$,
$$
\delta_H(E(y)) = \sum_{r\ge 0}\sum_{j \ge 0,\ j+r\ge 1}\big[\frak m_j(y^{\otimes j})\otimes y^{\otimes r}\big] = (e^y)_*(\frak m^y_0(1)) - \frak m_0(1).
$$
(2) We write $\Psi = (e^{\Psi_0})\circ\Psi^{\flat}$, where $\Psi^{\flat}$ is $\Psi$ with the $0$-th component removed, which is a filtered $A_{\infty}$ functor $\frak m \to \frak m'^{\Psi_0}$ without the $0$-th component, so that
$\Psi_* = (e^{\Psi_0})_*\circ\Psi^{\flat}_*$. The $A_{\infty}$ relation of $\Psi^{\flat}$ with no inputs is $\Psi^{\flat}_1(\frak m_0(1)) = \frak m'^{\Psi_0}_0(1)$, and $\Psi^{\flat}_*$ maps the chain $\frak m_0(1)$ of length one to $\Psi^{\flat}_1(\frak m_0(1))$.
Hence (2) follows from (1) applied to $\frak m'$ and $y = \Psi_0$. The last statement follows since the target has the zero differential.
\end{proof}

\subsubsection{Proof of Theorem \ref{themp} (6)}

Let $\frak m^{\frak b} = \frak m^{\frak b,(\infty)}$ and $\frak p^{\frak b} = \frak p^{\frak b,(\infty)}$ be as in Subsection \ref{subsec;18limit}, and $g = GW^{\frak b}_{1,X}(i_*[\tilde L_c])$. We first show
\begin{equation}\label{form18anomalyinf}
\frak p^{\frak b}\big(\frak m^{\frak b}_0(1_c)\big) + g = 0.
\end{equation}
By Subsection \ref{subsec;18limit}, $\frak p^{\frak b}$ modulo the truncation at the level $a$ differs from $\frak p_a = \frak p^{\frak b,(a)}\circ(\Psi^{\frak b,(a)})_*$ by $h\circ\delta_H$ for some $h$, as chain maps from the truncated Connes complex 
(the homotopy in the proof of Theorem \ref{thm18indep} is given by cyclic forms, hence factors through the Connes complex).
The length one chain $\frak m^{\frak b}_0(1_c)$ is a cycle of $C^{\lambda}_*$: $\delta_H(\frak m_0(1)) = \frak m_1(\frak m_0(1)) \pm \frak m_0(1)\otimes\frak m_0(1)$, where the first term vanishes by the $A_{\infty}$ relation, and the second vanishes in
$C^{\lambda}_*$ since $\frak m_0(1)$ has odd shifted degree. Hence
$$
\aligned
\frak p^{\frak b}\big(\frak m^{\frak b}_0(1_c)\big) &\equiv \frak p^{\frak b,(a)}\Big((\Psi^{\frak b,(a)})_*\big(\frak m^{\frak b}_0(1_c)\big)\Big) = \frak p^{\frak b,(a)}\big(\frak m^{\frak b,(a)}_0(1_c)\big) \\
&= -g \mod \text{(truncation at the level }a),
\endaligned
$$
by Lemma \ref{lem18Ey} (2) and Proposition \ref{prop18anomaly}. Taking the limit $a \to \infty$, we obtain (\ref{form18anomalyinf}).
\par
The modification of $\frak p$ made in Subsection \ref{subsec;18unit} (in the general case) is of the form $\frak p \mapsto \frak p - h\circ\delta_H$ on $C^{\lambda}_*$, so it does not change the left hand side of
(\ref{form18anomalyinf}), again since $\frak m^{\frak b}_0(1_c)$ is a cycle of $C^{\lambda}_*$.
\par
Let now $b$ be a bounding cochain (or any element of shifted degree $0$ and of positive energy) of $\tilde L_c$, and $(L,b)$ the corresponding object. The open-closed map on the object $(L,b)$ is
$\frak p^{\frak b}\circ(e^b)_*$ (see (\ref{form18pb}) in Subsection \ref{subsec;18galois}), defined on the Hochschild chains of $\frak m^{\frak b,b}$, and $\frak m^{\frak b}_0(1_{(L,b)}) = \frak m^{\frak b,b}_0(1)$. By Lemma \ref{lem18Ey} (1) and (\ref{form18anomalyinf}),
$$
\frak p^{\frak b}\big((e^b)_*(\frak m^{\frak b,b}_0(1))\big) = \frak p^{\frak b}\big(\frak m^{\frak b}_0(1_c)\big) + \frak p^{\frak b}\big(\delta_H(E(b))\big) = -g.
$$
The degree one part of $b$ modulo $\Lambda_+$ (the local system, Subsection \ref{subsec;18classical}) does not change the argument: it multiplies the contribution of a disk of class $\beta$ by $y^{\partial\beta}$, and $y^{\partial\beta} = 1$
on the face $\partial_{S^1}$, since $\partial\beta = 0$ there. For $\frak b = 0$ we obtain (\ref{eq1533}), which is Theorem \ref{themp} (6). All the counts are rational.
\qed

\begin{rem}\label{rem18weakbc}
If $b$ is a weak bounding cochain, $\frak m^{\frak b,b}_0(1) = {\rm PO}^{\frak b}(L,b)\,{\bf e}_{(L,b)}$, and (\ref{eq1533}) becomes
$$
{\rm PO}^{\frak b}(L,b)\,\frak p^{\frak b}({\bf e}_{(L,b)}) = -GW^{\frak b}_{1,X}(i_*[\tilde L]),
$$
where $\frak p^{\frak b}({\bf e}_{(L,b)}) \equiv i_*[\tilde L] \mod \Lambda_+$ by Theorem \ref{themp} (3). Compare \cite[Subsection 3.8.2]{fooo092}, where (3.8.10.3) is used for the vanishing of the obstruction classes.
\end{rem}

\subsection{Deformation by bounding cochains and the Galois symmetry}
\label{subsec;18galois}

As in Subsection \ref{subsec;17galois} for $\frak q$, we pass from $H(R;\Q)$ to the category $\mathcal L$ of Theorem \ref{thm11} and complete the proof of Theorem \ref{themp}.
Let $\frak p = \frak p^{\frak b,(\infty)}$ be the open-closed map constructed in Subsection \ref{subsec;18limit} (and modified in Subsection \ref{subsec;18unit} in the general case).
For objects $(L_i,b_i) \in {\bf L}$ and a Hochschild chain $x_0\otimes x_1\otimes\dots\otimes x_k$ of $\mathcal L$ with $x_i \in \mathcal L((L_i,b_i),(L_{i+1},b_{i+1}))$ (indices modulo $k+1$) we put
\begin{equation}\label{form18pb}
\frak p^{b}({\bf y};x_0\otimes\dots\otimes x_k) = \sum_{m_0,\dots,m_k \ge 0}\frak p\big({\bf y};x_0\otimes b_1^{\otimes m_1}\otimes x_1\otimes b_2^{\otimes m_2}\otimes\dots\otimes x_k\otimes b_0^{\otimes m_0}\big),
\end{equation}
that is, $\frak p^b = \frak p\circ(e^b)_*$ in the notation of Subsection \ref{subsec;18anomaly}, where $(e^b)_*$ inserts the bounding cochains in all the gaps of the cyclic word (compare \cite[Section 16]{AFOOO}).
Here only the components of $b_i$ other than the degree one part modulo $\Lambda_+$ are inserted, and the sum converges in the $T$-adic topology for the same reason as 
in Subsection \ref{subsec;17galois}. The degree one part modulo $\Lambda_+$ is taken into account by the local coefficients of
Subsection \ref{subsec;12local}, that is, by multiplying the counts by the holonomies along the boundary arcs, which do not involve the interior marked points.

\begin{prop}\label{prop18pb}
\begin{enumerate}
\item $\frak p^b$ is an $L_{\infty}$ module homomorphism over the closed-open map $\frak q^b$ of $\mathcal L$ (Subsection \ref{subsec;17galois}); in particular $\frak p^b\circ\delta^b_H = 0$, where $\delta^b_H$ is the Hochschild boundary of $\mathcal L$.
\item $\frak p^b$ satisfies (2)--(7) of Theorem \ref{themp}.
\item For $\sigma \in Gal(\F/\Q)$ we have $\sigma_*\circ\frak p^b({\bf y};\cdot) = \frak p^{b^{\sigma}}({\bf y};\cdot)\circ\sigma_*$ on the Hochschild chains, for ${\bf y} \in E(H(X;\Lambda^{\Q}_0)[2])$.
\end{enumerate}
\end{prop}
\begin{proof}
(1) The family of the bounding cochains defines a filtered $A_{\infty}$ functor $e^b$ from $\mathcal L$ (with the structure $\frak m^b$) to $\frak m$, whose $0$-th components are $b_i$ and whose first components are the identity, and
$(e^b)_*$ is the induced chain map of the Hochschild chain complexes (Subsection \ref{subsec;18anomaly}). The same holds with the bulk deformation, since $\frak q^b$ is also defined by inserting $b$, and the action $\delta_{H,\frak q^b({\bf y})}$ of
$\frak q^b({\bf y})$ on the Hochschild chains of $\mathcal L$ corresponds under $(e^b)_*$ to the action of $\frak q({\bf y})$ on those of $\frak m$. Hence (\ref{form18module}) for $\frak p$ implies (\ref{form18module}) for $\frak p^b$ over $\frak q^b$.
For weak bounding cochains (with ${\rm PO}(b_i)$ all equal, as required for the morphisms in $\mathcal L$), the curvature terms ${\rm PO}\,{\bf e}$ inserted in the Hochschild boundary cancel in pairs, as usual.
\par
(2) (3) follows from (\ref{form18pb}) as in Subsection \ref{subsec;18classical}, since the holonomies are trivial for the constant disks.
(4): if $x_j = {\bf e}$ for some $j \ge 1$, every term of (\ref{form18pb}) contains ${\bf e}$ at a position different from $0$, hence vanishes by Theorem \ref{themp} (4) for $\frak p$. (5): the insertion (\ref{form18pb}) commutes with the cyclic
permutations (the bounding cochains are inserted in all the gaps, including the one between $x_k$ and $x_0$). (6) is proved in Subsection \ref{subsec;18anomaly} including the bounding cochains.
(7): the pairing between the Hochschild cochains and chains of $\mathcal L$ satisfies $\langle\varphi^b,{\bf h}\rangle = \langle\varphi,(e^b)_*{\bf h}\rangle$, where $\varphi^b$ is obtained from a Hochschild cochain $\varphi$ of $\frak m$ by inserting $b$
(as $\frak q^b$ from $\frak q$): both sides are the sum of $\langle\varphi(b^{m_1},x_1,\dots,x_k,b^{m_0}),x_0\rangle$. Hence (7) for $\frak p^b$, $\frak q^b$ follows from (7) for $\frak p$, $\frak q$ (Subsection \ref{subsec;18duality}; at the chain level if no modification is made in Subsection \ref{subsec;18unit}, and on the (co)homology in general).
(2) follows in the same way from Subsection \ref{subsec;18modprop}, since the cap product $\frak q^b(z)\cap{\bf x}$ corresponds under $(e^b)_*$ to $\frak q(z)\cap(e^b)_*{\bf x}$ (the insertion of $b$ commutes with the decomposition of the cyclic word
into consecutive blocks), and the deformed quantum product does not involve $b$.
\par
(3) Since $\frak p$ is defined over $\Q$ (and the local coefficients are $Gal(\F/\Q)$-equivariant, Subsection \ref{subsec;12local}), applying $\sigma$ to the coefficients of (\ref{form18pb}) replaces $b_i$ by $b_i^{\sigma}$ and $x_i$ by $\sigma(x_i)$,
as in Step 6 of Subsection \ref{subsec;16completion}.
\end{proof}

By Proposition \ref{prop18pb} (3), $\frak p = (\frak p^b)_b : CH_*(\mathcal L,\mathcal L;\Lambda^{\F}_0) \to H(X;\Lambda^{\F}_0)$ commutes with the action of $Gal(\F/\Q)$ on the Hochschild chains (Theorem \ref{thm11} (9)) and on the coefficients of
$H(X;\Lambda^{\F}_0) = H(X;\Q)\otimes\Lambda^{\F}_0$. Hence it maps the invariant part $CH_*(\mathcal L,\mathcal L;\Lambda^{\Q}_0)$ to $H(X;\Lambda^{\Q}_0)$, which is the map stated in Theorem \ref{themp}.
The independence of the choices up to homotopy (as $L_{\infty}$ module homomorphisms) follows from Theorem \ref{thm18indep} and Subsection \ref{subsec;18limit}, that is, from Theorem \ref{thm17Lpi} for $\frak q$, since the insertion of $b$ is compatible with the homotopies.
This completes the proof of Theorem \ref{themp}.
\par
The same applies to the pairing $Z$ of Section \ref{sec;cardy}: for the category $\mathcal L$ we put $Z^b({\bf x},{\bf y}) = Z((e^b)_*{\bf x},(e^b)_*{\bf y})$, which is the pairing (\ref{form19Z}) of $\mathcal L$. 
(Indeed, in (\ref{form19Z}) for $\frak m^b$ the bounding cochains are inserted in all the gaps of the two blocks, including their ends, and in $Z((e^b)_*{\bf x},(e^b)_*{\bf y})$ the splitting $\Delta_H$ at a gap 
distributes the bounding cochains inserted there between the two operations; this gives a bijection between the terms. Since $b$ has shifted degree $0$, no signs appear.) It is
$Gal(\F/\Q)$-invariant by the same argument. Therefore Theorem \ref{thm14} holds for $\mathcal L$ over $\Q$.

\section{Cardy relation}\index{Cardy relation}
\label{sec;cardy}

In this section we prove Theorem \ref{thm14}, in particular (2), the Cardy relation, following \cite[Section 20]{AFOOO}. We use the moduli spaces of pseudo-holomorphic annuli.
As in Sections \ref{sec;CO} and \ref{sec;OC}, we attach decorated ribbon trees with the chain $G$ to the annuli.
The main new point is the point $[\Sigma_2]$ of the moduli space of annuli (Figure \ref{fig19Sigma}), where the annulus degenerates into disks joined at boundary nodes.
In \cite{AFOOO} the Lagrangian submanifolds in the two variables of $Z$ are mutually transversal, so that these nodes are transversal intersection points.
Here both variables are in the same category $\mathcal L$, and the nodes lie on $R = \tilde L\times_X\tilde L$, including its diagonal component, where the intersection is not transversal.
This situation does not occur in \cite{AFOOO}, and its treatment is the main part of this section (Subsection \ref{subsec;19Sigma2}).
For it we use the chain $G$ with $\partial G = \Delta - \Pi$ to replace $\Delta$ by $\Pi$ at the nodes; this step is similar to the argument of Subsection \ref{subsec;17Sigmaprime}.
We work with $\frak m = \frak m^{\frak b,(\infty)}$ and $\frak p = \frak p^{\frak b,(\infty)}$ in the bulk deformation form, where we assume that $\frak b$ consists of the classes of even degree, so that $\frak m^{\frak b}$ is cyclic
(Subsection \ref{subsec;17unitcyc}). The deformation by the bounding cochains is included in the same way as in Subsection \ref{subsec;18anomaly}, by inserting $b$ (that is, by composing with $(e^b)_*$), and we omit it.
The signs are as in \cite[Section 21.1]{AFOOO}, including $(-1)^{n(n-1)/2}$. The steps of Subsection \ref{subsec;19Sigma2} which do not appear in \cite{AFOOO} differ from those of \cite{AFOOO} and of Subsection \ref{subsec;17Sigmaprime} only in that they take place on a cycle of the graph; 
since the matching of the signs and of the orientations involves only the fiber products and the orientations near the relevant edges and vertices, it is the same as there.

\subsection{The pairing $Z$}
\label{subsec;19Z}

We recall the definition of $Z$ (\cite[Subsection 20.1]{AFOOO}) in our situation. Recall that $\mathcal L$ is the cyclic filtered $A_{\infty}$ category on $H(R;\Q)\otimes\Lambda^{\Q}_0$, $R = \tilde L\times_X\tilde L$, with the pairing
$\langle\cdot,\cdot\rangle$ of Theorem \ref{thm11} (7). Let $\{f\}$ run over a basis of $H(R;\Q)$ and $\{f^{\vee}\}$ be the dual basis with $\langle f,f^{\vee}\rangle = 1$ (\cite[Lemma 20.3]{AFOOO}). On the diagonal component of $R$ we take
$f = P_a$ and $f^{\vee} = \pm P^a$, so that $\sum_f f\otimes f^{\vee}$ corresponds to the chain $\Pi = \sum_aP^a\times P_a$ (up to the sign convention of \cite[Lemma 20.3]{AFOOO}); on the switching components of $R$ the basis
consists of the points of $R$, and $f^{\vee}$ is the same point regarded as a point of the component $(\tilde L\times_X\tilde L)\setminus\Delta$ with the factors exchanged.
\par
For a Hochschild chain ${\bf x} = x_0\otimes x_1\otimes\dots\otimes x_k$ let
\begin{align*}
\Delta_H({\bf x}) &= \sum_{0 \le i \le j \le k}(-1)^{*}(x_{j+1}\otimes\dots\otimes x_k\otimes x_0\otimes\dots\otimes x_i)\otimes(x_{i+1}\otimes\dots\otimes x_j) \\
&= \sum_c(-1)^{*}{\bf x}^{(H;2;1)}_c\otimes{\bf x}^{(H;2;2)}_c
\end{align*}
be as in Subsection \ref{subsec;notSweedler} (\cite[(20.2)]{AFOOO}), where $* = (\deg'x_{j+1}+\dots+\deg'x_k)(\deg'x_0+\dots+\deg'x_j)$. Note that ${\bf x}^{(H;2;1)}_c$ contains $x_0$.
Here we allow $i = j$, that is, the second factor ${\bf x}^{(H;2;2)}_c$ may be empty (in \cite[(20.2)]{AFOOO} the sum is written over $i < j$, which is a misprint). The terms with the empty block are needed: for ${\bf x} = x_0$ of length zero they give the classical pairing $\langle i_!x_0,i_!y_0\rangle$ in the Cardy relation, and they appear in the geometric argument (Proposition \ref{prop19Sigma2}, where an arc of the boundary may carry no marked point, and Proposition \ref{prop19ZB}). We define
\begin{equation}\label{form19Z}\glsadd{syZ1z}
\begin{split}
Z({\bf x},{\bf y}) = \sum_{c_1,c_2}\sum_{f^1,f^2}(-1)^{*}\,&\big\langle\frak m({\bf x}^{(H;2;1)}_{c_1},f^1,{\bf y}^{(H;2;2)}_{c_2}),f^{2\vee}\big\rangle \\
&\cdot\big\langle\frak m({\bf x}^{(H;2;2)}_{c_1},f^2,{\bf y}^{(H;2;1)}_{c_2}),f^{1\vee}\big\rangle,
\end{split}
\end{equation}
with the sign $*$ of \cite[Definition 20.4]{AFOOO}, where $f^1$, $f^2$ run over the bases of the morphism spaces between the relevant objects (\cite[(20.11), (20.12)]{AFOOO}). See \cite[Figure 41]{AFOOO}.
Since $\frak m$ is defined over $\Q$ and the bases are rational, $Z$ is defined over $\Q$. The relation $Z(\delta_H{\bf x},{\bf y}) + (-1)^{\deg'{\bf x}}Z({\bf x},\delta_H{\bf y}) = 0$ (Theorem \ref{thm14} (1), first formula) is proved in the
same way as \cite[Lemma 20.7]{AFOOO}, using only the $A_{\infty}$ relations and the cyclic symmetry of $\frak m$.
\par
In \cite{AFOOO} the two collections of Lagrangian submanifolds ${\bf L}$ and ${\bf U}$ in the two variables of $Z$ are assumed to be mutually transversal (\cite[Assumption 20.1]{AFOOO}), so that $f^1$, $f^2$ are intersection points.
Here both variables are in the same category $\mathcal L$, so the morphism spaces in (\ref{form19Z}) include $H(\tilde L)$ (the diagonal component), and correspondingly the nodes of the annuli below are on the diagonal of
$\tilde L\times\tilde L$. This is handled in Subsection \ref{subsec;19Sigma2} by the chain $G$.
\par
\begin{rem}\label{lem19Zinv}
The pairing $Z$ is defined only from $\frak m$ and the cyclic pairing, and it is natural with respect to cyclic isomorphisms: if $\Psi : \frak m \to \frak m'$ is a unipotent cyclic filtered $A_{\infty}$ isomorphism (or its $A_{n,K}$ version), then
$Z'(\Psi_*{\bf x},\Psi_*{\bf y}) = Z({\bf x},{\bf y})$ for Hochschild cycles ${\bf x},{\bf y}$. If $\Psi = \Psi_1$ preserves the pairing, this holds on the chain level by (\ref{form19Z}). In general it holds on the homology; for example, connecting $\Psi$ with the identity by a cyclic
pseudo-isotopy (Lemma \ref{lem1314}), the derivative of $Z_t(\Psi^t_*{\bf x},\Psi^t_*{\bf y})$ is of the form $Z^{\frak c}_t(\delta_H{\bf x},{\bf y}) + (-1)^{\deg'{\bf x}}Z^{\frak c}_t({\bf x},\delta_H{\bf y})$ by the cyclic symmetry of the $dt$-component $\frak c^t$, as in \cite[Lemma 20.7]{AFOOO}.
\end{rem}

\subsection{The moduli spaces of annuli}
\label{subsec;19annuli}

We consider the moduli space of stable maps $(\Sigma;\vec z^{\,1},\vec z^{\,2},\vec z^{\,+};u)$, which we denote by $\mathcal M^{\rm ann}_{k^1+1,k^2+1;\ell}(\beta)$, where $\Sigma$ is a bordered semi-stable curve of genus $0$ with two boundary
components $\partial_1\Sigma$, $\partial_2\Sigma$, $\vec z^{\,1} = (z^1_0,\dots,z^1_{k^1})$ and $\vec z^{\,2} = (z^2_0,\dots,z^2_{k^2})$ are boundary marked points on $\partial_1\Sigma$ and $\partial_2\Sigma$, respecting the counter-clockwise
(resp. clockwise) cyclic order if we regard $\Sigma$ as an annulus in $\C$ with $\partial_1\Sigma$ the outer circle, $\vec z^{\,+} = (z^+_1,\dots,z^+_{\ell})$ are interior marked points, and $u : (\Sigma,\partial\Sigma) \to (X,L)$ is
pseudo-holomorphic such that $u\vert_{\partial\Sigma}$ lifts to $\tilde L$ outside the boundary marked points, with the switching condition at the boundary marked points as in Section \ref{sec;moduli}.
This is \cite[Definition 20.10]{AFOOO}, with ${\bf U} = {\bf L}$. The marked points $z^1_0$ and $z^2_0$ are the special marked points of the two boundary components.
\par
\begin{figure}[h]
\centering
\begin{tikzpicture}[scale=0.75]
\draw (0,0) circle (1.6); \fill (0,0) circle (2pt); \node[below] at (0,0) {$[\Sigma_1]$};
\fill (90:1.6) circle (2pt); \node[above] at (90:1.6) {$[\Sigma_2]$};
\node at (0,-2.6) {$\mathcal M^{\rm ann}_{(1,1);0}$};
\begin{scope}[shift={(4.6,0)}]
\draw (0,1.2) ellipse (1.2 and 0.35); \draw (-1.2,1.2) -- (0,0) -- (1.2,1.2);
\draw (0,-1.2) ellipse (1.2 and 0.35); \draw (-1.2,-1.2) -- (0,0) -- (1.2,-1.2);
\fill (0,0) circle (1.5pt);
\fill (0,-1.55) circle (1.5pt); \node[below] at (0,-1.55) {$z^1_0$};
\fill (0,1.55) circle (1.5pt); \node[above] at (0,1.55) {$z^2_0$};
\node[right] at (1.2,-1.2) {$D^2_1$}; \node[right] at (1.2,1.2) {$D^2_2$};
\node at (0,-2.6) {$\Sigma_1$};
\end{scope}
\begin{scope}[shift={(9.6,0)}]
\draw[fill=gray!12] (-1.6,0) arc (180:0:1.6) arc (0:180:1.6 and 0.6);
\draw[fill=gray!12] (-1.6,0) arc (180:360:1.6) arc (360:180:1.6 and 0.6);
\fill (-1.6,0) circle (1.5pt); \node[left] at (-1.6,0) {$n_1$};
\fill (1.6,0) circle (1.5pt); \node[right] at (1.6,0) {$n_2$};
\fill (0,1.6) circle (1.5pt); \node[above] at (0,1.6) {$z^1_0$};
\fill (0,-0.6) circle (1.5pt); \node[above] at (0,-0.6) {$z^2_0$};
\node at (0,1.05) {$D^2_1$}; \node at (0,-1.1) {$D^2_2$};
\node at (0,-2.6) {$\Sigma_2$};
\end{scope}
\end{tikzpicture}
\caption{The moduli space $\mathcal M^{\rm ann}_{(1,1);0}$ and the curves $\Sigma_1$ and $\Sigma_2$ (compare \cite[Figures 46 and 47]{AFOOO}). In $\Sigma_1$ the disks $D^2_1$, $D^2_2$ are joined at their centers (an interior node).
In $\Sigma_2$ they are joined at the two boundary nodes $n_1$, $n_2$; the outer arcs lie on $\partial_1\Sigma$ and the inner arcs on $\partial_2\Sigma$. The position of $[\Sigma_2]$ on $\partial\mathcal M^{\rm ann}_{(1,1);0}$ is schematic.}
\label{fig19Sigma}
\end{figure}
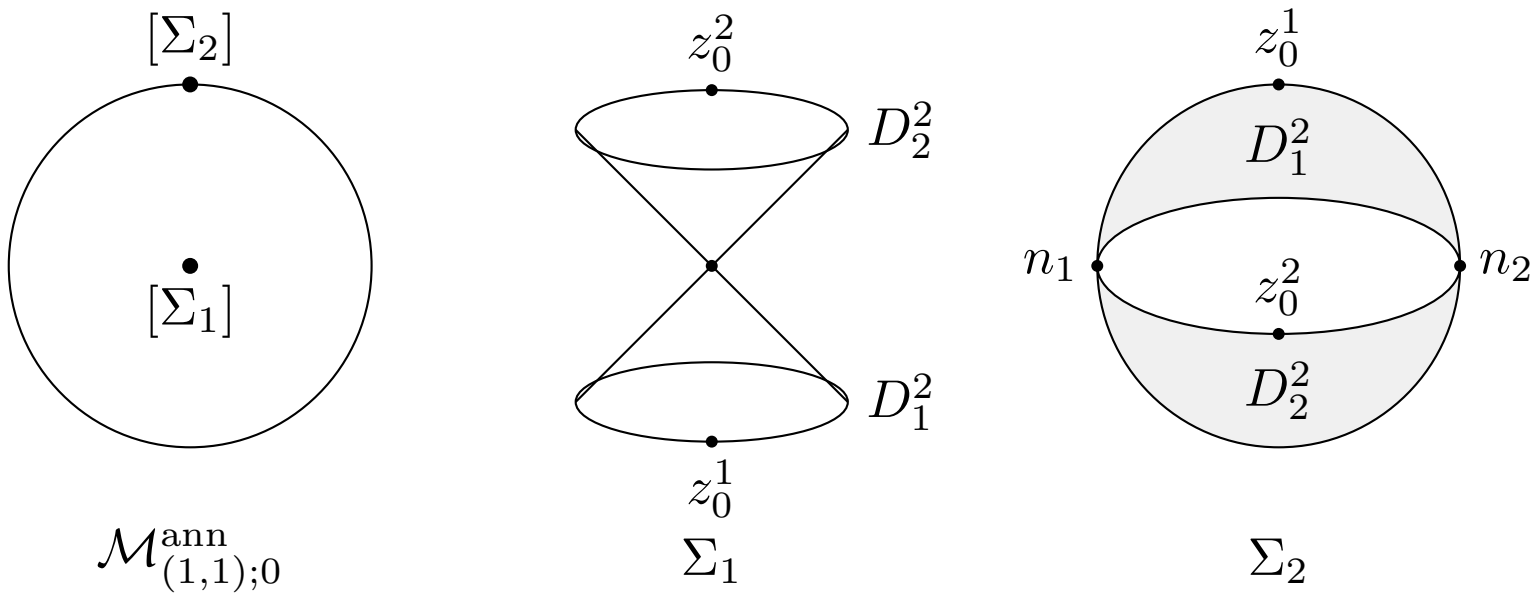

Let $\mathcal M^{\rm ann}_{(1,1);0}$ be the moduli space\glsadd{syM5mann} of bordered Riemann surfaces of genus zero with two boundary components and one marked point on each of them. It is a two dimensional disk
(\cite[Section C.4]{Ab}, \cite[Lemma 3.4.5]{toric3}). We have the forgetful map
\begin{equation}\label{form19forget}
\frak{forget}_{\rm sc} : \mathcal M^{\rm ann}_{k^1+1,k^2+1;\ell}(\beta) \to \mathcal M^{\rm ann}_{(1,1);0},
\end{equation}
which forgets the map and all the marked points except $z^1_0$, $z^2_0$, and shrinks the unstable components (\cite[(20.19)]{AFOOO}). We use the two special points $[\Sigma_1]$, $[\Sigma_2]$ of
$\mathcal M^{\rm ann}_{(1,1);0}$ (Figure \ref{fig19Sigma}; compare \cite[Figures 46 and 47]{AFOOO}): $\Sigma_1$ is the union of two disks $D^2_1$, $D^2_2$ joined at their centers, with $z^1_0 \in \partial D^2_1$, $z^2_0 \in \partial D^2_2$, and $\Sigma_2$ is the union of
two disks $D^2_1 \ni z^1_0$, $D^2_2 \ni z^2_0$ joined at two boundary nodes $n_1$, $n_2$. The point $[\Sigma_1]$ is in the interior of $\mathcal M^{\rm ann}_{(1,1);0}$ and $[\Sigma_2]$ is on its boundary.

\par
We take Kuranishi structures on $\mathcal M^{\rm ann}_{k^1+1,k^2+1;\ell}(\beta)$ with the following properties, as in \cite[Lemmas 20.11, 20.13 and 20.14]{AFOOO} and Subsection \ref{subsec;17M12}.
\begin{enumerate}
\item The codimension one boundary of the fibers of $\frak{forget}_{\rm sc}$ over ${\rm Int}\,\mathcal M^{\rm ann}_{(1,1);0}\setminus\{[\Sigma_1]\}$ consists of the disk bubbles on $\partial_1\Sigma$ and on $\partial_2\Sigma$ (\cite[Lemma 20.11 (3) (b)--(g)]{AFOOO}),
which are fiber products along the diagonal (or the self-intersection points) of $\tilde L$ with the spaces $\mathcal M_{k'+1,\ell'}(\beta')$ carrying the Kuranishi structures of Subsection \ref{subsec;17cycles}; the factor containing the
annulus contains $z^1_0$, $z^2_0$.
\item The fiber over $[\Sigma_1]$ is the union of the fiber products over $X$, at the interior node, of two spaces of disks with the output at the node, carrying the Kuranishi structures of Subsection \ref{subsec;17cycles},
with the node regarded as the output $z^+_0$ as in Subsection \ref{subsec;18moduli} (\cite[(20.27) and Lemma 20.13]{AFOOO}).
More precisely, an element of the fiber is a stable map whose source curve contains two disks $D_1 \ni z^1_0$ and $D_2 \ni z^2_0$, which are joined at interior points either directly by an interior node,
or through a chain of spheres; trees of spheres may be attached to this chain, and trees of disks and spheres to $D_1$, $D_2$ (Figure \ref{fig19Sigma1fiber}).
The chain of spheres and the components attached to it, as well as the trees attached to $D_1$, $D_2$, are shrunk by $\frak{forget}_{\rm sc}$, so that all these configurations lie over $[\Sigma_1]$.
The configurations with a nonempty chain of spheres are of codimension two in the fiber (the sphere bubbling at the node), and the parts with a direct node are glued along them.
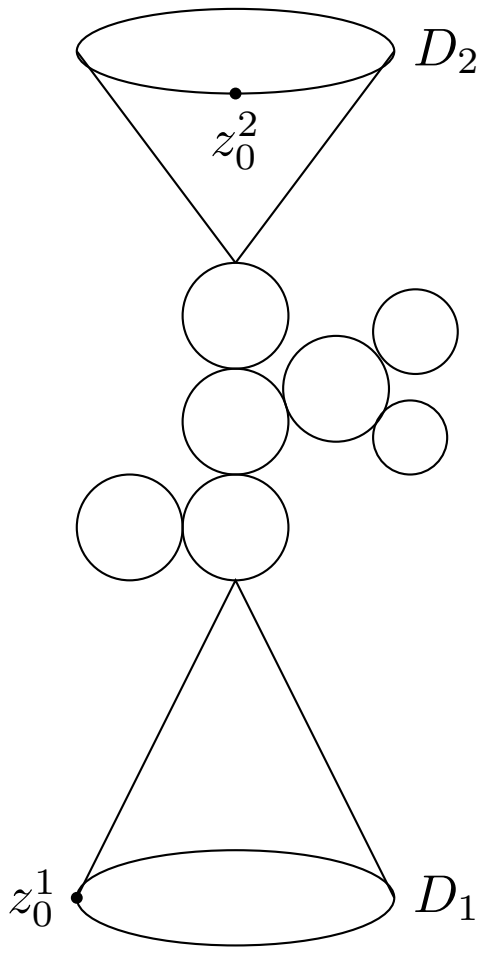
\begin{figure}[h]
\centering
\begin{tikzpicture}[scale=0.7]
\draw (0,-3) ellipse (1.5 and 0.45); \draw (-1.5,-3) -- (0,0) -- (1.5,-3);
\fill (-1.5,-3) circle (1.6pt); \node[left] at (-1.5,-3) {$z^1_0$}; \node[right] at (1.5,-3) {$D_1$};
\draw (0,0.5) circle (0.5); \draw (-1.0,0.5) circle (0.5); \draw (0,1.5) circle (0.5); \draw (0,2.5) circle (0.5);
\draw (0.95,1.81) circle (0.5); \draw (1.7,2.35) circle (0.4); \draw (1.65,1.35) circle (0.35);
\draw (0,3) -- (-1.5,5); \draw (0,3) -- (1.5,5); \draw (0,5) ellipse (1.5 and 0.4);
\fill (0,4.6) circle (1.6pt); \node[below] at (0,4.6) {$z^2_0$}; \node[right] at (1.5,5) {$D_2$};
\end{tikzpicture}
\caption{An element of the fiber over $[\Sigma_1]$: the disks $D_1 \ni z^1_0$ and $D_2 \ni z^2_0$ (drawn as cones) are joined at their interior points through a chain of spheres, to which other spheres are attached.}
\label{fig19Sigma1fiber}
\end{figure}
\item The fiber over $[\Sigma_2]$ is described as follows (\cite[(20.31) and Lemma 20.14]{AFOOO}). Its elements are the stable maps whose source curve consists of a cyclic chain of disks $D_1,\dots,D_m$, $m \ge 2$, where $D_i$ and $D_{i+1}$ ($D_{m+1} = D_1$)
are joined at a boundary node, $z^1_0$ and $z^2_0$ lie on two different disks of the chain, and trees of disks and spheres are attached to the chain. See Figure \ref{fig19ring}.
The boundary of each $D_i$ consists of an arc on $\partial_1\Sigma$ and an arc on $\partial_2\Sigma$, separated by the two nodes on $D_i$. The disks of the chain not containing $z^1_0$, $z^2_0$ are unstable after forgetting the map and
the other marked points, and they are shrunk by $\frak{forget}_{\rm sc}$; this is why all these configurations lie over the single point $[\Sigma_2]$.
The part with $m = 2$ is the union of the fiber products, at the two nodes $n_1$, $n_2$, of two spaces of disks carrying the Kuranishi structures of Subsection \ref{subsec;17cycles}. The configurations with $m \ge 3$ form a subset of codimension
$m-2$ in the fiber. A configuration with $m = 3$, where $D_3$ is between the disk $D_1 \ni z^1_0$ and the disk $D_2 \ni z^2_0$, is obtained from the part with $m = 2$ in two ways, by the disk bubbling of $D_3$ either from $D_1$ or from $D_2$,
so that the fiber is the union of the parts with $m = 2$ glued along the configurations with $m = 3$ (and similarly for $m \ge 4$).
Here, unlike \cite{AFOOO}, the fiber products at the nodes are along $R = \tilde L\times_X\tilde L$, including its diagonal component; they are not direct products.
\item The Kuranishi structures are compatible with the fattening of $[\Sigma_1]$ and of $[\Sigma_2]$ (\cite[Proposition 10.9, Definition 10.11 and Figure 10]{linear}), as in Subsection \ref{subsec;17M12} (4).
\item They are invariant under the permutations of the interior marked points and under the cyclic permutations of the boundary marked points on each boundary component.
\end{enumerate}
The proof is the same as in \cite[Section 20.3]{AFOOO}, using Sections \ref{sec;kuramulti} and \ref{sec;outer}.
\begin{figure}[h]
\centering
\begin{tikzpicture}[scale=0.8]
\foreach \a in {90,162,234,306,18} {\draw[fill=gray!12] (\a:1.7) circle (0.99);}
\foreach \a in {54,126,198,270,342} {\fill (\a:1.375) circle (1.5pt);}
\fill (162:2.69) circle (1.6pt); \node[left] at (162:2.69) {$z^1_0$};
\fill (306:0.71) circle (1.6pt); \node[left] at (306:0.71) {$z^2_0$};
\node at (90:2.69) {$\times$}; \node at (234:2.69) {$\times$}; \node at (306:2.69) {$\times$}; \node at (18:0.71) {$\times$};
\end{tikzpicture}
\caption{A curve in the fiber over $[\Sigma_2]$ with $m = 5$. The dots between the disks are the boundary nodes, and $\times$ are the other boundary marked points; the outer arcs lie on $\partial_1\Sigma$ and the inner arcs on $\partial_2\Sigma$.
The three disks not containing $z^1_0$, $z^2_0$ are shrunk by $\frak{forget}_{\rm sc}$.}
\label{fig19ring}
\end{figure}
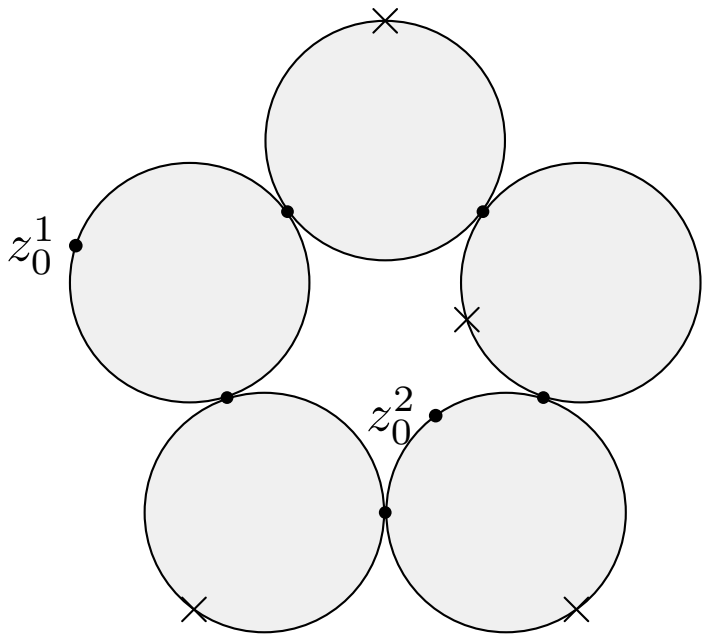

\subsection{The annuli with trees and the operations $\frak I^{\Sigma}$}
\label{subsec;19trees}

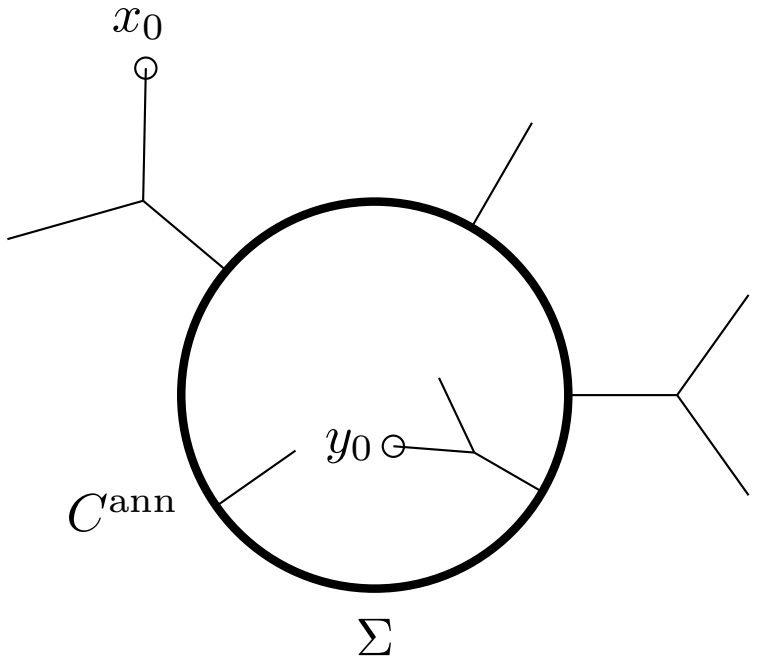
\begin{figure}[h]
\centering
\begin{tikzpicture}[scale=0.8]
\draw[line width=1.6pt] (0,0) circle (1.6); \node at (270:2.0) {$\Sigma$}; \node at (205:2.3) {$C^{\rm ann}$};
\draw (140:1.6) -- (140:2.5); \draw (140:2.5) -- (125:3.3); \draw (140:2.5) -- (157:3.3);
\draw (125:3.3) circle (2.5pt); \node[above] at (125:3.4) {$x_0$};
\draw (60:1.6) -- (60:2.6);
\draw (0:1.6) -- (0:2.5); \draw (0:2.5) -- (15:3.2); \draw (0:2.5) -- (-15:3.2);
\draw (215:1.6) -- (215:0.8);
\draw (330:1.6) -- (330:0.95); \draw (330:0.95) -- (290:0.45); \draw (330:0.95) -- (15:0.55);
\draw (290:0.45) circle (2.5pt); \node[left] at (290:0.45) {$y_0$};
\end{tikzpicture}
\caption{A graph $\Gamma^{\rm ann}$. The thick circle $C^{\rm ann}$ represents the annulus with the moduli parameter $\Sigma \in {\rm Int}\,\mathcal M^{\rm ann}_{(1,1);0}$; the trees on the outer side carry the letters of ${\bf x}$ and those on the inner side the letters of ${\bf y}$.}
\label{fig19Gammaann}
\end{figure}

We first describe the graphs which we attach to the annuli. Since an annulus is not a disk, we do not represent it by a vertex.
We consider graphs $\Gamma^{\rm ann}$ consisting of a circle\index{annulus!circle representing an} $C^{\rm ann}$, which represents the annulus and is decorated with its moduli parameter $\Sigma \in {\rm Int}\,\mathcal M^{\rm ann}_{(1,1);0}$, 
and decorated ribbon trees with bulk data (Definition \ref{defn17tree}) attached to $C^{\rm ann}$ at their roots, on the outer side or on the inner side of $C^{\rm ann}$ (Figure \ref{fig19Gammaann}).
The trees on the outer side (resp. inner side) are attached to the boundary marked points on $\partial_1\Sigma$ (resp. $\partial_2\Sigma$). The edges joining their roots to $C^{\rm ann}$ are interior edges and carry the chain $G$ 
(if the tree is a single exterior vertex, the marked point carries an input directly). The exterior vertices of the trees on the outer side, in the cyclic order, carry the letters of ${\bf x} = x_0\otimes\dots\otimes x_k$, 
and those on the inner side carry the letters of ${\bf y}$. The special marked points $z^1_0$, $z^2_0$ are those at which the trees containing the exterior vertices carrying $x_0$ and $y_0$ are attached.

When the moduli parameter is a boundary point of $\mathcal M^{\rm ann}_{(1,1);0}$, such as $[\Sigma_2]$, all the irreducible components of the curve are disks (and spheres), and we represent the disks by vertices.
Then the circle $C^{\rm ann}$ is replaced by a cycle of vertices, and we obtain the graphs with one cycle, as in Figure \ref{fig19Gammacycle}, which we now describe.

\par\medskip\noindent{\it Graphs with one cycle.}
We consider connected graphs $\Gamma^{\circ}$ with exactly one cycle $C$, whose vertices are disks (spaces $\mathcal M_{k'+1,\ell'}(\beta')$ with the Kuranishi structures of Subsection \ref{subsec;17cycles}), as follows (Figure \ref{fig19Gammacycle}). Each vertex $v$ of $C$ has two edges on $C$, and the
other edges at $v$ belong to the trees attached to $v$, either on the {\it outer side} (between the two edges of $C$ in the counter-clockwise order of $\partial v$ starting from the incoming one, say) or on the {\it inner side}.
The exterior vertices of the trees on the outer side carry the letters of ${\bf x}$ in the cyclic order, and those on the inner side carry the letters of ${\bf y}$. (The orientation of the edges does not affect the fiber products,
since $\tau_*G = G$ and $\tau_*\Pi = \Pi$, Subsection \ref{subsec;12cyclic}, and the Kuranishi structures and multisections at the vertices are cyclically symmetric.) Let $w_x$ (resp. $w_y$) be the vertex of $C$ at which the path from the exterior
vertex carrying $x_0$ (resp. $y_0$) meets $C$. We require $w_x \ne w_y$. Then $w_x$ and $w_y$ divide $C$ into two arcs $\alpha_1$ and $\alpha_2$, where $\alpha_1$ is the one which follows $w_x$ in the counter-clockwise order of the
outer side. For $\star \in \{\Delta,H,J\}$ we say that the arc $\alpha_i$ is {\it of type $\star$}\index{of type $\star$} if (see Figure \ref{fig19types}):
\begin{enumerate}
\item[($\Delta$)] $\alpha_i$ consists of a single edge, which carries $\Delta$;
\item[($H$)] all the edges of $\alpha_i$ carry $G$;
\item[($J$)] exactly one edge of $\alpha_i$ carries $\Pi$, and the others carry $G$.
\end{enumerate}
All the edges not on $C$ carry $G$.

\begin{figure}[h]
\centering
\begin{tikzpicture}[scale=0.8]
\foreach \k in {0,...,4} {\fill ({90+72*\k}:1.4) circle (2.5pt);}
\draw (90:1.4) -- (162:1.4) -- (234:1.4) -- (306:1.4) -- (18:1.4) -- cycle;
\draw (90:1.4) -- (90:2.3); \draw (90:2.3) -- (78:2.9); \draw (90:2.3) -- (102:2.9);
\draw (90:1.4) -- (90:0.55); \draw (90:0.55) circle (2.5pt); \node[right] at (90:0.55) {$y_0$};
\draw (162:1.4) -- (172:2.4); \draw (172:2.4) -- (163:3.1); \draw (172:2.4) -- (186:3.1);
\draw (163:3.1) circle (2.5pt); \node[above] at (163:3.2) {$x_0$};
\draw (162:1.4) -- (145:2.3);
\draw (162:1.4) -- (170:0.75);
\draw (18:1.4) -- (18:2.3); \draw (18:2.3) -- (6:2.9); \draw (18:2.3) -- (30:2.9);
\draw (234:1.4) -- (240:2.4); \draw (240:2.4) -- (232:3.0); \draw (240:2.4) -- (252:3.0);
\draw (306:1.4) -- (300:0.7); \draw (300:0.7) -- (330:0.25); \draw (300:0.7) -- (265:0.35);
\node[below left] at (162:1.4) {$w_x$}; \node[above right] at (90:1.4) {$w_y$};
\end{tikzpicture}
\caption{A graph with one cycle $C$ (a pentagon). All the vertices are disks. The trees on the outer side of $C$ carry the letters of ${\bf x}$ and those on the inner side the letters of ${\bf y}$.}
\label{fig19Gammacycle}
\end{figure}
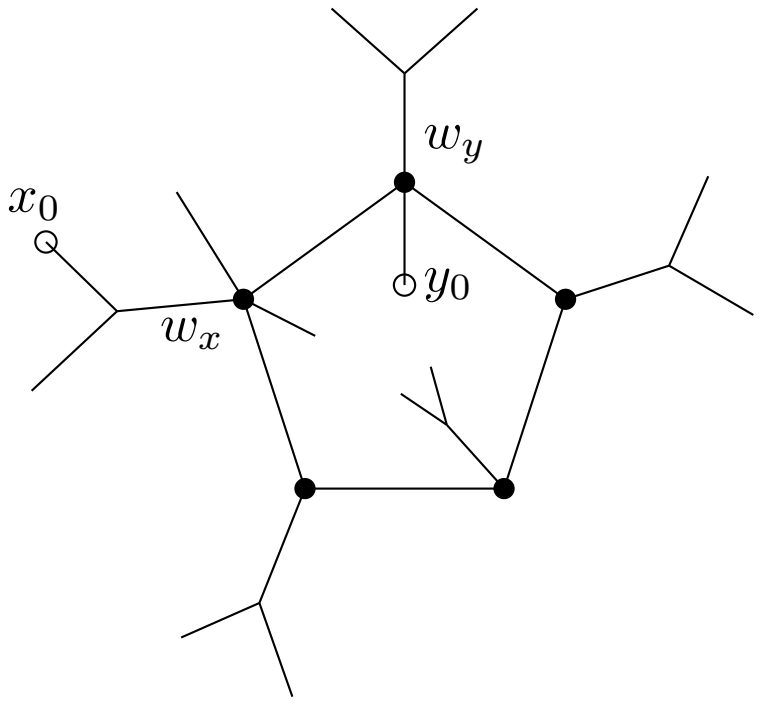

\begin{figure}[h]
\centering
\begin{tikzpicture}[scale=0.8]
\foreach \x/\t in {0/{\Delta},5/{H},10/{J}} {
\begin{scope}[shift={(\x,0)}]
\fill (-1.5,0) circle (2.5pt); \fill (1.5,0) circle (2.5pt);
\node[left] at (-1.5,0) {$w_x$}; \node[right] at (1.5,0) {$w_y$};
\draw[dashed] (-1.5,0) .. controls (-0.8,-1.0) and (0.8,-1.0) .. (1.5,0);
\node at (0,-1.6) {type $\t$};
\end{scope}}
\begin{scope}[shift={(0,0)}]
\draw (-1.5,0) .. controls (-0.8,1.0) and (0.8,1.0) .. (1.5,0); \node[above] at (0,0.75) {$\Delta$};
\end{scope}
\begin{scope}[shift={(5,0)}]
\draw (-1.5,0) -- (-0.7,0.8) -- (0.7,0.8) -- (1.5,0); \fill (-0.7,0.8) circle (2pt); \fill (0.7,0.8) circle (2pt);
\node[above left] at (-1.1,0.4) {$G$}; \node[above] at (0,0.8) {$G$}; \node[above right] at (1.1,0.4) {$G$};
\end{scope}
\begin{scope}[shift={(10,0)}]
\draw (-1.5,0) -- (-0.7,0.8) -- (0.7,0.8) -- (1.5,0); \fill (-0.7,0.8) circle (2pt); \fill (0.7,0.8) circle (2pt);
\node[above left] at (-1.1,0.4) {$G$}; \node[above] at (0,0.8) {$\Pi$}; \node[above right] at (1.1,0.4) {$G$};
\end{scope}
\end{tikzpicture}
\caption{An arc $\alpha_i$ of $C$ of type $\Delta$, $H$ and $J$ (solid); the other arc is dashed. In the types $H$ and $J$ the arc may have any number of edges. The trees attached to the vertices are omitted.}
\label{fig19types}
\end{figure}
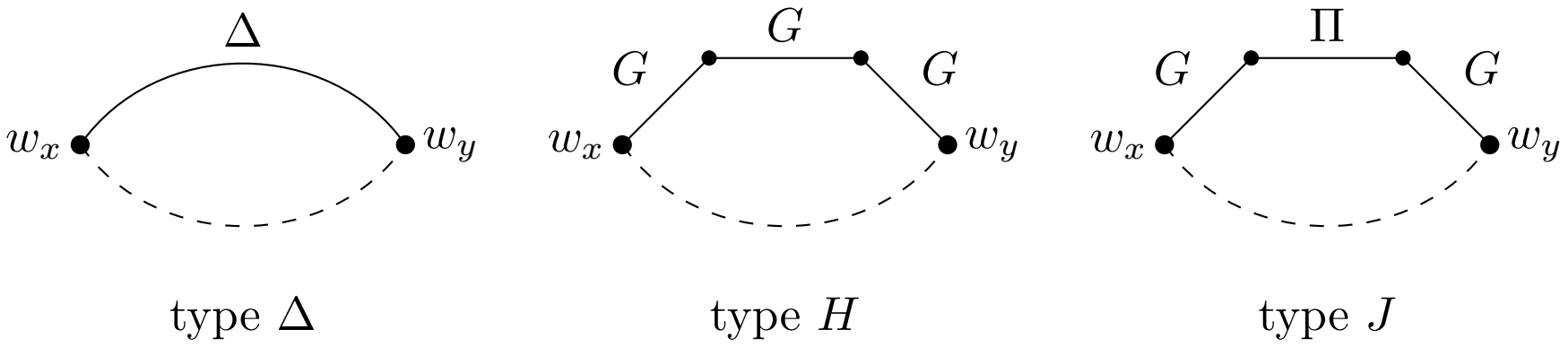

\par
For $\Sigma \in {\rm Int}\,\mathcal M^{\rm ann}_{(1,1);0}\setminus\{[\Sigma_1]\}$ we define $\mathcal M(\Gamma^{\rm ann};\vec a^1;\vec a^2;\vec b;\Sigma)$ by the fiber product as in Definition \ref{defn17MGamma}, with the fiber of
(\ref{form19forget}) over $\Sigma$ at $C^{\rm ann}$, the Kuranishi structures of Subsection \ref{subsec;17cycles} at the vertices, the chains $G$ at the interior edges, the basis elements $P_{a^1_i}$, $P_{a^2_j}$ (the letters of ${\bf x}$, ${\bf y}$) at the exterior edges and
$Q_{b_j}$ at the interior marked points. Its dimension is the dimension of the corresponding space without fixing $\Sigma$ minus $2$.
\par
We choose multivalued perturbations on these spaces by the same induction as in Subsection \ref{subsec;17q}, with the products at the faces (B1), (B2). We define
$$
\frak I^{\Sigma}({\bf x},{\bf y}) = \sum_{\Gamma^{\rm ann}}\sum_{\ell}\frac{1}{\ell!}\,[\mathcal M(\Gamma^{\rm ann};{\bf x};{\bf y};\frak b^{\ell};\Sigma)]\,T^{\omega(\beta)} \in R^{\rm sup}\widehat\otimes\Lambda^{\Q}_0,
$$
where $[\cdot] \in \Q$ is the count of the zero dimensional spaces (with the coefficients of ${\bf x}$, ${\bf y}$), and the count is defined to be zero if the dimension is not zero. The degree condition for a nonzero count is that
the total degree of ${\bf x}$, ${\bf y}$ and of the bulk inputs matches the virtual dimension, which is the same as the degree condition for $\langle\frak p({\bf x}),\frak p({\bf y})\rangle_{{\rm PD}_X}$ and for $Z({\bf x},{\bf y})$ to be nonzero
(\cite[Remark 20.5]{AFOOO}). As in Sections \ref{sec;CO} and \ref{sec;OC}, we work with the $A_{n,K,\ell_0}$ versions, that is, with the components in the relevant finite index set, and omit it from the notation.
\par
Since $\Sigma$ is an interior point of $\mathcal M^{\rm ann}_{(1,1);0}$, the fiber of $\frak{forget}_{\rm sc}$ over $\Sigma$ has no faces coming from the boundary of $\mathcal M^{\rm ann}_{(1,1);0}$, and its codimension one boundary
consists of the disk bubbles in (1) of Subsection \ref{subsec;19annuli}. (This is not the case if $\Sigma$ is a boundary point: the fiber over $[\Sigma_2]$ is described in (3) of Subsection \ref{subsec;19annuli} and is treated in
Subsection \ref{subsec;19Sigma2}.) Therefore the faces of the one dimensional spaces $\mathcal M(\Gamma^{\rm ann};\dots;\Sigma)$ are: the faces (D1), (D2) at the vertices (including the disk bubbles of the annulus), which cancel in pairs as in Section \ref{subsec;12glue};
and the faces (B1), (B2) at the interior edges, which give the terms with the Hochschild boundary applied to ${\bf x}$ or ${\bf y}$. Therefore $\frak I^{\Sigma}$ is a chain map:
\begin{equation}\label{form19Ichain}
\frak I^{\Sigma}(\delta_H{\bf x},{\bf y}) + (-1)^{\deg'{\bf x}}\frak I^{\Sigma}({\bf x},\delta_H{\bf y}) = 0
\end{equation}
(\cite[Proposition 21.6]{AFOOO}).

\begin{lem}\label{lem19cob}
For $\Sigma, \Sigma' \in {\rm Int}\,\mathcal M^{\rm ann}_{(1,1);0}\setminus\{[\Sigma_1]\}$ there exists $\frak K_{\gamma}$ such that
$\frak I^{\Sigma'}({\bf x},{\bf y}) - \frak I^{\Sigma}({\bf x},{\bf y}) = \frak K_{\gamma}(\delta_H{\bf x},{\bf y}) + (-1)^{\deg'{\bf x}}\frak K_{\gamma}({\bf x},\delta_H{\bf y})$ (\cite[(21.11)]{AFOOO}).
In particular $\frak I^{\Sigma}({\bf x},{\bf y})$ is independent of $\Sigma$ if ${\bf x}$, ${\bf y}$ are Hochschild cycles.
\end{lem}
\begin{proof}
This is the standard cobordism argument (\cite[Lemma 20.19]{AFOOO}, Subsection \ref{subsec;17Qx}). We take a path $\gamma$ from $\Sigma$ to $\Sigma'$ in ${\rm Int}\,\mathcal M^{\rm ann}_{(1,1);0}\setminus\{[\Sigma_1]\}$, consider the parametrized spaces
$\bigcup_t\{t\}\times\mathcal M(\Gamma^{\rm ann};\dots;\gamma(t))$ with the multisections extending those over $\Sigma$, $\Sigma'$, and let $\frak K_{\gamma}$ be the count of their zero dimensional ones. Applying Proposition \ref{prop913} to the one dimensional ones,
the faces over $t = 0,1$ give the left hand side, the faces (D1), (D2) cancel and the faces (B1), (B2) give the right hand side.
\end{proof}

By the fattening (4) (\cite[Section 10]{linear}), for $\Sigma$ near $[\Sigma_1]$ (resp. $[\Sigma_2]$) the spaces at $C^{\rm ann}$ are identified with the fibers over $[\Sigma_1]$ (resp. $[\Sigma_2]$), and we choose the perturbations compatibly. We write $\frak I^{\Sigma_1}$ and
$\frak I^{\Sigma_2}$ for the corresponding operations. By Lemma \ref{lem19cob},
\begin{equation}\label{form19I12}
\frak I^{\Sigma_1}({\bf x},{\bf y}) = \frak I^{\Sigma_2}({\bf x},{\bf y})
\end{equation}
for Hochschild cycles ${\bf x}$, ${\bf y}$.

\subsection{The fiber over $[\Sigma_1]$}
\label{subsec;19Sigma1}

\begin{prop}\label{prop19Sigma1}
For Hochschild cycles ${\bf x}$, ${\bf y}$ we have
$$
\frak I^{\Sigma_1}({\bf x},{\bf y}) = \pm\,\langle\frak p({\bf x}),\frak p({\bf y})\rangle_{{\rm PD}_X},
$$
where $\frak p$ is the $A_{n,K,\ell_0}$ version of Section \ref{sec;OC}.
\end{prop}
\begin{proof}
At $[\Sigma_1]$ the circle $C^{\rm ann}$ is replaced by two vertices (disks) $v^1 \ni z^1_0$, $v^2 \ni z^2_0$ joined at their centers (the cone point in Figure \ref{fig19Sigma}) by the fiber product along the diagonal $\Delta_X$ of $X\times X$. Each of them,
together with the trees attached to it, is a tree with output (Definition \ref{defn18tree}) with $v_{\rm out} = v^1$, resp. $v^2$, and $v^i$ carries the Kuranishi structure of Subsection \ref{subsec;17cycles} with the node as the output $z^+_0$, by (2) of Subsection \ref{subsec;19annuli}.
As in Subsection \ref{subsec;17Sigma0}, we replace $\Delta_X$ by $\Pi_X = \sum_cQ^c\times Q_c$ through the chain $G_X$ with $\partial G_X = \Delta_X - \Pi_X$. Applying Proposition \ref{prop913} to the one dimensional spaces with $G_X$ at the node,
the faces over $\Delta_X$ and $\Pi_X$ give the difference of the counts with $\Delta_X$ and with $\Pi_X$, the faces (D1), (D2) cancel, and the faces (B1), (B2) give terms with $\delta_H{\bf x}$ or $\delta_H{\bf y}$, which vanish.
(There are no other faces, since $Q^c$, $Q_c$ are cycles and the sphere bubbles are of codimension two.) With $\Pi_X$ the space is the direct product, over $c$, of the spaces defining $\frak p({\bf x})$ with $Q^c$ at the output and $\frak p({\bf y})$
with $Q_c$ at the output, with the product multisections. By (\ref{form18pdef}) and since $\{Q^c\}$ and $\{Q_c\}$ are dual bases, the count is $\pm\langle\frak p({\bf x}),\frak p({\bf y})\rangle_{{\rm PD}_X}$ (\cite[Lemma 20.16]{AFOOO}).
\end{proof}

\subsection{The fiber over $[\Sigma_2]$}
\label{subsec;19Sigma2}

By (3) of Subsection \ref{subsec;19annuli}, at $[\Sigma_2]$ the circle $C^{\rm ann}$ is replaced by a cyclic chain of disks $D_1,\dots,D_m$ ($m \ge 2$) joined at boundary nodes, with $z^1_0$ and $z^2_0$ on two different disks
(Figure \ref{fig19ring}). The nodes are fiber products along $R$; on the diagonal component they are fiber products along $\Delta$. Thus the graph is no longer a tree: it is a graph with one cycle $C$ (Subsection \ref{subsec;19trees}),
$w_x$ and $w_y$ are the disks containing $z^1_0$ and $z^2_0$, and all the edges of $C$ carry $\Delta$.
The configurations with $m = 2$ are exactly those in which both arcs $\alpha_1$, $\alpha_2$ are of type $\Delta$: the cycle consists of $w_x = v^1$ and $w_y = v^2$ joined by the two nodes $n_1$, $n_2$.
The configurations with $m \ge 3$, in which an arc has two or more edges carrying $\Delta$, are of codimension $m-2 \ge 1$ in the fiber, and they appear in the proof of Proposition \ref{prop19Sigma2} (c) below.
The configuration with $m = 2$ is the counterpart of $\frak J(U)$ in \cite[Lemma 19.17]{AFOOO} (Subsection \ref{subsec;17Sigmaprime}): the two nodes are directly on the two disks containing $z^1_0$ and $z^2_0$. On the other hand, in (\ref{form19Z}) the
inputs $f^1$, $f^2$ and the outputs $f^{1\vee}$, $f^{2\vee}$ are at arbitrary positions of the trees defining the two operations $\frak m$. We compare them by the argument of Subsection \ref{subsec;17Sigmaprime}.

\begin{figure}[h]
\centering
\begin{tikzpicture}[scale=0.62]
\newcommand{\pane}[4]{%
\begin{scope}[shift={#1}]
\fill (-1.5,0) circle (2.5pt); \fill (1.5,0) circle (2.5pt);
\draw (-1.5,0) -- (-2.6,0); \draw (-2.6,0) circle (2.5pt); \node[left] at (-2.6,0) {\scriptsize $x_0$};
\draw (1.5,0) -- (0.7,0); \draw (0.7,0) circle (2.5pt); \node[left] at (0.7,0) {\scriptsize $y_0$};
#2
#3
\node at (0,-1.9) {#4};
\end{scope}}
\newcommand{\upD}{\draw (-1.5,0) .. controls (-0.8,1.1) and (0.8,1.1) .. (1.5,0); \node[above] at (0,0.82) {\scriptsize $\Delta$};}
\newcommand{\upH}{\draw (-1.5,0) -- (-0.6,0.9) -- (0.6,0.9) -- (1.5,0); \fill (-0.6,0.9) circle (2pt); \fill (0.6,0.9) circle (2pt);
\node[above left] at (-1.05,0.45) {\scriptsize $G$}; \node[above] at (0,0.9) {\scriptsize $G$}; \node[above right] at (1.05,0.45) {\scriptsize $G$};}
\newcommand{\upJ}{\draw (-1.5,0) -- (-0.6,0.9) -- (0.6,0.9) -- (1.5,0); \fill (-0.6,0.9) circle (2pt); \fill (0.6,0.9) circle (2pt);
\node[above left] at (-1.05,0.45) {\scriptsize $G$}; \node[above] at (0,0.9) {\scriptsize $\Pi$}; \node[above right] at (1.05,0.45) {\scriptsize $G$};}
\newcommand{\loD}{\draw (-1.5,0) .. controls (-0.8,-1.1) and (0.8,-1.1) .. (1.5,0); \node[below] at (0,-0.82) {\scriptsize $\Delta$};}
\newcommand{\loH}{\draw (-1.5,0) -- (-0.6,-0.9) -- (0.6,-0.9) -- (1.5,0); \fill (-0.6,-0.9) circle (2pt); \fill (0.6,-0.9) circle (2pt);
\node[below] at (0,-0.9) {\scriptsize $G$};}
\newcommand{\loJ}{\draw (-1.5,0) -- (-0.6,-0.9) -- (0.6,-0.9) -- (1.5,0); \fill (-0.6,-0.9) circle (2pt); \fill (0.6,-0.9) circle (2pt);
\node[below] at (0,-0.9) {\scriptsize $\Pi$};}
\pane{(0,0)}{\upD}{\loD}{$\frak I_{\Delta\Delta}$}
\pane{(6.5,0)}{\upH}{\loD}{$\frak I_{H\Delta}$}
\pane{(13,0)}{\upJ}{\loD}{$\frak I_{J\Delta}$}
\pane{(3.25,-4.5)}{\upJ}{\loH}{$\frak I_{JH}$}
\pane{(9.75,-4.5)}{\upJ}{\loJ}{$\frak I_{JJ}$}
\end{tikzpicture}
\caption{Some of the graphs defining $\frak I_{\star_1\star_2}$: the upper arc $\alpha_1$ is of type $\star_1$ and the lower arc $\alpha_2$ of type $\star_2$. The tree containing $x_0$ is attached to $w_x$ (left) on the outer side and 
the one containing $y_0$ to $w_y$ (right) on the inner side; the other trees attached to the vertices are omitted. In the types $H$ and $J$ the arcs may have any number of edges.}
\label{fig19IJJ}
\end{figure}
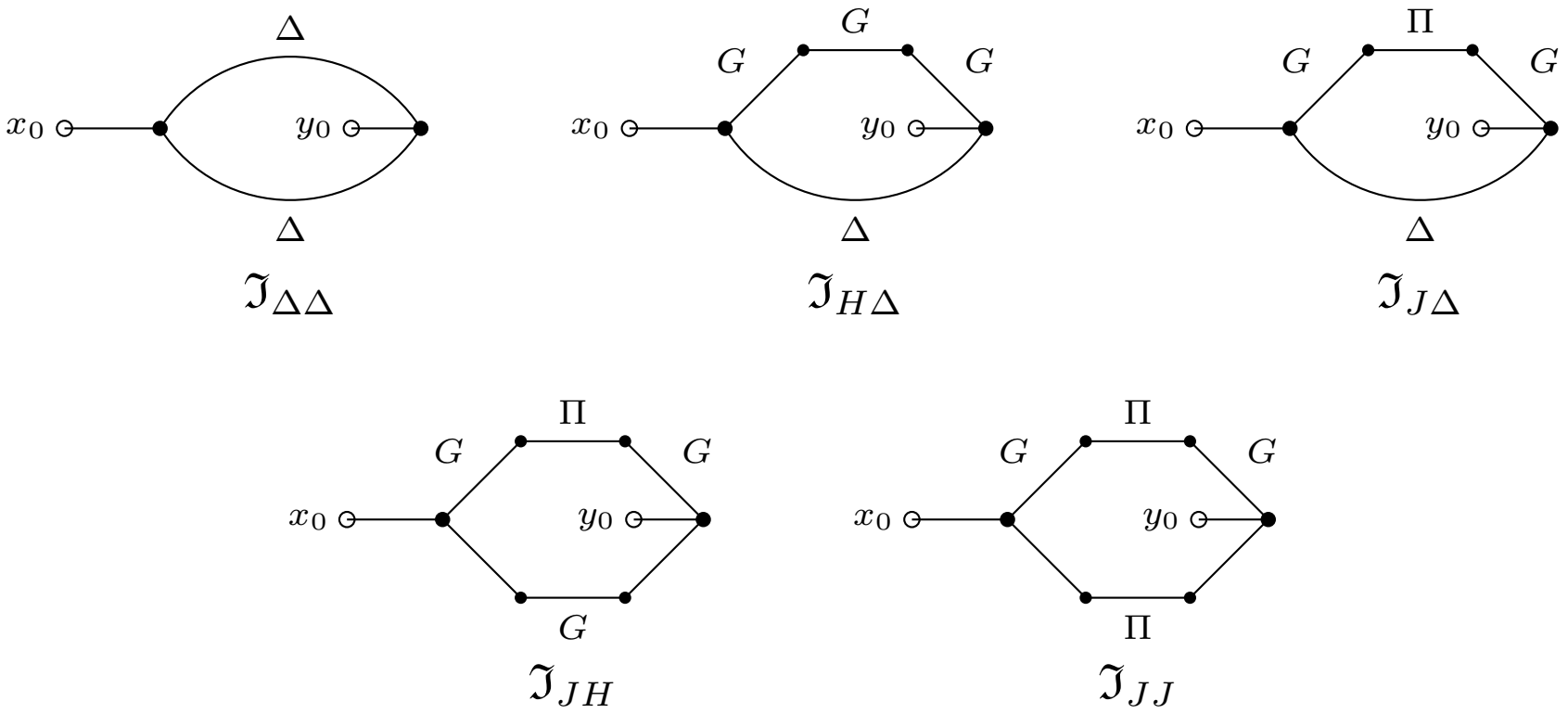

We use the graphs with one cycle of Subsection \ref{subsec;19trees}. For $\star_1,\star_2 \in \{\Delta,H,J\}$ let $\frak I_{\star_1\star_2}({\bf x},{\bf y})$ be the count of the zero dimensional spaces defined by such graphs with $\alpha_i$ of type $\star_i$
(in the bulk deformation form, summed over the graphs), with the multisections chosen by the same induction as before, compatible with the faces $\Delta$ and $\Pi$ of $G$ and with the products at the faces with $\Pi$. See Figure \ref{fig19IJJ}.

\begin{lem}\label{lem19DJ}
\begin{enumerate}
\item $\frak I^{\Sigma_2}({\bf x},{\bf y}) = \frak I_{\Delta\Delta}({\bf x},{\bf y})$.
\item $\frak I_{JJ}({\bf x},{\bf y}) = Z({\bf x},{\bf y})$.
\end{enumerate}
\end{lem}
\begin{proof}
(1) By the fattening (4) of Subsection \ref{subsec;19annuli}, $\frak I^{\Sigma_2}$ is the count of the zero dimensional spaces obtained from the fiber over $[\Sigma_2]$ with the trees attached.
The configurations with $m \ge 3$ are of positive codimension in the fiber and do not contribute to this count. The configurations with $m = 2$ are those of type $(\Delta,\Delta)$: the cycle $C$ has the two vertices $w_x = v^1$ and $w_y = v^2$
joined by the two edges $n_1 = \alpha_1$, $n_2 = \alpha_2$ carrying $\Delta$.
\par
(2) In the type $(J,J)$, cutting $C$ at the two edges carrying $\Pi = \sum_aP^a\times P_a$, we obtain two trees: the one containing $w_x$ (and $x_0$) and the one containing $w_y$ (and $y_0$). Each of them is a decorated ribbon tree
with bulk data (Definition \ref{defn17tree}) with one extra input $P_a$ at the end of one of the cut edges and the root $P^{a'}$ at the end of the other one. The tree containing $w_x$ has the exterior inputs
${\bf x}^{(H;2;1)}_{c_1}$ (the letters of ${\bf x}$ on it, which form a cyclically consecutive block containing $x_0$), the extra input and ${\bf y}^{(H;2;2)}_{c_2}$ (a block not containing $y_0$), and similarly for the other one.
Therefore its count is the coefficient $\langle\frak m({\bf x}^{(H;2;1)}_{c_1},f^1,{\bf y}^{(H;2;2)}_{c_2}),f^{2\vee}\rangle$, and that of the other one is $\langle\frak m({\bf x}^{(H;2;2)}_{c_1},f^2,{\bf y}^{(H;2;1)}_{c_2}),f^{1\vee}\rangle$
(on the switching components, the edges of $C$ are fiber products at points, and there is nothing to cut).
Conversely, given two such trees and the cut edges, gluing them gives a graph of type $(J,J)$ exactly once: the vertices $w_x$, $w_y$ are determined as the vertices where the paths from $x_0$, $y_0$ meet the cycle, and they lie on different
trees, so that each of the arcs $\alpha_1$, $\alpha_2$ contains exactly one of the cut edges. By the product structure of the multisections, $\frak I_{JJ}$ is (\ref{form19Z}), with the sign $+$, as in \cite[Lemma 20.17]{AFOOO}.
\end{proof}

\begin{figure}[h]
\centering
\begin{tikzpicture}[scale=0.52]
\newcommand{\upHs}{\draw (-1.5,0) -- (-0.6,0.9) -- (0.6,0.9) -- (1.5,0); \fill (-0.6,0.9) circle (2pt); \fill (0.6,0.9) circle (2pt);
\node[above] at (0,0.9) {\scriptsize $G$};}
\begin{scope}[shift={(0,0)}]
\fill (-1.5,0) circle (2.5pt); \fill (1.5,0) circle (2.5pt);
\draw (-1.5,0) -- (-2.6,0); \draw (-2.6,0) circle (2.5pt); \node[left] at (-2.6,0) {\scriptsize $x_0$};
\draw (1.5,0) -- (0.7,0); \draw (0.7,0) circle (2.5pt); \node[left] at (0.7,0) {\scriptsize $y_0$};
\upHs
\draw (-1.5,0) .. controls (-0.8,-1.1) and (0.8,-1.1) .. (1.5,0); \node[below] at (0,-0.82) {\scriptsize $\Delta$}; \node[above] at (0,-0.85) {\scriptsize $e_2$};
\draw[dashed] (-1.5,0) circle (0.3);
\node[above left] at (-1.5,0.2) {\scriptsize $w_x$}; \node[right] at (1.5,0) {\scriptsize $w_y$};
\node at (0,-2.2) {(A)};
\end{scope}
\node at (4.3,0) {$\longrightarrow$}; \node[above] at (4.3,0.15) {\scriptsize split $w_x$};
\begin{scope}[shift={(8.6,0)}]
\fill (-1.5,0) circle (2.5pt); \fill (1.5,0) circle (2.5pt); \fill (0,-1.0) circle (2.5pt);
\draw (-1.5,0) -- (-2.6,0); \draw (-2.6,0) circle (2.5pt); \node[left] at (-2.6,0) {\scriptsize $x_0$};
\draw (1.5,0) -- (0.7,0); \draw (0.7,0) circle (2.5pt); \node[left] at (0.7,0) {\scriptsize $y_0$};
\upHs
\draw (-1.5,0) -- (0,-1.0) -- (1.5,0);
\node[below left] at (-0.75,-0.5) {\scriptsize $f,\Delta$}; \node[below right] at (0.75,-0.5) {\scriptsize $e_2,\Delta$};
\node[below] at (0,-1.0) {\scriptsize $v''$}; \node[above left] at (-1.5,0) {\scriptsize $v'$}; \node[right] at (1.5,0) {\scriptsize $w_y$};
\node at (0,-2.2) {(B) the common face};
\end{scope}
\node at (12.9,0) {$\longleftarrow$}; \node[above] at (12.9,0.15) {\scriptsize split $w$};
\begin{scope}[shift={(17.2,0)}]
\fill (-1.5,0) circle (2.5pt); \fill (1.5,0) circle (2.5pt);
\draw (-1.5,0) -- (-2.6,0); \draw (-2.6,0) circle (2.5pt); \node[left] at (-2.6,0) {\scriptsize $x_0$};
\draw (1.5,0) -- (0.7,0); \draw (0.7,0) circle (2.5pt); \node[left] at (0.7,0) {\scriptsize $y_0$};
\upHs
\draw (-1.5,0) .. controls (-0.8,-1.1) and (0.8,-1.1) .. (1.5,0); \node[below] at (0,-0.82) {\scriptsize $\Delta$}; \node[above] at (0,-0.85) {\scriptsize $f$};
\draw[dashed] (1.5,0) circle (0.3);
\node[above left] at (-1.5,0) {\scriptsize $v'$}; \node[right] at (1.8,0) {\scriptsize $w$};
\node at (0,-2.2) {(C)};
\end{scope}
\end{tikzpicture}
\caption{The cancellation in (c) of the proof of Proposition \ref{prop19Sigma2} (1), when $f$ is on $\alpha_2$ (the upper arc $\alpha_1$, of type $H$, is drawn with one edge carrying $G$; the other trees are omitted). 
(A) A graph of type $(H,\Delta)$ with $\alpha_2 = \{e_2\}$; splitting $w_x$ (dashed) into $v'$ and $v''$ creates the new node $f$.
(C) A graph of type $(H,\Delta)$ with $\alpha_2 = \{f\}$, where $w$ is obtained by merging $v''$ and $w_y$; splitting $w$ (dashed) creates the new node $e_2$.
Both faces are the configuration (B) with the two nodes $f$ and $e_2$ on $\alpha_2$, and the roles of the two smoothing parameters are exchanged; hence they appear with opposite orientations.}
\label{fig19split}
\end{figure}
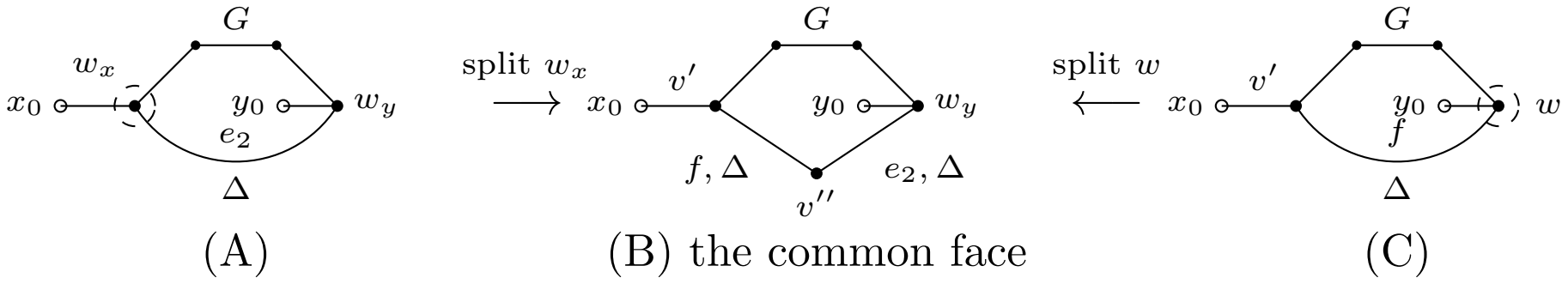

\begin{prop}\label{prop19Sigma2}
\begin{enumerate}
\item 
$$
\frak I_{\Delta\Delta}({\bf x},{\bf y}) - \frak I_{J\Delta}({\bf x},{\bf y}) = \mathscr K_1(\delta_H{\bf x},{\bf y}) + (-1)^{\deg'{\bf x}}\mathscr K_1({\bf x},\delta_H{\bf y}),
$$
where $\mathscr K_1 = \frak I_{H\Delta}$.
\item 
$$
\frak I_{J\Delta}({\bf x},{\bf y}) - \frak I_{JJ}({\bf x},{\bf y}) = \mathscr K_2(\delta_H{\bf x},{\bf y}) + (-1)^{\deg'{\bf x}}\mathscr K_2({\bf x},\delta_H{\bf y}),
$$
where $\mathscr K_2 = \frak I_{JH}$.
\end{enumerate}
In particular $\frak I^{\Sigma_2}({\bf x},{\bf y}) = Z({\bf x},{\bf y})$ for Hochschild cycles ${\bf x}$, ${\bf y}$ (compare \cite[Lemma 20.17]{AFOOO}).
\end{prop}
\begin{proof}
(1) We apply Proposition \ref{prop913} to the one dimensional spaces of type $(H,\Delta)$ and sum over the graphs. The boundary consists of the following parts.
\begin{enumerate}
\item[(a)] The face $\Delta$ of $G$ at an edge $e$ of $\alpha_1$. If $\alpha_1 = \{e\}$, this is the space of type $(\Delta,\Delta)$. It is not cancelled by any other face, since merging the two ends of $e$ would give $w_x = w_y$.
This gives $\frak I_{\Delta\Delta}$. Otherwise, merging the two ends of $e$ gives a graph of type $(H,\Delta)$ (if one of the ends is $w_x$ or $w_y$, the merged vertex is the new $w_x$ or $w_y$), and the face cancels with the face
(D1) or (D2) of this graph.
\item[(b)] The face $\Pi$ of $G$ at an edge of $\alpha_1$. These give the type $(J,\Delta)$, that is, $\frak I_{J\Delta}$.
\item[(c)] The faces (D1), (D2) at the vertices which are not cancelled in (a). The splitting of a vertex not on $C$, or of a vertex of $C$ which separates a part of the attached trees from both edges of $C$, cancels with
the face $\Delta$ of $G$ at an edge not on $C$ in the usual way. Consider the splitting of a vertex $v$ of $C$ into two disks $v'$, $v''$ joined by a new edge $f$ (carrying $\Delta$), with the two edges of $C$ at $v$ distributed to $v'$
and $v''$, so that $f$ becomes an edge of $C$. If $f$ is on $\alpha_1$ (that is, $v$ is an interior vertex of $\alpha_1$, or $v \in \{w_x,w_y\}$ and the part containing the end of the edge of $\alpha_1$ does not contain the path to $x_0$ resp. $y_0$),
the face cancels with the face $\Delta$ at $f$ of the graph of type $(H,\Delta)$ with $G$ at $f$, as in (a). If $f$ is on $\alpha_2$ (that is, $v \in \{w_x,w_y\}$ and the part containing the end of $\alpha_2$ does not contain the path to $x_0$ resp. $y_0$),
then $\alpha_2$ consists of two edges carrying $\Delta$; this configuration is also the face of the graph of type $(H,\Delta)$ obtained by merging the two ends of the other edge of $\alpha_2$, and the two faces cancel, as the corners of type (a)
in Section \ref{subsec;12glue} (the perturbations on them are chosen in the induction of Section \ref{sec;kuramulti} (2)); see Figure \ref{fig19split}. 
(The sign: the common face has two nodes, at $f$ and at the other edge $e_2$ of $\alpha_2$, and the two smoothing parameters appear in the opposite orders in the two descriptions as faces: in one of them the parameter of $f$ is that of the face 
and the parameter of $e_2$ is a parameter of the space whose face is taken, and in the other one conversely. Hence the two faces are identified with opposite orientations, and they cancel, as in the proof of Proposition \ref{prop17Sigmaprime}. 
This cancellation does not appear in \cite{AFOOO} only because here it takes place on the cycle $C$; the same cancellation for the edges not on a cycle appears in \cite{AFOOO}. 
The matching of the signs and of the orientations is local: it involves only the fiber products and the orientations near the edges $f$, $e_2$ and the vertices adjacent to them, and is therefore the same as in the cases checked in \cite{AFOOO}.)
\item[(d)] The faces (B1), (B2) at the edges not on $C$. They give the terms with $\delta_H$ applied to ${\bf x}$ or ${\bf y}$, that is, $\mathscr K_1(\delta_H{\bf x},{\bf y}) + (-1)^{\deg'{\bf x}}\mathscr K_1({\bf x},\delta_H{\bf y})$.
(A face (B1), (B2) at an edge not on $C$ is the direct product of the piece containing $C$ and a tree defining $\frak m$, attached to a cyclically consecutive block of the letters of ${\bf x}$ or of ${\bf y}$; if the block contains $x_0$ or $y_0$,
the vertex $w_x$ or $w_y$ is determined by the output of $\frak m$.)
\end{enumerate}
(2) is proved in the same way, using the one dimensional spaces of type $(J,H)$, with the roles of $\alpha_1$ and $\alpha_2$ exchanged: the face $\Delta$ at the edge of $\alpha_2$ when $\alpha_2$ has a single edge gives $\frak I_{J\Delta}$,
and the faces $\Pi$ at the edges of $\alpha_2$ give $\frak I_{JJ}$. In the type $(J,\cdot)$ the cycle is cut at the edge of $\alpha_1$ carrying $\Pi$, and the faces at the vertices adjacent to this edge are analyzed in the same way, with the
two ends of the cut edge playing the role of exterior vertices.
\par
The last statement follows from (1), (2) and Lemma \ref{lem19DJ}.
\end{proof}

\subsection{Proof of the Cardy relation}
\label{subsec;19proof}

\begin{proof}[Proof of Theorem \ref{thm14} (2)]
For the $A_{n,K,\ell_0}$ versions, (\ref{form19I12}), Proposition \ref{prop19Sigma1} and Proposition \ref{prop19Sigma2} give
$$
\langle\frak p({\bf x}),\frak p({\bf y})\rangle_{{\rm PD}_X} = \pm\,\frak I^{\Sigma_1}({\bf x},{\bf y}) = \pm\,\frak I^{\Sigma_2}({\bf x},{\bf y}) = \pm\,Z({\bf x},{\bf y})
$$
for Hochschild cycles ${\bf x}$, ${\bf y}$, with the total sign $(-1)^{n(n-1)/2}$ as in \cite[(20.15) and Subsection 21.1]{AFOOO}; 
the individual signs are those of \cite[Lemmas 20.16 and 20.17]{AFOOO} with the orientations of \cite[Section 21]{AFOOO}. Both sides depend only on the homology classes (by (\ref{form19Ichain}) and Theorem \ref{thm14} (1)).
For the $A_{\infty}$ versions we use the isomorphisms $\Psi^{(a)} : \frak m^{(\infty)} \to \frak m^{(a)}$ of Subsection \ref{subsec;17limit}: for Hochschild cycles ${\bf x}$, ${\bf y}$ of $\frak m^{(\infty)}$, the truncations at the level $a$ of
$\langle\frak p^{(\infty)}({\bf x}),\frak p^{(\infty)}({\bf y})\rangle_{{\rm PD}_X}$ and of $\langle\frak p^{(a)}(\Psi^{(a)}_*{\bf x}),\frak p^{(a)}(\Psi^{(a)}_*{\bf y})\rangle_{{\rm PD}_X}$ coincide (Lemma \ref{lem18limit}), and the truncations of $Z({\bf x},{\bf y})$ and
$Z^{(a)}(\Psi^{(a)}_*{\bf x},\Psi^{(a)}_*{\bf y})$ coincide by Remark \ref{lem19Zinv}. Since this holds for all $a$, we obtain (2) of Theorem \ref{thm14}. All the counts are rational.
\end{proof}

\begin{rem}\label{rem19compare}
In \cite{AFOOO}, the count at $[\Sigma_2]$ is directly $Z$ (\cite[Lemma 20.17]{AFOOO}), since there the two collections are transversal, the nodes are intersection points, and the forms on the disks are already in the canonical model
through the de Rham model and the map $\frak J$; in our situation the canonical model is built geometrically through the chain $G$, so the nodes at $[\Sigma_2]$ have to be moved to arbitrary positions in the trees, which is done by
Proposition \ref{prop19Sigma2}. The parts of Theorem \ref{thm14} involving the Connes operator $B$ are proved in Subsection \ref{subsec;19B}.
\end{rem}

In Subsection \ref{subsec;19B} we use $\frak p$ satisfying Theorem \ref{themp} (4), that is, vanishing when ${\bf e}$ is inserted, which is obtained from $\frak p$ by the modifications of Subsection \ref{subsec;18unit}.
The Cardy relation is preserved by these modifications:

\begin{prop}\label{prop19Cardyunit}
Let $\frak p'$ be the open-closed map satisfying Theorem \ref{themp} (4) obtained in Subsection \ref{subsec;18unit} (Proposition \ref{prop18unitcyc} or Lemma \ref{lem18unitobst} (1)), and $Z'$ the pairing (\ref{form19Z}) of the
filtered $A_{\infty}$ structure on which $\frak p'$ is defined. Then $\langle\frak p'({\bf x}),\frak p'({\bf y})\rangle_{{\rm PD}_X} = (-1)^{n(n-1)/2}Z'({\bf x},{\bf y})$ for Hochschild cycles ${\bf x}$, ${\bf y}$, as in Theorem \ref{thm14} (2).
\end{prop}
\begin{proof}
Both sides depend only on the Hochschild homology classes: the left hand side since $\frak p'$ is a chain map to a complex with the zero differential, and the right hand side by Theorem \ref{thm14} (1).
The modifications of Subsection \ref{subsec;18unit} are of the following two kinds, and we check that each of them preserves the relation.
\par
(i) {\it Change of the model.} The structure $\frak m$ is replaced by $\frak m' = \Psi_*\frak m$ for a cyclic unipotent $R^{\rm sup}$-linear isomorphism $\Psi : \frak m \to \frak m'$ over $\Q$, and $\frak p$ is replaced either by $\frak p\circ(\Psi^{-1})_*$
or by the open-closed map $\frak p_{\frak m'}$ defined from $\frak m'$ by (\ref{form18bulk}) (Proposition \ref{prop18unitcyc}). In the first case $\frak p\circ(\Psi^{-1})_*(\Psi_*{\bf x}) = \frak p({\bf x})$ trivially. In the second case 
$\frak p_{\frak m'}(\Psi_*{\bf x}) = \frak p({\bf x})$ for Hochschild cycles ${\bf x}$ of $\frak m$: we connect $\Psi$ with the identity by a cyclic pseudo-isotopy $\Psi^t$ (Lemma \ref{lem1314}); then, as in the proof of Theorem \ref{thm18indep}, 
the derivative of $\frak p_{\frak m^t}(\Psi^t_*{\bf x})$ in $t$ is of the form $Z_{\varphi^t}(\delta^t_H\Psi^t_*{\bf x})$ by (\ref{form18Zphi}), where $\varphi^t$ is a cyclic Hochschild cochain, and it vanishes since $\Psi^t_*{\bf x}$ is a cycle.
On the other hand $Z'(\Psi_*{\bf x},\Psi_*{\bf y}) = Z({\bf x},{\bf y})$ on the homology by Remark \ref{lem19Zinv}. Since $\Psi_*$ induces an isomorphism on the Hochschild homology, the relation for $\frak m$ and $\frak p$ implies that for $\frak m'$ and $\frak p'$.
\par
(ii) {\it Subtraction of a homotopy.} The structure is not changed, and $\frak p' = \frak p - h\circ\delta$ (Lemma \ref{lem18unitobst} (1)), where $\delta$ is the differential of the Connes complex $C^{\lambda}_*$.
Since the projection from the Hochschild complex to $C^{\lambda}_*$ is a chain map, $h(\delta{\bf x}) = 0$ for Hochschild cycles ${\bf x}$, so that $\frak p'({\bf x}) = \frak p({\bf x})$, and the relation for $\frak p'$ follows from that for $\frak p$.
The same holds for the $A_{n,K,\ell_0}$ versions and in the limit, as in the proof of Theorem \ref{thm14} (2) above.
\end{proof}

\subsection{The Connes operator}
\label{subsec;19B}

We prove the remaining parts of Theorem \ref{thm14}, which involve the Connes operator $B$. Here we use $\frak m = \frak m^{\frak b,(\infty)}$ in the cyclic and strictly unital form of Theorem \ref{thm17evenunit}
(recall that $\frak b$ consists of the classes of even degree), and $\frak p$ satisfying Theorem \ref{themp} (4) and (5) (Subsections \ref{subsec;18cyclic} and \ref{subsec;18unit}). By Proposition \ref{prop19Cardyunit}, the Cardy relation holds for this $\frak p$.
Following \cite[Definition 27.1]{AFOOO}, we define
\begin{equation}\label{form19B}
\begin{split}
B(x_0\otimes{\bf x}) &= \sum_{i=0}^k{\bf e}_{c_i}\otimes S_i(x_0\otimes{\bf x}),\\
S_i(x_0\otimes{\bf x}) &= (-1)^{*}x_i\otimes x_{i+1}\otimes\dots\otimes x_k\otimes x_0\otimes\dots\otimes x_{i-1},
\end{split}
\end{equation}
where ${\bf x} = x_1\otimes\dots\otimes x_k$, $x_i \in \mathcal L(c_i,c_{i+1})$, ${\bf e}_{c_i}$ is the strict unit of the object $c_i$, and $* = (\deg'x_i+\dots+\deg'x_k)(\deg'x_0+\dots+\deg'x_{i-1})$.
It is defined over $\Q$, since ${\bf e}_c$ is the fundamental class of the component $c$ of $\tilde L$, a rational (in fact integral) class. On the normalized Hochschild complex, $(\delta_H + uB)^2 = 0$ (\cite[Definition 27.1]{AFOOO}, \cite{Loday}).

\begin{prop}\label{prop19pB}
$\frak p\circ B = 0$. That is, Theorem \ref{thm14} (3) holds.
\end{prop}
\begin{proof}
Each term ${\bf e}_{c_i}\otimes S_i(x_0\otimes{\bf x})$ has length $k+2 \ge 2$. By the cyclic symmetry, Theorem \ref{themp} (5), $\frak p({\bf e}_{c_i}\otimes S_i(x_0\otimes{\bf x}))$ is, up to sign, the value of $\frak p$ on a Hochschild chain of the same
length in which ${\bf e}_{c_i}$ is at the last position. This vanishes by the unitality, Theorem \ref{themp} (4) (\cite[Lemma 27.2]{AFOOO}).
\end{proof}

\begin{prop}\label{prop19ZB}
$Z(B{\bf x},{\bf y}) + (-1)^{\deg'{\bf x}}Z({\bf x},B{\bf y}) = 0$. That is, the second formula of Theorem \ref{thm14} (1) holds.
\end{prop}
\begin{proof}
This is \cite[Lemma 27.5]{AFOOO} (with the same sign), and the proof is algebraic; we only use that $\frak m$ is cyclic and strictly unital. (The curvature $\frak m_0 = c\,{\bf e}$ of a weak bounding cochain does not contribute, since each operation $\frak m$ in (\ref{form19Z}) has the input $f$.) By the strict unitality, $\frak m_k(\dots,{\bf e},\dots) = 0$ for $k \ne 2$ and $\frak m_2({\bf e},z) = \pm z = \pm\frak m_2(z,{\bf e})$.
Consider $Z({\bf e}_{c_i}\otimes S_i({\bf x}),{\bf y})$ in (\ref{form19Z}). The unit ${\bf e}_{c_i}$ is the $0$-th letter, so it belongs to the block ${\bf x}'^{(H;2;1)}$, which is an input of the first operation $\frak m$ in (\ref{form19Z}).
Hence only the terms with $\frak m = \frak m_2$ and inputs ${\bf e}_{c_i}$ and $f^1$ survive, that is, ${\bf x}'^{(H;2;1)} = {\bf e}_{c_i}$ and ${\bf y}^{(H;2;2)}$ is empty, so that ${\bf x}'^{(H;2;2)} = S_i({\bf x})$ and ${\bf y}^{(H;2;1)}$ runs over the cyclic rotations $S_j({\bf y})$.
Using $\sum_{f^2}\langle\frak m_2({\bf e},f^1),f^{2\vee}\rangle f^2 = \pm f^1$ (by the duality of the bases, \cite[Lemma 20.3]{AFOOO}), we obtain
$$
Z(B{\bf x},{\bf y}) = \sum_{i,j}\sum_f\pm\,\big\langle\frak m(S_i({\bf x}),f,S_j({\bf y})),f^{\vee}\big\rangle .
$$
The same computation, with the roles of ${\bf x}$ and ${\bf y}$ exchanged (the unit is now in the block ${\bf y}'^{(H;2;1)}$, an input of the second operation $\frak m$), gives the same sum for $Z({\bf x},B{\bf y})$, with the opposite sign
$(-1)^{\deg'{\bf x}+1}$ after the Koszul sign of moving $B$ (of odd degree) across ${\bf x}$. Here we use the cyclic symmetry of $\frak m$ to identify $\langle f,\frak m(\dots)\rangle$ with $\pm\langle\frak m(\dots),f^{\vee}\rangle$ for the dual bases.
\end{proof}

As in \cite[Section 27]{AFOOO}, Proposition \ref{prop19ZB} implies that $Z$ extends to the pairing
$$
\widehat Z : HC^-_*(\mathcal L;\Lambda^{\Q}_0)\otimes HC^-_*(\mathcal L;\Lambda^{\Q}_0) \to \Lambda^{\Q}_0[[u]],\qquad \widehat Z(u{\bf x},{\bf y}) = -\widehat Z({\bf x},u{\bf y}) = u\widehat Z({\bf x},{\bf y}),
$$
on the negative cyclic homology, defined over $\Q$, and Proposition \ref{prop19pB} implies that $\frak p\otimes{\rm id} : CC^-_*(\mathcal L) \to H(X;\Lambda^{\Q}_0)[[u]]$ is a chain map (\cite[Lemmas 27.2 and 27.3]{AFOOO}).
In particular, if $\frak p$ is an isomorphism over $\Lambda^{\Q}$, the Hodge-to-de Rham spectral sequence of $\mathcal L$ degenerates at the $E_2$ level, over $\Q$ (\cite[Theorem 1.17]{AFOOO}).

\section{Completion of the proof}
\label{sec;completion}

\subsection{Bulk deformations, split generation and Hodge-to-de Rham degeneration}
\label{subsec;20split}

\begin{proof}[Proof of Theorem \ref{thm25}]
The constructions of Sections \ref{sec;CO}--\ref{sec;cardy} are carried out with the universal bulk deformation $\frak b = \sum_br_bQ_b$, linearly over the ring $R^{\rm sup}$ of the formal variables $r_b$, which is defined over $\Q$.
Let $\frak b = \frak b_{2,0} + \frak b_+$ be defined over $\F_1$ (Definition \ref{defn24}). We treat the two parts separately.
\par
(a) The part $\frak b_{2,0}$ is taken into account by the weight (\ref{form2b20weight}), using the lift $\tilde{\frak b}_{2,0} = \sum_j\tilde x_j\tilde e_j$ of $\frak b_{2,0}$ which is a part of the data of the objects (Section \ref{sec;defformain}), with $e^{\tilde x_j} \in \F_2$. It remains to define the pairing $\tilde e_j\cap u$ for the polygons $u$ of the immersed case and to check that the weight is compatible with the constructions.
We represent $\tilde e_j$ by integral relative cocycles $(\epsilon_j,\eta_j)$ ($\epsilon_j$ a singular $2$-cocycle on $X$, $\eta_j$ a $1$-cochain on $\tilde L$ with $\delta\eta_j = \epsilon_j\vert_{\tilde L}$), and for a polygon $u$ (a disk with boundary on $L$, lifting to $\tilde L$ outside the corners) put
$$
\tilde e_j\cap u = \langle\epsilon_j,u\rangle - \langle\eta_j,\partial u\rangle \in \Z,
$$
where $\partial u$ is the union of the boundary arcs in $\tilde L$. This is invariant under the deformations of $u$ with the corners fixed (by the cocycle conditions), hence locally constant on the moduli spaces, and it is additive under the gluing at the nodes and at the corners
(the corners contribute nothing, and the arcs are concatenated). The weight $\prod_j(e^{\tilde x_j})^{\tilde e_j\cap u}$ is therefore a locally constant multiplicative weight with values in $\F_2$; for $\sigma \in Gal(\F_2/\F_1)$ the weight defined by $\sigma(\tilde{\frak b}_{2,0})$ is $\sigma$ applied to it. It is handled in the same way as the
holonomies of the local systems in Subsection \ref{subsec;12local}: all the counts are multiplied by these weights, and the arguments of Sections \ref{sec;Ank}--\ref{sec;cardy} apply without change. For the spheres (in the Gromov-Witten invariants of Sections \ref{sec;CO}--\ref{sec;cardy})
the weight is $\prod_i(e^{x_i})^{e_i\cap\alpha} \in \F_1$, which is compatible with the relative one under the gluing of a sphere to a disk (Section \ref{sec;defformain}), and is fixed by $Gal(\F_2/\F_1)$.
\par
(b) The part $\frak b_+$ is obtained by specializing the universal bulk deformation: write $\frak b_+ = \sum_bw_bQ_b$ with $w_b \in \Lambda^{\F_1}_+$ if $\deg Q_b = 2$ and $w_b \in \Lambda^{\F_1}_0$ if $\deg Q_b \ge 4$ (we ignore the classes of degree $0$, which only shift $\frak m_0$), and consider the
specialization $r_b \mapsto w_b$. We show that it is well-defined on all the operations and on all the $R^{\rm sup}$-linear maps appearing in the constructions, componentwise in the energy and the number of the boundary inputs.
\par
For the variables $r_b$ with $\deg Q_b = 2$ this follows from the $T$-adic convergence, since $w_b \in \Lambda_+$: a monomial of degree $m$ in these variables is specialized to an element of energy $\ge m\min_b\frak v_T(w_b)$.
For the variables with $\deg Q_b = 2d \ge 4$ we use the degrees. Put $w(r^{\alpha}) = \sum_b\alpha_b(\deg Q_b - 2)$ (the sum over the variables of degree $\ge 4$), so that $w(r_b) \ge 2$.
\begin{enumerate}
\item A geometric component of energy $\lambda$ with $k$ boundary inputs and the bulk inputs $Q_{b_1},\dots,Q_{b_{\ell}}$ comes from a space of virtual dimension $n + \mu(\beta) + k - 2 + \sum_j(2 - \deg Q_{b_j}) - (\text{the codimensions of the inputs})$, which must be $\ge 0$
(compare \cite[Lemma 19.9]{AFOOO} and \cite{fooo:toric2}). Hence $w(r^{\alpha}) \le n + \mu(\beta) + k$, and $\mu(\beta)$ is bounded for $\omega(\beta) \le \lambda$ by Gromov compactness.
\item The energy zero part is classical (constant maps, $\mu = 0$), and it is $\Z$-graded, with $\deg r_b = 2 - \deg Q_b$. An energy zero component with the monomial $r^{\alpha}$ raises the cohomological degree on $H(\tilde L)$ (or on $H(R)$) by $w(r^{\alpha})$ (up to the shift
by $k$), so it vanishes if $w(r^{\alpha}) > n + k$. This holds also for the compositions of the energy zero components and for the primitives chosen in the inductive constructions (Sections \ref{sec;unit}, \ref{sec;homologicalalgebra}), which we choose homogeneous of the
correct degree.
\item A component of energy $\lambda$ of an $R^{\rm sup}$-linear map appearing in the constructions (the structures, the isomorphisms, the homotopies, the modifications) is a finite sum of compositions of geometric components of positive energy (at most $\lambda/\lambda_*$ of them,
where $\lambda_*$ is the energy gap) and of energy zero components, and of primitives chosen at each step. By (1) and (2), the monomials $r^{\alpha}$ occurring in it satisfy $w(r^{\alpha}) \le C(\lambda,k)$ for a constant $C(\lambda,k)$.
\end{enumerate}
Therefore, for each component, only finitely many monomials in the variables of degree $\ge 4$ occur, and the specialization is a finite sum, convergent in the $T$-adic topology with respect to the variables of degree $2$. It is compatible with the compositions,
so that the specialized structures, operations and maps satisfy the same relations. Since $\frak b_+$ consists of the classes of even degree, the specialization factors through $R^{\rm ev}$, and Theorem \ref{thm17evenunit} gives a cyclic and strictly unital structure.
The specialization of the structures, of the operations $\frak q$, $\frak p$, $Z$, and of all the isomorphisms, homotopies and modifications in their constructions (which are $R^{\rm sup}$-linear and defined over $\Q$, Definition \ref{defn18Linftyhomotopy}) gives the corresponding objects
over $\Lambda^{\F_1}_0$.
\par
(c) We then insert the bounding cochains, which are defined over $\F_2$, as in Subsections \ref{subsec;16completion}, \ref{subsec;17galois} and \ref{subsec;18galois}. Since all the operations before inserting $b$ are defined over $\F_1$, every
$\sigma \in Gal(\F_2/\F_1)$ acts on them through the coefficients and maps $b$ to $b^{\sigma}$, and the arguments there (Step 6 of Subsection \ref{subsec;16completion}, Subsection \ref{subsec;17galois}, Proposition \ref{prop18pb} (3)) apply verbatim
with $(\Q,\F)$ replaced by $(\F_1,\F_2)$. This proves Theorems \ref{thm11}, \ref{theorem12}, \ref{themp} and \ref{thm14} in this situation, and Theorem \ref{thm15} follows from them as in Subsection \ref{subsec;20split}.
\end{proof}

\begin{proof}[Proof of Theorem \ref{thm15}]
All the ingredients used in the proof of \cite[Theorem 1.8]{AFOOO} (\cite[Sections 23 and 24]{AFOOO}) have been established in our situation: the cyclic filtered $A_{\infty}$ category over $\Q$ (Theorem \ref{thm11}),
the closed-open map $\frak q$ and its properties (Theorem \ref{theorem12}, Section \ref{sec;CO}), the open-closed map $\frak p$ and its properties (Theorem \ref{themp}, Section \ref{sec;OC}), and the Cardy relation (Theorem \ref{thm14}, Section \ref{sec;cardy}).
We apply them to the collection ${\bf L}_+$, which is invariant under ${\rm Gal}(\F/\Q)$, so that $\mathcal L_+$ is defined over $\Lambda^{\F}_0$ by Theorem \ref{thm11}. Then the proof of Theorem \ref{thm15} is exactly the same as that of
\cite[Theorem 1.8]{AFOOO}. (In \cite{AFOOO} the Cardy relation is used for the pair of the collections ${\bf L}$ and $\{U\}$, which are assumed to be transversal (\cite[Assumption 20.1]{AFOOO}); here we use Theorem \ref{thm14} for the
category $\mathcal L_+$, which contains both, and no transversality between them is needed, see Section \ref{sec;cardy}.)
\end{proof}

We can also generalize \cite[Theorem 1.17]{AFOOO} to our situation.

\begin{thm}\label{thm20HdR}
In the situation of Theorem \ref{thm15}, there exists a canonical isomorphism
$$
HC^-_*(\mathcal L,\mathcal L)/(u^n) \cong H(X;\Lambda^{\Q})\otimes\Lambda^{\Q}[[u]]/(u^n),
$$
where $HC^-_*(\mathcal L,\mathcal L)$ is the negative cyclic homology over $\Lambda^{\Q}$. In other words, the Hodge-to-de Rham spectral sequence of $\mathcal L\otimes\Lambda^{\Q}$ degenerates at the $E_2$ level.
\end{thm}

\begin{proof}
Everything needed for the proof of \cite[Theorem 1.17]{AFOOO} (\cite[Section 27]{AFOOO}) has been established in our situation over $\Q$: in particular
Theorems \ref{theorem12}, \ref{themp} and \ref{thm14}, including $\frak p\circ B = 0$ and the compatibility of $Z$ with $B$ (Subsection \ref{subsec;19B}). Therefore the proof is exactly the same as that in \cite{AFOOO}.
\end{proof}

\begin{rem}\label{rem20smooth}
\cite[Theorem 1.16]{AFOOO} states that, in the situation of Theorem \ref{thm15}, the filtered $A_{\infty}$ category is cohomologically smooth in the sense of \cite{KoSo}. Its proof in \cite[Section 26]{AFOOO} uses, in addition,
the filtered $A_{\infty}$ bimodules obtained from the Lagrangian correspondences (pseudo-holomorphic quilts) and a variant of the Cardy relation for them (\cite[Subsection 26.6]{AFOOO}).
If we perform the construction of these bimodules over $\Q$ by the method of this paper, the same proof as in \cite[Section 26]{AFOOO} shows that $\mathcal L\otimes\Lambda^{\Q}$ is cohomologically smooth.
This involves nothing essentially new, but it is lengthy, so we do not carry it out in this paper.
\end{rem}

\subsection{Proofs of Theorems \ref{thm5Zm}, \ref{thm5combined} and \ref{thm5OCQ}}
\label{subsec;5proofs}

The proofs are the same as in \cite[Section 3]{fukaya:galois}, applied to the canonical model of Theorem \ref{thm11} with local systems (Subsection \ref{subsec;12local}). The only point which needs care is the
normalization of the energies at the switching points (\cite[Definition 3.3]{fukaya:galois}).
\par
{\it Step 1: the prequantum bundle on $\tilde L$.} Let $\tilde L = \coprod_i\tilde L_i$. Since each $L_i$ is $m$-rational, the flat bundle $\mathcal P_i = (\mathcal P,\nabla)\vert_{\tilde L_i}$ has holonomy in $\mu_m$.
We fix a base point $x_i \in \tilde L_i$ and a unit vector $v_{x_i} \in \mathcal P_{x_i}$, and for each point $q \in \tilde L_i$ which is a preimage of a switching point we choose a path from $x_i$ to $q$ and let
$v_q$ be the parallel transport of $v_{x_i}$, multiplied by an element of $\mu_m$ to be fixed below. Then the parallel transport of $\mathcal P_i$ along any path in $\tilde L_i$ between two such points (or $x_i$) maps $v$ to an element of $\mu_m\cdot v$.
In particular $\mathcal P_i$ has a canonical structure of a flat $\Q(\mu_m)$-line bundle (the $\Q(\mu_m)$-multiples of the transports of $v_{x_i}$), and $v_q$ are bases of it.
\par
Let $p$ be a switching generator, that is, a point $(q_-,q_+)$ of $R\setminus\Delta$. Since $i_L(q_-) = i_L(q_+)$, the fibers $\mathcal P_{q_-}$ and $\mathcal P_{q_+}$ are the same fiber of $\mathcal P$, and
$v_{q_+} = \lambda_p v_{q_-}$ for some $\lambda_p \in U(1)$. We choose $c(p) \in [0,1/m)$ and $a_p \in \Z/m\Z$ with
\begin{equation}\label{form5cp}
e^{2\pi\sqrt{-1}c(p)} = \zeta^{a_p}\lambda_p,\qquad \zeta = e^{2\pi\sqrt{-1}/m}.
\end{equation}
(This is the analogue of $E(\beta^p)$ in \cite[Definition 3.3]{fukaya:galois}.)

\begin{lem}\label{lem5Eprime}
Consider a disk $u : (D^2,\partial D^2) \to (X,L)$ with boundary marked points $z_0,\dots,z_k$ (counter-clockwise), whose boundary lifts to $\tilde L$ outside the marked points, with switching at the marked points $z_i$ for $i \in S$ (with the switching generators $p_i$) and
no switching at the others. Put
$$
E'(u) = \omega(u) - c(p_0) + \sum_{i \in S,\, i \ne 0}c(p_i)
$$
(where $c(p_0) = 0$ if $0 \notin S$). Then $E'(u) \in \frac1m\Z$, and $e^{2\pi\sqrt{-1}E'(u)}$ is equal to the holonomy of $\mathcal P$ along $\partial u$ computed with the bases $v_q$ at the corners, multiplied by $\zeta^{a_{p_0} - \sum_{i\ne 0}a_{p_i}}$.
\end{lem}
\begin{proof}
As in (\ref{form5chiL}) (\cite[(17), (18) and Lemma 3.7]{fukaya:galois}), $e^{2\pi\sqrt{-1}\omega(u)}$ is the holonomy of $\mathcal P$ along the closed curve $u(\partial D^2)$. We compute it by the parallel transports along the arcs, which lie in
the components $\tilde L_i$, using the bases $v_q$ at the corners. The transports along the arcs give elements of $\mu_m$, and at the corner $z_i$ the identification of the fibers gives $\lambda_{p_i}$ at an input and $\lambda_{p_0}^{-1}$ at the output, with the convention of the switching generators (the boundary of $u$, going counter-clockwise, passes from $q_-$ to $q_+$ at an input 
and from $q_+$ to $q_-$ at the output); this matches the signs of $c(p_i)$ in $E'(u)$. (The statement $E'(u) \in \frac1m\Z$ does not depend on this convention.) By (\ref{form5cp}) we obtain the formula, and since the product of the transports is in $\mu_m$, $E'(u) \in \frac1m\Z$.
\end{proof}

{\it Step 2: the category over $\C[[T^{1/m}]]$.} We take the canonical model of Theorem \ref{thm11} with the local systems of Subsection \ref{subsec;12local} (over $\C$, or over $\mathbb F$ in Situation \ref{situ47}), and
we replace the basis $[p]$ of the switching components by
$$
[p]' = T^{c(p)}[p].
$$
The bases of the diagonal components are not changed. The structure constants of $\frak m_k$ in this basis are sums over the decorated ribbon trees of the rational counts, the factors of the local systems, and $T^{\lambda}$
with $\lambda = \sum_v\omega(\beta(v)) - c(p_{\rm out}) + \sum c(p_{\rm in})$, where $p_{\rm out}$, $p_{\rm in}$ are the switching generators at the exterior vertices. At an interior edge of switching type the output generator of the
child vertex and the input generator of the parent vertex are the same $p$, so that $c(p)$ cancels. Hence $\lambda = \sum_vE'(u_v)$ by Lemma \ref{lem5Eprime} applied to each vertex, and $\lambda \in \frac1m\Z$.
Moreover $\lambda \ge \omega - c(p_{\rm out}) > -1/m$, hence $\lambda \ge 0$. Therefore the structure constants are in $\C[[T^{1/m}]]$ (they are in $\Q[[T^{1/m}]]$ times the factors of the local systems). Since the bounding cochains are
$T$-$m$-rational, the deformation by them is defined over $\C[[T^{1/m}]]$ (over $\mathbb F[[T^{1/m}]]$ in Situation \ref{situ47}). This defines ${\rm Fuk}(\mathbb L;\C[[T^{1/m}]])$.
The cyclic pairing becomes $\langle[p]',[p^{\vee}]'\rangle = T^{c(p)+c(p^{\vee})}\langle[p],[p^{\vee}]\rangle$, with $c(p)+c(p^{\vee}) \in \{0,1/m\}$ by (\ref{form5cp}); it is nondegenerate over $\C[T^{-1},T^{1/m}]]$.
This is \cite[Propositions 2.1 and 2.2]{fukaya:galois} in our situation.
\par
{\it Step 3: the $\Z_m$ action (proof of Theorem \ref{thm5Zm}).} For an object $c = (L_i,b)$ we put $c^{\rho} = (L_i,b^{\rho})$, where the local system is $\mathcal L_{c^{\rho}} = \mathcal L_c\otimes\mathcal P_i$ with the bases $f_q\otimes v_q$, and
$b^{\rho}_+ = \rho(b_+)$ (this is (\ref{form5rho}); compare $\mathcal L^{\rho} = \mathcal L\otimes\xi\vert_L$ in \cite[(8)]{fukaya:galois}). Then $\mathcal L_{c^{\rho}c'^{\rho}} = \mathcal L_{cc'}$ canonically. We define
$\rho : {\rm Fuk}(c,c') \to {\rm Fuk}(c^{\rho},c'^{\rho})$ by
$$
\rho(x\,P) = \rho(x)\,P,\qquad \rho(x\,[p]') = \zeta^{a_p}\rho(x)\,[p]',
$$
for $x \in \C[[T^{1/m}]]$, $P$ in the diagonal part $H(\tilde L;\mathcal L_{cc'})$ and $[p]'$ a switching generator, where $\rho(x)$ is $T^{1/m} \mapsto \zeta T^{1/m}$.
We claim $\rho\circ\frak m_k = \frak m_k\circ(\rho\otimes\dots\otimes\rho)$, where on the right hand side $\frak m_k$ is that of the objects $c^{\rho}_i$.
Indeed, consider a term of $\frak m_k$ given by a decorated ribbon tree. The rational count does not depend on the local systems. The factor of the local systems for $c^{\rho}_i$ is that for $c_i$ multiplied by the holonomy of $\mathcal P$ along the
boundaries of the disks computed with the bases $v_q$, which is $\prod_ve^{2\pi\sqrt{-1}E'(u_v)}\cdot\zeta^{\sum a_{p_{\rm in}} - a_{p_{\rm out}}}$ by Lemma \ref{lem5Eprime} (the contributions of the interior edges cancel as in Step 2).
On the other hand $\rho(T^{\lambda}) = e^{2\pi\sqrt{-1}\lambda}T^{\lambda}$ with $\lambda = \sum_vE'(u_v)$. Hence the term for $c^{\rho}_i$ is obtained from that for $c_i$ by applying $\rho$ to the coefficient and multiplying by $\zeta^{\sum a_{p_{\rm in}} - a_{p_{\rm out}}}$,
which is the claim. The same holds after the deformation by the bounding cochains, since $b^{\rho}_+ = \rho(b_+)$ and the degree one part is absorbed in the local systems. (This is \cite[Lemma 3.3 and Proposition 3.6]{fukaya:galois}.)
\par
Finally, $\rho^m = {\rm id}$: $\rho^m$ is the identity on $\C[[T^{1/m}]]$ and on the generators (since $\zeta^{ma_p} = 1$), and $\mathcal L_c\otimes\mathcal P_i^{\otimes m} = \mathcal L_c$ with the bases $f_q\otimes v_q^{\otimes m}$ identified with $f_q$, since
$\mathcal P_i^{\otimes m}$ has trivial holonomy and $v_q^{\otimes m}$ is the parallel transport of $v_{x_i}^{\otimes m}$ (the factors in $\mu_m$ disappear). Thus we obtain the $\Z_m$ action.
\par
{\it Step 4: the combined action (proof of Theorem \ref{thm5combined}).} In Situation \ref{situ47}, $\zeta \in \mathbb F$, the local systems $\mathcal L_c$ and $\mathcal P_i$ are flat $\mathbb F$-line bundles, and the construction of Subsection \ref{subsec;12local}
gives the action of ${\rm Gal}(\mathbb F/\Q)$ by $\sigma(x\,P) = \sigma(x)\,\sigma(P)$, $\sigma(x\,[p]') = \sigma(x)\,[p]'$ (the rescaling by $T^{c(p)}$ commutes with $\sigma$), and $c \mapsto c^{\sigma}$ with $\mathcal L_{c^{\sigma}} = \sigma(\mathcal L_c)$.
It remains to check $\sigma\rho\sigma^{-1} = \rho^{\chi(\sigma)}$, where $\chi : {\rm Gal}(\mathbb F/\Q) \to (\Z/m\Z)^*$ is the cyclotomic character, $\sigma(\zeta) = \zeta^{\chi(\sigma)}$.
On the coefficients this is the computation for the Galois group of $\mathbb F[T^{-1},T^{1/m}]]$ above. On the objects, $\sigma(\mathcal P_i)$ is the flat $\mathbb F$-line bundle with holonomy $\sigma\circ{\rm hol} = {\rm hol}^{\chi(\sigma)}$, and the isomorphism
$\sigma(\mathcal P_i) \cong \mathcal P_i^{\otimes\chi(\sigma)}$ sending $\sigma(v_{x_i})$ to $v_{x_i}^{\otimes\chi(\sigma)}$ sends $\sigma(v_q)$ to $v_q^{\otimes\chi(\sigma)}$ (both sides are obtained by the same transports and the same factors $\zeta^{\pm}$, raised to the power $\chi(\sigma)$).
On the generators, $\sigma\rho\sigma^{-1}([p]') = \sigma(\zeta^{a_p})[p]' = \zeta^{\chi(\sigma)a_p}[p]' = \rho^{\chi(\sigma)}([p]')$. Hence $\rho$ and ${\rm Gal}(\mathbb F/\Q)$ generate an action of $\Z_m\rtimes{\rm Gal}(\mathbb F/\Q)$, which is the Galois group
${\rm Gal}(\mathbb F[T^{-1},T^{1/m}]]/\Q[T^{-1},T]])$.
\par
{\it Step 5: the open-closed and closed-open maps (proof of Theorem \ref{thm5OCQ}).} The operations $\frak q$ and $\frak p$ of Sections \ref{sec;CO} and \ref{sec;OC} are defined by the decorated ribbon trees with interior marked points, with the cycles $Q_b$, $Q^c$ of $X$
defined over $\Q$. Lemma \ref{lem5Eprime} and Steps 2 and 3 apply without change (the interior marked points do not affect the boundary holonomy), and $\rho$ acts on $H(X;\mathbb F[T^{-1},T^{1/m}]])$ through the coefficients, so that
$\frak q$ and $\frak p$ are $\rho$-equivariant (compare the last statement of Lemma \ref{lem5rhoext}). They are ${\rm Gal}(\mathbb F/\Q)$-equivariant by Theorems \ref{theorem12} and \ref{themp}. Hence they are equivariant under
${\rm Gal}(\mathbb F[T^{-1},T^{1/m}]]/\Q[T^{-1},T]])$. Since $\mathbb F[T^{-1},T^{1/m}]]$ is a finite Galois extension of $\Q[T^{-1},T]]$ with this Galois group, Galois descent gives the $\Q[T^{-1},T]]$-structures on the Hochschild
homology and cohomology (the invariants of the semi-linear action), and $\frak p$, $\frak q$ map them to $H(X;\Q[T^{-1},T]])$ and from it, respectively. 
(This also covers the switching points between a component $\tilde L_i$ and itself, included in Step 1 with $q_-$, $q_+$ in the same component. The orientations of the moduli spaces do not enter: $\rho$ only multiplies the coefficient of each count by a root of unity.)
\qed

\mychapter{4}{Appendix}

\section{Comparison with the de Rham model}
\label{sec;comparison}

In this section we prove Assumption \ref{assump;unitcomp}, which is used in Section \ref{sec;unit} to show the vanishing of the obstructions
to the cyclic strict unitality when $n$ is even, and Assumptions \ref{assump17comp} and \ref{assump18comp}, which are used in Sections \ref{sec;CO} and \ref{sec;OC} (Subsections \ref{subsec;21bulk} and \ref{subsec;21out}).
We work over $\R$ in this section. Over $\R$ we may use CF-perturbations (\cite{springer}), and then the transversality problems in
Sections \ref{sec;Ainfty} and \ref{sec;selfglue} disappear.
The structure with which we compare is the one in \cite{AFOOO}, which is constructed for immersed Lagrangian submanifolds and is cyclic and strictly unital.

\begin{thm}\label{thm;comparison}
For each $(n,K)$, there exists a cyclic unipotent $A_{n,K}$ isomorphism defined over $\R$ from $\frak m^{(n,K)}\otimes_{\Q}\R$ to the restriction to $I_{n,K}$
of the cyclic, strictly unital, $\mathcal G$-gapped filtered $A_{\infty}$ structure on $H(R;\R)$ constructed in \cite{AFOOO}.
In particular Assumption \ref{assump;unitcomp} holds.
\end{thm}
The structure of \cite{AFOOO} referred to here is the canonical model of \cite[Lemmas 12.3, 12.4 and Corollary 12.7]{AFOOO}, with the data specified in Example \ref{exm;21data} (1).

\subsection{Decorated ribbon trees with currents}
\label{subsec;21currents}

We generalize the construction of Section \ref{sec;Ank} so that the interior edges carry currents and the vertices carry CF-perturbations.
We call a {\it datum} $\mathcal D$\index{datum}\glsadd{syD5d} the following:
\begin{enumerate}
\item Kuranishi structures on $\mathcal M_{k+1}(\beta)$ satisfying (1), (2) of Section \ref{subsec;12kura}.
\item Closed currents $\theta_a$ on $\tilde L$ ($a = 1,\dots,N$) representing the same classes as the cycles $P_a$ of Section \ref{sec;moduli}. We put $\theta^a = \sum_b \gamma^{ab}\theta_b$ and $\Pi_{\mathcal D} = \sum_a\theta^a\times\theta_a = \sum_{a,b}\gamma^{ba}\theta_a\times\theta_b$, which is cohomologous to $\Delta$ by Lemma \ref{lem;PiDelta}.
\item A current $G_{\mathcal D}$ on $\tilde L\times\tilde L$ such that $\partial G_{\mathcal D} = \Delta - \Pi_{\mathcal D}$ and $\tau_*G_{\mathcal D} = G_{\mathcal D}$.
\item A system of CF-perturbations on the Kuranishi structures of the spaces $\mathcal M_{k+1}(\beta)$, compatible with the description of the boundary
and invariant under the cyclic permutations, such that the evaluation map $({\rm ev}_0,\dots,{\rm ev}_k)$ is a submersion on the perturbed zero sets
(\cite{fukaya:cyc}, \cite{AFOOO}).
\end{enumerate}
By (4), the pull-back of the exterior product of the currents $G_{\mathcal D}$, $\theta_a$, $\theta^a$ by the evaluation maps is defined,
and the integration along the fibers defines the count $[\mathcal M(\Gamma;\vec a)]_{\mathcal D} \in \R$ for each decorated ribbon tree $\Gamma$ with
$\dim\mathcal M(\Gamma;\vec a) = 0$, in the same way as (\ref{form9mk}).
By Stokes' formula for CF-perturbations (\cite{springer}) and $\partial G_{\mathcal D} = \Delta - \Pi_{\mathcal D}$, the analysis of the boundary in
Section \ref{sec;Ank} applies, and we obtain a cyclic $\mathcal G$-gapped $A_{n,K}$ structure $\frak m^{\mathcal D}$ on $H(R;\R)$.
(Here we use the basis $[\theta_a]$, which does not depend on $\mathcal D$.)

\begin{exm}\label{exm;21data}
(1) Let $\mathcal D_{\rm AFOOO}$ be the datum used in \cite{AFOOO}: the Kuranishi structures and the CF-perturbations of \cite[Sections 13 and 14]{AFOOO} (compatible with the forgetful maps of the boundary marked points), $\theta_a = \omega_a$ harmonic forms, and $G_{\mathcal D} = K_g$ the kernel of the operator $G_L$ of \cite[Condition 12.2]{AFOOO} (the Green operator composed with $d^*$).
Then $\frak m^{\mathcal D_{\rm AFOOO}}$ is the canonical model $\frak m^{\vec b}_{\vec\kappa}$ of \cite[(12.7)]{AFOOO}, defined with $\theta_{\kappa} = 0$ and $b_{\kappa,+} = 0$ (that is, the curved structure before the deformation by the bounding cochains; the local systems are treated separately in this paper, Section \ref{subsec;12local}). Indeed:
\begin{enumerate}
\item[(a)] In \cite[Section 12.1]{AFOOO} the canonical model is defined as the sum \cite[(12.7)]{AFOOO} over the decorated ribbon trees $\Gamma$ of \cite[Definition 12.1]{AFOOO} of the operations $\frak m_{\Gamma}$, given inductively by \cite[(12.8)--(12.11)]{AFOOO}: at the root $\Pi_L\circ\frak m^{\rm f.u.b}_{\vec\kappa(v'),B(v')}\circ\bigotimes_i\frak f_{\Gamma_i}$, with $\frak f_{\Gamma_i} = G_L\circ\frak m^{\rm f.u.b}\circ\cdots$ on the subtrees and $\frak f_{\Gamma_0}$ the inclusion of $H(\tilde L)$ for the trivial trees. Here $\frak m^{\rm f.u.b}_{\vec\kappa,B} = {\rm Corr}(\mathcal M_{k+1}(\vec\kappa,\vec p;B);{\rm ev}_{>0},{\rm ev}_0)$ is the integration along the fibers of the single disk moduli space \cite[(9.37), (11.1)]{AFOOO}.
\item[(b)] The ribbon trees and the classes $B(v)$ of \cite[Definition 12.1]{AFOOO} are the decorated ribbon trees of Section \ref{sec;Ank}; the edges of $d$-type and of $s$-type there correspond to the diagonal and switching components of $R$. On the switching components (points) $\Pi_{\mathcal D} = \Delta$ and $G_{\mathcal D} = 0$, which corresponds to the fact that $G_L$ acts on $\Omega(\tilde L)$ only and $\frak f_{\Gamma} = 0$ for the trees whose root edge is of $s$-type between different components.
\item[(c)] $\Pi_L$ is the harmonic projection, whose kernel is $\sum_a\omega^a\times\omega_a = \Pi_{\mathcal D}$, and the kernel of $G_L$ is $G_{\mathcal D}$; \cite[Condition 12.2 (2), (5)]{AFOOO} are $\partial G_{\mathcal D} = \Delta - \Pi_{\mathcal D}$ and $\tau_*G_{\mathcal D} = G_{\mathcal D}$. Hence the composition of the correspondences in (a) is, by the composition formula \cite[Theorem 10.21]{springer}, the integration along the fibers of the fiber product $\mathcal M(\Gamma;\vec a)$ of the single disk moduli spaces with the exterior product of $G_{\mathcal D}$ at the interior edges, $\omega_{a_i}$ at the inputs and $\omega^{a_0}$ at the output, that is, $[\mathcal M(\Gamma;\vec a)]_{\mathcal D_{\rm AFOOO}}$. (The CF-perturbations of the fiber products are the products of those of the factors in both constructions.)
\item[(d)] The weights $T^{\omega(\Gamma)}\rho_b(\Gamma)\rho_{b,\theta}(\Gamma)$ in \cite[(12.7)]{AFOOO} reduce to $T^{\omega(\Gamma)}$ for $\theta_{\kappa} = 0$, $b_2 = 0$ and $b_{1,0} = 0$, which are the weights in (\ref{form9mk}).
\end{enumerate}
By \cite[Lemmas 12.3 and 12.4]{AFOOO} it is a cyclic curved filtered $A_{\infty}$ structure, and by \cite[Corollary 12.7]{AFOOO} it is strictly unital (with the unit the constant function $1$; note that $\Pi_L(1) = 1$ and $G_L(1) = 0$). This holds for immersed Lagrangian submanifolds (\cite[Definition 12.1 (6)(b)]{AFOOO}) and is $\mathcal G$-gapped.
Up to the signs (Section \ref{subsec;21orient}), $\frak m^{\mathcal D_{\rm AFOOO}}$ is this structure.
\par
(2) Let $\mathcal D_{\Q}$ be the datum of Section \ref{sec;Ank}, with the chains $P_a$ and $G$ regarded as currents of integration. Item (4) is not satisfied,
since we used multisections. We compare it with a datum satisfying (4) in Section \ref{subsec;21multi}.
\end{exm}

\subsection{From multisections to CF-perturbations}
\label{subsec;21multi}

Recall from Section \ref{subsec;12kura} that the Kuranishi structure on $\mathcal M(\Gamma;\vec a)$ in Section \ref{sec;Ank} is given by the charts
$\mathcal U\times_Y\Delta = (U\times\Delta',\mathcal E\oplus{\rm ev}^*TY,\Gamma,(s,\exp^{-1}_{{\rm ev}(x)}f(y)))$.
We consider CF-perturbations on these charts of the following special form: a CF-perturbation $\frak S$ of $s$ on $U$, making ${\rm ev}$ a submersion on the
perturbed zero sets, together with the unperturbed second component $\exp^{-1}_{{\rm ev}(x)}f(y)$.
Since ${\rm ev}$ is a submersion, the second component is transversal, and the count defined by this CF-perturbation is the integral of the pull-back of the
current of integration of $f$, that is, the count $[\mathcal M(\Gamma;\vec a)]_{\mathcal D}$ of Section \ref{subsec;21currents}.

\begin{lem}\label{lem;21multi}
Let $\mathcal D'_{\Q}$ be the datum obtained from $\mathcal D_{\Q}$ by replacing the multisections by CF-perturbations satisfying (4).
Then there exists a cyclic unipotent $A_{n,K}$ isomorphism over $\R$ from $\frak m^{(n,K)}\otimes\R$ to $\frak m^{\mathcal D'_{\Q}}$.
\end{lem}
\begin{proof}
A multisection is a CF-perturbation whose parameter space is a point.
We take a family of CF-perturbations on the charts $\mathcal U\times_Y\Delta$ parametrized by $[0,1]$, which is the given multisection near $t = 0$ and is of the special
form above near $t = 1$. (For example we take $\{\frak s + \rho(t)\xi\}_{\xi\in\frak W}$ with a cut-off function $\rho$ vanishing near $0$, followed by the
deformation of the second component; these deformations are chosen compatible with the boundary and the corners by the same induction on the strata as in Section \ref{sec;kuramulti}.)
We then apply the construction of Sections \ref{sec;Ainfty} and \ref{sec;selfglue} to this family.
Since the count is defined by the integration over the parameter spaces, all the counts are real numbers; we do not need the rationality argument of
Section \ref{subsec;16general}.
The family is constant near $t = 0,1$, and the boundary analysis of Section \ref{subsec;15moduli} gives a cyclic unipotent $A_{n,K}$ functor, which is an isomorphism
since it is unipotent.
\end{proof}

\subsection{Interpolation of the homotopies}
\label{subsec;21interp}

\begin{lem}\label{lem;21interp}
There exists a family of data $\mathcal D_s$, $s \in [0,1]$, satisfying (1)--(4) of Section \ref{subsec;21currents}, such that $\mathcal D_0 = \mathcal D'_{\Q}$ and
$\mathcal D_1 = \mathcal D_{\rm AFOOO}$, and such that the currents $\theta_{a,s}$, $G_s$ depend polynomially on $s$.
\end{lem}
\begin{proof}
For (1) and (4) we use the relative version of the construction of the Kuranishi structures and of the CF-perturbations (\cite{springer}, \cite{AFOOO}),
as in Section \ref{subsec;15family}.
For (2) we put $\theta_{a,s} = (1-s)P_a + s\,\omega_a$. These are closed currents representing the same class, so the basis $[\theta_{a,s}]$ is independent of $s$.
For (3), we have
$$
\Pi_s = \sum_{a,b} \gamma^{ba}\theta_{a,s}\times\theta_{b,s} = (1-s)\Pi_0 + s\,\Pi_1 - s(1-s)\sum_{a,b}\gamma^{ba}(P_a - \omega_a)\times(P_b - \omega_b),
$$
We take currents $\zeta_a$ with $\partial\zeta_a = P_a - \omega_a$, and put
$Y = \sum_{a,b} \gamma^{ba}\zeta_a\times(P_b - \omega_b)$ and $C = \frac12(Y + \tau_*Y)$.
Since $\partial(S\times S') = \partial S\times S' + (-1)^{\dim S}S\times\partial S'$ and $P_b - \omega_b$ is closed, 
$\partial Y = \sum_{a,b} \gamma^{ba}(P_a - \omega_a)\times(P_b - \omega_b)$ exactly. This is $\tau$-invariant by the computation in the proof of Lemma \ref{lem;PiDelta}
(which uses only $\gamma^{ji} = (-1)^{\deg P_i\deg P_j}\gamma^{ij}$ and the degrees of the currents), and $\tau_*$ commutes with $\partial$; hence $\partial C = \partial Y$.
We put
$$
G_s = (1-s)G + s\,K_g - s(1-s)\,C.
$$
Then $\partial G_s = \Delta - (1-s)\Pi_0 - s\Pi_1 + s(1-s)\partial C = \Delta - \Pi_s$, and $\tau_*G_s = G_s$.
\end{proof}

\subsection{The functor}
\label{subsec;21functor}

\begin{proof}[Proof of Theorem \ref{thm;comparison}]
By Lemma \ref{lem;21multi} it suffices to construct a cyclic unipotent $A_{n,K}$ functor from $\frak m^{\mathcal D_0}$ to $\frak m^{\mathcal D_1}$, where $\mathcal D_s$ is
the family of Lemma \ref{lem;21interp}.
\par
We use the refined time-ordered trees $\hat{\hat\Gamma}$ of Section \ref{subsec;15trees}.
At each outer vertex $v$ we use the inner tree $\Gamma(v)$ with the datum $\mathcal D_{{\rm t}(v)}$: its interior edges carry $G_{{\rm t}(v)}$, its incoming exterior edges carry
$\theta_{b,{\rm t}(v)}$ and its outgoing exterior edge carries $\theta^{b}_{{\rm t}(v)}$.
The outer edges connect the inner trees through the index $b$, as in Section \ref{subsec;15moduli}.
The family versions of the currents, $\theta^{[0,1]}_a = \bigcup_s \theta_{a,s}\times\{s\}$ and $G^{[0,1]} = \bigcup_s G_s\times\{s\}$, satisfy
$\partial\theta^{[0,1]}_a = \theta_{a,1} - \theta_{a,0}$ and $\partial G^{[0,1]} = (\Delta - \Pi_s)^{[0,1]} \pm (G_1 - G_0)$, so that, apart from the faces $s = 0,1$,
they have no boundary other than the ones already appearing in Section \ref{subsec;15moduli}.
The faces $s = 0,1$ of the inner trees appear only at ${\rm t}(v) = 0,1$, that is, in (C2) and (C3).
\par
We take CF-perturbations on the spaces $\mathcal M(\hat{\hat\Gamma};\vec a)$ which are the products of independent families at the outer vertices,
as in Section \ref{subsec;16general}. Then the fiber products over the time parameters are transversal, and the problem of self gluing (Section \ref{subsec;16problem})
does not occur.
The counts $[\mathcal M(\hat{\hat\Gamma};\vec a)] \in \R$ define $\Phi$ by the formula in Section \ref{subsec;15functor}.
The pull-backs of the currents and their products at the corners are defined, since the evaluation maps are submersions on the perturbed zero sets.
By Stokes' formula for CF-perturbations and the boundary analysis (C1)--(C4), $\Phi$ is an $A_{n,K}$ functor from $\frak m^{\mathcal D_0}$ to $\frak m^{\mathcal D_1}$.
It is unipotent, since there is no stable tree with $\beta = 0$ and $k = 1$, and cyclic, since all the data are invariant under the cyclic permutations and
$\tau_*G_s = G_s$, as in Section \ref{subsec;15functor}.
Since $\frak m^{\mathcal D_1}$ is the structure of \cite{AFOOO} (Example \ref{exm;21data} (1)), which is cyclic and strictly unital, the theorem follows.
\end{proof}

\begin{rem}\label{rem;21}
(1) The functor $\Phi$ is not unital in general, since $\mathcal D_s$ is not compatible with the forgetful maps for $s < 1$.
This does not matter, since Assumption \ref{assump;unitcomp} requires only a cyclic unipotent isomorphism.
\par
(2) Theorem \ref{thm;comparison} also shows that, after extending the coefficients to $\R$, the structure of Theorem \ref{thm11} coincides with that of \cite{AFOOO}
up to cyclic unipotent isomorphism, and up to cyclic unital pseudo-isotopy by Corollary \ref{cor;unit} (2). (Theorem \ref{thm;comparison} is a statement for each $A_{n,K}$ version; 
to compare the homotopy inductive limits, the isomorphisms for the various $(n,K)$ have to be compatible up to homotopy, that is, we need a pseudo-isotopy of pseudo-isotopies. 
This is obtained in the same way as in Subsection \ref{subsec;16pp}, applied to the families of the data $\mathcal D_s$.) Therefore the $\Q$-structure of this paper is a
$\Q$-structure on the structure of \cite{AFOOO}.
\end{rem}

\subsection{Interior marked points: the comparison for $\frak q$}
\label{subsec;21bulk}

We extend the comparison to the bulk deformations, and prove Assumption \ref{assump17comp}. We use the notation of Section \ref{sec;CO}: $\frak b = \sum_br_bQ_b$ is the universal bulk deformation over $R^{\rm sup}$, and $J$ is the ideal generated by the
odd variables, so that $R^{\rm ev} = R^{\rm sup}/J$.

\begin{thm}\label{thm;comparisonq}
For each $(n,K,\ell_0)$ there exists a cyclic unipotent $R^{\rm sup}_{\ell_0}\otimes\R$-linear $A_{n,K,\ell_0}$ isomorphism from $\frak m^{\frak b}\otimes_{\Q}\R$ to the bulk deformed canonical model of \cite{AFOOO} with the universal bulk deformation
$\sum_br_b\,\omega_b$ (where $\omega_b$ are closed forms representing the Poincar\'e duals of $Q_b$), restricted to the components in $I_{n,K,\ell_0}$, which reduces to the isomorphism of Theorem \ref{thm;comparison} modulo $R^{\rm sup}_+$.
Its reduction modulo $J$ is an $R^{\rm ev}_{\ell_0}\otimes\R$-linear isomorphism to a cyclic and strictly unital structure. In particular Assumption \ref{assump17comp} holds.
\end{thm}

{\it The data.} We add to the data $\mathcal D$ of Subsection \ref{subsec;21currents} the following:
\begin{enumerate}
\item[(5)] Kuranishi structures on the spaces $\mathcal M_{k+1,\ell}(\beta)$ with the properties of Subsection \ref{subsec;17cycles}, invariant under the permutations of the interior marked points.
\item[(6)] Closed currents $\eta_b$ on $X$ representing the Poincar\'e duals of the classes $[Q_b]$.
\item[(7)] CF-perturbations on the spaces of (5), compatible with the description of the boundary (Subsection \ref{subsec;17cycles}), invariant under the cyclic permutations of the boundary marked points and the permutations of the interior marked points,
such that $({\rm ev}_0,\dots,{\rm ev}_k,{\rm ev}^+_1,\dots,{\rm ev}^+_{\ell})$ is a submersion on the perturbed zero sets.
\end{enumerate}
By (7), the counts of the spaces of Definition \ref{defn17MGamma} with the currents $G_{\mathcal D}$, $\theta_a$, $\theta^a$ at the edges and $\eta_{b_j}$ at the interior marked points are defined by the integration along the fibers, and the argument of Section
\ref{sec;CO} (with Stokes' formula for CF-perturbations, and the closedness of $\eta_b$ in place of $\partial Q_b = 0$) gives an $R^{\rm sup}_{\ell_0}\otimes\R$-linear cyclic $A_{n,K,\ell_0}$ structure $\frak m^{\frak b,\mathcal D}$ in the bulk deformation form
(Lemma \ref{lem17bulk}). For the datum $\mathcal D_{\Q}$ of Section \ref{sec;CO} (with the multisections, the chains and the cycles $Q_b$ regarded as currents) this is $\frak m^{\frak b}\otimes\R$, and for the datum $\mathcal D_{\rm AFOOO}$ (harmonic forms, the Green kernel,
closed forms $\omega_b$, and the CF-perturbations of \cite[Sections 9 and 15]{AFOOO}, which are compatible with the forgetful maps) it is the bulk deformed canonical model of \cite{AFOOO}, that is, the canonical model of \cite[Section 12.1]{AFOOO} (Example \ref{exm;21data} (1)) in which the operations $\frak m^{\rm f.u.b}_{\vec\kappa,B}$ at the vertices are the bulk deformed ones $\sum_{\ell}\frac{1}{\ell!}\frak q^{\rm form}_{\ell;\vec\kappa;B}(\frak b_+^{\otimes\ell};\cdot)$ of \cite[(9.37), (15.3)]{AFOOO}
(compare \cite[Remark 15.19]{AFOOO}), with $\frak b_+ = \sum_br_b\,\omega_b$, $b_2 = 0$ and $\theta_{\kappa} = 0$, $b_{\kappa,+} = 0$.
Indeed, the argument of Example \ref{exm;21data} (1) applies vertex by vertex, the interior marked points of a vertex carrying $\omega_b$ (\cite[(9.37)]{AFOOO} is ${\rm Corr}$ of $\mathcal M_{\ell;k+1}(\vec\kappa;B)$ with $\frak b_+$ pulled back by ${\rm ev}^+$); and the factors $1/\ell_v!$ at the vertices of a tree agree with the factor $1/\ell!$ of
(\ref{form17bulk}) after summing over the distributions of $\ell$ labeled interior marked points to the vertices ($\ell!/\prod_v\ell_v!$ of them).
In \cite{AFOOO} the bulk class is a fixed element $\frak b \in H(X;\Lambda_0)$ with $\frak b_+ \equiv 0$ mod $T^e$, which ensures the convergence. With the formal variables $r_b$, each component in $I_{n,K,\ell_0}$ involves at most $\ell_0$ interior marked points, so the formulas are finite sums, and the proofs in
\cite[Sections 9--12]{AFOOO} are identities for each $(B,\ell)$ separately; hence they apply $R^{\rm sup}_{\ell_0}$-linearly (with the Koszul signs for the odd variables; $r_b\,\omega_b$ has even total degree).
Thus $\frak m^{\frak b,\mathcal D_{\rm AFOOO}}$ is cyclic (\cite[Lemma 12.4]{AFOOO}). Its reduction modulo $J$ is the bulk deformation by the classes of even degree, which is the situation of \cite{AFOOO}, and it is strictly unital by \cite[Corollary 12.7]{AFOOO}, which uses the compatibility of the
perturbations with the forgetful maps of the boundary marked points (\cite[Section 14.3]{AFOOO}).

\begin{proof}[Proof of Theorem \ref{thm;comparisonq}]
{\it Step 1 (multisections to CF-perturbations).} As in Lemma \ref{lem;21multi}, we replace the multisections of $\mathcal D_{\Q}$ (on the spaces with interior marked points) by CF-perturbations satisfying (7), and obtain a datum $\mathcal D'_{\Q}$ and a
cyclic unipotent $R^{\rm sup}\otimes\R$-linear isomorphism $\frak m^{\frak b}\otimes\R \to \frak m^{\frak b,\mathcal D'_{\Q}}$. The proof is the same: we use the time-ordered products of Section \ref{sec;Ainfty} for the family of perturbations, with the bulk inputs
distributed among the outer vertices (as in Proposition \ref{prop17wall}); the counts are integrals of CF-perturbations, so there is no problem of self gluing. The bulk-free part is the isomorphism of Lemma \ref{lem;21multi}.
\par
{\it Step 2 (interpolation).} We take the family $\mathcal D_s$ of Lemma \ref{lem;21interp} for the bulk-free part, and extend it to (5)--(7) by the relative constructions. For (6) we put
$$
\eta_{b,s} = (1-s)\,Q_b + s\,\omega_b,
$$
and choose currents $\xi_b$ on $X$ with $\partial\xi_b = \omega_b - Q_b$. Then the current
$$
\eta^{[0,1]}_b = \eta_{b,s} \pm ds\wedge\xi_b
$$
on $X\times[0,1]$ (with the sign chosen so that it is closed) is closed, and its restrictions to $s = 0,1$ are $Q_b$ and $\omega_b$. (This is the bulk analogue of the family versions $\theta^{[0,1]}_a$, $G^{[0,1]}$ in Subsection \ref{subsec;21functor}.)
\par
{\it Step 3 (the functor).} We use the refined time-ordered trees of Section \ref{subsec;15trees} with bulk data: the interior marked points are distributed to the inner trees, and at an interior marked point of an inner tree at the outer vertex $v$ we put the
current $\eta^{[0,1]}_b$, pulled back by $({\rm ev}^+,{\rm t}(v))$ to the family over the time parameter. The component $ds\wedge\xi_b$ contributes when it is paired with the time direction of the outer vertex, that is, it gives a contribution to the
$dt$-component (the operations $\frak c$) of the pseudo-isotopy, as the components $\pm(G_1-G_0)$ of $\partial G^{[0,1]}$ do in Subsection \ref{subsec;21functor}. Since $\eta^{[0,1]}_b$ is closed, Stokes' formula gives the same boundary terms (C1)--(C4) as before,
and we obtain a cyclic unipotent $R^{\rm sup}_{\ell_0}\otimes\R$-linear $A_{n,K,\ell_0}$ functor $\Phi^{\frak b} : \frak m^{\frak b,\mathcal D_0} \to \frak m^{\frak b,\mathcal D_1}$. The symmetry in the bulk inputs follows from the symmetry of the data, and the $R^{\rm sup}$-linearity
from the bulk deformation form (the distribution of the bulk inputs among the outer vertices corresponds to the coproduct of $E(H(X)[2])$, as in Lemma \ref{lem17bulk}). Modulo $R^{\rm sup}_+$ it is the functor of the proof of Theorem \ref{thm;comparison}.
\par
Composing Steps 1 and 3, we obtain the isomorphism of the theorem. Since the isomorphisms are $R^{\rm sup}$-linear, they induce isomorphisms modulo $J$, and the reduction of $\frak m^{\frak b,\mathcal D_{\rm AFOOO}}$ modulo $J$ is cyclic and strictly unital.
This proves Assumption \ref{assump17comp}.
\end{proof}

\subsection{The output: the comparison for $\frak p$}
\label{subsec;21out}

\begin{thm}\label{thm;comparisonp}
For each $(n,K,\ell_0)$, the $A_{n,K,\ell_0}$ version of $\frak p^{\frak b}\otimes\R$, composed with the map of the truncated Connes complexes induced by the isomorphism of Theorem \ref{thm;comparisonq}, is homotopic as an $L_{\infty}$ module homomorphism (Definition \ref{defn18Linftyhomotopy}, with $\R$ in place of $\Q$),
by a homotopy factoring through the truncated Connes complex, to the composition of the open-closed map $\widehat{\frak p}^{\frak b}$ of \cite[Theorem 16.1]{AFOOO} (with the universal bulk deformation) with the projection $\Omega(X)\widehat\otimes\Lambda_0 \to H(X;\R)\widehat\otimes\Lambda_0$ to the de Rham cohomology.
In particular they are chain homotopic as chain maps from the truncated Connes complex, and Assumption \ref{assump18comp} holds.
\end{thm}

Here the projection to the cohomology is $\varphi \mapsto \sum_c\big(\int_X\varphi\wedge\omega^c\big)Q_c$, where $\{\omega^c\}$ are closed forms representing the dual basis of $\{[Q_c]\}$; it is a chain map from $(\Omega(X),d)$ to $H(X)$ with the zero differential, and it does not change the
properties \cite[Theorem 16.1 (2), (3)]{AFOOO} (the cyclic symmetry and the vanishing when ${\bf e}$ is inserted), which are used in the proof of Theorem \ref{themp} (4).

{\it The data.} We add to the data the following:
\begin{enumerate}
\item[(8)] Kuranishi structures on the spaces $\mathcal M_{k+1,1+\ell}(\beta)$ with the output $z^+_0$ as in \cite[Proposition 16.3]{AFOOO}, and closed currents $\eta^c$ on $X$ representing the dual basis of $\{[Q_c]\}$.
\item[(9)] CF-perturbations on the spaces of (8), compatible with the description of the boundary (with the CF-perturbations of (7) on the factors not containing $z^+_0$), invariant under the cyclic permutations of the boundary marked points and the permutations of
$z^+_1,\dots,z^+_{\ell}$, such that $({\rm ev}_0,\dots,{\rm ev}_k,{\rm ev}^+_0,{\rm ev}^+_1,\dots,{\rm ev}^+_{\ell})$ is a submersion on the perturbed zero sets.
\end{enumerate}
By (9), the counts of the spaces of Definition \ref{defn18MGamma} with the currents at the edges, $\eta_{b_j}$ at $z^+_j$ and $\eta^c$ at $z^+_0$ define $\frak p^{\frak b,\mathcal D}$ by the formula (\ref{form18pdef}) with $Q_c$ as the output basis, and the argument of Section \ref{sec;OC}
shows that it is an $L_{\infty}$ module homomorphism over $\frak q^{\mathcal D}$ (in the bulk deformation form, a chain map from the truncated Hochschild complex of $\frak m^{\frak b,\mathcal D}$), which factors through the truncated Connes complex.
For $\mathcal D_{\Q}$ (with $\eta^c = Q^c$) this is $\frak p^{\frak b}\otimes\R$. For $\mathcal D_{\rm AFOOO}$ with the CF-perturbations of \cite[Proposition 16.14]{AFOOO} (for which ${\rm ev}^+_0$ is a submersion), the integration of the pull-back of $\eta^c = \omega^c$ at $z^+_0$
is the pairing of the form $\widehat{\frak p}^{\frak b}(\cdot)$ with $\omega^c$. Here, for the canonical model, $\widehat{\frak p}^{\frak b} = \widehat{\frak p}^{\rm f.u.b}\circ\widehat{\frak f}_H$ (\cite[Definition 16.24 and after Lemma 16.25]{AFOOO}), where $\widehat{\frak p}^{\rm f.u.b}$ is given by \cite[(16.11), (16.12)]{AFOOO}, that is, ${\rm ev}^+_{0!}$ of the
pull-back of the inputs to $\mathcal M_{\ell+1}(\vec\kappa,\vec p;B)$ with $\frak b_+$ at $z^+_1,\dots,z^+_{\ell}$, and $\widehat{\frak f}_H$ replaces cyclically consecutive blocks of the Hochschild chain by $\frak f^+ = \sum_{\Gamma}T^{\omega(\Gamma)}\frak f_{\Gamma}$ \cite[(16.38)]{AFOOO}.
The trees $\Gamma$ of $\frak f_{\Gamma}$ attached to the boundary marked points of the disk with the output, with $G_L$ at their root edges, are the trees attached to the output vertex $v_{\rm out}$ in Definition \ref{defn18MGamma}, with $G_{\mathcal D}$ at the edges adjacent to $v_{\rm out}$;
the block containing $x_0$ corresponds to the tree containing the $0$-th input. Hence, by the composition formula \cite[Theorem 10.21]{springer} as in Example \ref{exm;21data} (1) and the distribution of the bulk inputs as in Subsection \ref{subsec;21bulk}, $\frak p^{\frak b,\mathcal D_{\rm AFOOO}}$ is
the composition of $\widehat{\frak p}^{\frak b}$ with the projection to the cohomology, up to the signs.
\par
Concerning the homotopy unit: \cite{AFOOO} defines $\widehat{\frak p}^{\rm f.u.b}$ on the Hochschild complex of the homotopically unital model, which contains $e^+$ and $f$. We only use the restriction to the Hochschild chains of the canonical model (without $e^+$ and $f$), which is strictly unital with the unit ${\bf e} = [1]$ (Example \ref{exm;21data} (1)),
and \cite[Theorem 16.1 (2)]{AFOOO} says that $\widehat{\frak p}^{\frak b}$ vanishes on the chains containing ${\bf e}$ in a position other than the $0$-th one, that is, it factors through the reduced Hochschild complex (\cite[Remark 16.2 (2)]{AFOOO}). This is the property used in the proof of Theorem \ref{themp} (4).
(Note that in the de Rham model the $\frak p$-perturbation at the output is required to make ${\rm ev}^+_0$ a submersion; this is compatible with (9).)

\begin{proof}[Proof of Theorem \ref{thm;comparisonp}]
We use the family $\mathcal D_s$ of the proof of Theorem \ref{thm;comparisonq}, extended to (8), (9) by the relative constructions, with $\eta^c_s$ and the closed family current $\eta^{c,[0,1]}$ defined in the same way as $\eta^{[0,1]}_b$.
Over $\R$ we may use the cobordism argument with the time-ordered products. We consider the {\it time-ordered decorated ribbon trees with output}: decorated ribbon trees with bulk data and output (Definition \ref{defn18tree}) together with times ${\rm t}(v) \in [0,1]$
of the interior vertices such that ${\rm t}(v) \le {\rm t}(w)$ if $w$ lies on the path from $v$ to $v_{\rm out}$, refined by inner trees as in Definition \ref{defn15hathat}, the inner tree at $v_{\rm out}$ being a tree with output. At each outer vertex $v$ we use the datum
$\mathcal D_{{\rm t}(v)}$, and the CF-perturbations are the products of independent families at the outer vertices (Section \ref{subsec;16general}). Let $\frak h$ be the count of the zero dimensional ones (in the bulk deformation form), and apply Stokes' formula to the
one dimensional ones. The boundary consists of:
\begin{enumerate}
\item the faces (C1), (C4) and the faces (D1), (D2) of the inner trees, which cancel as in Section \ref{subsec;15moduli};
\item the face ${\rm t}(v_{\rm out}) = 1$, where the inner tree at $v_{\rm out}$ uses $\mathcal D_1$ and the subtrees attached to it give the components of the functor $\Phi^{\frak b}$ of the proof of Theorem \ref{thm;comparisonq}; this gives
$\frak p^{\frak b,\mathcal D_1}\circ\Phi^{\frak b}_*$;
\item the face where all the times are $0$, which is of codimension one only for the trees with the single outer vertex $v_{\rm out}$; it gives $\frak p^{\frak b,\mathcal D_0}$;
\item the faces ${\rm t}(v) = 0$ for the outer vertices $v \ne v_{\rm out}$ none of whose incoming edges is an interior edge of the outer tree; they give $\frak h\circ\delta^{\frak b}_H$ (the structure $\frak m^{\frak b,\mathcal D_0}$ applied to a cyclically consecutive block of the inputs).
\end{enumerate}
The other faces of the time simplices are of codimension $\ge 2$, and there is no boundary from the currents $\eta^{[0,1]}_b$, $\eta^{c,[0,1]}$, $\theta^{[0,1]}_a$, $G^{[0,1]}$ other than the ones already included (their $ds$-components contribute to the time directions, as in
the proof of Theorem \ref{thm;comparisonq}). Hence
$$
\frak p^{\frak b,\mathcal D_1}\circ\Phi^{\frak b}_* - \frak p^{\frak b,\mathcal D_0} = \pm\,\frak h\circ\delta^{\frak b}_H.
$$
The homotopy $\frak h$ is $R^{\rm sup}\otimes\R$-linear (by the distribution of the bulk inputs, as before) and cyclically invariant (since the data are), so that it factors through the truncated Connes complex. Since $\frak h$ is $R^{\rm sup}\otimes\R$-linear, this is a homotopy of $L_{\infty}$ module homomorphisms by Definition \ref{defn18Linftyhomotopy} (2). The step from $\mathcal D_{\Q}$ to $\mathcal D'_{\Q}$ (Step 1 of the proof of
Theorem \ref{thm;comparisonq}) is treated in the same way. This proves the theorem, and Assumption \ref{assump18comp}.
\end{proof}

\subsection{Unital comparison isomorphisms}
\label{subsec;21unital}

The comparison isomorphisms of Theorems \ref{thm;comparison} and \ref{thm;comparisonq} are not claimed to be unital: the structure $\frak m^{(n,K)}$ is not strictly unital before the modification of Section \ref{sec;unit}.
For the applications (for example Lemma \ref{lem6toriccoord}) we need unital ones, which we obtain in the same way as Corollary \ref{cor;unit} (2) and Proposition \ref{prop22Qunit}.

\begin{prop}\label{prop21unital}
Let $\frak m_{\rm su}$ be the cyclic strictly unital structure over $\Q$ obtained from $\frak m^{(n,K)}$ by Corollary \ref{cor;unit} (1), and $\frak m_{\rm AFOOO}$ the cyclic strictly unital canonical model of \cite{AFOOO} (Theorem \ref{thm;comparison}).
\begin{enumerate}
\item There exists a unital unipotent $A_{n,K}$ isomorphism over $\R$ from $\frak m_{\rm su}\otimes_{\Q}\R$ to $\frak m_{\rm AFOOO}$.
\item If $n = \dim L$ is even, the isomorphism in (1) can be taken cyclic. If $n$ is odd, it can be taken cyclic after replacing $\frak m_{\rm su}\otimes_{\Q}\R$ by another strictification of $\frak m^{(n,K)}\otimes_{\Q}\R$
(defined over $\R$), as in Corollary \ref{cor;unit} (2).
\end{enumerate}
The same holds for the bulk deformed structures: with $\frak m^{\frak b}_{\rm su}$ of Theorem \ref{thm17evenunit} and the bulk deformed canonical model of \cite{AFOOO} (Theorem \ref{thm;comparisonq}), modulo $J$, $R^{\rm ev}\otimes\R$-linearly; 
and, for (1), $R^{\rm sup}\otimes\R$-linearly for the strictly unital (non-cyclic) structures of Subsection \ref{subsec;17unitnoncyc}.
\end{prop}
\begin{proof}
Let $\Phi$ be the isomorphism of Theorem \ref{thm;comparison} and $\Psi : \frak m^{(n,K)} \to \frak m_{\rm su}$ the strictification of Corollary \ref{cor;unit} (1). Then $\Phi\circ(\Psi^{-1}\otimes\R)$ is a cyclic unipotent isomorphism over $\R$
between cyclic strictly unital structures. As in the proof of Corollary \ref{cor;unit} (2), by Lemma \ref{lem1314} we write it as $\exp\widehat{\frak h}$ and obtain the cyclic pseudo-isotopy $\frak m^t = \exp(t\widehat{\frak h})_*(\frak m_{\rm su}\otimes\R)$, $\frak c^t = \frak h$
between the two strictly unital structures, which is not necessarily unital.
\par
(2) By Theorem \ref{thm;unitstrict} (2), it can be made unital, relative to its two ends, if the obstructions to the cyclic pseudo-isotopy vanish. If $n$ is even, they vanish by Lemma \ref{lem;unitobstvanish} (3), as in the proof of Corollary \ref{cor;unit} (2).
If $n$ is odd, we change the strictification of the end $\frak m_{\rm su}\otimes\R$ by the Hamiltonians $\rho T^{\lambda}u^N$ ($\rho \in \R$) as in the proof of Corollary \ref{cor;unit} (2). Theorem \ref{thm1313} applied to the resulting cyclic unital pseudo-isotopy gives the isomorphism.
\par
(1) Without the cyclic symmetry there is no obstruction. Indeed, the inductive construction of Theorem \ref{thm;unitstrict} (2) without the cyclic symmetry has its obstructions in the relative cohomology of the quotient of the Hochschild complex by the reduced one
(with the boundary condition at $t = 0,1$), and this quotient is acyclic by the argument of Lemma \ref{lem17red} (2) (the classical normalized Hochschild complex). Hence so is its tensor product with $\Omega_{\rm poly}([0,1])$ with the boundary condition at $t = 0,1$, 
by the K\"unneth formula (the contracting homotopy is $\Omega_{\rm poly}([0,1])$-linear, as in the proof of Theorem \ref{thm;unitstrict} (2)). 
Hence we obtain a unital (not necessarily cyclic) pseudo-isotopy, and the non-cyclic version of Theorem \ref{thm1313} (see the end of its proof) gives the unital isomorphism.
\par
The bulk deformed versions are proved in the same way, using Theorem \ref{thm;comparisonq}, the relative version of Theorem \ref{thm17unitstrict} and Lemma \ref{lem17parity} (modulo $J$) for (2), as in Proposition \ref{prop22Qunit}, and Lemma \ref{lem17red} for (1).
\end{proof}

In particular the unital isomorphisms of Proposition \ref{prop21unital} (1) can be used in Lemma \ref{lem6toriccoord}, which needs the unitality but not the cyclic symmetry.

\subsection{Orientations and signs}
\label{subsec;21orient}

{\it The signs in the formulas.} Many formulas of this paper are written without explicit signs, or with $\pm$. Their signs are determined by the Koszul rule, as explained in \cite[Section 17.1]{fukaya:functor}. 
The two terms of a formula whose relative sign is to be determined consist of the same operations (such as $\frak m$, $\frak q$, $\frak p$, the coderivations $\frak c$, $\frak h$) and the same variables, written in different orders. 
The relative sign is the sign of the permutation which brings one order to the other, where a variable $x$ has the degree $\deg x + 1$ (modulo $2$), an operation has its shifted degree (for example $\frak m$ has degree $1$), 
and the exchange of two elements gives $-1$ if and only if both degrees are odd. When an operation appears more than once, the occurrences are identified by the moduli spaces from which the terms come. 
The signs of the $A_{\infty}$ relations are of this form (\cite[(17.1), (17.2)]{fukaya:functor}). Purely algebraic identities (those involving $\delta_0$, the Hochschild and Connes complexes, the exponentials of coderivations, the time-ordered products, 
and the insertion of the bounding cochains, which have even shifted degree) hold with these signs by the algebra alone.
\par
It remains to check that these signs agree with those coming from the orientations of the moduli spaces and of the fiber products, that is, that the cancellations of the boundary contributions 
occur with the Koszul signs. For the formulas which have counterparts in \cite{AFOOO} (or in \cite{fooo09}, \cite{fooo092}), including the immersed case (\cite[Section 2.2]{AFOOO}), this agreement is proved there for the de Rham model, 
and it follows for our construction without further computation from the conventions below: the counts of this paper are the integrations of the same kind of CF-perturbations as in \cite{AFOOO}, with the currents of integration of the chains 
in place of the differential forms. Statements whose conclusions do not depend on the signs (for example the rationality, and the equivariance under $Gal(\F/\Q)$ and under the monodromy $\rho$ of Section \ref{sec;anogalois}, which act only on the coefficients) 
need no check of the signs.
\par
We have not specified the orientations of the moduli spaces and the signs of the contributions of the zeros of the multisections in
Sections \ref{sec;multipara}--\ref{sec;selfglue}. We fix them by regarding the counts by multisections as special cases of the counts by CF-perturbations,
as in Section \ref{subsec;21multi}, and by using the conventions of \cite{springer} and \cite{AFOOO} for the latter.
\par
{\it The convention.} A multisection is a CF-perturbation whose parameter space is a point.
For a zero dimensional oriented Kuranishi structure (parametrized by a polyhedral complex) and a transversal multisection $\frak s$,
we {\it define} the signed count $[\cdot]$ as the integration of the constant function $1$ with respect to $\frak s$ regarded as a CF-perturbation
(\cite[Definition 7.11]{springer}); it is the sum over the zeros of the weights times the signs determined by the orientations of the Kuranishi charts
and of the obstruction bundles. Since the orientations are determined locally, the definition in a single Kuranishi chart suffices here.
The orientations of the fiber products with the chains (the charts $\mathcal U\times_Y\Delta$ of Section \ref{subsec;12kura}) are defined so that, when
${\rm ev}$ is a submersion, the count coincides with the integration of the pull-back of the current of integration of the chain (Section \ref{subsec;21multi});
that is, we use the conventions of \cite{AFOOO} for the smooth correspondences, with the chains $G$, $P_a$, $P^a$ in place of the differential forms.
The orientations of $\mathcal M_{k+1}(\beta)$ and of their families are those of \cite{fooo09}, \cite{AFOOO}.
\par
{\it Consequences.} With these conventions, every sign identity used in Sections \ref{sec;Ank}--\ref{sec;selfglue} is the special case of the corresponding identity
for CF-perturbations and smooth correspondences, in which the differential forms are replaced by the currents of integration of the chains:
\begin{enumerate}
\item the orientations of the boundary components (B1), (B2) as products and the opposite orientations of (D1), (D2) (Section \ref{subsec;12glue}), and hence
the signs in the $A_{\infty}$ relation, follow from the composition formula of smooth correspondences (\cite[Theorem 10.21]{springer}) and Stokes' formula (\cite[Theorem 9.28]{springer}),
see also \cite{AFOOO}; the way these two formulas combine so that the boundary contributions cancel with signs is the same as in the proof of 
\cite[Theorem 21.35 (2)]{springer} given in \cite[Section 22.4]{springer}, although the situation there is slightly different;
\item the signs in the cyclic symmetry (Section \ref{subsec;12cyclic}) follow from the cyclic symmetry of the de Rham model in \cite{fukaya:cyc}, \cite{AFOOO},
since $\tau_*G = G$, $\tau_*\Pi = \Pi$ and the pairing is the one of Theorem \ref{thm11} (7);
\item the signs in the construction of the functors by the time-ordered products (Sections \ref{sec;Ainfty}, \ref{sec;selfglue}) follow from
\cite[Section 4.6]{fooo09} and the corresponding de Rham version (\cite{fukaya:cyc}); for the random perturbations of Section \ref{sec;selfglue} the counts are
already defined as integrals of CF-perturbations;
\item the signs for the local coefficients (Section \ref{subsec;12local}) are those of the de Rham model twisted by flat line bundles.
\end{enumerate}
In each case, the identity holds for differential forms by \cite{AFOOO} or \cite{springer}; it holds for currents of integration of the chains since both sides are
the integrations of the same CF-perturbations, and the chains enter only through the pull-backs of their currents.
In this way the sign computations of \cite{AFOOO}, \cite{springer} apply to our construction without change, and we do not repeat them.

\bibliographystyle{amsalpha}
\section{Independence of the choices}
\label{sec;indep}

In this section we show that the structures constructed in this paper are independent of the choices, not only for each $A_{n,K}$ version but also after taking the homotopy inductive limits.

\subsection{Pseudo-isotopy of pseudo-isotopies and the uniqueness of the limit}
\label{subsec;16pp}

Theorem \ref{thm15main} shows that the $A_{n,K}$ structures are independent of the choices up to pseudo-isotopy, for each $(n,K)$. To show that the filtered $A_{\infty}$ structure $\frak m^{(\infty)}$ obtained by the homotopy inductive limit
(Theorem \ref{thm1317}) is independent of the choices, we need more: the functors of Theorem \ref{thm15main} for the various $(n,K)$ have to be compatible up to homotopy, that is, we need a pseudo-isotopy of pseudo-isotopies
(compare \cite[Subsections 7.2.12 and 7.2.13]{fooo092}, \cite[Chapter 22]{springer}, \cite[Sections 11 and 14]{fukaya:cyc} and \cite[Proposition 12.10 and footnote 68]{AFOOO}).
We could also prove everything by the bifurcation method (as for $\frak q$ in Subsection \ref{subsec;17bifurcation}), which would be more uniform. We use the time-ordered products here, since the self gluing is
more transparent in this formulation (Section \ref{sec;selfglue}), and we use the bifurcation argument only for the second step (the homotopy between the functors).

\subsubsection{Homotopy between functors}

\begin{defn}\label{defn16homotopy}
Let $\Phi, \Phi' : (\Cat,\frak m^0) \to (\Cat,\frak m^1)$ be unipotent cyclic $A_{n,K}$ functors. A {\it homotopy} from $\Phi$ to $\Phi'$\index{homotopy!between $A_{n,K}$ functors} is a family of unipotent cyclic $A_{n,K}$ functors $\Phi^s$, $s \in [0,1]$, and of cyclic $\mathcal G$-gapped maps
$\frak H^s = \{\frak H^s_{k,i}\}$ of degree $-1$, smooth in $s$, such that $\Phi^0 = \Phi$, $\Phi^1 = \Phi'$ and
\begin{equation}\label{form16homotopy}
\frac{d}{ds}\widehat{\Phi}^s = \widehat{\frak m}^1\circ\widehat{\frak H}^s + \widehat{\frak H}^s\circ\widehat{\frak m}^0
\end{equation}
on the components in $I_{n,K}$, where $\widehat{\frak H}^s$ is the $\widehat{\Phi}^s$-coderivation induced by $\frak H^s$ (that is, $\widehat{\frak H}^s = \sum\widehat{\Phi}^s\otimes\dots\otimes\widehat{\Phi}^s\otimes\frak H^s\otimes\widehat{\Phi}^s\otimes\dots\otimes\widehat{\Phi}^s$).
We write $\Phi \sim \Phi'$. This is the notion of \cite[Definition 4.2.35]{fooo09} for the model of $[0,1]\times\Cat$ given by the smooth forms on $[0,1]$ (\cite[Definition-Lemma 4.2.30]{fooo09}), which does not depend on the choice of the model (\cite[Lemma 4.2.36]{fooo09}), and it is an equivalence relation compatible with the composition
(\cite[Proposition 4.2.37 and Lemma 4.2.43]{fooo09}).
We say that the homotopy is {\it defined over} a subfield\index{defined over $\F$!homotopy} $\F \subset \R$ if $\Phi^s$ and $\frak H^s$ are piecewise polynomial in $s$ with coefficients in $\F$ (with finitely many pieces).
\end{defn}

\begin{lem}\label{lem16homotopy}
\begin{enumerate}
\item Let $\frak g$ be a cyclic $\mathcal G$-gapped coderivation of degree $-1$ (with no components of energy zero and length $\le 1$), and $D = [\widehat{\frak m},\widehat{\frak g}]$. Then $\exp(D)$ is a unipotent cyclic automorphism of $(\Cat,\frak m)$, and for
functors $A : \frak m \to \frak m^1$, $B : \frak m^0 \to \frak m$ we have $A\circ\exp(D)\circ B \sim A\circ B$.
\item (Homotopy extension) Let $(n,K) \le (n',K')$, $\Phi''$ an $A_{n',K'}$ functor, and $\Phi \sim \Phi'$ $A_{n,K}$ functors with $\Phi = \Phi''\vert_{I_{n,K}}$. Then there exists an $A_{n',K'}$ functor $\Phi'''$ with $\Phi''' \sim \Phi''$
and $\Phi'''\vert_{I_{n,K}} = \Phi'$. The same holds for the $\Gamma$-equivariant versions.
\item (Rationality) If $\Phi$, $\Phi'$ are defined over $\Q$ and $\Phi \sim \Phi'$ by a homotopy over $\R$, then $\Phi \sim \Phi'$ by a homotopy defined over $\Q$.
\end{enumerate}
\end{lem}
\begin{proof}
(1) $D$ is a coderivation, $[D,\widehat{\frak m}] = \frac12[\widehat{\frak g},[\widehat{\frak m},\widehat{\frak m}]] = 0$, and $D$ is cyclic since $\frak g$ and $\frak m$ are (Remark \ref{rem134}); unipotence follows from the assumption on $\frak g$, and $\exp(D)$ is a finite sum on each
component. Put $\Phi^s = A\circ\exp(sD)\circ B$. Using $A\circ\widehat{\frak m} = \widehat{\frak m}^1\circ A$ and $\exp(sD)\circ B\circ\widehat{\frak m}^0 = \widehat{\frak m}\circ\exp(sD)\circ B$, we obtain (\ref{form16homotopy}) with
$\widehat{\frak H}^s = A\circ\widehat{\frak g}\circ\exp(sD)\circ B$, which is the $\widehat{\Phi}^s$-coderivation induced by its components.
\par
(2) Let $(\Phi^s,\frak H^s)$ be a homotopy from $\Phi$ to $\Phi'$. We extend $\frak H^s$ to the components in $I_{n',K'}$ arbitrarily (cyclically, $\Gamma$-equivariantly by averaging, and polynomially in $s$), and solve (\ref{form16homotopy}) with $\widehat{\Phi}^0 = \widehat{\Phi}''$ for the
components in $I_{n',K'}$. Since the right hand side of (\ref{form16homotopy}) involves, for each component, only the components of $\Phi^s$ which are smaller in the order of Lemma \ref{lem138}, the equation is solved by integration,
component by component, and the solution is polynomial in $s$ and agrees with the given one on $I_{n,K}$. The functor equation $\widehat{\frak m}^1\circ\widehat{\Phi}^s = \widehat{\Phi}^s\circ\widehat{\frak m}^0$ holds for all $s$, since both sides satisfy the same linear
differential equation (\ref{form16homotopy}) composed with $\widehat{\frak m}^0$ and $\widehat{\frak m}^1$, and they agree at $s = 0$. We put $\Phi''' = \Phi^1$. Cyclicity is preserved by the cyclicity of $\frak H^s$, as in Theorem \ref{thm1313}.

\par
(3) Put $\theta = \Phi^{-1}\circ\Phi'$, a unipotent cyclic automorphism of $\frak m^0$ defined over $\Q$, homotopic to the identity over $\R$ (by the compatibility of $\sim$ with the composition). It suffices to show that $\theta$ is homotopic to the identity over $\Q$.
Since $\theta$ is unipotent, $a = \log\theta$ is a cyclic coderivation defined over $\Q$ with $[\widehat{\frak m}^0,a] = 0$ (Lemma \ref{lem1314}). We use the induction over the components in the order of Lemma \ref{lem138}. Let $a_{\lambda}$ be the lowest nonzero component of $a$.
If $(\theta^s,\frak H^s)$ is a homotopy from the identity to $\theta$ over $\R$, then the lowest component of (\ref{form16homotopy}) gives $a_{\lambda} = \delta_0\big(\int_0^1\frak H^s_{\lambda}ds\big)$, where $\delta_0 = [\widehat{\frak m}^0_{*,0},\cdot]$ is the Hochschild differential of the energy zero part
(in the cyclic complex). Since $a_{\lambda}$ is defined over $\Q$ and $\delta_0$ is defined over $\Q$, there exists a cyclic $\frak g_{\lambda}$ over $\Q$ with $a_{\lambda} = \delta_0\frak g_{\lambda}$. Then $\theta' = \theta\circ\exp(-[\widehat{\frak m}^0,\widehat{\frak g}_{\lambda}])$ is defined over $\Q$,
homotopic to the identity over $\R$ (by (1)), and $\log\theta'$ has no components $\le\lambda$. Since $I_{n,K}$ is finite, after finitely many steps we obtain $\theta = \exp([\widehat{\frak m}^0,\widehat{\frak g}_{\lambda_N}])\circ\dots\circ\exp([\widehat{\frak m}^0,\widehat{\frak g}_{\lambda_1}])$ with
$\frak g_{\lambda_i}$ over $\Q$, which is homotopic to the identity over $\Q$ by (1) (the homotopies $\exp(s[\widehat{\frak m}^0,\widehat{\frak g}])$ are polynomial in $s$ with rational coefficients on each component).
\end{proof}

\begin{lem}\label{lem16unital}
Let $\frak m^0$, $\frak m^1$ be cyclic strictly unital $A_{n,K}$ structures on $\Cat$ satisfying the assumptions of Corollary \ref{cor;unit}, and $\Phi : \frak m^0 \to \frak m^1$ a unipotent cyclic (not necessarily unital) $A_{n,K}$ functor over $\Q$.
Then there exist a cyclic strictly unital structure $\frak m^1_{\rm new}$, a unipotent cyclic isomorphism $\Theta : \frak m^1 \to \frak m^1_{\rm new}$ and a unipotent, cyclic and unital functor $\Phi_{\rm u} : \frak m^0 \to \frak m^1_{\rm new}$, all over $\Q$, such that
$$
\Phi_{\rm u} \sim \Theta\circ\Phi.
$$
If $n$ is even, we can take $\frak m^1_{\rm new} = \frak m^1$ and $\Theta = {\rm id}$.
\end{lem}
\begin{proof}
We apply the inductive procedure in the proof of Corollary \ref{cor;unit} (2) for $n$ odd to $\Phi$, for any $n$. If $n$ is even, the numbers $\rho$ there vanish by Lemma \ref{lem;unitparity} (3), so that the steps (2) and (3) of that procedure are not performed.
The step (1) replaces $\Phi$ by $\Phi\circ\exp(-[\widehat{\frak m}^0,\widehat{\frak k}])$, which is homotopic to $\Phi$ by Lemma \ref{lem16homotopy} (1). The steps (2) and (3) replace $\Phi$ by $\exp(-\widehat g)\circ\Phi$ and $\Theta_1^{-1}\circ\Phi$, and $\frak m^1$ 
correspondingly; we let $\Theta$ be the composition of these isomorphisms of the target. For the $A_{n,K}$ version only finitely many steps are needed, and the homotopies compose (Lemma \ref{lem16homotopy} and the compatibility of $\sim$ with the composition).
\end{proof}

\subsubsection{Paths of the choices and the functors}

We denote by $\Xi$ the totality\glsadd{syX8xi} of the choices used to define $\frak m^{(n,K)}$ in Section \ref{sec;Ank} with fixed $P_a$ and $G$: the Kuranishi structures on the spaces $\mathcal M_{k+1}(\beta)$ and the multivalued perturbations
(for the components relevant to $I_{n,K}$). A {\it path} $\gamma$ from $\Xi_0$ to $\Xi_1$ is a family of such choices parametrized by $[0,1]$, constant near $t = 0, 1$, together with the families of perturbations of Sections \ref{sec;Ainfty} and
\ref{sec;selfglue} (the multivalued perturbations $\frak s$ of the families and the families $\{\frak s_{\xi}\}$ near them). By Sections \ref{sec;Ainfty} and \ref{sec;selfglue}, a path $\gamma$ (satisfying the genericity of Lemma \ref{lem;16walls})
determines a unipotent cyclic $A_{n,K}$ functor
$$
\Phi_{\gamma} : (H(R;\Q),\frak m_{\Xi_0}) \to (H(R;\Q),\frak m_{\Xi_1}).
$$

\begin{prop}\label{prop16compose}
Let $\gamma_1$ be a path from $\Xi_0$ to $\Xi_1$, $\gamma_2$ a path from $\Xi_1$ to $\Xi_2$, and $\gamma_2 * \gamma_1$ their concatenation (reparametrized to $[0,1]$). Then $\Phi_{\gamma_2*\gamma_1} = \Phi_{\gamma_2}\circ\Phi_{\gamma_1}$.
\end{prop}
\begin{proof}
Since the families are constant near the ends, the families for $\gamma_2*\gamma_1$ are those for $\gamma_1$ over $[0,1/2]$ and those for $\gamma_2$ over $[1/2,1]$, and the zeros of the zero dimensional families have times different from $1/2$.
In a refined time-ordered tree $\hat{\hat\Gamma}$ contributing to $\Phi_{\gamma_2*\gamma_1}$, the outer vertices with times larger than $1/2$ form a subtree containing the root (by the time ordering), and those with times smaller than $1/2$ form
the subtrees attached to it. Hence $\hat{\hat\Gamma}$ is decomposed uniquely into a refined time-ordered tree for $\gamma_2$ and refined time-ordered trees for $\gamma_1$ attached to its exterior vertices, and conversely. The space
$\Delta(\Gamma)$ restricted to such configurations is the product of the corresponding spaces (after the reparametrization), and the random perturbations are independent. The probabilities in the rationality argument of Section
\ref{subsec;16general} factorize, since two outer vertices carrying the same zero have both times smaller or both larger than $1/2$. Hence the count is the sum of the products of the counts, which is the composition
$\Phi_{\gamma_2}\circ\Phi_{\gamma_1}$.
\end{proof}

\begin{prop}\label{prop16pathhomotopy}
Let $\gamma$, $\gamma'$ be two paths from $\Xi_0$ to $\Xi_1$. Then $\Phi_{\gamma} \sim \Phi_{\gamma'}$, by a homotopy defined over $\Q$.
\end{prop}
\begin{proof}
We first construct a homotopy over $\R$, using the random perturbation of Section \ref{sec;selfglue} in both directions of a two parameter family, and then apply Lemma \ref{lem16homotopy} (3).
\par
{\it Step 1 (the two parameter family).} By the relative version of the construction (as in Subsection \ref{subsec;15family}), there exists a family $H$ of the choices parametrized by $(\sigma,t) \in [0,1]^2$ with $H(0,\cdot) = \gamma$,
$H(1,\cdot) = \gamma'$, $H(\sigma,0) = \Xi_0$, $H(\sigma,1) = \Xi_1$, constant near $t = 0,1$ and near $\sigma = 0,1$. We write $\gamma_{\sigma} = H(\sigma,\cdot)$. For each inner tree $\Gamma$ we have the family of moduli spaces $\mathcal M(\Gamma;\vec a)^{[0,1]^2}$ over the square,
and we choose on it a multivalued perturbation $\frak s$ restricting to those of $\gamma$, $\gamma'$, and a CF-perturbation $\{\frak s_{\xi}\}_{\xi\in\frak X_{\Gamma}}$ close to $\frak s$, satisfying the conditions (1)--(3) of Section \ref{subsec;16general} and the following
strengthening of (4):
\begin{enumerate}
\item[(4$'$)] for each zero $z$ of $\frak s$ on a family of dimension $\le 1$ over the square, the map $\xi \mapsto z_{\xi}$ composed with the projection to $[0,1]^2$ is a submersion onto its image (for example, the family contains the translations in both directions of
the square, cut off near its boundary).
\end{enumerate}
The zero sets of $\frak s$ on the families of virtual dimension $-1$ (at fixed choice) are curves in the square, and on those of virtual dimension $-2$ they are finitely many points $w$ (the walls, Step 2 of the description below).
\par
{\it Step 2 (the operations).} For $\sigma \in [0,1]$ let $\Phi_{\sigma}$ be defined by the counts of the zero dimensional moduli spaces of time-ordered products along $\gamma_{\sigma}$ (Section \ref{subsec;15moduli}), where the outer vertex $v$ (Definition \ref{defn15hathat}) carries the inner family at the
point $(\sigma,{\rm t}(v))$ with the perturbation $\frak s_{\xi_v}$, and the count is the integral over $\prod_v\frak X_{\Gamma(v)}$ with the product measure. Let $\frak H_{\sigma}\,d\sigma$ be defined in the same way by the configurations in which exactly one outer vertex $v_*$
carries a zero of a family of virtual dimension $-2$ (at fixed choice), that is, a point $w_{\xi_{v_*}}$ of the square, whose first coordinate is $\sigma$, and the other outer vertices carry zeros of families of virtual dimension $-1$ at the points $(\sigma,{\rm t}(v))$.
By (4$'$), after the integration over the parameters, $\Phi_{\sigma}$ and $\frak H_{\sigma}$ are smooth functions of $\sigma$ (the first coordinate of $w_{\xi}$ has a smooth distribution, and so have the values of $\sigma$ at which two zeros of different families have the same time).
They are cyclic, by the cyclic invariance of the data. For $\sigma = 0,1$, $\Phi_{\sigma} = \Phi_{\gamma}, \Phi_{\gamma'}$, since the data are constant near $\sigma = 0,1$, and $\frak H_{\sigma} = 0$ near $\sigma = 0, 1$.
\par
{\it Step 3 ($\Phi_{\sigma}$ is a functor).} For each fixed $\sigma$, the configurations containing a zero of a family of virtual dimension $-2$ do not occur, except for a set of parameters $\xi$ of measure zero. Hence the proof of the $A_{n,K}$ relation in Section
\ref{subsec;16general} applies, and $\Phi_{\sigma}$ is a unipotent cyclic $A_{n,K}$ functor from $\frak m_{\Xi_0}$ to $\frak m_{\Xi_1}$.
\par
{\it Step 4 (the homotopy equation).} We apply Stokes' formula for CF-perturbations to the one dimensional moduli spaces over an interval $\sigma \in [\sigma_1,\sigma_2]$. By the dimension formula of Section \ref{subsec;15moduli} (with one more parameter $\sigma$), a configuration
is of dimension one over the $\sigma$-interval if either (a) all the outer vertices carry zeros of families of virtual dimension $-1$, or (b) one outer vertex $v_*$ carries a zero $w$ of a family of virtual dimension $-2$ and one other outer vertex $v_0$ carries a zero of a family
of virtual dimension $0$ (at fixed choice), the others carrying zeros of families of virtual dimension $-1$. The boundary consists of the following parts.
\begin{enumerate}
\item The fibers of (a) over $\sigma_1$, $\sigma_2$. They give $\Phi_{\sigma_2} - \Phi_{\sigma_1}$.
\item The faces (C1), (C4) of Section \ref{subsec;15moduli} (two outer vertices joined by an outer edge at the same time) and the faces (D1), (D2) of the inner trees. They cancel as in Section \ref{subsec;16general}. This includes the case where the time of the vertex
$v_0$ in (b) coincides with that of $v_*$: this face is identified with the end of a curve of zeros of a family of virtual dimension $-1$ whose face (B1) or (B2) is the product of the family of $w$ and that of $v_0$, which is a boundary point of a configuration of type (a).
These two cancel. (These are the curves which end at $w$.) It also includes the crossings of the curves (the points of type (W2) in Step 2 below) and the births and deaths of pairs of zeros of the same family (where the projection of a curve to the
$\sigma$-axis has a critical point), which cancel in the same way as in Section \ref{subsec;16general} (two zeros of the same family with opposite orientations at the same time).
\item The faces ${\rm t}(v_0) = 0$ in (b), where $v_0$ is a leaf of the outer tree. At $t = 0$ the family of $v_0$ defines $\frak m_{\Xi_0}$, and these faces give $\int_{\sigma_1}^{\sigma_2}\frak H_{\sigma}\circ\widehat{\frak m}_{\Xi_0}\,d\sigma$.
\item The faces ${\rm t}(v_0) = 1$ in (b), where $v_0$ is the outer vertex adjacent to the root. At $t = 1$ the family of $v_0$ defines $\frak m_{\Xi_1}$, and the branches attached to $v_0$ are configurations of type (a) except the one containing $v_*$; these give
$\int_{\sigma_1}^{\sigma_2}\frak m_{\Xi_1}\circ\widehat{\frak H}_{\sigma}\,d\sigma$, where $\widehat{\frak H}_{\sigma}$ is the $\widehat{\Phi}_{\sigma}$-coderivation induced by $\frak H_{\sigma}$. Here we use that the branches carry independent parameters, so that the integral over the parameters of
a branch of type (a) is the corresponding component of $\Phi_{\sigma}$, and that the configurations with two copies of $w$ at the same $\sigma$ have measure zero by (4$'$).
\end{enumerate}
The configurations of type (a) do not reach the faces ${\rm t} = 0, 1$, since the families are constant near $t = 0, 1$ and the families of virtual dimension $-1$ have no zeros there. Therefore
$$
\Phi_{\sigma_2} - \Phi_{\sigma_1} = \pm\int_{\sigma_1}^{\sigma_2}\big(\widehat{\frak m}_{\Xi_1}\circ\widehat{\frak H}_{\sigma} + \widehat{\frak H}_{\sigma}\circ\widehat{\frak m}_{\Xi_0}\big)\,d\sigma
$$
on the components, which is (\ref{form16homotopy}) in the integrated form. Hence $(\Phi_{\sigma},\frak H_{\sigma})$ is a homotopy over $\R$ from $\Phi_{\gamma}$ to $\Phi_{\gamma'}$.
\par
{\it Step 5 (rationality).} $\Phi_{\gamma}$ and $\Phi_{\gamma'}$ are defined over $\Q$ (Section \ref{subsec;16general}). By Lemma \ref{lem16homotopy} (3), they are homotopic over $\Q$.
\end{proof}

\begin{rem}\label{rem16walls}
The homotopy of the proof can be described in terms of the walls, which is the bifurcation picture. Generically the zeros $w$ of the families of virtual dimension $-2$ have mutually distinct first coordinates $\sigma_1 < \dots < \sigma_N$ (the walls).
Without the random perturbation, $\Phi_{\gamma_{\sigma}}$ is locally constant in $\sigma$ outside the walls (as in Lemma \ref{lem17walls}), it does not change at the crossings of two curves (the points of type (W2): two zeros $z_1$, $z_2$ of families of virtual dimension $-1$
at the same point, joined through $\Pi$, which are zeros of the faces (B1), (B2) of the family obtained by joining the two inner trees by an edge carrying $G$) nor at the births and deaths of pairs of zeros, and it changes at a wall $\sigma_j$ of type (W1)
(a zero $w$ of a single family of virtual dimension $-2$, in its interior). With the random perturbation, the change at $\sigma_j$ is spread over a small interval, and $\frak H_{\sigma}$ is supported near the walls. To first order in the energy of $w$, the change at a wall of type
(W1) is the composition with $\exp(\pm[\widehat{\frak m}^w,\widehat{\frak g}_w])$, where $\frak g_w$ is the count of $w$ and $\frak m^w$ the structure at $w$: the curves ending at $w$ are those of the families whose faces are the products of the family of $w$ and a family of virtual
dimension $0$, and their counts are the terms of $[\widehat{\frak m}^w,\widehat{\frak g}_w]$.
\end{rem}

\begin{cor}\label{cor16square}
Let $\Xi_{ij}$ ($i,j \in \{0,1\}$) be four choices, $\frak m_{ij}$ the corresponding $A_{n,K}$ structures, and $\gamma_{\bullet j}$ (resp. $\gamma_{i\bullet}$) paths from $\Xi_{0j}$ to $\Xi_{1j}$ (resp. from $\Xi_{i0}$ to $\Xi_{i1}$).
Then the two functors $\Phi_{\gamma_{1\bullet}}\circ\Phi_{\gamma_{\bullet 0}}$ and $\Phi_{\gamma_{\bullet 1}}\circ\Phi_{\gamma_{0\bullet}}$ from $\frak m_{00}$ to $\frak m_{11}$ are homotopic.
\end{cor}
\begin{proof}
By Proposition \ref{prop16compose} they are $\Phi_{\gamma_{1\bullet}*\gamma_{\bullet 0}}$ and $\Phi_{\gamma_{\bullet 1}*\gamma_{0\bullet}}$, and the two concatenated paths are paths from $\Xi_{00}$ to $\Xi_{11}$. Hence the corollary follows from Proposition \ref{prop16pathhomotopy}.
\end{proof}

The same holds when we compare the restriction of the choices for $(n',K')$ with the choices for $(n,K)$, $(n,K) \le (n',K')$, as in the second statement of Theorem \ref{thm15main}.

\subsubsection{The uniqueness of the limit}

\begin{thm}\label{thm16unique}
The cyclic, unital, $\mathcal G$-gapped filtered $A_{\infty}$ structure $\frak m^{(\infty)}$ on $H(R;\Q)$ of Theorem \ref{thm11} is independent of the choices of the Kuranishi structures and the multivalued perturbations (with fixed $P_a$ and $G$) and of the
sequence $(n_a,K_a)$, up to cyclic unital pseudo-isotopy over $\Q$ (after changing the strictification as in Corollary \ref{cor;unit} (2) if $n$ is odd).
\end{thm}
\begin{proof}
Let $\{\Xi^{(a)}_{\varepsilon}\}_a$ ($\varepsilon = 0,1$) be two systems of choices (we may assume that the sequences $(n_a,K_a)$ are the same, by passing to a common refinement, which does not change the limits up to pseudo-isotopy by the construction
of Theorem \ref{thm1317}). Let $\frak m^{(a)}_{\varepsilon}$, $S^{(a)}_{\varepsilon}$, $\Phi^{(a)}_{\varepsilon}$ and $\Psi^{(a)}_{\varepsilon} : \frak m^{(\infty)}_{\varepsilon} \to \frak m^{(a)}_{\varepsilon}$ be as in the proof of Theorem \ref{thm11} and Theorem \ref{thm1317}: $S^{(a)}_{\varepsilon}$ is the 
(final, possibly replaced) strictification, and $\Phi^{(a)}_{\varepsilon}$ is the unital functor of Step 2 there, with $\Phi^{(a)}_{\varepsilon} \sim S^{(a+1)}_{\varepsilon}\vert\circ\Phi_{\gamma_{\varepsilon}}\circ(S^{(a)}_{\varepsilon})^{-1}$ for a path $\gamma_{\varepsilon}$ from $\Xi^{(a)}_{\varepsilon}$ to the restriction of $\Xi^{(a+1)}_{\varepsilon}$. 
By Theorem \ref{thm1317}, $\Psi^{(a+1)}_{\varepsilon}\vert_{I_{n_a,K_a}} = \Phi^{(a)}_{\varepsilon}\circ\Psi^{(a)}_{\varepsilon}$.
We choose paths $\gamma^{(a)}$ from $\Xi^{(a)}_0$ to $\Xi^{(a)}_1$, and put $F^{(a)} = S^{(a)}_1\circ\Phi_{\gamma^{(a)}}\circ(S^{(a)}_0)^{-1}$, a unipotent cyclic (not necessarily unital) functor over $\Q$.
By Corollary \ref{cor16square} (applied to the four choices $\Xi^{(a)}_0$, $\Xi^{(a)}_1$ and the restrictions of $\Xi^{(a+1)}_0$, $\Xi^{(a+1)}_1$), composed with the strictifications (the strictifications at the two intermediate corners cancel),
\begin{equation}\label{form16square}
F^{(a+1)}\vert_{I_{n_a,K_a}}\circ\Phi^{(a)}_0 \sim \Phi^{(a)}_1\circ F^{(a)}.
\end{equation}
We construct unipotent cyclic $A_{n_a,K_a}$ functors $F_a : \frak m^{(\infty)}_0\vert_{I_{n_a,K_a}} \to \frak m^{(\infty)}_1\vert_{I_{n_a,K_a}}$ with $F_{a+1}\vert_{I_{n_a,K_a}} = F_a$, by induction on $a$. Put
$F_1 = (\Psi^{(1)}_1)^{-1}\circ F^{(1)}\circ\Psi^{(1)}_0$. Suppose $F_a$ is constructed and $F_a \sim (\Psi^{(a)}_1)^{-1}\circ F^{(a)}\circ\Psi^{(a)}_0$. Let $G_{a+1} = (\Psi^{(a+1)}_1)^{-1}\circ F^{(a+1)}\circ\Psi^{(a+1)}_0$. Since
$\Psi^{(a+1)}_{\varepsilon}\vert_{I_{n_a,K_a}} = \Phi^{(a)}_{\varepsilon}\circ\Psi^{(a)}_{\varepsilon}$, (\ref{form16square}) and the compatibility of $\sim$ with the composition give $G_{a+1}\vert_{I_{n_a,K_a}} \sim F_a$. By Lemma \ref{lem16homotopy} (2) there exists $F_{a+1} \sim G_{a+1}$ with
$F_{a+1}\vert_{I_{n_a,K_a}} = F_a$. The limit $F_{\infty} = \varprojlim F_a$ is a unipotent cyclic filtered $A_{\infty}$ functor from $\frak m^{(\infty)}_0$ to $\frak m^{(\infty)}_1$, defined over $\Q$.
By Corollary \ref{cor;unit} (2) and Proposition \ref{prop1320}, $\frak m^{(\infty)}_0$ and $\frak m^{(\infty)}_1$ are pseudo-isotopic as cyclic unital structures over $\Q$ (after changing the strictification if $n$ is odd). 
The independence of the choice of $P_a$ and $G$ is Theorem \ref{thm22PG}.
\end{proof}

\subsubsection{The closed-open and open-closed maps}
\label{subsec;22qp}

We next show that the closed-open map $\frak q$ and the open-closed map $\frak p$ obtained by the homotopy inductive limits (Subsections \ref{subsec;17limit} and \ref{subsec;18limit}) are independent of the choices, compatibly with Theorem \ref{thm16unique}.
We use the bulk deformation form: $\frak q$ is encoded in the $R^{\rm sup}$-linear structure $\frak m^{\frak b}$ (Lemma \ref{lem17bulk}), and $\frak p$ in the $R^{\rm sup}$-linear chain map $\frak p^{\frak b}$ (Definition \ref{defn18Linftyhomotopy}).

\begin{thm}\label{thm22qp}
Let $\frak m^{\frak b,(\infty)}_{\varepsilon}$, $\frak p^{\frak b,(\infty)}_{\varepsilon}$ ($\varepsilon = 0,1$) be obtained from two systems of choices (with fixed $P_a$, $G$, $Q_b$, $Q^c$). Then:
\begin{enumerate}
\item There exists a unipotent cyclic $R^{\rm sup}$-linear filtered $A_{\infty}$ isomorphism $F^{\frak b}_{\infty} : \frak m^{\frak b,(\infty)}_0 \to \frak m^{\frak b,(\infty)}_1$ defined over $\Q$, whose reduction modulo $R^{\rm sup}_+$ is an isomorphism $F_{\infty}$ as in
Theorem \ref{thm16unique}. In terms of $\frak q$, this means that $\widehat{\frak q}^o_1$ is homotopic, as an $L_{\infty}$ homomorphism, to the composition of $\widehat{\frak q}^o_0$ with the isomorphism of the Hochschild complexes induced by $F_{\infty}$
(Subsection \ref{subsec;17Linfty}).
\item $\frak p^{\frak b,(\infty)}_1\circ(F^{\frak b}_{\infty})_*$ and $\frak p^{\frak b,(\infty)}_0$ are homotopic as $L_{\infty}$ module homomorphisms over $\frak q_0$, by a homotopy defined over $\Q$ (and factoring through the Connes complex).
\end{enumerate}
The same holds after the modifications for the unitality and the cyclic symmetry (Subsections \ref{subsec;17unit}, \ref{subsec;18cyclic}, \ref{subsec;18unit}), which are homotopies.
\end{thm}

\begin{proof}
(1) We repeat Subsections \ref{subsec;16pp} (the first two subsubsections) and the proof of Theorem \ref{thm16unique} $R^{\rm sup}_{\ell_0}$-linearly.
\par
{\it The functors of the paths.} A path $\gamma$ of the choices (now including the Kuranishi structures and the multisections on the spaces with interior marked points) determines a unipotent cyclic $R^{\rm sup}_{\ell_0}$-linear functor $\Phi^{\frak b}_{\gamma}$.
In Subsection \ref{subsec;17bifurcation} it is described as the composition $\exp(\widehat{\frak c}^{(N)})\circ\dots\circ\exp(\widehat{\frak c}^{(1)})$ over the walls; by Lemma \ref{lem17TOident}, this is the same as the functor given by the time-ordered products along $\gamma$
with the bulk inputs distributed among the outer vertices (and the random perturbation of Section \ref{sec;selfglue}). Thus the bifurcation description and the time-ordered products give the same functor, and we may use either.
\par
{\it Composition and homotopy.} Proposition \ref{prop16compose} holds for $\Phi^{\frak b}_{\gamma}$ without change (the walls of $\gamma_2*\gamma_1$ are those of $\gamma_1$ and of $\gamma_2$). The proof of Proposition \ref{prop16pathhomotopy} applies, with the bulk inputs distributed among the outer vertices:
the operations $\Phi^{\frak b}_{\sigma}$, $\frak H^{\frak b}_{\sigma}$ of Step 2 are symmetric in the bulk inputs and define $R^{\rm sup}_{\ell_0}$-linear maps in the bulk deformation form, and the boundary analysis of Step 4 is the same, the bulk inputs being distributed among the
outer vertices as in the proof of Proposition \ref{prop17wall} (this corresponds to the coproduct of $E(H(X)[2])$, Lemma \ref{lem17bulk}). The faces in which a bulk input is acted on by the coboundary of $H(X)$ vanish, since $Q_b$ are cycles. Hence
$\Phi^{\frak b}_{\gamma} \sim \Phi^{\frak b}_{\gamma'}$ by an $R^{\rm sup}_{\ell_0}$-linear homotopy over $\R$. Lemma \ref{lem16homotopy} holds $R^{\rm sup}_{\ell_0}$-linearly: in (1) and (2) the coefficient ring plays no role, and in (3) the induction is performed over the components
$(i,k,\alpha)$ (energy, length and monomials in $r$, Lemma \ref{lem17bulk}), the differential $\delta_0$ of the lowest component being $R^{\rm sup}_{\ell_0}$-linear and defined over $\Q$. Hence the homotopy can be taken over $\Q$.
\par
{\it The limit.} The construction of $\frak m^{\frak b,(\infty)}$ in Subsection \ref{subsec;17limit} is Theorem \ref{thm1317} over the coefficient rings $R^{\rm sup}_{\ell_a}$, applied to the functors $\Phi^{\frak b,(a)}$ of the paths. Therefore the proof of Theorem \ref{thm16unique} applies
$R^{\rm sup}$-linearly: we choose paths $\gamma^{(a)}$ from the choices for $\varepsilon = 0$ to those for $\varepsilon = 1$, put $F^{\frak b,(a)} = \Phi^{\frak b}_{\gamma^{(a)}}$, use Corollary \ref{cor16square} ($R^{\rm sup}$-linearly) to see that the squares (\ref{form16square}) commute up to homotopy, and
use Lemma \ref{lem16homotopy} (2) inductively to obtain $F^{\frak b}_{\infty} = \varprojlim F^{\frak b}_a$. Its reduction modulo $R^{\rm sup}_+$ is the functor $F_{\infty}$ of the proof of Theorem \ref{thm16unique}, if we use the same paths for the bulk-free part.
The interpretation in terms of $\frak q$ is the last paragraph of Subsection \ref{subsec;17Linfty}.
\par
(2) {\it Each level.} For a path $\gamma$ as above, the proof of Theorem \ref{thm18indep} (by the bifurcation argument, or equivalently by the time-ordered products with output as in the proof of Theorem \ref{thm;comparisonp}) gives an $R^{\rm sup}$-linear map $\frak h_{\gamma}$, factoring through the
truncated Connes complex, with
$$
\frak p^{\frak b}_{\Xi_1}\circ(\Phi^{\frak b}_{\gamma})_* - \frak p^{\frak b}_{\Xi_0} = \frak h_{\gamma}\circ\delta^{\frak b}_H,
$$
that is, a homotopy of $L_{\infty}$ module homomorphisms (Definition \ref{defn18Linftyhomotopy}). A homotopy $(\Phi^s,\frak H^s)$ between two functors induces a chain homotopy between the induced maps of the Hochschild chains (and of the Connes complexes), given by the insertion of
$\frak H^s$ integrated over $s$; it is $R^{\rm sup}$-linear if the homotopy is. (We regard the Hochschild chain complex as the cyclic bar complex, on which the Hochschild boundary and $\Phi_*$ are induced by $\widehat{\frak m}$ and $\widehat{\Phi}$ in the same way as on $B\Cat$. 
Let $K^s$ be the map induced by the $\widehat{\Phi}^s$-coderivation $\widehat{\frak H}^s$, that is, $\Phi^s_*$ with $\frak H^s$ inserted at one place, the place of $x_0$ included. Then (\ref{form16homotopy}) gives $\frac{d}{ds}\Phi^s_* = \delta^1_H\circ K^s + K^s\circ\delta^0_H$, 
so that $\Phi'_* - \Phi_* = \delta^1_H\circ K + K\circ\delta^0_H$ with $K = \int_0^1K^s\,ds$, up to sign. $K$ factors through the Connes complexes since the data are cyclic.) Since the target of $\frak p$ has the zero differential, we do not need any compatibility between these homotopies (no homotopy between homotopies): for the $L_{\infty}$ module homomorphisms, two of them are
homotopic if and only if their difference is of the form $\frak h\circ\delta^{\frak b}_H$, and this relation is transitive and compatible with the composition with the chain maps induced by functors.
\par
{\it The limit.} Let $\frak p'_{\varepsilon,a}$ be the maps of Lemma \ref{lem18limit} for $\varepsilon = 0,1$, and $F^{\frak b}_a$ the functors of (1). Put
$$
D_a = \frak p'_{1,a}\circ(F^{\frak b}_a)_* - \frak p'_{0,a} : C_{0,a} \to V_a,
$$
where $C_{0,a}$ is the truncated Connes complex of $\frak m^{\frak b,(\infty)}_0$. Since the $\frak p'_{\varepsilon,a}$ and the $F^{\frak b}_a$ are compatible with the truncations, $D_a\circ\pi_a = r_a\circ D_{a+1}$. By the construction, $\frak p'_{\varepsilon,a}$ is homotopic to
$\frak p^{\frak b,(a)}_{\varepsilon}\circ(\Psi^{\frak b,(a)}_{\varepsilon})_*$, $F^{\frak b}_a$ is homotopic to $(\Psi^{\frak b,(a)}_1)^{-1}\circ F^{\frak b,(a)}\circ\Psi^{\frak b,(a)}_0$, and $\frak p^{\frak b,(a)}_1\circ(F^{\frak b,(a)})_*$ is homotopic to $\frak p^{\frak b,(a)}_0$ by the previous paragraph. Hence
$D_a = L_a\circ\delta^{\frak b}_H$ for some $R^{\rm sup}_{\ell_a}$-linear map $L_a$ over $\Q$ factoring through the Connes complex. We make the $L_a$ compatible by induction on $a$. Suppose $L_a$ is chosen, and let $L'_{a+1}$ be any map with $D_{a+1} = L'_{a+1}\circ\delta^{\frak b}_H$.
Then $N = r_a\circ L'_{a+1} - L_a\circ\pi_a$ vanishes on the image of $\delta^{\frak b}_H$. We choose an $R^{\rm sup}_{\ell_{a+1}}\otimes\Lambda^{\Q}_0$-linear lift $s$ of $r_a$ (which exists since $V_a$ and $V_{a+1}$ are free, as in the proof of Lemma \ref{lem18limit}) and put
$L_{a+1} = L'_{a+1} - s\circ N$. Then $L_{a+1}\circ\delta^{\frak b}_H = D_{a+1}$ (since $N\circ\delta^{\frak b}_H = 0$) and $r_a\circ L_{a+1} = L_a\circ\pi_a$. The limit $L = \varprojlim L_a$ satisfies
$\frak p^{\frak b,(\infty)}_1\circ(F^{\frak b}_{\infty})_* - \frak p^{\frak b,(\infty)}_0 = L\circ\delta^{\frak b}_H$, which is (2).
\par
The modifications for the unitality and the cyclic symmetry are of the form $\frak m \mapsto \Theta^*\frak m$ with unipotent isomorphisms $\Theta$ (for $\frak q$) and $\frak p \mapsto \frak p - h\circ\delta^{\frak b}_H$ (for $\frak p$); they are performed relative to the full subcategories and do not
affect the statements, by the same arguments.
\end{proof}

\subsection{Independence of the choice of the cycles $P_a$ and the chain $G$}
\label{subsec;22PG}

The constructions also depend on the choice of the smooth simplicial cycles $P_a$ representing a basis of $H(\tilde L)$ and of the chain $G$ with $\partial G = \Delta - \Pi$ (Section \ref{sec;moduli}). We show that this dependence disappears up to
isomorphism, by doubling the objects.

\subsubsection{The theorem and an outline of the proof}
\label{subsec;22PGoutline}

\begin{thm}\label{thm22PG}
Let $(P_a,G)$ and $(P'_a,G')$ be two such choices, and $\frak m$, $\frak m'$ the cyclic, unital, $\mathcal G$-gapped filtered $A_{\infty}$ structures on $H(R;\Q)$ obtained by Theorem \ref{thm11} (before the deformation by the bounding cochains).
Then there exists a unipotent cyclic filtered $A_{\infty}$ isomorphism $(H(R;\Q),\frak m) \to (H(R;\Q),\frak m')$ defined over $\Q$. If $n$ is even it is unital; if $n$ is odd it is unital after changing the strictification of $\frak m'$ 
as in Corollary \ref{cor;unit} (2). In particular $\frak m$ and $\frak m'$ are pseudo-isotopic as cyclic unital structures (Proposition \ref{prop1320}), after this change if $n$ is odd.
The same holds for the categories $\mathcal L$, $\mathcal L'$ obtained after the deformation by the bounding cochains, and for the closed-open and open-closed maps, up to homotopy.
\end{thm}
\begin{proof}
{\it Step 1 (doubling).} We consider each component $\tilde L_c$ twice, as two objects $c^0$ and $c^1$ with the same underlying immersed Lagrangian submanifold, and use the framework of Subsection \ref{subsec;12local} (with the trivial local systems):
the objects are labels, and for each pair of labels with the same Lagrangian submanifold we choose the cycles representing the basis of the cohomology, the dual basis, $\Pi$ and the chain $G$. For the pairs $(c^0,c'^0)$ we use $(P_a,G)$, for the pairs
$(c^1,c'^1)$ we use $(P'_a,G')$, and for the mixed pairs $(c^0,c'^1)$, $(c^1,c'^0)$ we choose new cycles $P''_a$ (with the dual basis) and chains $G''_{01}$, $G''_{10} = \tau_*G''_{01}$ with $\partial G''_{01} = \Delta - \Pi''_{01}$. (We take the cycle representing the class $1$
to be the fundamental cycle $[\tilde L]$ in all cases.) The objects $c^0$ and $c'^1$ are not transversal to each other, but the construction of Subsection \ref{subsec;12local} does not need it: the switching components and the diagonal
components are treated in the same way as for a single label.
\par
We remark that the doubled collection does not satisfy the assumptions on ${\bf L}$ in Section \ref{sec;intro} if we regard $c^0$ and $c^1$ as different Lagrangian submanifolds: the immersion $\tilde L\sqcup\tilde L \to X$
has non-transversal self-intersections (along the whole of $L$), it has points other than double points (a self-intersection point of $L$ gives four preimages), and its image has triple points. However, this causes no problem.
The labels only decorate the boundary regions of the disks and do not change the moduli spaces: a disk with labeled boundary regions is a disk with boundary on the original immersed Lagrangian submanifold $L = (\tilde L,i_L)$, with switching only at the
self-intersection points of $L$, and its moduli space, Kuranishi structure and evaluation maps are those of $L$. The assumptions on ${\bf L}$ (transversal double points, no triple points) are used only for these moduli spaces, that is, only for $L$ itself.
A change of label without switching occurs along the diagonal component of $R = \tilde L\times_X\tilde L$, which is handled by the chains $\Pi''$, $G''$ in the same way as the diagonal component for a single label.
This is the same situation as in Subsection \ref{subsec;12local}, where several objects $(L,b)$, $(L,b')$ with the same $L$ are used.
\par
{\it Step 2 (the doubled category).} We apply the construction of Sections \ref{sec;Ank}--\ref{sec;selfglue} to the doubled objects. We choose the Kuranishi structures and the multivalued perturbations for the doubled category {\it relative} to those used for $\frak m$ and
$\frak m'$: on the spaces of decorated ribbon trees all of whose boundary regions are labeled by $0$ (resp. by $1$) we use the choices for $\frak m$ (resp. $\frak m'$). This is possible since the induction of Section \ref{sec;kuramulti} is performed
for the trees one by one, and the boundary of a tree with all labels $0$ consists of trees with all labels $0$. In the same way we take the functors of Theorem \ref{thm15main} and the homotopy inductive limit (Theorem \ref{thm1317}) relative to the full
subcategories (the inductive constructions of Lemmas \ref{lem1315}, \ref{lem1316} and Theorem \ref{thm1317} are component by component, and the components with all labels $0$ or all labels $1$ are fixed). We obtain a cyclic $\mathcal G$-gapped filtered $A_{\infty}$
category $\mathcal C''$ over $\Q$ whose objects are $\{c^0\}\cup\{c^1\}$.
\par
{\it Step 3 (the embeddings).} By construction, the full subcategories of $\mathcal C''$ on the objects $\{c^0\}$ and on $\{c^1\}$ are $(H(R;\Q),\frak m)$ and $(H(R;\Q),\frak m')$, respectively (before the strictification of the units).
\par
{\it Step 4 ($c^0$ and $c^1$ are isomorphic).} For each pair of labels $(c^{\varepsilon},c^{\varepsilon'})$ of the same component let ${\bf e}_{c^{\varepsilon'}c^{\varepsilon}} \in \mathcal C''(c^{\varepsilon},c^{\varepsilon'})$ be the element represented by the fundamental cycle $[\tilde L_c]$ in the diagonal component.
We say that $\mathcal C''$ is {\it strictly unital with respect to the relabelings}\index{strictly unital!with respect to the relabelings} if
\begin{equation}\label{form22relabel}
\frak m_2({\bf e}_{c^{\varepsilon'}c^{\varepsilon}},x) = x,\quad \frak m_2(y,{\bf e}_{c^{\varepsilon'}c^{\varepsilon}}) = (-1)^{\deg y}y,\quad \frak m_k(\dots,{\bf e}_{c^{\varepsilon'}c^{\varepsilon}},\dots) = 0 \ (k \ne 2),
\end{equation}
for all $c$ and {\it all} $\varepsilon,\varepsilon' \in \{0,1\}$, including $\varepsilon \ne \varepsilon'$. 
Here ${\bf e}_{c^{\varepsilon'}c^{\varepsilon}} \in \mathcal C''(c^{\varepsilon},c^{\varepsilon'})$, $x \in \mathcal C''(c^{\varepsilon'},d)$ and $y \in \mathcal C''(d,c^{\varepsilon})$, and on the right hand sides $x$ and $y$ are regarded as elements of 
$\mathcal C''(c^{\varepsilon},d)$ and $\mathcal C''(d,c^{\varepsilon'})$, respectively, by the identity of the underlying space $H(R;\Q)\otimes\Lambda^{\Q}_0$
(with the sign convention of the unit in Section \ref{sec;unit}). In other words, the algebra $S_c \cong M_2(\Q)$ spanned by the elements ${\bf e}_{c^{\varepsilon'}c^{\varepsilon}}$ (Lemma \ref{lem22classical}) acts by $\frak m_2$ on both sides by the relabelings, 
and the other operations vanish when one of the inputs is in $S_c$; in terms of the cyclic forms this means that the forms $\mathbb M_{k,i}$ with $(k,i) \ne (2,0)$ are $S$-normalized (Subsection \ref{subsec;22relabel}). 
For $\varepsilon = \varepsilon'$ this is the strict unitality of the full subcategories.
By Proposition \ref{prop22relabel} below, $\mathcal C''$ is isomorphic, by a unipotent cyclic isomorphism over $\Q$, to a structure which is strictly unital
with respect to the relabelings; on the full subcategories the isomorphism is the strictification of $\frak m$, resp. of $\frak m'$ (Corollary \ref{cor;unit} (1)), followed by a unital cyclic automorphism, 
except that for $n$ odd the strictification of $\frak m'$ may have to be changed as in Corollary \ref{cor;unit} (2). This is the obstruction theory of Section \ref{sec;unit} relative to the full subcategories, with the subalgebra $\F{\bf e}_c$ replaced by $S_c \cong M_2(\Q)$ (Subsection \ref{subsec;22relabel}).
\par
In particular ${\bf e}_{c^1c^0}$ and ${\bf e}_{c^0c^1}$ are $\frak m_1$-closed and $\frak m_2({\bf e}_{c^0c^1},{\bf e}_{c^1c^0}) = {\bf e}_{c^0c^0}$, so that $c^0$ and $c^1$ are isomorphic in $\mathcal C''$.
\par
{\it Step 5 (homological algebra).} Assume that $\mathcal C''$ is strictly unital with respect to the relabelings in the sense of (\ref{form22relabel}), for all pairs of labels, and let $\frak m^0$, $\frak m^1$ be the structures on the full subcategories (which are strictly unital, and are described in Proposition \ref{prop22relabel}).
The $A_{\infty}$ relation for $\frak m_{k+1}({\bf e}_{\cdot\cdot},x_1,\dots,x_k)$, together with (\ref{form22relabel}), gives $\frak m_2({\bf e},\frak m_k(x_1,\dots,x_k)) = \pm\frak m_k(\frak m_2({\bf e},x_1),x_2,\dots,x_k)$, and similarly
$$
\begin{gathered}
\frak m_k(\dots,\frak m_2(x_i,{\bf e}),x_{i+1},\dots) = \pm\frak m_k(\dots,x_i,\frak m_2({\bf e},x_{i+1}),\dots), \\ \frak m_2(\frak m_k(\dots,x_k),{\bf e}) = \pm\frak m_k(\dots,\frak m_2(x_k,{\bf e})),
\end{gathered}
$$
since all the other terms contain $\frak m_j$ with $j \ne 2$ and an input ${\bf e}$.
Therefore the relabeling of all the objects, which is the identity of the underlying spaces by (\ref{form22relabel}), is a strict filtered $A_{\infty}$ isomorphism from $\frak m^0$ to $\frak m^1$; that is, $\frak m^0 = \frak m^1$ (up to the signs fixed by the convention).
By Proposition \ref{prop22relabel}, $\frak m^0 = \theta_0^*\frak m$ for a unital cyclic unipotent automorphism $\theta_0$ over $\Q$. If $n$ is even, also $\frak m^1 = \theta_1^*\frak m'$ with $\theta_1$ unital, and 
$\theta_1\circ\theta_0^{-1}$ is a unipotent cyclic unital isomorphism from $\frak m$ to $\frak m'$ over $\Q$. If $n$ is odd, $\frak m^1$ is another strictification of $\frak m'$ in the sense of Corollary \ref{cor;unit} (2), and replacing $\frak m'$ by $\frak m^1$ 
we obtain the same conclusion.
\par
{\it The categories $\mathcal L$, $\mathcal L'$ and the maps $\frak q$, $\frak p$.} The bounding cochains are transported by this isomorphism, and the deformed categories are isomorphic. For $\frak q$ and $\frak p$ we apply the same doubling to the constructions of
Sections \ref{sec;CO} and \ref{sec;OC} (relative to the given ones); the unitality of $\frak q$ and $\frak p$ (Theorem \ref{theorem12} (4), Theorem \ref{themp} (4)) holds with respect to the relabelings in the same way, and the argument of Step 5 applied to the Hochschild cocycle
relation for $\frak q(g)$ with an input ${\bf e}$ inserted, and to $\frak p$, shows that the restrictions of the doubled $\frak q$, $\frak p$ to the two full subcategories correspond to each other under the relabeling, up to homotopy.
\end{proof}

\subsubsection{Strictification relative to the relabelings}
\label{subsec;22relabel}

We give the details of Step 4 of the proof of Theorem \ref{thm22PG}. Let $\mathcal C''$ be the doubled category of Step 2, and put
$$
S = \bigoplus_cS_c,\qquad S_c = \bigoplus_{\varepsilon,\varepsilon' \in \{0,1\}}\Q\,{\bf e}_{c^{\varepsilon'}c^{\varepsilon}} \subset \bigoplus_{\varepsilon,\varepsilon'}\overline{\mathcal C''}(c^{\varepsilon},c^{\varepsilon'}).
$$
Let $k = \bigoplus_{c,\varepsilon}\Q\,{\bf e}_{c^{\varepsilon}c^{\varepsilon}}$ be the semisimple algebra of the objects; the Hochschild complexes of a category are tensor products over $k$ (composable sequences).

\begin{lem}\label{lem22classical}
\begin{enumerate}
\item $\frak m''_{1,0} = 0$, and $\frak m''_{2,0}$ is the cup product on $H(\tilde L_c;\Q)$ for all the labels: $\frak m''_{2,0}({\bf e}_{c^{\varepsilon'}c^{\varepsilon}},x) = x$ and $\frak m''_{2,0}(y,{\bf e}_{c^{\varepsilon'}c^{\varepsilon}}) = (-1)^{\deg y}y$ in the sense of (\ref{form22relabel}).
\item $S$ is a subalgebra for $\frak m''_{2,0}$, and $S_c \cong M_2(\Q)$ by ${\bf e}_{c^{\varepsilon'}c^{\varepsilon}} \mapsto$ the matrix unit $E_{\varepsilon'\varepsilon}$. In particular $S$ is separable over $k$, with the separability idempotent $\frac12\sum_{c,\varepsilon,\varepsilon'}{\bf e}_{c^{\varepsilon}c^{\varepsilon'}}\otimes_k{\bf e}_{c^{\varepsilon'}c^{\varepsilon}}$.
\item The complement $\overline{\mathcal C''}^-$, spanned by the classes of positive degree and the switching components, is an $S$-bimodule and an ideal for $\frak m''_{2,0}$.
\end{enumerate}
\end{lem}
\begin{proof}
As in Lemma \ref{lem;unitclassical}: the energy zero part is given by the constant disks, so that $\frak m''_{2,0}(x,y)$ is the triple intersection number of the cycles representing $x$, $y$ and the dual of the output, which is the cup product of the
cohomology classes, whatever cycles ($P_a$, $P'_a$ or $P''_a$) we use for the labels. The fundamental class is the unit, and the classes of positive degree form an ideal.
\end{proof}

We call a cyclic form $\mathbb F$ on $\mathcal C''$ (with at least two inputs) {\it $S$-normalized}\index{S-normalized@$S$-normalized} if it vanishes when one of the inputs is in $S$, except for $\mathbb M_{2,0}$-type forms with three inputs, and if it is {\it $S$-balanced}\index{S-balanced@$S$-balanced}:
$$
\mathbb F(\dots,\frak m''_{2,0}(x,s),y,\dots) = \pm\,\mathbb F(\dots,x,\frak m''_{2,0}(s,y),\dots)\qquad (s \in S).
$$
By Lemma \ref{lem22classical}, the $S$-normalized forms form a subcomplex $\overline{CC}^S_{\lambda}(\mathcal C'')$ of the Connes complex $CC_{\lambda}(\mathcal C'')$ of the energy zero structure. Put $\mathcal Q_S(\mathcal C'') = CC_{\lambda}(\mathcal C'')/\overline{CC}^S_{\lambda}(\mathcal C'')$.
By the cyclic symmetry, as in Lemma \ref{lem;unitcyclic}, a cyclic structure is strictly unital with respect to the relabelings (\ref{form22relabel}) if and only if its forms $\mathbb M_{k,i}$ are $S$-normalized for $(i,k) \ne (0,2)$: the $S$-balanced condition for
$\frak m_k$ ($k \ge 3$) follows from (\ref{form22relabel}) by the $A_{\infty}$ relation for $\frak m_{k+1}(\dots,x,{\bf e},y,\dots)$ (Step 5 of the proof of Theorem \ref{thm22PG}), and conversely.

\begin{lem}\label{lem22QS}
The cohomology of $\mathcal Q_S(\mathcal C'')$ is isomorphic to $\bigoplus_cHC^*(S_c) \cong \bigoplus_cHC^*(\Q)$. More precisely, a cocycle $\mathbb F$ of $\mathcal Q_S(\mathcal C'')$ with $k+1$ inputs is a coboundary if and only if
$$
\mathbb F({\bf e}_{c^0c^0},\dots,{\bf e}_{c^0c^0}) = 0
$$
for all $c$.
\end{lem}
\begin{proof}
We follow the proof of Lemma \ref{lem;unitnormal}. Dually, $\mathcal Q_S(\mathcal C'') = (D^{\lambda}_S)^*$, where $D_S \subset C_*(\overline{\mathcal C''})$ is the span of the tensors (over $k$) at least one of whose factors is in $S$, together with the elements
$$
\dots\otimes\frak m''_{2,0}(x,s)\otimes y\otimes\dots \mp \dots\otimes x\otimes\frak m''_{2,0}(s,y)\otimes\dots
$$
(the balancing relations), and $D^{\lambda}_S$ is its image in the Connes complex. Let $D_{S,0} \subset D_S$ be the span of the tensors all of whose factors are in $S$; it is the Hochschild complex of the algebra $S$ (over $k$), and its Connes complex
$D^{\lambda}_{S,0}$ has the homology $HC_*(S) = \bigoplus_cHC_*(S_c)$. We show that $D^{\lambda}_S/D^{\lambda}_{S,0}$ is acyclic.
\par
As in the proof of Lemma \ref{lem;unitnormal}, we filter by the number $r \ge 1$ of the factors in $\overline{\mathcal C''}^-$ (Lemma \ref{lem22classical} (3)). In the associated graded complex, for a fixed cyclic sequence $(\bar a_1,\dots,\bar a_r)$ of the factors in $\overline{\mathcal C''}^-$
(up to the action of $S$, which is now part of the complex), the complex is the quotient, by the finite group of the rotations preserving the sequence, of the tensor product over $j$ of the complexes
$$
\begin{aligned}
K_{(j)} :\quad &\ker\big(\bar a_j\otimes_k\bar a_{j+1} \to \bar a_j\otimes_S\bar a_{j+1}\big) \leftarrow \bar a_j\otimes_kS\otimes_k\bar a_{j+1} \\
&\leftarrow \bar a_j\otimes_kS^{\otimes_k2}\otimes_k\bar a_{j+1} \leftarrow \cdots,
\end{aligned}
$$
where $\bar a_j$ stands for the right $S$-module and $\bar a_{j+1}$ for the left $S$-module generated by them, and the differential is the bar differential. (In degree $0$ only the balancing relations belong to $D_S$.) Since $S$ is separable over $k$, the bar complex
$\cdots \to M\otimes_kS\otimes_kN \to M\otimes_kN \to M\otimes_SN \to 0$ is exact for all right and left $S$-modules $M$, $N$ (it is contractible by the separability idempotent). Hence each $K_{(j)}$ is acyclic, and by the K\"unneth formula and the averaging over the finite group
(the characteristic is $0$), the associated graded complexes are acyclic. Therefore $H(D^{\lambda}_S) \cong H(D^{\lambda}_{S,0}) = \bigoplus_cHC_*(S_c)$, and dually $H(\mathcal Q_S(\mathcal C'')) \cong \bigoplus_cHC^*(S_c)$, the isomorphism being the restriction of the forms to the tensors of the elements of $S$.
\par
Finally, by the Morita invariance of the cyclic (co)homology (\cite[Theorem 1.2.4 and Theorem 2.2.9]{Loday}), the inclusion of the corner $\Q{\bf e}_{c^0c^0} \subset S_c \cong M_2(\Q)$ induces an isomorphism $HC_*(\Q) \cong HC_*(S_c)$. Hence the restriction to the tensors
${\bf e}_{c^0c^0}^{\otimes(k+1)}$ detects the cohomology classes, which is the second statement.
\end{proof}

\begin{prop}\label{prop22relabel}
There exists a unipotent cyclic $A_{\infty}$ isomorphism $\Phi''$ over $\Q$ of $\mathcal C''$ such that $\Phi''^*\frak m''$ is strictly unital with respect to the relabelings and that:
\begin{enumerate}
\item On the full subcategory on $\{c^0\}$, $\Phi''$ is the strictification isomorphism of $\frak m$ (Corollary \ref{cor;unit} (1)) followed by a unital cyclic unipotent automorphism.
\item If $n$ is even, the same holds on the full subcategory on $\{c^1\}$, with $\frak m'$.
\item If $n$ is odd, on the full subcategory on $\{c^1\}$, $\Phi''$ is a cyclic unipotent isomorphism over $\Q$ from the structure of Step 3 to a strictly unital structure, that is, to another strictification of $\frak m'$ 
in the sense of Corollary \ref{cor;unit} (2).
\end{enumerate}
\end{prop}
\begin{proof}
We first replace $\frak m''$ by its pull-back by a unipotent cyclic isomorphism over $\Q$ which is the given strictification on the full subcategories (we extend the strictification isomorphisms of $\frak m$, $\frak m'$ to $\mathcal C''$ by Lemma \ref{lem1316}, componentwise,
with zero components for the mixed labels); then the full subcategories are strictly unital. We then perform the induction of the proof of Theorem \ref{thm;unitstrict}, with the normalized forms replaced by the $S$-normalized forms and $\mathcal Q$ by $\mathcal Q_S$, relative to the full subcategories:
at each step the components with all labels $0$ or all labels $1$ are not changed. At the step $(i,k)$ the form $\mathbb M_{k,i}$ (restricted to $D_S$) is a cocycle of $\mathcal Q_S(\mathcal C'')$, by the same argument as in Section \ref{sec;unit}. By Lemma \ref{lem22QS}, it is a coboundary
if and only if $\mathbb M_{k,i}({\bf e}_{c^0c^0},\dots,{\bf e}_{c^0c^0}) = 0$ for all $c$. But this is the obstruction ${\frak o}_{k,i}$ of the full subcategory on $\{c^0\}$, which vanishes since this subcategory is strictly unital. Hence there is a cyclic form $\mathbb G$ with $k$ inputs such that $\mathbb M_{k,i} - \delta_0\mathbb G$ is $S$-normalized.
\par
We now modify $\mathbb G$ so that the corresponding automorphism is unital on the full subcategories, as far as possible. For $\varepsilon = 0,1$ let $r_{\varepsilon}$ be the restriction of the cyclic forms to the tensors all of whose labels are $\varepsilon$. 
It commutes with $\delta_0$ and maps $S$-normalized forms to normalized forms (in the sense of Section \ref{sec;unit}) of the full subcategory. Suppose that the full subcategory on $\{c^{\varepsilon}\}$ is strictly unital (by the induction this holds for $\varepsilon = 0$, 
and for $\varepsilon = 1$ if $n$ is even). Then $r_{\varepsilon}(\mathbb M_{k,i})$ is normalized, so that $r_{\varepsilon}(\mathbb G)$ is a cocycle of $\mathcal Q$ of the full subcategory, and by Lemma \ref{lem;unitnormal} its class is given by the numbers 
$\mathbb G({\bf e}_{c^{\varepsilon}c^{\varepsilon}},\dots,{\bf e}_{c^{\varepsilon}c^{\varepsilon}})$.
\begin{enumerate}
\item[(a)] By Lemma \ref{lem22QS} there is a cocycle $\mathbb Z$ of $\mathcal Q_S(\mathcal C'')$ with $\mathbb Z({\bf e}_{c^0c^0},\dots,{\bf e}_{c^0c^0}) = \mathbb G({\bf e}_{c^0c^0},\dots,{\bf e}_{c^0c^0})$ for all $c$. We replace $\mathbb G$ by $\mathbb G - \mathbb Z$, which does 
not change the property that $\mathbb M_{k,i} - \delta_0\mathbb G$ is $S$-normalized. Then the numbers vanish for $\varepsilon = 0$.
\item[(b)] If $n$ is even, the numbers vanish for $\varepsilon = 1$ as well, by the parity argument of Lemma \ref{lem;unitparity}: they can be nonzero only if $k$ is odd (Lemma \ref{lem;unitnormal}) and, since $\mathbb G$ has the degree of a coderivation 
$\frak h_{k-1,\beta}$, which changes the degree by $2-k-\mu(\beta)$, only if $2-k-\mu(\beta) = n$, where $\mu(\beta)$ is even (the inputs are in the diagonal components, so that $\beta$ has no switching corners). This implies that $n$ is odd.
\item[(c)] For each $\varepsilon$ for which the numbers vanish, $r_{\varepsilon}(\mathbb G) = \delta_0\mathbb K_{\varepsilon} + \mathbb N_{\varepsilon}$ with $\mathbb N_{\varepsilon}$ normalized. We extend $\mathbb K_{\varepsilon}$ by zero to a cyclic form $\mathbb K$ on $\mathcal C''$ 
(the tensors with all labels $\varepsilon$ form a direct summand stable under the cyclic permutations) and replace $\mathbb G$ by $\mathbb G - \delta_0\mathbb K$. This does not change $\delta_0\mathbb G$, and now $r_{\varepsilon}(\mathbb G) = \mathbb N_{\varepsilon}$ is normalized. (No condition is imposed on $\mathbb K$, nor on $\mathbb H$ itself: we only need that $\mathbb M_{k,i} - \delta_0\mathbb H$ is $S$-normalized and that 
$r_{\varepsilon}(\mathbb H)$ is normalized. In particular $\mathbb K$ need not be $S$-balanced.)
\end{enumerate}
We put $\mathbb H = \mathbb G$. Then $\mathbb M_{k,i} - \delta_0\mathbb H$ is $S$-normalized, and the corresponding coderivation $\frak h$ gives $\exp(\frak h)$, whose restriction to the full subcategory on $\{c^0\}$ (and on $\{c^1\}$ if $n$ is even) is a unital cyclic unipotent 
automorphism by Lemma \ref{lem1314} (3); in particular these full subcategories remain strictly unital. We continue the induction. If $n$ is odd, the full subcategory on $\{c^1\}$ is modified by cyclic unipotent isomorphisms which need not be unital; at the end of the induction 
it is strictly unital, since $\Phi''^*\frak m''$ is strictly unital with respect to the relabelings, which gives (3).
\par
We remark that, for $n$ odd, we cannot in general take $\mathbb H$ unital on both full subcategories. Indeed, the restriction $\mathcal Q_S(\mathcal C'') \to \mathcal Q(\{c^0\})\oplus\mathcal Q(\{c^1\})$ induces on the cohomology the diagonal map 
$\bigoplus_cHC^*(S_c) \to \bigoplus_c\big(HC^*(\Q)\oplus HC^*(\Q)\big)$ (both corners of $S_c \cong M_2(\Q)$ induce the Morita isomorphism), whose cokernel is $\bigoplus_cHC^*(\Q)$. After (a), the numbers 
$\mathbb G({\bf e}_{c^1c^1},\dots,{\bf e}_{c^1c^1})$ are the coordinates of the remaining class in this cokernel, and they correspond to the cyclic Hamiltonians $\rho T^{\lambda_i}u^k$ of Remark \ref{rem;unithu} (2), that is, to the ambiguity of the strictification for $n$ odd.
The procedure is the same for the $A_{n,K}$ versions and their homotopy inductive limit (relative to the full subcategories), as in Section \ref{sec;unit}.
If $n$ is odd, the changes of the strictification on the full subcategory on $\{c^1\}$ are performed in the homotopy inductive limit as in Remark \ref{rem;unitreplace}: each $A_{n_a,K_a}$ structure is changed only once, 
at the $a$-th step, and the changes for the various $a$ are compatible with the restrictions.
\end{proof}

We remark that, unlike Section \ref{sec;unit}, no parity argument and no comparison with the de Rham model are needed here: the obstructions for $\mathcal C''$ are detected by the corner ${\bf e}_{c^0c^0}$, where they have already been killed in the strictification of $\frak m$.

\begin{prop}\label{prop22Q}
The structure $\frak m^{\frak b,(\infty)}$ (that is, $\frak q$) and the map $\frak p^{\frak b,(\infty)}$ are independent of the choice of the cycles $Q_b$ of $X$ (and of the cycles $Q^c$ representing the dual basis) in the following sense.
Let $\{Q_b\}$, $\{Q'_b\}$ be two choices of smooth simplicial cycles with rational coefficients representing the same basis of $H(X;\Q)$, and $\{Q^c\}$, $\{Q'^c\}$ the corresponding choices for the dual basis.
Then there exists a unipotent cyclic $R^{\rm sup}$-linear filtered $A_{\infty}$ isomorphism $\Theta^{\frak b} : \frak m^{\frak b,(\infty)} \to \frak m'^{\frak b,(\infty)}$ over $\Q$, which is the identity modulo $R^{\rm sup}_+$, such that $\frak p'^{\frak b,(\infty)}\circ\Theta^{\frak b}_*$ and $\frak p^{\frak b,(\infty)}$ are homotopic as
$L_{\infty}$ module homomorphisms, by a homotopy over $\Q$. (If the bases of $H(X;\Q)$ are different, we first change the formal variables $r_b$ by the corresponding linear transformation.)
\end{prop}
\begin{proof}
We take smooth simplicial chains $W_b$ and $V^c$ of $X$ with rational coefficients such that
$$
\partial W_b = Q'_b - Q_b,\qquad \partial V^c = Q'^c - Q^c,
$$
and put $W = \sum_br_bW_b$. (Since $\deg W_b = \deg Q_b + 1$ as chains, $W$ has degree one less than $\frak b$ in the grading of the bulk deformation, so that $\frak c^t$ below has the degree of the $dt$-component of a pseudo-isotopy.) We consider the moduli spaces of Subsection \ref{subsec;17cycles} (and of Subsection \ref{subsec;18moduli}) in which each interior marked point carries one of $Q_b$, $Q'_b$, $W_b$, and the output carries one of $Q^c$, $Q'^c$, $V^c$, and choose the Kuranishi structures and the multisections on all of them by the
induction of Subsection \ref{subsec;17q}, relative to the given ones (those with only $Q_b$, $Q^c$, resp. only $Q'_b$, $Q'^c$). The only new boundary component is the one over $\partial W_b$ (resp. $\partial V^c$), which is the union of the spaces with $Q'_b$ and $Q_b$ at that point,
with opposite signs, and on which we use the perturbations already chosen.
\par
{\it The pseudo-isotopy.} For $t \in [0,1]$ put $\frak b_t = (1-t)\frak b + t\frak b' = \sum_br_b\big((1-t)Q_b + tQ'_b\big)$, and define, by the multilinearity of the counts in the inputs at the interior marked points,
$$
\frak m^t = \sum_{\ell}\frac{1}{\ell!}\frak q_{\ell,\cdot}(\frak b_t^{\otimes\ell};\cdot),\qquad
\frak c^t = \sum_{\ell}\frac{1}{\ell!}\frak q_{\ell+1,\cdot}(W\otimes\frak b_t^{\otimes\ell};\cdot).
$$
These are polynomial in $t$ with coefficients in $R^{\rm sup}_{\ell_0}$, defined over $\Q$, and cyclic. The relation (\ref{qmaineq}) holds for $\frak m^t$ (for each $t$) by the proof of Proposition \ref{prop17Linfty}, since the inputs $(1-t)Q_b + tQ'_b$ are cycles. For $\frak c^t$, applying Proposition \ref{prop913} to the
one dimensional spaces with $W_b$ at one interior marked point, the boundary consists of the faces (D1), (D2) (which cancel), the faces (B1), (B2) (which give the brackets of $\frak c^t$ with $\frak m^t$, the chain $W_b$ being in one of the two factors), and the face over $\partial W_b$.
Since $\frac{d}{dt}\frak b_t = \sum_br_b(Q'_b - Q_b) = \partial W$, the last one gives $\frac{d}{dt}\frak m^t$. Therefore
$$
\frac{d}{dt}\widehat{\frak m}^t = \pm\,[\widehat{\frak c}^t,\widehat{\frak m}^t],
$$
that is, $\{\frak m^t,\frak c^t\}$ is a cyclic $R^{\rm sup}$-linear pseudo-isotopy (Definition \ref{defn1310}, without the unitality) from $\frak m^{\frak b}$ to $\frak m'^{\frak b}$, for each $A_{n,K,\ell_0}$ version. Since $W$ has the coefficients $r_b \in R^{\rm sup}_+$, $\frak c^t \equiv 0$ modulo $R^{\rm sup}_+$.
By Theorem \ref{thm1313} (its non-unital version; see the end of its proof), it gives a unipotent cyclic $R^{\rm sup}$-linear isomorphism $\Theta^{\frak b,(n,K,\ell_0)}$ over $\Q$, which is the identity modulo $R^{\rm sup}_+$.
\par
{\it The open-closed map.} In the same way, with $\frak b_t$ at the interior marked points and $(1-t)Q^c + tQ'^c$ at the output, we obtain $\frak p^t$, and the spaces with $W_b$ at one interior marked point or $V^c$ at the output give $\frak k^t$. Applying Proposition \ref{prop913} to the one dimensional ones,
the faces over $\partial W_b$ and $\partial V^c$ give $\frac{d}{dt}\frak p^t$, and the faces (B1), (B2) give $\frak k^t\circ\delta^{\frak b_t}_H$ and the action of $\frak c^t$ on the Hochschild chains composed with $\frak p^t$. Thus
$$
\frac{d}{dt}\frak p^t = \pm\,\frak k^t\circ\delta^{\frak b_t}_H \pm \frak p^t\circ \delta_{H,\frak c^t},
$$
which, integrated over $t$ together with the isomorphisms $\Theta^t$ obtained from the pseudo-isotopy, shows that $\frak p'^{\frak b}\circ\Theta^{\frak b}_*$ and $\frak p^{\frak b}$ are homotopic as $L_{\infty}$ module homomorphisms (the homotopy is $\int_0^1\frak k^t\circ(\Theta^t)_*\,dt$, up to sign). It is defined over $\Q$
(the counts are rational and the integrals are integrals of polynomials with rational coefficients) and factors through the Connes complex (the data are cyclically invariant).
\par
{\it The limit.} The isomorphisms $\Theta^{\frak b,(n_a,K_a,\ell_a)}$ for the various levels are compatible up to homotopy (by the same argument applied to the two parameter families, as in Proposition \ref{prop16pathhomotopy}), and the argument of Theorem \ref{thm22qp} gives $\Theta^{\frak b}$ on the limits
and the homotopy for $\frak p$.
\end{proof}

The isomorphism $\Theta^{\frak b}$ of Proposition \ref{prop22Q} is obtained from the non-unital version of Theorem \ref{thm1313}, since the pseudo-isotopy $\{\frak m^t,\frak c^t\}$ is constructed before the modifications of Subsection \ref{subsec;17unit}
(the unit is obtained algebraically and is not inserted geometrically into the moduli spaces defining $\frak c^t$). It can be made unital as follows.

\begin{prop}\label{prop22Qunit}
Let $\frak m^{\frak b}_{\rm su}$ and $\frak m'^{\frak b}_{\rm su}$ be the cyclic and strictly unital structures obtained by Theorem \ref{thm17evenunit} from the reductions modulo $J$ of $\frak m^{\frak b,(\infty)}$ and $\frak m'^{\frak b,(\infty)}$ of Proposition \ref{prop22Q}.
Then, after replacing $\frak m'^{\frak b}_{\rm su}$ by another strictification as in Theorem \ref{thm17evenunit} if $n = \dim L$ is odd, there exists a cyclic, unital and unipotent $R^{\rm ev}$-linear filtered $A_{\infty}$ isomorphism
$\Theta^{\frak b}_{\rm su} : \frak m^{\frak b}_{\rm su} \to \frak m'^{\frak b}_{\rm su}$ over $\Q$, which is the identity modulo $R^{\rm ev}_+$.
If $n$ is even, no replacement is necessary.
\end{prop}
\begin{proof}
Let $\Psi^{\frak b} : \frak m^{\frak b,(\infty)} \to \frak m^{\frak b}_{\rm su}$ and $\Psi'^{\frak b} : \frak m'^{\frak b,(\infty)} \to \frak m'^{\frak b}_{\rm su}$ be the isomorphisms of Theorem \ref{thm17evenunit} (modulo $J$). Then
$$
\Phi^{\frak b} = \Psi'^{\frak b}\circ\Theta^{\frak b}\circ(\Psi^{\frak b})^{-1}
$$
is a cyclic unipotent $R^{\rm ev}$-linear isomorphism over $\Q$ between cyclic strictly unital structures, which is the identity modulo $R^{\rm ev}_+$, since so are $\Psi^{\frak b}$, $\Psi'^{\frak b}$ and $\Theta^{\frak b}$.
We apply to $\Phi^{\frak b}$ the argument of Corollary \ref{cor;unit} (2) in the $R^{\rm ev}$-linear form, as in the proof of the $A_{\infty}$ version of Theorem \ref{thm17evenunit} (where it is applied to the isomorphisms $\Phi^{\frak b,(a)}$).
Namely, by Lemma \ref{lem1314} we write $\widehat{\Phi}^{\frak b} = \exp\widehat{\frak h}$ and obtain the cyclic pseudo-isotopy $\frak m^t = \exp(t\widehat{\frak h})_*\frak m^{\frak b}_{\rm su}$, $\frak c^t = \frak h$ between the two strictly unital structures, which is not necessarily unital.
We make it unital by the relative version of Theorem \ref{thm17unitstrict}, relative to its two ends: at each step $(i,\alpha,k)$ we modify $\frak m^t$ and $\frak c^t$ by the coderivation of a cyclic form vanishing at $t = 0,1$.
Since $\frak h \equiv 0$ modulo $R^{\rm ev}_+$, only the components with $|\alpha| \ge 1$ are modified. Modulo $J$ we have $n_{\alpha} \equiv n$, so that the obstructions to the cyclic pseudo-isotopy vanish by Lemma \ref{lem17parity} if $n$ is even.
If $n$ is odd they may be nonzero, and we change the strictification of $\frak m'^{\frak b}_{\rm su}$ by the Hamiltonians $\rho T^{\lambda}r^{\alpha}u^N$ as in Corollary \ref{cor;unit} (2) and Theorem \ref{thm17evenunit}.
Theorem \ref{thm1313}, applied to the resulting cyclic unital pseudo-isotopy, gives $\Theta^{\frak b}_{\rm su}$. 
Equivalently, and this is the form we use below, we apply the procedure of Lemma \ref{lem16unital} to $\Phi^{\frak b}$ in the $R^{\rm ev}$-linear form (with Lemma \ref{lem17parity} in place of Lemma \ref{lem;unitparity}); it gives $\Theta^{\frak b}_{\rm su}$ with
$\Theta^{\frak b}_{\rm su} \sim \Theta\circ\Phi^{\frak b}$, where $\Theta$ is the change of the strictification of $\frak m'^{\frak b}_{\rm su}$ ($\Theta = {\rm id}$ if $n$ is even). The same argument applies to the $A_{n,K,\ell_0}$ versions and to the homotopy inductive limit, as in Theorem \ref{thm17evenunit}.
\end{proof}

Consequently Lemma \ref{lem18unitobst} (3) applies to $\Theta^{\frak b}_{\rm su}$, and the open-closed maps of Subsection \ref{subsec;18unit} for the two choices are homotopic as $L_{\infty}$ module homomorphisms after composing with $(\Theta^{\frak b}_{\rm su})_*$.
In more detail, let $\frak p_{\rm su}$, $\frak p'_{\rm su}$ be the open-closed maps defined from $\frak m^{\frak b}_{\rm su}$, $\frak m'^{\frak b}_{\rm su}$ by (\ref{form18bulk}).
\begin{enumerate}
\item The argument of (i) in the proof of Proposition \ref{prop19Cardyunit} gives a homotopy, not only the equality on the cycles. Indeed, with the cyclic pseudo-isotopy $\Psi^t$ from the identity to $\Psi^{\frak b}$ used there, 
$\frac{d}{dt}(\frak p_{\frak m^t}\circ\Psi^t_*) = Z_{\varphi^t}\circ\delta^t_H\circ\Psi^t_* = Z_{\varphi^t}\circ\Psi^t_*\circ\delta_H$, so that
$$
\frak p_{\rm su}\circ\Psi^{\frak b}_* - \frak p^{\frak b} = \Big(\int_0^1Z_{\varphi^t}\circ\Psi^t_*\,dt\Big)\circ\delta_H,
$$
a homotopy over $\Q$ which factors through the Connes complex. The same holds for $\Psi'^{\frak b}$, and for the change of the strictification $\Theta$: $\frak p'_{\rm su,new}\circ\Theta_* \sim \frak p'_{\rm su}$.
\item By Proposition \ref{prop22Q} and (1),
$\frak p'_{\rm su}\circ\Phi^{\frak b}_* = \frak p'_{\rm su}\circ\Psi'^{\frak b}_*\circ\Theta^{\frak b}_*\circ(\Psi^{\frak b})^{-1}_* \sim \frak p'^{\frak b}\circ\Theta^{\frak b}_*\circ(\Psi^{\frak b})^{-1}_* \sim \frak p^{\frak b}\circ(\Psi^{\frak b})^{-1}_* \sim \frak p_{\rm su}$.
\item Since $\Theta^{\frak b}_{\rm su} \sim \Theta\circ\Phi^{\frak b}$, and homotopic functors induce homotopic maps of the Connes complexes (by the standard formula, as in the proof of Theorem \ref{thm22qp}), we obtain
$\frak p'_{\rm su,new}\circ(\Theta^{\frak b}_{\rm su})_* \sim \frak p'_{\rm su,new}\circ\Theta_*\circ\Phi^{\frak b}_* \sim \frak p'_{\rm su}\circ\Phi^{\frak b}_* \sim \frak p_{\rm su}$.
\end{enumerate}
\par
{\it The non-cyclic version with the odd variables.} For the strictly unital (non-cyclic) structures of Subsection \ref{subsec;17unitnoncyc} the independence of the choice of $Q_b$ is simpler. 
There the structure $\frak m = \frak m^{(\infty)}$ is the same for the two choices, and the bulk deformations are given by the $L_{\infty}$ homomorphisms $\iota\circ\pi\circ\widehat{\frak q}^o$ and $\iota\circ\pi\circ\widehat{\frak q}'^o$ to $CH$, with the same $\iota$ and $\pi$ (Lemma \ref{lem17red}).
Since $\Theta^{\frak b}$ of Proposition \ref{prop22Q} is the identity modulo $R^{\rm sup}_+$, $\widehat{\frak q}^o$ and $\widehat{\frak q}'^o$ are homotopic as $L_{\infty}$ homomorphisms (the Maurer--Cartan elements in $CH\otimes R^{\rm sup}_+$ are gauge equivalent), 
and hence so are $\pi\circ\widehat{\frak q}^o$ and $\pi\circ\widehat{\frak q}'^o$, as $L_{\infty}$ homomorphisms to $CH_{\rm red}$. The corresponding Maurer--Cartan elements in $CH_{\rm red}\otimes R^{\rm sup}_+$ are gauge equivalent by an element of $CH_{\rm red}\otimes R^{\rm sup}_+$ of degree $0$ over $\Q$
($R^{\rm sup}_{\ell_0}$ is nilpotent), whose exponential is an $R^{\rm sup}$-linear unipotent isomorphism, unital by Lemma \ref{lem1314} (3) since the element is reduced. The open-closed maps are treated as in (1)--(3) above, without the cyclic symmetry.
(Here we use the following facts. An $L_{\infty}$ homomorphism from $H(X;\Q)$, with the trivial $L_{\infty}$ structure, to a DGLA $\frak g$ is the same as a Maurer--Cartan element of $\frak g\otimes R^{\rm sup}_+$, where $R^{\rm sup}$ is the 
(completed) symmetric algebra of the dual of $H(X;\Q)[2]$ with the odd variables; this is immediate from the definitions. A homotopy between two such $L_{\infty}$ homomorphisms is an $L_{\infty}$ homomorphism to $\frak g\otimes\Omega_{\rm poly}([0,1])$ restricting to them at $t = 0,1$, 
that is, a Maurer--Cartan element of $\frak g\otimes\Omega_{\rm poly}([0,1])\otimes R^{\rm sup}_+$. Writing it as $\frak b(t) + \frak h(t)\,dt$, the Maurer--Cartan equation is $\frac{d}{dt}\frak b(t) = d\frak h(t) + [\frak b(t),\frak h(t)]$, which, 
$R^{\rm sup}_{\ell_0}$ being nilpotent, integrates to a gauge equivalence between $\frak b(0)$ and $\frak b(1)$ by an element of $\frak g^0\otimes R^{\rm sup}_+$ over $\Q$; conversely a gauge equivalence $\exp(\frak h)$ gives the homotopy $\exp(t\frak h)\cdot\frak b(0)$.)

\begin{rem}\label{rem22PG}
Together with Theorem \ref{thm16unique}, Theorem \ref{thm22PG} shows that the cyclic filtered $A_{\infty}$ category of Theorem \ref{thm11} over $\Q$ is independent of all the choices (the Kuranishi structures, the multivalued perturbations, the cycles $P_a$, the chain $G$ and the
sequence $(n_a,K_a)$), up to cyclic unital pseudo-isotopy (after changing the strictification as in Corollary \ref{cor;unit} (2) if $n$ is odd; equivalently, up to cyclic unipotent isomorphism), and, together with Theorem \ref{thm22qp} and Proposition \ref{prop22Q}, that so are $\frak q$ and $\frak p$ (including the choice of the cycles $Q_b$, $Q^c$) up to isomorphism, and, by Proposition \ref{prop22Qunit}, so are their cyclic and strictly unital versions up to cyclic unital isomorphism. The independence of the almost complex structure is proved in the same way as Theorem \ref{thm16unique}, using the families of almost complex structures in the paths of the choices.
\end{rem}

\subsection{The ambiguity of the strictification for $n$ odd}
\label{subsec;22ambig}

In Theorems \ref{thm16unique} and \ref{thm22PG} (and in Corollary \ref{cor;unit} (2), Theorem \ref{thm1317}) the strictly unital structure is unique up to cyclic unital pseudo-isotopy only after changing the strictification if $n$ is odd. 
We discuss the size of this ambiguity.
\par
We first note that in many cases there is no ambiguity.

\begin{prop}\label{prop22noambig}
Suppose that either $n$ is even, or $\mu(\beta) \ge -n$ for all the classes $\beta \in \mathcal G$ with $\omega(\beta) > 0$ which are represented by disks without switching corners. 
Then in Corollary \ref{cor;unit} (2) no replacement is necessary, and Theorems \ref{thm16unique} and \ref{thm22PG} hold without changing the strictification. 
In particular this is the case if $L$ is monotone (so that $\mu(\beta) > 0$ for $\omega(\beta) > 0$), or if $c_1(X) = 0$ and $L$ is graded (so that $\mu(\beta) = 0$).
\end{prop}
\begin{proof}
By Lemma \ref{lem;unitparity} (3), the obstruction to the cyclic pseudo-isotopy at $(\beta,k)$ can be nonzero only if $n$ is odd, $k \ge 2$ is even and $\mu(\beta) = 1-n-k \le -n-1$, and only disks without switching corners appear in it. 
Under the assumption all these obstructions vanish, and Theorem \ref{thm;unitstrict} (2) gives a cyclic unital pseudo-isotopy, as in the case of $n$ even.
\end{proof}

In general, for $n$ odd, the ambiguity is described as follows. Let $\frak m^0$, $\frak m^1$ be strictly unital structures obtained as in Corollary \ref{cor;unit} (1), and $\Phi$ a cyclic unipotent functor from $\frak m^0$ to $\frak m^1$ over a field $\F$. 
The induction in the proof of Corollary \ref{cor;unit} (2) produces numbers $\rho_{c,\lambda,N} \in \F$, one for each object $c$, each energy $\lambda = \lambda_i$ and each odd $N \ge 3$ for which there is a class $\beta$ with $\omega(\beta) = \lambda$ and $\mu(\beta) = 2-n-N$, 
and $\frak m^1$ is changed by the cyclic Hamiltonians
$$
g = \sum_{c,\lambda,N}\rho_{c,\lambda,N}\,T^{\lambda}u_c^N,
$$
where $u_c$ is the coordinate of ${\bf e}_c$ (Remark \ref{rem;unithu} (2)). The numbers are determined inductively (first by $\lambda$, then by $N$): a change at $(\lambda,N)$ changes the structure at the larger components, so that the set of the strictly unital structures 
obtained from a given cyclic isomorphism class, up to cyclic unital pseudo-isotopy, is a torsor with a filtration whose graded pieces are copies of $\F$, one for each $(c,\lambda,N)$ as above, rather than a vector space of power series. 
If $\Phi$ is defined over $\Q$, then $\rho_{c,\lambda,N} \in \Q$. Thus over $\Q$ the ambiguity consists of the power series $g$ of the above type with rational coefficients (in this filtered sense).
\par
One may try to remove the ambiguity by comparison with the de Rham model. The structure of \cite{AFOOO} is cyclic and strictly unital over $\R$, and is unique up to cyclic unital pseudo-isotopy, since the forgetful maps are used throughout. 
By Theorem \ref{thm;comparison} there is a cyclic unipotent isomorphism over $\R$ from $\frak m_{\rm su}\otimes_{\Q}\R$ to it, where $\frak m_{\rm su}$ is our strictly unital structure over $\Q$, and the above induction gives numbers $\rho^{\rm dR}_{c,\lambda,N} \in \R$.
\begin{enumerate}
\item If all the numbers $\rho^{\rm dR}_{c,\lambda,N}$ are rational, we may change $\frak m_{\rm su}$ over $\Q$ so that they vanish, that is, so that $\frak m_{\rm su}\otimes\R$ is pseudo-isotopic to the structure of \cite{AFOOO} as a cyclic unital structure. 
This normalization removes the ambiguity: two strictly unital structures over $\Q$ with this property have $\rho_{c,\lambda,N} = \rho^{0,{\rm dR}}_{c,\lambda,N} - \rho^{1,{\rm dR}}_{c,\lambda,N} = 0$.
\item In general, the differences $\rho^{0,{\rm dR}}_{c,\lambda,N} - \rho^{1,{\rm dR}}_{c,\lambda,N}$ for two strictly unital structures over $\Q$ are the numbers $\rho_{c,\lambda,N}$ of a cyclic isomorphism over $\Q$, hence rational. 
Therefore we can normalize $\rho^{\rm dR}_{c,\lambda,N}$ only modulo $\Q$, and the remaining ambiguity is that of the power series $g$ with rational coefficients, as above. A canonical choice requires a choice of representatives of the classes $\rho^{\rm dR}_{c,\lambda,N} + \Q \in \R/\Q$.
\end{enumerate}
Both statements use that the numbers $\rho_{c,\lambda,N}$ depend only on $\frak m^0$, $\frak m^1$ and not on the choice of $\Phi$ (once the lower ones are fixed), and that they are additive under the composition of the functors, componentwise in the inductive sense; we do not prove these properties here. 
If a cyclic unipotent automorphism of a strictly unital structure produced nonzero numbers, the ambiguity would be smaller, and the statements would hold modulo the numbers produced by the automorphisms. 
We do not know whether the numbers $\rho^{\rm dR}_{c,\lambda,N}$ are rational in general. 
The same discussion applies to the versions with the bulk deformations, with $n$ replaced by $n_{\alpha}$ (Lemma \ref{lem17parity}).

\section{Further examples: Grassmannians}
\label{sec;further}

In this section we compute the rational structures of Section \ref{sec;examples} for Grassmannians, using the Gelfand-Cetlin systems, and discuss the combined Galois symmetry of Section \ref{sec;anogalois} and the integrality of Theorem \ref{thm67} in these examples.
The discussion is less complete than that in Section \ref{sec;examples}. The statements on $Gr(2,4)$ and $Gr(2,5)$ are proved; the remarks on $Gr(2,6)$ and $Gr(3,6)$ at the end of Subsection \ref{subsec;Grint} are based on numerical computations, as indicated there.

\subsection{Quantum cohomology}
\label{subsec;Grass}

Let $X = Gr(k,n)$ be the Grassmannian of $k$-planes in $\C^n$, and normalize the K\"ahler form $\omega$ so that $[\omega]$ is the generator $\sigma_1$ of $H^2(X;\Z)$. Then $c_1(X) = n\sigma_1$, and a rational curve of degree $d$ has energy $d$.
By \cite{Witten95}, \cite{Bertram97}, \cite{SiebertTian} we have
$$
QH(Gr(k,n);\Lambda^{\Q}) = \frac{\Lambda^{\Q}[e_1,\dots,e_k]}{(h_{n-k+1},\dots,h_{n-1},\,h_n + (-1)^kT)},
$$
(see also \cite{GiventalKim} for the complete flag manifolds and \cite{Kim95}, \cite{AstashkevichSadov} for the partial flag manifolds, which include the Grassmannians), where $e_i$ are the Chern classes of the dual of the tautological subbundle. Writing $\sum_i e_i = \prod_{j=1}^k(1+x_j)$ by the splitting principle, $e_i$ is the $i$-th elementary symmetric polynomial of $x_1,\dots,x_k$, and
$h_j$ is the complete homogeneous symmetric polynomial of degree $j$, that is, the sum of all the monomials of degree $j$ in $x_1,\dots,x_k$. 
Equivalently, $\sum_{j\ge0}h_jt^j = \prod_{i=1}^k(1-x_it)^{-1}$, so that $h_j$ is the polynomial in $e_1,\dots,e_k$ determined by $\big(\sum_{j}h_jt^j\big)\big(\sum_i(-1)^ie_it^i\big) = 1$.
Replacing $e_i$ by $T^{i/n}e_i$, we may put $T = 1$ in the relations, as in Section \ref{subsec;CPn}. The relations then say that $x_1,\dots,x_k$ are mutually distinct roots of
$$
x^n = (-1)^{k+1},
$$
and we obtain the well known description (\cite{SiebertTian}, \cite[Section 8]{Rietsch01}).
Namely, since the relations and the generators $e_i$ are symmetric in $x_1,\dots,x_k$, a point of the algebra over $\C$ is given by the values of $x_1,\dots,x_k$ up to permutation, that is, by the set $S = \{x_1,\dots,x_k\}$, which is a $k$-element subset of the set $R_n$
of the $n$ roots of $x^n = (-1)^{k+1}$. At the point $S$ the generator $e_i$ takes the value $e_i(S)$, the $i$-th elementary symmetric function of the elements of $S$. Conversely every $k$-element subset $S \subset R_n$ gives a point.
Since the number $\binom{n}{k}$ of these points is equal to the rank of $H(Gr(k,n))$, the algebra over $\C$ is semisimple, and its points correspond bijectively to the $k$-element subsets $S$ of $R_n$.
(For example, for $k = 1$ we have $S = \{x_1\}$ and we recover $\C\P^{n-1}$ of Section \ref{subsec;CPn}.)
The eigenvalue of $c_1 = n e_1$ at the point $S$ is $n\,e_1(S)\,T^{1/n}$.
\par
The roots lie in $\Q(\zeta_{2n})$, and $Gal(\Q(\zeta_{2n})/\Q) = (\Z/2n\Z)^{\times}$ acts on $R_n$ (by $\zeta_{2n} \mapsto \zeta_{2n}^a$) and hence on the $k$-element subsets. The residue field of the point $S$ is
$$
\F_S = \Q(e_1(S),\dots,e_k(S)),
$$
the fixed field of the stabilizer of $S$. Therefore
\begin{equation}\label{form3Grass}
QH(Gr(k,n);\Lambda^{\Q}) \cong \bigoplus_{[S]}\F_S\otimes_{\Q}\Lambda^{\Q},
\end{equation}
where the sum is over the $Gal(\Q(\zeta_{2n})/\Q)$-orbits of the $k$-element subsets $S$ of $R_n$.
In addition, the automorphism $\rho : T^{1/n} \mapsto e^{2\pi\sqrt{-1}/n}T^{1/n}$ of Section \ref{sec;anogalois} acts on the points by $S \mapsto e^{2\pi\sqrt{-1}/n}S$.

\subsection{Gelfand-Cetlin fibers}
\label{subsec;GC}
The Gelfand-Cetlin system on $Gr(k,n)$ is a completely integrable system whose image is the Gelfand-Cetlin polytope. Its fibers over the interior of the polytope are Lagrangian tori, and by \cite{NNU} the potential function of the fiber $L_0$ over the center (the monotone fiber) is
$$
{\rm PO}(b) = T^{c}\,W(y)
$$
for a constant $c > 0$, where, in suitable coordinates $y$ of $H^1(L_0)$ (related by a unimodular change of coordinates to the variables $z_{ij}$ below), $W$ is the potential of \cite{EHX}, \cite{BCFKvS} associated with the diagram of $Gr(k,n)$ which is called the ladder diagram in \cite{NNU}:
the variables $z_{ij}$ are indexed by the boxes $(i,j)$, $1 \le i \le k$, $1 \le j \le n-k$, of a $k\times(n-k)$ rectangle, and
$$
W = z_{11} + \sum_{i,j}\frac{z_{i,j+1}}{z_{ij}} + \sum_{i,j}\frac{z_{i+1,j}}{z_{ij}} + \frac{1}{z_{k,n-k}}.
$$
(For $k = 1$ this is the potential of $\C\P^{n-1}$ in Section \ref{subsec;CPn}.)
The critical points of $W$ give weak bounding cochains $b_p$ of $L_0$ with $HF((L_0,b_p),(L_0,b_p)) \ne 0$, and the coordinates of $b_p$ (more precisely, the holonomies $y_i = e^{x_i}$) lie in the residue field $\F_p$ of the critical point $p$, which is a number field.
By \cite{MarshRietsch} one expects that the critical points of $W$ correspond to some of the points $S$ above, with $W(p) = n\,e_1(S)$, and that not all the points $S$ appear in general; in the examples below we check this directly.
\par
Let ${\bf L}$ be the set of the objects $(L_0,b_p)$ for the critical points $p$ of $W$, and $\mathcal L$ the corresponding category. Suppose that the critical points are nondegenerate and the critical values are mutually distinct (this is the case in the examples below). Then, as in Section \ref{subsec;CPn}, $HH^*((L_0,b_p);\Lambda^{\F}) \cong \Lambda^{\F}$ (the $A_{\infty}$ algebra is a Clifford algebra of a nondegenerate quadratic form), and
$$
HH^*(\mathcal L,\mathcal L;\Lambda^{\Q}) \cong \bigoplus_{[p]}\F_p\otimes_{\Q}\Lambda^{\Q},
$$
where the sum is over the Galois orbits of the critical points.
The closed-open map $\frak q : QH(Gr(k,n);\Lambda^{\Q}) \to HH^*(\mathcal L,\mathcal L;\Lambda^{\Q})$ is a ring homomorphism defined over $\Lambda^{\Q}$ (Theorem \ref{theorem12}), and its component at $p$ sends $c_1$ to $W(p)T^{c}$. Since $c_1$ has the simple eigenvalue $nT^{1/n}e_1(S)$ at the corresponding point $S$, $\frak q$ is the projection of (\ref{form3Grass}) to the summands corresponding to the critical points.

\subsection{The Grassmannian $Gr(2,4)$}
\label{subsec;Gr24}
Here $R_4 = \{\zeta_8,\zeta_8^3,\zeta_8^5,\zeta_8^7\}$ ($\zeta_8 = e^{2\pi\sqrt{-1}/8}$), and there are $6$ subsets $S$, falling into three Galois orbits:
\begin{center}
\begin{tabular}{c|c|c|c}
$S$ & $(e_1(S),e_2(S))$ & $\F_S$ & $c_1/(4T^{1/4})$\\
\hline
$\{\zeta_8,\zeta_8^7\},\ \{\zeta_8^3,\zeta_8^5\}$ & $(\pm\sqrt2,\ 1)$ & $\Q(\sqrt2)$ & $\pm\sqrt2$\\
$\{\zeta_8,\zeta_8^3\},\ \{\zeta_8^5,\zeta_8^7\}$ & $(\pm\sqrt{-2},\ -1)$ & $\Q(\sqrt{-2})$ & $\pm\sqrt{-2}$\\
$\{\zeta_8,\zeta_8^5\},\ \{\zeta_8^3,\zeta_8^7\}$ & $(0,\ \pm\sqrt{-1})$ & $\Q(\sqrt{-1})$ & $0$
\end{tabular}
\end{center}
(The stabilizers in $(\Z/8\Z)^{\times}$ of the three types are generated by $7$, $3$ and $5$, respectively.) Hence
$$
QH(Gr(2,4);\Lambda^{\Q}) \cong \big(\Q(\sqrt2)\oplus\Q(\sqrt{-2})\oplus\Q(\sqrt{-1})\big)\otimes_{\Q}\Lambda^{\Q}.
$$
(Compare $QH(\C\P^3;\Lambda^{\Q}) \cong (\Q\oplus\Q\oplus\Q(\sqrt{-1}))\otimes_{\Q}\Lambda^{\Q}$ from Section \ref{subsec;CPn}.)
The potential $W$ is
$$
W = z_{11} + \frac{z_{12}}{z_{11}} + \frac{z_{21}}{z_{11}} + \frac{z_{22}}{z_{12}} + \frac{z_{22}}{z_{21}} + \frac{1}{z_{22}}.
$$
The equations $z\partial_zW = 0$ give $z_{12}^2 = z_{11}z_{22} = z_{21}^2$. If $z_{21} = -z_{12}$, the equation for $z_{11}$ gives $z_{11}^2 = 0$, which is impossible. If $z_{21} = z_{12} = a$, the equations give $z_{11}^2 = 2a$, $z_{22} = a^2/z_{11}$ and $z_{22}^2 = a/2$, hence $a^2 = 1$. Therefore $W$ has exactly four critical points
$$
(z_{11},z_{12},z_{21},z_{22}) = (e_1,\,e_2,\,e_2,\,e_1^{-1}), \qquad (e_1,e_2) = (\pm\sqrt2,1),\ (\pm\sqrt{-2},-1),
$$
which are nondegenerate, with $W = 4z_{11} = 4e_1$. They correspond to the first two rows of the table. Thus
$$
HH^*(\mathcal L,\mathcal L;\Lambda^{\Q}) \cong \big(\Q(\sqrt2)\oplus\Q(\sqrt{-2})\big)\otimes_{\Q}\Lambda^{\Q},
$$
the bounding cochains are defined over $\F = \Q(\zeta_8) = \Q(\sqrt2,\sqrt{-1})$, and $Gal(\F/\Q) \cong (\Z/2\Z)^2$ acts on the four objects with two orbits.
The automorphism $\rho$ multiplies $e_1$ by $\sqrt{-1}$ and exchanges the two orbits; the combined symmetry of Section \ref{sec;anogalois} acts transitively on the four objects.
The summand $\Q(\sqrt{-1})\otimes\Lambda^{\Q}$, on which $c_1$ vanishes, is in the kernel of $\frak q$; it is not seen by the torus fibers. It is expected to correspond to the non-torus Lagrangian fiber $U(2)$ of the Gelfand-Cetlin system, whose Floer cohomology is studied in \cite{NoharaUeda}; we do not use this.

\subsection{The Grassmannian $Gr(2,5)$}
\label{subsec;Gr25}
Here $R_5 = \{-\omega^a \mid a \in \Z/5\Z\}$, $\omega = e^{2\pi\sqrt{-1}/5}$, and $(\Z/10\Z)^{\times} \cong (\Z/5\Z)^{\times}$ acts by $a \mapsto ua$. The $10$ subsets $\{-\omega^a,-\omega^b\}$, written $\{a,b\}$, fall into three orbits:
\begin{center}
\begin{tabular}{c|c|c|c}
$\{a,b\}$ & number & $\F_S$ & minimal polynomial of $w = e_1(S)$\\
\hline
$\{1,4\},\{2,3\}$ & $2$ & $\Q(\sqrt5)$ & $w^2 - w - 1$\\
$\{0,a\}$ ($a \ne 0$) & $4$ & $\Q(\zeta_5)$ & $w^4 + 3w^3 + 4w^2 + 2w + 1$\\
$\{1,2\},\{2,4\},\{3,4\},\{1,3\}$ & $4$ & $\Q(\zeta_5)$ & $w^4 - 2w^3 + 4w^2 - 3w + 1$
\end{tabular}
\end{center}
(The stabilizer of $\{1,4\}$ is $\{\pm1\}$, and those of the others are trivial.) Hence
$$
QH(Gr(2,5);\Lambda^{\Q}) \cong \big(\Q(\sqrt5)\oplus\Q(\zeta_5)\oplus\Q(\zeta_5)\big)\otimes_{\Q}\Lambda^{\Q}.
$$
The potential $W$ is
$$
W = z_{11} + \frac{z_{12}}{z_{11}} + \frac{z_{13}}{z_{12}} + \frac{z_{22}}{z_{21}} + \frac{z_{23}}{z_{22}} + \frac{z_{21}}{z_{11}} + \frac{z_{22}}{z_{12}} + \frac{z_{23}}{z_{13}} + \frac{1}{z_{23}}.
$$
\begin{lem}\label{lem23Gr25}
$W$ has exactly $10$ critical points in $(\C^*)^6$, and they are all nondegenerate. They are
$$
(z_{11},z_{12},z_{13},z_{21},z_{22},z_{23}) = (su,\ s^2u,\ s^3,\ s^2,\ s^3u^{-1},\ s^4u^{-1}),
$$
where $s^5 = 1$ and $u^2 - u - 1 = 0$. At these points $W = 5z_{11}$, and $z_{11} = su$ runs over the values $e_1(S)$ of the ten points $S$, each once.
\end{lem}
\begin{proof}
We write $(a,b,c,d,e,f) = (z_{11},z_{12},z_{13},z_{21},z_{22},z_{23})$. The equations $z_{ij}\partial_{z_{ij}}W = 0$ are, after multiplication by units of the Laurent polynomial ring,
$$
a^2 = b+d,\quad b^2 = a(c+e),\quad c^2 = bf,\quad d^2 = ae,\quad e^2(b+d) = bdf,\quad f^2(c+e) = ce.
$$
We transform this system by the following steps: multiplying an equation by a unit, adding to an equation a multiple of another one, and using an equation of the form $z = g$, where $g$ does not contain the variable $z$, to eliminate $z$. These steps do not change the local rings of the critical locus.
By the fourth equation $e = d^2/a$. The fifth equation together with the first one gives $f = e^2a^2/(bd) = d^3/b$. The third equation then becomes $c^2 = d^3$. We put $s = c/d$ (a change of coordinates of the torus), so that it becomes $d = s^2$, and we have $c = s^3$, $e = s^4/a$, $f = s^6/b$.
Using the second equation, the sixth equation becomes $f^2b^2/a = ce$, that is, $s^7(s^5-1)/a = 0$. Hence $s^5 = 1$.
The first equation gives $b = a^2 - s^2$, and the second equation becomes $a(a^3 - 2s^2a - s^3) = 0$, that is, with $a = su$, $s^4u(u+1)(u^2-u-1) = 0$. The solution $u = -1$ gives $b = 0$ and is excluded.
Therefore the critical locus is defined by $s^5 = 1$, $u^2 - u - 1 = 0$, and equations which express the other variables in terms of $s$ and $u$. Since both polynomials have simple roots, the local ring at each critical point is $\C$, that is, each critical point is nondegenerate. Using $s^5 = 1$ and $u^2 - 1 = u$ we obtain the formula in the lemma.
\par
We give $z_{ij}$ the weight $i+j-1$. Then every term of $W$ has weight $1$ except $1/z_{23}$, which has weight $-4$. Hence at a critical point $0 = \sum_{i,j}(i+j-1)z_{ij}\partial_{z_{ij}}W = W - 5/z_{23}$, and $W = 5u s^{-4} = 5su = 5z_{11}$.
\par
Finally, the two roots of $u^2 - u - 1$ are $-(\omega^2+\omega^3)$ and $-(\omega+\omega^4)$. Therefore, for $s = \omega^m$, the value $su$ is $e_1(S)$ for $S = \{m+2,m+3\}$ or $S = \{m+1,m+4\}$, respectively, in the notation of the table. Each $2$-element subset of $\Z/5\Z$ is of exactly one of these forms for exactly one $m$.
\end{proof}
So every point $S$ is realized by the Gelfand-Cetlin torus $L_0$, and the critical values $5e_1(S)$ are mutually distinct.
Therefore $\frak q : QH(Gr(2,5);\Lambda^{\Q}) \to HH^*(\mathcal L,\mathcal L;\Lambda^{\Q})$ is an isomorphism, the bounding cochains are defined over $\Q(\zeta_5)$, and $Gal(\Q(\zeta_5)/\Q) \cong \Z/4\Z$ acts on the ten objects with orbits of sizes $2$, $4$, $4$.
\par
In this example the combined symmetry is essential. The automorphism $\rho$ acts on the subsets by $\{a,b\} \mapsto \{a+1,b+1\}$, and the Galois group by $\{a,b\} \mapsto \{ua,ub\}$. Together they generate the affine group $AGL(1,5) = \Z/5\Z\rtimes(\Z/5\Z)^{\times}$, which acts $2$-transitively on $\Z/5\Z$; hence the combined symmetry acts transitively on the ten objects. Neither $\rho$ alone (whose orbits are $\{a,a+1\}$ and $\{a,a+2\}$) nor the Galois group alone is transitive.

\subsection{Integrality}
\label{subsec;Grint}
Theorem \ref{thm67} says that for a monotone toric manifold the holonomies $y_i = e^{x_i}$ of the bounding cochains are units of the ring of integers. The analogous property for the Gelfand-Cetlin fiber $L_0$ holds for $Gr(2,5)$ but not for $Gr(2,4)$.
(Note that the property that all $y_i$ are units does not depend on the choice of the basis of $H^1(L_0;\Z)$, and it is equivalent to the property that all $z_{ij}$ are units, since the change of coordinates is unimodular.)
\par
For $Gr(2,5)$, by Lemma \ref{lem23Gr25} the coordinates $z_{ij}$ of the critical points are monomials in $s$ and $u^{\pm1}$, where $s$ is a fifth root of unity and $u(u-1) = 1$. Hence all the $z_{ij}$ are units of $\mathcal O_{\Q(\zeta_5)}$ (of $\mathcal O_{\Q(\sqrt5)}$ for the orbit of size $2$, where $s = 1$).
\par
For $Gr(2,4)$, the critical points are $(e_1,e_2,e_2,e_1^{-1})$ with $e_1 = \pm\sqrt2,\pm\sqrt{-2}$ (Section \ref{subsec;Gr24}). Here $z_{12} = z_{21} = e_2 = \pm1$ are units, $z_{11} = e_1$ is an algebraic integer but not a unit, and $z_{22} = e_1^{-1}$ is not an algebraic integer: the prime $2$ appears in the denominator.
\par
The proof of Theorem \ref{thm67} uses that the Jacobian ring is a finitely generated $\Z$ module. For $Gr(2,4)$, the Jacobian ring of $W$ is (over $\Q$) the localization of $QH$ at $e_1$: the two points which are not realized by $L_0$ are those with $e_1 = 0$, and $z_{22} = e_1^{-1}$. Over $\Z$ the localization introduces the denominator $2$, since $e_1 = \pm\sqrt2,\pm\sqrt{-2}$ is divisible by the prime above $2$; in other words, the points realized by $L_0$ and those not realized meet modulo $2$.
We expect that in general the integrality fails only at the primes at which the points realized by the Gelfand-Cetlin torus fiber and those not realized meet. In the examples $Gr(2,6)$ and $Gr(3,6)$, in which some of the points are not realized, we found numerically that some of the coordinates of some of the critical points are not units, with denominators involving the primes $2$ and $3$.

\subsection{Superheaviness}
\label{subsec;Grsuper}
The argument of Theorem \ref{thm5superheavy} (2) extends to $Gr(2,p)$ for an odd prime $p$ (for example $Gr(2,5)$), but in this case the Galois part of the combined symmetry is essential.
We use the notation of Subsection \ref{subsec;5superheavy}: $e_S$ are the idempotents of $QH(Gr(2,p);\Lambda^{\C})$ (Subsection \ref{subsec;Grass}) and $\zeta_{e_S}$ the associated spectral quasi-states.

\begin{prop}\label{prop23super}
Let $p$ be an odd prime and $X = Gr(2,p)$.
\begin{enumerate}
\item The quasi-states $\zeta_{e_S}$ for the $\binom p2$ idempotents $e_S$ coincide.
\item Let $L \subset X$ be a compact relatively spin Lagrangian submanifold, and $b$ a weak bounding cochain of $L$, possibly with a flat $\C^*$ local system, such that $HF((L,b),(L,b);\Lambda^{\C}) \ne 0$. Then $L$ is superheavy with respect to all the $\zeta_{e_S}$. Here $L$ is not assumed to be monotone; its Floer theory is that of \cite{fooo09}, \cite{fooo092}.
\item If, in addition, $L$ satisfies Condition \ref{cond5jumptriv} (for example, $L$ is homotopy equivalent to the torus $T^{2(p-2)}$), then $L$ is monotone, $\omega(\beta) = \mu(\beta)/2p$ for all $\beta \in H_2(X,L;\Z)$, and $\chi_L^{\,p} = 1$, that is, $L$ is $p$-rational.
\end{enumerate}
\end{prop}
\begin{proof}
Here $R_p = \{-\omega^a \mid a \in \Z/p\Z\}$, $\omega = e^{2\pi\sqrt{-1}/p}$, and the points of $QH(X;\Lambda^{\C})$ are the subsets $\{a,b\} \subset \Z/p\Z$ ($a \ne b$), with the eigenvalues
$$
\lambda_{\{a,b\}} = -p\,(\omega^a + \omega^b)\,T^{1/p}
$$
of $c_1\star$. These eigenvalues are mutually distinct: a relation $\omega^a + \omega^b = \omega^c + \omega^d$ with $\{a,b\} \ne \{c,d\}$ would give a nontrivial linear relation over $\Q$ among at most four of the $p$-th roots of unity with coefficients $\pm1$, $\pm2$, whereas every such relation is a multiple of $\sum_{a\in\Z/p\Z}\omega^a$, which has $p \ge 5$ terms (for $p = 3$ the claim is immediate).
\par
(1) As in the proof of Theorem \ref{thm5superheavy} (2), the automorphism $\rho$ of $\Lambda^{\C}$ ($T^{1/p} \mapsto \omega T^{1/p}$) acts on the Hamiltonian Floer complexes, the Piunikhin homomorphisms and the quantum product, which are defined over $\Lambda^{\Q}$ with integral exponents of $T$ since $X$ is monotone and $[\omega]$ is integral. Moreover, since $X$ is monotone, these are defined over $\Q$ (indeed over $\Z$) without virtual techniques (see \cite{McDuffSalamon}), so that any $\sigma \in {\rm Aut}(\C/\Q)$, acting on the coefficients, also acts on them. (After tensoring with $\C$, these Floer complexes coincide, as filtered complexes, with the de Rham versions used in \cite{FOOOspec}, 
and the spectral invariants are defined from the filtration; hence the spectral invariants below are those of \cite{FOOOspec}.) Both $\rho$ and $\sigma$ preserve the valuation, hence the action filtration, and act semi-linearly. Therefore
$$
c(\rho(a),H) = c(a,H), \qquad c(\sigma(a),H) = c(a,H)
$$
for the spectral invariants and $a \in QH(X;\Lambda^{\C})$, and hence $\zeta_{\rho(e)} = \zeta_e$, $\zeta_{\sigma(e)} = \zeta_e$ for the idempotents $e$.
Since $c_1$ is a rational class, $\rho$ and $\sigma$ map the idempotents to idempotents, and by comparing the eigenvalues of $c_1\star$ we find $\rho(e_{\{a,b\}}) = e_{\{a+1,b+1\}}$, and $\sigma(e_{\{a,b\}}) = e_{\{ua,ub\}}$ if $\sigma(\omega) = \omega^u$. These maps generate the affine group $AGL(1,p) = \Z/p\Z\rtimes(\Z/p\Z)^{\times}$ acting on $\Z/p\Z$, which is $2$-transitive. Hence the group generated by $\rho$ and ${\rm Aut}(\C/\Q)$ acts transitively on the idempotents $e_S$, and (1) follows.
\par
(2) The closed-open map $\frak q_{(L,b)} : QH(X;\Lambda^{\C}) \to HF((L,b),(L,b);\Lambda^{\C})$ is a unital ring homomorphism with $\frak q_{(L,b)}(c_1) = {\rm PO}(b)\cdot 1$. Since $c_1\star e_{S'} = \lambda_{S'}e_{S'}$, we have $({\rm PO}(b) - \lambda_{S'})\,\frak q_{(L,b)}(e_{S'}) = 0$. Since $\sum_{S'}e_{S'} = 1$ and $HF \ne 0$, ${\rm PO}(b) = \lambda_S$ for some $S$, which is unique since the eigenvalues are distinct, and $\frak q_{(L,b)}(e_S) = 1 \ne 0$. By \cite[Theorem 1.6]{FOOOspec}, $L$ is $\zeta_{e_S}$-heavy. Since $e_SQH(X;\Lambda^{\C}) = \Lambda^{\C}e_S$ is a field, $L$ is $\zeta_{e_S}$-superheavy by \cite[Remark 1.21]{EntovPolterovich}. By (1), $L$ is superheavy with respect to all the $\zeta_{e_{S'}}$.
\par
(3) We write the object as $(L,y,b_+)$ as before Proposition \ref{prop5torus}. The proof of Proposition \ref{prop5torus} (0) and (1) applies with $n+1$ replaced by $p$. We check the points where the properties of $\C\P^n$ are used in the proof of Proposition \ref{prop5torus}.
Since $X$ is simply connected, $\partial : H_2(X,L;\Z) \to H_1(L;\Z)$ is surjective. For a sphere class $\beta$ we have $\mu(\beta) = 2c_1(\beta) = 2p\,\omega(\beta)$, since $c_1 = p\sigma_1 = p[\omega]$. Hence $\omega(\beta) - \mu(\beta)/2p = \theta(\partial\beta)$ for some $\theta \in {\rm Hom}(H_1(L;\Z),\R)$, and $L$ is monotone if and only if $\theta = 0$.
We define $\Phi_c(xT^{\lambda}) = \exp(2\pi\sqrt{-1}c(\lambda + \deg'x/2p))\,xT^{\lambda}$. Then (\ref{form5Phic}) holds with $\kappa_c = e^{\pi\sqrt{-1}c/p}$, and since ${\rm PO}(b) = \lambda_S$ has valuation $1/p$, we have $\Phi_c({\rm PO}(b)\,{\bf e}) = \kappa_c\,{\rm PO}(b)\,{\bf e}$. Therefore $(L,y\,e^{2\pi\sqrt{-1}c\theta},\Phi_c(b_+))$ is an object with the same ${\rm PO} = \lambda_S$ and nontrivial Floer cohomology, for every $c \in \R$.
Since the eigenvalue $\lambda_S$ is simple, $e_SQH(X;\Lambda^{\C})$ is one dimensional, and the argument of Theorem \ref{thm5superheavy} (1) shows that $(L,b)$ split-generates the summand of the Fukaya category with $\frak m_0 = \lambda_S{\bf e}$. Hence the two objects are not orthogonal, and (\ref{form5jump}) and Condition \ref{cond5jumptriv} give $e^{2\pi\sqrt{-1}c\theta} = 1$ for all $c$, that is, $\theta = 0$.
Finally, $p\,\omega(\beta) = \mu(\beta)/2 \in \Z$ for all $\beta \in H_2(X,L;\Z)$ ($L$ is orientable), so that $\chi_L^{\,p}(\partial\beta) = e^{2\pi\sqrt{-1}p\,\omega(\beta)} = 1$ by (\ref{form5chiL}), and $\chi_L^{\,p} = 1$ since $\partial$ is surjective.
\end{proof}

\begin{rem}\label{rem23super}
(1) For $p = 3$, $Gr(2,3) = \C\P^2$, and Proposition \ref{prop23super} is Theorem \ref{thm5superheavy} (2) for $n = 2$. In that case $\rho$ alone acts transitively. For $p \ge 5$ the orbits of $\rho$ are $\{\{a,a+d\}\}$ for $d = 1,\dots,(p-1)/2$, and the Galois group is needed to connect them. In particular, in Proposition \ref{prop23super} we use that the Hamiltonian Floer theory is defined over $\Q$, not only that its coefficients involve only integral powers of $T$.
\par
(2) In particular, the Gelfand-Cetlin torus fiber $L_0$ of $Gr(2,5)$ with any of the ten bounding cochains of Subsection \ref{subsec;Gr25} is superheavy with respect to all the $\zeta_{e_S}$, and any two Lagrangian submanifolds of $Gr(2,p)$ as in Proposition \ref{prop23super} (2) intersect.
\par
(3) For $Gr(2,4)$ the combined symmetry has two orbits on the six idempotents: the four realized by the Gelfand-Cetlin torus fiber and the two with $c_1 = 0$ (Subsection \ref{subsec;Gr24}). The same argument shows that the four quasi-states of the first orbit coincide and that $L_0$ with each of its four bounding cochains is superheavy with respect to them. The eigenvalue $0$ of $c_1\star$ has multiplicity $2$, so that for a Lagrangian submanifold with ${\rm PO}(b) = 0$ the argument of (2) gives only $\frak q_{(L,b)}(e_{S_1} + e_{S_2}) \ne 0$ for the two idempotents of the second orbit.
\end{rem}

\section{Further examples: three dimensional monotone toric manifolds}
\label{sec;toric3}

There are $18$ smooth toric Fano $3$-folds (\cite{WatanabeWatanabe}, \cite{Batyrev99}). In this section we compute the rational structures for some of them and discuss which of them have the property that the combined symmetry acts transitively.

\subsection{General remarks}
\label{subsec;toric3gen}
Let $X$ be a smooth toric Fano manifold with the primitive generators $v_1,\dots,v_N \in \Z^n$ of the rays of its fan. Let $r$ be the Fano index, that is, the largest positive integer such that $c_1(X)$ is divisible by $r$ in $H^2(X;\Z)$; equivalently, the largest $r$ for which there exists $m \in \Z^n$ with $\langle m,v_j\rangle \equiv 1$ mod $r$ for all $j$. We normalize $\omega$ so that $[\omega] = c_1(X)/r$. Then $X$ is monotone, the moment polytope is $\{u \mid \langle u,v_j\rangle \ge -1/r\}$, and the potential function of the monotone fiber $L_0 = \mu^{-1}(0)$ is
$$
{\rm PO} = T^{1/r}\,{\rm PO}_0(y), \qquad {\rm PO}_0(y) = \sum_{j=1}^N y^{v_j}
$$
(\cite{ChoOh}). By \cite{Batyrev} (see also \cite{fooo:toric1}, \cite{toric3}), the critical points of ${\rm PO}_0$ are nondegenerate, their number is the Euler number $\chi(X)$, and $QH(X;\Lambda^{\Q}) \cong {\rm Jac}({\rm PO}_0;\Q)\otimes_{\Q}\Lambda^{\Q}$ after rescaling by $T^{1/r}$, as in Section \ref{subsec;CPn}. The eigenvalue of $c_1\star$ at the idempotent corresponding to a critical point $y$ is ${\rm PO}_0(y)T^{1/r}$. Therefore
$$
QH(X;\Lambda^{\Q}) \cong \bigoplus_{[y]}\Q(y)\otimes_{\Q}\Lambda^{\Q} \cong HH^*(\mathcal L,\mathcal L;\Lambda^{\Q}),
$$
where the sum is over the Galois orbits of the critical points, and $\mathcal L$ is the category with the objects $(L_0,b_y)$.
By Theorem \ref{thm67}, the coordinates $y_i$ are units of the ring of integers of $\Q(y)$.
\par
The automorphism $\rho : T^{1/r} \mapsto e^{2\pi\sqrt{-1}/r}T^{1/r}$ acts on the critical points by $y \mapsto \chi\,y$, where $\chi \in {\rm Hom}(\Z^n,\C^*)$, $\chi(\gamma) = e^{2\pi\sqrt{-1}\langle m,\gamma\rangle/r}$, so that $\chi(v_j) = e^{2\pi\sqrt{-1}/r}$ for all $j$ (Lemma \ref{lem5rhoext}). We call the orbits of the group generated by $\rho$ and ${\rm Aut}(\C/\Q)$ the {\it combined orbits}.

\begin{prop}\label{prop24super}
Let $X$ be a smooth toric Fano manifold such that the critical values of ${\rm PO}_0$ are mutually distinct and the combined symmetry acts transitively on the critical points of ${\rm PO}_0$. Then the conclusions of Proposition \ref{prop23super} hold, with $p$ replaced by $r$ in (3): the quasi-states $\zeta_e$ of all the idempotents $e$ of $QH(X;\Lambda^{\C})$ coincide; a Lagrangian submanifold $L$ with a weak bounding cochain $b$ with $HF((L,b),(L,b);\Lambda^{\C}) \ne 0$ is superheavy with respect to all of them; and if $L$ satisfies Condition \ref{cond5jumptriv}, then $L$ is monotone and $\chi_L^{\,r} = 1$.
\end{prop}
\begin{proof}
The proof of Proposition \ref{prop23super} applies without change. We use: $X$ is monotone, so that the Hamiltonian Floer theory is defined over $\Q$ (\cite{Floer89}); the isomorphism $QH(X;\Lambda^{\Q}) \cong {\rm Jac}({\rm PO}_0;\Q)\otimes\Lambda^{\Q}$ is compatible with the closed-open maps, since in \cite{toric3} it is constructed as the Kodaira--Spencer map, that is, by the closed-open map to the family $(L_0,b_y)$; hence it is compatible with the actions of ${\rm Aut}(\C/\Q)$ and $\rho$, so that these act on the idempotents as on the critical points; the eigenvalues of $c_1\star$ are simple; $X$ is simply connected; $c_1 = r[\omega]$; and ${\rm PO}(b)$ has valuation $1/r$, since ${\rm PO}_0(y) \ne 0$ at the critical points. (The combined symmetry maps a critical value $c$ to $\sigma(c)$ or to $e^{2\pi\sqrt{-1}/r}c$, and hence preserves $0$. If one critical value were $0$, all of them would be $0$ by the transitivity, contradicting their distinctness, since there are $\chi(X) \ge 2$ critical points.)
\end{proof}

\subsection{Examples}
\label{subsec;toric3ex}
We use the coordinates $y = (y_1,y_2,y_3)$ of $(\C^*)^3$ and write $e_1,e_2,e_3$ for the standard basis of $\Z^3$.
\par
{\it (a) $\C\P^3$.} $r = 4$, and $QH \cong (\Q\oplus\Q\oplus\Q(\sqrt{-1}))\otimes\Lambda^{\Q}$ (Section \ref{subsec;CPn}). The Galois group has three orbits, and $\rho$ alone acts transitively (Theorem \ref{thm5superheavy}).
\par
{\it (b) Products.} For $X = X_1\times X_2$ we have ${\rm PO}_0 = {\rm PO}_0^{(1)} + {\rm PO}_0^{(2)}$, and the critical points are the pairs of critical points. For example, $\C\P^2\times\C\P^1$ ($r = 1$) gives $QH \cong (\Q\oplus\Q\oplus\Q(\sqrt{-3})\oplus\Q(\sqrt{-3}))\otimes\Lambda^{\Q}$ (critical values $5$, $1$, $3\zeta_3^{\pm1}\pm 2$), with four orbits; $(\C\P^1)^3$ ($r = 2$) gives $\Q^{\oplus 8}$, with critical values $\pm6$, $\pm2$ (not distinct), and four combined orbits; and $F_1\times\C\P^1$ ($r = 1$), where $F_1$ is the monotone one point blow up of $\C\P^2$, gives two copies of the quartic field of Section \ref{subsec;blowup}, Case 1, with two orbits.
\par
{\it (c) The monotone blow up of $\C\P^3$ at a point, $X = \mathbb P_{\C\P^2}(\mathcal O\oplus\mathcal O(1))$.} The rays are $e_1$, $e_2$, $-e_1-e_2+e_3$, $\pm e_3$, and $r = 2$. We have
$$
{\rm PO}_0 = y_1 + y_2 + \frac{y_3}{y_1y_2} + y_3 + \frac1{y_3}.
$$
The equations $y\partial_y{\rm PO}_0 = 0$ give $y_1 = y_2 = s$, $y_3 = s^3$, and
$$
s^6 + s^4 - 1 = 0.
$$
This polynomial is irreducible over $\Q$: modulo $3$ it is a product of two irreducible cubics, and modulo $5$ of irreducible factors of degrees $2$ and $4$. Hence the six critical points form one Galois orbit, and
$$
QH(X;\Lambda^{\Q}) \cong \Q(s)\otimes_{\Q}\Lambda^{\Q},
$$
a field of degree $6$ over $\Lambda^{\Q}$. Here $\theta = s^{-2}$ satisfies $\theta^3 = \theta + 1$, so that $\Q(s)$ is a quadratic extension of the cubic field $\Q(\theta)$ of discriminant $-23$.
The critical values ${\rm PO}_0 = 3s + s^3 + s^{-3}$ are the roots of $x^6 - 8x^4 - 272x^2 - 1600$, which is irreducible (by the same primes), so that they are mutually distinct and nonzero.
The Galois group $G$ of $f(s) = s^6 + s^4 - 1$ is $S_4$, acting on the six roots as on the $2$-element subsets of a $4$-element set.
Indeed, the discriminant of $f$ is $2^6\cdot 23^2$, so by Dedekind's theorem the factorizations modulo $3$ and $5$ show that $G$ contains elements of cycle types $(3,3)$ and $(4,2)$.
Since $f(s) = g(s^2)$ with $g(t) = t^3 + t^2 - 1$, the group $G$ is contained in the group $C_2\wr S_3$ of signed permutations of the three pairs $\{\pm\sqrt{t_i}\}$, where $t_1,t_2,t_3$ are the roots of $g$. The polynomial $g$ is irreducible and its discriminant $-23$ is not a square, so $G$ maps onto $S_3$. The kernel $N$ of this map is contained in $\{\pm1\}^3$, and it is contained in the subgroup $V$ of the elements with an even number of $-1$'s, since $\sqrt{t_1}\sqrt{t_2}\sqrt{t_3} = \pm\sqrt{t_1t_2t_3} = \pm1$ is fixed by $G$. The group $S_3$ permutes the three nontrivial elements of $V \cong (\Z/2\Z)^2$ transitively, so $N = 1$ or $N = V$. If $N = 1$, then $|G| = 6$ and $G$ has no element of order $4$. Hence $N = V$ and $|G| = 24$.
We have $C_2\wr S_3 \cong \{\pm1\}\times S_4$, where $\{\pm1\}$ is the center, generated by $s \mapsto -s$ on the roots. Since $-1 = (-1,-1,-1) \notin V = G\cap\{\pm1\}^3$, the projection to $S_4$ is injective on $G$, so $G \cong S_4$.
Finally, a faithful transitive action of $S_4$ on six points has a point stabilizer of order $4$ which contains no normal subgroup of $S_4$, so the stabilizer is cyclic or conjugate to $\langle(12),(34)\rangle$. In the first case each element of order $4$ is conjugate into the stabilizer and hence has a fixed point. The element of cycle type $(4,2)$ has no fixed point, so we are in the second case, which is the action on the $2$-element subsets.
The automorphism $\rho$ acts by $s \mapsto -s$, which is already a Galois conjugation. Thus the Galois group alone acts transitively, and Proposition \ref{prop24super} applies.
\par
{\it (d) The monotone blow up of $\C\P^3$ along a line, $X = \mathbb P_{\C\P^1}(\mathcal O\oplus\mathcal O\oplus\mathcal O(1))$.} The rays are $e_2$, $e_3$, $-e_2-e_3$, $e_1$, $-e_1+e_2$, and $r = 1$. We have
$$
{\rm PO}_0 = y_2 + y_3 + \frac{1}{y_2y_3} + y_1 + \frac{y_2}{y_1}.
$$
The equations give $y_2 = y_1^2$, $y_3 = \epsilon/y_1$ ($\epsilon = \pm1$), and
$$
y_1^3 + y_1^2 - \epsilon = 0.
$$
For $\epsilon = 1$, $\theta = 1/y_1$ satisfies $\theta^3 = \theta + 1$; for $\epsilon = -1$, $\theta' = -1/y_1$ satisfies $\theta'^3 = 1 - \theta'$. Hence
$$
QH(X;\Lambda^{\Q}) \cong \big(K_{-23}\oplus K_{-31}\big)\otimes_{\Q}\Lambda^{\Q},
$$
where $K_{-23} = \Q[\theta]/(\theta^3-\theta-1)$ and $K_{-31} = \Q[\theta']/(\theta'^3+\theta'-1)$ are the cubic fields of discriminants $-23$ and $-31$, the two complex cubic fields with the smallest absolute values of the discriminant. Their Galois closures are the Hilbert class fields of $\Q(\sqrt{-23})$ and $\Q(\sqrt{-31})$, which have class number $3$.
The critical values are ${\rm PO}_0 = y_1^2 + 2y_1 + 2\epsilon/y_1$, the roots of $x^3 + x^2 - 18x - 43$ and $x^3 + x^2 + 18x - 11$, respectively. There are two (combined) orbits. By the argument of Proposition \ref{prop24super}, the quasi-states (and the Calabi quasi-morphisms) associated to the three idempotents in each orbit coincide. Whether the two quasi-states (or quasi-morphisms) corresponding to the two orbits coincide is not known.
\par
{\it (e) $X = \mathbb P_{\C\P^2}(\mathcal O\oplus\mathcal O(2))$.} The rays are $e_1$, $e_2$, $-e_1-e_2+2e_3$, $\pm e_3$, and $r = 1$. We have
$$
{\rm PO}_0 = y_1 + y_2 + \frac{y_3^2}{y_1y_2} + y_3 + \frac1{y_3}.
$$
The equations give $y_1 = y_2 = s$, $s^3 = y_3^2$ and $2s + y_3 - y_3^{-1} = 0$. Putting $t = y_3$, we have $s = (1-t^2)/2t$ and
$$
t^6 + 8t^5 - 3t^4 + 3t^2 - 1 = 0.
$$
This polynomial is irreducible modulo $3$, and it has the factorization types $(1,5)$ modulo $11$ and $(1,1,1,1,2)$ modulo $317$. Hence it is irreducible over $\Q$, and its Galois group is a transitive subgroup of $S_6$ containing a $5$-cycle and a transposition, that is, $S_6$ (Dedekind's theorem). Thus
$$
QH(X;\Lambda^{\Q}) \cong \Q(t)\otimes_{\Q}\Lambda^{\Q},
$$
where $\Q(t)$ is a field of degree $6$ whose Galois closure has the Galois group $S_6$. The critical values ${\rm PO}_0 = (5-t^2)/2t$ are the roots of $x^6 - 4x^5 - 12x^4 + 50x^3 + 48x^2 - 1000x + 3061$, which is irreducible, so that they are mutually distinct and nonzero. Since $r = 1$, $\rho$ is trivial, and the Galois group alone acts transitively; Proposition \ref{prop24super} applies.

\begin{rem}\label{rem24types}
The examples show three different ways in which the combined symmetry acts transitively:
\begin{enumerate}
\item by $\rho$ alone: $\C\P^n$ (Theorem \ref{thm5superheavy});
\item by $\rho$ and the Galois group together, neither of which is transitive: $Gr(2,p)$ for $p \ge 5$ (Proposition \ref{prop23super});
\item by the Galois group alone: the monotone one point blow up of $\C\P^2$ (Proposition \ref{prop6F1}), the monotone blow up of $\C\P^3$ at a point and $\mathbb P_{\C\P^2}(\mathcal O\oplus\mathcal O(2))$. In the latter case $r = 1$, so that $\rho$ is trivial, and the superheaviness of Proposition \ref{prop24super} follows from the rational structure (the Galois symmetry) alone.
\end{enumerate}
\end{rem}

\printindex

\clearpage
\begingroup
\renewcommand*{\glossarysection}[2][]{}
\markboth{List of symbols}{List of symbols}
\begin{multicols}{2}[\section*{List of symbols}]
\small
\printnoidxglossary[style=indexgroup,sort=letter]
\end{multicols}
\endgroup

\end{document}